\documentclass[10pt,a4paper]{article}
\usepackage[T1]{fontenc}
\IfFileExists{lmodern.sty}{\usepackage{lmodern}}{}
\usepackage[margin=1in]{geometry}
\usepackage{amsmath,amssymb,amsthm,mathtools,microtype,enumitem}
\usepackage[skins,breakable]{tcolorbox}
\usepackage[sort,nocompress]{cite}
\usepackage{xurl}
\usepackage{hyperref}
\usepackage{footnotehyper}
\makesavenoteenv{tcolorbox}
\usepackage[sort,capitalise,nameinlink]{cleveref}
\crefname{enumi}{item}{items}
\creflabelformat{enumi}{#2(#1)#3}
\crefname{equation}{}{}
\crefname{lemma}{Lemma}{Lemmas}
\crefname{proposition}{Proposition}{Propositions}
\crefname{corollary}{Corollary}{Corollaries}
\crefname{definition}{Definition}{Definitions}
\crefname{subsection}{Subsection}{Subsections}
\hypersetup{pdftitle={Non-oscillation of gradient trajectories for definable potentials},
 pdfauthor={Thang Do, Arnulf Jentzen, Benno Kuckuck},
 pdfsubject={The strong gradient conjecture in o-minimal structures},
 colorlinks=true, linkcolor=blue!80!black, citecolor=green!45!black,
 urlcolor=blue!80!black}
\numberwithin{equation}{section}
\newtheorem{theorem}{Theorem}[section]

\newtheorem{corollary}[theorem]{Corollary}
\newtheorem{definition}[theorem]{Definition}
\newcommand{\R}{\mathbb R}
\newcommand{\N}{\mathbb{N}}
\newcommand{\Power}[1]{\mathcal{P}(#1)}
\newcommand{\dd}{\,\mathrm d}
\newcommand{\doi}[1]{\href{https://doi.org/#1}{\nolinkurl{#1}}}
\setlist{itemsep=2pt,topsep=4pt}
\tcbset{theorembox/.style={
    colback=white!95!gray,
    colframe=black,
    boxrule=0.5pt,
    left=5pt,
    right=5pt,
    top=3pt,
    bottom=3pt,
    before skip=1\baselineskip,
    after skip=1\baselineskip,
    sharp corners,
    enhanced,
    breakable=false,
}}

\IfFileExists{preprint_abbreviations.tex}{%
  \input{preprint_abbreviations.tex}
  \abbr{GF}{gradient flow}{GFs}{gradient flows}{GF}
  \abbr{DE}{differential equation}{DEs}{differential equations}{DE}
  \abbr{SGD}{stochastic gradient descent}{SGDs}{stochastic gradient descent}{SGD}
  \abbr{AI}{artificial intelligence}{AIs}{artificial intelligence}{AI}
}{%
  \newcommand{\GF}[1][gradient flow]{#1 (GF)}
  \newcommand{\DEs}{differential equations (DEs)}
  \newcommand{\DE}{DE}
  \newcommand{\SGD}{stochastic gradient descent (SGD)}
  \newcommand{\AI}{artificial intelligence (AI)}
  \newcommand{\eg}{for example}
}

\title{Non-oscillation of gradient trajectories for definable potentials}
\author{Thang Do$^{1}$, Arnulf Jentzen$^{2,3}$, and Benno Kuckuck$^{4,5}$
	\bigskip
	\\
    	\small{$^1$ School of Data Science, The Chinese University of Hong Kong, Shenzhen}
	\vspace{-0.1cm}\\
	\small{ (CUHK-Shenzhen), China, e-mail: \texttt{minhthangdo@link.cuhk.edu.cn}}
 \smallskip
	\\
	\small{$^2$ School of Data Science, The Chinese University of Hong Kong, Shenzhen}
	\vspace{-0.1cm}\\
	\small{(CUHK-Shenzhen), China, e-mail: \texttt{ajentzen@cuhk.edu.cn}}
	\smallskip
	\\
 \small{$^3$ Applied Mathematics: Institute for Analysis and Numerics, Faculty of Mathematics and}
	\vspace{-0.1cm}\\
	\small{Computer Science, University of M{\"u}nster, Germany, e-mail: \texttt{ajentzen@uni-muenster.de}}
	\smallskip
	\\
    \small{$^4$ Applied Mathematics: Institute for Analysis and Numerics, Faculty of Mathematics and}
	\vspace{-0.1cm}\\
	\small{Computer Science, University of M{\"u}nster, Germany, e-mail: \texttt{bkuckuck@uni-muenster.de}}
	\smallskip
	\\
	\small{$^5$ School of Data Science, The Chinese University of Hong Kong, Shenzhen}
	\vspace{-0.1cm}\\
	\small{(CUHK-Shenzhen), China, e-mail: \texttt{bkuckuck@cuhk.edu.cn}}
	\smallskip
	\\
}
\date{\today}
\begin{document}
\maketitle

\begin{abstract}
In this work we prove that for every o-minimal structure
\(\mathcal S\), every \(n\in\N\), every open \(U\subseteq\R^n\),
every \(\mathcal S\)-definable \(F\in C^1(U,\R)\), every
\(\mathcal S\)-definable \(A\subseteq U\), every convex
\(I\subseteq\R\) with nonempty interior, and every
\(\theta\in C^1(I,U)\) with \(\theta'=(\nabla F)\circ\theta\)
it holds that \(\theta^{-1}(A)\) is a finite union of convex sets.

In other words, in every o-minimal structure we have that every gradient
trajectory of a definable \(C^1\)-potential enters and leaves a definable set at
most finitely many times. We note that the gradient trajectory need
neither be convergent nor bounded but may escape to infinity. Moreover,
the solutions of the gradient flow differential equation are not assumed
to be unique.

We thereby establish affirmative answers to the definable generalization
of the non-oscillation conjecture (also referred to as strong Thom gradient
conjecture) as well as to the non-oscillation conjecture at infinity for
definable potentials.
We also extend our findings from the standard Euclidean metric to a general class
of ambient metrics. All results are formalized in Lean~4.
\end{abstract}

\pagebreak
\setcounter{tocdepth}{2}
\tableofcontents
\clearpage

\section{Introduction}

\GF[Gradient flow]\ \DEs\ are \DEs\ with the vector field
(the right hand side of the \DE) being the gradient of a scalar
function, referred to as potential function. They play a fundamental
role in pure and applied mathematics, particularly in optimization.
In particular,
\GF\ \DEs\ are the deterministic continuous-time basis for \SGD\ optimization methods
used for the training of \AI\ systems.

In this work we show in \cref{thm:finite-union} in
\cref{sec:intro-euclidean} below that for every o-minimal structure
\(\mathcal S\), every \(n\in\N=\{1,2,3,\dots\}\), every open
\(U\subseteq\R^n\), every \(\mathcal S\)-definable \(C^1\)-potential
\(F\colon U\to\R\), every \(\mathcal S\)-definable
\(A\subseteq U\), every convex \(I\subseteq\R\) with nonempty
interior, and every \(C^1\)-gradient trajectory \(\theta\colon I\to U\)
of \(F\) it holds that \(\theta^{-1}(A)\) is a finite union of
convex sets. In \cref{definition:o-minimal-structure,definition:definable-function}
in \cref{sec:intro-definability} below we briefly recall the concepts of an o-minimal structure, a
definable function, and a definable set. In \cref{nri:unified} in
\cref{sec:intro-ambient} below we present a generalized variant of
\cref{thm:finite-union} that also applies to gradient trajectories
of definable potentials in a general class of definable ambient metrics.
A \hyperref[sec:lean]{Lean formalization} accompanies this article.

\subsection{Non-oscillation for definable potentials in the Euclidean metric}\label{sec:intro-euclidean}

We now present \cref{thm:finite-union} in a self-contained fashion
with all mathematical details, thereafter, we add a few explanatory
comments regarding \cref{thm:finite-union} and, thereafter, we also briefly link
\cref{thm:finite-union} to related findings in the literature.

\begin{tcolorbox}[theorembox]
\begin{theorem}
\label{thm:finite-union}
Let $n \in \N$, let $U \subseteq \R^n$ be open,
let $\mathcal{S}$ be an o-minimal structure, let
$F \in C^1(U,\R)$ be $\mathcal{S}$-definable,
let $A \subseteq U$ be $\mathcal{S}$-definable,
let $I \subseteq \R$ be convex with non-empty interior, and let
$\theta \in C^1(I,U)$ satisfy
\begin{equation}\label{eq:finite-union-flow}
    \theta' = (\nabla F) \circ \theta.
\end{equation}
Then $\theta^{-1}(A)$ is a finite union of convex sets.
\end{theorem}
\end{tcolorbox}

\cref{thm:finite-union} is a direct consequence of
\cref{nri:unified} in \cref{sec:intro-ambient} below. We refer to
\cref{sec:main-proofs} below for the proof of \cref{thm:finite-union}.
In \cref{thm:finite-union} the potential function \(F\colon U\to\R\)
is continuously differentiable and definable with respect to the given
arbitrary o-minimal structure \(\mathcal S\). We observe
that, in general, we do not have that solutions of the \DE\ in
\cref{eq:finite-union-flow} are unique. Moreover, we note that the
gradient trajectory \(\theta\colon I\to U\) in
\cref{thm:finite-union} is not assumed to be \(\mathcal S\)-definable.

Furthermore, we note that in \cref{thm:finite-union} we do not assume
that the gradient trajectory \(\theta(t)\in U\), \(t\in I\), is
bounded and convergent, but it may be unbounded and diverge to infinity.
However, if one additionally assumes that the gradient trajectory has
accumulation points in \(U\) at both end points of \(I\), then one can establish
the conclusion of \cref{thm:finite-union} under the assumption that
\(F\) and \(A\) are only locally definable. This statement is a direct
consequence of the following corollary of \cref{thm:finite-union}.

\begin{tcolorbox}[theorembox]
\begin{corollary}\label[corollary]{cor:locally-definable}
Let \(n\in\N\), let \(U\subseteq\R^n\) be open,
let \(\mathcal S\) be an o-minimal structure, let \(F\in C^1(U,\R)\) be locally
\(\mathcal S\)-definable, let
\(A\subseteq U\) be locally \(\mathcal S\)-definable, let \(I\subseteq\R\)
be convex, let \(s\in\operatorname{int}(I)\), \(z\in\{-1,1\}\),
\(a\in U\), \(\theta\in C^1(I,U)\)
satisfy
\begin{equation}\label{eq:locally-definable-flow}
 \theta'=(\nabla F)\circ\theta,
\end{equation}
and
\(\liminf_{t\to z\sup(zI)}|\theta(t)-a|=0\).
Then \(\theta^{-1}(A)\cap\{t\in I\colon z(t-s)\ge0\}\) is a finite
union of convex sets.
\end{corollary}
\end{tcolorbox}

\cref{cor:locally-definable} follows from applications of
\cref{thm:finite-union}. We refer to \cref{sec:main-proofs} below
for the detailed proof of \cref{cor:locally-definable}. In
\cref{cor:locally-definable} we do not assume anymore that \(F\)
and \(A\) are \(\mathcal S\)-definable but instead we assume that
\(F\) and \(A\) are locally \(\mathcal S\)-definable. In
\cref{definition:locally-definable-function} in
\cref{sec:intro-definability} below we recall the concepts of a
locally definable function and a locally definable set.
Functions that are locally definable with respect to some o-minimal structure cover a large class of functions such as
analytic functions and locally bounded subanalytic functions on open
sets (cf., \eg, \cite{BierstoneMilman}).

\subsection{Non-oscillation for definable potentials in ambient metrics}\label{sec:intro-ambient}

In this subsection we generalize in \cref{nri:unified} below the
conclusion of \cref{thm:finite-union} above from the standard Euclidean
metric to a general class of ambient Riemannian metrics. We first
present the statement of \cref{nri:unified} in a self-contained way
and, thereafter, we add some explanatory comments for \cref{nri:unified}.

\begin{tcolorbox}[theorembox]
\begin{theorem}\label{nri:unified}
Let \(n\in\N\), let \(U\subseteq\R^n\) be open,
let \(\mathcal S\) be an o-minimal structure, let \(F\in C^1(U,\R)\) be
\(\mathcal S\)-definable, let \(A\subseteq U\) be
\(\mathcal S\)-definable, let \(\mathbb S\) be the set of
symmetric positive-definite matrices in \(\R^{n\times n}\),
let \(\mathsf M\colon U\to\mathbb S\) be \(\mathcal S\)-definable
and locally Lipschitz, let \(I\subseteq\R\) be convex, let
\(\varepsilon\in(0,\infty)\), \(s,T\in\operatorname{int}(I)\), \(z,v\in\{-1,1\}\),
\(p\in\R^n\), \(\theta\in C^1(I,U)\) satisfy for all
\(t\in I\) that
\begin{equation}\label{eq:unified-flow}
 \theta'(t)=(\mathsf M(\theta(t)))^{-1}(\nabla F)(\theta(t)),
\end{equation}
let \(b=z\sup(zI)\), let \(\iota\colon\R^n\to\R^n\)
satisfy\footnote{Note that for all \(n\in\N\),
\(x=(x_1,\dots,x_n),\ y=(y_1,\dots,y_n)\in\R^n\) it holds that
\(|x|=(\sum_{i=1}^n |x_i|^2)^{1/2}\) (standard norm) and
\(\langle x,y\rangle=\sum_{i=1}^n x_i y_i\) (standard scalar product).}
for all \(x\in\R^n\backslash\{p\}\) that
\(\iota(p)=0\) and \(\iota(x)=|x-p|^{v-1}(x-p)\),
let \(B=\{x\in\R^n\colon |x|<\varepsilon\}\), let
\(\Omega=\iota(U\backslash\{p\})\cap B\), let
\(j\colon\R^n\to\R^n\) and \(Q\colon\R^n\to\R^{n\times n}\)
satisfy for all \(y,w\in\R^n\backslash\{0\}\) that
\(j(y)=p+|y|^{v-1}y\) and
\(Q(y)w=w+(v-1)|y|^{-2}\langle y,w\rangle y\),
assume \(\liminf_{t\to b}|\iota(\theta(t))|=0\),
let \(a\colon\Omega\to(0,\infty)\) be \(\mathcal S\)-definable,
let \(\mathcal M\colon B\to\mathbb S\) be
\(\mathcal S\)-definable and locally Lipschitz,
assume for all \(y\in\Omega\) that
\begin{equation}\label{eq:unified-metric}
 \mathcal M(y)
 =a(y)Q(y)\mathsf M(j(y))Q(y),
\end{equation}
and assume for all \(t\in\operatorname{int}(I)\) with \(z(t-T)\ge0\)
that \(|\theta(t)-p|>-v-1\).
Then \(\theta^{-1}(A)\cap\{t\in I:z(t-s)\ge0\}\) is a finite
union of convex sets.
\end{theorem}
\end{tcolorbox}

The proof of \cref{nri:unified} is given in \cref{sec:main-proofs} below.
The function \(\mathsf M\colon U\to\mathbb S\) specifies the ambient
metric for the \GF\ in \cref{eq:unified-flow}.
We note for all \(t\in I\) that \((\nabla F)(\theta(t))\) in
\cref{eq:unified-flow} is the standard (Euclidean) gradient of \(F\)
at \(\theta(t)\), that is, for all \(t\in I\),
\(w=(w_1,\dots,w_n)\in\R^n\) we have that
\(\langle(\nabla F)(\theta(t)),w\rangle
=\sum_{i=1}^n(\partial_i F)(\theta(t))w_i=F'(\theta(t))w\).

The choice \(z=1\) in \cref{nri:unified} corresponds to the right
end point of the interval \(I\) and the choice \(z=-1\) corresponds
to the left end point of the interval \(I\). In the case \(z=1\)
we conclude in \cref{nri:unified} that the set
\(\theta^{-1}(A)\cap[s,\infty)\) is a finite union of convex sets
and in the case \(z=-1\) we conclude that the set
\(\theta^{-1}(A)\cap(-\infty,s]\) is a finite union of convex sets.
In the proof of \cref{thm:finite-union} we apply \cref{nri:unified}
with \(z=1\) and we apply \cref{nri:unified} with \(z=-1\) to
conclude that
\(\theta^{-1}(A)=(\theta^{-1}(A)\cap[s,\infty))
\cup(\theta^{-1}(A)\cap(-\infty,s])\)
is a finite union of convex sets.

In the case \(v=1\), the assumption \(\liminf_{t\to b}|\iota(\theta(t))|=0\)
in \cref{nri:unified} means that \(p\) is an accumulation point of \(\theta\)
at the considered end point of \(I\). In the case \(v=-1\), the last
hypothesis of \cref{nri:unified} gives \(\theta(t)\ne p\) and hence
\(|\iota(\theta(t))|=|\theta(t)-p|^{-1}\) for interior times approaching \(b\).
Thus \(\liminf_{t\to b}|\iota(\theta(t))|=0\) is equivalent to
\(\limsup_{t\to b}|\theta(t)|=\infty\).
In \cref{eq:unified-metric} we assume that an appropriate transformation
of the metric can be locally extended to an \(\mathcal S\)-definable
and locally Lipschitz metric function \(\mathcal M\colon B\to\mathbb S\).
We also refer to \cref{nri:annular} in \cref{sec:main-proofs} below
for a weakening of this metric extension assumption.

\subsection{Related works and main contributions of this article}

Geometric and convergence properties of solutions of \GF\ \DEs\ have
been studied extensively in dynamical systems, real analytic and o-minimal
geometry, optimization, and machine learning.

Besides the convergence results for \GF\ trajectories using
Kurdyka--\L ojasiewicz-type inequalities \cite{Loj,Kurdyka}, there are
also many works (see, \eg,
\cite{Thom,Kuiper1991,Ichikawa92_MR1156895,Moussu1997_MR1437048,KMP,Survey})
that investigate the gradient conjecture (also referred to as Thom's
gradient conjecture), which asserts convergence of the normalized secants of a
nonconstant \GF\ trajectory converging to a point in the domain of a real
analytic potential. Kurdyka, Mostowski, \& Parusi\'nski
\cite[Theorem~7.1]{KMP} proved the stronger conclusion of finite spherical
length about the limit point.
For definable \(C^1\)-potentials, finite spherical length about any fixed
center over the entire time interval was established in \cite[Theorem~1.1]{DJK}.
See also \cite[Theorem~2.1(b,c)]{P05} on secant convergence in dimension
two and in polynomially bounded o-minimal structures, and
\cite[Theorem~5.1]{Grandjean} on finite spherical length at infinity for
semialgebraic \(C^2\)-potentials.

The non-oscillation
conjecture due to Moussu and Kurdyka \cite[Section~2]{KMP}
(see, \eg, \cite[Section~1]{Sanz},
\cite[Theorem~5.1, page 99]{FS01_MR1844525},
\cite[Theorem 2.1, item 5, pages 2519--2520]{Goldstein2009_MR2568063},
\cite[Conjecture (F), page 781]{Kurdyka},
\cite[Section~7.6, page~358]{Survey}, and
\cite[Theorem~1, page 1685]{GS13_MR3072668}), which is also referred to as
the strong gradient conjecture and the finiteness conjecture for the gradient,
consists of a stronger statement.
For a gradient trajectory \(\theta(t)\), \(t\ge0\), of a real analytic
potential \(F\colon U\to\R\) with \(\theta(t)\to p\in U\) as \(t\to\infty\),
it asserts that for every subanalytic set \(A\subseteq U\) the set
\(\theta^{-1}(A)\) has finitely many connected components. In particular,
\(\theta\) is eventually in \(A\) or outside \(A\).
Indeed, \(F\) and \(A\) are locally definable in \(\mathbb R_{\mathrm{an}}\),
so \cref{cor:locally-definable} applies at both ends, with limits
\(\theta(0)\) and \(p\), respectively.
Ding \cite{Ding2026} presents a proof of non-oscillation for analytic
potentials on finite-dimensional real analytic Riemannian manifolds.
The manuscript \cite[Theorem~1.1]{NonsmoothNonoscillation} establishes a non-oscillation
result for Clarke subgradient trajectories of locally Lipschitz potentials
that are definable in a polynomially bounded o-minimal structure.
In this work, see \cref{thm:finite-union} above, we establish the conclusion
of the strong gradient conjecture for potentials that are definable with
respect to an arbitrary o-minimal structure.
In \cref{nri:unified} above we also establish this statement for suitable ambient
metrics instead of the standard Euclidean metric.

\subsection{Structures and definability}\label{sec:intro-definability}

In this subsection we briefly recall in
\cref{definition:o-minimal-structure,definition:definable-set,definition:locally-definable-set} below
the concepts of an o-minimal structure, of a definable set (with respect
to some o-minimal structure), of a definable function (with respect
to some o-minimal structure), of a locally definable set (with respect
to some o-minimal structure), and of a locally definable function
(with respect to some o-minimal structure).
The specific presentation of
\cref{definition:o-minimal-structure,definition:definable-set,definition:locally-definable-set} is
essentially a slight modification of \cite[Definitions~1.5--1.9]{DJK}.
For further reading in o-minimal geometry we refer, \eg, to
\cite{Coste,vdD,JonesKirbyServi}.

\begin{tcolorbox}[theorembox]
\begin{definition}[O-minimal structures]\label[definition]{definition:o-minimal-structure}
We say that $ \mathcal{S} $ is an o-minimal structure if and only if
it holds that
$ \mathcal S = ( \mathcal S_n )_{ n \in \N } \colon \N \to ( \bigcup_{ n = 1 }^{ \infty } \Power{ \Power{ \R^n } } ) $
is a function from $ \N $ to $ ( \bigcup_{ n = 1 }^{ \infty } \Power{ \Power{ \R^n } } ) $
which satisfies that
\begin{enumerate}[label=(\roman*)]

\item it holds for every $ n \in \N $, every polynomial
$ p \colon \R^n \to \R $, and every
convex set $ I \subseteq \R $ that
$ p^{ - 1 }( I ) \in \mathcal{S}_n $,

\item it holds for all $ n \in \N $, $ A, B \in \mathcal{S}_n $ that
$ \{ A \cap B, A \cup B, A \backslash B \} \subseteq \mathcal{S}_n \subseteq \Power{ \R^n } $,

\item it holds for all $ n, m \in \N $, $ A \in \mathcal{S}_n $,
$ B \in \mathcal{S}_m $ that $ A \times B \in \mathcal{S}_{ n + m } $,

\item it holds for all $ n \in \N $, $ A \in \mathcal{S}_{ n + 1 } $ that
$ \bigcup_{ x = (x_1, \dots, x_{n+1}) \in A } \{ ( x_1, \dots, x_n ) \} \in \mathcal{S}_n $,
and

\item it holds for all $ A \in \mathcal S_1 $ that
$ A $ is a finite union of convex sets.
\end{enumerate}
\end{definition}
\end{tcolorbox}

\begin{tcolorbox}[theorembox]
\begin{definition}[Definable sets and functions]\label[definition]{definition:definable-set}\label[definition]{definition:definable-function}
Let $ \mathcal S $
be an o-minimal structure (cf. \cref{definition:o-minimal-structure}).
Then
\begin{enumerate}[label=(\roman*),ref=\roman*]
\item we say that $ A $ is an $ \mathcal{S} $-definable set
(we say that $ A $ is $\mathcal S$-definable) if and only if there exists $ n \in \N $
such that $ A \in \mathcal{S}_n $ and
\item we say that $ A $ is an $ \mathcal{S} $-definable function
(we say that $ A $ is $\mathcal S$-definable) if and only if
it holds that $ A $ is a function with the property\footnote{Note that for every $ X $, every $ Y $, and every $ A \colon X \to Y $ it holds that
$ \operatorname{Graph}(A) = \{ (x,y) \in X \times Y \colon y = A(x) \} $.}
that $ \operatorname{Graph}(A) $
is an $ \mathcal{S} $-definable set.
\end{enumerate}
\end{definition}
\end{tcolorbox}

\begin{tcolorbox}[theorembox,before skip=0pt]
\begin{definition}[Locally definable sets and functions]\label[definition]{definition:locally-definable-set}\label[definition]{definition:locally-definable-function}
Let \(\mathcal S\) be an o-minimal structure
(cf. \cref{definition:o-minimal-structure}). Then
\begin{enumerate}[label=(\roman*),ref=\roman*]
\item for every \(n\in\N\), every open \(U\subseteq\R^n\), and
every \(A\subseteq U\) we say that \(A\) is locally
\(\mathcal S\)-definable in \(U\) (we say that \(A\) is locally
\(\mathcal S\)-definable) if and only if for every \(q\in U\) there
exists \(\varepsilon\in(0,\infty)\) such that
\(\{x\in A\colon |x-q|<\varepsilon\}\) is an
\(\mathcal S\)-definable set and
\item we say that \(A\) is a locally \(\mathcal S\)-definable function
(we say that \(A\) is locally \(\mathcal S\)-definable) if and only if
there exist \(n,m\in\N\) and an open \(U\subseteq\R^n\) such that
\(A\colon U\to\R^m\) is a function from \(U\) to \(\R^m\)
which satisfies for all \(q\in U\) that there exists
\(\varepsilon\in(0,\infty)\) such that
\(A|_{\{x\in U\colon |x-q|<\varepsilon\}}\) is an
\(\mathcal S\)-definable function.
\end{enumerate}
\end{definition}
\end{tcolorbox}

\section{Induction on intervals of the physical trajectory}\label{pre:induction}
\begingroup
\theoremstyle{plain}
\newtheorem{setting}[theorem]{Setting}
\crefformat{setting}{#2Setting~#1#3}
\renewcommand{\creflastconjunction}{, and\nobreakspace}
\ExplSyntaxOn
\seq_new:N \g_cflist_loaded
\seq_new:N \g_cflist_pending

\NewDocumentCommand{\cfadd} { m } {
  \seq_if_in:NnF \g_cflist_loaded { #1 } {
    \seq_if_in:NnF \g_cflist_pending { #1 } {
      \seq_gput_right:Nn \g_cflist_pending { #1 }
    }
  }
}

\NewDocumentCommand{\cfconsiderloaded} { m } {
  \seq_gput_right:Nn \g_cflist_loaded {#1}
}

\NewDocumentCommand{\cfremove} { m } {
  \seq_gremove_all:Nn \g_cflist_pending { #1 }
}

\NewDocumentCommand{\cfload} { o } {
  \seq_if_empty:NTF \g_cflist_pending {
    \IfNoValueT{#1}{\ifhmode\unskip\fi}
  } {
    (cf.\ \cref{\seq_use:Nn \g_cflist_pending {,}})\IfValueT{#1}{#1}
    \seq_gconcat:NNN \g_cflist_loaded \g_cflist_loaded \g_cflist_pending
    \seq_gclear:N \g_cflist_pending
  }
}

\NewDocumentCommand{\cfclear} {} {
  \seq_gclear:N \g_cflist_loaded
  \seq_gclear:N \g_cflist_pending
}

\NewDocumentCommand{\cfout} { o } {
  \seq_if_empty:NTF \g_cflist_pending {\IfNoValueT{#1}{\ifhmode\unskip\fi}} {
    (cf.\ \cref{\seq_use:Nn \g_cflist_pending {,}})\IfValueT{#1}{#1}
    \seq_gclear:N \g_cflist_pending
  }
}

\NewDocumentCommand{\ifnocf} { m } {
  \seq_if_empty:NT \g_cflist_pending { #1 }
}

\ExplSyntaxOff
\DeclarePairedDelimiter{\blockabs}{\lvert}{\rvert}
\DeclarePairedDelimiter{\blockparen}{(}{)}
\DeclarePairedDelimiter{\blockset}{\lbrace}{\rbrace}
\DeclarePairedDelimiter{\blockbracket}{[}{]}
\DeclarePairedDelimiter{\blocknorm}{\lVert}{\rVert}
\newcommand{\abs}{\cfadd{def:euclidean}\blockabs}
\newcommand{\norm}{\cfadd{def:euclidean}\blocknorm}
\newcommand{\dist}{\cfadd{def:euclidean}\operatorname{dist}}
\newcommand{\weightchi}{\cfadd{def:weight}\chi}
\newcommand{\unitmap}{\cfadd{def:normalize}\nu}
\newcommand{\weightmap}{\cfadd{def:weight}\Psi}
\newcommand{\chains}{\cfadd{def:blocks}\mathcal C}
\newcommand{\filterto}[1]{\cfadd{def:late}\xrightarrow{#1}}
\newcommand{\dott}{\ifnocf.}
\NewDocumentEnvironment{athm}{m m o}{%
  \cfclear\cfconsiderloaded{#2}\gdef\blockresult{#2}%
  \IfValueTF{#3}{\begin{#1}[#3]}{\begin{#1}}\label[#1]{#2}%
}{\end{#1}}
\NewDocumentEnvironment{aproof}{}{%
  \begin{proof}[Proof of \cref{\blockresult}]%
}{The proof of \cref{\blockresult} is thus complete.\end{proof}}
\ExplSyntaxOn
\NewDocumentCommand{\llabel}{m}{
  \regex_match:nnTF {\A it(?:em)?:} {#1}
    {\label{\blockresult.#1}}
    {\label{#1}}
}
\seq_new:N \l_block_premises_seq
\tl_new:N \l_block_consequence_tl
\int_new:N \l_block_step_int
\bool_new:N \l_block_display_end_bool
\NewDocumentCommand{\argument}{m +m}{
  \seq_set_split:Nnn \l_block_premises_seq {;} {#1}
  \seq_remove_all:Nn \l_block_premises_seq {}
  \tl_set:Nn \l_block_consequence_tl {#2}
  \tl_trim_spaces:N \l_block_consequence_tl
  \int_incr:N \l_block_step_int
  \group_begin:
  \int_case:nnF {\int_mod:nn {\l_block_step_int} {4}} {
    {0}{By~\seq_use:Nnnn \l_block_premises_seq {~and~} {,~} {,~and~}
        \space we~obtain~}
    {1}{It~follows~from~\seq_use:Nnnn \l_block_premises_seq
        {~and~} {,~} {,~and~}~}
    {2}{From~\seq_use:Nnnn \l_block_premises_seq
        {~and~} {,~} {,~and~}~we~deduce~}
  }{
    \int_compare:nNnTF {\seq_count:N \l_block_premises_seq} = {1}
      {It~follows~from~\seq_use:Nn \l_block_premises_seq {}~}
      {Combining~\seq_use:Nnnn \l_block_premises_seq
        {~and~} {,~} {,~and~}~shows~}
  }
  \tl_use:N \l_block_consequence_tl
  \bool_set_false:N \l_block_display_end_bool
  \seq_if_empty:NTF \g_cflist_pending
    {
      \exp_args:NnV \regex_match:nnT { \c{end} \{ equation \} \Z }
        \l_block_consequence_tl
        { \bool_set_true:N \l_block_display_end_bool }
    }
    {\ifhmode\space\fi\cfload[.]}
  \bool_if:NTF \l_block_display_end_bool
    { \group_end: \ignorespaces }
    { \group_end: }
}
\ExplSyntaxOff

\subsection{The inductive assertion}

\begin{athm}{definition}{def:point}
Let $\mathcal S$ be an o-minimal structure and let $\R^0=\blockset{0}$\cfadd{definition:o-minimal-structure} \cfload.
Then
\cfadd{definition:definable-function}%
\begin{enumerate}[label=(\roman*),ref=\roman*]
\item\llabel{it:point-sets}
for every $A\subseteq\R^0$ we say that $A$ is $\mathcal S$-definable
if and only if $A\in\blockset{\emptyset,\R^0}$
and
\item\llabel{it:point-functions}
for every $m,k\in\N\cup\blockset{0}$, every $E\subseteq\R^m$, and every
$f\colon E\to\R^k$ with $mk=0$ we say that $f$ is $\mathcal S$-definable
if and only if $\operatorname{Graph}(f)$ is $\mathcal S$-definable in $\R^{m+k}$.
\end{enumerate}
\cfout
\end{athm}

\begin{athm}{definition}{def:dimension}
\leavevmode
\cfadd{def:point}%
\begin{enumerate}[label=(\roman*),ref=\roman*]
\item\llabel{it:empty-dimension}
We denote by $\dim\emptyset$ the extended real number given by $\dim\emptyset=-\infty$,
\item\llabel{it:point-dimension}
we denote by $\dim\R^0$ the integer given by $\dim\R^0=0$,
and
\item\llabel{it:point-determinant}
for every $A\in\R^{0\times0}$ we denote by $\det A$ the real number
given by $\det A=1$.
\end{enumerate}
\cfout
\end{athm}

\begin{athm}{definition}{def:euclidean}
\leavevmode
\cfadd{def:point}%
\begin{enumerate}[label=(\roman*),ref=\roman*]
\item\llabel{it:vector-norm}
For every $m\in\N\cup\blockset{0}$, $v\in\R^m$ we denote by $\abs{v}$ the real number
given by $\abs{v}=(\sum_{i=1}^m(v_i)^2)^{1/2}$,
\item\llabel{it:operator-norm}
for every $j\in\N$, $m,k\in\N\cup\blockset{0}$ and every $j$-linear
$T\colon(\R^m)^j\to\R^k$ we denote by $\norm T$ the real number given by
$\norm{T}=\sup_{v\in\blockset{w\in(\R^m)^j\colon
\max_{i\in\N\cap[1,j]}\abs{w_i}\le1}}\abs{T(v)}$,
\item\llabel{it:matrix-norm}
for every $a,b\in\N\cup\blockset{0}$ and every $B\in\R^{a\times b}$
we denote by $\norm{B}$ the real number given by
$\norm{B}=\sup_{w\in\blockset{v\in\R^b\colon\abs{v}\le1}}\abs{Bw}$,
\item\llabel{it:matrix-derivative-norm}
for every $m,a,b\in\N\cup\blockset{0}$ and every linear $T\colon\R^m\to\R^{a\times b}$
we denote by $\norm T$ the real number given by
$\norm{T}=\sup_{v\in\blockset{w\in\R^m\colon\abs{w}\le1}}\norm{T(v)}$,
\item\llabel{it:euclidean-distance}
for every $m\in\N\cup\blockset{0}$, $u\in\R^m$ and every nonempty $E\subseteq\R^m$
we denote by $\dist(u,E)$ the real number given by $\dist(u,E)=\inf_{v\in E}\abs{u-v}$,
and
\item\llabel{it:matrix-symmetry}
for every $m\in\N\cup\blockset{0}$, $A\in\R^{m\times m}$ we say that $A$ is symmetric
if and only if $A=A^{\mathsf T}$.
\end{enumerate}
\cfout
\end{athm}

\begin{athm}{definition}{def:annular}
Let $d\in\N$, $L,\epsilon\in(0,\infty)$, $\beta\in(0,1]$, let $U\subseteq\R^d$
be open, let $p\in U$, and let
$\mathsf M\colon U\to\R^{d\times d}$ be a function \cfload.
Then we say that $\mathsf M$ has the annular bound at $p$ with
parameters $\blockparen{L,\epsilon,\beta}$ if and only if it holds for all $z,w\in U$
with $\abs{z-p}\in(0,\epsilon)$ and $2\abs{z-w}\le\abs{z-p}$ that
\begin{equation}\llabel{nri:annularbound}
 \norm{\mathsf M(z)-\mathsf M(w)}
 \le L\abs{z-p}^{\beta-1}\abs{z-w}\ifnocf.
\end{equation}
\cfout[.]
\end{athm}

\begin{athm}{lemma}{lem:at-origin}
Let $d\in\N$, $p\in\R^d$, $L\in(0,\infty)$, $\epsilon,\alpha\in(0,1]$,
let $U=\blockset{z\in\R^d\colon\abs{z-p}<\epsilon}$,
and let $\mathsf M\in C(U,\R^{d\times d})$ have the annular bound at $p$
with parameters $\blockparen{L,\epsilon,\alpha}$\cfadd{def:annular} \cfload.
Then for all $\beta\in\mathbb Q\cap(0,\alpha]$ the following statements hold:
\cfadd{def:annular}%
\begin{enumerate}[label=(\roman*),ref=\roman*]
\item\llabel{it:annular-smaller}
It holds that $\mathsf M$ has the annular bound at $p$ with parameters $\blockparen{L,\epsilon,\beta}$.
\item\llabel{it:annular-decay}
It holds for all $z\in U$ that
$\norm{\mathsf M(z)-\mathsf M(p)}\le (2(1-2^{-\beta}))^{-1}L\abs{z-p}^{\beta}$.
\end{enumerate}
\cfout
\end{athm}
\begin{aproof}
\argument{the assumption that $\mathsf M$ has the annular bound
at $p$ with parameters $\blockparen{L,\epsilon,\alpha}$;
the assumption that $\epsilon\le1$;
the fact that for all $\beta\in\mathbb Q\cap(0,\alpha]$, $s\in(0,1)$ it holds
that $s^{\alpha-1}\le s^{\beta-1}$}{
that for all $\beta\in\mathbb Q\cap(0,\alpha]$ it holds that $\mathsf M$ has the
annular bound at $p$ with parameters $\blockparen{L,\epsilon,\beta}$\dott}
In the following let $\beta\in\mathbb Q\cap(0,\alpha]$, $z\in U$
and for every $i\in\N\cup\blockset{0}$ let $y_i=p+2^{-i}(z-p)$ \cfload.
\argument{the fact that $y_0=z$;
the fact that for all $i\in\N\cup\blockset{0}$ it holds that
$y_i\in U$, $2\abs{y_{i+1}-y_i}=\abs{y_i-p}$, and
$\abs{y_i-p}=2^{-i}\abs{z-p}<\epsilon$;
the fact that $\mathsf M$ has the annular bound at $p$ with
parameters $\blockparen{L,\epsilon,\beta}$;
the fact that $(z=p)\implies(\forall\,i\in\N\cup\blockset{0}\colon y_i=p)$;
the triangle inequality}{
that for all $j\in\N$ it holds that
\begin{equation}\llabel{eq:dyadic-metric}
 \norm{\mathsf M(z)-\mathsf M(y_j)}
 \le \sum_{i=0}^{j-1}\norm{\mathsf M(y_i)-\mathsf M(y_{i+1})}
 \le 2^{-1}L\abs{z-p}^{\beta}\sum_{i=0}^{j-1}2^{-i\beta}\dott
\end{equation}}
\argument{\cref{eq:dyadic-metric}; the geometric series formula;
the fact that $2^{-\beta}\in(0,1)$;
the assumption that $\mathsf M$ is continuous at $p$;
the fact that $\limsup_{j\to\infty}\abs{y_j-p}=0$}{
that for all $\beta\in\mathbb Q\cap(0,\alpha]$, $z\in U$ it holds that
$\norm{\mathsf M(z)-\mathsf M(p)}\le (2(1-2^{-\beta}))^{-1}L\abs{z-p}^{\beta}$\dott}
\end{aproof}

\begin{athm}{setting}{set:local}
Let $\mathcal S$ be an o-minimal structure,
let $d\in\N$, $L\in(0,\infty)$, $\epsilon\in(0,1]$,
$\beta\in\mathbb Q\cap(0,1]$, let $\mathbb B=\blockset{z\in\R^d\colon\abs{z}<\epsilon}$,
let $\mathsf M\in C(\mathbb B,\R^{d\times d})$ be definable,
assume for all $z\in \mathbb B$ that $\mathsf M(z)$ is symmetric and positive definite,
assume that $\mathsf M$ has the annular bound at $0$ with parameters
$\blockparen{L,\epsilon,\beta}$,
let $\Omega\subseteq \mathbb B$ be open and definable,
let $F_{\rm phys}\in C^1(\Omega,\R)$ be bounded and definable,
let $X\colon\Omega\to\R^d$ satisfy for all $z\in\Omega$ that
$X(z)=-(\mathsf M(z))^{-1}\nabla F_{\rm phys}(z)$,
let $J\subseteq\R$ be a nonempty open interval, and let $x\in C^1(J,\Omega)$
satisfy
\begin{equation}\llabel{eq:block-flow}
 x'=X\circ x\qquad\text{and}\qquad \limsup_{t\to\sup J}\abs{x(t)}=0\cfadd{definition:o-minimal-structure}\cfadd{definition:definable-function}%
\cfadd{def:annular}\cfadd{def:euclidean}\ifnocf.
\end{equation}
\cfload[.]
\end{athm}

\begin{athm}{definition}{def:native}
Let $\mathcal S$ be an o-minimal structure\cfadd{definition:o-minimal-structure} \cfload.
Then
\cfadd{def:point}\cfadd{definition:definable-function}%
\begin{enumerate}[label=(\roman*),ref=\roman*]
\item\llabel{it:native}
for every $m\in\N\cup\blockset{0}$ and every $V\subseteq\R^m$
we say that $V$ is native if and only if $V$ is $\mathcal S$-definable,
\item\llabel{it:native-map}
for every $m,q\in\N\cup\blockset{0}$, every $V\subseteq\R^m$, and every
$f\colon V\to\R^q$ we say that $f$ is native if and only if
$\operatorname{Graph}(f)$ is native,
\item\llabel{it:observation}
for every $m\in\N\cup\blockset{0}$, $q\in\N$, every native $V\subseteq\R^m$,
and every $f\colon V\to\R^q$ we say that $f$ is a native observation
on $V$ if and only if $f$ is native,
and
\item\llabel{it:predicate}
for every $m\in\N\cup\blockset{0}$, every native $V\subseteq\R^m$, and every
$f\colon V\to\blockset{0,1}$ we say that $f$ is a native predicate on $V$
if and only if there exists a native $E\subseteq V$ such that $f=\mathbf 1_E$.
\end{enumerate}
\cfout
\end{athm}

\begin{athm}{definition}{def:admissible}
Let $d,q\in\N$, let $\Omega\subseteq\R^d$, let $V\subseteq\R^q$,
and let $\Phi\colon V\to\R^d$ be a function.
Then
\begin{enumerate}[label=(\roman*),ref=\roman*]
\item\llabel{it:admissible}
for every $u\in V$ we say that $u$ is admissible if and only if $\Phi(u)\in\Omega$
and
\item\llabel{it:full-level}
for every $a\in\R$, every $F\colon\Omega\to\R$, and every $H\subseteq V$
we say that $H$ is the full level of $F$ at $a$ in the chart $\Phi$
if and only if $H=\Phi^{-1}(F^{-1}(\blockset{a}))$.
\end{enumerate}
\cfout
\end{athm}

\begin{athm}{definition}{def:semialgebraic}
Let $m,n\in\N$, let $E\subseteq\R^m$, and let $f\colon E\to\R^n$ be a function.
Then we say that $f$ is semialgebraic if and only if there exist
$r\in\N$, $S\subseteq\blockset{-1,0,1}^r$, and
$\blockparen{p_i}_{i=1}^r\in(\R[X_1,X_2,\ldots,X_{m+n}])^r$ such that
$\operatorname{Graph}(f)=\blockset{z\in\R^{m+n}\colon
\blockparen{\operatorname{sgn}(p_i(z))}_{i=1}^r\in S}$.
\end{athm}

\begin{athm}{definition}{def:weight}
Let $q\in\N$, $\beta\in\mathbb Q\cap(0,1]$, and let
$V=\R^q\backslash\blockset{0}$ \cfload.
Then
\cfadd{def:euclidean}%
\begin{enumerate}[label=(\roman*),ref=\roman*]
\item\llabel{it:chi}
we denote by $\weightchi\colon V\to(0,\infty)$ the function which satisfies
for all $Y\in V$ that $\weightchi(Y)=\abs{Y}^{\beta-1}$
and
\item\llabel{it:psi}
we denote by $\weightmap\colon V\to\R^q$ the function which satisfies
for all $Y\in V$ that $\weightmap(Y)=\abs{Y}^{\beta-1}Y$.
\end{enumerate}
\cfout
\end{athm}

\begin{athm}{lemma}{lem:weight}
Let $q\in\N$, $\beta\in\mathbb Q\cap(0,1]$, let $V=\R^q\backslash\blockset{0}$,
and let $\weightchi\colon V\to(0,\infty)$ and $\weightmap\colon V\to\R^q$ satisfy
for all $Y\in V$ that $\weightchi(Y)=\abs{Y}^{\beta-1}$ and $\weightmap(Y)=\weightchi(Y)Y$ \cfload.
Then
\begin{enumerate}[label=(\roman*),ref=\roman*]
\item\llabel{it:weight-size}
it holds that $\weightmap$ is semialgebraic\cfadd{def:semialgebraic},
\item\llabel{it:weight-regularity}
it holds that $\weightmap\in C^1(V,\R^q)$,
\item\llabel{it:weight-norm}
it holds for all $Y\in V$ that $\abs{\weightmap(Y)}=\abs{Y}^\beta$,
and
\item\llabel{it:weight-speed}
it holds for all $Y\in V$, $v\in\R^q$ that
$\beta\weightchi(Y)\abs{v}\le\abs{D\weightmap(Y)v}\le\weightchi(Y)\abs{v}$.
\end{enumerate}
\cfout
\end{athm}
\begin{aproof}
Throughout this proof let $r\in\N\cup\blockset{0}$, $s\in\N$ satisfy $1-\beta=2r/s$ \cfload.
\argument{the fact that $1-\beta=2r/s$;
the assumption that for all $Y\in V$ it holds that $\weightchi(Y)=\abs{Y}^{\beta-1}$}{
that
\begin{equation}\llabel{eq:weight-polynomial}
 \operatorname{Graph}(\weightchi)=
 \blockset{\blockparen{Y,a}\in V\times(0,\infty)\colon a^s(Y^{\mathsf T}Y)^r=1}\dott
\end{equation}}
\argument{\cref{eq:weight-polynomial};
the assumption that for all $Y\in V$ it holds that $\weightmap(Y)=\weightchi(Y)Y$}{
that
\begin{equation}\llabel{eq:weight-projection}
 \operatorname{Graph}(\weightmap)
 =\blockset{\blockparen{Y,Z}\in V\times\R^q\colon
 \exists\,a\in(0,\infty)\colon (a^s(Y^{\mathsf T}Y)^r=1)\land(Z=aY)}\dott
\end{equation}}
\argument{\cref{eq:weight-projection}; the Tarski--Seidenberg theorem;
the fact that for all $Y\in\R^q$ it holds that $(Y\in V)\Leftrightarrow(Y^{\mathsf T}Y>0)$}{
that $\weightmap$ is semialgebraic\cfadd{def:semialgebraic}\dott}
\argument{the assumption that for all $Y\in V$ it holds that
$\weightchi(Y)=\abs{Y}^{\beta-1}$ and $\weightmap(Y)=\weightchi(Y)Y$;
the fact that for all $a\in(0,\infty)$, $Y\in\R^q$ it holds that $\abs{aY}=a\abs{Y}$}{
that for all $Y\in V$ it holds that $\abs{\weightmap(Y)}=\abs{Y}^\beta$\dott}
In the following let $Y\in V$, $v\in\R^q$, let $e=\abs{Y}^{-1}Y$,
and let $u=v-(e^{\mathsf T}v)e$ \cfload.
\argument{the assumption that for all $Y\in V$ it holds that
$\weightchi(Y)=\abs{Y}^{\beta-1}$ and $\weightmap(Y)=\weightchi(Y)Y$;
the fact that $e=\abs{Y}^{-1}Y$ and $u=v-(e^{\mathsf T}v)e$;
the product rule; the chain rule}{
that $\weightmap\in C^1(V,\R^q)$ and
$D\weightmap(Y)v=\weightchi(Y)(u+\beta(e^{\mathsf T}v)e)$\dott}
\argument{the fact that $D\weightmap(Y)v=\weightchi(Y)(u+\beta(e^{\mathsf T}v)e)$;
the fact that $e^{\mathsf T}e=1$; the fact that $e^{\mathsf T}u=0$;
the fact that $v=u+(e^{\mathsf T}v)e$; the Pythagorean theorem;
the assumption that $\beta\in(0,1]$}{
that
\begin{equation}\llabel{eq:weight-squares}
 \beta^2(\weightchi(Y))^2\abs{v}^2\le\abs{D\weightmap(Y)v}^2
 =(\weightchi(Y))^2(\abs{u}^2+\beta^2(e^{\mathsf T}v)^2)
 \le(\weightchi(Y))^2\abs{v}^2\dott
\end{equation}}
\argument{\cref{eq:weight-squares}; the fact that $\beta\weightchi(Y)>0$;
the fact that for all $a,b\in[0,\infty)$ with $a\le b$ it holds that $\sqrt a\le\sqrt b$}{
that for all $Y\in V$, $v\in\R^q$ it holds that
$\beta\weightchi(Y)\abs v\le\abs{D\weightmap(Y)v}\le\weightchi(Y)\abs v$\dott}
\end{aproof}

\begin{athm}{definition}{def:blocks}
Let $J\subseteq\R$ be a nonempty interval \cfload.
Then
\begin{enumerate}[label=(\roman*),ref=\roman*]
\item\llabel{it:block}
for every $I\subseteq J$ we say that $I$ is a block if and only if
there exist $s,t\in J$ with $s\le t$ such that $I=[s,t]$,
\item\llabel{it:chain-family}
for every $d,r\in\N$, every $x\colon J\to\R^d$, and every $A\subseteq\R^d$
we denote by $\chains_r(x,A,\cdot)\colon\Power{J}\to\Power{J^r}$
the function which satisfies for all $D\in\Power{J}$ that
\begin{equation}\llabel{eq:chain-family}
 \chains_r(x,A,D)=\blockset[\big]{\blockparen{t_i}_{i=1}^r\in D^r\colon
 \forall\,i\in\N\cap[1,r)\colon
 (t_i<t_{i+1})\land(\mathbf 1_A(x(t_i))\ne\mathbf 1_A(x(t_{i+1})))},
\end{equation}
and
\item\llabel{it:chain}
for every $d,r\in\N$, every $x\colon J\to\R^d$, every $A\subseteq\R^d$,
every block $I\subseteq J$, and every $\blockparen{t_i}_{i=1}^r\in I^r$
we say that $\blockparen{t_i}_{i=1}^r$ is an $A$-chain of $x$ in $I$ of length $r$
if and only if $\blockparen{t_i}_{i=1}^r\in\chains_r(x,A,I)$.
\end{enumerate}
\cfout
\end{athm}

\begin{athm}{definition}{def:partition}
Let $d\in\N$.
Then
\begin{enumerate}[label=(\roman*),ref=\roman*]
\item\llabel{it:partition-of}
for every $E\subseteq\R^d$ and every $\mathcal P\subseteq\Power{E}$
we say that $\mathcal P$ is a partition of $E$ if and only if
$\emptyset\notin\mathcal P$ and $\forall\,x\in E\colon
\#\blockset{K\in\mathcal P\colon x\in K}=1$ and
\item\llabel{it:partition-family}
we denote by $\operatorname{Part}\colon\Power{\R^d}\to\Power{\Power{\Power{\R^d}}}$
the function which satisfies for all $E\in\Power{\R^d}$ that
\begin{equation}\llabel{eq:part-family}
 \operatorname{Part}(E)=\blockset{\mathcal P\subseteq\Power{E}\colon
 \mathcal P\text{ is a partition of }E}.
\end{equation}
\end{enumerate}
\cfout
\end{athm}

\begin{athm}{lemma}{lem:pieces}
Let $d,M\in\N$, let $J\subseteq\R$ be a nonempty interval, let $x\colon J\to\R^d$ be a function,
let $A\subseteq\R^d$, and let $I\subseteq J$ be a block\cfadd{def:blocks} \cfload.
Then the following statements are equivalent:
\begin{enumerate}[label=(\roman*),ref=\roman*]
\item\llabel{it:chain-max}
It holds that $\chains_{M+1}(x,A,I)=\emptyset$.
\item\llabel{it:chain-pieces}
There exists $\mathcal P\in\operatorname{Part}(I)$\cfadd{def:partition} with
$\#\mathcal P\le M$ such that for all $E\in\mathcal P$ it holds that
$E$ is convex and that $\#((\mathbf 1_A\circ x)(E))=1$.
\end{enumerate}
\cfout
\end{athm}
\begin{aproof}
Throughout this proof let $f=\mathbf 1_A\circ x$ and let
$L\colon I\to\Power{\N\cap[1,M+1]}$ satisfy for all $t\in I$ that
\begin{equation}\llabel{eq:end-lengths}
 L(t)=\blockset{r\in\blockset{1,2,\ldots,M+1}\colon
 \exists\,\blockparen{t_i}_{i=1}^r\in\chains_r(x,A,I)\colon t_r=t}\ifnocf.
\end{equation}
\cfload[.]
\argument{the fact that for all $r\in\N$,
$\blockparen{t_i}_{i=1}^r\in\chains_r(x,A,I)$, $i,j\in\N\cap[1,r]$ and all convex $E\subseteq I$
with $i<j$ and $t_i,t_j\in E$ it holds that
$t_{i+1}\in[t_i,t_j]\subseteq E$ and $f(t_i)\ne f(t_{i+1})$;
the pigeonhole principle}{
that for all $\mathcal P\in\operatorname{Part}(I)$\cfadd{def:partition} with $\#\mathcal P\le M$
and with the property that for all $E\in\mathcal P$ it holds that $E$ is convex and that $\#f(E)=1$
we have that $\chains_{M+1}(x,A,I)=\emptyset$\dott}
\argument{\cref{eq:end-lengths}; the fact that for all $t\in I$ it holds that
$(t)\in\chains_1(x,A,I)$}{
that for all $t\in I$ it holds that $1\in L(t)$ and
$(M+1\in L(t))\implies(\chains_{M+1}(x,A,I)\ne\emptyset)$\dott}
In the following let $a\colon I\to\N\cap[1,M+1]$ satisfy for all $t\in I$
that $a(t)=\max L(t)$.
\argument{\cref{eq:end-lengths};
the fact that for all $r\in\N$, $\blockparen{t_i}_{i=1}^r\in\chains_r(x,A,I)$, $t\in I$
with $t_r<t$ and $f(t_r)=f(t)$ it holds that
$\blockparen{\blockparen{t_i}_{i=1}^{r-1},t}\in\chains_r(x,A,I)$;
the fact that for all $r\in\N$, $\blockparen{t_i}_{i=1}^r\in\chains_r(x,A,I)$, $t\in I$
with $t_r<t$ and $f(t_r)\ne f(t)$ it holds that
$\blockparen{\blockparen{t_i}_{i=1}^r,t}\in\chains_{r+1}(x,A,I)$;
the fact that for all $\blockparen{t_i}_{i=1}^{M+2}\in\chains_{M+2}(x,A,I)$ it holds that
$\blockparen{t_i}_{i=2}^{M+2}\in\chains_{M+1}(x,A,I)$;
the fact that for all $s\in I$ it holds that $a(s)\in L(s)$}{
that for all $s,t\in I$ with $s<t$ it holds that
\begin{equation}\llabel{eq:piece-count}
 a(t)\ge\min\blockset{M+1,a(s)+\abs{f(t)-f(s)}}\dott
\end{equation}}
In the following let
$\mathcal P=\blockset{E\in\Power{I}\colon\exists\,i\in a(I)\colon E=a^{-1}(\blockset{i})}$
and let $\mathcal K=\blockset{E\in\Power{I}\colon E\text{ is convex}}$ \cfload.
\argument{\cref{eq:piece-count}; the fact that $a(I)\subseteq\blockset{1,2,\ldots,M+1}$;
the fact that $\mathcal P=\blockset{E\in\Power{I}\colon\exists\,i\in a(I)\colon E=a^{-1}(\blockset{i})}$}{
that $\mathcal P$ is a partition of $I$\cfadd{def:partition},
that for all $E\in\mathcal P$ it holds that $E$ is convex, and that
for all $s,t\in I$ with $a(s)=a(t)\le M$ it holds that $f(s)=f(t)$\dott}
\argument{\cref{eq:end-lengths}; the fact that $\#\mathcal P=\#a(I)$;
the fact that for all $t\in I$ it holds that $a(t)\in L(t)$;
the fact that $a(I)\subseteq\blockset{1,2,\ldots,M+1}$;
the fact that $\mathcal P$ is a partition of $I$;
the fact that for all $E\in\mathcal P$ it holds that $E$ is convex;
the fact that for all $s,t\in I$ with $a(s)=a(t)\le M$ it holds that $f(s)=f(t)$}{
that $(\chains_{M+1}(x,A,I)=\emptyset)\implies
(\exists\,\mathcal Q\in\operatorname{Part}(I)\colon
(\#\mathcal Q\le M)\land(\mathcal Q\subseteq\mathcal K)\land
(\forall\,E\in\mathcal Q\colon \#f(E)=1))$\dott}
\end{aproof}

\begin{athm}{definition}{def:quotient}
Let $q\in\N\cup\blockset{0}$, let $D\subseteq\R$, and let $f\colon D\to\R^q$ be a function%
\cfadd{def:point} \cfload.
Then
\begin{enumerate}[label=(\roman*),ref=\roman*]
\item\llabel{it:path-norm}
we denote by $\abs f\colon D\to[0,\infty)$ the function which satisfies
for all $t\in D$ that $(\abs f)(t)=\abs{f(t)}$
and
\item\llabel{it:path-quotient}
for every $g\colon D\to\R$ we denote by
$f/g\colon D\backslash g^{-1}(\blockset{0})\to\R^q$ the function which satisfies
for all $t\in D\backslash g^{-1}(\blockset{0})$ that $(f/g)(t)=(g(t))^{-1}f(t)$.
\end{enumerate}
\cfout
\end{athm}

\begin{athm}{definition}{def:filter}
Let $J\subseteq\R$ be a nonempty open interval and let
$\mathcal F\subseteq\Power{J}$ \cfload.
Then we say that $\mathcal F$ is a time filter on $J$ if and only if it holds that
\begin{enumerate}[label=(\roman*),ref=\roman*]
\item\llabel{it:proper}
it holds that $\emptyset\notin\mathcal F$,
\item\llabel{it:tails}
it holds for all $s\in J$ that $\blockset{t\in J\colon t>s}\in\mathcal F$,
\item\llabel{it:intersection}
it holds for all $D,E\in\mathcal F$ that $D\cap E\in\mathcal F$,
and
\item\llabel{it:upward}
it holds for all $D\in\mathcal F$, $E\in\Power{J}$ with
$D\subseteq E$ that $E\in\mathcal F$.
\end{enumerate}
\cfout
\end{athm}

\begin{athm}{definition}{def:late}
Let $J\subseteq\R$ be a nonempty open interval and let $\mathcal F\subseteq\Power{J}$
be a time filter on $J$\cfadd{def:filter} \cfload.
Then
\cfadd{def:blocks}\cfadd{def:point}%
\begin{enumerate}[label=(\roman*),ref=\roman*]
\item\llabel{it:late}
for every $E\subseteq J$ we say that $E$ is late on $\mathcal F$
if and only if $E\in\mathcal F$,
\item\llabel{it:recurrent}
for every $E\subseteq J$ we say that $E$ is recurrent on $\mathcal F$
if and only if $J\backslash E\notin\mathcal F$,
\item\llabel{it:late-blocks}
for every $\mathcal P\subseteq\Power{J}$ we say that
$\mathcal P$ is a late block property on $\mathcal F$ if and only if there exists
$D\in\mathcal F$ such that for every block $I\subseteq D$ it holds that
$I\in\mathcal P$,
\item\llabel{it:limit}
for every $q\in\N\cup\blockset{0}$, $D\in\mathcal F$, $v\in\R^q$ and every
$f\colon D\to\R^q$ we say that $f\xrightarrow{\mathcal F}v$ if and only if
it holds for all $\varepsilon\in(0,\infty)$ that
$\blockset{t\in D\colon\abs{f(t)-v}<\varepsilon}\in\mathcal F$,
\item\llabel{it:limit-arrow}
for every $q\in\N\cup\blockset{0}$, $D\in\mathcal F$, $v\in\R^q$ and every
$f\colon D\to\R^q$ we say that $f$ has limit $v$ on $\mathcal F$
if and only if $f\xrightarrow{\mathcal F}v$,
and
\item\llabel{it:small}
for every $D\in\mathcal F$, every $f\colon D\to\R$, and every $g\colon D\to\R$ with
$g^{-1}((0,\infty))\in\mathcal F$ we say that $f=o_{\mathcal F}(g)$
if and only if it holds for all $\varepsilon\in(0,\infty)$ that
$\blockset{t\in D\colon\abs{f(t)}<\varepsilon g(t)}\in\mathcal F$.
\end{enumerate}
\cfout
\end{athm}

\begin{athm}{definition}{def:unbounded}
Let $d\in\N$, let $J\subseteq\R$ be a nonempty open interval, let
$x\colon J\to\R^d$ be a function, let $A\subseteq\R^d$, and let $\mathcal F\subseteq\Power{J}$
be a time filter on $J$\cfadd{def:filter} \cfload.
Then we say that $\mathcal F$ is a time filter on $J$ with unbounded alternation for $A$
along $x$ if and only if for all $D\in\mathcal F$, $r\in\N$ there exist
a block $I\subseteq D$ and $\blockparen{t_i}_{i=1}^r\in I^r$ such that
$\blockparen{t_i}_{i=1}^r\in\chains_r(x,A,I)$%
\cfadd{def:blocks}\cfadd{def:filter} \cfout.
\end{athm}

\begin{athm}{definition}{def:wall}
Let $\mathcal S$ be an o-minimal structure, let $m\in\N\cup\blockset{0}$,
and let $D\subseteq\R^m$\cfadd{def:point}\cfadd{def:dimension}%
\cfadd{definition:o-minimal-structure} \cfload.
Then we say that $D$ is a wall in $\R^m$ if and only if it holds that
$D$ is nonempty, closed, and definable and that $\dim D<m$%
\cfadd{definition:definable-function} \cfout.
\end{athm}

\begin{athm}{definition}{def:base}
Let $\mathcal S$ be an o-minimal structure, let $m\in\N\cup\blockset{0}$,
let $J\subseteq\R$ be a nonempty open interval, let $\mathcal F\subseteq\Power{J}$ be
a time filter on $J$, let $\mathcal J\in\mathcal F$, and let $Q\colon\mathcal J\to\R^m$ be a function%
\cfadd{def:filter}\cfadd{def:point}\cfadd{definition:o-minimal-structure} \cfload.
Then
\cfadd{def:wall}\cfadd{def:dimension}\cfadd{definition:definable-function}%
\begin{enumerate}[label=(\roman*),ref=\roman*]
\item\llabel{it:complete}
we say that $Q$ has complete open type on $\mathcal F$ if and only if
it holds for all definable $E\subseteq\R^m$ that
\begin{equation}\llabel{eq:base-decision}
 (Q^{-1}(E)\in\mathcal F)\lor(J\backslash Q^{-1}(E)\in\mathcal F)
 \qquad\text{and}\qquad
 (\dim E<m)\implies(J\backslash Q^{-1}(E)\in\mathcal F),
\end{equation}
and
\item\llabel{it:clear}
for every $\xi\colon \mathcal J\to[0,\infty)$ we say that $\xi$ has clearance
over $Q$ on $\mathcal F$ if and only if it holds for every wall
$D\subseteq\R^m$ and every $\varepsilon\in(0,\infty)$ that
$\blockset{t\in\mathcal J\colon\xi(t)<\varepsilon\dist(Q(t),D)}\in\mathcal F$.
\end{enumerate}
\cfout
\end{athm}

\begin{athm}{setting}{set:reference}
Assume \cref{set:local}, let $m\in\N\cup\blockset{0}$, $k\in\N$ satisfy $d=m+k$,
let $\mathcal F\subseteq\Power{J}$ be a time filter on $J$,
let $E\subseteq\R^m$ be definable, let $\gamma\colon E\to\R^d$ be
bounded, injective, and definable, assume that
$\gamma^{-1}\colon\gamma(E)\to E$ is Lipschitz continuous,
let $Q\colon J\to E$ have complete open type on $\mathcal F$,
let $\xi\colon J\to[0,\infty)$ have clearance over $Q$ on $\mathcal F$,
and assume $\xi\filterto{\mathcal F}0$ and
\begin{equation}\llabel{eq:reference}
 \blockset{t\in J\colon\abs{x(t)-\gamma(Q(t))}\le\xi(t)}\in\mathcal F%
\cfadd{definition:definable-function}\cfadd{def:filter}\cfadd{def:late}%
\cfadd{def:base}\cfadd{def:point}\ifnocf.
\end{equation}
\cfload[.]
\end{athm}

\begin{athm}{theorem}{nri:block}
Assume \cref{set:reference} and let $A\subseteq\R^d$ be definable%
\cfadd{definition:definable-function} \cfload.
Then there exist $D\in\mathcal F$, $M\in\N$ such that for every
$r\in\N$ and every block $I\subseteq D$ with $\chains_r(x,A,I)\ne\emptyset$
it holds that $r\le M$\cfadd{def:blocks} \cfout.
\end{athm}

\begin{athm}{corollary}{cor:block-partition}
Let $d\in\N$, let $J\subseteq\R$ be a nonempty open interval,
let $x\colon J\to\R^d$ be a function, let $\mathcal F\subseteq\Power{J}$ be
a time filter on $J$, let $\mathcal A\subseteq\Power{\R^d}$ be a finite partition
of $\R^d$, and assume for all $A\in\mathcal A$ that $\mathcal F$ is not a time
filter on $J$ with unbounded alternation for $A$ along $x$%
\cfadd{def:filter}\cfadd{def:partition}\cfadd{def:unbounded} \cfload.
Then there exist $D\in\mathcal F$, $M\in\N$ such that for every block
$I\subseteq D$ there exists $\mathcal P\in\operatorname{Part}(I)$ with
$\#\mathcal P\le M$ such that for all $K\in\mathcal P$ it holds that $K$ is convex
and that there exists $A\in\mathcal A$ such that $x(K)\subseteq A$\cfadd{def:blocks} \cfout.
\end{athm}
\begin{aproof}
\argument{the assumption that $\mathcal A$ is finite;
the assumption that $\mathcal F$ is a time filter on $J$;
the assumption that for all $A\in\mathcal A$ it holds that $\mathcal F$ is
not a time filter on $J$ with unbounded alternation for $A$ along $x$;
the fact that for all $A\in\mathcal A$, $r\in\N$, $I\in\Power{J}$,
$\blockparen{t_i}_{i=1}^{r+1}\in\chains_{r+1}(x,A,I)$ it holds that
$\blockparen{t_i}_{i=1}^{r}\in\chains_r(x,A,I)$}{
that there exist $\blockparen{V_A}_{A\in\mathcal A}\in\mathcal F^{\mathcal A}$,
$\blockparen{N_A}_{A\in\mathcal A}\in\N^{\mathcal A}$ such that for every
$A\in\mathcal A$ and every block $I\subseteq V_A$ it holds that
$\chains_{N_A+1}(x,A,I)=\emptyset$\dott}
In the following let $D=\bigcap_{A\in\mathcal A}V_A$
and let $M=\prod_{A\in\mathcal A}N_A$ \cfload.
\argument{the assumption that $\mathcal F$ is a time filter on $J$;
the assumption that $\mathcal A$ is finite;
the fact that $\blockparen{V_A}_{A\in\mathcal A}\in\mathcal F^{\mathcal A}$;
the fact that $\blockparen{N_A}_{A\in\mathcal A}\in\N^{\mathcal A}$;
the fact that $D=\bigcap_{A\in\mathcal A}V_A$;
the fact that $M=\prod_{A\in\mathcal A}N_A$}{
that $D\in\mathcal F$ and $M\in\N$\dott}
In the following let $I\subseteq D$ be a block \cfload.
\argument{the fact that for all $A\in\mathcal A$ it holds that $I\subseteq V_A$;
the fact that for all $A\in\mathcal A$ it holds that
$\chains_{N_A+1}(x,A,I)=\emptyset$; \cref{lem:pieces}}{
that there exists
$\blockparen{\mathcal P_A}_{A\in\mathcal A}\in(\operatorname{Part}(I))^{\mathcal A}$\cfadd{def:partition}
with $\forall\,A\in\mathcal A\colon\#\mathcal P_A\le N_A$ such that for all
$A\in\mathcal A$, $K\in\mathcal P_A$ it holds that $K$ is convex and that
$\#((\mathbf 1_A\circ x)(K))=1$\dott}
In the following let $\mathcal Q\subseteq\Power{I}$ satisfy
\begin{equation}\llabel{eq:partition-intersection}
 \mathcal Q=\blockset[\bigg]{E\in\Power{I}\backslash\blockset{\emptyset}\colon
 \exists\,\blockparen{K_A}_{A\in\mathcal A}\in\prod_{A\in\mathcal A}\mathcal P_A\colon
 E=\bigcap_{A\in\mathcal A}K_A}\ifnocf.
\end{equation}
\cfload[.]
\argument{\cref{eq:partition-intersection};
the fact that for all $t\in I$, $A\in\mathcal A$ it holds that
$\#\blockset{K\in\mathcal P_A\colon t\in K}=1$;
the fact that for all $A\in\mathcal A$ it holds that $\#\mathcal P_A\le N_A$;
the fact that $M=\prod_{A\in\mathcal A}N_A$;
the fact that for all $A\in\mathcal A$, $K\in\mathcal P_A$ it holds that
$K$ is convex}{
that $\mathcal Q$ is a partition of $I$,
that $\#\mathcal Q\le\prod_{A\in\mathcal A}\#\mathcal P_A\le M$, and that
for all $K\in\mathcal Q$ it holds that $K$ is convex\dott}
\argument{\cref{eq:partition-intersection};
the fact that for all $A\in\mathcal A$, $E\in\mathcal Q$, $s,t\in E$
it holds that $\mathbf 1_A(x(s))=\mathbf 1_A(x(t))$;
the assumption that $\mathcal A$ is a partition of $\R^d$}{
that for all $E\in\mathcal Q$ there exists $A\in\mathcal A$
such that $x(E)\subseteq A$\dott}
\argument{the fact that $D\in\mathcal F$; the fact that $M\in\N$;
the fact that $\mathcal Q$ is a partition of $I$; the fact that $\#\mathcal Q\le M$;
the fact that for all $E\in\mathcal Q$ it holds that $E$ is convex;
the fact that for all $E\in\mathcal Q$ there exists $A\in\mathcal A$
such that $x(E)\subseteq A$}{
that there exist $H\in\mathcal F$, $p\in\N$ such that for every block $L\subseteq H$
there exists $\mathcal R\in\operatorname{Part}(L)$\cfadd{def:partition} with $\#\mathcal R\le p$
such that for all $E\in\mathcal R$ it holds that $E$ is convex and that there exists
$A\in\mathcal A$ such that $x(E)\subseteq A$\dott}
\end{aproof}

\begin{athm}{lemma}{lem:tail-chain}
Let $d,M\in\N$, let $J\subseteq\R$ be a nonempty open interval, let $s\in J$,
let $x\colon J\to\R^d$ be a function, let $A\subseteq\R^d$, and assume
for every block $I\subseteq J\cap(s,\infty)$ that $\chains_{M+1}(x,A,I)=\emptyset$%
\cfadd{def:blocks} \cfload.
Then there exists $u\in J$ such that for all $v,w\in J\cap(u,\infty)$
it holds that $\mathbf 1_A(x(v))=\mathbf 1_A(x(w))$ \cfout.
\end{athm}
\begin{aproof}
Throughout this proof let $D=J\cap(s,\infty)$ and let $L\subseteq\N$ satisfy
\begin{equation}\llabel{eq:tail-lengths}
 L=\blockset{r\in\N\colon\chains_r(x,A,D)\ne\emptyset}\ifnocf.
\end{equation}
\cfload[.]
\argument{the assumption that $J$ is open; the assumption that $s\in J$;
the fact that for all $t\in D$ it holds that $(t)\in\chains_1(x,A,D)$;
\cref{eq:tail-lengths}}{
that $1\in L$\dott}
\argument{\cref{eq:tail-lengths};
the fact that for all $r\in\N$, $\blockparen{t_i}_{i=1}^r\in\chains_r(x,A,D)$
with $r\ge M+1$ it holds that $[t_1,t_{M+1}]\subseteq D$ and
$\blockparen{t_i}_{i=1}^{M+1}\in\chains_{M+1}(x,A,[t_1,t_{M+1}])$;
the assumption that for every block $I\subseteq D$ it holds that
$\chains_{M+1}(x,A,I)=\emptyset$}{
that $L\subseteq\N\cap[1,M]$\dott}
In the following let $r=\max L$ \cfload.
\argument{\cref{eq:tail-lengths}; the fact that $r\in L$}{
that there exists $\blockparen{t_i}_{i=1}^r\in D^r$ such that
$\blockparen{t_i}_{i=1}^r\in\chains_r(x,A,D)$\dott}
\argument{\cref{eq:tail-lengths}; the fact that $r+1\notin L$;
the fact that for all $v\in J$ with $v>t_r$ and
$\mathbf 1_A(x(v))\ne\mathbf 1_A(x(t_r))$ it holds that
$\blockparen{\blockparen{t_i}_{i=1}^r,v}\in\chains_{r+1}(x,A,D)$}{
that there exists $u\in J$ such that for all $v,w\in J\cap(u,\infty)$
it holds that $\mathbf 1_A(x(v))=\mathbf 1_A(x(w))$\dott}
\end{aproof}

\begin{athm}{corollary}{cor:point-block}
Assume \cref{set:local} and let $A\subseteq\R^d$ be definable%
\cfadd{definition:definable-function} \cfload.
Then there exists $s\in J$ such that for all $t,u\in J\cap(s,\infty)$
it holds that $\mathbf 1_A(x(t))=\mathbf 1_A(x(u))$ \cfout.
\end{athm}
\begin{aproof}
Throughout this proof let $m=0$, let $k=d$, let $E=\R^0$\cfadd{def:point}\cfadd{def:dimension},
let $\gamma\colon E\to\R^d$ satisfy $\gamma(0)=0$,
let $Q\colon J\to E$ and $\xi\colon J\to[0,\infty)$ satisfy for all
$t\in J$ that $Q(t)=0$ and $\xi(t)=\abs{x(t)}$, and let $\mathcal F\subseteq\Power{J}$ satisfy
\begin{equation}\llabel{eq:tail-filter}
 \mathcal F=\blockset{D\subseteq J\colon\exists\,s\in J\colon J\cap(s,\infty)\subseteq D}\ifnocf.
\end{equation}
\cfload[.]
\argument{\cref{eq:tail-filter}; the assumption that $J$ is nonempty and open;
the fact that for all $s,u\in J$ it holds that
$J\cap(s,\infty)\cap(u,\infty)=J\cap(\max\blockset{s,u},\infty)$}{
that $\mathcal F$ is a time filter on $J$\cfadd{def:filter}\dott}
\argument{the fact that $\Power{E}=\blockset{\emptyset,E}$;
the fact that $\dim E=0$; \cref{eq:block-flow}; \cref{eq:tail-filter};
the fact that for all $t\in J$ it holds that $Q(t)=0$ and $\xi(t)=\abs{x(t)}$;
the fact that $\mathcal F$ is a time filter on $J$}{
that $Q$ has complete open type on $\mathcal F$, that $\xi$ has clearance
over $Q$ on $\mathcal F$, and that $\xi\filterto{\mathcal F}0$%
\cfadd{def:base}\cfadd{def:late}\dott}
\argument{the assumption that $A$ is definable;
the fact that $\mathcal F$ is a time filter on $J$;
the fact that $d=m+k$; the fact that $E$ is definable;
the fact that $\gamma$ is bounded, definable, and injective;
the fact that $\gamma^{-1}$ is Lipschitz continuous;
the fact that for all $t\in J$ it holds that $\abs{x(t)-\gamma(Q(t))}=\xi(t)$;
the fact that $Q$ has complete open type on $\mathcal F$;
the fact that $\xi$ has clearance over $Q$ on $\mathcal F$;
the fact that $\xi\filterto{\mathcal F}0$;
\cref{nri:block}; \cref{eq:tail-filter}}{
that there exist $s\in J$, $M\in\N$ such that for every block
$I\subseteq J\cap(s,\infty)$ it holds that $\chains_{M+1}(x,A,I)=\emptyset$\dott}
\argument{\cref{lem:tail-chain};
the fact that for every block $I\subseteq J\cap(s,\infty)$ it holds that
$\chains_{M+1}(x,A,I)=\emptyset$}{
that there exists $v\in J$ such that for all $t,u\in J\cap(v,\infty)$
it holds that $\mathbf 1_A(x(t))=\mathbf 1_A(x(u))$\dott}
\end{aproof}

\begin{athm}{lemma}{lem:rank-two-reference}
Let $\mathcal S$ be an o-minimal structure, let $J\subseteq\R$ be a nonempty
open interval, let $\mathcal F\subseteq\Power{J}$ be a time filter on $J$,
let $x\colon J\to\R^6$ satisfy for all $t\in J$ that $\abs{x(t)}<1$,
let $U\subseteq\R^3$ be definable,
let $E=\blockset{u\in U\colon\abs u<1}\times(-1,1)$, let $h=\blockparen{h_1,h_\perp}\colon U\to\R\times\R^2$
and $\lambda\colon U\to(0,\infty)$ be bounded and definable,
let $p_1\in\R$, $p_\perp\in\R^2$, let $b\colon J\to U$ and
$v=\blockparen{v_1,v_\perp}\colon J\to\R\times\R^2$ satisfy for all $t\in J$ that
$x(t)=\blockparen{b(t),h(b(t))+\lambda(b(t))v(t)}$,
let $\delta\colon J\to\R$, $\rho\colon J\to[0,\infty)$, and $q\colon J\to\R^4$
satisfy for all $t\in J$
that $\delta(t)=v_1(t)-p_1$, $\rho(t)=\abs{v_\perp(t)-p_\perp}$, and
\begin{equation}\llabel{eq:fourth-coordinate}
 q(t)=\blockparen{b(t),h_1(b(t))+\lambda(b(t))v_1(t)},
\end{equation}
assume $\delta\filterto{\mathcal F}0$, $\blockset{t\in J\colon\delta(t)>0}\in\mathcal F$,
and $\rho=o_{\mathcal F}(\delta)$, and assume for every wall $D\subseteq\R^4$ that
\begin{equation}\llabel{eq:fourth-wall}
 \exists\,c\in(0,\infty)\colon
 \blockset{t\in J\colon\dist(q(t),D)\ge c\lambda(b(t))\delta(t)}
 \in\mathcal F\cfadd{definition:o-minimal-structure}\cfadd{definition:definable-function}%
\cfadd{def:filter}%
\cfadd{def:wall}\cfadd{def:late}\ifnocf.
\end{equation}
\cfload[.]
Then there exist a bounded, injective, and definable $\gamma\colon E\to\R^6$
and $\xi\colon J\to[0,\infty)$ such that
\begin{enumerate}[label=(\roman*),ref=\roman*]
\item\llabel{it:rank-two-domain}
it holds that $q(J)\subseteq E$,
\item\llabel{it:rank-two-inverse}
it holds that $\gamma^{-1}$ is Lipschitz continuous,
\item\llabel{it:rank-two-error}
it holds for all $t\in J$ that $\abs{x(t)-\gamma(q(t))}=\xi(t)$,
\item\llabel{it:rank-two-limit}
it holds that $\xi\filterto{\mathcal F}0$,
and
\item\llabel{it:rank-two-clearance}
it holds that $\xi$ has clearance over $q$ on $\mathcal F$\cfadd{def:base}\cfadd{def:late}.
\end{enumerate}
\cfout
\end{athm}
\begin{aproof}
Throughout this proof let $\pi\colon\R^6\to\R^4$ satisfy for all
$u\in\R^3$, $y\in\R$, $z\in\R^2$ that $\pi(u,y,z)=\blockparen{u,y}$,
let $\gamma\colon E\to\R^6$ satisfy for all $\blockparen{u,y}\in E$ that
$\gamma(u,y)=\blockparen{u,y,h_\perp(u)+\lambda(u)p_\perp}$, and let
$\xi\colon J\to[0,\infty)$ satisfy for all $t\in J$ that
$\xi(t)=\lambda(b(t))\rho(t)$ \cfload.
\argument{the fact that $E$ is bounded and definable;
the assumption that $h$ and $\lambda$ are bounded and definable;
the fact that for all $\blockparen{u,y}\in E$ it holds that
$\gamma(u,y)=\blockparen{u,y,h_\perp(u)+\lambda(u)p_\perp}$;
the fact that for all $z\in E$ it holds that $\pi(\gamma(z))=z$;
the fact that for all $a,b\in\R^6$ it holds that $\abs{\pi(a)-\pi(b)}\le\abs{a-b}$}{
that $\gamma$ is bounded, definable, and injective, that for all $z\in\gamma(E)$
it holds that $\gamma^{-1}(z)=\pi(z)$, and that $\gamma^{-1}$ is Lipschitz continuous\dott}
\argument{\cref{eq:fourth-coordinate};
the assumption that for all $t\in J$ it holds that
$x(t)=\blockparen{b(t),h(b(t))+\lambda(b(t))v(t)}$ and $\abs{x(t)}<1$}{
that $q=\pi\circ x$ and $q(J)\subseteq E$\dott}
\argument{the fact that $q(J)\subseteq E$; \cref{eq:fourth-coordinate};
the fact that for all $\blockparen{u,y}\in E$ it holds that
$\gamma(u,y)=\blockparen{u,y,h_\perp(u)+\lambda(u)p_\perp}$;
the assumption that for all $t\in J$ it holds that
$x(t)=\blockparen{b(t),h(b(t))+\lambda(b(t))v(t)}$}{
that for all $t\in J$ it holds that
\begin{equation}\llabel{eq:fourth-remainder}
 x(t)-\gamma(q(t))=\blockparen{0,0,\lambda(b(t))(v_\perp(t)-p_\perp)}
 \in\R^3\times\R\times\R^2\dott
\end{equation}}
\argument{the assumption that $\rho=o_{\mathcal F}(\delta)$;
the fact that for all $t\in J$ it holds that $\xi(t)=\lambda(b(t))\rho(t)$;
the assumption that for all $u\in U$ it holds that $\lambda(u)>0$}{
that for all $\eta\in(0,\infty)$ it holds that
\begin{equation}\llabel{eq:fourth-small}
 \blockset{t\in J\colon\xi(t)<\eta\lambda(b(t))\delta(t)}\in\mathcal F\dott
\end{equation}}
In the following let $K\in[1,\infty)$ satisfy $\lambda(U)\subseteq(0,K]$ \cfload.
\argument{\cref{eq:fourth-small}; the assumption that $\delta\filterto{\mathcal F}0$;
the assumption that $\mathcal F$ is a time filter on $J$;
the fact that for all $\varepsilon\in(0,\infty)$ it holds that $\varepsilon/K>0$}{
that for all $\varepsilon\in(0,\infty)$ it holds that
\begin{equation}\llabel{eq:fourth-limit-events}
 \blockset{t\in J\colon\xi(t)<\lambda(b(t))\delta(t)}
 \cap\blockset{t\in J\colon\abs{\delta(t)}<\varepsilon/K}\in\mathcal F\dott
\end{equation}}
\argument{\cref{eq:fourth-limit-events};
the fact that $\lambda(U)\subseteq(0,K]$;
the fact that $\xi(J)\subseteq[0,\infty)$;
the fact that for all $t\in J$ it holds that
$\lambda(b(t))\delta(t)\le K\abs{\delta(t)}$;
the assumption that $\mathcal F$ is a time filter on $J$}{
that $\xi\filterto{\mathcal F}0$\dott}
In the following let $D\subseteq\R^4$ be a wall \cfload.
\argument{\cref{eq:fourth-wall}}{
that there exists $c\in(0,\infty)$ such that
$\blockset{t\in J\colon c\lambda(b(t))\delta(t)\le\dist(q(t),D)}\in\mathcal F$\dott}
In the following let $\varepsilon\in(0,\infty)$,
let $S=\blockset{t\in J\colon c\lambda(b(t))\delta(t)\le\dist(q(t),D)}$,
and let $T=\blockset{t\in J\colon\xi(t)<\varepsilon c\lambda(b(t))\delta(t)}$ \cfload.
\argument{\cref{eq:fourth-small};
the fact that $\varepsilon c>0$; the fact that $S\in\mathcal F$;
the assumption that $\mathcal F$ is a time filter on $J$}{
that $S\cap T\in\mathcal F$\dott}
\argument{the fact that $S\cap T\in\mathcal F$;
the assumption that $\mathcal F$ is a time filter on $J$;
the fact that for all $t\in S\cap T$ it holds that
$\xi(t)<\varepsilon c\lambda(b(t))\delta(t)\le\varepsilon\dist(q(t),D)$}{
that for every wall $D\subseteq\R^4$ and every $\varepsilon\in(0,\infty)$
it holds that $\blockset{t\in J\colon\xi(t)<\varepsilon\dist(q(t),D)}\in\mathcal F$\dott}
\argument{the fact that for every wall $D\subseteq\R^4$ and every $\varepsilon\in(0,\infty)$
it holds that $\blockset{t\in J\colon\xi(t)<\varepsilon\dist(q(t),D)}\in\mathcal F$}{
that $\xi$ has clearance over $q$ on $\mathcal F$\cfadd{def:base}\dott}
\argument{\cref{eq:fourth-remainder}; the fact that for all $t\in J$
it holds that $\xi(t)=\lambda(b(t))\abs{v_\perp(t)-p_\perp}$}{
that for all $t\in J$ it holds that $\abs{x(t)-\gamma(q(t))}=\xi(t)$\dott}
\end{aproof}

\subsection{Recurrence on selected intervals}\label{nri:filter}

\begin{athm}{lemma}{lem:maximal}
Let $d\in\N$, let $J\subseteq\R$ be a nonempty open interval,
let $x\colon J\to\R^d$ be a function, let $A\subseteq\R^d$, let $\mathcal F\subseteq\Power{J}$
be a time filter on $J$ with unbounded alternation for $A$ along $x$,
let $\mathfrak T=\blockset{\mathcal G\in\Power{\Power{J}}\colon
\mathcal G\text{ is a time filter on }J}$, and let $\mathfrak F\subseteq\mathfrak T$ satisfy
\begin{equation}\llabel{eq:filter-class}
 \mathfrak F=\blockset{\mathcal G\in\mathfrak T\colon
 \forall\,D\in\mathcal G\ \forall\,r\in\N\ \exists\,s,t\in J\colon
 (s\le t)\land([s,t]\subseteq D)\land(\chains_r(x,A,[s,t])\ne\emptyset)}\cfadd{def:filter}\cfadd{def:unbounded}%
\cfadd{def:blocks}\ifnocf.
\end{equation}
\cfload[.]
Then there exists $\mathcal D\in\mathfrak F$ with
$\mathcal F\subseteq\mathcal D$ such that for all $\mathcal G\in\mathfrak F$
with $\mathcal D\subseteq\mathcal G$ it holds that $\mathcal G=\mathcal D$ \cfout.
\end{athm}
\begin{aproof}
Throughout this proof let $\mathfrak P=\blockset{\mathcal G\in\mathfrak F\colon
\mathcal F\subseteq\mathcal G}$.
\argument{\cref{eq:filter-class};
the assumption that $\mathcal F$ is a time filter on $J$ with unbounded alternation
for $A$ along $x$;
the fact that $\mathcal F\subseteq\mathcal F$}{
that $\mathcal F\in\mathfrak P$\dott}
In the following let $\mathcal C\subseteq\mathfrak P$ be nonempty,
assume for all $\mathcal G,\mathcal K\in\mathcal C$ that
$(\mathcal G\subseteq\mathcal K)\lor(\mathcal K\subseteq\mathcal G)$, and let
$\mathcal H=\bigcup_{\mathcal G\in\mathcal C}\mathcal G$ \cfload.
\argument{the assumption that for all $\mathcal G,\mathcal K\in\mathcal C$
it holds that $(\mathcal G\subseteq\mathcal K)\lor(\mathcal K\subseteq\mathcal G)$;
the fact that for all $D\in\mathcal H$ there exists $\mathcal G\in\mathcal C$ such that $D\in\mathcal G$}{
that for all $D,E\in\mathcal H$ there exists $\mathcal G\in\mathcal C$
such that $\blockset{D,E}\subseteq\mathcal G$\dott}
\argument{the fact that for all $\mathcal G\in\mathcal C$ it holds that
$\mathcal G\in\mathfrak T$ and $\mathcal F\subseteq\mathcal G$;
the fact that $\mathcal H=\bigcup_{\mathcal G\in\mathcal C}\mathcal G$;
the assumption that $\mathcal C$ is nonempty;
the fact that for all $D,E\in\mathcal H$ there exists $\mathcal G\in\mathcal C$
such that $\blockset{D,E}\subseteq\mathcal G$}{
that $\mathcal H\subseteq\Power{J}$, that $\mathcal F\subseteq\mathcal H$,
that $\emptyset\notin\mathcal H$,
and that for all $D,E\in\mathcal H$, $H\in\Power{J}$ with $D\cap E\subseteq H$
it holds that $H\in\mathcal H$\dott}
\argument{the fact that for all $D\in\mathcal H$ there exists
$\mathcal G\in\mathcal C$ such that $D\in\mathcal G$;
the fact that $\mathcal C\subseteq\mathfrak F$; \cref{eq:filter-class}}{
that for all $D\in\mathcal H$, $r\in\N$ there exist
$s,t\in J$ such that $s\le t$, $[s,t]\subseteq D$, and $\chains_r(x,A,[s,t])\ne\emptyset$\dott}
\argument{the fact that $\mathcal H\subseteq\Power{J}$;
the fact that $\mathcal F\subseteq\mathcal H$; the fact that $\emptyset\notin\mathcal H$;
the assumption that for all $s\in J$ it holds that $J\cap(s,\infty)\in\mathcal F$;
the fact that for all $D,E\in\mathcal H$, $H\in\Power{J}$ with $D\cap E\subseteq H$
it holds that $H\in\mathcal H$;
the fact that for all $D\in\mathcal H$, $r\in\N$ there exist
$s,t\in J$ such that $s\le t$, $[s,t]\subseteq D$, and $\chains_r(x,A,[s,t])\ne\emptyset$;
\cref{eq:filter-class}}{
that $\mathcal H\in\mathfrak P$\dott}
\argument{the fact that $\mathcal H\in\mathfrak P$;
the fact that $\mathcal H=\bigcup_{\mathcal G\in\mathcal C}\mathcal G$}{
that for all $\mathcal C\in\Power{\mathfrak P}\backslash\blockset{\emptyset}$ with
$\forall\,\mathcal G,\mathcal K\in\mathcal C\colon
(\mathcal G\subseteq\mathcal K)\lor(\mathcal K\subseteq\mathcal G)$ it holds that
 \begin{equation}\llabel{eq:filter-chain-upper-bound}
 \bigcup_{\mathcal G\in\mathcal C}\mathcal G\in\mathfrak P\dott
 \end{equation}}
\argument{\cref{eq:filter-chain-upper-bound}; the fact that $\mathcal F\in\mathfrak P$;
the fact that for all $\mathcal D\in\mathfrak P$, $\mathcal G\in\mathfrak F$
with $\mathcal D\subseteq\mathcal G$ it holds that $\mathcal G\in\mathfrak P$;
Zorn's lemma}{
that there exists $\mathcal D\in\mathfrak P$ such that for all
$\mathcal G\in\mathfrak F$ with $\mathcal D\subseteq\mathcal G$
it holds that $\mathcal G=\mathcal D$\dott}
\end{aproof}

\begin{athm}{setting}{set:maximal}
Let $d\in\N$, let $J\subseteq\R$ be a nonempty open interval,
let $x\colon J\to\R^d$ be a function, let $A\subseteq\R^d$, let $\mathcal D\subseteq\Power{J}$ be a time filter
on $J$ with unbounded alternation for $A$ along $x$, and assume for all
$\mathcal G\subseteq\Power{J}$ with $\mathcal D\subseteq\mathcal G$ and with the property
that $\mathcal G$ is a time filter on $J$ with unbounded alternation for $A$ along $x$
that $\mathcal G=\mathcal D$%
\cfadd{def:filter}\cfadd{def:unbounded} \cfload.
\end{athm}

\begin{athm}{lemma}{lem:recurrence}
Assume \cref{set:maximal} \cfload.
Then the following statements hold:
\cfadd{def:late}\cfadd{def:blocks}%
\begin{enumerate}[label=(\roman*),ref=\roman*]
\item\llabel{it:recurrent-hit}
For all $E\in\Power{J}$ the following statements are equivalent:
\begin{enumerate}[label=(\alph*),ref=\roman{enumi}(\alph*)]
\item\llabel{it:hits-recurrent}
It holds that $E$ is recurrent on $\mathcal D$.
\item\llabel{it:hits-many}
There exist $D\in\mathcal D$, $r\in\N$ such that for every block
$I\subseteq D$ with $\chains_r(x,A,I)\ne\emptyset$ it holds that
$I\cap E\ne\emptyset$.
\end{enumerate}
\item\llabel{it:finite-union}
It holds for all finite $\mathcal E\subseteq\Power{J}$ with
$\forall\,E\in\mathcal E\colon J\backslash E\in\mathcal D$ that
$J\backslash\bigcup_{E\in\mathcal E}E\in\mathcal D$.
\item\llabel{it:ordered}
For all $D\in\mathcal D$, $q\in\N$, $\blockparen{E_i}_{i=1}^q\in(\Power{J})^q$
with the property that for all $i\in\N\cap[1,q]$ it holds that
$E_i$ is recurrent on $\mathcal D$ we have that there exist a block $I\subseteq D$
and $\blockparen{s_i}_{i=1}^q\in I^q$ such that for all $i,j\in\N\cap[1,q]$
it holds that $s_i\in E_i$ and $(i<j)\implies(s_i<s_j)$.
\end{enumerate}
\cfout
\end{athm}
\begin{aproof}
Throughout this proof let $\mathcal H\colon\Power{J}\to\Power{\Power{J}}$
satisfy for all $E\in\Power{J}$ that
\begin{equation}\llabel{eq:avoid-extension}
 \mathcal H(E)=\blockset{H\subseteq J\colon
 \exists\,D\in\mathcal D\colon D\backslash E\subseteq H}
\end{equation}
and for every $r\in\N$ let $\mathcal B_r\colon\Power{J}\to\Power{\Power{J}}$
satisfy for all $H\in\Power{J}$ that
\begin{equation}\llabel{eq:chain-blocks}
 \mathcal B_r(H)=\blockset{I\subseteq H\colon
 (\exists\,s,t\in J\colon (s\le t)\land(I=[s,t]))\land
 (\chains_r(x,A,I)\ne\emptyset)}\ifnocf.
\end{equation}
\cfload[.]
\argument{the assumption that $\mathcal D$ is a time filter on $J$\cfadd{def:filter};
the assumption that $J$ is nonempty}{
that $J\in\mathcal D$\dott}
\argument{\cref{eq:avoid-extension}; the fact that $J\in\mathcal D$;
the fact that for all $E\in\Power{J}$, $D,F\in\mathcal D$ it holds that
$(D\backslash E)\cap(F\backslash E)=(D\cap F)\backslash E$;
the assumption that $\mathcal D$ is a time filter on $J$}{
that for all $E\in\Power{J}$ it holds that $\mathcal D\subseteq\mathcal H(E)$,
$J\backslash E\in\mathcal H(E)$, and
$\forall\,H,K\in\mathcal H(E),\ G\in\Power{J}\colon
(H\cap K\subseteq G)\implies(G\in\mathcal H(E))$\dott}
\argument{the assumption that $\mathcal D$ is a time filter on $J$;
the fact that for all $E\in\Power{J}$ it holds that $\mathcal D\subseteq\mathcal H(E)$;
the fact that for all $E\in\Power{J}$, $H,K\in\mathcal H(E)$, $G\in\Power{J}$
with $H\cap K\subseteq G$ it holds that $G\in\mathcal H(E)$}{
that for all $E\in\Power{J}$ with $\emptyset\notin\mathcal H(E)$
it holds that $\mathcal H(E)$ is a time filter on $J$\dott}
\argument{\cref{eq:avoid-extension}; \cref{eq:chain-blocks}; the fact that
for all $r\in\N$, $F,H\in\Power{J}$ with $F\subseteq H$ it holds that
$\mathcal B_r(F)\subseteq\mathcal B_r(H)$}{
that for all $E\in\Power{J}$, $H\in\mathcal H(E)$, $r\in\N$ there exists
$D\in\mathcal D$ such that
\begin{equation}\llabel{eq:avoid-subblocks}
 \mathcal B_r(D\backslash E)\subseteq\mathcal B_r(H)\dott
\end{equation}}
\argument{\cref{eq:avoid-subblocks};
the fact that for all $r\in\N$ it holds that $\mathcal B_r(\emptyset)=\emptyset$;
the fact that for all $E\in\Power{J}$ with $\emptyset\notin\mathcal H(E)$
it holds that $\mathcal H(E)$ is a time filter on $J$;
the fact that for all $E\in\Power{J}$ it holds that $\mathcal D\subseteq\mathcal H(E)$;
\cref{eq:chain-blocks}}{
that for all $E\subseteq J$ with
$\forall\,D\in\mathcal D\ \forall\,r\in\N\colon\mathcal B_r(D\backslash E)\ne\emptyset$
it holds that $\mathcal D\subseteq\mathcal H(E)$ and that $\mathcal H(E)$ is a
time filter on $J$ with unbounded alternation for $A$ along $x$\cfadd{def:unbounded}\dott}
\argument{the assumption that for all $\mathcal G\subseteq\Power{J}$ with
$\mathcal D\subseteq\mathcal G$ and with the property that $\mathcal G$ is a time
filter on $J$ with unbounded alternation for $A$ along $x$ it holds that $\mathcal G=\mathcal D$;
the fact that for all $E\subseteq J$ with
$\forall\,D\in\mathcal D\ \forall\,r\in\N\colon\mathcal B_r(D\backslash E)\ne\emptyset$
it holds that $\mathcal D\subseteq\mathcal H(E)$ and that $\mathcal H(E)$ is a
time filter on $J$ with unbounded alternation for $A$ along $x$}{
that for all $E\in\Power{J}$ it holds that
\begin{equation}\llabel{eq:recurrent-max}
 (\forall\,D\in\mathcal D\ \forall\,r\in\N\colon
 \mathcal B_r(D\backslash E)\ne\emptyset)
 \implies(\mathcal H(E)=\mathcal D)\dott
\end{equation}}
\argument{\cref{eq:recurrent-max}; the fact that for all $E\in\Power{J}$
it holds that $J\backslash E\in\mathcal H(E)$;
the fact that for all $E\in\Power{J}$, $D\in\mathcal D$ with $J\backslash E\in\mathcal D$
it holds that $D\backslash E\in\mathcal D$;
the assumption that $\mathcal D$ is a time filter on $J$ with unbounded alternation
for $A$ along $x$}{
that for all $E\in\Power{J}$ it holds that
\begin{equation}\llabel{eq:recurrent-iff}
 (J\backslash E\notin\mathcal D)\iff
 (\exists\,D\in\mathcal D\ \exists\,r\in\N\colon
 \mathcal B_r(D\backslash E)=\emptyset)\dott
\end{equation}}
\argument{\cref{eq:chain-blocks}; \cref{eq:recurrent-iff};
the fact that for all $D\in\mathcal D$, $r\in\N$, $E\in\Power{J}$ it holds that
$\mathcal B_r(D\backslash E)=\blockset{I\in\mathcal B_r(D)\colon I\cap E=\emptyset}$}{
that for all $E\in\Power{J}$ it holds that
\begin{equation}\llabel{eq:hit-iff}
 (J\backslash E\notin\mathcal D)\iff
 (\exists\,D\in\mathcal D\ \exists\,r\in\N\ \forall\,I\in\mathcal B_r(D)\colon
 I\cap E\ne\emptyset)\dott
\end{equation}}
\argument{De Morgan's laws;
the fact that for all finite $\mathcal G\subseteq\mathcal D$ it holds that
$\blockset{t\in J\colon\forall\,G\in\mathcal G\colon t\in G}\in\mathcal D$}{
that for all finite $\mathcal E\subseteq\Power{J}$ with
$\forall\,E\in\mathcal E\colon J\backslash E\in\mathcal D$
it holds that $J\backslash\bigcup_{E\in\mathcal E}E\in\mathcal D$\dott}

In the following let $D\in\mathcal D$, $q\in\N$, $\blockparen{E_i}_{i=1}^q\in(\Power{J})^q$,
let $K=\N\cap[1,q]$, and assume for all $i\in K$ that
$E_i$ is recurrent on $\mathcal D$\cfadd{def:late} \cfload.
\argument{\cref{eq:hit-iff}; the assumption that for all $i\in K$
it holds that $E_i$ is recurrent on $\mathcal D$; the fact that $\#K=q$}{
that there exist $\blockparen{H_i}_{i=1}^q\in\mathcal D^q$, $\blockparen{m_i}_{i=1}^q\in\N^q$
such that for all $i\in K$, $I\in\mathcal B_{m_i}\blockparen{H_i}$
it holds that $I\cap E_i\ne\emptyset$\dott}
In the following let $r=\max_{i\in K}m_i$ \cfload.
\argument{the assumption that $D\in\mathcal D$;
the fact that $\blockparen{H_i}_{i=1}^q\in\mathcal D^q$;
the assumption that $\mathcal D$ is a time filter on $J$ with unbounded alternation for $A$ along $x$}{
that there exist a block $I\subseteq D\cap\bigcap_{i=1}^q H_i$ and
$\blockparen{t_j}_{j=1}^{qr}\in I^{qr}$ such that
$\blockparen{t_j}_{j=1}^{qr}\in\chains_{qr}(x,A,I)$\dott}
\argument{the fact that for all $i\in K$ it holds that $m_i\le r$;
the fact that for all $i\in K$ it holds that
$\blockparen{t_{(i-1)r+j}}_{j=1}^{m_i}\in\chains_{m_i}(x,A,[t_{(i-1)r+1},t_{ir}])$;
the fact that for all $i\in K$ it holds that
$[t_{(i-1)r+1},t_{ir}]\subseteq H_i$; \cref{eq:chain-blocks};
the fact that for all $i\in K$, $L\in\mathcal B_{m_i}\blockparen{H_i}$
it holds that $L\cap E_i\ne\emptyset$}{
that there exists $\blockparen{s_i}_{i=1}^q\in I^q$ such that for all $i\in K$
it holds that $s_i\in E_i\cap[t_{(i-1)r+1},t_{ir}]$\dott}
\argument{the fact that for all $i,j\in K$ with $i<j$ it holds that
$t_{ir}<t_{(j-1)r+1}$;
the fact that $I\subseteq D$;
the fact that for all $i\in K$ it holds that $s_i\in E_i\cap[t_{(i-1)r+1},t_{ir}]$}{
that for all $G\in\mathcal D$, $p\in\N$, $\blockparen{F_i}_{i=1}^p\in(\Power{J})^p$
with the property that for all $i\in\N\cap[1,p]$ it holds that
$F_i$ is recurrent on $\mathcal D$ we have that there exist
a block $L\subseteq G$ and $\blockparen{u_i}_{i=1}^p\in L^p$
such that for all $i,j\in\N\cap[1,p]$ it holds that $u_i\in F_i$ and
$(i<j)\implies(u_i<u_j)$\dott}
\end{aproof}

\begin{athm}{lemma}{lem:complete}
Let $\mathcal S$ be an o-minimal structure, let $m\in\N\cup\blockset{0}$,
let $J\subseteq\R$ be a nonempty open interval,
let $\mathcal D\subseteq\Power{J}$ be a time filter on $J$,
let $b\in C(J,\R^m)$,
assume for all $D\in\mathcal D$, $G\in\Power{J}$ with
$G\notin\mathcal D$ and $J\backslash G\notin\mathcal D$ that
\begin{equation}\llabel{eq:wall-visits}
 \exists\,s,t\in D\colon
 (s<t)\land([s,t]\subseteq D)\land(s\in G)\land(t\in J\backslash G),
\end{equation}
and assume for every
wall $H\subseteq\R^m$ that $J\backslash b^{-1}(H)\in\mathcal D$%
\cfadd{def:filter}\cfadd{def:wall}\cfadd{definition:o-minimal-structure}%
\cfadd{definition:definable-function}\cfadd{def:point} \cfload.
Then $b$ has complete open type on $\mathcal D$\cfadd{def:base} \cfout.
\end{athm}
\begin{aproof}
Throughout this proof let $E\subseteq\R^m$ be definable, let
$D=J\backslash b^{-1}(\partial E)$, let $G=b^{-1}(E)$, and let
$\mathcal B=\blockset{I\subseteq D\colon I\text{ is a block}}$ \cfadd{def:blocks}\cfload.
\argument{the o-minimal dimension theorem \cite{vdD}; the fact that $E$ is definable;
the fact that $\partial E$ and $\overline E$ are closed and definable}{
that $\dim\partial E<m$ and $\dim\overline E=\dim E$\cfadd{def:dimension}\dott}
\argument{the fact that $\partial E$ and $\overline E$ are closed and definable;
the fact that $\dim\partial E<m$; the fact that $\dim\overline E=\dim E$;
the fact that $E\subseteq\overline E$; the fact that $D=J\backslash b^{-1}(\partial E)$;
the fact that $J\in\mathcal D$; the assumption that $\mathcal D$ is a time filter on $J$;
the assumption that for every wall $H\subseteq\R^m$ it holds that $J\backslash b^{-1}(H)\in\mathcal D$}{
that $D\in\mathcal D$ and that for all definable $V\subseteq\R^m$ with $\dim V<m$
it holds that $J\backslash b^{-1}(V)\in\mathcal D$\dott}
\argument{the fact that $D=J\backslash b^{-1}(\partial E)$;
the assumption that $b\in C(J,\R^m)$;
the fact that for every block $I\subseteq D$ it holds that $I$ is connected;
the fact that
$\R^m\backslash\partial E=\operatorname{int}(E)\cup\operatorname{int}(\R^m\backslash E)$}{
that for every block $I\subseteq D$ and every $s,t\in I$ it holds that
$\mathbf 1_E(b(s))=\mathbf 1_E(b(t))$\dott}
\argument{\cref{eq:wall-visits};
the fact that $D\in\mathcal D$;
the fact that $G\subseteq J$}{
that $((G\notin\mathcal D)\land(J\backslash G\notin\mathcal D))\implies
(\exists\,I\in\mathcal B\ \exists\,s,t\in I\colon (s\in G)\land(t\in J\backslash G))$\dott}
\argument{the fact that $((G\notin\mathcal D)\land(J\backslash G\notin\mathcal D))\implies
(\exists\,I\in\mathcal B\ \exists\,s,t\in I\colon (s\in G)\land(t\in J\backslash G))$;
the fact that $G=b^{-1}(E)$;
the fact that for every block $I\subseteq D$ and every $s,t\in I$
it holds that $\mathbf 1_E(b(s))=\mathbf 1_E(b(t))$}{
that for all definable $V\subseteq\R^m$ it holds that
$(b^{-1}(V)\in\mathcal D)\lor(J\backslash b^{-1}(V)\in\mathcal D)$\dott}
\argument{the fact that for all definable $E\subseteq\R^m$ it holds that
$(b^{-1}(E)\in\mathcal D)\lor(J\backslash b^{-1}(E)\in\mathcal D)$;
the fact that for all definable $E\subseteq\R^m$ with $\dim E<m$ it holds that
$J\backslash b^{-1}(E)\in\mathcal D$}{
that $b$ has complete open type on $\mathcal D$\cfadd{def:base}\dott}
\end{aproof}

\begin{athm}{lemma}{lem:compact-filter}
Let $q\in\N$, let $J\subseteq\R$ be a nonempty open interval, let
$\mathcal D\subseteq\Power{J}$ be a time filter on $J$, let $G\in\mathcal D$,
let $u\colon G\to\R^q$ be bounded, and let
$K=\bigcap_{D\in\mathcal D}\overline{u(D\cap G)}$\cfadd{def:filter} \cfload.
Then
\cfadd{def:late}%
\begin{enumerate}[label=(\roman*),ref=\roman*]
\item\llabel{it:cluster-exists}
it holds that $K\ne\emptyset$,
\item\llabel{it:cluster-compact}
it holds that $K$ is compact,
\item\llabel{it:cluster-recur}
it holds for all open $V\subseteq\R^q$ with $K\cap V\ne\emptyset$
that $u^{-1}(V)$ is recurrent on $\mathcal D$,
and
\item\llabel{it:cluster-limit}
it holds for all $v\in\R^q$ with $K=\blockset{v}$ that $u\filterto{\mathcal D} v$.
\end{enumerate}
\cfout
\end{athm}
\begin{aproof}
Throughout this proof for every $D\in\mathcal D$ let $L_D=\overline{u(D\cap G)}$ \cfload.
\argument{the Heine--Borel theorem; the assumption that $u$ is bounded;
the assumption that $G\in\mathcal D$;
the assumption that $\mathcal D$ is a time filter on $J$}{
that $L_G$ is compact and that for all nonempty finite
$\mathcal E\subseteq\mathcal D$ it holds that
\begin{equation}\llabel{eq:cluster-finite}
 \emptyset\ne u\blockparen[\bigg]{G\cap\bigcap_{D\in\mathcal E}D}
 \subseteq\bigcap_{D\in\mathcal E}L_D\subseteq L_G\dott
\end{equation}}
\argument{\cref{eq:cluster-finite}; the fact that $L_G$ is compact;
the fact that for all $D\in\mathcal D$ it holds that $L_D$ is closed;
the fact that $K=\bigcap_{D\in\mathcal D}L_D$;
the finite intersection property for compact spaces}{
that $K$ is nonempty and compact and that for all open $V\subseteq\R^q$
with $K\subseteq V$ there exists a nonempty finite $\mathcal E\subseteq\mathcal D$
such that $\bigcap_{D\in\mathcal E}L_D\subseteq V$\dott}
\argument{the fact that for all $D\in\mathcal D$ it holds that
$K\subseteq L_D$ and $L_D=\overline{u(D\cap G)}$}{
that for all open $V\subseteq\R^q$ and all $D\in\mathcal D$ with
$V\cap K\ne\emptyset$ it holds that $D\cap u^{-1}(V)\ne\emptyset$\dott}
\argument{the fact that for all $H\in\Power{J}$ with $J\backslash H\in\mathcal D$
there exists $D\in\mathcal D$ such that $D\cap H=\emptyset$;
the fact that for all open $V\subseteq\R^q$ and all $D\in\mathcal D$
with $V\cap K\ne\emptyset$ it holds that $D\cap u^{-1}(V)\ne\emptyset$}{
that for all open $V\subseteq\R^q$ with $V\cap K\ne\emptyset$
it holds that $u^{-1}(V)$ is recurrent on $\mathcal D$\cfadd{def:late}\dott}
\argument{\cref{eq:cluster-finite};
the fact that for all open $V\subseteq\R^q$ with $K\subseteq V$
there exists a nonempty finite $\mathcal E\subseteq\mathcal D$ such that
$\bigcap_{D\in\mathcal E}L_D\subseteq V$;
the assumption that $\mathcal D$ is a time filter on $J$}{
that for all open $V\subseteq\R^q$ with $K\subseteq V$ it holds that
$u^{-1}(V)\in\mathcal D$\dott}
\argument{the fact that for all open $V\subseteq\R^q$ with $K\subseteq V$
it holds that $u^{-1}(V)\in\mathcal D$;
the fact that for all $v\in\R^q$, $\varepsilon\in(0,\infty)$ it holds that
$\blockset{y\in\R^q\colon\abs{y-v}<\varepsilon}$ is open and that
$v\in\blockset{y\in\R^q\colon\abs{y-v}<\varepsilon}$}{
that for all $v\in\R^q$ with $K=\blockset{v}$ it holds that
$u\filterto{\mathcal D} v$\cfadd{def:late}\dott}
\end{aproof}

\begin{athm}{lemma}{lem:observation}
Let $\mathcal S$ be an o-minimal structure, let $m\in\N\cup\blockset{0}$, $q\in\N$,
let $J\subseteq\R$ be a nonempty open interval, let $\mathcal D\subseteq\Power{J}$ be a time
filter on $J$, let $b\colon J\to\R^m$ have complete open type on $\mathcal D$,
let $U\subseteq\R^m$ be definable with $b^{-1}(U)\in\mathcal D$,
and let $f\colon U\to\R^q$ be bounded and definable%
\cfadd{definition:o-minimal-structure}\cfadd{definition:definable-function}%
\cfadd{def:filter}\cfadd{def:base}\cfadd{def:point} \cfload.
Then there exists $v\in\R^q$ such that $f\circ(b|_{b^{-1}(U)})\filterto{\mathcal D} v$\cfadd{def:late} \cfout.
\end{athm}
\begin{aproof}
Throughout this proof let $G=b^{-1}(U)$, let $u=f\circ(b|_{G})$, and let
$K=\bigcap_{D\in\mathcal D}\overline{u(D\cap G)}$ \cfload.
\argument{\cref{lem:compact-filter.it:cluster-exists,lem:compact-filter.it:cluster-recur} of \cref{lem:compact-filter};
the assumption that $\mathcal D$ is a time filter on $J$;
the assumption that $b^{-1}(U)\in\mathcal D$;
the fact that $G=b^{-1}(U)$;
the fact that $u=f\circ(b|_G)$;
the fact that $K=\bigcap_{D\in\mathcal D}\overline{u(D\cap G)}$;
the fact that $u(G)\subseteq f(U)$; the assumption that $f$ is bounded}{
that there exists $v\in K$ such that for all $\varepsilon\in(0,\infty)$
it holds that $\blockset{t\in b^{-1}(U)\colon\abs{f(b(t))-v}<\varepsilon}$
is recurrent on $\mathcal D$\cfadd{def:late}\dott}
In the following for every $\varepsilon\in(0,\infty)$ let
$B_\varepsilon=\blockset{y\in\R^q\colon\abs{y-v}<\varepsilon}$ \cfload.
\argument{the assumption that $U$ and $f$ are definable;
the fact that for all $\varepsilon\in(0,\infty)$ it holds that $B_\varepsilon$ is definable;
the fact that $G=b^{-1}(U)$; the fact that $u=f\circ(b|_G)$}{
that for all $\varepsilon\in(0,\infty)$ it holds that
$f^{-1}(B_\varepsilon)$ is definable and that
$u^{-1}(B_\varepsilon)=b^{-1}(f^{-1}(B_\varepsilon))$\dott}
\argument{the assumption that $b$ has complete open type on $\mathcal D$;
the fact that for all $\varepsilon\in(0,\infty)$ it holds that
$f^{-1}(B_\varepsilon)$ is definable and that
$u^{-1}(B_\varepsilon)=b^{-1}(f^{-1}(B_\varepsilon))$}{
that for all $\varepsilon\in(0,\infty)$ it holds that
\begin{equation}\llabel{eq:observation-decision}
 (u^{-1}(B_\varepsilon)\in\mathcal D)\lor
 (J\backslash u^{-1}(B_\varepsilon)\in\mathcal D)\dott
\end{equation}}
\argument{\cref{eq:observation-decision};
the fact that for all $\varepsilon\in(0,\infty)$ it holds that
$u^{-1}(B_\varepsilon)$ is recurrent on $\mathcal D$;
the fact that for all $\varepsilon\in(0,\infty)$ it holds that
$B_\varepsilon=\blockset{y\in\R^q\colon\abs{y-v}<\varepsilon}$;
the fact that $u=f\circ(b|_{b^{-1}(U)})$}{
that $f\circ(b|_{b^{-1}(U)})\filterto{\mathcal D} v$\dott}
\end{aproof}

\begin{athm}{lemma}{lem:block-limit}
Let $J\subseteq\R$ be a nonempty open interval, let
$\mathcal D\subseteq\Power{J}$ be a time filter on $J$,
let $G\in\mathcal D$, $q\in\N$, $c\in[0,\infty)$,
let $W\colon G\to\R$ and $u\colon G\to\R^q$ be bounded,
assume for all $D\in\mathcal D$, $E_1,E_2\in\Power{J}$ with the property that
$E_1$ and $E_2$ are recurrent on $\mathcal D$ that
\begin{equation}\llabel{eq:block-visits}
 \exists\,s,t\in D\colon
 (s<t)\land([s,t]\subseteq D)\land(s\in E_1)\land(t\in E_2),
\end{equation}
and assume for all $\varepsilon\in(0,\infty)$ that
\begin{equation}\llabel{eq:block-cost}
 \begin{gathered}
 \exists\,D\in\blockset{D'\in\mathcal D\colon D'\subseteq G}\colon
 \forall\,\blockparen{s,t}\in\blockset{\blockparen{a,b}\in D^2\colon(a\le b)\land([a,b]\subseteq D)}\colon\\
 W(t)-W(s)\le\varepsilon-c\operatorname{diam}(u([s,t]))%
 \cfadd{def:filter}\cfadd{def:late}\ifnocf.
 \end{gathered}
\end{equation}
\cfload[.]
Then there exist $a\in\R$, $v\in\R^q$ such that
\begin{enumerate}[label=(\roman*),ref=\roman*]
\item\llabel{it:block-limit-energy}
it holds that $W\filterto{\mathcal D} a$
and
\item\llabel{it:block-limit-profile}
it holds that $cu\filterto{\mathcal D} v$\cfadd{def:late}.
\end{enumerate}
\cfout
\end{athm}
\begin{aproof}
Throughout this proof let $f\colon G\to\R^{1+q}$ satisfy for all $t\in G$
that $f(t)=\blockparen{W(t),cu(t)}$, let
$K=\bigcap_{D\in\mathcal D}\overline{f(D\cap G)}$, and let
$E\colon\R^{1+q}\times(0,\infty)\to\Power{G}$ satisfy for all
$z\in\R^{1+q}$, $\varepsilon\in(0,\infty)$ that
$E(z,\varepsilon)=\blockset{t\in G\colon\abs{f(t)-z}<\varepsilon}$ \cfload.
\argument{\cref{lem:compact-filter.it:cluster-exists,lem:compact-filter.it:cluster-recur} of \cref{lem:compact-filter};
the assumption that $\mathcal D$ is a time filter on $J$;
the assumption that $G\in\mathcal D$;
the assumption that $W$ and $u$ are bounded;
the fact that for all $t\in G$ it holds that $f(t)=\blockparen{W(t),cu(t)}$;
the fact that $K=\bigcap_{D\in\mathcal D}\overline{f(D\cap G)}$;
the fact that for all $z\in\R^{1+q}$, $\varepsilon\in(0,\infty)$ it holds that
$E(z,\varepsilon)=\blockset{t\in G\colon\abs{f(t)-z}<\varepsilon}$}{
that $K$ is nonempty and that for all $z\in K$, $\varepsilon\in(0,\infty)$
it holds that $E(z,\varepsilon)$ is recurrent on $\mathcal D$\cfadd{def:late}\dott}
In the following let $\blockparen{a,v},\blockparen{b,w}\in K$, $\varepsilon\in(0,\infty)$.
\argument{\cref{eq:block-cost}}{
that there exists $D\in\mathcal D$ with $D\subseteq G$
such that for all $s,t\in D$ with $s\le t$ and $[s,t]\subseteq D$ it holds that
$W(t)-W(s)\le\varepsilon-c\operatorname{diam}(u([s,t]))$\dott}
\argument{\cref{eq:block-visits}; the fact that $D\in\mathcal D$;
the fact that for all $z\in\blockset{\blockparen{a,v},\blockparen{b,w}}$ it holds that
$E(z,\varepsilon)$ is recurrent on $\mathcal D$}{
that there exist $s,t\in D$ with $s<t$ and $[s,t]\subseteq D$ such that
$s\in E(\blockparen{a,v},\varepsilon)$ and $t\in E(\blockparen{b,w},\varepsilon)$\dott}
\argument{the fact that $s,t\in D$; the fact that $[s,t]\subseteq D$;
the fact that $W(t)-W(s)\le\varepsilon-c\operatorname{diam}(u([s,t]))$;
the fact that $\abs{u(t)-u(s)}\le\operatorname{diam}(u([s,t]))$;
the assumption that $c\ge0$}{
that
\begin{equation}\llabel{eq:ordered-cost}
 W(t)-W(s)+c\abs{u(t)-u(s)}
 \le W(t)-W(s)+c\operatorname{diam}(u([s,t]))\le\varepsilon\dott
\end{equation}}
\argument{\cref{eq:ordered-cost}; the triangle inequality;
the fact that $\max\blockset{\abs{W(s)-a},\abs{cu(s)-v},\abs{W(t)-b},\abs{cu(t)-w}}<\varepsilon$}{
that for all $\blockparen{a,v},\blockparen{b,w}\in K$, $\varepsilon\in(0,\infty)$ it holds that
\begin{equation}\llabel{eq:cluster-cost}
 b-a+\abs{v-w}\le5\varepsilon\dott
\end{equation}}
\argument{\cref{eq:cluster-cost};
the fact that for all $\blockparen{a,v},\blockparen{b,w}\in K$ it holds that
$\max\blockset{b-a,a-b}+\abs{v-w}=\abs{b-a}+\abs{v-w}$;
the Archimedean property of $\R$}{
that for all $\blockparen{a,v},\blockparen{b,w}\in K$ it holds that $\abs{b-a}+\abs{v-w}=0$\dott}
\argument{the fact that $K\ne\emptyset$;
the fact that for all $\blockparen{a,v},\blockparen{b,w}\in K$ it holds that $\abs{b-a}+\abs{v-w}=0$}{
that there exists $\blockparen{\alpha,\zeta}\in K$ such that $K=\blockset{\blockparen{\alpha,\zeta}}$\dott}
\argument{\cref{lem:compact-filter.it:cluster-limit} of \cref{lem:compact-filter};
the assumption that $\mathcal D$ is a time filter on $J$;
the assumption that $G\in\mathcal D$; the fact that $f$ is bounded;
the fact that $K=\bigcap_{D\in\mathcal D}\overline{f(D\cap G)}=\blockset{\blockparen{\alpha,\zeta}}$}{
that $f\filterto{\mathcal D}\blockparen{\alpha,\zeta}$\dott}
\argument{the fact that $f\filterto{\mathcal D}\blockparen{\alpha,\zeta}$;
the fact that for all $t\in G$ it holds that
$\max\blockset{\abs{W(t)-\alpha},\abs{cu(t)-\zeta}}\le\abs{f(t)-\blockparen{\alpha,\zeta}}$}{
that $W\filterto{\mathcal D}\alpha$ and $cu\filterto{\mathcal D}\zeta$\dott}
\end{aproof}

\begin{athm}{setting}{set:failure}
Assume \cref{set:reference}, let $A\subseteq\R^d$ be definable\cfadd{definition:definable-function},
let $\mathcal D\subseteq\Power{J}$ be a time filter on $J$ with unbounded alternation for $A$ along $x$,
assume $\mathcal F\subseteq\mathcal D$,
and assume for all $\mathcal G\subseteq\Power{J}$ with
$\mathcal D\subseteq\mathcal G$ and with the property that $\mathcal G$ is a time
filter on $J$ with unbounded alternation for $A$ along $x$ that
$\mathcal G=\mathcal D$\cfadd{def:unbounded}\cfadd{def:filter} \cfload.
\end{athm}

\subsection{Minimal graphs on alternating blocks}\label{nri:s2:section}

\begin{athm}{lemma}{lem:graph-extension}
Let $\mathcal S$ be an o-minimal structure, let $n\in\N\cup\blockset{0}$,
$q\in\N$, let $E\subseteq\R^n$ be nonempty
and definable, and let $f=\blockparen{f_i}_{i=1}^q\colon E\to\R^q$ be definable and Lipschitz continuous%
\cfadd{definition:definable-function}\cfadd{def:point}\cfadd{def:euclidean}%
\cfadd{definition:o-minimal-structure} \cfload.
Then there exists a definable Lipschitz continuous $H\colon\R^n\to\R^q$
such that $H|_E=f$ \cfout.
\end{athm}
\begin{aproof}
Throughout this proof let $L\in(0,\infty)$ satisfy for all $u,v\in E$
that $\abs{f(u)-f(v)}\le L\abs{u-v}$ and let $v_0\in E$ \cfload.
\argument{the triangle inequality; the fact that for all $u\in E$
 it holds that $\abs{f(u)-f(v_0)}\le L\abs{u-v_0}$;
 the fact that for all $a\in\R^q$, $i\in\blockset{1,2,\ldots,q}$ it holds
 that $\abs{a_i}\le\abs a$}{
 that for all $z\in\R^n$, $i\in\blockset{1,2,\ldots,q}$ it holds that
 \begin{equation}\llabel{eq:graph-inf}
 f_i(v_0)-L\abs{z-v_0}
 \le\inf\nolimits_{u\in E}\blockparen{f_i(u)+L\abs{z-u}}
 \le f_i(v_0)+L\abs{z-v_0}\dott
\end{equation}
}%
In the following let $H=\blockparen{H_i}_{i=1}^q\colon\R^n\to\R^q$ satisfy for all $z\in\R^n$,
$i\in\blockset{1,2,\ldots,q}$ that $H_i(z)=\inf_{u\in E}\blockparen{f_i(u)+L\abs{z-u}}$
\cfload\ (cf. \cite[Theorem~1, page~838]{McShane1934}).
\argument{\cref{eq:graph-inf}; the greatest lower bound property of $\R$;
 the fact that for all $z\in\R^n$, $i\in\blockset{1,2,\ldots,q}$ it holds that
 $H_i(z)=\inf_{u\in E}\blockparen{f_i(u)+L\abs{z-u}}$}{
 that for all $z\in\R^n$, $i\in\blockset{1,2,\ldots,q}$, $c\in\R$ it holds that
 \begin{equation}\llabel{eq:extension-sublevel}
 H_i(z)<c\iff(\exists\,u\in E\colon f_i(u)+L\abs{z-u}<c)\dott
\end{equation}
}%
\argument{\cref{eq:extension-sublevel};
 the assumption that $E$ and $f$ are definable;
 the fact that for all $r,s\in\R$ it holds that
 $(r=s)\iff(\forall\,c\in\R\colon ((r<c)\iff(s<c)))$}{
 that $H$ is definable\dott}
\argument{the greatest lower bound property of $\R$;
 the fact that for all $z,u\in E$, $i\in\blockset{1,2,\ldots,q}$
 it holds that $f_i(z)\le f_i(u)+L\abs{z-u}$;
 the fact that for all $z\in E$, $i\in\blockset{1,2,\ldots,q}$ it holds that
 $H_i(z)=\inf_{u\in E}\blockparen{f_i(u)+L\abs{z-u}}$}{
 that $H|_E=f$\dott}
\argument{the triangle inequality;
 the fact that for all $z\in\R^n$, $u\in E$, $i\in\blockset{1,2,\ldots,q}$
 it holds that $H_i(z)\le f_i(u)+L\abs{z-u}$}{
 that for all $z,y\in\R^n$, $u\in E$, $i\in\blockset{1,2,\ldots,q}$ it holds
 that $H_i(z)-L\abs{z-y}\le f_i(u)+L\abs{y-u}$\dott}
\argument{the greatest lower bound property of $\R$;
 the fact that for all $z,y\in\R^n$, $u\in E$, $i\in\blockset{1,2,\ldots,q}$
 it holds that $H_i(z)-L\abs{z-y}\le f_i(u)+L\abs{y-u}$;
 the fact that for all $y\in\R^n$, $i\in\blockset{1,2,\ldots,q}$ it holds that
 $H_i(y)=\inf_{u\in E}\blockparen{f_i(u)+L\abs{y-u}}$;
 the fact that for all $z,y\in\R^n$ it holds that $\abs{z-y}=\abs{y-z}$}{
 that for all $z,y\in\R^n$, $i\in\blockset{1,2,\ldots,q}$ it holds that
 $\abs{H_i(z)-H_i(y)}\le L\abs{z-y}$\dott}
\argument{the fact that for all $z,y\in\R^n$, $i\in\blockset{1,2,\ldots,q}$
 it holds that $\abs{H_i(z)-H_i(y)}\le L\abs{z-y}$;
 the fact that for all $a\in\R^q$ it holds that
 $\abs{a}^2=\sum_{i=1}^q(a_i)^2$}{
 that for all $z,y\in\R^n$ it holds that
 $\abs{H(z)-H(y)}\le\sqrt q L\abs{z-y}$\dott}
\end{aproof}

\begin{athm}{lemma}{lem:graph-arc}
Let $\mathcal S$ be an o-minimal structure, let $m\in\N\cup\blockset{0}$,
$A\in[0,\infty)$, let $\alpha\in C([0,1],\R^m)$,
$g\in C([0,1],\R)$ be definable with
$\operatorname{length}(\alpha)<\infty$, and assume for all
$t\in(0,1)$ with the property that $\alpha$ and $g$ are differentiable
at $t$ that $\abs{g'(t)}\le A\abs{\alpha'(t)}$%
\cfadd{definition:o-minimal-structure}\cfadd{definition:definable-function}%
\cfadd{def:point} \cfload.
Then $\abs{g(1)-g(0)}\le A\operatorname{length}(\alpha)$ \cfout.
\end{athm}
\begin{aproof}
\argument{the assumption that $\alpha$ and $g$ are definable;
 the $C^1$ cell decomposition theorem \cite{vdD}}{
 that there exist $r\in\N$, $\blockparen{t_a}_{a=0}^r\in[0,1]^{r+1}$ with
 $0=t_0<t_1<\cdots<t_r=1$ such that for all $a\in\blockset{1,2,\ldots,r}$
 it holds that $\alpha|_{(t_{a-1},t_a)}\in C^1((t_{a-1},t_a),\R^m)$ and
 $g|_{(t_{a-1},t_a)}\in C^1((t_{a-1},t_a),\R)$\dott}
\argument{the fundamental theorem of calculus;
 the assumption that for all $t\in(0,1)$ with the property that
 $\alpha$ and $g$ are differentiable at $t$ it holds that
 $\abs{g'(t)}\le A\abs{\alpha'(t)}$;
 the fact that for all $a\in\blockset{1,2,\ldots,r}$ it holds that
 $\alpha|_{(t_{a-1},t_a)}\in C^1((t_{a-1},t_a),\R^m)$ and
 $g|_{(t_{a-1},t_a)}\in C^1((t_{a-1},t_a),\R)$;
 the arc length formula}{
 that for all $a\in\blockset{1,2,\ldots,r}$, $s,t\in(t_{a-1},t_a)$
 with $s<t$ it holds that
 \begin{equation}\llabel{eq:graph-path}
 \abs{g(t)-g(s)}\le A\int_s^t\abs{\alpha'(\tau)}\dd\tau
 \le A\operatorname{length}(\alpha|_{[t_{a-1},t_a]})\dott
 \end{equation}}
\argument{\cref{eq:graph-path}; the assumption that $g$ is continuous
 on $[0,1]$}{
 that for all $a\in\blockset{1,2,\ldots,r}$ it holds that
 $\abs{g(t_a)-g(t_{a-1})}\le A\operatorname{length}(\alpha|_{[t_{a-1},t_a]})$\dott}
\argument{the triangle inequality;
 the fact that for all $a\in\blockset{1,2,\ldots,r}$ it holds that
 $\abs{g(t_a)-g(t_{a-1})}\le A\operatorname{length}(\alpha|_{[t_{a-1},t_a]})$;
 the fact that $\sum_{a=1}^r\operatorname{length}(\alpha|_{[t_{a-1},t_a]})
 =\operatorname{length}(\alpha)$}{
 that
 \begin{equation}\llabel{eq:graph-path-sum}
 \abs{g(1)-g(0)}
 \le\sum_{a=1}^r\abs{g(t_a)-g(t_{a-1})}
 \le A\operatorname{length}(\alpha)\dott
 \end{equation}}
\end{aproof}

\begin{athm}{lemma}{pre:cover}
Let $\mathcal S$ be an o-minimal structure, let $n\in\N$,
$j\in\N\cup\blockset{0}$, let $S\subseteq\R^n$ be definable,
and assume $\dim S\le j<n$%
\cfadd{def:point}\cfadd{def:dimension}\cfadd{definition:o-minimal-structure}\cfadd{definition:definable-function} \cfload.
Then there exist $p\in\N$, $\blockparen{R_i}_{i=1}^p\in\mathrm O(n)^p$,
and definable Lipschitz continuous
$h_i\colon\R^j\to\R^{n-j}$, $i\in\blockset{1,2,\ldots,p}$, such that
\begin{equation}\llabel{eq:graph-cover}
 S\subseteq\bigcup_{i=1}^{p}R_i^{\mathsf T}\operatorname{Graph}(h_i)\ifnocf.
\end{equation}
\cfout[.]
\end{athm}
\begin{aproof}
Throughout this proof let $\mathcal U_0=\blockset{\R^0}$,
for every $d\in\N$ let
$\mathcal U_d=\blockset{D\in\mathcal S_d\colon D\text{ is nonempty and open}}$,
and for every $i\in\blockset{0,1,\ldots,n}$ let
$\pi_i\colon\R^n\to\R^i$ satisfy for all $\blockparen{u,v}\in\R^i\times\R^{n-i}$
that $\pi_i(u,v)=u$ \cfload.
In the following for every $d\in\N$, $\mathcal A\in\Power{\Power{\R^d}}$ let
$\mathcal F_d(\mathcal A)\subseteq\Power{\R^d}$ satisfy for all $Y\in\Power{\R^d}$ that
\begin{equation}\llabel{eq:cover-finite}
 Y\in\mathcal F_d(\mathcal A)\iff
 \exists\,\mathcal B\subseteq\mathcal A\colon
 \blockparen{\#\mathcal B<\infty}\land\blockparen[\big]{Y=\bigcup_{X\in\mathcal B}X}
\end{equation}
and let $\mathcal D_d(\mathcal A)\subseteq\Power{\R^d}$ satisfy for all $W\in\Power{\R^d}$ that
\begin{equation}\llabel{eq:cover-dense}
 W\in\mathcal D_d(\mathcal A)\iff
 \exists\,Y\in\mathcal F_d(\mathcal A)\colon Y\subseteq W\subseteq\overline Y\ifnocf.
\end{equation}
\cfload[.]
\argument{the fact that for all $d\in\N$, $X,Y\in\Power{\R^d}$ with
 $X\subseteq\overline Y$ it holds that $\overline X\subseteq\overline Y$;
 the fact that for all $d\in\N$, $\mathcal E\in\Power{\Power{\Power{\R^d}}}$
 with $\#\mathcal E<\infty$ and $\forall\,X\in\mathcal E\colon\#X<\infty$
 it holds that $\#\bigcup_{X\in\mathcal E}X<\infty$}{
 that for all $d\in\N$, $\mathcal A,\mathcal B\in\Power{\Power{\R^d}}$
 with $\mathcal B\subseteq\mathcal D_d(\mathcal A)$ it holds that
 \begin{equation}\llabel{eq:cover-refine}
 \mathcal D_d(\mathcal B)\subseteq\mathcal D_d(\mathcal A)\dott
 \end{equation}}

In the following for every $r\in\N$, $D\in\bigcup_{d=0}^\infty\mathcal U_d$ let
$\mathcal J(D,r)=\blockset{f\in C^1(D,\R^r)\colon f\text{ is definable}}$ \cfload.
In the following let $d,r\in\N$, $\mathcal A\in\Power{\mathcal S_{d+r}}$
satisfy $\#\mathcal A<\infty$ and assume for all $A\in\mathcal A$, $x\in\R^d$ that
$\#\blockset{v\in\R^r\colon\blockparen{x,v}\in A}<\infty$ \cfload.
\argument{the assumption that for all $A\in\mathcal A$, $x\in\R^d$ it holds that
 $\#\blockset{v\in\R^r\colon\blockparen{x,v}\in A}<\infty$}{
 that for all $A\in\mathcal A$, $x\in\R^d$, $i\in\N\cap[1,r]$ it holds that
 \begin{equation}\llabel{eq:cover-no-band}
 \operatorname{int}\blockparen[\big]{\blockset{t\in\R\colon\exists\,v\in\R^r\colon
 \blockparen{\blockparen{x,v}\in A}\land\blockparen{v_i=t}}}=\emptyset\dott
 \end{equation}}
\argument{\cref{eq:cover-no-band}; the fact that $\#\mathcal A<\infty$;
 the fact that for all $A\in\mathcal A$ it holds that $A$ is definable;
 the cylindrical $C^1$ cell decomposition theorem \cite{vdD};
 the o-minimal dimension theorem}{
 that for all $d,r\in\N$, $\mathcal A\in\Power{\mathcal S_{d+r}}$
 with $\#\mathcal A<\infty$ and $\forall\,A\in\mathcal A\colon\forall\,x\in\R^d\colon
 \#\blockset{v\in\R^r\colon\blockparen{x,v}\in A}<\infty$
 there exists $\mathcal E\subseteq\mathcal U_d$ with $\#\mathcal E<\infty$ and
 $\dim(\R^d\backslash\bigcup_{D\in\mathcal E}D)<d$ such that for all
 $D\in\mathcal E$, $A\in\mathcal A$ there exists $\mathcal I\subseteq\mathcal J(D,r)$
 such that
 \begin{equation}\llabel{eq:cover-finite-sheets}
 \#\mathcal I<\infty
 \qquad\text{and}\qquad
 A\cap(D\times\R^r)=\bigcup_{\eta\in\mathcal I}\operatorname{Graph}(\eta)\dott
 \end{equation}}

In the following let $\Sigma=\blockset{-1,1}$ and let
$\iota\colon\R^\Sigma\to\R^2$ satisfy for all $a\in\R^\Sigma$ that
$\iota(a)=\blockparen{a_{-1},a_1}$ \cfload.
In the following for every $J\in\Power{\Sigma}$,
$h=\blockparen{h_s}_{s\in\Sigma}\in
\bigcup_{d=1}^\infty\bigcup_{D\in\mathcal U_d}\mathcal J(D,1)^\Sigma$,
$X\in\Power{\operatorname{dom}(h_1)}$ let
$\mathfrak b(X,J,h)=\blockset{\blockparen{x,t}\in X\times\R\colon
\forall\,s\in J\colon st<h_s(x)}$ \cfload.
In the following for every $d\in\N$, $W\in\mathcal U_{d+1}$ let
$\mathcal B_d(W)\subseteq
\bigcup_{D\in\mathcal U_d}\blockparen{\blockset{D}\times\Power{\Sigma}\times\mathcal J(D,1)^\Sigma}$
satisfy for all $D\in\mathcal U_d$, $J\in\Power{\Sigma}$, $h\in\mathcal J(D,1)^\Sigma$ that
\begin{equation}\llabel{eq:cover-band-family}
 \begin{aligned}
 \blockparen{D,J,h}\in\mathcal B_d(W)\iff{}&
 \blockparen{\mathfrak b(D,J,h)\subseteq W}\\
 &{}\land\blockparen{\forall\,x\in D\colon\exists\,t\in\R\colon
 \blockparen{x,t}\in\mathfrak b(D,J,h)}\\
 &{}\land\blockparen{\forall\,s\in J\colon\forall\,x\in D\colon
 \blockparen{x,sh_s(x)}\in\partial W}\ifnocf.
 \end{aligned}
\end{equation}
\cfload[.]
In the following for every $d\in\N$, $W\in\mathcal U_{d+1}$, $x\in\R^d$ let
$\omega_d(W,x)=\blockset{t\in\R\colon\blockparen{x,t}\in W}$ \cfload.
In the following for every $d\in\N$, $W\in\mathcal U_{d+1}$, $J\in\Power{\Sigma}$ let
$\mathcal K_{d,J}(W)\subseteq\R^d\times\R^2$ satisfy for all $x\in\R^d$, $a\in\R^\Sigma$ that
\begin{equation}\llabel{eq:cover-endpoint-data}
 \begin{aligned}
 \blockparen{x,\iota(a)}\in\mathcal K_{d,J}(W)\iff{}&
 \blockparen{\forall\,s\in\Sigma\backslash J\colon a_s=0}
 \land\blockparen{\forall\,s\in J\colon sa_s\in\partial\omega_d(W,x)}\\
 &{}\land\blockparen{\emptyset\ne\blockset{t\in\R\colon\forall\,s\in J\colon st<a_s}\subseteq\omega_d(W,x)}\ifnocf.
 \end{aligned}
\end{equation}
\cfload[.]
\argument{the fact that for all $d\in\N$, $W\in\mathcal U_{d+1}$ it holds that $W$ is definable;
 the fact that $\iota$ is linear and bijective;
 the fact that for all $d\in\N$, $W\in\mathcal U_{d+1}$, $x\in\R^d$
 it holds that $\omega_d(W,x)$ is open and that $\#\partial\omega_d(W,x)<\infty$;
 the interval decomposition theorem for open subsets of $\R$}{
 that for all $d\in\N$, $W\in\mathcal U_{d+1}$, $J\in\Power{\Sigma}$, $x\in\R^d$ it holds that
 \begin{equation}\llabel{eq:cover-endpoints-finite}
 \mathcal K_{d,J}(W)\in\mathcal S_{d+2}
 \qquad\text{and}\qquad
 \#\blockset{v\in\R^2\colon\blockparen{x,v}\in\mathcal K_{d,J}(W)}<\infty
 \end{equation}
 and that for all $d\in\N$, $W\in\mathcal U_{d+1}$, $x\in\R^d$, $t\in\omega_d(W,x)$
 there exist $J\subseteq\Sigma$ and $a\in\R^\Sigma$ such that
 \begin{equation}\llabel{eq:cover-endpoint-test}
 \blockparen{x,\iota(a)}\in\mathcal K_{d,J}(W)
 \qquad\text{and}\qquad
 \forall\,s\in J\colon st<a_s\dott
 \end{equation}}
\argument{\cref{eq:cover-endpoints-finite,eq:cover-endpoint-test,eq:cover-finite-sheets};
 the fact that $\#\Power{\Sigma}=4$; the fact that $\iota$ is linear and bijective;
 the fact that for all $d\in\N$, $W\in\mathcal U_{d+1}$, $x\in\R^d$,
 $t\in\partial\omega_d(W,x)$ it holds that $\blockparen{x,t}\in\partial W$}{
 that for all $d\in\N$, $W\in\mathcal U_{d+1}$ there exist
 $\mathcal E\subseteq\mathcal U_d$ and $\mathcal A\subseteq\mathcal B_d(W)$ with
 $\#\mathcal E+\#\mathcal A<\infty$ and
 $\dim(\R^d\backslash\bigcup_{D\in\mathcal E}D)<d$ such that
 for all $D\in\mathcal E$ it holds that
 \begin{equation}\llabel{eq:cover-fibers}
 W\cap(D\times\R)=
 \bigcup_{\substack{\blockparen{X,J,h}\in\mathcal A\\X=D}}\mathfrak b(X,J,h)\dott
 \end{equation}}
\argument{\cref{eq:cover-fibers}; the o-minimal dimension theorem \cite{vdD};
 the fact that for all $d\in\N$ and all open $V\subseteq\R^{d+1}$
 it holds that $\blockset{x\in\R^d\colon\exists\,t\in\R\colon
 \blockparen{x,t}\in V}$ is open}{
 that for all $d\in\N$, $W\in\mathcal U_{d+1}$ there exists
 $\mathcal A\subseteq\mathcal B_d(W)$ such that
 \begin{equation}\llabel{eq:cover-bands-dense}
 \#\mathcal A<\infty
 \qquad\text{and}\qquad
 W\subseteq\overline{\bigcup_{\blockparen{D,J,h}\in\mathcal A}\mathfrak b(D,J,h)}
 \end{equation}
 and that for all $d\in\N$, $W\in\mathcal U_{d+1}$,
 $\blockparen{D,J,h}\in\mathcal B_d(W)$, $X\in\Power{D}$ with $D\subseteq\overline X$
 it holds that
 \begin{equation}\llabel{eq:cover-band-density}
 \mathfrak b(D,J,h)\subseteq\overline{\mathfrak b(X,J,h)}\dott
 \end{equation}}

In the following for every $d\in\N$ let
$\mathcal H_d=\bigcup_{D\in\mathcal U_d}\mathcal J(D,1)$ and
for every $f\in\bigcup_{d=1}^\infty\mathcal H_d$ let $Z(f)=f^{-1}(\blockset{0})$ \cfload.
In the following for every $d\in\N$, $\Omega\in\mathcal U_d$ let
$\mathcal T_d(\Omega)\subseteq\mathcal U_d$ satisfy for all $W\in\mathcal U_d$ that
\begin{equation}\llabel{eq:cover-transverse}
 \begin{aligned}
 W\in\mathcal T_d(\Omega)\iff{}&
 \exists\,v\in\Omega\backslash\blockset{0}\colon
 \exists\,c\in(0,\infty)\colon\exists\,\mathcal Z\subseteq\mathcal H_d\colon\\
 &\blockparen{\#\mathcal Z<\infty}\land
 \blockparen[\big]{\partial W\subseteq\bigcup_{f\in\mathcal Z}Z(f)}\\
 &{}\land{}\blockparen{\forall\,f\in\mathcal Z\colon\forall\,z\in Z(f)\colon
 \abs{Df(z)v}\ge c\norm{Df(z)}>0}\ifnocf.
 \end{aligned}
\end{equation}
\cfload[.]
We claim that for all $d\in\N$, $\Omega\in\mathcal U_d$ it holds that
\begin{equation}\llabel{eq:cover-directions}
 \mathcal U_d\subseteq\mathcal D_d(\mathcal T_d(\Omega))\ifnocf.
\end{equation}
\cfload[.]
We now prove \cref{eq:cover-directions} by induction on $d\in\N$.
For the base case $d=1$:
\argument{the fact that for all $W\in\mathcal U_1$ it holds that $\#\partial W<\infty$;
 the fact that for all $a\in\R$ it holds that
 $Z(\R\ni t\mapsto t-a\in\R)=\blockset{a}$;
 the fact that for all $\Omega\in\mathcal U_1$ it holds that $\Omega\backslash\blockset{0}\ne\emptyset$}{
 that for all $\Omega\in\mathcal U_1$ it holds that
 \begin{equation}\llabel{eq:cover-direction-base}
 \mathcal U_1\subseteq\mathcal T_1(\Omega)\subseteq\mathcal D_1(\mathcal T_1(\Omega))\dott
 \end{equation}}
This proves \cref{eq:cover-directions} in the base case $d=1$.
For the induction step:
In the following let $k\in\N$, assume for all $\Lambda\in\mathcal U_k$ that
$\mathcal U_k\subseteq\mathcal D_k(\mathcal T_k(\Lambda))$, let
$\Omega,W\in\mathcal U_{k+1}$, $\blockparen{D,J,h}\in\mathcal B_k(W)$,
and let $L=\blockset{a\in\R^{k+1}\colon\abs a=1}$ \cfload.
\argument{the fact that for all $a,b\in L$ it holds that
 $\operatorname{int}(a^\perp\cup b^\perp)=\emptyset$;
 the fact that $\Omega$ is nonempty and open; the fact that $L\times L$ is compact;
 the fact that $\R^{k+1}\times\R^{k+1}\ni\blockparen{x,y}\mapsto x^{\mathsf T}y\in\R$
 is continuous; the Heine--Borel theorem}{
 that there exist $\delta\in(0,\infty)$ and
 $\mathcal V\subseteq\blockset{V\in\mathcal U_{k+1}\colon V\text{ is bounded}}$ with $\#\mathcal V<\infty$
 and $\forall\,V\in\mathcal V\colon\overline V\subseteq\Omega$
 such that for all $a,b\in L$ there exists $V\in\mathcal V$ such that
 \begin{equation}\llabel{eq:cover-normal-pairs}
 \inf_{v\in V}\min\blockset{\abs{a^{\mathsf T}v},\abs{b^{\mathsf T}v}}>\delta\dott
 \end{equation}}
In the following for every $s\in\Sigma$ let $q_s\in\mathcal J(D\times\R,1)$
satisfy for all $\blockparen{x,t}\in D\times\R$ that $q_s(x,t)=st-h_s(x)$
and let $\nu_s\colon D\to L$ satisfy for all $x\in D$ that
$\nu_s(x)=\nabla q_s(x,0)/\abs{\nabla q_s(x,0)}$ \cfload.
In the following for every $V\in\mathcal V$ let
$\Lambda_V=\blockset{u\in\R^k\colon\exists\,t\in\R\colon\blockparen{u,t}\in V}$
and let $G_V=\blockset{x\in D\colon\forall\,s\in\Sigma\colon
\inf_{v\in V}\abs{v^{\mathsf T}\nu_s(x)}>\delta}$ \cfload.
\argument{\cref{eq:cover-normal-pairs};
 the Cauchy--Schwarz inequality;
 the fact that for all $V\in\mathcal V$, $a,b\in L$, $v\in V$ it holds that
 $\abs{\abs{a^{\mathsf T}v}-\abs{b^{\mathsf T}v}}\le\abs{a-b}\abs v$;
 the fact that for all $s\in\Sigma$ it holds that $\nu_s$ is continuous and definable;
 the fact that for all $V\in\mathcal V$ it holds that $V$ is bounded, open, and definable}{
 that $D=\bigcup_{V\in\mathcal V}G_V$, that for all $V\in\mathcal V$
 it holds that $\Lambda_V\in\mathcal U_k$, and that for all $V\in\mathcal V$
 with $G_V\ne\emptyset$ it holds that $G_V\in\mathcal U_k$\dott}
In the following let $V\in\mathcal V$, $X\in\mathcal T_k(\Lambda_V)$
satisfy $X\subseteq G_V$ \cfload.
\argument{the fact that $X\in\mathcal T_k(\Lambda_V)$;
 the fact that $\Lambda_V=\blockset{u\in\R^k\colon
 \exists\,t\in\R\colon\blockparen{u,t}\in V}$}{
 that there exist $\theta=\blockparen{u,b}\in V$, $c\in(0,\infty)$ and
 $\mathcal Z\subseteq\mathcal H_k$ with $u\ne0$, $\#\mathcal Z<\infty$,
 and $\partial X\subseteq\bigcup_{f\in\mathcal Z}Z(f)$ such that for all
 $f\in\mathcal Z$, $x\in Z(f)$ it holds that $\abs{Df(x)u}\ge c\norm{Df(x)}>0$\dott}
In the following for every $f\in\mathcal Z$ let
$\widetilde f\in\mathcal J(\operatorname{dom}(f)\times\R,1)$ satisfy for all
$\blockparen{x,t}\in\operatorname{dom}(f)\times\R$ that $\widetilde f(x,t)=f(x)$ \cfload.
\argument{the fact that $X$ is open; the fact that for all $s\in J$ it holds that
 $h_s$ is continuous on $X$;
 the fact that for all $x\in X$, $t\in\R$ it holds that
 $\blockparen{x,t}\in\mathfrak b(X,J,h)\iff
 \forall\,s\in J\colon q_s(x,t)<0$}{
 that
 \begin{equation}\llabel{eq:cover-sides}
 \partial \mathfrak b(X,J,h)\subseteq(\partial X\times\R)\cup\bigcup_{s\in J}Z(q_s|_{X\times\R})\dott
 \end{equation}}
\argument{the fact that $X\subseteq G_V$; the fact that $\theta\in V$;
 the fact that for all $s\in J$, $x\in X$, $t\in\R$ it holds that
 $\nabla q_s(x,t)=\nabla q_s(x,0)$}{
 that for all $s\in J$, $x\in X$, $t\in\R$ it holds that
 \begin{equation}\llabel{eq:cover-top-bottom}
 \abs{Dq_s(x,t)\theta}
 =\norm{Dq_s(x,t)}\abs{\theta^{\mathsf T}\nu_s(x)}
 >\delta\norm{Dq_s(x,t)}>0\dott
 \end{equation}}
\argument{\cref{eq:cover-top-bottom,eq:cover-sides};
 the fact that $\mathfrak b(X,J,h)\in\mathcal U_{k+1}$;
 the fact that $\#\mathcal Z<\infty$;
 the fact that $\theta\in\Omega\backslash\blockset{0}$;
 the fact that $\min\blockset{c,\delta}>0$;
 the fact that for all $f\in\mathcal Z$, $x\in Z(f)$, $t\in\R$ it holds that
 $\abs{D\widetilde f(x,t)\theta}=\abs{Df(x)u}\ge c\norm{D\widetilde f(x,t)}>0$;
 the fact that $\partial X\times\R\subseteq\bigcup_{f\in\mathcal Z}Z(\widetilde f)$}{
 that for all $V\in\mathcal V$, $X\in\mathcal T_k(\Lambda_V)$
 with $X\subseteq G_V$ it holds that
 \begin{equation}\llabel{eq:cover-band-direction}
 \mathfrak b(X,J,h)\in\mathcal T_{k+1}(\Omega)\dott
 \end{equation}}
\argument{\cref{eq:cover-band-direction,eq:cover-band-density};
 the assumption that for all $\Lambda\in\mathcal U_k$ it holds that
 $\mathcal U_k\subseteq\mathcal D_k(\mathcal T_k(\Lambda))$;
 the fact that $D=\bigcup_{V\in\mathcal V}G_V$;
 the fact that $\#\mathcal V<\infty$;
 the fact that for all $V\in\mathcal V$ with $G_V\ne\emptyset$ it holds that
 $G_V,\Lambda_V\in\mathcal U_k$}{
 that for all $\blockparen{D,J,h}\in\mathcal B_k(W)$ it holds that
 \begin{equation}\llabel{eq:cover-directed-band}
 \mathfrak b(D,J,h)\in\mathcal D_{k+1}(\mathcal T_{k+1}(\Omega))\dott
 \end{equation}}
\argument{\cref{eq:cover-directed-band,eq:cover-bands-dense,eq:cover-refine}}{
 that for all $\ell\in\N$ it holds that
 \begin{equation}\llabel{eq:cover-direction-step}
 \blockparen{\forall\,\Lambda\in\mathcal U_\ell\colon
 \mathcal U_\ell\subseteq\mathcal D_\ell(\mathcal T_\ell(\Lambda))}
 \Longrightarrow
 \blockparen{\forall\,\Omega\in\mathcal U_{\ell+1}\colon
 \mathcal U_{\ell+1}\subseteq\mathcal D_{\ell+1}(\mathcal T_{\ell+1}(\Omega))}\dott
 \end{equation}}
\argument{\cref{eq:cover-direction-base}; \cref{eq:cover-direction-step};
 the induction theorem for consecutive integer intervals}{
 \cref{eq:cover-directions}\dott}

In the following for every $X\in\bigcup_{d=0}^\infty\Power{\R^d}$ let
$\mathcal C(X)=\blockset{\beta\in C([0,1],X)\colon\beta\text{ is definable}}$
and for every $\beta\in\bigcup_{d=0}^\infty\bigcup_{X\subseteq\R^d}\mathcal C(X)$ let
$\operatorname{Lip}(\beta)=\sup_{r,t\in[0,1],\,r<t}
\blockparen{\abs{\beta(t)-\beta(r)}/\blockparen{t-r}}$ \cfload.
In the following for every $d\in\N\cup\blockset{0}$ let
$\mathcal L_d\subseteq\mathcal U_d$ satisfy for all $X\in\mathcal U_d$ that
\begin{equation}\llabel{eq:cover-path-domains}
 \begin{aligned}
 X\in\mathcal L_d\iff{}&
 \exists\,M\in[1,\infty)\colon\forall\,x,y\in X\colon
 \exists\,\beta\in\mathcal C(X)\colon\\
 &\blockparen{\blockparen{\beta(0),\beta(1)}=\blockparen{x,y}}\land
 \blockparen{\operatorname{Lip}(\beta)\le M\abs{x-y}}\ifnocf.
 \end{aligned}
\end{equation}
\cfload[.]
\argument{the chain rule; \cref{lem:graph-arc};
 the fact that for all $d\in\N\cup\blockset{0}$, $X\in\mathcal U_d$, $\beta\in\mathcal C(X)$,
 $r,t\in[0,1]$ with $r<t$ and $\operatorname{Lip}(\beta)<\infty$ it holds that
 $\operatorname{length}([0,1]\ni u\mapsto\beta(r+u(t-r))\in X)
 \le(t-r)\operatorname{Lip}(\beta)$}{
 that for all $d\in\N\cup\blockset{0}$, $X\in\mathcal U_d$,
 $\beta\in\mathcal C(X)$, $a\in[1,\infty)$, $f\in\mathcal J(X,1)$
 with $\operatorname{Lip}(\beta)<\infty$ and
 $\forall\,x\in X\colon\norm{Df(x)}\le a$ it holds that
 \begin{equation}\llabel{eq:cover-height-lip}
 \operatorname{Lip}(f\circ\beta)\le a\operatorname{Lip}(\beta)\dott
 \end{equation}}

In the following let $d\in\N$, $W\in\mathcal U_{d+1}$,
$\blockparen{D,J,h}\in\mathcal B_d(W)$, $a\in[1,\infty)$,
$X\in\mathcal L_d$ satisfy $X\subseteq D$ and assume for all $s\in J$, $x\in X$
that $\norm{Dh_s(x)}\le a$ \cfload.
\argument{the fact that $X\in\mathcal L_d$}{
 that there exists $M\in[1,\infty)$ such that for all $u,w\in X$ there exists
 $\eta\in\mathcal C(X)$ such that $\blockparen{\eta(0),\eta(1)}=\blockparen{u,w}$
 and $\operatorname{Lip}(\eta)\le M\abs{u-w}$\dott}
In the following let $z=\blockparen{x,b}$, $w=\blockparen{y,e}\in\mathfrak b(X,J,h)$ \cfload.
\argument{the fact that $x,y\in X$;
 the fact that for all $u,v\in X$ there exists $\eta\in\mathcal C(X)$ such that
 $\blockparen{\eta(0),\eta(1)}=\blockparen{u,v}$ and
 $\operatorname{Lip}(\eta)\le M\abs{u-v}$}{
 that there exists $\beta\in\mathcal C(X)$ such that
 $\blockparen{\beta(0),\beta(1)}=\blockparen{x,y}$ and
 $\operatorname{Lip}(\beta)\le M\abs{x-y}$\dott}
In the following let $\tau=1+\max\blockset{\abs b,\abs e,
\max_{s\in\Sigma}\max_{t\in[0,1]}\abs{h_s(\beta(t))}}$ and for every
$s\in\Sigma$ let $\zeta_s\colon[0,1]\to\R$ satisfy for all $t\in[0,1]$ that
$\zeta_s(t)=\tau+\mathbf 1_J(s)(h_s(\beta(t))-\tau)$ \cfload.
\argument{the fact that for all $s\in\Sigma$ it holds that
 $sb<\zeta_s(0)$ and $se<\zeta_s(1)$;
 the fact that for all $t\in[0,1]$ it holds that $\zeta_{-1}(t)+\zeta_1(t)>0$;
 the fact that $\zeta_{-1}$ and $\zeta_1$ are continuous; the extreme value theorem}{
 that there exists $\varepsilon\in(0,\infty)$ such that for all
 $s\in\Sigma$, $t\in[0,1]$ it holds that
 \begin{equation}\llabel{eq:cover-margin}
 sb\le \zeta_s(0)-\varepsilon,\qquad se\le \zeta_s(1)-\varepsilon,\qquad
 \text{and}\qquad 2\varepsilon\le \zeta_{-1}(t)+\zeta_1(t)\dott
 \end{equation}}
In the following let $\rho\colon[0,1]\to\R$ satisfy for all $t\in[0,1]$ that
\begin{equation}\llabel{eq:cover-clamp}
 \rho(t)=\min\blockset{\zeta_1(t)-\varepsilon,
 \max\blockset{\varepsilon-\zeta_{-1}(t),(1-t)b+te}}\ifnocf.
\end{equation}
\cfload[.]
\argument{\cref{eq:cover-margin};
 the fact that $\beta\in\mathcal C(X)$;
 the fact that $\blockparen{\beta(0),\beta(1)}=\blockparen{x,y}$;
 the fact that $\zeta_{-1}$ and $\zeta_1$ are continuous and definable;
 the fact that for all $s\in J$ it holds that $\zeta_s=h_s\circ\beta$}{
 that $\blockparen{\rho(0),\rho(1)}=\blockparen{b,e}$
 and that $\blockparen{\beta,\rho}\in\mathcal C(\mathfrak b(X,J,h))$\dott}
\argument{\cref{eq:cover-height-lip};
 the fact that $\beta\in\mathcal C(X)$;
 the fact that $\operatorname{Lip}(\beta)\le M\abs{x-y}$;
 the fact that for all $s\in J$ it holds that $h_s|_X\in\mathcal J(X,1)$;
 the assumption that for all $s\in J$, $x\in X$ it holds that $\norm{Dh_s(x)}\le a$;
 the fact that for all $s\in J$ it holds that $\zeta_s=h_s\circ\beta$;
 the fact that for all $s\in\Sigma\backslash J$ it holds that $\operatorname{Lip}(\zeta_s)=0$;
 the fact that for all $u,v\in\R^2$, $f\in\blockset{\min,\max}$ it holds that
 $\abs{f(u_1,u_2)-f(v_1,v_2)}\le\max\blockset{\abs{u_1-v_1},\abs{u_2-v_2}}$}{
 that $\operatorname{Lip}(\rho)\le\max\blockset{a\operatorname{Lip}(\beta),\abs{b-e}}$\dott}
\argument{the triangle inequality;
 the fact that $\operatorname{Lip}(\rho)\le\max\blockset{a\operatorname{Lip}(\beta),\abs{b-e}}$;
 the fact that $\operatorname{Lip}(\beta)\le M\abs{x-y}$;
 the fact that $a,M\in[1,\infty)$}{
 that
 \begin{equation}\llabel{eq:cover-path-lift}
 \operatorname{Lip}(\blockparen{\beta,\rho})
 \le\operatorname{Lip}(\beta)+\operatorname{Lip}(\rho)
 \le(1+a)M\abs{z-w}\dott
 \end{equation}}
\argument{\cref{eq:cover-path-lift};
 the fact that $\mathfrak b(X,J,h)\in\mathcal U_{d+1}$;
 the fact that $\blockparen{\beta,\rho}\in\mathcal C(\mathfrak b(X,J,h))$;
 the fact that $\blockparen{\beta(0),\rho(0)}=z$;
 the fact that $\blockparen{\beta(1),\rho(1)}=w$; the fact that $(1+a)M\ge1$}{
 that for all $d\in\N$, $W\in\mathcal U_{d+1}$, $\blockparen{D,J,h}\in\mathcal B_d(W)$,
 $X\in\mathcal L_d$, $a\in[1,\infty)$ with $X\subseteq D$ and
 $\forall\,s\in J\colon\forall\,x\in X\colon\norm{Dh_s(x)}\le a$ it holds that
 \begin{equation}\llabel{eq:cover-good-band}
 \mathfrak b(X,J,h)\in\mathcal L_{d+1}\dott
 \end{equation}}

We claim that for all $d\in\N$ it holds that
\begin{equation}\llabel{eq:cover-open}
 \mathcal U_d\subseteq\mathcal D_d(\mathcal L_d)\ifnocf.
\end{equation}
\cfload[.]
We now prove \cref{eq:cover-open} by induction on $d\in\N$.
For the base case $d=1$:
\argument{the fact that for all $W\in\mathcal U_1$ it holds that $\#\partial W<\infty$;
 the interval decomposition theorem for open subsets of $\R$;
 the fact that for every nonempty open interval $I\subseteq\R$ and every $x,y\in I$
 it holds that $[0,1]\ni t\mapsto (1-t)x+ty\in I$ is definable and that
 $\operatorname{Lip}([0,1]\ni t\mapsto(1-t)x+ty\in I)=\abs{x-y}$}{
 that
 \begin{equation}\llabel{eq:cover-open-base}
 \mathcal U_1\subseteq\mathcal F_1(\mathcal L_1)\subseteq\mathcal D_1(\mathcal L_1)\dott
 \end{equation}}
This proves \cref{eq:cover-open} in the base case $d=1$.
For the induction step:
In the following let $k\in\N$, assume $\mathcal U_k\subseteq\mathcal D_k(\mathcal L_k)$,
and let $Y\in\mathcal T_{k+1}(\R^{k+1})$, $\mathbf e=\blockparen{0,1}\in\R^k\times\R$ \cfload.
\argument{the fact that $Y\in\mathcal T_{k+1}(\R^{k+1})$;
 the fact that for all $v\in\R^{k+1}\backslash\blockset{0}$ there exists
 $Q\in\mathrm O(k+1)$ such that $Qv=\abs v\mathbf e$;
 the fact that for all $f\in\mathcal H_{k+1}$, $Q\in\mathrm O(k+1)$ it holds that
 $Z(f\circ Q^{\mathsf T})=QZ(f)$; the chain rule}{
 that there exist $Q\in\mathrm O(k+1)$, $c\in(0,1]$ and
 $\mathcal Z\subseteq\mathcal H_{k+1}$ with $\#\mathcal Z<\infty$ and
 $\partial(QY)\subseteq\bigcup_{f\in\mathcal Z}Z(f)$ such that for all
 $f\in\mathcal Z$, $z\in Z(f)$ it holds that
 \begin{equation}\llabel{eq:cover-vertical}
 \abs{Df(z)\mathbf e}\ge c\norm{Df(z)}>0\dott
 \end{equation}}
In the following let $\blockparen{D,J,h}\in\mathcal B_k(QY)$, $s\in J$, let
$\psi\colon D\to\R^{k+1}$ satisfy for all $x\in D$ that
$\psi(x)=\blockparen{x,sh_s(x)}$, and for every $f\in\mathcal Z$ let
$O_f=\operatorname{int}(\psi^{-1}(Z(f)))$ \cfload.
\argument{the fact that $\psi(D)\subseteq\partial(QY)\subseteq\bigcup_{f\in\mathcal Z}Z(f)$;
 the fact that $\#\mathcal Z<\infty$;
 the fact that for all $f\in\mathcal Z$ it holds that $\psi^{-1}(Z(f))$ is definable;
 the o-minimal dimension theorem \cite{vdD}}{
 that
 \begin{equation}\llabel{eq:cover-face-interiors}
 \dim(D\backslash\bigcup_{f\in\mathcal Z}O_f)<k\dott
 \end{equation}}
\argument{the fact that for all $f\in\mathcal Z$, $x\in O_f$ it holds that
 $f(\psi(x))=0$; the chain rule; \cref{eq:cover-vertical}}{
 that for all $f\in\mathcal Z$, $x\in O_f$, $w\in\R^k$ it holds that
 \begin{equation}\llabel{eq:cover-implicit}
 c\norm{Df(\psi(x))}\abs{Dh_s(x)w}
 \le\abs{Df(\psi(x))\mathbf e}\abs{Dh_s(x)w}
 =\abs{Df(\psi(x))\blockparen{w,0}}\le\norm{Df(\psi(x))}\abs w\dott
 \end{equation}}
\argument{\cref{eq:cover-vertical,eq:cover-face-interiors,eq:cover-implicit};
 the fact that $D$ is open; the fact that $Dh_s$ is continuous;
 the o-minimal dimension theorem}{
 that for all $\blockparen{D,J,h}\in\mathcal B_k(QY)$, $s\in J$, $x\in D$ it holds that
 \begin{equation}\llabel{eq:cover-wall-bound}
 \norm{Dh_s(x)}\le c^{-1}\dott
 \end{equation}}
\argument{\cref{eq:cover-wall-bound,eq:cover-good-band,eq:cover-band-density};
 the assumption that $\mathcal U_k\subseteq\mathcal D_k(\mathcal L_k)$}{
 that for all $\blockparen{D,J,h}\in\mathcal B_k(QY)$ it holds that
 $\mathfrak b(D,J,h)\in\mathcal D_{k+1}(\mathcal L_{k+1})$\dott}
\argument{the fact that for all $\blockparen{D,J,h}\in\mathcal B_k(QY)$ it holds that
 $\mathfrak b(D,J,h)\in\mathcal D_{k+1}(\mathcal L_{k+1})$;
 the fact that $QY\in\mathcal U_{k+1}$;
 \cref{eq:cover-bands-dense,eq:cover-refine}}{
 that $QY\in\mathcal D_{k+1}(\mathcal L_{k+1})$\dott}
\argument{the fact that $QY\in\mathcal D_{k+1}(\mathcal L_{k+1})$;
 the fact that for all $X\in\mathcal U_{k+1}$, $\beta\in\mathcal C(X)$ it holds that
 $\operatorname{Lip}(Q^{\mathsf T}\circ\beta)=\operatorname{Lip}(\beta)$;
 the fact that for all $z,y\in\R^{k+1}$ it holds that
 $\abs{Q^{\mathsf T}z-Q^{\mathsf T}y}=\abs{z-y}$;
 the fact that $Q^{\mathsf T}QY=Y$}{
 that
 \begin{equation}\llabel{eq:cover-directed-paths}
 \mathcal T_{k+1}(\R^{k+1})\subseteq\mathcal D_{k+1}(\mathcal L_{k+1})\dott
 \end{equation}}
\argument{\cref{eq:cover-directions,eq:cover-directed-paths,eq:cover-refine}}{
 that for all $\ell\in\N$ it holds that
 \begin{equation}\llabel{eq:cover-open-step}
 \blockparen{\mathcal U_\ell\subseteq\mathcal D_\ell(\mathcal L_\ell)}\Longrightarrow
 \blockparen{\mathcal U_{\ell+1}\subseteq\mathcal D_{\ell+1}(\mathcal L_{\ell+1})}\dott
 \end{equation}}
\argument{\cref{eq:cover-open-base}; \cref{eq:cover-open-step};
 the induction theorem for consecutive integer intervals}{
 \cref{eq:cover-open}\dott}

In the following let $\mathcal G\subseteq\mathcal S_n$ satisfy for all
$E\in\mathcal S_n$ that
\begin{equation}\llabel{eq:cover-graph-family}
 \begin{aligned}
 E\in\mathcal G\iff{}&
 \exists\,m\in(\N\cup\blockset{0})\cap[0,j]\colon
 \exists\,X\in\mathcal L_m\colon
 \exists\,f\in\mathcal J(X,n-m)\colon\\
 & \blockparen{E=\operatorname{Graph}(f)}\land
 \blockparen{\exists\,a\in[1,\infty)\colon\forall\,x\in X\colon\norm{Df(x)}\le a}\ifnocf.
 \end{aligned}
\end{equation}
\cfload[.]
In the following let
$\mathcal R=\blockset{Y\in\mathcal S_n\colon\exists\,U\in\mathrm O(n)\colon UY\in\mathcal G}$
and let $\Pi\subseteq\R^{n\times n}$ be the set of all $n\times n$ permutation matrices \cfload.
\argument{the fact that $\R^0\in\mathcal U_0$; the fact that $I_n\in\mathrm O(n)$;
 the fact that $\operatorname{Lip}([0,1]\ni t\mapsto0\in\R^0)=0$;
 the fact that for all $z\in\R^n$ it holds that
 $\operatorname{Graph}(\R^0\ni x\mapsto z\in\R^n)=\blockset{z}$}{
 that $\R^0\in\mathcal L_0$ and that for all $z\in\R^n$ it holds that
 \begin{equation}\llabel{eq:cover-points}
 \blockset{z}\in\mathcal G\subseteq\mathcal R\dott
 \end{equation}}

In the following let $m\in\N\cap[0,j]$, $D\in\mathcal U_m$,
$\Phi\in\mathcal J(D,n)$, assume for all $x\in D$
that $\operatorname{rank}(D\Phi(x))=m$, and let
$b=\binom{n}{m}^{1/2}$ \cfload.
\argument{the Cauchy--Binet formula;
 the fact that for all $P\in\Pi$, $w\in\R^n$ it holds that $\abs{\pi_m Pw}\le\abs w$;
 the singular value decomposition}{
 that for all $Q\in\R^{n\times m}$ with $Q^{\mathsf T}Q=I_m$
 there exists $P\in\Pi$ with $\abs{\det(\pi_m P Q)}\ge b^{-1}$
 such that for all $v\in\R^m$ it holds that
 \begin{equation}\llabel{eq:cover-minor}
 \abs{Qv}=\abs v\le b\abs{\pi_m P Qv}\dott
 \end{equation}}
In the following for every $P\in\Pi$ let $\xi_P=\pi_m\circ P\circ\Phi$ and let
$\Delta_P=\blockset{x\in D\colon\forall\,w\in\R^m\colon
\abs{D\Phi(x)w}\le b\abs{D\xi_P(x)w}}$ \cfload.
\argument{\cref{eq:cover-minor};
 the assumption that for all $x\in D$ it holds that $\operatorname{rank}(D\Phi(x))=m$;
 the fact that for all $x\in D$ there exists $Q\in\R^{n\times m}$ such that
 $Q^{\mathsf T}Q=I_m$ and $Q\R^m=D\Phi(x)\R^m$;
 the chain rule; the fact that $D\Phi$ is definable}{
 that $D=\bigcup_{P\in\Pi}\Delta_P$ and that for all $P\in\Pi$ it holds that
 $\Delta_P$ is definable\dott}
In the following let $P\in\Pi$ and let
$N=\blockset{\blockparen{u,x}\in\R^m\times \Delta_P\colon u=\xi_P(x)}$ \cfload.
\argument{the fact that for all $x\in\Delta_P$, $w\in\R^m$ it holds that
 $\abs{D\Phi(x)w}\le b\abs{D\xi_P(x)w}$;
 the assumption that for all $x\in D$ it holds that $\operatorname{rank}(D\Phi(x))=m$;
 the inverse function theorem}{
 that for all $x\in\Delta_P$ there exists $\varepsilon\in(0,\infty)$ such that
 \begin{equation}\llabel{eq:cover-isolation}
 \blockset{y\in D\colon\blockparen{\abs{x-y}<\varepsilon}\land\blockparen{\xi_P(y)=\xi_P(x)}}
 =\blockset{x}\dott
 \end{equation}}
\argument{\cref{eq:cover-isolation};
 the fact that $\Delta_P$ and $\xi_P$ are definable;
 the $C^1$ cell decomposition theorem \cite{vdD}}{
 that for all $u\in\R^m$ it holds that
 \begin{equation}\llabel{eq:cover-finite-inverse}
 \#\blockset{x\in\Delta_P\colon \xi_P(x)=u}<\infty\dott
 \end{equation}}
\argument{\cref{eq:cover-finite-inverse};
 the fact that $N$ is definable;
 \cref{eq:cover-finite-sheets}; the o-minimal fiber dimension theorem \cite{vdD}}{
 that there exists $\mathcal I\subseteq\bigcup_{X\in\mathcal U_m}\mathcal J(X,m)$
 with $\#\mathcal I<\infty$ and
 $\forall\,\eta\in\mathcal I\colon\operatorname{Graph}(\eta)\subseteq N$ such that
 \begin{equation}\llabel{eq:cover-inverse-sheets}
 \dim\blockparen[\bigg]{N\backslash
 \bigcup_{\eta\in\mathcal I}\operatorname{Graph}(\eta)}<m\dott
 \end{equation}}
In the following let $\eta\in\mathcal I$, let $V=\operatorname{dom}(\eta)$,
and let $g\in C^1(V,\R^{n-m})$ satisfy for all $u\in V$ that
$P\Phi(\eta(u))=\blockparen{u,g(u)}$ \cfload.
\argument{the fact that $\operatorname{Graph}(\eta)\subseteq N$;
 the fact that $\eta$ and $\Phi$ are definable; the fact that $P\in\mathrm O(n)$;
 the fact that for all $u\in V$ it holds that $\xi_P(\eta(u))=u$;
 the fact that for all $x\in\Delta_P$, $w\in\R^m$ it holds that
 $\abs{D\Phi(x)w}\le b\abs{D\xi_P(x)w}$; the chain rule}{
 that $g$ is definable and that for all $u\in V$, $v\in\R^m$ it holds that
 \begin{equation}\llabel{eq:cover-inverse-bound}
 \abs{Dg(u)v}\le\abs{D\Phi(\eta(u))D\eta(u)v}
 \le b\abs{D\xi_P(\eta(u))D\eta(u)v}=b\abs v\dott
 \end{equation}}
\argument{\cref{eq:cover-open}; the fact that $V\in\mathcal U_m$;
 the o-minimal dimension theorem}{
 that there exists $\mathcal X\subseteq\mathcal L_m$ such that
 $\#\mathcal X<\infty$, $\bigcup_{X\in\mathcal X}X\subseteq V$, and
 $\dim(V\backslash\bigcup_{X\in\mathcal X}X)<m$\dott}
\argument{\cref{eq:cover-inverse-bound}; the fact that $g$ is definable;
 the fact that $P\in\mathrm O(n)$;
 the fact that for all $X\in\mathcal X$ it holds that
 $P\Phi(\eta(X))=\operatorname{Graph}(g|_X)$ and $X\in\mathcal L_m$;
 the fact that $\#\mathcal X<\infty$;
 the fact that $\dim(V\backslash\bigcup_{X\in\mathcal X}X)<m$;
 the dimension theorem for definable functions}{
 that for all $\eta\in\mathcal I$ there exists $Y\in\mathcal F_n(\mathcal R)$
 such that
 \begin{equation}\llabel{eq:cover-inverse-lift}
 Y\subseteq\Phi(\eta(\operatorname{dom}(\eta)))
 \qquad\text{and}\qquad
 \dim(\Phi(\eta(\operatorname{dom}(\eta)))\backslash Y)<m\dott
 \end{equation}}
\argument{\cref{eq:cover-inverse-sheets,eq:cover-inverse-lift};
 the fact that for all $x\in\Delta_P$ it holds that $\blockparen{\xi_P(x),x}\in N$;
 the fact that $\#\mathcal I<\infty$; the dimension theorem for definable functions}{
 that for all $P\in\Pi$ there exists $Y\in\mathcal F_n(\mathcal R)$ such that
 $Y\subseteq\Phi(\Delta_P)$ and $\dim(\Phi(\Delta_P)\backslash Y)<m$\dott}
\argument{the fact that $\#\Pi<\infty$; the fact that $D=\bigcup_{P\in\Pi}\Delta_P$;
 the fact that for all $P\in\Pi$ there exists $Y\in\mathcal F_n(\mathcal R)$ such that
 $Y\subseteq\Phi(\Delta_P)$ and $\dim(\Phi(\Delta_P)\backslash Y)<m$;
 the o-minimal dimension theorem}{
 that for all $m\in\N\cap[0,j]$, $D\in\mathcal U_m$, $\Phi\in\mathcal J(D,n)$
 with $\forall\,x\in D\colon\operatorname{rank}(D\Phi(x))=m$
 there exists $Y\in\mathcal F_n(\mathcal R)$ such that
 \begin{equation}\llabel{eq:cover-c1-piece}
 Y\subseteq\Phi(D)\qquad\text{and}\qquad\dim(\Phi(D)\backslash Y)<m\dott
 \end{equation}}
\argument{the cylindrical $C^1$ cell decomposition theorem \cite{vdD};
 the o-minimal dimension theorem}{
 that for all $A\in\mathcal S_n$, $m\in\N\cap[0,j]$ with $\dim A=m$
 there exists $\mathcal M\subseteq\bigcup_{D\in\mathcal U_m}\mathcal J(D,n)$ with
 $\#\mathcal M<\infty$, $\bigcup_{\Phi\in\mathcal M}\Phi(\operatorname{dom}(\Phi))\subseteq A$,
 and $\dim(A\backslash\bigcup_{\Phi\in\mathcal M}\Phi(\operatorname{dom}(\Phi)))<m$
 such that for all $\Phi\in\mathcal M$ there exists $P\in\Pi$
 such that for all $x\in\operatorname{dom}(\Phi)$ it holds that
 \begin{equation}\llabel{eq:cover-free-coordinates}
 \pi_m P\Phi(x)=x\dott
 \end{equation}}
\argument{\cref{eq:cover-free-coordinates}; the chain rule;
 the fact that for all $m\in\N\cap[0,j]$, $P\in\Pi$, $T\in\R^{n\times m}$
 with $\pi_m PT=I_m$ it holds that $\operatorname{rank}(T)=m$;
 \cref{eq:cover-c1-piece}; the o-minimal dimension theorem}{
 that for all $A\in\mathcal S_n$ with $1\le\dim A\le j$ there exists
 $Y\in\mathcal F_n(\mathcal R)$ such that $Y\subseteq A$ and
 $\dim(A\backslash Y)<\dim A$\dott}
\argument{the fact that for all $A\in\mathcal S_n$ with $1\le\dim A\le j$
 there exists $Y\in\mathcal F_n(\mathcal R)$ such that $Y\subseteq A$ and
 $\dim(A\backslash Y)<\dim A$; \cref{eq:cover-points};
 the fact that for all $A\in\mathcal S_n$ with $\dim A=0$ it holds that $\#A<\infty$}{
 that for all $A\in\mathcal S_n$ with $A\ne\emptyset$ and $\dim A\le j$
 there exists $Y\in\mathcal F_n(\mathcal R)$ such that
 \begin{equation}\llabel{eq:cover-dimension-drop}
 Y\subseteq A\qquad\text{and}\qquad\dim(A\backslash Y)<\dim A\dott
 \end{equation}}
In the following let $T=S\cup\blockset{0}$ and let
$\mathcal Y=\blockset{Y\in\mathcal F_n(\mathcal R)\colon Y\subseteq T}$ \cfload.
\argument{the fact that $\emptyset\in\mathcal Y$;
 the assumption that $S$ is definable; the assumption that $\dim S\le j$;
 the fact that for all $Y\in\mathcal Y$ it holds that
 $\dim(T\backslash Y)\in\blockset{-\infty}\cup((\N\cup\blockset{0})\cap[0,j])$}{
 that there exists $W\in\mathcal Y$ such that
 \begin{equation}\llabel{eq:cover-minimum}
 \dim(T\backslash W)=\min_{Y\in\mathcal Y}\dim(T\backslash Y)\dott
 \end{equation}}
\argument{\cref{eq:cover-dimension-drop,eq:cover-minimum};
 the fact that $T\backslash W$ is definable;
 the fact that $\dim(T\backslash W)\le j$;
 the fact that for all $Y\in\mathcal F_n(\mathcal R)$ with $Y\subseteq T\backslash W$
 it holds that $W\cup Y\in\mathcal Y$ and
 $T\backslash(W\cup Y)=(T\backslash W)\backslash Y$}{
 that $T=W$ and that $T\in\mathcal F_n(\mathcal R)$\dott}

\argument{the fact that $T\in\mathcal F_n(\mathcal R)$; the fact that $0\in T$;
 the fact that for all $Y\in\mathcal R$ there exists $U\in\mathrm O(n)$
 such that $UY\in\mathcal G$}{
 that there exists $\mathcal P\subseteq\mathrm O(n)\times\mathcal G$ such that
 \begin{equation}\llabel{eq:graph-pieces}
 0<\#\mathcal P<\infty
 \qquad\text{and}\qquad
 S\cup\blockset{0}=\bigcup_{\blockparen{U,E}\in\mathcal P}U^{\mathsf T}E\dott
 \end{equation}}
In the following let $\blockparen{U,E}\in\mathcal P$ \cfload.
\argument{the fact that $E\in\mathcal G$}{
 that there exist $m\in(\N\cup\blockset{0})\cap[0,j]$, $X\in\mathcal L_m$,
 $A\in[1,\infty)$, $f\in\mathcal J(X,n-m)$ with
 $E=\operatorname{Graph}(f)$ such that for all $x\in X$ it holds that $\norm{Df(x)}\le A$\dott}
In the following let $\Psi=\blockparen{\Psi_i}_{i=1}^n\in\mathcal J(X,n)$
satisfy for all $x\in X$ that $\Psi(x)=\blockparen{x,f(x)}$ \cfload.
\argument{the fact that $X\in\mathcal L_m$;
 the fact that for all $z\in E$ it holds that $\pi_m(z)\in X$ and $\Psi(\pi_m(z))=z$}{
 that there exists $L\in[1,\infty)$ such that for all $z,y\in E$ there exists
 $\beta\in\mathcal C(X)$ such that
 \begin{equation}\llabel{eq:cover-base-arc}
 \blockparen{\beta(0),\beta(1)}=\blockparen{\pi_m(z),\pi_m(y)}
 \qquad\text{and}\qquad
 \operatorname{Lip}(\beta)\le L\abs{\pi_m(z-y)}\dott
 \end{equation}}
\argument{\cref{eq:cover-height-lip};
 the fact that for all $x\in X$ it holds that $\norm{Df(x)}\le A$;
 the fact that for all $i\in\N\cap[1,n]$ it holds that $\Psi_i\in\mathcal J(X,1)$;
 the fact that for all $x\in X$, $i\in\N\cap[1,n]$ it holds that
 $\norm{D\Psi_i(x)}\le\max\blockset{1,\norm{Df(x)}}$;
 the fact that for all $w\in\R^n$ it holds that
 $\abs w\le\sum_{r=1}^n\abs{w_r}$}{
 that for all $\beta\in\mathcal C(X)$ with $\operatorname{Lip}(\beta)<\infty$
 it holds that
 \begin{equation}\llabel{eq:cover-lift-arc}
 \operatorname{Lip}(\Psi\circ\beta)\le nA\operatorname{Lip}(\beta)\dott
 \end{equation}}
\argument{the chain rule; the fact that for all $x\in X$ it holds that $\norm{Df(x)}\le A$;
 the fact that for all $\beta\in\mathcal C(X)$, $r,s\in[0,1]$ it holds that
 $\pi_m(\Psi(\beta(r))-\Psi(\beta(s)))=\beta(r)-\beta(s)$;
 the fact that for all $i\in\N\cap(m,n]$, $w\in\R^n$ it holds that
 $\abs{\pi_m(w)}\le\abs{\pi_{i-1}(w)}$}{
 that for all $\beta\in\mathcal C(X)$, $i\in\N\cap(m,n]$, $t\in(0,1)$
 with the property that $\pi_{i-1}\circ\Psi\circ\beta$ is differentiable at $t$
 it holds that $\beta$ is differentiable at $t$ and that
 \begin{equation}\llabel{eq:cover-lift-slope}
 \abs{(\Psi\circ\beta)'(t)_i}
 \le A\abs{\beta'(t)}
 \le A\abs{(\pi_{i-1}\circ\Psi\circ\beta)'(t)}\dott
 \end{equation}}
In the following let $F=\N\cap[0,m]$ and let $M=nAL$ \cfload.
\argument{\cref{eq:cover-base-arc,eq:cover-lift-arc,eq:cover-lift-slope};
 the fact that $\#F=m\le j$;
 the fact that $\blockset{1,2,\ldots,n}\backslash F=\N\cap(m,n]$;
 the fact that for all $z\in E$ it holds that $\Psi(\pi_m(z))=z$;
 the fact that for all $i\in\N\cap(m,n]$, $w\in\R^n$ it holds that
 $\abs{\pi_m(w)}\le\abs{\pi_{i-1}(w)}\le\abs w$;
 the fact that for all $\beta\in\mathcal C(X)$, $i\in\N\cap(m,n]$
 with $\operatorname{Lip}(\beta)<\infty$ it holds that
 $\pi_i\circ\Psi\circ\beta\in\mathcal C(\pi_i(E))$ and
 $\operatorname{length}(\pi_{i-1}\circ\Psi\circ\beta)\le\operatorname{Lip}(\Psi\circ\beta)$}{
 that for all $i\in\blockset{1,2,\ldots,n}\backslash F$, $z,y\in E$
 there exists a definable $\gamma=\blockparen{\alpha,g}\in C([0,1],\pi_{i-1}(E)\times\R)$ with
 \begin{equation}\llabel{eq:graph-length}
 \blockparen{\gamma(0),\gamma(1)}=\blockparen{\pi_i(z),\pi_i(y)}
 \qquad\text{and}\qquad
 \blockparen{\gamma([0,1]),\operatorname{length}(\alpha)}
 \in\Power{\pi_i(E)}\times[0,M\abs{\pi_{i-1}(z-y)}]
 \end{equation}
 such that for all $t\in(0,1)$ with the property that $\alpha$ and
 $g$ are differentiable at $t$ it holds that
 \begin{equation}\llabel{eq:graph-slope}
 \abs{g'(t)}\le A\abs{\alpha'(t)}\dott
 \end{equation}}
\argument{\cref{eq:graph-length}; \cref{eq:graph-slope}; \cref{lem:graph-arc}}{
 that for all $i\in\blockset{1,2,\ldots,n}\backslash F$, $z,y\in E$
 there exists a definable $\alpha\in C([0,1],\pi_{i-1}(E))$ such that
 \begin{equation}\llabel{eq:graph-K}
 \abs{z_i-y_i}\le A\operatorname{length}(\alpha)
 \le AM\abs{\pi_{i-1}(z-y)}\dott
 \end{equation}}
In the following let $K=AM$ \cfload.
\argument{\cref{eq:graph-K}; the fact that $K=AM$}{
 that for all $z,y\in E$, $i\in\blockset{1,2,\ldots,n}\backslash F$ it holds that
 \begin{equation}\llabel{eq:graph-prefix}
 \abs{z_i-y_i}\le K\abs{\pi_{i-1}(z-y)}\dott
 \end{equation}}
In the following let $B\subseteq\blockset{1,2,\ldots,n}$ satisfy
$F\subseteq B$ and $\#B=j$, let $P\in\mathrm O(n)$ satisfy
for all $z\in\R^n$ that $\abs{\pi_j Pz}^2=\sum_{i\in B}\abs{z_i}^2$,
and let $\lambda=1+K^2$ \cfload.
\argument{\cref{eq:graph-prefix}; the fact that $F\subseteq B$;
 the fact that $\lambda=1+K^2$;
 the fact that for all $v\in\R^n$, $i\in\blockset{1,2,\ldots,n}$ it holds that
 $\abs{\pi_i v}^2=\abs{\pi_{i-1}v}^2+\abs{v_i}^2$}{
 that for all $z,y\in E$, $i\in\blockset{1,2,\ldots,n}$ it holds that
 \begin{equation}\llabel{eq:graph-step}
 \lambda^{-i}\abs{\pi_i(z-y)}^2-
 \lambda^{1-i}\abs{\pi_{i-1}(z-y)}^2
 \le \mathbf 1_B(i)\abs{z_i-y_i}^2\dott
\end{equation}
}
\argument{\cref{eq:graph-step};
 the fact that $\pi_0(\R^n)=\blockset{0}$;
 the fact that for all $z\in\R^n$ it holds that
 $\abs{\pi_j(Pz)}^2=\sum_{i\in B}\abs{z_i}^2$;
 the fact that for all $\blockparen{c_i}_{i=0}^n\in\R^{n+1}$ it holds that
 $\sum_{i=1}^n(c_i-c_{i-1})=c_n-c_0$}{
 that for all $z,y\in E$ it holds that
 $\lambda^{-n}\abs{z-y}^2\le \abs{\pi_j P(z-y)}^2$\dott}
\argument{the fact that $P E$ is definable;
 the fact that for all $z,y\in P E$ it holds that
 $\abs{z-y}\le\lambda^{n/2}\abs{\pi_j z-\pi_j y}$}{
 that there exists a definable Lipschitz continuous
 $g\colon\pi_j(P E)\to\R^{n-j}$ such that
 $P E=\operatorname{Graph}(g)$\dott}
\argument{the fact that $g$ is definable and Lipschitz continuous;
 the fact that $P E=\operatorname{Graph}(g)$;
 the fact that $\pi_j(P E)\ne\emptyset$; the fact that $n-j\in\N$;
 \cref{lem:graph-extension}}{
 that there exists a definable Lipschitz continuous
 $H\colon\R^j\to\R^{n-j}$ such that $P E\subseteq\operatorname{Graph}(H)$\dott}
\argument{the fact that $(P U)^{\mathsf T}P E=U^{\mathsf T}E$;
 the fact that $P U\in\mathrm O(n)$;
 the fact that $P E\subseteq\operatorname{Graph}(H)$;
 the fact that $H$ is definable and Lipschitz continuous}{
 that for all $\blockparen{U,E}\in\mathcal P$ there exist $Q\in\mathrm O(n)$ and
 a definable Lipschitz continuous $H\colon\R^j\to\R^{n-j}$ such that
 $U^{\mathsf T}E\subseteq Q^{\mathsf T}\operatorname{Graph}(H)$\dott}
\argument{\cref{eq:graph-pieces}; the fact that $\mathcal P\ne\emptyset$;
 the fact that for all $\blockparen{U,E}\in\mathcal P$ there exist $Q\in\mathrm O(n)$ and
 a definable Lipschitz continuous $H\colon\R^j\to\R^{n-j}$ such that
 $U^{\mathsf T}E\subseteq Q^{\mathsf T}\operatorname{Graph}(H)$}{
 that there exist $p\in\N$, $\blockparen{R_i}_{i=1}^p\in\mathrm O(n)^p$,
 and definable Lipschitz continuous
 $h_i\colon\R^j\to\R^{n-j}$, $i\in\blockset{1,2,\ldots,p}$, such that
 $S\subseteq\bigcup_{i=1}^{p}R_i^{\mathsf T}\operatorname{Graph}(h_i)$\dott}
\end{aproof}

\begin{athm}{lemma}{lem:scalar-contact}
Let $I\subseteq\R$ be a compact interval, let $z\in C^1(I,\R)$,
$a\in C(I,(0,\infty))$, let $\sigma\colon\blockset{-1,1}\to\blockset{-1,0,1}$ be a function,
and assume for all $t\in\operatorname{int}(I)$, $\tau\in\blockset{-1,1}$ with
$0<\tau z(t)<a(t)$ that $\operatorname{sgn}(\tau z'(t))=\sigma(\tau)$ \cfload.
Then $\blockset{t\in I\colon z(t)=0}$ is convex \cfout.
\end{athm}
\begin{aproof}
Throughout this proof let $s,u,v\in I$, assume $s<u<v$ and $z(s)=z(v)=0$,
and let $H=\blockset{t\in I\colon z(t)=0}$ \cfload.
We claim that
\begin{equation}\llabel{eq:scalar-contact-between}
 z(u)=0.
\end{equation}
To prove \cref{eq:scalar-contact-between}, we distinguish between the
case $z(u)=0$ and the case $z(u)\ne0$.
\argument{the law of excluded middle}{
 that $(z(u)=0)\lor(z(u)\ne0)$\dott}
We first prove \cref{eq:scalar-contact-between} in the case $z(u)=0$.
\argument{the assumption that $z(u)=0$}{that $z(u)=0$\dott}
This proves \cref{eq:scalar-contact-between} in the case $z(u)=0$.
Finally, we prove \cref{eq:scalar-contact-between} in the case $z(u)\ne0$.
\argument{the assumption that $z$ is continuous;
 the assumption that $z(u)\ne0$; the fact that $s,v\in H$;
 the extreme value theorem}{
 that there exist $l\in H\cap[s,u]$, $r\in H\cap[u,v]$ such that
 $l<u<r$, $l=\max_{t\in H\cap[s,u]}t$, and $r=\min_{t\in H\cap[u,v]}t$\dott}
In the following let $\tau=\operatorname{sgn}(z(u))$ \cfload.
\argument{the intermediate value theorem;
 the assumption that $z$ is continuous;
 the fact that $H\cap(l,r)=\emptyset$; the fact that $\tau z(u)>0$}{
 that for all $t\in(l,r)$ it holds that $\tau z(t)>0$\dott}
\argument{the fact that $a(l)>0$; the fact that $a(r)>0$;
 the fact that $z(l)=z(r)=0$;
 the fact that for all $t\in(l,r)$ it holds that $\tau z(t)>0$;
 the assumption that $z$ and $a$ are continuous}{
 that there exists $\delta\in(0,(r-l)/2)$ such that
 for all $t\in(l,l+\delta]\cup[r-\delta,r)$ it holds that
 $0<\tau z(t)<a(t)$\dott}
\argument{the mean value theorem; the assumption that $z\in C^1(I,\R)$;
 the fact that $z(l)=z(r)=0$;
 the fact that $\tau z(l+\delta)>0$; the fact that $\tau z(r-\delta)>0$}{
 that there exist $p\in(l,l+\delta)$, $q\in(r-\delta,r)$ such that
 $\tau z'(p)>0>\tau z'(q)$\dott}
\argument{the assumption that for all $t\in\operatorname{int}(I)$,
 $\eta\in\blockset{-1,1}$ with $0<\eta z(t)<a(t)$ it holds that
 $\operatorname{sgn}(\eta z'(t))=\sigma(\eta)$;
 the fact that $\tau\in\blockset{-1,1}$; the fact that $p,q\in\operatorname{int}(I)$;
 the fact that $\tau z'(p)>0>\tau z'(q)$;
 the fact that for all $t\in\blockset{p,q}$ it holds that $0<\tau z(t)<a(t)$}{
 that $1=\sigma(\tau)=-1$\dott}
\argument{the fact that $1=\sigma(\tau)=-1$; the fact that $1\ne-1$}{
 that $z(u)=0$\dott}
This proves \cref{eq:scalar-contact-between} in the case $z(u)\ne0$.
We have thus proved \cref{eq:scalar-contact-between}.
\argument{\cref{eq:scalar-contact-between}}{
 that for all $s_0,u_0,v_0\in I$ with $s_0<u_0<v_0$
 and $z(s_0)=z(v_0)=0$ it holds that $z(u_0)=0$\dott}
\argument{the fact that $H=\blockset{t\in I\colon z(t)=0}$;
 the fact that for all $s_0,u_0,v_0\in I$ with $s_0<u_0<v_0$
 and $z(s_0)=z(v_0)=0$ it holds that $z(u_0)=0$}{
 that $H$ is convex\dott}
\end{aproof}

\begin{athm}{lemma}{lem:scalar-crossing}
Let $\mathcal S$ be an o-minimal structure, let $n\in\N$, let
$J\subseteq\R$ be a nonempty open interval, let
$\mathcal D\subseteq\Power{J}$ be a time filter on $J$, let $A\subseteq\R^n$ be definable,
let $Y=\blockparen{Y_b,Y_y}\colon\R^{n-1}\times\R\to\R^{n-1}\times\R$ be definable,
let $x=\blockparen{b,y}\in C^1(J,\R^{n-1}\times\R)$ satisfy for all $t\in J$
that $\blockparen{b'(t),y'(t)}=Y(b(t),y(t))$, and assume that $b$ has complete
open type on $\mathcal D$%
\cfadd{def:point}\cfadd{def:filter}\cfadd{def:base}%
\cfadd{definition:o-minimal-structure}\cfadd{definition:definable-function} \cfload.
Then there exist $D\in\mathcal D$, $M\in\N$ such that for every
block $I\subseteq D$ it holds that $\chains_{M+1}(x,A,I)=\emptyset$ \cfout.
\end{athm}
\begin{aproof}
\argument{the cylindrical $C^1$ cell decomposition theorem \cite{vdD};
 the assumption that $A$ is definable;
 the fact that $\R^{n-1}\times\blockset{0}$ is definable;
 the assumption that $b$ has complete open type on $\mathcal D$}{
 that there exist an open definable $U\subseteq\R^{n-1}$,
 $p\in\N$, $S\subseteq\blockset{-1,0,1}^{p}$, and
 definable $h_i\in C^1(U,\R)$, $i\in\blockset{1,2,\ldots,p}$,
 such that $b^{-1}(U)\in\mathcal D$ and
 \begin{equation}\llabel{eq:scalar-signs}
 A\cap(U\times\R)
 =\blockset{\blockparen{u,v}\in U\times\R\colon
 \blockparen{\operatorname{sgn}(v-h_i(u))}_{i=1}^{p}\in S}\dott
\end{equation}
}
In the following let $F=\blockset{1,2,\ldots,p}$ and for every $i\in F$ let
$\Phi_i\colon U\times\R\to\R$ satisfy for all $u\in U$, $z\in\R$ that
\begin{equation}\llabel{eq:scalar-velocity}
 \Phi_i(u,z)=Y_y(u,h_i(u)+z)-D h_i(u)Y_b(u,h_i(u)+z)\ifnocf.
\end{equation}
\cfload[.]
\argument{\cref{eq:scalar-velocity}; the assumption that $Y$ is definable;
 the fact that for all $i\in F$ it holds that $h_i$ is definable and that $h_i\in C^1(U,\R)$}{
 that for all $i\in F$ it holds that $\Phi_i$ is definable\dott}
\argument{the fact that for all $i\in F$ it holds that
 $\Phi_i$ is definable; the o-minimal monotonicity theorem
 (see, \eg, \cite[Theorem~2.1]{Coste})}{
 that for all $u\in U$, $i\in F$, $\tau\in\blockset{-1,1}$ there exist
 $a\in(0,\infty)$, $c\in\blockset{-1,0,1}$ such that for all $z\in\R$
 with $0<\tau z<a$ it holds that $\operatorname{sgn}(\tau\Phi_i(u,z))=c$\dott}
\argument{the definable choice theorem (see, \eg, \cite[Theorem~3.1]{Coste});
 the fact that $\#(F\times\blockset{-1,1})=2p$;
 the fact that for all $u\in U$, $i\in F$, $\tau\in\blockset{-1,1}$ there exist
 $a\in(0,\infty)$, $c\in\blockset{-1,0,1}$ such that for all $z\in\R$
 with $0<\tau z<a$ it holds that $\operatorname{sgn}(\tau\Phi_i(u,z))=c$;
 the fact that for all $i\in F$ it holds that $\Phi_i$ is definable}{
 that there exist a definable $\alpha\colon U\to(0,\infty)$ and
 a definable $\lambda\colon U\times F\times\blockset{-1,1}\to\blockset{-1,0,1}$
 such that for all $u\in U$, $i\in F$, $\tau\in\blockset{-1,1}$, $z\in\R$
 with $0<\tau z<\alpha(u)$ it holds that
 \begin{equation}\llabel{eq:scalar-collar}
 \operatorname{sgn}(\tau\Phi_i(u,z))=\lambda(u,i,\tau)\dott
\end{equation}
}
\argument{the cell decomposition theorem \cite{vdD};
 the fact that $b^{-1}(U)\in\mathcal D$;
 the fact that $\alpha$ and $\lambda$ are definable;
 the fact that $\#(F\times\blockset{-1,1})<\infty$;
 the assumption that $b$ has complete open type on $\mathcal D$}{
 that there exist an open definable $V\subseteq U$ and
 $\sigma\colon F\times\blockset{-1,1}\to\blockset{-1,0,1}$ with
 $b^{-1}(V)\in\mathcal D$ and $\alpha|_V\in C(V,(0,\infty))$
 such that for all $u\in V$, $i\in F$, $\tau\in\blockset{-1,1}$ it holds that
 $\lambda(u,i,\tau)=\sigma(i,\tau)$\dott}
In the following let $I\subseteq b^{-1}(V)$ be a block and for every
$i\in F$ let $z_i\colon I\to\R$ satisfy for all $t\in I$ that
$z_i(t)=y(t)-h_i(b(t))$\cfadd{def:blocks} \cfload.
\argument{the chain rule; \cref{eq:scalar-velocity};
 the assumption that $x\in C^1(J,\R^{n-1}\times\R)$;
 the fact that for all $i\in F$ it holds that $h_i\in C^1(U,\R)$;
 the fact that $I\subseteq b^{-1}(V)$; the fact that $V\subseteq U$;
 the fact that for all $i\in F$, $t\in I$ it holds that $z_i(t)=y(t)-h_i(b(t))$;
 the assumption that for all $t\in J$ it holds that
 $\blockparen{b'(t),y'(t)}=Y(b(t),y(t))$}{
 that for all $i\in F$ it holds that $z_i\in C^1(I,\R)$
 and that for all $i\in F$, $t\in\operatorname{int}(I)$ it holds that
 $z_i'(t)=\Phi_i(b(t),z_i(t))$\dott}
\argument{\cref{eq:scalar-collar}; \cref{lem:scalar-contact};
 the fact that $I$ is a compact interval;
 the fact that for all $i\in F$, $t\in\operatorname{int}(I)$ it holds that
 $z_i'(t)=\Phi_i(b(t),z_i(t))$;
 the fact that $\alpha\circ(b|_I)\in C(I,(0,\infty))$;
 the fact that for all $i\in F$ it holds that $z_i\in C^1(I,\R)$;
 the fact that for all $t\in I$, $i\in F$, $\tau\in\blockset{-1,1}$
 it holds that $\lambda(b(t),i,\tau)=\sigma(i,\tau)$}{
 that for all $i\in F$ it holds that $z_i^{-1}(\blockset{0})$ is convex\dott}
In the following let $s\in\N$, $\blockparen{t_j}_{j=1}^s\in\chains_s(x,A,I)$,
let $B=\blockset{j\in\N\colon j<s}$, and for every $i\in F$ let $E_i\subseteq B$ satisfy
\begin{equation}\llabel{eq:scalar-changes}
 E_i=\blockset{j\in B\colon
 \operatorname{sgn}(z_i(t_j))\ne\operatorname{sgn}(z_i(t_{j+1}))}\ifnocf.
\end{equation}
\cfload[.]
\argument{\cref{eq:scalar-changes}; the intermediate value theorem;
 the fact that for all $i\in F$ it holds that $z_i$ is continuous}{
 that for all $i\in F$, $j\in E_i$ there exists
 $u\in[t_j,t_{j+1}]$ such that $z_i(u)=0$\dott}
\argument{the fact that for all $i\in F$ it holds that
 $z_i^{-1}(\blockset{0})$ is convex;
 the fact that for all $i\in F$, $j\in E_i$ there exists
 $u\in[t_j,t_{j+1}]$ such that $z_i(u)=0$;
 the fact that for all $j,k,l\in B$ with $j<k<l$ it holds that
 $t_{j+1}\le t_k<t_{k+1}\le t_l$}{
 that for all $i\in F$, $j,l\in E_i$, $k\in B$ with $j<k<l$
 it holds that $z_i(t_k)=z_i(t_{k+1})=0$\dott}
\argument{\cref{eq:scalar-changes}; the fact that $\operatorname{sgn}(0)=0$;
 the fact that for all $i\in F$, $j,l\in E_i$, $k\in B$ with $j<k<l$
 it holds that $z_i(t_k)=z_i(t_{k+1})=0$}{
 that for all $i\in F$ it holds that $\#E_i\le2$\dott}
\argument{\cref{eq:scalar-signs}; \cref{eq:scalar-changes};
 the fact that for all $t\in I$ it holds that $b(t)\in U$ and $x(t)=\blockparen{b(t),y(t)}$;
 the fact that for all $i\in F$, $t\in I$ it holds that $z_i(t)=y(t)-h_i(b(t))$;
 the fact that for all $j\in B$ it holds that
 $\mathbf 1_A(x(t_j))\ne\mathbf 1_A(x(t_{j+1}))$}{
 that $B=\bigcup_{i=1}^{p}E_i$\dott}
\argument{the fact that $\#B=s-1$; the fact that $B=\bigcup_{i=1}^{p}E_i$;
 the fact that $F=\blockset{1,2,\ldots,p}$;
 the fact that for all $i\in F$ it holds that $\#E_i\le2$}{
 that for every block $I_0\subseteq b^{-1}(V)$ and every $r\in\N$
 with $\chains_r(x,A,I_0)\ne\emptyset$ it holds that $r\le2p+1$\dott}
\argument{the fact that $2p+1\in\N$;
 the fact that for every block $I_0\subseteq b^{-1}(V)$ and every $r\in\N$
 with $\chains_r(x,A,I_0)\ne\emptyset$ it holds that $r\le2p+1$;
 the fact that $b^{-1}(V)\in\mathcal D$}{
 that there exist $D\in\mathcal D$, $M\in\N$ with $D=b^{-1}(V)$
 and $M=2p+1$ such that for every block $I_0\subseteq D$ it holds that
 $\chains_{M+1}(x,A,I_0)=\emptyset$\dott}
\end{aproof}

\begin{athm}{definition}{def:normalize}
Let $q\in\N\cup\blockset{0}$\cfadd{def:point} \cfload.
Then we denote by $\unitmap_q\colon\R^q\to\R^q$ the function which satisfies
for all $v\in\R^q$ that
$\unitmap_q(v)=\blockbracket{\abs{v}+\mathbf 1_{\blockset{0}}(v)}^{-1}v$ \cfout.
\end{athm}

\begin{athm}{definition}{def:graph-direction}
Let $q\in\N\cup\blockset{0}$, let $J\subseteq\R$ be a nonempty open interval,
let $\mathcal D\subseteq\Power{J}$ be a time filter on $J$, let $\mathcal J\in\mathcal D$,
and let $w\colon \mathcal J\to\R^q$ be a function\cfadd{def:filter}\cfadd{def:point} \cfload.
Then
\begin{enumerate}[label=(\roman*),ref=\roman*]
\item\llabel{it:direction-exists}
we say that $w$ has a limiting direction along $\mathcal D$
if and only if there exists $e\in\R^q$ with $\abs{e}=1$ such that
for all $\epsilon\in(0,\infty)$ there exists $D\in\mathcal D$ with
$D\subseteq \mathcal J$ such that for all $t\in D$ it holds that
$w(t)\ne0$ and $\abs{\unitmap_q(w(t))-e}<\epsilon$
and
\item\llabel{it:direction-absent}
we say that $w$ has no limiting direction along $\mathcal D$
if and only if it does not hold that $w$ has a limiting direction along
$\mathcal D$.
\end{enumerate}
\cfout
\end{athm}

\begin{athm}{lemma}{lem:direction-scale}
Let $q\in\N\cup\blockset{0}$, $v\in\R^q\backslash\blockset{0}$, let
$J\subseteq\R$ be a nonempty open interval, let $\mathcal D\subseteq\Power{J}$ be a time
filter on $J$, let $D\in\mathcal D$, let $w\colon J\to\R^q$ and
$a\colon D\to(0,\infty)$ be functions, and assume $(w|_D)/a\filterto{\mathcal D}v$%
\cfadd{def:filter}\cfadd{def:late}%
\cfadd{def:quotient}\cfadd{def:point} \cfload.
Then $w$ has a limiting direction along $\mathcal D$\cfadd{def:graph-direction} \cfout.
\end{athm}
\begin{aproof}
Throughout this proof for every $\varepsilon\in(0,1)$ let
$H_\varepsilon=\blockset{t\in D\colon\abs{(a(t))^{-1}w(t)-v}<\varepsilon\abs{v}/2}$ \cfload.
\argument{the assumption that $(w|_D)/a\filterto{\mathcal D} v$;
 the fact that for all $\varepsilon\in(0,1)$ it holds that
 $H_\varepsilon=\blockset{t\in D\colon\abs{(a(t))^{-1}w(t)-v}<\varepsilon\abs{v}/2}$;
 the reverse triangle inequality}{
 that for all $\varepsilon\in(0,1)$ it holds that $H_\varepsilon\in\mathcal D$
 and that for all $\varepsilon\in(0,1)$, $t\in H_\varepsilon$ it holds that
 $w(t)\ne0$\dott}
\argument{the triangle inequality; the reverse triangle inequality;
 the fact that for all $\varepsilon\in(0,1)$, $t\in H_\varepsilon$ it holds that
 $a(t)>0$, $w(t)\ne0$,
 and $\abs{(a(t))^{-1}w(t)-v}<\varepsilon\abs{v}/2$}{
 that for all $\varepsilon\in(0,1)$, $t\in H_\varepsilon$ it holds that
 \begin{equation}\llabel{eq:direction-scale}
 \abs{\unitmap_q(w(t))-\unitmap_q(v)}
 \le\abs{v}^{-1}\blockparen[\big]{
   \abs{\abs{v}-(a(t))^{-1}\abs{w(t)}}+\abs{(a(t))^{-1}w(t)-v}}
 <\varepsilon\dott
\end{equation}
}
\argument{\cref{eq:direction-scale}; the fact that $\abs{\unitmap_q(v)}=1$;
 the fact that for all $\varepsilon\in(0,1)$ it holds that $H_\varepsilon\in\mathcal D$;
 the fact that for all $\varepsilon\in(0,1)$, $t\in H_\varepsilon$ it holds that $w(t)\ne0$;
 the fact that for all $\eta\in(0,\infty)$ it holds that
 $\min\blockset{\eta,1/2}\in(0,1)$ and $\min\blockset{\eta,1/2}\le\eta$}{
 that $w$ has a limiting direction along $\mathcal D$\cfadd{def:graph-direction}\dott}
\end{aproof}

\begin{athm}{lemma}{lem:graph-lower}
Let $\mathcal S$ be an o-minimal structure, let $d,m\in\N$,
$j\in\N\cup\blockset{0}$, $R\in\mathrm O(d)$, assume $j<m\le d$,
let $J\subseteq\R$ be a nonempty open interval, let $\mathcal D\subseteq\Power{J}$ be
a time filter on $J$, let $E\subseteq\R^m$ be definable,
let $\gamma\colon E\to\R^d$ be definable and injective,
assume that $\gamma^{-1}\colon\gamma(E)\to E$ is Lipschitz continuous,
let $x\colon J\to\R^d$ and $Q\colon J\to E$ be functions,
assume that $Q$ has complete open type on $\mathcal D$,
assume that $\abs{x-\gamma\circ Q}$ has clearance over $Q$ on $\mathcal D$,
let $h\colon\R^j\to\R^{d-j}$ be definable and Lipschitz continuous,
and let $Z\colon\R^d\to\R^{d-j}$ satisfy for all $u\in\R^j$, $v\in\R^{d-j}$
that $Z(R^{\mathsf T}\blockparen{u,v})=v-h(u)$%
\cfadd{definition:o-minimal-structure}\cfadd{definition:definable-function}%
\cfadd{def:point}\cfadd{def:filter}\cfadd{def:base}\cfadd{def:quotient} \cfload.
Then $Z\circ x$ has a limiting direction along $\mathcal D$\cfadd{def:graph-direction} \cfout.
\end{athm}
\begin{aproof}
Throughout this proof let $G=R^{\mathsf T}\operatorname{Graph}(h)$ \cfload.
\argument{the assumption that $E$ is definable;
 the assumption that $\gamma$ is definable and injective;
 the fact that $\emptyset\ne Q(J)\subseteq E$}{
 that $\gamma(E)$ is nonempty and definable and that $\gamma^{-1}$ is definable\dott}
\argument{\cref{lem:graph-extension}; the fact that $\gamma(E)$ is nonempty and definable;
 the fact that $\gamma^{-1}$ is definable;
 the assumption that $\gamma^{-1}$ is Lipschitz continuous}{
 that there exists a definable Lipschitz continuous $T\colon\R^d\to\R^m$
 such that for all $u\in E$ it holds that $T(\gamma(u))=u$\dott}
\argument{the assumption that $h$ is Lipschitz continuous;
 the assumption that $R\in\mathrm O(d)$;
 the assumption that for all $u\in\R^j$, $v\in\R^{d-j}$ it holds that
 $Z(R^{\mathsf T}\blockparen{u,v})=v-h(u)$; the triangle inequality}{
 that $Z$ is Lipschitz continuous\dott}
In the following let $H=\overline{T(G)}$ and let $K\in[1,\infty)$
satisfy for all $z,z'\in\R^d$ that
$\max\blockset{\abs{T(z)-T(z')},\abs{Z(z)-Z(z')}}\le K\abs{z-z'}$ \cfload.
\argument{the o-minimal dimension theorem \cite{vdD};
 the fact that $G$ and $T$ are definable; the fact that $G\ne\emptyset$;
 the fact that $H=\overline{T(G)}$; the assumption that $j<m\le d$}{
 that $\dim H=\dim T(G)\le \dim G=j<m$\cfadd{def:dimension}
 and that $H$ is a wall in $\R^m$\cfadd{def:wall}\dott}
\argument{the assumption that for all $u\in\R^j$, $v\in\R^{d-j}$ it holds that
 $Z(R^{\mathsf T}\blockparen{u,v})=v-h(u)$;
 the fact that for all $u\in\R^j$, $v\in\R^{d-j}$
 it holds that $R^{\mathsf T}\blockparen{u,h(u)}\in G$ and
 $\abs{R^{\mathsf T}\blockparen{u,v}-R^{\mathsf T}\blockparen{u,h(u)}}=\abs{v-h(u)}$;
 the fact that for all $u\in E$, $z\in G$ it
 holds that $\dist(u,H)\le\abs{T(\gamma(u))-T(z)}
 \le K\abs{\gamma(u)-z}$}{
 that for all $u\in E$ it holds that
 \begin{equation}\llabel{eq:graph-distance}
 \abs{Z(\gamma(u))}\ge\dist(\gamma(u),G)
 \ge K^{-1}\dist(u,H)\dott
\end{equation}
}
In the following let $w=Z\circ\gamma\circ Q$ and let
$U=\blockset{u\in E\colon Z(\gamma(u))\ne0}$ \cfload.
\argument{the assumption that $E$, $\gamma$, and $h$ are definable;
 the assumption that for all $u\in\R^j$, $v\in\R^{d-j}$ it holds that
 $Z(R^{\mathsf T}\blockparen{u,v})=v-h(u)$;
 the assumption that $R\in\mathrm O(d)$;
 the fact that $U=\blockset{u\in E\colon Z(\gamma(u))\ne0}$}{
 that $Z$ and $U$ are definable\dott}
\argument{\cref{eq:graph-distance}; the fact that $\dim H<m$;
 the assumption that $Q$ has complete open type on $\mathcal D$;
 the fact that $H$ is closed and definable;
 the fact that $E\backslash U\subseteq H$}{
 that $Q^{-1}(U)\in\mathcal D$\dott}
In the following let $f\colon U\to\R^{d-j}$ satisfy for all $u\in U$ that
$f(u)=\unitmap_{d-j}(Z(\gamma(u)))$ \cfload.
\argument{the fact that $f$ is definable and bounded; \cref{lem:observation};
 the assumption that $\mathcal D$ is a time filter on $J$;
 the fact that $U$ is definable;
 the assumption that $Q$ has complete open type on $\mathcal D$;
 the fact that $Q^{-1}(U)\in\mathcal D$; the fact that $d-j\in\N$;
 the fact that for all $t\in Q^{-1}(U)$ it holds that
 $f(Q(t))=\abs{w(t)}^{-1}w(t)$;
 the fact that for all $t\in Q^{-1}(U)$ it holds that
 $\abs{\unitmap_{d-j}(w(t))}=1$; the reverse triangle inequality}{
 that there exists
 $e\in\R^{d-j}$ with $\abs{e}=1$ such that
 $\frac{w}{\abs{w}}\filterto{\mathcal D} e$\cfadd{def:late}\dott}
\argument{\cref{eq:graph-distance};
 the fact that $H$ is a wall in $\R^m$\cfadd{def:wall};
 the assumption that $Q$ has complete open type on $\mathcal D$;
 the fact that for all $z,y\in\R^d$ it holds that
 $\abs{Z(z)-Z(y)}\le K\abs{z-y}$;
 the assumption that $\abs{x-\gamma\circ Q}$ has clearance over $Q$ on $\mathcal D$}{
 that there exists $D\in\mathcal D$ with $D\subseteq Q^{-1}(E\backslash H)$
 such that for all $t\in D$ it holds that $\dist(Q(t),H)>0$, $\abs{w(t)}>0$, and
 \begin{equation}\llabel{eq:graph-small}
 \abs{Z(x(t))-w(t)}\abs{w(t)}^{-1}
 \le K^2\abs{x(t)-\gamma(Q(t))}(\dist(Q(t),H))^{-1}\dott
\end{equation}
}
\argument{\cref{eq:graph-small}; the triangle inequality;
 the assumption that $\mathcal D$ is a time filter on $J$;
 the fact that $D\in\mathcal D$;
 the fact that for all $t\in D$ it holds that $\dist(Q(t),H)>0$ and $\abs{w(t)}>0$;
 the fact that $\frac{w}{\abs{w}}\filterto{\mathcal D} e$;
 the assumption that $\abs{x-\gamma\circ Q}$ has clearance over $Q$ on $\mathcal D$}{
 that $\frac{(Z\circ x)|_D}{\abs{w}|_D}\filterto{\mathcal D} e$\dott}
\argument{\cref{lem:direction-scale}; the fact that $\abs{e}=1$;
 the assumption that $\mathcal D$ is a time filter on $J$;
 the fact that $D\in\mathcal D$;
 the fact that for all $t\in D$ it holds that $\abs{w(t)}>0$;
 the fact that $\frac{(Z\circ x)|_D}{\abs{w}|_D}\filterto{\mathcal D} e$}{
 that $Z\circ x$ has a limiting direction along $\mathcal D$\cfadd{def:graph-direction}\dott}
\end{aproof}

\begin{athm}{lemma}{lem:minimal-graph}
Assume \cref{set:failure} \cfload.
Then there exist $\ell\in\blockset{0,1,\ldots,d}$, $R\in\mathrm O(d)$,
a definable Lipschitz continuous $h\colon\R^\ell\to\R^{d-\ell}$,
and $b\in C(J,\R^\ell)$, $w\in C(J,\R^{d-\ell})$ such that
the following statements hold:
\cfadd{def:base}\cfadd{def:graph-direction}\cfadd{definition:definable-function}%
\begin{enumerate}[label=(\roman*),ref=\roman*]
\item\llabel{item:min-dim} It holds that $m\le\ell\le d-2$.
\item\llabel{item:min-origin} It holds that $h(0)=0$.
\item\llabel{item:min-graph} It holds for all $t\in J$ that
 $R x(t)=\blockparen{b(t),h(b(t))+w(t)}$.
\item\llabel{item:min-base} It holds that $b$ has complete open type
 on $\mathcal D$.
\item\llabel{item:min-clearance} It holds that $\abs{w}$ has clearance
 over $b$ on $\mathcal D$.
\item\llabel{item:min-zero} It holds that $\blockset{t\in J\colon w(t)=0}\notin\mathcal D$.
\item\llabel{item:min-direction} It holds that
 $w$ has no limiting direction along $\mathcal D$.
\end{enumerate}
\cfout
\end{athm}
\begin{aproof}
Throughout this proof for every $j\in\blockset{0,1,\ldots,d}$,
$U\in\mathrm O(d)$ and every definable Lipschitz continuous
$f\colon\R^j\to\R^{d-j}$ let $Z_{j,U,f}\colon\R^d\to\R^{d-j}$
satisfy for all $u\in\R^j$, $v\in\R^{d-j}$ that
$Z_{j,U,f}(U^{\mathsf T}\blockparen{u,v})=v-f(u)$%
\cfadd{definition:definable-function}\cfadd{def:point} \cfload.
In the following for every $j\in\blockset{0,1,\ldots,d}$ let
$\mathcal G_j=\blockset{\blockparen{U,f}\in\mathrm O(d)\times(\R^{d-j})^{\R^j}\colon
f\text{ is definable and Lipschitz continuous}}$ and let
$\mathcal B_j=\blockset{\blockparen{U,f}\in\mathcal G_j\colon
Z_{j,U,f}\circ x\text{ has no limiting direction along }\mathcal D}$
\cfadd{def:graph-direction} \cfload.
In the following let $\Lambda=\blockset{j\in\blockset{0,1,\ldots,d}\colon
\mathcal B_j\ne\emptyset}$ and let $\zeta\colon\R^d\to\R^0$ satisfy for all
$z\in\R^d$ that $\zeta(z)=0$ \cfload.
\argument{the fact that $\blockset{v\in\R^0\colon\abs{v}=1}=\emptyset$;
 the fact that $Z_{d,\mathrm{Id}_d,\zeta}\circ x=\zeta\circ x$;
 the fact that $\zeta$ is definable and Lipschitz continuous}{
 that $\blockparen{\mathrm{Id}_d,\zeta}\in\mathcal B_d$ and that $d\in\Lambda$\dott}
\argument{the fact that $d\in\Lambda$; the well-ordering principle}{
 that there exists $\ell\in\Lambda$ such that $\ell=\min\Lambda$\dott}
In the following let $\blockparen{R,h}\in\mathcal B_\ell$ \cfload.
\argument{the fact that $\ell=\min\Lambda$;
 the fact that $\blockparen{R,h}\in\mathcal B_\ell$}{
 that $Z_{\ell,R,h}\circ x$ has no limiting direction along $\mathcal D$
 and that for all $j\in\blockset{0,1,\ldots,d}$, $\blockparen{U,f}\in\mathcal G_j$
 with $j<\ell$ it holds that $Z_{j,U,f}\circ x$ has a limiting
 direction along $\mathcal D$\dott}
In the following let $b\in C(J,\R^\ell)$, $w\in C(J,\R^{d-\ell})$
satisfy for all $t\in J$ that $R x(t)=\blockparen{b(t),h(b(t))+w(t)}$ \cfload.
\argument{\cref{eq:reference}; the assumption that $\mathcal F\subseteq\mathcal D$;
 the assumption that $\mathcal D$ is a time filter on $J$;
 the assumption that $Q$ has complete open type on $\mathcal F$\cfadd{def:base};
 the assumption that $\xi$ has clearance over $Q$ on $\mathcal F$}{
 that $Q$ has complete open type on $\mathcal D$ and that
 $\abs{x-\gamma\circ Q}$ has clearance over $Q$ on $\mathcal D$\cfadd{def:quotient}\dott}
\argument{\cref{lem:graph-lower};
 the fact that $(\ell<m)\implies(1\le m\le d)$;
 the fact that $R\in\mathrm O(d)$;
 the assumption that $\mathcal D$ is a time filter on $J$;
 the assumption that $E$ is definable;
 the fact that $Q$ has complete open type on $\mathcal D$;
 the fact that $\abs{x-\gamma\circ Q}$ has clearance over $Q$ on $\mathcal D$;
 the assumption that $\gamma$ is definable and injective;
 the assumption that $\gamma^{-1}$ is Lipschitz continuous;
 the fact that $h$ is definable and Lipschitz continuous;
 the fact that for all $u\in\R^\ell$, $v\in\R^{d-\ell}$ it holds that
 $Z_{\ell,R,h}(R^{\mathsf T}\blockparen{u,v})=v-h(u)$;
 the fact that $w=Z_{\ell,R,h}\circ x$}{
 that for all $j\in\N\cup\blockset{0}$ with $j=\ell<m$ it holds that
 $w$ has a limiting direction along $\mathcal D$\dott}
\argument{the fact that for all $j\in\N\cup\blockset{0}$ with $j=\ell<m$
 it holds that $w$ has a limiting direction along $\mathcal D$;
 the fact that $w$ has no limiting direction along $\mathcal D$}{
 that $m\le\ell$\dott}
\argument{\cref{eq:block-flow};
 the assumption that $\mathcal D$ is a time filter on $J$\cfadd{def:filter}}{
 that $x\filterto{\mathcal D}0$\dott}
\argument{the fact that $x\filterto{\mathcal D}0$;
 the fact that for all $t\in J$ it holds that $R x(t)=\blockparen{b(t),h(b(t))+w(t)}$;
 the fact that $h$ is continuous}{
 that $b\filterto{\mathcal D}0$ and $w\filterto{\mathcal D}-h(0)$\dott}
\argument{\cref{lem:direction-scale}; the fact that $J\in\mathcal D$;
 the fact that for all $t\in J$ it holds that $\mathbf 1_J(t)=1>0$;
 the fact that $\frac{w}{\mathbf 1_J|_J}=w$; the fact that $w\filterto{\mathcal D}-h(0)$;
 the fact that $w$ has no limiting direction along $\mathcal D$}{
 that $h(0)=0$\dott}

In the following let $q=\max\blockset{0,\ell-1}$, let
$\mathcal H=\blockset{\eta\in\R^{\R^q}\colon
\eta\text{ is definable and Lipschitz continuous}}$,
let $\mathcal I=\blockset{\blockparen{U,\eta}\in\mathrm O(\ell)\times\mathcal H\colon q+1=\ell}$,
and let $\kappa\in[1,\infty)$ satisfy for all $u,v\in\R^\ell$ that
$\abs{h(u)-h(v)}\le \kappa\abs{u-v}$ \cfload.
\argument{the fact that $q=\max\blockset{0,\ell-1}$;
 the fact that $\mathcal I=\blockset{\blockparen{U,\eta}\in\mathrm O(\ell)\times\mathcal H\colon q+1=\ell}$;
 the fact that for every wall $D\subseteq\R^\ell$ it holds that
 $0\le\dim D<\ell$\cfadd{def:dimension}\cfadd{def:wall}}{
 that $(\ell=0)\implies(\mathcal I=\emptyset)$ and that
 for every wall $D\subseteq\R^\ell$ it holds that $q+1=\ell$\dott}
\argument{the fact that for every wall $D\subseteq\R^\ell$ it holds that
 $\dim D\le q<\ell$; \cref{pre:cover}}{
 that for every wall $D\subseteq\R^\ell$ there exists
 $\mathcal P\subseteq\mathcal I$ such that
 \begin{equation}\llabel{eq:graph-wall-cover}
 0<\#\mathcal P<\infty
 \qquad\text{and}\qquad
 D\subseteq\bigcup_{\blockparen{U,\eta}\in\mathcal P}U^{\mathsf T}\operatorname{Graph}(\eta)\dott
\end{equation}
}
In the following for every $i\in\mathcal I$ let $\blockparen{U_i,\eta_i}\in\mathcal I$
satisfy $\blockparen{U_i,\eta_i}=i$, let $\blockparen{s_i,r_i}\colon J\to\R^q\times\R$ satisfy
for all $t\in J$ that $\blockparen{s_i(t),r_i(t)}=U_i b(t)$,
let $u_i\colon J\to\R^\ell$, $\epsilon_i\colon J\to\R$,
$\Delta_i\colon J\to\R^{d-\ell}$, and $W_i\colon J\to\R\times\R^{d-\ell}$
satisfy for all $t\in J$ that $u_i(t)=U_i^{\mathsf T}\blockparen{s_i(t),\eta_i(s_i(t))}$,
$\epsilon_i(t)=r_i(t)-\eta_i(s_i(t))$, $\Delta_i(t)=h(b(t))-h(u_i(t))$, and
$W_i(t)=\blockparen{\epsilon_i(t),w(t)+\Delta_i(t)}$, let
$V_i=\operatorname{diag}(U_i,\mathrm{Id}_{d-\ell})R$, and let
$f_i\colon\R^q\to\R^{d-q}$ satisfy for all
$s\in\R^q$ that
$f_i(s)=\blockparen{\eta_i(s),h(U_i^{\mathsf T}\blockparen{s,\eta_i(s)})}$ \cfload.
\argument{the fact that for all $i\in\mathcal I$ it holds that
 $h$ and $\eta_i$ are definable and Lipschitz continuous;
 the fact that for all $i\in\mathcal I$ it holds that $V_i\in\mathrm O(d)$;
 the fact that for all $i\in\mathcal I$, $t\in J$ it holds that
 $V_i x(t)=\blockparen{s_i(t),r_i(t),h(b(t))+w(t)}$}{
 that for all $i\in\mathcal I$ it holds that
 $\blockparen{V_i,f_i}\in\mathcal G_q$ and $Z_{q,V_i,f_i}\circ x=W_i$\dott}
\argument{the fact that for all $i\in\mathcal I$ it holds that
 $q+1=\ell$, $\blockparen{V_i,f_i}\in\mathcal G_q$, and $Z_{q,V_i,f_i}\circ x=W_i$;
 the fact that for all $j\in\blockset{0,1,\ldots,d}$, $\blockparen{U,f}\in\mathcal G_j$
 with $j<\ell$ it holds that $Z_{j,U,f}\circ x$ has a limiting
 direction along $\mathcal D$}{
 that for all $i\in\mathcal I$ it holds that
 $W_i$ has a limiting direction along $\mathcal D$\dott}
In the following for every $i\in\mathcal I$ let
$D_i=\blockset{t\in J\colon W_i(t)\ne0}$ \cfload.
\argument{the fact that for all $i\in\mathcal I$ it holds that
 $W_i$ has a limiting direction along $\mathcal D$}{
 that for all $i\in\mathcal I$ there exists
 $\blockparen{a,v}\in\R\times\R^{d-\ell}$ with $a^2+\abs{v}^2=1$ such that
 $D_i\in\mathcal D$ and $\frac{W_i}{\abs{W_i}}\filterto{\mathcal D}\blockparen{a,v}$\cfadd{def:quotient}\dott}
In the following for every $i\in\mathcal I$ let
$\blockparen{a_i,v_i}\in\R\times\R^{d-\ell}$ satisfy
$(a_i)^2+\abs{v_i}^2=1$ and $\frac{W_i}{\abs{W_i}}\filterto{\mathcal D}\blockparen{a_i,v_i}$ \cfload.
\argument{the fact that for all $i\in\mathcal I$ it holds that
 $\abs{b-u_i}=\abs{\epsilon_i}$;
 the fact that for all $i\in\mathcal I$, $t\in J$ it holds that
 $\abs{\Delta_i(t)}\le \kappa\abs{b(t)-u_i(t)}$}{
 that for all $i\in\mathcal I$, $t\in J$ it holds that
 \begin{equation}\llabel{eq:graph-lift}
 \abs{W_i(t)-\blockparen{0,w(t)}}
 \le(1+\kappa)\abs{\epsilon_i(t)}\dott
\end{equation}
}
\argument{\cref{eq:graph-lift};
 the fact that for all $i\in\mathcal I$ it holds that $(a_i)^2+\abs{v_i}^2=1$;
 the fact that for all $i\in\mathcal I$ it holds that
 $\frac{\epsilon_i}{\abs{W_i}}\filterto{\mathcal D} a_i$;
 the fact that for all $i\in\mathcal I$ it holds that
 $\frac{W_i}{\abs{W_i}}\filterto{\mathcal D}\blockparen{a_i,v_i}$}{
 that for all $i\in\mathcal I$ with $a_i=0$ it holds that
 $\abs{v_i}=1$ and $\frac{w|_{D_i}}{\abs{W_i}|_{D_i}}\filterto{\mathcal D} v_i$\dott}
\argument{\cref{lem:direction-scale};
 the fact that for all $i\in\mathcal I$ with $a_i=0$ it holds that
 $\abs{v_i}=1$ and $\frac{w|_{D_i}}{\abs{W_i}|_{D_i}}\filterto{\mathcal D} v_i$;
 the fact that for all $i\in\mathcal I$ it holds that $D_i\in\mathcal D$;
 the fact that for all $i\in\mathcal I$, $t\in D_i$ it holds that $\abs{W_i(t)}>0$;
 the fact that $w$ has no limiting direction along $\mathcal D$}{
 that for all $i\in\mathcal I$ it holds that $a_i\ne0$\dott}
\argument{the fact that for all $i\in\mathcal I$ it holds that $a_i\ne0$;
 the fact that for all $i\in\mathcal I$ it holds that
 $\frac{\epsilon_i}{\abs{W_i}}\filterto{\mathcal D} a_i$}{
 that for all $i\in\mathcal I$ it holds that
 \begin{equation}\llabel{eq:graph-sign}
 \blockset{t\in J\colon a_i\epsilon_i(t)>0}\in\mathcal D\dott
\end{equation}
}
\argument{\cref{eq:graph-wall-cover}; \cref{eq:graph-sign};
 the assumption that $\mathcal D$ is a time filter on $J$;
 the fact that for all $i\in\mathcal I$, $t\in J$ it holds that
 $(b(t)\in U_i^{\mathsf T}\operatorname{Graph}(\eta_i))
 \iff(\epsilon_i(t)=0)$}{
 that for every wall $D\subseteq\R^\ell$ it holds that
 $\blockset{t\in J\colon b(t)\notin D}\in\mathcal D$\dott}
\argument{\cref{lem:recurrence.it:ordered} of \cref{lem:recurrence};
 the assumption that $\mathcal D$ is a time filter on $J$ with unbounded
 alternation for $A$ along $x$\cfadd{def:unbounded};
 the assumption that for all $\mathcal G\in\Power{\Power{J}}$ with
 $\mathcal D\subseteq\mathcal G$ and with the property that $\mathcal G$
 is a time filter on $J$ with unbounded alternation for $A$ along $x$
 it holds that $\mathcal G=\mathcal D$}{
 that for all $D\in\mathcal D$, $G\in\Power{J}$ with
 $G\notin\mathcal D$ and $J\backslash G\notin\mathcal D$ it holds that
 \begin{equation}\llabel{eq:graph-wall-visits}
  \exists\,s,t\in D\colon
  (s<t)\land([s,t]\subseteq D)\land(s\in G)\land(t\in J\backslash G)\dott
 \end{equation}}
\argument{\cref{lem:complete}; \cref{eq:graph-wall-visits};
 the assumption that $\mathcal D$ is a time filter on $J$;
 the fact that $b\in C(J,\R^\ell)$;
 the fact that for every wall $D\subseteq\R^\ell$ it holds that
 $J\backslash b^{-1}(D)\in\mathcal D$}{
 that $b$ has complete open type on $\mathcal D$\dott}

In the following let $H=\blockset{u\in\R^\ell\colon R^{\mathsf T}\blockparen{u,h(u)}\in A}$
and let $\mathcal Z=\blockset{t\in J\colon w(t)=0}$ \cfload.
\argument{the assumption that $A$ is definable;
 the fact that $h$ is definable; the fact that $R\in\mathrm O(d)$;
 the fact that $H=\blockset{u\in\R^\ell\colon R^{\mathsf T}\blockparen{u,h(u)}\in A}$;
 the fact that $b$ has complete open type on $\mathcal D$}{
 that there exists $D_0\in\mathcal D$ such that
 $(D_0\subseteq b^{-1}(H))\lor(D_0\subseteq J\backslash b^{-1}(H))$\dott}
\argument{the fact that for all $t\in \mathcal Z$ it holds that
 $\mathbf 1_A(x(t))=\mathbf 1_H(b(t))$;
 the fact that for all $s,t\in D_0$ it holds that
 $\mathbf 1_H(b(s))=\mathbf 1_H(b(t))$}{
 that $\chains_2(x,A,D_0\cap\mathcal Z)=\emptyset$\dott}
\argument{the fact that $D_0\in\mathcal D$;
 the fact that $\chains_2(x,A,D_0\cap\mathcal Z)=\emptyset$;
 the assumption that $\mathcal D$ is a time filter on $J$ with unbounded
 alternation for $A$ along $x$}{
 that $\mathcal Z\notin\mathcal D$\dott}
\argument{the fact that $\R^0=\blockset{0}$; the fact that $J\in\mathcal D$;
 the fact that $\blockset{t\in J\colon w(t)=0}\notin\mathcal D$}{
 that $\ell<d$\dott}

In the following for every $i\in\mathcal I$ let $T_i=\R^\ell\backslash U_i^{\mathsf T}
\operatorname{Graph}(\eta_i)$ and let $g_i\colon T_i\to\R^{d-\ell}$
satisfy for all $s\in\R^q$, $r\in\R$ with $r\ne\eta_i(s)$ that
\begin{equation}\llabel{eq:graph-quotient}
 g_i(U_i^{\mathsf T}(s,r))
 =(r-\eta_i(s))^{-1}
 \blockbracket{h(U_i^{\mathsf T}(s,r))-h(U_i^{\mathsf T}\blockparen{s,\eta_i(s)})}\ifnocf.
\end{equation}
\cfload[.]
\argument{\cref{eq:graph-quotient}; the fact that $h$ is definable;
 the fact that for all $i\in\mathcal I$ it holds that $\eta_i$ is definable;
 the fact that for all $i\in\mathcal I$ it holds that $U_i\in\mathrm O(\ell)$;
 the fact that for all $u,v\in\R^\ell$ it holds that
 $\abs{h(u)-h(v)}\le \kappa\abs{u-v}$}{
 that for all $i\in\mathcal I$ it holds that $g_i$ is bounded and definable\dott}
\argument{\cref{eq:graph-quotient};
 the fact that for all $i\in\mathcal I$ it holds that $U_i\in\mathrm O(\ell)$;
 the fact that for all $i\in\mathcal I$ it holds that
 $b^{-1}(T_i)=\blockset{t\in J\colon\epsilon_i(t)\ne0}$;
 the fact that for all $i\in\mathcal I$, $t\in J$ it holds that
 $\blockparen{s_i(t),r_i(t)}=U_i b(t)$, $\epsilon_i(t)=r_i(t)-\eta_i(s_i(t))$,
 $u_i(t)=U_i^{\mathsf T}\blockparen{s_i(t),\eta_i(s_i(t))}$, and $\Delta_i(t)=h(b(t))-h(u_i(t))$}{
 that for all $i\in\mathcal I$, $t\in b^{-1}(T_i)$ it holds that
 $g_i(b(t))=(\epsilon_i(t))^{-1}\Delta_i(t)$\dott}
\argument{\cref{lem:observation}; \cref{eq:graph-sign};
 the assumption that $\mathcal D$ is a time filter on $J$;
 the fact that $b$ has complete open type on $\mathcal D$;
 the fact that $d-\ell\in\N$;
 the fact that for all $i\in\mathcal I$ it holds that $T_i$ is definable;
 the fact that for all $i\in\mathcal I$ it holds that $g_i$ is bounded and definable;
 the fact that for all $i\in\mathcal I$, $t\in b^{-1}(T_i)$ it holds that
 $g_i(b(t))=(\epsilon_i(t))^{-1}\Delta_i(t)$;
 the fact that for all $i\in\mathcal I$ it holds that
 $b^{-1}(T_i)=\blockset{t\in J\colon\epsilon_i(t)\ne0}\in\mathcal D$}{
 that for all $i\in\mathcal I$ there exists $c\in\R^{d-\ell}$ such that
 $\Delta_i/\epsilon_i\filterto{\mathcal D}c$\dott}
In the following for every $i\in\mathcal I$ let $c_i\in\R^{d-\ell}$
satisfy $\Delta_i/\epsilon_i\filterto{\mathcal D}c_i$ \cfload.
\argument{the fact that for all $i\in\mathcal I$ it holds that
 $a_i\ne0$, $\frac{W_i}{\abs{W_i}}\filterto{\mathcal D}\blockparen{a_i,v_i}$,
 and $\Delta_i/\epsilon_i\filterto{\mathcal D}c_i$;
 the fact that for all $i\in\mathcal I$, $t\in b^{-1}(T_i)$ it holds that
 $(\epsilon_i(t))^{-1}w(t)
 =(\epsilon_i(t))^{-1}(w(t)+\Delta_i(t))-(\epsilon_i(t))^{-1}\Delta_i(t)$;
 the quotient rule for limits}{
 that for all $i\in\mathcal I$ it holds that
 $w/\epsilon_i\filterto{\mathcal D} v_i/a_i-c_i$\dott}
\argument{\cref{eq:graph-sign};
 the fact that for all $i\in\mathcal I$ it holds that
 $a_i\ne0$ and $w/\epsilon_i\filterto{\mathcal D} v_i/a_i-c_i$}{
 that for all $i\in\mathcal I$ it holds that
 $\frac{w}{\abs{\epsilon_i}}\filterto{\mathcal D}\operatorname{sgn}(a_i)(v_i/a_i-c_i)$\dott}
\argument{\cref{lem:direction-scale}; \cref{eq:graph-sign};
 the fact that for all $i\in\mathcal I$ it holds that $b^{-1}(T_i)\in\mathcal D$;
 the fact that for all $i\in\mathcal I$, $t\in b^{-1}(T_i)$ it holds that $\abs{\epsilon_i(t)}>0$;
 the fact that $w$ has no limiting direction along $\mathcal D$;
 the fact that for all $i\in\mathcal I$ it holds that $a_i\ne0$ and
 $\frac{w}{\abs{\epsilon_i}}\filterto{\mathcal D}\operatorname{sgn}(a_i)(v_i/a_i-c_i)$}{
 that for all $i\in\mathcal I$ it holds that $v_i/a_i=c_i$\dott}
\argument{the fact that $\abs{\cdot}$ is continuous;
 the fact that for all $i\in\mathcal I$ it holds that $v_i/a_i=c_i$ and
 $\frac{w}{\abs{\epsilon_i}}\filterto{\mathcal D}\operatorname{sgn}(a_i)(v_i/a_i-c_i)$}{
 that for all $i\in\mathcal I$ it holds that
 $\frac{\abs{w}}{\abs{\epsilon_i}}\filterto{\mathcal D}0$\dott}
In the following for every wall $D\subseteq\R^\ell$ let $\mathcal P_D\subseteq\mathcal I$
satisfy $0<\#\mathcal P_D<\infty$ and
$D\subseteq\bigcup_{i\in\mathcal P_D}U_i^{\mathsf T}\operatorname{Graph}(\eta_i)$
and let $K_D\in[1,\infty)$ satisfy for all $i\in\mathcal P_D$, $u,v\in\R^q$
that $\abs{\eta_i(u)-\eta_i(v)}\le K_D\abs{u-v}$ \cfload.
\argument{\cref{eq:graph-sign};
 the fact that for all $i\in\mathcal I$ it holds that
 $\frac{\abs{w}}{\abs{\epsilon_i}}\filterto{\mathcal D}0$;
 the fact that for every wall $D\subseteq\R^\ell$ it holds that $0<\#\mathcal P_D<\infty$;
 the assumption that $\mathcal D$ is a time filter on $J$}{
 that for every wall $D\subseteq\R^\ell$ and every $\varepsilon\in(0,\infty)$
 it holds that
 $\bigcap_{i\in\mathcal P_D}\blockset{t\in J\colon
 \abs{w(t)}<\varepsilon\abs{\epsilon_i(t)}}\in\mathcal D$\dott}
\argument{the triangle inequality;
 the fact that for every wall $D\subseteq\R^\ell$ and every
 $i\in\mathcal P_D$, $u,v\in\R^q$ it holds that
 $\abs{\eta_i(u)-\eta_i(v)}\le K_D\abs{u-v}$;
 the fact that for every wall $D\subseteq\R^\ell$ and every
 $i\in\mathcal P_D$, $t\in J$, $u\in\R^q$ it holds that
 $\abs{r_i(t)-\eta_i(u)}+K_D\abs{s_i(t)-u}
 \le (1+K_D)\abs{b(t)-U_i^{\mathsf T}\blockparen{u,\eta_i(u)}}$}{
 that for every wall $D\subseteq\R^\ell$ and every $i\in\mathcal P_D$,
 $t\in J$, $z\in U_i^{\mathsf T}\operatorname{Graph}(\eta_i)$ it holds that
 $\abs{\epsilon_i(t)}\le(1+K_D)\abs{b(t)-z}$\dott}
\argument{the fact that for every wall $D\subseteq\R^\ell$ it holds that
 $D\subseteq\bigcup_{i\in\mathcal P_D}U_i^{\mathsf T}\operatorname{Graph}(\eta_i)$;
 the fact that for every wall $D\subseteq\R^\ell$ and every $i\in\mathcal P_D$,
 $t\in J$, $z\in U_i^{\mathsf T}\operatorname{Graph}(\eta_i)$ it holds that
 $\abs{\epsilon_i(t)}\le(1+K_D)\abs{b(t)-z}$;
 the fact that for every wall $D\subseteq\R^\ell$ and every $t\in J$ it holds that
 $\dist(b(t),D)=\inf_{z\in D}\abs{b(t)-z}$}{
 that for every wall $D\subseteq\R^\ell$ and every $t\in J$ it holds that
 \begin{equation}\llabel{eq:graph-clear}
 \min_{i\in\mathcal P_D}\abs{\epsilon_i(t)}
 \le (1+K_D)\dist(b(t),D)\dott
\end{equation}
}
\argument{\cref{eq:graph-clear};
 the assumption that $\mathcal D$ is a time filter on $J$;
 the fact that for every wall $D\subseteq\R^\ell$ it holds that $K_D\ge1$;
 the fact that for every wall $D\subseteq\R^\ell$ and every $\varepsilon\in(0,\infty)$
 it holds that
 $\bigcap_{i\in\mathcal P_D}\blockset{t\in J\colon
 \abs{w(t)}<\varepsilon\abs{\epsilon_i(t)}}\in\mathcal D$}{
 that for every wall $D\subseteq\R^\ell$ and every $\varepsilon\in(0,\infty)$
 it holds that $\blockset{t\in J\colon\abs{w(t)}<\varepsilon
 \dist(b(t),D)}\in\mathcal D$\dott}

In the following let $Y\colon\R^d\to\R^d$ satisfy for all
$z\in\R^d$ that
\begin{equation}\llabel{eq:graph-extended-field}
 Y(Rz)=
 \begin{cases}
 R X(z) &\colon z\in\Omega\\
 0 &\colon z\in\R^d\backslash\Omega\ifnocf.
 \end{cases}
\end{equation}
\cfload[.]
\argument{\cref{eq:graph-extended-field}; the fact that $X$ is definable;
 the assumption that $A$ and $\Omega$ are definable;
 the fact that $R\in\mathrm O(d)$}{
 that $Y$ and $R A$ are definable\dott}
\argument{the fact that $R^{\mathsf T}R=\mathrm{Id}_d$;
 \cref{eq:block-flow};
 the fact that for all $z\in\Omega$ it holds that $Y(Rz)=R X(z)$}{
 that for all $t\in J$ it holds that $(R x)'(t)=Y(R x(t))$
 and $\mathbf 1_{R A}(R x(t))=\mathbf 1_A(x(t))$\dott}
\argument{the fact that for all $t\in J$ it holds that
 $\mathbf 1_{R A}(R x(t))=\mathbf 1_A(x(t))$}{
 that for every block $I\subseteq J$ and every $s\in\N$ it holds that
 $\chains_s(R x,R A,I)=\chains_s(x,A,I)$\dott}
\argument{the assumption that $\mathcal D$ is a time filter on $J$ with
 unbounded alternation for $A$ along $x$;
 the fact that for every block $I\subseteq J$ and every $s\in\N$
 it holds that $\chains_s(R x,R A,I)=\chains_s(x,A,I)$}{
 that $\mathcal D$ is a time filter on $J$ with unbounded alternation for $R A$
 along $R x$\cfadd{def:unbounded}\dott}
\argument{the fact that $Y$ and $R A$ are definable;
 the fact that $R x\in C^1(J,\R^d)$;
 the fact that for all $t\in J$ it holds that $R x(t)=\blockparen{b(t),h(b(t))+w(t)}$
 and $(R x)'(t)=Y(R x(t))$;
 the fact that $b$ has complete open type on $\mathcal D$;
 the assumption that $\mathcal D$ is a time filter on $J$;
 \cref{lem:scalar-crossing}}{
 that
 \begin{equation}\llabel{eq:graph-scalar-case}
 (\ell=d-1)\implies\blockparen*{\begin{gathered}
 \exists\,D\in\mathcal D\colon\exists\,M\in\N\colon\\
 \forall\,s,t\in J\colon ((s\le t)\land([s,t]\subseteq D))
 \implies(\chains_{M+1}(Rx,RA,[s,t])=\emptyset)
 \end{gathered}}\dott
 \end{equation}}
\argument{\cref{eq:graph-scalar-case};
 the fact that $\mathcal D$ is a time filter on $J$ with unbounded
 alternation for $R A$ along $R x$}{
 that $\ell\ne d-1$\dott}
\argument{the fact that $m\le\ell<d$; the fact that $\ell\ne d-1$;
 the fact that $d,\ell\in\N\cup\blockset{0}$}{
 that $m\le\ell\le d-2$\dott}
\end{aproof}

\begin{athm}{lemma}{nri:s2:inverse}
Let $\mathcal S$ be an o-minimal structure, let $m\in\N\cup\blockset{0}$, $j,k\in\N$,
$H\in[1,\infty)$, let $d=m+k$,
let $\delta\colon\R^m\to[0,1]$ be definable with
$\forall\,u,v\in\R^m\colon\abs{\delta(u)-\delta(v)}\le\abs{u-v}$,
let $U=\blockset{u\in\R^m\colon\delta(u)>0}$,
let $h\in C^{j+1}(U,\R^k)$, $N\in C^j(U,\R^{d\times k})$ be definable,
let $P\in C^{j+1}(U,\R^d)$, $S\in C^j(U,\R^{d\times d})$ satisfy
for all $u\in U$ that $P(u)=\blockparen{u,h(u)}$ and $S(u)=\blockparen{DP(u),N(u)}$,
assume for all $u\in U$ that $\det S(u)\ne0$ and
\begin{equation}\llabel{eq:chart:bounds}
 \norm{S(u)}+\norm{(S(u))^{-1}}+
 \delta(u)(\norm{D^2P(u)}+\norm{DN(u)})\le H,
\end{equation}
let $\Phi\colon U\times\R^k\to\R^d$ satisfy for all $u\in U$, $v\in\R^k$
that $\Phi(u,v)=P(u)+N(u)v$,
let $a=(8H^2)^{-1}$, let $\tau=(4H)^{-1}a$, let $\eta=(8H^2)^{-1}\tau$,
and let $V\subseteq U\times\R^k$ satisfy
\begin{equation}\llabel{eq:chart:tube}
 V=\blockset{\blockparen{u,y}\in U\times\R^k\colon\abs{y-h(u)}<\tau\delta(u)}\cfadd{definition:o-minimal-structure}\cfadd{definition:definable-function}\cfadd{def:point}\ifnocf.
\end{equation}
\cfload[.]
Then there exists a definable $Y\in C^j(V,U\times\R^k)$ such that
\begin{enumerate}[label=(\roman*),ref=\roman*]
\item\llabel{it:chart:right}
it holds for all $z\in V$ that $\Phi(Y(z))=z$,
\item\llabel{it:chart:error}
it holds for all $u\in U$, $w\in\R^k$, $z\in V$ with $z=P(u)+\blockparen{0,w}$ that
\begin{equation}\llabel{eq:chart:error}
 \abs{Y(z)-\blockparen{u,0}}\le 2H\abs{w}
 \qquad\text{and}\qquad
 \abs{Y(z)-\blockparen{u,0}-(S(u))^{-1}\blockparen{0,w}}
 \le 16H^4(\delta(u))^{-1}\abs{w}^2,
\end{equation}
and
\item\llabel{it:chart:left}
it holds for all $u\in U$, $v\in\R^k$ with $\abs{v}<\eta\delta(u)$
that $\Phi(u,v)\in V$ and $Y(\Phi(u,v))=\blockparen{u,v}$.
\end{enumerate}
\cfout
\end{athm}
\begin{aproof}
Throughout this proof for every $u\in U$ let
$D_u=\blockset{p\in\R^d\colon\abs{p-\blockparen{u,0}}\le a\delta(u)}$ \cfload.
\argument{the assumption that for all $b,u\in\R^m$ it holds that
$\abs{\delta(b)-\delta(u)}\le\abs{b-u}$;
the fact that $a\le1/2$}{
that for all $u\in U$ it holds that $D_u\subseteq U\times\R^k$ and
$\forall\,\blockparen{b,v}\in D_u\colon\delta(b)\ge\delta(u)-\abs{b-u}\ge\delta(u)/2>0$\dott}
\argument{\cref{eq:chart:bounds}; the mean value inequality;
the fact that for all $u\in U$ it holds that $D_u$ is convex;
the fact that for all $u\in U$, $\blockparen{b,v}\in D_u$ it holds that $\delta(b)\ge\delta(u)/2$;
the fact that for all $\blockparen{b,v}\in U\times\R^k$, $s\in\R^m$, $t\in\R^k$ it holds that
$D\Phi(b,v)\blockparen{s,t}=S(b)\blockparen{s,t}+DN(b)[s]v$}{
that for all $u\in U$, $\blockparen{b,v}\in D_u$ it holds that
\begin{equation}\llabel{eq:chart:variation}
 \norm{D\Phi(b,v)-S(u)}
 \le 2H(\delta(u))^{-1}(\abs{b-u}+\abs{v})
 \le 4H(\delta(u))^{-1}\abs{\blockparen{b,v}-\blockparen{u,0}}\dott
\end{equation}}
In the following for every $z=\blockparen{u,y}\in V$ let $T_z\colon D_u\to\R^d$
satisfy for all $p\in D_u$ that $T_z(p)=p-(S(u))^{-1}(\Phi(p)-z)$.
\argument{\cref{eq:chart:bounds,eq:chart:variation,eq:chart:tube}; the mean value inequality;
the fact that for all $u\in U$ it holds that $D_u$ is convex and that $\Phi(u,0)=P(u)$;
the fact that for all $z=\blockparen{u,y}\in V$, $p\in D_u$ it holds that
$T_z(p)=p-(S(u))^{-1}(\Phi(p)-z)$;
the fact that $H\tau=a/4$; the fact that $4H^2a=1/2$}{
that for all $z=\blockparen{u,y}\in V$ it holds that
$\abs{T_z(u,0)-\blockparen{u,0}}\le H\abs{z-P(u)}<a\delta(u)/4$ and
\begin{equation}\llabel{eq:chart:contract}
 \forall\,p,p'\in D_u\colon \abs{T_z(p)-T_z(p')}\le\tfrac12\abs{p-p'}\dott
\end{equation}}
\argument{\cref{eq:chart:contract}; the triangle inequality;
the fact that for all $z=\blockparen{u,y}\in V$ it holds that
$\abs{T_z(u,0)-\blockparen{u,0}}<a\delta(u)/4$;
the fact that for all $u\in U$ it holds that $\blockparen{u,0}\in D_u$}{
that for all $z=\blockparen{u,y}\in V$ it holds that $T_z(D_u)\subseteq D_u$\dott}
\argument{\cref{eq:chart:contract}; the Banach fixed point theorem;
the fact that for all $u\in U$ it holds that $D_u$ is nonempty and closed;
the fact that for all $z=\blockparen{u,y}\in V$ it holds that $T_z(D_u)\subseteq D_u$ and
$\abs{T_z(u,0)-\blockparen{u,0}}\le H\abs{z-P(u)}<a\delta(u)/4$;
the fact that for all $z=\blockparen{u,y}\in V$, $p\in D_u$ it holds that
$(T_z(p)=p)\Leftrightarrow(\Phi(p)=z)$;
the triangle inequality}{
that for all $z=\blockparen{u,y}\in V$ there exists $p_*\in D_u$ such that
\begin{equation}\llabel{eq:chart:unique}
 \blockset{p\in D_u\colon\Phi(p)=z}=\blockset{p_*}
 \qquad\text{and}\qquad
 \abs{p_*-\blockparen{u,0}}\le2H\abs{z-P(u)}<a\delta(u)/2\dott
\end{equation}}
\argument{\cref{eq:chart:unique}; the fact that $V$ is definable;
the fact that $\Phi$ and $\delta$ are definable;
the fact that for all $u\in U$ it holds that $D_u\subseteq U\times\R^k$}{
that there exists a definable $Y\colon V\to U\times\R^k$ such that
for all $z=\blockparen{u,y}\in V$ it holds that
\begin{equation}\llabel{eq:chart:branch}
 \blockset{p\in U\times\R^k\colon
 (\abs{p-\blockparen{u,0}}<a\delta(u))\land(\Phi(p)=z)}=\blockset{Y(z)}\dott
\end{equation}}
\argument{\cref{eq:chart:branch,eq:chart:unique}}{
that for all $z=\blockparen{u,y}\in V$ it holds that $\Phi(Y(z))=z$ and
$\abs{Y(z)-\blockparen{u,0}}\le2H\abs{z-P(u)}<a\delta(u)/2$\dott}
\argument{\cref{eq:chart:bounds,eq:chart:variation,eq:chart:branch};
the fact that $4H^2a=1/2$;
the assumption that for all $u\in U$ it holds that $\det S(u)\ne0$;
the Neumann series theorem}{
that for all $z\in V$ it holds that $\det D\Phi(Y(z))\ne0$\dott}
\argument{the inverse function theorem;
the fact that $U$ and $V$ are open;
the fact that for all $z\in V$ it holds that $\Phi(Y(z))=z$;
the fact that $\Phi\in C^j(U\times\R^k,\R^d)$;
the fact that $\delta$ is continuous;
the fact that for all $z\in V$ it holds that $\det D\Phi(Y(z))\ne0$;
the fact that for all $z=\blockparen{u,y}\in V$ it holds that
$\abs{Y(z)-\blockparen{u,0}}<a\delta(u)/2$}{
that for all $z\in V$ there exist an open $W\subseteq V$ and
$Z\in C^j(W,U\times\R^k)$ with $z\in W$ and $Z(z)=Y(z)$
such that for all $\blockparen{b,c}\in W$ it holds that $\Phi(Z(b,c))=\blockparen{b,c}$ and
$\abs{Z(b,c)-\blockparen{b,0}}<a\delta(b)$\dott}
\argument{\cref{eq:chart:branch};
the fact that for all $z\in V$ there exist an open $W\subseteq V$ and
$Z\in C^j(W,U\times\R^k)$ with $z\in W$
such that for all $\blockparen{b,c}\in W$ it holds that $\Phi(Z(b,c))=\blockparen{b,c}$ and
$\abs{Z(b,c)-\blockparen{b,0}}<a\delta(b)$}{
that for all $z\in V$ there exists an open $W\subseteq V$ with $z\in W$
such that $Y|_W\in C^j(W,U\times\R^k)$\dott}
\argument{the fact that for all $z\in V$ there exists an open $W\subseteq V$
with $z\in W$ such that $Y|_W\in C^j(W,U\times\R^k)$}{
that $Y\in C^j(V,U\times\R^k)$\dott}
\argument{\cref{eq:chart:bounds,eq:chart:variation,eq:chart:branch};
the fact that for all $z\in V$ it holds that $\Phi(Y(z))=z$;
the fact that for all $z=\blockparen{u,y}\in V$ it holds that
$\abs{Y(z)-\blockparen{u,0}}\le2H\abs{z-P(u)}$;
the fact that for all $u\in U$ it holds that $D_u$ is convex and that $\Phi(u,0)=P(u)$;
the mean value inequality}{
that for all $z=\blockparen{u,y}\in V$ it holds that
\begin{equation}\llabel{eq:chart:quadratic}
 \abs{Y(z)-\blockparen{u,0}-(S(u))^{-1}(z-P(u))}
 \le4H^2(\delta(u))^{-1}\abs{Y(z)-\blockparen{u,0}}^2
 \le16H^4(\delta(u))^{-1}\abs{z-P(u)}^2\dott
\end{equation}}
\argument{\cref{eq:chart:quadratic};
the fact that for all $z=\blockparen{u,y}\in V$ it holds that
$\abs{Y(z)-\blockparen{u,0}}\le2H\abs{z-P(u)}$;
the assumption that for all $u\in U$ it holds that $P(u)=\blockparen{u,h(u)}$}{
that for all $u\in U$, $w\in\R^k$, $z\in V$ with $z=P(u)+\blockparen{0,w}$
it holds that $\abs{Y(z)-\blockparen{u,0}}\le2H\abs{w}$ and
$\abs{Y(z)-\blockparen{u,0}-(S(u))^{-1}\blockparen{0,w}}\le16H^4(\delta(u))^{-1}\abs{w}^2$\dott}
\argument{\cref{eq:chart:bounds}; the fact that $H\eta<1/2$;
the assumption that for all $b,u\in\R^m$ it holds that
$\abs{\delta(b)-\delta(u)}\le\abs{b-u}$;
the assumption that for all $u\in U$, $v\in\R^k$ it holds that $\Phi(u,v)=P(u)+N(u)v$;
the assumption that for all $u\in U$ it holds that $P(u)=\blockparen{u,h(u)}$ and $S(u)=\blockparen{DP(u),N(u)}$}{
that for all $u\in U$, $v\in\R^k$, $\blockparen{b,c}\in\R^m\times\R^k$ with
$\abs{v}<\eta\delta(u)$ and $\blockparen{b,c}=\Phi(u,v)$ it holds that
$\abs{b-u}\le H\abs{v}<\delta(u)/2$, $\abs{c-h(u)}\le H\abs{v}$,
$[u,b]\subseteq U$, and $\delta(b)>\delta(u)/2$\dott}
\argument{\cref{eq:chart:bounds}; the mean value inequality; the triangle inequality;
the fact that for all $u\in U$ it holds that $\norm{Dh(u)}\le\norm{DP(u)}\le\norm{S(u)}\le H$;
the fact that for all $u\in U$, $v\in\R^k$, $\blockparen{b,c}\in\R^m\times\R^k$ with
$\abs{v}<\eta\delta(u)$ and $\blockparen{b,c}=\Phi(u,v)$ it holds that
$\abs{b-u}\le H\abs{v}$, $\abs{c-h(u)}\le H\abs{v}$, $[u,b]\subseteq U$,
and $\delta(b)>\delta(u)/2$;
the fact that $2(H+H^2)\eta\le\tau$; the fact that $2(H+1)\eta\le a$}{
that for all $u\in U$, $v\in\R^k$, $\blockparen{b,c}\in\R^m\times\R^k$ with
$\abs{v}<\eta\delta(u)$ and $\blockparen{b,c}=\Phi(u,v)$ it holds that
$\abs{c-h(b)}\le(H+H^2)\abs{v}<\tau\delta(b)$ and
$\abs{\blockparen{u,v}-\blockparen{b,0}}\le(H+1)\abs{v}<a\delta(b)$\dott}
\argument{\cref{eq:chart:tube,eq:chart:branch};
the fact that for all $u\in U$, $v\in\R^k$, $\blockparen{b,c}\in\R^m\times\R^k$ with
$\abs{v}<\eta\delta(u)$ and $\blockparen{b,c}=\Phi(u,v)$ it holds that
$\delta(b)>0$, $\abs{c-h(b)}<\tau\delta(b)$, and $\abs{\blockparen{u,v}-\blockparen{b,0}}<a\delta(b)$}{
that for all $u\in U$, $v\in\R^k$ with $\abs{v}<\eta\delta(u)$
it holds that $\Phi(u,v)\in V$ and $Y(\Phi(u,v))=\blockparen{u,v}$\dott}
\end{aproof}

\begin{athm}{lemma}{nri:s2:frame}
Let $\mathcal S$ be an o-minimal structure, let $m\in\N\cup\blockset{0}$, $k\in\N$,
$L,\epsilon\in(0,\infty)$, $\beta\in\mathbb Q\cap(0,1]$, let $d=m+k$,
let $\mathbb B=\blockset{z\in\R^d\colon\abs z<\epsilon}$,
let $\mathsf M\in C(\mathbb B,\R^{d\times d})$ be definable,
assume for all $z\in\mathbb B$ that $\mathsf M(z)$ is symmetric and positive definite,
assume that $\mathsf M$ has the annular bound at $0$ with parameters $\blockparen{L,\epsilon,\beta}$,
let $J\subseteq\R$ be a nonempty open interval, let $\mathcal D\subseteq\Power{J}$ be a time filter on $J$,
let $b\colon J\to\R^m$ satisfy $b\filterto{\mathcal D}0$,
assume that $b$ has complete open type on $\mathcal D$,
let $h\colon\R^m\to\R^k$ be definable and Lipschitz continuous,
assume $h(0)=0$,
let $P\colon\R^m\to\R^d$ satisfy for all $u\in\R^m$ that
$P(u)=\blockparen{u,h(u)}$, let $\mathcal U=P^{-1}(\mathbb B)$,
for every $u\in\mathcal U$ let $M_u=\mathsf M(P(u))$,
and let $E\in\R^{d\times k}$ satisfy for all $v\in\R^k$ that $Ev=\blockparen{0,v}$%
\cfadd{definition:o-minimal-structure}\cfadd{definition:definable-function}%
\cfadd{def:point}\cfadd{def:dimension}\cfadd{def:annular}\cfadd{def:euclidean}%
\cfadd{def:filter}\cfadd{def:base}\cfadd{def:late} \cfload.
Then for all $j\in\N\cap[3,\infty)$ there exist
$H\in[1,\infty)$, an open definable $U\subseteq\mathcal U$,
a definable $\delta\colon\R^m\to[0,1]$,
$N_H\in C^j(U,\R^{m\times k})$, $N_V\in C^j(U,\R^{k\times k})$,
and a definable $N\in C^j(U,\R^{d\times k})$
with $b^{-1}(U)\in\mathcal D$ such that
the following statements hold:
\begin{enumerate}[label=(\roman*),ref=\roman*]
\item\llabel{it:chart:components}
It holds for all $u\in U$ that
$N(u)=\blockparen{N_H(u)^{\mathsf T},N_V(u)^{\mathsf T}}^{\mathsf T}$.
\item\llabel{it:chart:smooth}
It holds that $P|_U\in C^{j+1}(U,\R^d)$.
\item\llabel{it:chart:metric-regularity}
It holds that $\mathsf M\circ(P|_U)\in C^j(U,\R^{d\times d})$.
\item\llabel{it:chart:domain}
It holds that $(m>0)\implies(0\notin U)$.
\item\llabel{it:chart:positive-distance}
It holds that $U=\delta^{-1}((0,1])$.
\item\llabel{it:chart:distance-function}
It holds for all $u\in\R^m$ that $\delta(u)=\inf(\blockset{1}\cup\blockset{\abs{u-y}\colon y\in\R^m\backslash U})$.
\item\llabel{it:chart:point}
It holds for all $u\in U$ with $m=0$ that
$P(u)=0$, $\delta(u)=1$, and $N(u)=(M_u)^{-1/2}$.
\item\llabel{it:chart:metric}
It holds for all $u\in U\backslash\blockset{0}$ that
$\norm{D(\mathsf M\circ(P|_U))(u)}\le H\weightchi(u)$.
\item\llabel{it:chart:frame}
It holds for all $u\in U$ that $DP(u)^{\mathsf T}M_uN(u)=0$.
\item\llabel{it:chart:normalization}
It holds for all $u\in U$ that $N(u)^{\mathsf T}M_uN(u)=\mathrm{Id}_k$.
\item\llabel{it:chart:transverse}
It holds for all $u\in U$ that
$N(u)^{\mathsf T}M_u E(N_V(u)-Dh(u)N_H(u))=\mathrm{Id}_k$.
\item\llabel{it:chart:derivatives}
It holds for all $u\in U$, $S\in\R^{d\times d}$, $g\in\R^{m\times m}$
with $S=\blockparen{DP(u),N(u)}$ and $g=DP(u)^{\mathsf T}M_uDP(u)$ that
$\det(S)\det(g)\ne0$ and
$\norm{S}+\norm{S^{-1}}+\norm{g}+\norm{g^{-1}}
+\delta(u)(\norm{D^2P(u)}+\norm{DN(u)})\le H$.
\end{enumerate}
\cfout
\end{athm}
\begin{aproof}
Throughout this proof let $j\in\N\cap[3,\infty)$ and for every
$r\in\blockset{d,k,m}$ let $I_r=\blockset{i\in\N\colon i\le r}$.
\argument{the assumption that $\mathsf M$ is continuous;
the assumption that for all $z\in\mathbb B$ it holds that
$\mathsf M(z)$ is symmetric and positive definite;
the assumption that $h$ is Lipschitz continuous; the fact that $P(0)=0$;
the fact that for all $u\in\R^m$ it holds that $\abs{P(u)}\ge\abs{u}$}{
that there exist $\lambda\in[\max\blockset{L,1},\infty)$, $\rho\in(0,\epsilon)$
with $\blockset{u\in\R^m\colon\abs{u}<\rho}\subseteq\mathcal U$ such that for all
$u,v\in\R^m$, $z\in\R^d$ with $\max\blockset{\abs{u},\abs{v}}<\rho$
it holds that $\abs{P(u)-P(v)}\le\lambda\abs{u-v}$ and
$\lambda^{-1}\abs{z}^2\le z^{\mathsf T}M_u z\le\lambda\abs{z}^2$\dott}
\argument{the assumption that $\mathsf M$ has the annular bound at $0$ with
parameters $\blockparen{L,\epsilon,\beta}$; the fact that $\lambda\ge L$;
the fact that for all $u,v\in\R^m$ with $\max\blockset{\abs{u},\abs{v}}<\rho$
it holds that $P(u),P(v)\in \mathbb B$, $\abs{P(u)}\ge\abs{u}$,
and $\abs{P(u)-P(v)}\le\lambda\abs{u-v}$}{
that for all $u,v\in\mathcal U$ with $\max\blockset{\abs{u},\abs{v}}<\rho$
and $0<2\lambda\abs{u-v}\le\abs{u}$ it holds that
\begin{equation}\llabel{eq:chart:restriction}
 \norm{M_u-M_v}\le L\abs{P(u)}^{\beta-1}\abs{P(u)-P(v)}
 \le\lambda^2\abs{u}^{\beta-1}\abs{u-v}\dott
\end{equation}}
\argument{definable $C^{j+1}$ cell decomposition \cite[Theorems~6.6--6.7]{Coste};
the assumption that $b$ has complete open type on $\mathcal D$;
the assumption that $b\filterto{\mathcal D}0$;
the fact that $\blockset{u\in\R^m\colon\abs{u}<\rho}\subseteq\mathcal U$;
the fact that $P$ and $\mathsf M$ are definable}{
that there exists an open definable
$W\subseteq\blockset{u\in\R^m\colon\abs{u}<\rho}$
such that $b^{-1}(W)\in\mathcal D$,
$(m>0)\implies(0\notin W)$,
$P|_W\in C^{j+1}(W,\R^d)$, and
$\mathsf M\circ(P|_W)\in C^j(W,\R^{d\times d})$\dott}
\argument{\cref{eq:chart:restriction}; the fact that $W$ is open;
the fact that $W\subseteq\blockset{u\in\R^m\colon\abs{u}<\rho}\subseteq\mathcal U$;
the fact that $\mathsf M\circ(P|_W)\in C^j(W,\R^{d\times d})$}{
that for all $u\in W\backslash\blockset{0}$ it holds that
$\norm{D(\mathsf M\circ(P|_W))(u)}\le\lambda^2\weightchi(u)$\dott}

In the following let $g\colon W\to\R^{m\times m}$ satisfy for all
$u\in W$ that $g(u)=DP(u)^{\mathsf T}M_uDP(u)$.
\argument{the fact that for all $u\in W$, $s\in\R^m$ it holds that
$\abs{s}\le\abs{DP(u)s}\le\lambda\abs{s}$;
the fact that for all $u\in W$, $z\in\R^d$ it holds that
$\lambda^{-1}\abs{z}^2\le z^{\mathsf T}M_u z\le\lambda\abs{z}^2$;
the fact that for all $u\in W$ it holds that $g(u)=DP(u)^{\mathsf T}M_uDP(u)$}{
that for all $u\in W$, $s\in\R^m$ it holds that
$\lambda^{-1}\abs{s}^2\le s^{\mathsf T}g(u)s\le\lambda^3\abs{s}^2$\dott}
\argument{the fact that for all $u\in W$, $s\in\R^m$ it holds that
$s^{\mathsf T}g(u)s\ge\lambda^{-1}\abs{s}^2$;
the fact that for all $A\in\R^{0\times0}$ it holds that $\det A=1$\cfadd{def:dimension}}{
that for all $u\in W$ it holds that $\det g(u)\ne0$\dott}
\argument{the fact that for all $u\in W$ it holds that $\det g(u)\ne0$;
the fact that for all $u\in W$ it holds that
$g(u)=DP(u)^{\mathsf T}M_uDP(u)$ and $M_u=\mathsf M(P(u))$;
the fact that $P|_W\in C^{j+1}(W,\R^d)$;
the fact that $\mathsf M\circ(P|_W)\in C^j(W,\R^{d\times d})$;
the fact that $P$ and $\mathsf M$ are definable; Cramer's rule}{
that there exists a definable $R\in C^j(W,\R^{d\times k})$
such that for all $u\in W$ it holds that
\begin{equation}\llabel{eq:chart:project}
 R(u)=E-DP(u)(g(u))^{-1}DP(u)^{\mathsf T}M_u E\dott
\end{equation}}
\argument{\cref{eq:chart:project};
the fact that for all $u\in W$ it holds that $\det g(u)\ne0$;
the fact that for all $u\in W$ it holds that $g(u)=DP(u)^{\mathsf T}M_uDP(u)$;
the fact that for all $u\in W$ it holds that
$E\R^k\cap DP(u)\R^m=\blockset{0}$ and $\ker E=\blockset{0}$}{
that for all $u\in W$ it holds that
$DP(u)^{\mathsf T}M_u R(u)=0$ and $\ker R(u)=\blockset{0}$\dott}
\argument{the assumption that for all $z\in \mathbb B$ it holds that
$\mathsf M(z)$ is symmetric and positive definite;
the fact that for all $u\in W$ it holds that $\ker R(u)=\blockset{0}$}{
that for all $u\in W$ it holds that $R(u)^{\mathsf T}M_uR(u)$ is symmetric and positive definite\dott}
In the following let $\mathcal H=\blockset{A\in\R^{k\times k}\colon A=A^{\mathsf T}}$
and let $\mathcal P=\blockset{A\in\mathcal H\colon
\forall\,v\in\R^k\backslash\blockset{0}\colon v^{\mathsf T}Av>0}$ \cfload.
In the following let $F\colon\mathcal H\to\mathcal H$ satisfy for all
$A\in\mathcal H$ that $F(A)=A^2$.
\argument{the product rule; the fact that for all $A\in\mathcal H$ it holds that $F(A)=A^2$}{
that for all $A\in\mathcal P$, $Z\in\mathcal H$ it holds that
$DF(A)[Z]=AZ+ZA$\dott}
\argument{the spectral theorem;
the fact that for all $A\in\mathcal P$, $Z\in\mathcal H$, $\mu\in(0,\infty)^k$,
$i,\ell\in I_k$ with $A=\operatorname{diag}(\blockparen{\mu_j}_{j\in I_k})$
it holds that $(AZ+ZA)_{i\ell}=(\mu_i+\mu_\ell)Z_{i\ell}$;
the fact that for all $A\in\mathcal P$, $Z\in\mathcal H$ it holds that
$DF(A)[Z]=AZ+ZA$}{
that for all $A\in\mathcal P$ it holds that
$DF(A)\colon\mathcal H\to\mathcal H$ is a linear isomorphism\dott}
\argument{the inverse function theorem; the spectral theorem;
the fact that for all $A\in\mathcal P$ it holds that
$DF(A)\colon\mathcal H\to\mathcal H$ is a linear isomorphism;
the fact that $F|_{\mathcal P}\in C^\infty(\mathcal P,\mathcal P)$;
the fact that $\mathcal P$ is open in $\mathcal H$;
the fact that $F|_{\mathcal P}$ is bijective;
the fact that $\blockset{\blockparen{A,B}\in\mathcal P^2\colon B^2=A}$ is definable;
Cramer's rule}{
that there exists a definable $K\in C^\infty(\mathcal P,\mathcal P)$
such that for all $A\in\mathcal P$ it holds that $K(A)=A^{-1/2}$\dott}
In the following let $\widehat N\colon W\to\R^{d\times k}$,
$\widehat N_H\colon W\to\R^{m\times k}$, $\widehat N_V\colon W\to\R^{k\times k}$,
and $S\colon W\to\R^{d\times d}$ satisfy for all $u\in W$ that
$\widehat N(u)=R(u)K(R(u)^{\mathsf T}M_uR(u))$,
$\widehat N(u)=\blockparen{\widehat N_H(u)^{\mathsf T},\widehat N_V(u)^{\mathsf T}}^{\mathsf T}$,
and $S(u)=\blockparen{DP(u),\widehat N(u)}$.
\argument{the fact that $K$ is definable;
the fact that $K\in C^\infty(\mathcal P,\mathcal P)$;
the fact that for all $A\in\mathcal P$ it holds that $K(A)=A^{-1/2}$;
the fact that $R$ is definable; the fact that $R\in C^j(W,\R^{d\times k})$;
the fact that $\mathsf M\circ(P|_W)$ is definable;
the fact that $\mathsf M\circ(P|_W)\in C^j(W,\R^{d\times d})$;
the fact that for all $u\in W$ it holds that $R(u)^{\mathsf T}M_uR(u)\in\mathcal P$;
the fact that for all $u\in W$ it holds that
$\widehat N(u)=R(u)K(R(u)^{\mathsf T}M_uR(u))$ and
$S(u)=\blockparen{DP(u),\widehat N(u)}$;
the fact that for all $u\in W$ it holds that $g(u)=DP(u)^{\mathsf T}M_uDP(u)$;
the fact that for all $u\in W$ it holds that $\ker R(u)=\blockset{0}$
and $DP(u)^{\mathsf T}M_u R(u)=0$}{
that $\widehat N$ is definable,
that $\widehat N\in C^j(W,\R^{d\times k})$, and that for all $u\in W$ it holds that
\begin{equation}\llabel{eq:chart:block}
 S(u)^{\mathsf T}M_u S(u)=\operatorname{diag}(g(u),\mathrm{Id}_k)\dott
\end{equation}}
\argument{\cref{eq:chart:block}; the fact that for all $u\in W$ it holds that
$\widehat N(u)-DP(u)\widehat N_H(u)=E(\widehat N_V(u)-Dh(u)\widehat N_H(u))$}{
that for all $u\in W$ it holds that
$\widehat N(u)^{\mathsf T}M_u E(\widehat N_V(u)-Dh(u)\widehat N_H(u))=\mathrm{Id}_k$\dott}
\argument{\cref{eq:chart:block}; the spectral theorem;
the fact that for all $u\in W$, $z\in\R^d$ it holds that
$\lambda^{-1}\abs{z}^2\le z^{\mathsf T}M_u z\le\lambda\abs{z}^2$;
the fact that for all $u\in W$, $s\in\R^m$ it holds that
$\lambda^{-1}\abs{s}^2\le s^{\mathsf T}g(u)s\le\lambda^3\abs{s}^2$}{
that for all $u\in W$ it holds that
$\det(S(u))\det(g(u))\ne0$ and
$\max\blockset{\norm{S(u)},\norm{(S(u))^{-1}},\norm{g(u)},\norm{(g(u))^{-1}}}\le\lambda^3$\dott}

In the following for every $p,q\in I_d$ let $\psi_{pq}\colon W\to\R$
satisfy for all $u\in W$ that $\psi_{pq}(u)=(S(u))_{pq}$.
In the following let $\mathcal F=\blockset{f\in\R^W\colon
\exists\,p,q\in I_d\colon f=\psi_{pq}}$ and for every
$i\in I_m$ let $e_i=\blockparen{\mathbf 1_{\blockset{i}}(\ell)}_{\ell\in I_m}$.
\argument{cell decomposition \cite{vdD};
the assumption that $b$ has complete open type on $\mathcal D$;
the assumption that $\mathcal D$ is a time filter on $J$;
the fact that $\#\mathcal F\le d^2$; the fact that $\#I_m=m$;
the fact that $b^{-1}(W)\in\mathcal D$;
the fact that for all $f\in\mathcal F$ it holds that $f$ is definable and that $f\in C^2(W,\R)$}{
that there exists an open definable $U\subseteq W$ with $b^{-1}(U)\in\mathcal D$
such that for all $f\in\mathcal F$, $i\in I_m$,
$u,v\in U$ it holds that
\begin{equation}\llabel{eq:chart:sign}
 \partial_i f(u)\partial_i f(v)\ge0
 \qquad\text{and}\qquad
 \partial_i^2 f(u)\partial_i^2 f(v)\ge0\dott
\end{equation}}
In the following let $N=\widehat N|_U$, let $N_H=\widehat N_H|_U$,
let $N_V=\widehat N_V|_U$, and let $\delta\colon\R^m\to[0,1]$ satisfy for all
$u\in\R^m$ that $\delta(u)=\inf(\blockset{1}\cup\blockset{\abs{u-y}\colon
y\in\R^m\backslash U})$ \cfload.
\argument{the fact that $U$ is open and definable;
the fact that for all $u\in\R^m$ it holds that
$\delta(u)=\inf(\blockset{1}\cup\blockset{\abs{u-y}\colon y\in\R^m\backslash U})$;
the fact that $\widehat N$ is definable;
the fact that $\widehat N\in C^j(W,\R^{d\times k})$;
the fact that for all $u\in W$ it holds that
$\widehat N(u)=\blockparen{\widehat N_H(u)^{\mathsf T},\widehat N_V(u)^{\mathsf T}}^{\mathsf T}$;
the fact that $U\subseteq W$;
the fact that $N=\widehat N|_U$;
the fact that $N_H=\widehat N_H|_U$;
the fact that $N_V=\widehat N_V|_U$}{
that $\delta$ is definable, that $U=\delta^{-1}((0,1])$,
that $N$ is definable, that $N\in C^j(U,\R^{d\times k})$,
that $N_H\in C^j(U,\R^{m\times k})$, and that $N_V\in C^j(U,\R^{k\times k})$\dott}
\argument{\cref{eq:chart:project}; the fact that $P(0)=0$;
the fact that for all $u\in U$ with $m=0$ it holds that
$U=\blockset{0}$, $DP(u)\R^m=\blockset{0}$, and $E=\mathrm{Id}_k$}{
that for all $u\in U$ with $m=0$ it holds that
$\delta(u)=1$, $R(u)=\mathrm{Id}_k$, and $N(u)=(M_u)^{-1/2}$\dott}
\argument{\cref{eq:chart:sign}; the mean value theorem;
the fact that for all $i\in I_m$ it holds that
$e_i=\blockparen{\mathbf 1_{\blockset{i}}(\ell)}_{\ell\in I_m}$;
the fact that for all $u\in U$, $v\in\R^m$ with
$\abs{v-u}\le\delta(u)/2$ it holds that $v\in U$}{
that for all $u\in U$, $f\in\mathcal F$, $i\in I_m$
there exists $\sigma\in\blockset{-1,1}$ such that for all
$s\in[0,\delta(u)/2]$ it holds that
\begin{equation}\llabel{eq:chart:segment}
 \abs{\partial_i f(u+\sigma s e_i)}\ge\abs{\partial_i f(u)}\dott
\end{equation}}
\argument{\cref{eq:chart:sign}; \cref{eq:chart:segment}; the fundamental theorem of calculus;
the fact that for all $u\in U$, $f\in\mathcal F$ it holds that
$\abs{f(u)}\le\lambda^3$}{
that for all $u\in U$, $f\in\mathcal F$, $i\in I_m$
there exists $\sigma\in\blockset{-1,1}$ such that
\begin{equation}\llabel{eq:chart:partial}
 \tfrac12\delta(u)\abs{\partial_i f(u)}
 \le \abs{f(u+\tfrac12\sigma\delta(u)e_i)-f(u)}\le2\lambda^3\dott
\end{equation}}
In the following let $H=(4+8d^2)\lambda^3$ \cfload.
\argument{the fact that $\lambda\ge1$;
the fact that $H=(4+8d^2)\lambda^3$;
the fact that $U\subseteq W$;
the fact that for all $u\in W\backslash\blockset{0}$ it holds that
$\norm{D(\mathsf M\circ(P|_W))(u)}\le\lambda^2\weightchi(u)$}{
that $H\in[1,\infty)$ and that for all $u\in U\backslash\blockset{0}$ it holds that
$\norm{D(\mathsf M\circ(P|_U))(u)}\le\lambda^2\weightchi(u)\le H\weightchi(u)$\dott}
\argument{\cref{eq:chart:partial}; the Cauchy--Schwarz inequality;
the fact that for all $p,q\in I_d$ it holds that $\psi_{pq}\in\mathcal F$;
the fact that for all $p,q\in I_d$, $u\in W$ it holds that $(S(u))_{pq}=\psi_{pq}(u)$}{
that for all $u\in U$, $v\in\R^m$ it holds that
$\delta(u)\norm{DS(u)[v]}\le4d\sqrt m\,\lambda^3\abs v$\dott}
\argument{the fact that for all $u\in U$, $v\in\R^m$ it holds that
$\delta(u)\norm{DS(u)[v]}\le4d\sqrt m\,\lambda^3\abs v$;
the fact that for all $u\in U$ it holds that $S(u)=\blockparen{DP(u),N(u)}$ and
$\max\blockset{\norm{S(u)},\norm{(S(u))^{-1}},\norm{g(u)},\norm{(g(u))^{-1}}}\le\lambda^3$}{
that for all $u\in U$ it holds that
\begin{equation}\llabel{eq:chart:finalbound}
 \norm{S(u)}+\norm{(S(u))^{-1}}+\norm{g(u)}+\norm{(g(u))^{-1}}
 +\delta(u)(\norm{D^2P(u)}+\norm{DN(u)})\le (4+8d^2)\lambda^3=H\dott
\end{equation}}
\end{aproof}

\begin{athm}{lemma}{nri:s2:chart}
Let $\mathcal S$ be an o-minimal structure, let $m\in\N\cup\blockset{0}$, $j,k\in\N$,
$H\in[1,\infty)$, let $d=m+k$,
let $J\subseteq\R$ be a nonempty open interval, let $\mathcal D\subseteq\Power{J}$ be a time filter on $J$,
let $U\subseteq\R^m$ be open and definable,
let $\delta\colon\R^m\to[0,1]$ satisfy for all $u\in\R^m$ that
\begin{equation}\llabel{eq:chart:distance-function}
 \delta(u)=\inf(\blockset{1}\cup\blockset{\abs{u-y}\colon y\in\R^m\backslash U}),
\end{equation}
let $h\in C^{j+1}(U,\R^k)$, $N\in C^j(U,\R^{d\times k})$ be definable,
let $P\in C^{j+1}(U,\R^d)$, $S\in C^j(U,\R^{d\times d})$ satisfy
for all $u\in U$ that $P(u)=\blockparen{u,h(u)}$ and $S(u)=\blockparen{DP(u),N(u)}$,
assume for all $u\in U$ that $\det S(u)\ne0$ and
\begin{equation}\llabel{eq:chart:data}
 \norm{S(u)}+\norm{(S(u))^{-1}}+
 \delta(u)(\norm{D^2P(u)}+\norm{DN(u)})\le H,
\end{equation}
let $\Phi\colon U\times\R^k\to\R^d$ satisfy for all $u\in U$, $v\in\R^k$
that $\Phi(u,v)=P(u)+N(u)v$,
let $x\colon J\to\R^d$ and $\blockparen{b,w}\colon J\to\R^m\times\R^k$ be functions,
assume $b^{-1}(U)\in\mathcal D$,
assume for all $t\in J$ that $x(t)\in\blockset{b(t)}\times\R^k$,
assume for all $t\in b^{-1}(U)$ that $x(t)=P(b(t))+\blockparen{0,w(t)}$,
assume that $b$ has complete open type on $\mathcal D$,
assume that $\abs{w}$ has clearance over $b$ on $\mathcal D$,
and assume $w\filterto{\mathcal D}0$%
\cfadd{def:base}\cfadd{def:late}%
\cfadd{def:point}\cfadd{def:quotient}\cfadd{definition:o-minimal-structure}%
\cfadd{definition:definable-function}\cfadd{def:filter} \cfload.
Then there exist $\eta\in(0,1)$, $A_*\in\R^{k\times k}$,
an open definable $V\subseteq U\times\R^k$,
a definable $Y\in C^j(V,U\times\R^k)$, and
$\blockparen{B,n}\colon J\to\R^m\times\R^k$ with $\det A_*\ne0$ such that
the following statements hold:
\cfadd{def:base}\cfadd{def:graph-direction}%
\cfadd{def:late}%
\begin{enumerate}[label=(\roman*),ref=\roman*]
\item\llabel{it:chart:admission}
It holds that $x^{-1}(V)\in\mathcal D$.
\item\llabel{it:chart:recover}
It holds for all $z\in V$ that $\Phi(Y(z))=z$.
\item\llabel{it:chart:trajectory}
It holds for all $t\in x^{-1}(V)$ that $\blockparen{B(t),n(t)}=Y(x(t))$.
\item\llabel{it:chart:converse}
It holds for all $u\in U$, $v\in\R^k$ with $\abs{v}<\eta\delta(u)$
that $\Phi(u,v)\in V$ and $Y(\Phi(u,v))=\blockparen{u,v}$.
\item\llabel{it:chart:compare}
It holds for all $t\in x^{-1}(V)$ that $\abs{\blockparen{B(t)-b(t),n(t)}}\le2H\abs{w(t)}$.
\item\llabel{it:chart:zero}
It holds for all $t\in x^{-1}(V)$ that $(n(t)=0)\Leftrightarrow(w(t)=0)$.
\item\llabel{it:chart:tests}
It holds for all definable $D\subseteq\R^m$ that
$\blockset{t\in J\colon (b(t)\in D)\Leftrightarrow(B(t)\in D)}\in\mathcal D$.
\item\llabel{it:chart:type}
It holds that $B$ has complete open type on $\mathcal D$.
\item\llabel{it:chart:clear}
It holds that $\abs{n}$ has clearance over $B$ on $\mathcal D$.
\item\llabel{it:chart:limit}
It holds that $n\filterto{\mathcal D}0$.
\item\llabel{it:chart:asymptotic}
It holds for all $\varepsilon\in(0,\infty)$ that
$\blockset{t\in J\colon\abs{n(t)-A_*w(t)}\le\varepsilon\abs{w(t)}}\in\mathcal D$.
\item\llabel{it:chart:direction}
It holds for all $e\in\R^k$ with $\abs{e}=1$ and
$\blockset{t\in J\colon w(t)\ne0}\in\mathcal D$ that
\begin{equation}\llabel{eq:chart:direction}
 (\unitmap_k\circ w\filterto{\mathcal D}e)
 \quad\Longleftrightarrow\quad
 (\unitmap_k\circ n\filterto{\mathcal D}\unitmap_k(A_*e)).
\end{equation}
\item\llabel{it:chart:direction-transfer}
It holds for all $D\in\mathcal D$ with the property that $n|_D$
has a limiting direction along $\mathcal D$ that $w$ has a limiting
direction along $\mathcal D$.
\end{enumerate}
\cfout
\end{athm}
\begin{aproof}
Throughout this proof let $\tau=(32H^3)^{-1}$, let $\eta=(8H^2)^{-1}\tau$,
and let $V=\blockset{\blockparen{u,y}\in U\times\R^k\colon\abs{y-h(u)}<\tau\delta(u)}$ \cfload.
\argument{\cref{eq:chart:distance-function}; the triangle inequality;
the assumption that $U$ is open}{
that $U=\delta^{-1}((0,1])$
and that for all $u,v\in\R^m$ it holds that $\abs{\delta(u)-\delta(v)}\le\abs{u-v}$\dott}
\argument{\cref{eq:chart:distance-function}; the assumption that $U$ is definable;
the assumption that $h$ is definable;
the fact that $V=\blockset{\blockparen{u,y}\in U\times\R^k\colon\abs{y-h(u)}<\tau\delta(u)}$;
the fact that $h$ and $\delta$ are continuous; the assumption that $U$ is open}{
that $\delta$ is definable and that $V$ is open and definable\dott}
In the following let $\mathcal C=\blockset{\blockparen{u,v}\in U\times\R^k\colon\abs v<\eta\delta(u)}$ \cfload.
\argument{\cref{eq:chart:data}; \cref{nri:s2:inverse}; the fact that $\delta$ is definable;
the assumption that $h$ and $N$ are definable;
the assumption that $h\in C^{j+1}(U,\R^k)$ and $P\in C^{j+1}(U,\R^d)$;
the assumption that $N\in C^j(U,\R^{d\times k})$ and $S\in C^j(U,\R^{d\times d})$;
the assumption that for all $u\in U$ it holds that $\det S(u)\ne0$;
the assumption that for all $u\in U$ it holds that $P(u)=\blockparen{u,h(u)}$ and $S(u)=\blockparen{DP(u),N(u)}$;
the assumption that for all $u\in U$, $v\in\R^k$ it holds that $\Phi(u,v)=P(u)+N(u)v$;
the fact that $\tau=(32H^3)^{-1}$ and $\eta=(8H^2)^{-1}\tau$;
the fact that $V=\blockset{\blockparen{u,y}\in U\times\R^k\colon\abs{y-h(u)}<\tau\delta(u)}$;
the fact that $\mathcal C=\blockset{\blockparen{u,v}\in U\times\R^k\colon\abs v<\eta\delta(u)}$;
the fact that $U=\delta^{-1}((0,1])$;
the fact that for all $u,v\in\R^m$ it holds that $\abs{\delta(u)-\delta(v)}\le\abs{u-v}$}{
that there exists a definable $Y\in C^j(V,U\times\R^k)$ with
$\forall\,z\in V\colon\Phi(Y(z))=z$, $\Phi(\mathcal C)\subseteq V$, and
$\forall\,p\in\mathcal C\colon Y(\Phi(p))=p$
such that for all $u\in U$, $\zeta\in\R^k$, $z\in V$ with $z=P(u)+\blockparen{0,\zeta}$ it holds that
\begin{equation}\llabel{eq:chart:application}
 \abs{Y(z)-\blockparen{u,0}}\le2H\abs{\zeta}
 \qquad\text{and}\qquad
 \abs{Y(z)-\blockparen{u,0}-(S(u))^{-1}\blockparen{0,\zeta}}
 \le16H^4(\delta(u))^{-1}\abs{\zeta}^2\dott
\end{equation}}
\argument{\cref{eq:chart:distance-function}; the o-minimal dimension theorem \cite{vdD};
the assumption that $U$ is open and definable;
the fact that for all $u\in U$, $y\in\R^m\backslash U$
it holds that $[u,y]\cap\partial U\ne\varnothing$}{
that $\dim\partial U<m$ and that for all $u\in U$ it holds that
\begin{equation}\llabel{eq:chart:boundary}
 \delta(u)=\inf(\blockset{1}\cup\blockset{\abs{u-y}\colon y\in\partial U})\cfadd{def:dimension}\dott
\end{equation}}
\argument{the assumption that $U$ is definable;
the fact that $\dim\partial U<m$;
the fact that $\partial U$ is closed}{
that for all $D\subseteq\R^m$ with $D=\partial U$ and $D\ne\emptyset$
it holds that $D$ is a wall in $\R^m$\cfadd{def:wall}\dott}
\argument{\cref{eq:chart:boundary};
the fact that for all $D\subseteq\R^m$ with $D=\partial U$ and $D\ne\emptyset$
it holds that $D$ is a wall in $\R^m$;
the assumption that $\abs{w}$ has clearance over $b$ on $\mathcal D$;
the assumption that $w\filterto{\mathcal D}0$;
the assumption that $b^{-1}(U)\in\mathcal D$;
the fact that $\delta^{-1}((0,1])=U$}{
that $\frac{\abs{w}}{\delta\circ b}\filterto{\mathcal D}0$\dott}
\argument{the fact that $\frac{\abs{w}}{\delta\circ b}\filterto{\mathcal D}0$;
the assumption that for all $t\in b^{-1}(U)$ it holds that
$x(t)=P(b(t))+\blockparen{0,w(t)}$;
the assumption that for all $t\in J$ it holds that $x(t)\in\blockset{b(t)}\times\R^k$}{
that $x^{-1}(V)=\blockset{t\in b^{-1}(U)\colon\abs{w(t)}<\tau\delta(b(t))}\in\mathcal D$\dott}
In the following let $\blockparen{B,n}\colon J\to\R^m\times\R^k$ satisfy
$\blockparen{B,n}|_{x^{-1}(V)}=Y\circ x|_{x^{-1}(V)}$ and
$\blockparen{B,n}|_{J\backslash x^{-1}(V)}=0$ \cfload.
\argument{\cref{eq:chart:application};
the fact that for all $z\in V$ it holds that $\Phi(Y(z))=z$;
the fact that for all $z\in V$ it holds that $Y(z)\in U\times\R^k$;
the fact that for all $u\in U$ it holds that $\Phi(u,0)=\blockparen{u,h(u)}$;
the fact that for all $t\in x^{-1}(V)$ it holds that
$b(t)\in U$ and $x(t)=P(b(t))+\blockparen{0,w(t)}$}{
that for all $t\in x^{-1}(V)$ it holds that
$\abs{\blockparen{B(t)-b(t),n(t)}}\le 2H\abs{w(t)}$
and $((n(t)=0)\Leftrightarrow(w(t)=0))$\dott}
\argument{the fact that $x^{-1}(V)\in\mathcal D$;
the fact that for all $t\in x^{-1}(V)$ it holds that $\abs{B(t)-b(t)}\le 2H\abs{w(t)}$;
the triangle inequality;
the assumption that $\abs{w}$ has clearance over $b$ on $\mathcal D$}{
that for every wall $D\subseteq\R^m$\cfadd{def:wall} it holds that
\begin{equation}\llabel{eq:chart:distance}
 \blockset{t\in J\colon
 \abs{B(t)-b(t)}<\tfrac12\dist(b(t),D)
 \le\dist(B(t),D)}\in\mathcal D\dott
\end{equation}}
\argument{\cref{eq:chart:distance}; the o-minimal dimension theorem \cite{vdD};
the fact that for all definable $D\subseteq\R^m$ with $\partial D\ne\emptyset$
it holds that $\partial D$ is a wall in $\R^m$;
the fact that for all $D\subseteq\R^m$ with $\partial D=\emptyset$ it holds that
$D\in\blockset{\emptyset,\R^m}$;
the fact that for all definable $D\subseteq\R^m$ and all $u\in D$,
$v\in\R^m\backslash D$ it holds that $[u,v]\cap\partial D\ne\varnothing$}{
that for all definable $D\subseteq\R^m$ it holds that
\begin{equation}\llabel{eq:chart:tests}
 \blockset{t\in J\colon(b(t)\in D)\Leftrightarrow(B(t)\in D)}\in\mathcal D\dott
\end{equation}}
\argument{\cref{eq:chart:distance}; \cref{eq:chart:tests};
the fact that $x^{-1}(V)\in\mathcal D$;
the fact that for all $t\in x^{-1}(V)$ it holds that $\abs{n(t)}\le 2H\abs{w(t)}$;
the assumption that $b$ has complete open type on $\mathcal D$;
the assumption that $\abs{w}$ has clearance over $b$ on $\mathcal D$;
the assumption that $w\filterto{\mathcal D}0$}{
that $B$ has complete open type on $\mathcal D$,
that $\abs{n}$ has clearance over $B$ on $\mathcal D$, and that $n\filterto{\mathcal D}0$\dott}

In the following let $E\in\R^{d\times k}$ satisfy for all $v\in\R^k$ that
$Ev=\blockparen{0,v}$ and let $L\colon U\to\R^{k\times k}$ satisfy for all $u\in U$
that $L(u)=E^{\mathsf T}(S(u))^{-1}E$.
\argument{\cref{eq:chart:data}; the fact that for all $u\in U$
it holds that
$\blockparen{-Dh(u),\mathrm{Id}_k}S(u)=\blockparen{-Dh(u),\mathrm{Id}_k}N(u)E^{\mathsf T}$
and $\blockparen{-Dh(u),\mathrm{Id}_k}E=\mathrm{Id}_k$;
the assumption that for all $u\in U$ it holds that $S(u)=\blockparen{DP(u),N(u)}$;
the fact that for all $u\in U$ it holds that $L(u)=E^{\mathsf T}(S(u))^{-1}E$;
the fact that for all $u\in U$ it holds that $\norm{Dh(u)}\le\norm{DP(u)}\le H$;
the fact that $\norm{E}=\norm{E^{\mathsf T}}=1$}{
that for all $u\in U$ it holds that $\det L(u)\ne0$ and
\begin{equation}\llabel{eq:chart:normalblock}
 (L(u))^{-1}=\blockparen{-Dh(u),\mathrm{Id}_k}N(u)
 \qquad\text{and}\qquad
 \max\blockset{\norm{L(u)},\norm{(L(u))^{-1}}}\le 2H^2\dott
\end{equation}}
In the following let $I=\N\cap[1,k]$, let $\mathcal J=b^{-1}(U)$, and for every
$i,l\in I$ let $a_{il}\colon U\to\R$ satisfy for all $u\in U$ that
$a_{il}(u)=(L(u))_{il}$.
\argument{\cref{eq:chart:normalblock}; the fact that $L$ is definable;
the fact that for all $i,l\in I$, $u\in U$ it holds that $\abs{a_{il}(u)}\le\norm{L(u)}$}{
that for all $i,l\in I$ it holds that $a_{il}$ is bounded and definable\dott}
\argument{\cref{lem:observation}; the fact that $\#I<\infty$;
the assumption that $\mathcal D$ is a time filter on $J$;
the assumption that $b$ has complete open type on $\mathcal D$;
the assumption that $U$ is definable;
the assumption that $b^{-1}(U)\in\mathcal D$;
the fact that $\mathcal J=b^{-1}(U)$;
the fact that for all $i,l\in I$ it holds that $a_{il}$ is bounded and definable}{
that there exists $A_*\in\R^{k\times k}$ such that for all $i,l\in I$ it holds that
$a_{il}\circ(b|_{\mathcal J})\filterto{\mathcal D} (A_*)_{il}$\dott}
In the following let $\Delta\colon\mathcal J\to[0,\infty)$ satisfy for all
$t\in\mathcal J$ that $\Delta(t)=\norm{L(b(t))-A_*}$ \cfload.
\argument{the Cauchy--Schwarz inequality;
the fact that for all $t\in\mathcal J$ it holds that $\Delta(t)=\norm{L(b(t))-A_*}$;
the fact that for all $i,l\in I$, $u\in U$ it holds that $a_{il}(u)=(L(u))_{il}$}{
that for all $t\in \mathcal J$ it holds that
$\Delta(t)\le k\max_{i,l\in I}\abs{a_{il}(b(t))-(A_*)_{il}}$\dott}
\argument{the fact that for all $t\in \mathcal J$ it holds that
$\Delta(t)\le k\max_{i,l\in I}\abs{a_{il}(b(t))-(A_*)_{il}}$;
the fact that for all $i,l\in I$ it holds that
$a_{il}\circ(b|_{\mathcal J})\filterto{\mathcal D} (A_*)_{il}$;
the fact that $\#I<\infty$; the assumption that $\mathcal D$ is a time filter on $J$}{
that $\Delta\filterto{\mathcal D}0$\dott}
\argument{\cref{eq:chart:normalblock};
the fact that for all $u\in U$, $v\in\R^k$ it holds that
$\abs{v}\le\norm{(L(u))^{-1}}\abs{L(u)v}$;
the fact that for all $t\in \mathcal J$, $v\in\R^k$ it holds that
$\abs{L(b(t))v}\le\abs{A_*v}+\Delta(t)\abs v$;
the fact that $\Delta\filterto{\mathcal D}0$}{
that for all $v\in\R^k$ it holds that $\abs{v}\le2H^2\abs{A_*v}$
and that $\det A_*\ne0$\dott}
\argument{\cref{eq:chart:application}; the triangle inequality;
the fact that for all $t\in x^{-1}(V)$ it holds that
$b(t)\in U$, $x(t)=P(b(t))+\blockparen{0,w(t)}$, and $n(t)=E^{\mathsf T}Y(x(t))$;
the fact that for all $u\in U$ it holds that $L(u)=E^{\mathsf T}(S(u))^{-1}E$}{
that for all $t\in x^{-1}(V)$ it holds that
\begin{equation}\llabel{eq:chart:relative}
 \abs{n(t)-A_*w(t)}
 \le \blockparen[\big]{\norm{L(b(t))-A_*}+16H^4(\delta(b(t)))^{-1}\abs{w(t)}}\abs{w(t)}\dott
\end{equation}}
\argument{\cref{eq:chart:relative}; the fact that $x^{-1}(V)\in\mathcal D$;
the fact that $\frac{\abs{w}}{\delta\circ b}\filterto{\mathcal D}0$;
the fact that $\Delta\filterto{\mathcal D}0$}{
that for all $\varepsilon\in(0,\infty)$ it holds that
\begin{equation}\llabel{eq:chart:small}
 \blockset{t\in J\colon\abs{n(t)-A_*w(t)}\le\varepsilon\abs{w(t)}}\in\mathcal D\dott
\end{equation}}
\argument{\cref{eq:chart:small};
the fact that for all $t\in x^{-1}(V)$ it holds that $(n(t)=0)\Leftrightarrow(w(t)=0)$;
the fact that $x^{-1}(V)\in\mathcal D$; the fact that $\det A_*\ne0$;
the fact that for all $p,q\in\R^k\backslash\blockset{0}$ it holds that
$\abs{\unitmap_k(p)-\unitmap_k(q)}\le 2\abs{q}^{-1}\abs{p-q}$;
the fact that for all $v\in\R^k$ it holds that
$\abs{v}\le\norm{(A_*)^{-1}}\abs{A_*v}$}{
that for all $\varepsilon\in(0,\infty)$ with $\blockset{t\in J\colon w(t)\ne0}\in\mathcal D$
it holds that
\begin{equation}\llabel{eq:chart:normalized}
 \blockset{t\in x^{-1}(V)\colon (w(t)\ne0)\land
 (\abs{\unitmap_k(n(t))-\unitmap_k(A_*w(t))}<\varepsilon)}\in\mathcal D\dott
\end{equation}}
In the following for every $T\in\blockset{A_*,(A_*)^{-1}}$ let
$f_T\colon\R^k\backslash\blockset{0}\to\R^k$ satisfy for all
$v\in\R^k\backslash\blockset{0}$ that $f_T(v)=\unitmap_k(Tv)$ \cfload.
\argument{\cref{eq:chart:normalized}; the triangle inequality;
the fact that for all $T\in\blockset{A_*,(A_*)^{-1}}$ it holds that
$f_T$ is continuous; the fact that $\det A_*\ne0$;
the fact that for all $T\in\blockset{A_*,(A_*)^{-1}}$, $v\in\R^k\backslash\blockset{0}$
it holds that $f_T(\unitmap_k(v))=\unitmap_k(Tv)$;
the fact that for all $e\in\R^k$ with $\abs{e}=1$ it holds that
$f_{(A_*)^{-1}}(f_{A_*}(e))=e$}{
that for all $e\in\R^k$ with $\abs{e}=1$ and $\blockset{t\in J\colon w(t)\ne0}\in\mathcal D$
it holds that
\begin{equation}\llabel{eq:chart:normalize}
 (\unitmap_k\circ w\filterto{\mathcal D}e)
 \quad\Longleftrightarrow\quad
 (\unitmap_k\circ n\filterto{\mathcal D}\unitmap_k(A_*e))\dott
\end{equation}}
\argument{the fact that $x^{-1}(V)\in\mathcal D$;
the assumption that $\mathcal D$ is a time filter on $J$;
the fact that for all $t\in x^{-1}(V)$ it holds that
$(n(t)=0)\Leftrightarrow(w(t)=0)$}{
that for all $D\in\mathcal D$ with the property that $n|_D$ has a limiting
direction along $\mathcal D$ there exists $v\in\R^k$ with $\abs{v}=1$ and
$\blockset{t\in J\colon w(t)\ne0}\in\mathcal D$ such that
$\unitmap_k\circ n\filterto{\mathcal D}v$\cfadd{def:graph-direction}\dott}
\argument{\cref{eq:chart:normalize};
the fact that for all $D\in\mathcal D$ with the property that $n|_D$ has a limiting
direction along $\mathcal D$ there exists $v\in\R^k$ with $\abs v=1$
and $\blockset{t\in J\colon w(t)\ne0}\in\mathcal D$ such that
$\unitmap_k\circ n\filterto{\mathcal D} v$;
the fact that for all $v\in\R^k$ with
$\abs{v}=1$ there exists $e\in\R^k$ such that
$e=\unitmap_k((A_*)^{-1}v)$, $\abs{e}=1$, and $\unitmap_k(A_*e)=v$;
the fact that $\det A_*\ne0$}{
that for all $D\in\mathcal D$ with the property that $n|_D$ has a limiting
direction along $\mathcal D$ it holds that $w$ has a limiting direction
along $\mathcal D$\dott}
\end{aproof}

\begin{athm}{corollary}{cor:start}
Assume \cref{set:reference}, assume $k=1$, and let $A\subseteq\R^d$ be definable%
\cfadd{definition:definable-function} \cfload.
Then there exist $D\in\mathcal F$, $M\in\N$ such that for every
$r\in\N$ and every block $I\subseteq D$ with $\chains_r(x,A,I)\ne\emptyset$
it holds that $r\le M$\cfadd{def:blocks} \cfout.
\end{athm}
\begin{aproof}
Throughout this proof let $\mathfrak T=\blockset{\mathcal G\in\Power{\Power{J}}\colon
\mathcal G\text{ is a time filter on }J}$
and let $\mathfrak A\subseteq\mathfrak T$ satisfy
\begin{equation}\llabel{eq:rank-one-filters}
 \mathfrak A=\blockset{\mathcal G\in\mathfrak T\colon
 \forall\,D\in\mathcal G\colon\forall\,r\in\N\colon\exists\,s,t\in J\colon
 (s\le t)\land([s,t]\subseteq D)\land(\chains_r(x,A,[s,t])\ne\emptyset)}
 \cfadd{def:filter}\cfadd{def:unbounded}\ifnocf.
\end{equation}
\cfload[.]
\argument{\cref{lem:minimal-graph}; \cref{eq:rank-one-filters}; the assumption that $d=m+k$;
the assumption that $k=1$; the assumption that $A$ is definable}{
that for all $\mathcal D\in\mathfrak A$ with $\mathcal F\subseteq\mathcal D$ and
$\blockset{\mathcal G\in\mathfrak A\colon\mathcal D\subseteq\mathcal G}=\blockset{\mathcal D}$
there exists $\ell\in\N\cup\blockset{0}$ such that $m\le\ell\le m-1$\dott}
\argument{\cref{lem:maximal}; \cref{eq:rank-one-filters};
the fact that $\blockset{\ell\in\N\cup\blockset{0}\colon m\le\ell\le m-1}=\emptyset$;
the fact that for all $\mathcal D\in\mathfrak A$ with
$\mathcal F\subseteq\mathcal D$ it holds that
$\blockset{\mathcal G\in\mathfrak A\colon\mathcal D\subseteq\mathcal G}\ne\blockset{\mathcal D}$}{
that $\mathcal F\notin\mathfrak A$\dott}
\argument{the fact that $\mathcal F\notin\mathfrak A$;
the assumption that $\mathcal F$ is a time filter on $J$}{
that there exist $D\in\mathcal F$, $r\in\N$ such that for every
block $I\subseteq D$ it holds that $\chains_r(x,A,I)=\emptyset$\dott}
\argument{the fact that $D\in\mathcal F$; the fact that $r\in\N$;
the fact that for every block $I\subseteq D$ it holds that
$\chains_r(x,A,I)=\emptyset$;
the fact that for every $s\in\N$, every block $I\subseteq D$, and every
$\blockparen{t_i}_{i=1}^s\in\chains_s(x,A,I)$ with $s\ge r$ it holds that
$\blockparen{t_i}_{i=1}^r\in\chains_r(x,A,I)$}{
that there exist $H\in\mathcal F$, $M\in\N$ such that for every
$s\in\N$ and every block $I\subseteq H$ with
$\chains_s(x,A,I)\ne\emptyset$ it holds that $s\le M$\dott}
\end{aproof}

\begin{athm}{lemma}{lem:rotate}
Assume \cref{set:local}, let $R\in\mathrm O(d)$,
let $\widetilde x\colon J\to R\Omega$ satisfy for all $t\in J$ that
$\widetilde x(t)=Rx(t)$,
let $\widetilde F\colon R\Omega\to\R$ satisfy for all $z\in R\Omega$ that
$\widetilde F(z)=F_{\rm phys}(R^{\mathsf T}z)$,
and let $\widetilde{\mathsf M}\colon \mathbb B\to\R^{d\times d}$ satisfy for all
$z\in \mathbb B$ that $\widetilde{\mathsf M}(z)=R\mathsf M(R^{\mathsf T}z)R^{\mathsf T}$ \cfload.
Then
\cfadd{def:annular}%
\begin{enumerate}[label=(\roman*),ref=\roman*]
\item\llabel{it:rotation-domain}
it holds that $\widetilde{\mathsf M}$ has the annular bound at $0$ with parameters
$\blockparen{L,\epsilon,\beta}$,
\item\llabel{it:rotation-flow}
it holds for all $t\in J$ that
$\widetilde x'(t)=-(\widetilde{\mathsf M}(\widetilde x(t)))^{-1}\nabla\widetilde F(\widetilde x(t))$,
and
\item\llabel{it:rotation-target}
it holds for all $A\in\Power{\R^d}$ that $\widetilde x^{-1}(RA)=x^{-1}(A)$.
\end{enumerate}
\cfout
\end{athm}
\begin{aproof}
\argument{the assumption that $R\in\mathrm O(d)$;
the assumption that for all $z\in\mathbb B$ it holds that
$\widetilde{\mathsf M}(z)=R\mathsf M(R^{\mathsf T}z)R^{\mathsf T}$;
the fact that for all $u\in\R^d$ it holds that $\abs{Ru}=\abs{u}$}{
that $R^{\mathsf T}\mathbb B=\mathbb B$ and that for all $z,w\in \mathbb B$ it holds that
\begin{equation}\llabel{eq:rotate-metric}
 \abs{R^{\mathsf T}(z-w)}=\abs{z-w}
 \qquad\text{and}\qquad
 \norm{\widetilde{\mathsf M}(z)-\widetilde{\mathsf M}(w)}
 =\norm{\mathsf M(R^{\mathsf T}z)-\mathsf M(R^{\mathsf T}w)}\dott
\end{equation}}
\argument{\cref{eq:rotate-metric}; the fact that $R^{\mathsf T}\mathbb B=\mathbb B$;
the assumption that $\mathsf M$ has the annular bound at $0$ with parameters
$\blockparen{L,\epsilon,\beta}$\cfadd{def:annular}}{
that $\widetilde{\mathsf M}$ has the annular bound at $0$ with
parameters $\blockparen{L,\epsilon,\beta}$\dott}
\argument{the chain rule; the fact that $R^{\mathsf T}R=\mathrm{Id}_d$;
the assumption that for all $z\in R\Omega$ it holds that
$\widetilde F(z)=F_{\rm phys}(R^{\mathsf T}z)$;
the assumption that for all $z\in\mathbb B$ it holds that
$\widetilde{\mathsf M}(z)=R\mathsf M(R^{\mathsf T}z)R^{\mathsf T}$;
the assumption that for all $z\in\mathbb B$ it holds that $\mathsf M(z)$ is positive definite}{
that for all $z\in\Omega$ it holds that
\begin{equation}\llabel{eq:rotate-gradient}
 \nabla\widetilde F(Rz)=R\nabla F_{\rm phys}(z)
 \qquad\text{and}\qquad
 (\widetilde{\mathsf M}(Rz))^{-1}R=R(\mathsf M(z))^{-1}\dott
\end{equation}}
\argument{\cref{eq:block-flow}; \cref{eq:rotate-gradient}; the chain rule;
the assumption that for all $t\in J$ it holds that $\widetilde x(t)=Rx(t)$;
the assumption that for all $z\in\Omega$ it holds that
$X(z)=-(\mathsf M(z))^{-1}\nabla F_{\rm phys}(z)$}{
that for all $t\in J$ it holds that
$\widetilde x'(t)=RX(x(t))=-(\widetilde{\mathsf M}(\widetilde x(t)))^{-1}
\nabla\widetilde F(\widetilde x(t))$\dott}
\argument{the fact that $R$ is injective;
the assumption that for all $t\in J$ it holds that $\widetilde x(t)=Rx(t)$}{
that for all $A\in\Power{\R^d}$ it holds that $\widetilde x^{-1}(RA)=x^{-1}(A)$\dott}
\end{aproof}

\begin{athm}{setting}{set:normal}
Assume \cref{set:local}, let $m\in\N\cup\blockset{0}$, $k\in\N$ satisfy $d=m+k$,
let $\mathcal D\subseteq\Power{J}$ be a time filter on $J$, let $U\subseteq\R^m$ be open and definable,
let $h\in C^2(U,\R^k)$ be definable and Lipschitz continuous,
let $N\in C^1(U,\R^{d\times k})$ be definable,
let $P\colon U\to\mathbb B$ satisfy for all $u\in U$ that $P(u)=\blockparen{u,h(u)}$,
for every $u\in U$ let $M_u=\mathsf M(P(u))$,
let $g\colon U\to\R^{m\times m}$ satisfy for all $u\in U$ that
$g(u)=DP(u)^{\mathsf T}M_uDP(u)$,
assume for all $u\in U$ that
\begin{equation}\llabel{eq:normal-frame}
 N(u)^{\mathsf T}M_u(DP(u),N(u))=\blockparen{0,\mathrm{Id}_k},
\end{equation}
let $T\subseteq U\times\R^k$ be open and definable,
assume $U\times\blockset{0}\subseteq T$,
let $V\subseteq\R^d$ be open,
let $\Phi\in C^1(T,V)$ be bijective with $\Phi^{-1}\in C^1(V,T)$,
assume for all $\blockparen{u,v}\in T$ that $\Phi(u,v)=P(u)+N(u)v$,
let $\mathcal J\in\mathcal D$ satisfy $\mathcal J=x^{-1}(V)$,
let $\blockparen{B,n}\colon\mathcal J\to T$ satisfy $\blockparen{B,n}=\Phi^{-1}\circ x|_{\mathcal J}$,
assume that $B$ has complete open type on $\mathcal D$,
assume that $\abs{n}$ has clearance over $B$ on $\mathcal D$,
assume $\blockparen{B,n}\filterto{\mathcal D}\blockparen{0,0}$,
let $r,\rho\in C(\mathcal J,[0,\infty))$ satisfy for all $t\in\mathcal J$ that
$r(t)=\rho(t)=\abs{n(t)}$,
and let $\omega\colon\mathcal J\backslash r^{-1}(\blockset{0})\to\R^k$
satisfy for all $t\in\mathcal J\backslash r^{-1}(\blockset{0})$ that
$\omega(t)=(r(t))^{-1}n(t)$\cfadd{definition:definable-function}\cfadd{def:filter}\cfadd{def:base}%
\cfadd{def:late}\cfadd{def:quotient}\cfadd{def:point} \cfload.
\end{athm}

\begin{athm}{definition}{def:rank-bound}
Let $\mathcal S$ be an o-minimal structure, let $d,j\in\N$ satisfy $j\le d$,
let $J\subseteq\R$ be a nonempty open interval, and let $x\colon J\to\R^d$ be a function%
\cfadd{definition:o-minimal-structure} \cfload.
Then we say that $x$ has the block bound $\mathcal I_j$ in $\mathcal S$
if and only if for all $\mathcal G\in\Power{\Power{J}}$,
all definable $A\subseteq\R^d$, all definable $E\subseteq\R^{d-j}$,
all bounded injective definable $\gamma\colon E\to\R^d$,
all $Q\colon J\to E$, and all $\xi\colon J\to[0,\infty)$
with the property that $\mathcal G$ is a time filter on $J$,
with the property that $\gamma^{-1}\colon\gamma(E)\to E$ is Lipschitz continuous,
with the property that $Q$ has complete open type on $\mathcal G$,
with the property that $\xi$ has clearance over $Q$ on $\mathcal G$,
and with $\xi\filterto{\mathcal G}0$ and
$\blockset{t\in J\colon\abs{x(t)-\gamma(Q(t))}\le\xi(t)}\in\mathcal G$
there exist $D\in\mathcal G$, $M\in\N$ such that for every $r\in\N$
and every block $I\subseteq D$ with $\chains_r(x,A,I)\ne\emptyset$
it holds that $r\le M$\cfadd{def:blocks}\cfadd{def:filter}%
\cfadd{def:base}\cfadd{def:late}\cfadd{def:point}\cfadd{definition:definable-function} \cfout.
\end{athm}

\begin{athm}{proposition}{nri:s2:blocks}
Assume \cref{set:reference}, let $A\subseteq\R^d$ be definable,
assume $k\ge2$, assume that $\mathcal F$ is a time filter on $J$ with unbounded
alternation for $A$ along $x$, and assume for all $j\in\N$
with $j<k$ that $x$ has the block bound $\mathcal I_j$ in $\mathcal S$%
\cfadd{definition:definable-function}\cfadd{def:unbounded}\cfadd{def:rank-bound}%
\cfadd{def:filter} \cfload.
Then for all $p\in\N\cap[3,\infty)$ there exist
$\mathcal D\subseteq\Power{J}$, $R\in\mathrm O(d)$, $H\in[1,\infty)$, $\eta\in(0,1)$,
an open definable $U\subseteq\R^m$, an open definable $T\subseteq U\times\R^k$,
an open definable $V\subseteq\R^d$,
a definable Lipschitz continuous $h\in C^{p+1}(U,\R^k)$,
a definable $P\in C^{p+1}(U,\mathbb B)$, a definable $N\in C^p(U,\R^{d\times k})$,
a definable $\Phi\in C^p(T,V)$, a definable $M\in C^p(U,\R^{d\times d})$,
a definable $g\colon U\to\R^{m\times m}$, and
a definable $\delta\colon U\to(0,1]$ with $\mathcal F\subseteq\mathcal D$
such that
\cfadd{def:filter}\cfadd{def:unbounded}%
\cfadd{def:base}\cfadd{def:graph-direction}%
\cfadd{def:quotient}\cfadd{def:late}%
\begin{enumerate}[label=(\roman*),ref=\roman*]
\item\llabel{it:rank-chain}
it holds that $\mathcal D$ is a time filter on $J$ with unbounded alternation for $RA$ along $Rx$,
\item\llabel{it:rank-maximal}
it holds for all $\mathcal G\subseteq\Power{J}$ with
$\mathcal D\subseteq\mathcal G$ and with the property that $\mathcal G$
is a time filter on $J$ with unbounded alternation for $RA$ along $Rx$ that
$\mathcal G=\mathcal D$,
\item\llabel{it:rank-data}
it holds for all $u\in U$ that $P(u)=\blockparen{u,h(u)}$,
\item\llabel{it:rank-metric-data}
it holds for all $u\in U$ that $M(u)=R\mathsf M(R^{\mathsf T}P(u))R^{\mathsf T}$,
\item\llabel{it:rank-base-metric}
it holds for all $u\in U$ that $g(u)=DP(u)^{\mathsf T}M(u)DP(u)$,
\item\llabel{it:rank-distance}
it holds for all $u\in U$ that
$\delta(u)=\inf(\blockset{1}\cup\blockset{\abs{u-y}\colon y\in\R^m\backslash U})$,
\item\llabel{it:rank-frame}
it holds for all $u\in U$ that $N(u)^{\mathsf T}M(u)\blockparen{DP(u),N(u)}=\blockparen{0,\mathrm{Id}_k}$,
\item\llabel{it:rank-control}
it holds for all $u\in U$ that
$\norm{g(u)}+\norm{(g(u))^{-1}}+\delta(u)(\norm{D^2P(u)}+\norm{DN(u)})\le H$,
\item\llabel{it:rank-domain}
it holds that $(m>0)\implies(0\notin U)$,
\item\llabel{it:rank-metric}
it holds for all $u\in U\backslash\blockset{0}$ that
$\norm{DM(u)}\le H\weightchi(u)$,
\item\llabel{it:rank-chart}
it holds that $\Phi$ is bijective,
\item\llabel{it:rank-inverse}
it holds that $\Phi^{-1}\in C^p(V,T)$,
\item\llabel{it:rank-affine}
it holds for all $\blockparen{u,v}\in T$ that $\Phi(u,v)=P(u)+N(u)v$,
\item\llabel{it:rank-collar}
it holds that $\blockset{\blockparen{u,v}\in U\times\R^k\colon\abs{v}<\eta\delta(u)}\subseteq T$,
and
\item\llabel{it:rank-failure}
there exist $\mathcal J\in\mathcal D$, $\blockparen{B,n}\in C^1(\mathcal J,T)$
with $\mathcal J=(Rx)^{-1}(V)$ and $\blockparen{B,n}=\Phi^{-1}\circ(Rx)|_{\mathcal J}$ such that
\begin{enumerate}[label=(\alph*),ref=\roman{enumi}(\alph*)]
\item\llabel{it:rank-base}
it holds that $B$ has complete open type on $\mathcal D$,
\item\llabel{it:rank-clear}
it holds that $\abs{n}$ has clearance over $B$ on $\mathcal D$,
\item\llabel{it:rank-limit}
it holds that $\blockparen{B,n}\filterto{\mathcal D}\blockparen{0,0}$,
\item\llabel{it:rank-zeros}
it holds that $\blockset{t\in \mathcal J\colon n(t)=0}\notin\mathcal D$,
and
\item\llabel{it:rank-direction}
it holds that $n$ has no limiting direction along $\mathcal D$.
\end{enumerate}
\end{enumerate}
\cfout
\end{athm}
\begin{aproof}
Throughout this proof let $p\in\N\cap[3,\infty)$.
In the following let
$\mathfrak T=\blockset{\mathcal G\in\Power{\Power{J}}\colon
\mathcal G\text{ is a time filter on }J}$
and let $\mathfrak A\subseteq\mathfrak T$ satisfy
\begin{equation}\llabel{eq:rank-filters}
 \mathfrak A=\blockset{\mathcal G\in\mathfrak T\colon
 \forall\,D\in\mathcal G\colon\forall\,r\in\N\colon\exists\,s,t\in J\colon
 (s\le t)\land([s,t]\subseteq D)\land(\chains_r(x,A,[s,t])\ne\emptyset)}
 \cfadd{def:filter}\cfadd{def:unbounded}\ifnocf.
\end{equation}
\cfload[.]
\argument{\cref{lem:maximal}; \cref{eq:rank-filters}; the assumption that $\mathcal F$ is a time
filter on $J$ with unbounded alternation for $A$ along $x$}{
that there exists $\mathcal D\in\mathfrak A$ with $\mathcal F\subseteq\mathcal D$
such that
\begin{equation}\llabel{eq:rank-maximal}
 \blockset{\mathcal G\in\mathfrak A\colon\mathcal D\subseteq\mathcal G}=\blockset{\mathcal D}\dott
\end{equation}}
\argument{\cref{eq:rank-maximal,eq:rank-filters}; the fact that $\mathcal F\subseteq\mathcal D$;
the assumption that $A$ is definable;
the fact that $\mathcal D$ is a time filter on $J$ with unbounded alternation
for $A$ along $x$; \cref{lem:minimal-graph}}{
that there exist $\ell\in\blockset{0,1,\ldots,d}$, $R\in\mathrm O(d)$,
a definable Lipschitz continuous $f\colon\R^\ell\to\R^{d-\ell}$,
and $b\in C(J,\R^\ell)$, $w\in C(J,\R^{d-\ell})$
with $m\le\ell\le d-2$ and $f(0)=0$ such that
$b$ has complete open type on $\mathcal D$,
that $\abs{w}$ has clearance over $b$ on $\mathcal D$,
that $w$ has no limiting direction along $\mathcal D$,
that $\blockset{t\in J\colon w(t)=0}\notin\mathcal D$, and that
\begin{equation}\llabel{eq:rank-vertical}
 \forall\,t\in J\colon Rx(t)=\blockparen{b(t),f(b(t))+w(t)}%
 \cfadd{def:base}\cfadd{def:graph-direction}\cfadd{def:quotient}\dott
\end{equation}}
\argument{\cref{eq:block-flow}; \cref{eq:rank-vertical};
the fact that $\mathcal D$ is a time filter on $J$;
the fact that $f$ is continuous; the fact that $f(0)=0$}{
that $\blockparen{b,w}\filterto{\mathcal D}\blockparen{0,0}$\cfadd{def:late}\dott}

In the following let $\mathcal E=\blockset{u\in\R^\ell\colon\abs{u}<1}$,
let $\alpha\colon \mathcal E\to\R^d$ satisfy for all $u\in \mathcal E$ that
$\alpha(u)=R^{\mathsf T}\blockparen{u,f(u)}$, and let $q\colon J\to \mathcal E$
satisfy $q|_{b^{-1}(\mathcal E)}=b|_{b^{-1}(\mathcal E)}$ and
$q|_{J\backslash b^{-1}(\mathcal E)}=0$ \cfload.
\argument{the fact that $f$ is definable and Lipschitz continuous;
the fact that for all $u\in\mathcal E$ it holds that $\alpha(u)=R^{\mathsf T}\blockparen{u,f(u)}$;
the fact that for all $u,v\in \mathcal E$ it holds that
$\abs{\alpha(u)-\alpha(v)}^2=\abs{u-v}^2+\abs{f(u)-f(v)}^2$}{
that $\alpha$ is bounded, definable, and injective and that
$\alpha^{-1}$ is Lipschitz continuous\dott}
\argument{the fact that $\blockparen{b,w}\filterto{\mathcal D}\blockparen{0,0}$}{
that $b^{-1}(\mathcal E)\in\mathcal D$ and $w\filterto{\mathcal D}0$\dott}
\argument{\cref{eq:rank-vertical}; the fact that $b^{-1}(\mathcal E)\in\mathcal D$;
the fact that $q|_{b^{-1}(\mathcal E)}=b|_{b^{-1}(\mathcal E)}$;
the fact that $R^{\mathsf T}R=\mathrm{Id}_d$;
the fact that $b$ has complete open type on $\mathcal D$;
the fact that $\abs{w}$ has clearance over $b$ on $\mathcal D$}{
that $q$ has complete open type on $\mathcal D$,
that $\abs{w}$ has clearance over $q$ on $\mathcal D$, and that
\begin{equation}\llabel{eq:rank-remainder}
 \blockset{t\in J\colon\abs{x(t)-\alpha(q(t))}=\abs{w(t)}}\in\mathcal D\dott
\end{equation}}
\argument{the assumption that for all $j\in\N$ with $j<k$ it holds that
$x$ has the block bound $\mathcal I_j$ in $\mathcal S$;
\cref{eq:rank-remainder}; the fact that $w\filterto{\mathcal D}0$;
the fact that $\mathcal D$ is a time filter on $J$;
the fact that $\mathcal E$ is definable; the assumption that $A$ is definable;
the fact that $\alpha$ is bounded, definable, and injective;
the fact that $\alpha^{-1}$ is Lipschitz continuous;
the fact that $q$ has complete open type on $\mathcal D$;
the fact that $\abs{w}$ has clearance over $q$ on $\mathcal D$}{
that for all $j\in\N$ with $j=d-\ell<k$ there exist
$D\in\mathcal D$, $r\in\N$ such that for every block $I\subseteq D$
it holds that
\begin{equation}\llabel{eq:rank-short}
 \chains_{r+1}(x,A,I)=\emptyset\dott
\end{equation}}
\argument{\cref{eq:rank-short};
the fact that for all $D\in\mathcal D$, $r\in\N$ there exists a block
$I\subseteq D$ such that $\chains_r(x,A,I)\ne\emptyset$;
the fact that $2\le d-\ell\le k$; the assumption that $d=m+k$}{
that $d-\ell=k$ and $\ell=m$\dott}

In the following let $\widetilde x\colon J\to R\Omega$ satisfy for all $t\in J$ that
$\widetilde x(t)=Rx(t)$, let $\widetilde F\colon R\Omega\to\R$ satisfy for all
$z\in R\Omega$ that $\widetilde F(z)=F_{\rm phys}(R^{\mathsf T}z)$, and let
$\widetilde{\mathsf M}\colon\mathbb B\to\R^{d\times d}$
satisfy for all $z\in\mathbb B$ that
$\widetilde{\mathsf M}(z)=R\mathsf M(R^{\mathsf T}z)R^{\mathsf T}$ \cfload.
\argument{\cref{lem:rotate}; the fact that $R\in\mathrm O(d)$;
the fact that $R^{\mathsf T}\mathbb B=\mathbb B$;
the fact that for all $t\in J$ it holds that $\widetilde x(t)=Rx(t)$;
the fact that for all $z\in R\Omega$ it holds that
$\widetilde F(z)=F_{\rm phys}(R^{\mathsf T}z)$;
the fact that for all $z\in\mathbb B$ it holds that
$\widetilde{\mathsf M}(z)=R\mathsf M(R^{\mathsf T}z)R^{\mathsf T}$;
the assumption that $\mathsf M$ has the annular bound at $0$ with parameters
$\blockparen{L,\epsilon,\beta}$\cfadd{def:annular};
the assumption that $\mathsf M$ is continuous and definable;
the assumption that for all $z\in \mathbb B$ it holds that
$\mathsf M(z)$ is symmetric and positive definite}{
that $\widetilde{\mathsf M}$ is continuous and definable,
that $\widetilde{\mathsf M}$ has the annular bound at $0$ with parameters
$\blockparen{L,\epsilon,\beta}$, that $(Rx)^{-1}(RA)=x^{-1}(A)$, and that for all $z\in\mathbb B$ it holds that
$\widetilde{\mathsf M}(z)$ is symmetric and positive definite\dott}
\argument{the fact that $(Rx)^{-1}(RA)=x^{-1}(A)$}{
that for all $r\in\N$, $I\in\Power{J}$ it holds that
$\chains_r(Rx,RA,I)=\chains_r(x,A,I)$\dott}
\argument{\cref{eq:rank-maximal}; the fact that $\mathcal D\in\mathfrak A$;
the fact that for all $r\in\N$, $I\in\Power{J}$ it holds that
$\chains_r(Rx,RA,I)=\chains_r(x,A,I)$}{
that $\mathcal D$ is a time filter on $J$ with unbounded alternation for $RA$ along $Rx$
and that for all $\mathcal G\subseteq\Power{J}$ with $\mathcal D\subseteq\mathcal G$
and with the property that $\mathcal G$ is a time filter on $J$ with unbounded alternation
for $RA$ along $Rx$ it holds that $\mathcal G=\mathcal D$\dott}

In the following let $\Gamma\colon\R^m\to\R^d$ satisfy for all $u\in\R^m$
that $\Gamma(u)=\blockparen{u,f(u)}$, let $\mathcal U=\Gamma^{-1}(\mathbb B)$,
for every $u\in\mathcal U$ let $\mathcal M_u=\widetilde{\mathsf M}(\Gamma(u))$,
and let $E\in\R^{d\times k}$ satisfy for all $v\in\R^k$ that $Ev=\blockparen{0,v}$ \cfload.
\argument{\cref{nri:s2:frame};
the fact that $\widetilde{\mathsf M}$ is continuous and definable;
the fact that $\widetilde{\mathsf M}$ has the annular bound at $0$ with parameters
$\blockparen{L,\epsilon,\beta}$;
the fact that for all $z\in \mathbb B$ it holds that
$\widetilde{\mathsf M}(z)$ is symmetric and positive definite;
the fact that $b\filterto{\mathcal D}0$;
the fact that $\mathcal D$ is a time filter on $J$;
the fact that $b$ has complete open type on $\mathcal D$;
the fact that $f$ is definable and Lipschitz continuous;
the fact that for all $u\in\R^m$ it holds that $\Gamma(u)=\blockparen{u,f(u)}$;
the fact that $\mathcal U=\Gamma^{-1}(\mathbb B)$;
the fact that for all $u\in\mathcal U$ it holds that $\mathcal M_u=\widetilde{\mathsf M}(\Gamma(u))$;
the fact that for all $v\in\R^k$ it holds that $Ev=\blockparen{0,v}$;
the fact that $f(0)=0$; the fact that $p\ge3$}{
that there exist an open definable $U\subseteq\R^m$, $H\in[1,\infty)$,
a definable $\Delta\colon\R^m\to[0,1]$, and a definable $N\in C^p(U,\R^{d\times k})$
with $b^{-1}(U)\in\mathcal D$, $U=\Delta^{-1}((0,1])$, $\Gamma(U)\subseteq\mathbb B$,
$\Gamma|_U\in C^{p+1}(U,\mathbb B)$,
$\widetilde{\mathsf M}\circ(\Gamma|_U)\in C^p(U,\R^{d\times d})$,
$\forall\,z\in U\backslash\blockset{0}\colon
\norm{D(\widetilde{\mathsf M}\circ(\Gamma|_U))(z)}\le H\weightchi(z)$, and
\begin{equation}\llabel{eq:rank-distance}
 \forall\,u\in\R^m\colon
 \Delta(u)=\inf(\blockset{1}\cup\blockset{\abs{u-y}\colon y\in\R^m\backslash U})
\end{equation}
such that for all $u\in U$, $S,Z\in\R^{d\times d}$, $G\in\R^{m\times m}$
with $S=\blockparen{D\Gamma(u),N(u)}$, $Z=\widetilde{\mathsf M}(\Gamma(u))$, and
$G=D\Gamma(u)^{\mathsf T}Z D\Gamma(u)$ it holds that
$\det(S)\det(G)\ne0$, $(m>0)\implies(u\ne0)$,
$N(u)^{\mathsf T}ZS=\blockparen{0,\mathrm{Id}_k}$, and
\begin{equation}\llabel{eq:rank-bounds}
 \norm{S}+\norm{S^{-1}}+\norm{G}+\norm{G^{-1}}+
 \Delta(u)(\norm{D^2\Gamma(u)}+\norm{DN(u)})\le H\dott
\end{equation}}
In the following let $h=f|_U$, let $P=\Gamma|_U$,
let $\delta\colon U\to(0,1]$ satisfy $\delta=\Delta|_U$,
let $M=\widetilde{\mathsf M}\circ P$,
let $g\colon U\to\R^{m\times m}$ satisfy for all $u\in U$ that $g(u)=DP(u)^{\mathsf T}M(u)DP(u)$,
let $S\in C^p(U,\R^{d\times d})$ satisfy for all $u\in U$ that $S(u)=\blockparen{DP(u),N(u)}$,
and let $\Theta\colon U\times\R^k\to\R^d$ satisfy for all $u\in U$, $v\in\R^k$
that $\Theta(u,v)=P(u)+N(u)v$ \cfload.
\argument{\cref{eq:rank-vertical}; \cref{eq:rank-distance,eq:rank-bounds}; \cref{nri:s2:chart};
the fact that $\blockparen{b,w}\filterto{\mathcal D}\blockparen{0,0}$;
the fact that $\mathcal D$ is a time filter on $J$;
the fact that $\blockset{t\in J\colon w(t)=0}\notin\mathcal D$;
the fact that $w$ has no limiting direction along $\mathcal D$;
the fact that $b^{-1}(U)\in\mathcal D$;
the fact that $b$ has complete open type on $\mathcal D$;
the fact that $h=f|_U$;
the fact that $h$ and $N$ are definable;
the fact that $h\in C^{p+1}(U,\R^k)$; the fact that $P\in C^{p+1}(U,\R^d)$;
the fact that $N\in C^p(U,\R^{d\times k})$; the fact that $S\in C^p(U,\R^{d\times d})$;
the fact that for all $u\in U$ it holds that $P(u)=\blockparen{u,h(u)}$, $S(u)=\blockparen{DP(u),N(u)}$, and $\det S(u)\ne0$;
the fact that for all $u\in U$, $v\in\R^k$ it holds that $\Theta(u,v)=P(u)+N(u)v$;
the fact that for all $u\in U$ it holds that $\Delta(u)=\delta(u)$;
the fact that $\abs{w}$ has clearance over $b$ on $\mathcal D$}{
that there exist $\eta\in(0,1)$, an open definable $V\subseteq U\times\R^k$,
a definable $Y\in C^p(V,U\times\R^k)$, and
$\blockparen{\widehat B,\widehat n}\colon J\to\R^m\times\R^k$
with $(Rx)^{-1}(V)\in\mathcal D$ and $\forall\,z\in V\colon\Theta(Y(z))=z$
such that $\widehat B$ has complete open type on $\mathcal D$,
that $\abs{\widehat n}$ has clearance over $\widehat B$ on $\mathcal D$,
that $\widehat n\filterto{\mathcal D}0$,
that $\widehat n$ has no limiting direction along $\mathcal D$,
that $\blockparen{\widehat B,\widehat n}|_{(Rx)^{-1}(V)}=Y\circ(Rx)|_{(Rx)^{-1}(V)}$,
that
\begin{equation}\llabel{eq:rank-chart-comparison}
 \forall\,t\in(Rx)^{-1}(V)\colon
 \blockparen[\big]{\abs{\widehat B(t)-b(t)}\le 2H\abs{w(t)}}\land
 \blockparen[\big]{(\widehat n(t)=0)\Leftrightarrow(w(t)=0)},
\end{equation}
and that
\begin{equation}\llabel{eq:rank-recovery}
 \blockset{\blockparen{u,v}\in U\times\R^k\colon\abs{v}<\eta\delta(u)}\subseteq Y(V)\dott
\end{equation}}
\argument{\cref{eq:rank-chart-comparison};
the fact that $(Rx)^{-1}(V)\in\mathcal D$;
the fact that $\blockset{t\in J\colon w(t)=0}\notin\mathcal D$}{
that $\blockset{t\in J\colon\widehat n(t)=0}\notin\mathcal D$\dott}
\argument{\cref{eq:rank-chart-comparison};
the fact that $(Rx)^{-1}(V)\in\mathcal D$;
the fact that $\blockparen{b,w}\filterto{\mathcal D}\blockparen{0,0}$;
the fact that $\widehat n\filterto{\mathcal D}0$}{
that $\blockparen{\widehat B,\widehat n}\filterto{\mathcal D}\blockparen{0,0}$\dott}
In the following let $T=Y(V)$, let $\Phi\colon T\to V$ satisfy for all $\blockparen{u,v}\in T$
that $\Phi(u,v)=\Theta(u,v)$, let $\mathcal J=(Rx)^{-1}(V)$,
and let $\blockparen{B,n}\colon\mathcal J\to\R^m\times\R^k$ satisfy
$\blockparen{B,n}=\blockparen{\widehat B,\widehat n}|_{\mathcal J}$ \cfload.
\argument{the chain rule; the fact that $\Theta\in C^p(U\times\R^k,\R^d)$;
the fact that $Y\in C^p(V,U\times\R^k)$;
the fact that for all $z\in V$ it holds that $\Theta(Y(z))=z$}{
that for all $z\in V$ it holds that $D\Theta(Y(z))DY(z)=\mathrm{Id}_d$\dott}
\argument{the inverse function theorem;
the fact that $V$ is open and definable; the fact that $Y\in C^p(V,U\times\R^k)$;
the fact that $\Theta$ and $Y$ are definable;
the fact that $\Theta\in C^p(U\times\R^k,\R^d)$;
the fact that $T=Y(V)$;
the fact that for all $\blockparen{u,v}\in T$ it holds that $\Phi(u,v)=\Theta(u,v)$;
the fact that for all $z\in V$ it holds that $\det DY(z)\ne0$;
the fact that for all $z\in V$ it holds that $\Theta(Y(z))=z$; \cref{eq:rank-recovery}}{
that $T$ is open and definable, that $\Phi$ is definable and bijective,
that $\Phi\in C^p(T,V)$,
that for all $z\in V$ it holds that $\Phi^{-1}(z)=Y(z)$, and that for all $u\in U$, $v\in\R^k$ with
$\abs{v}<\eta\delta(u)$ it holds that $\blockparen{u,v}\in T$\dott}
\argument{the fact that $Rx$ is continuous; the fact that $V$ is open}{
that $\mathcal J$ is open\dott}
\argument{the chain rule; the fact that $\mathcal J$ is open;
the fact that $Y\in C^p(V,U\times\R^k)$;
the fact that $Rx\in C^1(J,\R^d)$;
the fact that $\blockparen{B,n}=Y\circ(Rx)|_{\mathcal J}$}{
that $\blockparen{B,n}\in C^1(\mathcal J,T)$\dott}
\argument{the fact that $\mathcal J\in\mathcal D$;
the fact that $\blockparen{B,n}=\blockparen{\widehat B,\widehat n}|_{\mathcal J}$;
the fact that $\widehat B$ has complete open type on $\mathcal D$;
the fact that $\abs{\widehat n}$ has clearance over $\widehat B$ on $\mathcal D$;
the fact that $\blockparen{\widehat B,\widehat n}\filterto{\mathcal D}\blockparen{0,0}$}{
that $B$ has complete open type on $\mathcal D$,
that $\abs{n}$ has clearance over $B$ on $\mathcal D$, and that
$\blockparen{B,n}\filterto{\mathcal D}\blockparen{0,0}$\dott}
\argument{the fact that $\mathcal J\in\mathcal D$;
the fact that $n=\widehat n|_{\mathcal J}$;
the fact that $\blockset{t\in J\colon\widehat n(t)=0}\notin\mathcal D$;
the fact that $\widehat n$ has no limiting direction along $\mathcal D$}{
that $\blockset{t\in \mathcal J\colon n(t)=0}\notin\mathcal D$
and that $n$ has no limiting direction along $\mathcal D$\dott}
\end{aproof}

\subsection{A local barrier at a zero normal}\label{nri:s2:zero-section}

\begin{athm}{lemma}{nri:s2:diff}
Let $\mathcal S$ be an o-minimal structure, let $m\in\N\cup\blockset{0}$,
$k\in\N$, let $U\subseteq\R^m$ be open and definable,
let $D\subseteq U\times(0,\infty)$ be definable,
let $f\colon D\to\R^k$ and $h\colon U\to\R^k$ be definable,
for every $z\in U$ let $S_z\subseteq(0,\infty)$ satisfy
$S_z=\blockset{s\in(0,\infty)\colon(z,s)\in D}$,
and assume for all $z\in U$ that
$0\in\overline{S_z}$ and
$\limsup_{s\to0}\abs{f(z,s)-h(z)}=0$%
\cfadd{definition:o-minimal-structure}\cfadd{definition:definable-function}%
\cfadd{def:point}\cfadd{def:dimension}\cfadd{def:euclidean} \cfload.
Then there exist an open definable $V\subseteq U$ and an open definable
$O\subseteq D$ such that
\begin{enumerate}[label=(\roman*),ref=\roman*]
\item\llabel{it:diff:codimension}
 it holds that $\dim(U\backslash V)<m$,
\item\llabel{it:diff:h}
 it holds that $h|_V\in C^1(V,\R^k)$,
\item\llabel{it:diff:f}
 it holds that $f|_O\in C^1(O,\R^k)$, and
\item\llabel{it:diff:limit}
 for all $z\in V$ there exists
$\delta\in(0,\infty)$ with $\blockset{z}\times(0,\delta)\subseteq O$ such that
\begin{equation}\llabel{nri:s2:diff-limit}
 \limsup_{s\to0}
 \blockparen[\big]{\norm{D_zf(z,s)-Dh(z)}+s\abs{\partial_s f(z,s)}}=0.
\end{equation}
\end{enumerate}
\cfout
\end{athm}
\begin{aproof}
\argument{the assumption that $D$ is definable;
 the fact that for all $z\in U$ it holds that
 $S_z=\blockset{s\in(0,\infty)\colon(z,s)\in D}$}
{that for all $z\in U$ it holds that $S_z$ is definable\dott}
\argument{the cell decomposition theorem;
 the assumption that for all $z\in U$ it holds that $0\in\overline{S_z}$;
 the fact that for all $z\in U$ it holds that $S_z$ is definable}
{that for all $z\in U$ there exists $\eta\in(0,\infty)$ such that
 $(0,\eta)\subseteq S_z$\dott}
\argument{the cylindrical $C^1$ cell decomposition theorem \cite{vdD};
 the assumption that $U$ is open and definable;
 the assumption that $D$ is definable;
 the assumption that $f$ and $h$ are definable;
 the fact that for all $z\in U$ there exists $\eta\in(0,\infty)$
 such that $(0,\eta)\subseteq S_z$}
{that there exist an open definable $W\subseteq U$, an open definable
 $O\subseteq D$, and a definable $\lambda\in C(W,(0,\infty))$ with
 $\dim(U\backslash W)<m$, $h|_W\in C^1(W,\R^k)$, and
 $f|_O\in C^1(O,\R^k)$ such that for all $z\in W$ it holds that
 $\blockset{z}\times(0,\lambda(z))\subseteq O$\dott}
In the following let $I=\N\cap[1,k]$, let $J=\blockset{j\in\N\colon j\le m}$,
for every $i\in I$ let $g_i\colon D\to\R$ satisfy for all $\blockparen{z,s}\in D$
that $g_i(z,s)=(f(z,s))_i-(h(z))_i$, and for every $j\in J$ let
$e_j\in\R^m$ satisfy for all $l\in J$ that $(e_j)_l=\mathbf1_{\blockset{j}}(l)$ \cfload.
\argument{the assumption that $f$ and $h$ are definable;
 the fact that $h|_W\in C^1(W,\R^k)$;
 the fact that $f|_O\in C^1(O,\R^k)$;
 the fact that for all $i\in I$, $\blockparen{z,s}\in D$ it holds that
 $g_i(z,s)=(f(z,s))_i-(h(z))_i$}
{that for all $i\in I$ it holds that $g_i$ is definable and that for all $i\in I$ it holds that
 $g_i|_{O\cap(W\times(0,\infty))}\in C^1(O\cap(W\times(0,\infty)),\R)$\dott}
\argument{the assumption that for all $z\in U$ it holds that
 $\limsup_{s\to0}\abs{f(z,s)-h(z)}=0$;
 the fact that for all $i\in I$, $\blockparen{z,s}\in D$ it holds that
 $g_i(z,s)=(f(z,s))_i-(h(z))_i$;
 the fact that for all $z\in W$ it holds that $\blockset{z}\times(0,\lambda(z))\subseteq O$}
{that for all $i\in I$, $z\in W$ it holds that $\limsup_{s\to0}\abs{g_i(z,s)}=0$\dott}
\argument{the mean value theorem;
 the fact that for all $i\in I$ it holds that
 $g_i|_{O\cap(W\times(0,\infty))}\in C^1(O\cap(W\times(0,\infty)),\R)$;
 the fact that for all $z\in W$ it holds that $\blockset{z}\times(0,\lambda(z))\subseteq O$}
{that for all $i\in I$, $z\in W$, $s\in(0,\lambda(z)/2)$ there exists
 $\tau\in(s,2s)$ such that
 \begin{equation}\llabel{nri:s2:radial-difference}
 \tau\abs{\partial_\tau g_i(z,\tau)}\le 2\abs{g_i(z,2s)-g_i(z,s)}\dott
\end{equation}}
\argument{\cref{nri:s2:radial-difference};
 the fact that for all $i\in I$, $z\in W$ it holds that
 $\limsup_{s\to0}\abs{g_i(z,s)}=0$}
{that for all $i\in I$, $z\in W$ it holds that
 $\liminf_{s\to0}s\abs{\partial_s g_i(z,s)}=0$\dott}
\argument{the monotonicity theorem;
 the fact that for all $i\in I$, $z\in W$ it holds that
 $(s\mapsto s\abs{\partial_s g_i(z,s)})\colon(0,\lambda(z))\to[0,\infty)$ is definable;
 the fact that for all $i\in I$, $z\in W$ it holds that
 $\liminf_{s\to0}s\abs{\partial_s g_i(z,s)}=0$}
{that for all $i\in I$, $z\in W$ it holds that
 $\limsup_{s\to0}s\abs{\partial_s g_i(z,s)}=0$\dott}
\argument{the fact that $\#I<\infty$;
 the fact that for all $i\in I$, $\blockparen{z,s}\in D$ it holds that
 $g_i(z,s)=(f(z,s))_i-(h(z))_i$;
 the fact that for all $i\in I$, $z\in W$ it holds that
 $\limsup_{s\to0}s\abs{\partial_s g_i(z,s)}=0$}
{that for all $z\in W$ it holds that $\limsup_{s\to0}s\abs{\partial_s f(z,s)}=0$\dott}
In the following let $\mathcal I=I\times J\times\blockset{-1,1}$ and for every
$\blockparen{i,j,\sigma}\in\mathcal I$
let $E_{i,j,\sigma}\subseteq W$ satisfy
\begin{equation}\llabel{nri:s2:exception}
 E_{i,j,\sigma}=\blockset{z\in W\colon\liminf_{s\to0}\sigma\partial_{z_j}g_i(z,s)>0}\ifnocf.
\end{equation}
\cfload[.]
\argument{\cref{nri:s2:exception}; the fact that $W$ is definable;
 the fact that for all $i\in I$ it holds that $g_i$ is definable;
 the fact that for all $i\in I$ it holds that
 $g_i|_{O\cap(W\times(0,\infty))}\in C^1(O\cap(W\times(0,\infty)),\R)$;
 the fact that for all $z\in W$ it holds that
 $\blockset{z}\times(0,\lambda(z))\subseteq O$}
{that for all $\blockparen{i,j,\sigma}\in\mathcal I$ it holds that
 $E_{i,j,\sigma}$ is definable\dott}
\argument{definable choice; the cell decomposition theorem;
 \cref{nri:s2:exception}; the fact that $\lambda$ is definable;
 the fact that for all $i\in I$ it holds that $g_i$ is definable;
 the fact that for all $i\in I$ it holds that
 $g_i|_{O\cap(W\times(0,\infty))}\in C^1(O\cap(W\times(0,\infty)),\R)$;
 the fact that for all $\blockparen{i,j,\sigma}\in\mathcal I$ it holds that $E_{i,j,\sigma}$ is definable}
{that for all $\blockparen{i,j,\sigma}\in\mathcal I$ there exist
 an open definable $A\subseteq E_{i,j,\sigma}$ and
 definable $\varepsilon,\gamma\in C(A,(0,\infty))$ with
 $\dim(E_{i,j,\sigma}\backslash A)<m$ such that for all $z\in A$,
 $s\in(0,\gamma(z))$ it holds that $s<\lambda(z)$ and
 $\sigma\partial_{z_j}g_i(z,s)\ge\varepsilon(z)$\dott}
In the following for every $\iota=\blockparen{i,j,\sigma}\in\mathcal I$ let
$A_\iota\subseteq E_{i,j,\sigma}$ be open and definable with
$\dim(E_{i,j,\sigma}\backslash A_\iota)<m$,
and let $\varepsilon_\iota,\gamma_\iota\in C(A_\iota,(0,\infty))$ be definable with
$\forall\,z\in A_\iota\colon\forall\,s\in(0,\gamma_\iota(z))\colon
(s<\lambda(z))\land(\sigma\partial_{z_j}g_i(z,s)\ge\varepsilon_\iota(z))$ \cfload.
In the following for every $\iota=\blockparen{i,j,\sigma}\in\mathcal I$, $z\in A_\iota$,
$r\in(0,\infty)$ let $L_{\iota,z,r}=z+[0,r]e_j$.
\argument{the mean value theorem; the extreme value theorem;
 the fact that for all $i\in I$ it holds that
 $g_i|_{O\cap(W\times(0,\infty))}\in C^1(O\cap(W\times(0,\infty)),\R)$;
 the fact that for all $z\in W$ it holds that $\blockset{z}\times(0,\lambda(z))\subseteq O$;
 the fact that for all $\iota\in\mathcal I$ it holds that
 $A_\iota\subseteq W$ and $\varepsilon_\iota,\gamma_\iota\in C(A_\iota,(0,\infty))$;
 the fact that for all $j,l\in J$ it holds that $(e_j)_l=\mathbf1_{\blockset{j}}(l)$;
 the fact that for all $\iota=\blockparen{i,j,\sigma}\in\mathcal I$, $z\in A_\iota$,
 $r\in(0,\infty)$ it holds that $L_{\iota,z,r}=z+[0,r]e_j$;
 the fact that for all $\iota=\blockparen{i,j,\sigma}\in\mathcal I$, $z\in A_\iota$,
 $s\in(0,\gamma_\iota(z))$ it holds that $s<\lambda(z)$ and
 $\sigma\partial_{z_j}g_i(z,s)\ge\varepsilon_\iota(z)$}
{that for all $\iota=\blockparen{i,j,\sigma}\in\mathcal I$, $z\in A_\iota$,
 $r,s\in(0,\infty)$ with $L_{\iota,z,r}\subseteq A_\iota$ and
 $s<\min_{y\in L_{\iota,z,r}}\gamma_\iota(y)$ it holds that
 \begin{equation}\llabel{nri:s2:tangential-difference}
 \sigma(g_i(z+re_j,s)-g_i(z,s))\ge r\min_{y\in L_{\iota,z,r}}\varepsilon_\iota(y)>0\dott
\end{equation}}
\argument{\cref{nri:s2:tangential-difference}; the extreme value theorem;
 the fact that for all $\iota=\blockparen{i,j,\sigma}\in\mathcal I$, $z\in A_\iota$,
 $r\in(0,\infty)$ it holds that $L_{\iota,z,r}=z+[0,r]e_j$;
 the fact that for all $\iota\in\mathcal I$ it holds that $A_\iota\subseteq W$ and
 $\varepsilon_\iota,\gamma_\iota\in C(A_\iota,(0,\infty))$;
 the fact that for all $i\in I$, $z\in W$ it holds that $\limsup_{s\to0}\abs{g_i(z,s)}=0$}
{that for all $\iota\in\mathcal I$, $z\in A_\iota$, $r\in(0,\infty)$ with
 $L_{\iota,z,r}\subseteq A_\iota$ it holds that
 $0\ge r\min_{y\in L_{\iota,z,r}}\varepsilon_\iota(y)>0$\dott}
\argument{the fact that for all $\iota\in\mathcal I$ it holds that $A_\iota$ is open;
 the fact that for all $\iota=\blockparen{i,j,\sigma}\in\mathcal I$, $z\in A_\iota$,
 $r\in(0,\infty)$ it holds that $L_{\iota,z,r}=z+[0,r]e_j$;
 the fact that for all $\iota\in\mathcal I$, $z\in A_\iota$, $r\in(0,\infty)$ with
 $L_{\iota,z,r}\subseteq A_\iota$ it holds that
 $0\ge r\min_{y\in L_{\iota,z,r}}\varepsilon_\iota(y)>0$}
{that for all $\iota\in\mathcal I$ it holds that $A_\iota=\emptyset$\dott}
\argument{the fact that for all $\iota=\blockparen{i,j,\sigma}\in\mathcal I$ it holds that
 $A_\iota=\emptyset$ and $\dim(E_{i,j,\sigma}\backslash A_\iota)<m$}
{that for all $\blockparen{i,j,\sigma}\in\mathcal I$
 it holds that $\dim E_{i,j,\sigma}<m$\dott}
In the following let $V\subseteq W$ satisfy
\begin{equation}\llabel{nri:s2:diff-good}
 V=W\backslash{\textstyle\bigcup_{\blockparen{i,j,\sigma}\in\mathcal I}}
       \overline{E_{i,j,\sigma}}\ifnocf.
\end{equation}
\cfload[.]
\argument{the dimension theorem; \cref{nri:s2:diff-good};
 the fact that $W$ is open and definable;
 the fact that $h|_W\in C^1(W,\R^k)$;
 the fact that $\#\mathcal I<\infty$;
 the fact that for all $i\in I$, $j\in J$, $\sigma\in\blockset{-1,1}$ it holds that
 $E_{i,j,\sigma}$ is definable;
 the fact that $\dim(U\backslash W)<m$;
 the fact that for all $i\in I$, $j\in J$,
 $\sigma\in\blockset{-1,1}$ it holds that $\dim E_{i,j,\sigma}<m$}
{that $V$ is open and definable, that $\dim(U\backslash V)<m$, and that
 $h|_V\in C^1(V,\R^k)$\dott}
\argument{\cref{nri:s2:exception}; \cref{nri:s2:diff-good}}
{that for all $z\in V$, $i\in I$, $j\in J$ it holds that
 \begin{equation}\llabel{nri:s2:opposite-signs}
 \liminf_{s\to0}\partial_{z_j}g_i(z,s)\le0\le
 \limsup_{s\to0}\partial_{z_j}g_i(z,s)\dott
\end{equation}}
\argument{\cref{nri:s2:opposite-signs}; the monotonicity theorem;
 the fact that for all $z\in V$, $i\in I$, $j\in J$ it holds that
 $(s\mapsto\partial_{z_j}g_i(z,s))\colon(0,\lambda(z))\to\R$ is definable}
{that for all $z\in V$, $i\in I$, $j\in J$ it holds that
 $\limsup_{s\to0}\abs{\partial_{z_j}g_i(z,s)}=0$\dott}
\argument{the triangle inequality;
 the fact that $\#(I\times J)<\infty$;
 the fact that for all $i\in I$, $\blockparen{z,s}\in D$ it holds that
 $g_i(z,s)=(f(z,s))_i-(h(z))_i$;
 the fact that for all $z\in V$ it holds that
 $\limsup_{s\to0}s\abs{\partial_s f(z,s)}=0$;
 the fact that for all $z\in V$, $i\in I$, $j\in J$ it holds that
 $\limsup_{s\to0}\abs{\partial_{z_j}g_i(z,s)}=0$;
 the fact that for all $z\in W$ it holds that $\blockset{z}\times(0,\lambda(z))\subseteq O$;
 the fact that $\lambda\in C(W,(0,\infty))$;
 the fact that $V\subseteq W$}
{that for all $z\in V$ there exists $\delta\in(0,\infty)$ with
 $\blockset{z}\times(0,\delta)\subseteq O$ such that
 \begin{equation}\llabel{nri:s2:diff-estimate}
 \limsup_{s\to0}
 \blockparen[\big]{\norm{D_zf(z,s)-Dh(z)}+s\abs{\partial_s f(z,s)}}=0\dott
 \end{equation}}
\end{aproof}

\begin{athm}{lemma}{nri:s2:unary}
Let $\mathcal S$ be an o-minimal structure, let $k\in\N$, $a\in(0,\infty)$,
 let $u\colon(0,a)\to\R^k$ be bounded and definable, and let
 $v\colon(0,a)\to\R^k$ satisfy for all $s\in(0,a)$ that $v(s)=su(s)$%
\cfadd{definition:o-minimal-structure}\cfadd{definition:definable-function} \cfload.
Then there exist $b\in(0,a)$, $z\in\R^k$ such that
\begin{enumerate}[label=(\roman*),ref=\roman*]
\item\llabel{it:unary:regularity}
 it holds that $u|_{(0,b)}\in C^1((0,b),\R^k)$ and
\item\llabel{it:unary:limits}
 it holds that $\limsup_{s\to0}(\abs{u(s)-z}+s\abs{u'(s)}+\abs{v'(s)-z})=0$.
\end{enumerate}
\cfout
\end{athm}
\begin{aproof}
\argument{the monotonicity theorem; the assumption that $u$ is bounded and definable}
{that there exists $z\in\R^k$ such that $\limsup_{s\to0}\abs{u(s)-z}=0$\dott}
In the following let $f\colon\R^0\times(0,a)\to\R^k$ satisfy for all $s\in(0,a)$
that $f(0,s)=u(s)$ and let $h\colon\R^0\to\R^k$ satisfy $h(0)=z$%
\cfadd{def:point}\cfadd{def:dimension} \cfload.
\argument{\cref{nri:s2:diff}; the fact that $f$ and $h$ are definable;
 the fact that $\R^0$ is open and definable;
 the fact that $\R^0\times(0,a)$ is definable; the fact that $0\in\overline{(0,a)}$;
 the fact that $\dim\R^0=0$;
 the fact that for all $s\in(0,a)$ it holds that $f(0,s)=u(s)$;
 the fact that $\limsup_{s\to0}\abs{f(0,s)-h(0)}=0$}
{that there exists $b\in(0,a)$ such that
 $u|_{(0,b)}\in C^1((0,b),\R^k)$ and $\limsup_{s\to0}s\abs{u'(s)}=0$\dott}
\argument{the product rule; the triangle inequality;
 the assumption that for all $s\in(0,a)$ it holds that $v(s)=su(s)$;
 the fact that $u|_{(0,b)}\in C^1((0,b),\R^k)$;
 the fact that $\limsup_{s\to0}s\abs{u'(s)}=0$;
 the fact that $\limsup_{s\to0}\abs{u(s)-z}=0$}
{that $\limsup_{s\to0}(\abs{u(s)-z}+s\abs{u'(s)}+\abs{v'(s)-z})=0$\dott}
\end{aproof}

\begin{athm}{lemma}{nri:s2:quadratic}
Let $\mathcal S$ be an o-minimal structure, let $m\in\N\cup\blockset{0}$, $k\in\N$,
let $U\subseteq\R^m$ be open and definable,
let $D\subseteq U\times\R^k$ be open
and definable with $U\times\blockset{0}\subseteq D$,
let $G\in C^1(D,\R)$, $\varepsilon\in C(U,(0,\infty))$ be definable,
and assume for all $b\in U$ that $G(b,0)=0$%
\cfadd{definition:o-minimal-structure}\cfadd{definition:definable-function}%
\cfadd{def:point}\cfadd{def:dimension}\cfadd{def:euclidean} \cfload.
Then there exist an open definable $V\subseteq U$ and definable
$K,\delta\in C(V,(0,\infty))$ with $\dim(U\backslash V)<m$ such that
for all $b\in V$, $y\in\R^k$ with $\abs{y}<\delta(b)$
it holds that $\blockparen{b,y}\in D$ and
$\norm{D_bG(b,y)}\le \varepsilon(b)\abs{\nabla_yG(b,y)}^2+K(b)\abs{y}^2$ \cfout.
\end{athm}
\begin{aproof}
Throughout this proof let $p\colon D\to\R^k$ and $H\colon D\to[0,\infty)$
satisfy for all $\blockparen{b,y}\in D$ that $p(b,y)=\nabla_yG(b,y)$ and
$H(b,y)=\norm{D_bG(b,y)}$ \cfload.
\argument{definable choice; the assumption that $D$ is open and definable;
 the assumption that $U\times\blockset{0}\subseteq D$}
{that there exists a definable $\lambda\colon U\to(0,1]$ such that
 $\blockset{\blockparen{b,y}\in U\times\R^k\colon \abs{y}\le\lambda(b)}\subseteq D$\dott}
\argument{the assumption that $G$ is definable;
 the assumption that $G\in C^1(D,\R)$;
 the fact that for all $\blockparen{b,y}\in D$ it holds that $p(b,y)=\nabla_yG(b,y)$ and
 $H(b,y)=\norm{D_bG(b,y)}$}
{that $H$ and $p$ are continuous and definable\dott}
\argument{the chain rule;
 the assumption that for all $b\in U$ it holds that $G(b,0)=0$;
 the fact that for all $\blockparen{b,y}\in D$ it holds that $H(b,y)=\norm{D_bG(b,y)}$}
{that for all $b\in U$ it holds that $D_bG(b,0)=0$ and $H(b,0)=0$\dott}
In the following let $E\subseteq U$ satisfy
\begin{equation}\llabel{nri:s2:bad}
 E=\blockset[\bigg]{b\in U\colon
 \sup_{y\in\blockset{z\in\R^k\colon 0<\abs{z}\le\lambda(b)}}
 \abs{y}^{-2}\blockparen[\big]{H(b,y)-\varepsilon(b)\abs{p(b,y)}^2}=\infty}
\end{equation}
and let $W\subseteq U$ satisfy $W=\operatorname{int}(E)$ \cfload.
\argument{\cref{nri:s2:bad}; the fact that $H$, $p$, and $\lambda$ are definable;
 the assumption that $\varepsilon$ is definable;
 the fact that $W=\operatorname{int}(E)$}
{that $E$ and $W$ are definable\dott}
\argument{the extreme value theorem; the fact that $H$ and $p$ are continuous;
 the fact that $\blockset{\blockparen{b,y}\in U\times\R^k\colon\abs{y}\le\lambda(b)}\subseteq D$;
 the fact that for all $b\in W$, $r\in(0,\lambda(b))$ it holds that
 $\blockset{y\in\R^k\colon r\le\abs y\le\lambda(b)}$ is nonempty and compact}
{that for all $b\in W$, $r\in(0,\lambda(b))$ it holds that
 \begin{equation}\llabel{nri:s2:annulus}
 \max_{y\in\blockset{z\in\R^k\colon r\le\abs{z}\le\lambda(b)}}
 \abs{y}^{-2}\blockparen[\big]{H(b,y)-\varepsilon(b)\abs{p(b,y)}^2}<\infty\dott
\end{equation}}
\argument{\cref{nri:s2:bad}; \cref{nri:s2:annulus}; the fact that $H$ is continuous;
 the fact that for all $b\in U$ it holds that $H(b,0)=0$}
{that for all $b\in W$, $\gamma\in(0,\infty)$ there exists
 $y\in\R^k$ with $0<\abs{y}\le\lambda(b)$ such that
 \begin{equation}\llabel{nri:s2:small-witness}
 \varepsilon(b)\abs{p(b,y)}^2+\gamma^{-2}\abs{y}^2<H(b,y)<\gamma^2\dott
\end{equation}}
In the following for every $b\in W$, $s\in(0,\infty)$ let $Y_{b,s}\subseteq\R^k$ satisfy
\begin{equation}\llabel{nri:s2:selector-set}
 Y_{b,s}=\blockset{y\in\blockset{z\in\R^k\colon\abs{z}\le\lambda(b)}\colon
 (H(b,y)=s^2)\land(\varepsilon(b)\abs{p(b,y)}^2\le s^2)}\ifnocf.
\end{equation}
\cfload[.]
\argument{\cref{nri:s2:selector-set}; the Heine--Borel theorem;
 the fact that $H$ and $p$ are continuous and definable;
 the fact that $\blockset{\blockparen{b,y}\in U\times\R^k\colon\abs{y}\le\lambda(b)}\subseteq D$;
 the fact that $W$, $\lambda$, and $\varepsilon$ are definable}
{that $\blockset{\blockparen{b,s,y}\in W\times(0,\infty)\times\R^k\colon y\in Y_{b,s}}$ is definable
 and that for all $b\in W$, $s\in(0,\infty)$ it holds that $Y_{b,s}$ is compact\dott}
\argument{the extreme value theorem; definable choice;
 the fact that $\blockset{\blockparen{b,s,y}\in W\times(0,\infty)\times\R^k\colon y\in Y_{b,s}}$ is definable;
 the fact that for all $b\in W$, $s\in(0,\infty)$ it holds that
 $Y_{b,s}$ is compact}
{that there exists a definable
 $u\colon\blockset{\blockparen{b,s}\in W\times(0,\infty)\colon Y_{b,s}\ne\emptyset}
 \to\R^k$ such that for all $\blockparen{b,s}\in\operatorname{dom}(u)$ it holds that
 $u(b,s)\in Y_{b,s}$ and $\abs{u(b,s)}=\min_{y\in Y_{b,s}}\abs{y}$\dott}
\argument{\cref{nri:s2:small-witness}; \cref{nri:s2:selector-set};
 the fact that for all $\blockparen{b,s}\in\operatorname{dom}(u)$ it holds that
 $\abs{u(b,s)}=\min_{y\in Y_{b,s}}\abs{y}$}
{that for all $b\in W$, $\gamma\in(0,\infty)$ there exist
 $y\in\R^k$, $s\in(0,\gamma)$ such that
 $s^2=H(b,y)$, $y\in Y_{b,s}$, $\blockparen{b,s}\in\operatorname{dom}(u)$, and
 $\abs{u(b,s)}\le\abs{y}<\gamma s$\dott}
\argument{the cell decomposition theorem; the monotonicity theorem;
 the fact that $u$ is definable;
 the fact that for all $b\in W$, $\gamma\in(0,\infty)$ there exists
 $s\in(0,\gamma)$ such that $\blockparen{b,s}\in\operatorname{dom}(u)$ and
 $s^{-1}\abs{u(b,s)}<\gamma$}
{that for all $b\in W$ there exists $\alpha\in(0,\infty)$ such that
 \begin{equation}\llabel{nri:s2:selector-limit}
  \blockset{b}\times(0,\alpha)\subseteq\operatorname{dom}(u)
  \qquad\text{and}\qquad
  \limsup_{s\to0}s^{-1}\abs{u(b,s)}=0\dott
 \end{equation}}
In the following let $\widetilde u\colon\operatorname{dom}(u)\to\R^k$ and
$g\colon\operatorname{dom}(u)\to\R$ satisfy for all $\blockparen{b,s}\in\operatorname{dom}(u)$
that $\widetilde u(b,s)=s^{-1}u(b,s)$ and $g(b,s)=G(b,u(b,s))$ and let
$h\colon W\to\R^k$ satisfy for all $b\in W$ that $h(b)=0$.
\argument{\cref{nri:s2:selector-limit};
 the fact that $u$ is definable;
 the fact that $\operatorname{dom}(u)\subseteq W\times(0,\infty)$;
 the fact that for all $b\in W$ it holds that $h(b)=0$;
 the fact that for all $\blockparen{b,s}\in\operatorname{dom}(u)$ it holds that
 $\widetilde u(b,s)=s^{-1}u(b,s)$}
{that $\widetilde u$ and $h$ are definable and that for all $b\in W$
 it holds that $\limsup_{s\to0}\abs{\widetilde u(b,s)-h(b)}=0$\dott}
\argument{\cref{nri:s2:diff}; \cref{nri:s2:selector-limit}; the product rule;
 the fact that $W$ is open and definable;
 the fact that $\operatorname{dom}(u)$ is definable;
 the fact that $\operatorname{dom}(u)\subseteq W\times(0,\infty)$;
 the fact that $\widetilde u$ and $h$ are definable;
 the fact that for all $b\in W$ it holds that $h(b)=0$ and
 $\limsup_{s\to0}\abs{\widetilde u(b,s)-h(b)}=0$;
 the fact that for all $\blockparen{b,s}\in\operatorname{dom}(u)$ it holds that
 $\widetilde u(b,s)=s^{-1}u(b,s)$}
{that there exist an open definable $A\subseteq W$ and an open definable
 $O\subseteq\operatorname{dom}(u)$ with $\dim(W\backslash A)<m$
 and $u|_O\in C^1(O,\R^k)$ such that for all $b\in A$ there exists
 $\eta\in(0,\infty)$ with $\blockset{b}\times(0,\eta)\subseteq O$ such that
 \begin{equation}\llabel{nri:s2:scaled-selection}
 \limsup_{s\to0}s\abs{\partial_s(s^{-1}u(b,s))}=0
 \qquad\text{and}\qquad
 \limsup_{s\to0}s^{-1}\norm{D_bu(b,s)}=0\dott
\end{equation}}
\argument{\cref{nri:s2:scaled-selection,nri:s2:selector-limit}; the product rule}
{that for all $b\in A$ it holds that
 \begin{equation}\llabel{nri:s2:small-selection}
 \limsup_{s\to0}\abs{\partial_su(b,s)}=0
 \qquad\text{and}\qquad \limsup_{s\to0}s^{-1}\norm{D_bu(b,s)}=0\dott
\end{equation}}
\argument{\cref{nri:s2:selector-set};
 the fact that for all $\blockparen{b,s}\in\operatorname{dom}(u)$ it holds that $u(b,s)\in Y_{b,s}$}
{that for all $\blockparen{b,s}\in\operatorname{dom}(u)$ it holds that
 \begin{equation}\llabel{nri:s2:selector-bounds}
 H(b,u(b,s))=s^2\qquad\text{and}\qquad
 \abs{p(b,u(b,s))}\le (\varepsilon(b))^{-1/2}s\dott
 \end{equation}}
\argument{\cref{nri:s2:small-selection}; \cref{nri:s2:selector-bounds};
 \cref{nri:s2:scaled-selection};
 the chain rule; the Cauchy--Schwarz inequality;
 the assumption that $G\in C^1(D,\R)$;
 the fact that for all $\blockparen{b,y}\in D$ it holds that $p(b,y)=\nabla_yG(b,y)$;
 the fact that for all $\blockparen{b,s}\in\operatorname{dom}(u)$ it holds that
 $g(b,s)=G(b,u(b,s))$}
{that for all $b\in A$ it holds that
 \begin{equation}\llabel{nri:s2:small-slope}
 0\le\limsup_{s\to0}s^{-1}\abs{\partial_sg(b,s)}
 \le(\varepsilon(b))^{-1/2}\lim_{s\to0}\abs{\partial_su(b,s)}=0\dott
\end{equation}}
In the following let $F\colon O\cup(A\times\blockset{0})\to\R$ satisfy
$F|_O=g|_O$ and $F|_{A\times\blockset{0}}=0$ \cfload.
\argument{\cref{nri:s2:scaled-selection}; the assumption that $G\in C^1(D,\R)$;
 the fact that for all $b\in A$ it holds that $\limsup_{s\to0}s^{-1}\abs{u(b,s)}=0$;
 the assumption that for all $b\in U$ it holds that $G(b,0)=0$;
 the fact that for all $\blockparen{b,s}\in\operatorname{dom}(u)$ it holds that
 $g(b,s)=G(b,u(b,s))$;
 the fact that $F|_O=g|_O$;
 the fact that $F|_{A\times\blockset{0}}=0$}
{that for all $b\in A$ there exists $\delta\in(0,\infty)$ such that
 $\blockset{b}\times(0,\delta)\subseteq O$ and $F(b,\cdot)|_{[0,\delta)}\in C([0,\delta),\R)$\dott}
\argument{\cref{nri:s2:scaled-selection}; the chain rule;
 the assumption that $G\in C^1(D,\R)$;
 the fact that $g|_O=G\circ(\blockparen{b,s}\mapsto(b,u(b,s)))|_O$}
{that $g|_O\in C^1(O,\R)$\dott}
\argument{the assumption that $G$ is definable; the fact that $u$ is definable;
 the fact that for all $\blockparen{b,s}\in\operatorname{dom}(u)$ it holds that
 $g(b,s)=G(b,u(b,s))$}
{that $g$ is definable\dott}
\argument{the mean value theorem; the fact that $F|_O=g|_O$;
 the fact that $g|_O\in C^1(O,\R)$;
 the fact that for all $b\in A$ it holds that $F(b,0)=0$;
 the fact that for all $b\in A$ there exists $\delta\in(0,\infty)$ such that
 $\blockset{b}\times(0,\delta)\subseteq O$ and $F(b,\cdot)|_{[0,\delta)}\in C([0,\delta),\R)$}
{that for all $b\in A$ there exists $\eta\in(0,\infty)$ such that
 for all $s\in(0,\eta)$ there exists $\tau\in(0,s)$ such that
 \begin{equation}\llabel{nri:s2:mean-slope}
 s^{-2}\abs{g(b,s)}=s^{-1}\abs{\partial_\tau g(b,\tau)}
 \le\tau^{-1}\abs{\partial_\tau g(b,\tau)}\dott
\end{equation}}
\argument{\cref{nri:s2:small-slope}; \cref{nri:s2:mean-slope}}
{that for all $b\in A$ it holds that $\limsup_{s\to0}s^{-2}\abs{g(b,s)}=0$\dott}
In the following let $T\subseteq O$ satisfy $T=O\cap(A\times(0,\infty))$,
let $\psi\colon T\to\R$ satisfy for all $\blockparen{b,s}\in T$ that
$\psi(b,s)=s^{-2}g(b,s)$, and let $\zeta\colon A\to\R$ satisfy
for all $b\in A$ that $\zeta(b)=0$ \cfload.
\argument{the product rule; the fact that $g$ is definable;
 the fact that $g|_O\in C^1(O,\R)$;
 the fact that $O$ and $A$ are definable;
 the fact that $T=O\cap(A\times(0,\infty))$;
 the fact that for all $\blockparen{b,s}\in T$ it holds that $\psi(b,s)=s^{-2}g(b,s)$}
{that $\psi$ is definable and that for all $\blockparen{b,s}\in T$ it holds that
 $D_b\psi(b,s)=s^{-2}D_bg(b,s)$\dott}
\argument{\cref{nri:s2:diff}; \cref{nri:s2:scaled-selection};
 the fact that $A$ is open and definable;
 the fact that $T=O\cap(A\times(0,\infty))$;
 the fact that $T$ is open and definable;
 the fact that $\psi$ and $\zeta$ are definable;
 the fact that for all $b\in A$ there exists $\eta\in(0,\infty)$ such that
 $\blockset{b}\times(0,\eta)\subseteq T$;
 the fact that for all $b\in A$ it holds that
 $\limsup_{s\to0}\abs{\psi(b,s)-\zeta(b)}=0$ and $D\zeta(b)=0$;
 the fact that for all $\blockparen{b,s}\in T$ it holds that $D_b\psi(b,s)=s^{-2}D_bg(b,s)$}
{that there exists an open definable $B\subseteq A$ with
 $\dim(A\backslash B)<m$ such that for all $b\in B$ it holds that
 $\limsup_{s\to0}s^{-2}\norm{D_bg(b,s)}=0$\dott}
\argument{\cref{nri:s2:scaled-selection}; the chain rule;
 the fact that $B\subseteq A$;
 the fact that for all $\blockparen{b,s}\in\operatorname{dom}(u)$ it holds that
 $g(b,s)=G(b,u(b,s))$;
 the fact that for all $\blockparen{b,y}\in D$ it holds that $p(b,y)=\nabla_yG(b,y)$;
 the assumption that $G\in C^1(D,\R)$}
{that for all $b\in B$ there exists $\delta\in(0,\infty)$ such that
 for all $s\in(0,\delta)$ it holds that
 \begin{equation}\llabel{nri:s2:base-chain}
 D_bg(b,s)=D_bG(b,u(b,s))+p(b,u(b,s))^{\mathsf T}D_bu(b,s)\dott
\end{equation}}
\argument{\cref{nri:s2:base-chain}; \cref{nri:s2:selector-bounds}; \cref{nri:s2:scaled-selection};
 the triangle inequality; the Cauchy--Schwarz inequality;
 the fact that for all $\blockparen{b,y}\in D$ it holds that $H(b,y)=\norm{D_bG(b,y)}$;
 the fact that for all $b\in B$ it holds that
 $\limsup_{s\to0}s^{-2}\norm{D_bg(b,s)}=0$}
{that for all $b\in B$ it holds that
 \begin{equation}\llabel{nri:s2:impossible}
 1=\lim_{s\to0}s^{-2}H(b,u(b,s))
 \le\lim_{s\to0}\blockparen[\bigg]{s^{-2}\norm{D_bg(b,s)}
      +(\varepsilon(b))^{-1/2}s^{-1}\norm{D_bu(b,s)}}=0\dott
\end{equation}}
\argument{\cref{nri:s2:impossible}; the dimension theorem;
 the fact that $A$, $B$, $E$, and $W$ are definable;
 the fact that $B$, $A$, and $W$ are open;
 the fact that $W=\operatorname{int}(E)$;
 the fact that $\max\blockset{\dim(W\backslash A),\dim(A\backslash B)}<m$}
{that $B=A=W=\emptyset$ and $\dim E<m$\dott}
\argument{\cref{nri:s2:bad}; definable choice; the cell decomposition theorem;
 the fact that $E$ and $\lambda$ are definable;
 the fact that $\dim E<m$;
 the fact that $\blockset{\blockparen{b,y}\in U\times\R^k\colon\abs{y}\le\lambda(b)}\subseteq D$;
 the fact that $H$ and $p$ are definable; the assumption that $\varepsilon$ is definable;
 the fact that for all $\blockparen{b,y}\in D$ it holds that $H(b,y)=\norm{D_bG(b,y)}$
 and $p(b,y)=\nabla_yG(b,y)$;
 the fact that for all $b\in U$ it holds that $H(b,0)=0$}
{that there exist an open definable $V\subseteq U\backslash E$ and definable
 $K,\delta\in C(V,(0,\infty))$ with $\dim(U\backslash V)<m$
 such that for all $b\in V$, $y\in\R^k$ with $\abs{y}<\delta(b)$
 it holds that $\blockparen{b,y}\in D$ and
 $\norm{D_bG(b,y)}\le\varepsilon(b)\abs{\nabla_yG(b,y)}^2+K(b)\abs{y}^2$\dott}
\end{aproof}

\begin{athm}{lemma}{nri:s2:angular}
Let $\mathcal S$ be an o-minimal structure, let $k\in\N$,
$R,A\in(0,\infty)$, let $D=\blockset{y\in\R^k\colon\abs{y}<R}$,
and let $G\in C^1(D,\R)$ be definable%
\cfadd{definition:o-minimal-structure}\cfadd{definition:definable-function}%
\cfadd{def:euclidean} \cfload.
Then there exists $\kappa\in(0,1]$ such that for all $a\in(0,\kappa)$
there exists $\delta\in(0,R)$ such that for all $r\in(0,\delta)$,
$\omega\in\R^k$ with $\abs{\omega}=1$ and $G(r\omega)=-r^2/a$
it holds that
$\abs{r^{-1}(\mathrm{Id}-\omega\omega^{\mathsf T})\nabla G(r\omega)}^2\ge Aa^{-2}$ \cfout.
\end{athm}
\begin{aproof}
Throughout this proof for every $a\in(0,1)$, $r\in(0,R)$ let $Y_{a,r}\subseteq\R^k$ satisfy
\begin{equation}\llabel{nri:s2:violation}
 Y_{a,r}=\blockset[\big]{\omega\in\blockset{z\in\R^k\colon\abs{z}=1}\colon
 (G(r\omega)=-r^2/a)\land
 \blockparen[\big]{\abs{(\mathrm{Id}-\omega\omega^{\mathsf T})\nabla G(r\omega)}
 < r\sqrt A a^{-1}}}\ifnocf.
\end{equation}
\cfload[.]
In the following let $E\subseteq(0,1)\times(0,R)$ satisfy
\begin{equation}\llabel{nri:s2:bad-radii}
 E=\blockset{\blockparen{a,r}\in(0,1)\times(0,R)\colon Y_{a,r}\ne\emptyset},
\end{equation}
let $H\subseteq(0,1)$ satisfy
$H=\blockset{a\in(0,1)\colon 0\in\overline{\blockset{r\in(0,R)\colon(a,r)\in E}}}$,
let $U\subseteq H$ satisfy $U=\operatorname{int}(H)$, and let
$Q\subseteq E$ satisfy $Q=E\cap(U\times(0,R))$ \cfload.
\argument{\cref{nri:s2:violation}; \cref{nri:s2:bad-radii};
 the dimension theorem; the assumption that $G$ is definable;
 the fact that
 $H=\blockset{a\in(0,1)\colon 0\in\overline{\blockset{r\in(0,R)\colon(a,r)\in E}}}$;
 the fact that $U=\operatorname{int}(H)$;
 the fact that $Q=E\cap(U\times(0,R))$}
{that $U$ is open, that $E$, $H$, $U$, and $Q$ are definable, and that
 $\dim(H\backslash U)<1$\cfadd{def:dimension}\dott}
\argument{definable choice; \cref{nri:s2:violation}; \cref{nri:s2:bad-radii};
 the fact that $Q$ is definable; the fact that $Q\subseteq E$;
 the assumption that $G$ is definable}
{that there exists a definable $v\colon Q\to\R^k$ such that for all
 $\blockparen{a,r}\in Q$ it holds that $v(a,r)\in Y_{a,r}$\dott}
\argument{the cell decomposition theorem; the monotonicity theorem;
 the fact that $v$ is definable;
 the fact that for all $a\in U$ it holds that
 $0\in\overline{\blockset{r\in(0,R)\colon(a,r)\in Q}}$;
 the fact that for all $\blockparen{a,r}\in Q$ it holds that $\abs{v(a,r)}=1$}
{that there exists a definable $h\colon U\to\R^k$ such that for all
 $a\in U$ there exists $\eta\in(0,R)$ such that $\blockset{a}\times(0,\eta)\subseteq Q$,
 $\limsup_{r\to0}\abs{v(a,r)-h(a)}=0$, and $\abs{h(a)}=1$\dott}
\argument{\cref{nri:s2:diff}; the dimension theorem; definable choice;
 the cell decomposition theorem; the fact that $v$ and $h$ are definable;
 the fact that $U$ is open and definable;
 the fact that $Q$ is definable; the fact that $Q\subseteq U\times(0,R)$;
 the fact that $\dim(H\backslash U)<1$;
 the fact that for all $a\in U$ there exists $\eta\in(0,R)$ such that
 $\blockset{a}\times(0,\eta)\subseteq Q$ and $\limsup_{r\to0}\abs{v(a,r)-h(a)}=0$}
{that there exist an open definable $V\subseteq U$, an open definable $O\subseteq Q$,
 and a definable $\lambda\in C(V,(0,R))$ with
 $\dim(H\backslash V)<1$\cfadd{def:dimension},
 $h|_V\in C^1(V,\R^k)$, and $v|_O\in C^1(O,\R^k)$ such that
 for all $a\in V$ it holds that $\blockset{a}\times(0,\lambda(a))\subseteq O$ and
 $\limsup_{r\to0}\abs{\partial_a v(a,r)-h'(a)}=0$\dott}
\argument{\cref{nri:s2:violation}; the chain rule;
 the assumption that $G\in C^1(D,\R)$;
 the fact that $O$ is open; the fact that $O\subseteq Q$;
 the fact that $v|_O\in C^1(O,\R^k)$;
 the fact that for all $a\in V$ it holds that $\blockset{a}\times(0,\lambda(a))\subseteq O$;
 the fact that for all $\blockparen{a,r}\in Q$ it holds that $v(a,r)\in Y_{a,r}$}
{that for all $a\in V$, $r\in(0,\lambda(a))$ it holds that
 \begin{equation}\llabel{nri:s2:tangent}
 v(a,r)^{\mathsf T}\partial_a v(a,r)=0
 \qquad\text{and}\qquad
 \nabla G(rv(a,r))^{\mathsf T}\partial_a v(a,r)=ra^{-2}\dott
\end{equation}}
\argument{\cref{nri:s2:tangent}; \cref{nri:s2:violation}; the Cauchy--Schwarz inequality;
 the fact that for all $a\in V$ it holds that $\blockset{a}\times(0,\lambda(a))\subseteq Q$;
 the fact that for all $\blockparen{a,r}\in Q$ it holds that $v(a,r)\in Y_{a,r}$}
{that for all $a\in V$, $r\in(0,\lambda(a))$ it holds that
 \begin{equation}\llabel{nri:s2:angular-cost}
 ra^{-2}\le
 \abs{(\mathrm{Id}-v(a,r)v(a,r)^{\mathsf T})\nabla G(rv(a,r))}
 \abs{\partial_a v(a,r)}
 \le a^{-1}r\sqrt A\abs{\partial_a v(a,r)}\dott
\end{equation}}
\argument{\cref{nri:s2:angular-cost};
 the fact that for all $a\in V$ it holds that
 $\limsup_{r\to0}\abs{\partial_a v(a,r)-h'(a)}=0$}
{that for all $a\in V$ it holds that $1\le a\sqrt A\abs{h'(a)}$\dott}
\argument{the fact that $h$ is definable;
 the fact that for all $a\in V$ it holds that $\abs{h(a)}=1$}
{that for all $\eta\in(0,1)$ with $(0,\eta)\subseteq V$ it holds that
 $h|_{(0,\eta)}$ is bounded and definable\dott}
In the following let $g\colon V\to\R^k$ satisfy for all $a\in V$ that $g(a)=ah(a)$ \cfload.
\argument{\cref{nri:s2:unary};
 the fact that for all $\eta\in(0,1)$ with $(0,\eta)\subseteq V$ it holds that
 $h|_{(0,\eta)}$ is bounded and definable;
 the fact that for all $\eta\in(0,1)$, $a\in(0,\eta)$ with $(0,\eta)\subseteq V$
 it holds that $(g|_{(0,\eta)})(a)=a(h|_{(0,\eta)})(a)$}
{that for all $\eta\in(0,1)$ with $(0,\eta)\subseteq V$ it holds that
 $\limsup_{a\to0}a\abs{h'(a)}=0$\dott}
\argument{the fact that for all $a\in V$ it holds that $1\le a\sqrt A\abs{h'(a)}$;
 the fact that for all $\eta\in(0,1)$ with $(0,\eta)\subseteq V$ it holds that
 $\limsup_{a\to0}a\abs{h'(a)}=0$}
{that there exists no $\eta\in(0,1)$ such that $(0,\eta)\subseteq V$\dott}
\argument{the cell decomposition theorem; the fact that $\dim(H\backslash V)<1$;
 the fact that $H$ and $V$ are definable;
 the fact that there exists no $\eta\in(0,1)$ such that $(0,\eta)\subseteq V$}
{that there exists $\kappa\in(0,1]$ such that $(0,\kappa)\cap H=\emptyset$\dott}
\argument{\cref{nri:s2:bad-radii}; the fact that $(0,\kappa)\cap H=\emptyset$;
 the fact that
 $H=\blockset{a\in(0,1)\colon 0\in\overline{\blockset{r\in(0,R)\colon(a,r)\in E}}}$}
{that for all $a\in(0,\kappa)$ there exists $\delta\in(0,R)$ such that
 for all $r\in(0,\delta)$ it holds that $Y_{a,r}=\emptyset$\dott}
\argument{\cref{nri:s2:violation};
 the fact that for all $a\in(0,\kappa)$ there exists $\delta\in(0,R)$ such that
 for all $r\in(0,\delta)$ it holds that $Y_{a,r}=\emptyset$}
{that for all $a\in(0,\kappa)$ there exists $\delta\in(0,R)$ such that
 for all $r\in(0,\delta)$, $\omega\in\R^k$ with $\abs{\omega}=1$ and
 $G(r\omega)=-r^2/a$ it holds that
 $\abs{r^{-1}(\mathrm{Id}-\omega\omega^{\mathsf T})\nabla G(r\omega)}^2
 \ge Aa^{-2}$\dott}
\end{aproof}

\begin{athm}{lemma}{nri:s2:criterion}
Let $k\in\N$, $c,L\in(0,\infty)$, let $I\subseteq\R$ be compact
and convex with nonempty interior, let $u\in C^1(I,\R^k)$,
$w\in C^1(I,\R)$, let $Z=\blockset{t\in I\colon u(t)=0}$,
assume for all $t\in I$ that $w'(t)\le L\abs{u(t)}^2-c\abs{u'(t)}^2$,
assume for all $t\in Z$ that $w(t)=0$, and assume for all
$t\in I\backslash Z$ with $w(t)=0$ that $w'(t)<0$\cfadd{def:euclidean} \cfload.
Then $Z$ is convex \cfout.
\end{athm}
\begin{aproof}
\argument{the assumption that $u\in C^1(I,\R^k)$;
 the assumption that $I$ is compact;
 the fact that $Z=\blockset{t\in I\colon u(t)=0}$}
{that $Z$ is compact and that for all $t\in I$ it holds that
 $(t\in Z)\Leftrightarrow(u(t)=0)$\dott}
\argument{the fundamental theorem of calculus; the Cauchy--Schwarz inequality;
 the assumption that $u\in C^1(I,\R^k)$; the assumption that $I$ is convex;
 the fact that for all $t\in Z$ it holds that $u(t)=0$}
{that for all $\alpha,\beta\in I$ with $\alpha<\beta$ and
 $\blockset{\alpha,\beta}\cap Z\ne\emptyset$ it holds that
 \begin{equation}\llabel{nri:s2:cs}
 \max_{t\in[\alpha,\beta]}\abs{u(t)}^2\le
 (\beta-\alpha)\int_\alpha^\beta\abs{u'(s)}^2\dd s\dott
\end{equation}}
\argument{\cref{nri:s2:cs};
 the assumption that for all $t\in I$ it holds that $w'(t)\le L\abs{u(t)}^2-c\abs{u'(t)}^2$;
 the fundamental theorem of calculus;
 the assumption that $c,L\in(0,\infty)$;
 the assumption that $w\in C^1(I,\R)$;
 the fact that for all $t\in I$ it holds that $(t\in Z)\Leftrightarrow(u(t)=0)$}
{that for all $\alpha,\beta\in I$ with $0<\beta-\alpha<(c/L)^{1/2}$,
 $\blockset{\alpha,\beta}\cap Z\ne\emptyset$, and
 $\blockset{\alpha,\beta}\backslash Z\ne\emptyset$ it holds that
 \begin{equation}\llabel{nri:s2:endpoint-sign}
 w(\beta)-w(\alpha)
 \le \blockparen[\big]{L(\beta-\alpha)^2-c}\int_\alpha^\beta\abs{u'(s)}^2\dd s<0\dott
\end{equation}}
\argument{\cref{nri:s2:endpoint-sign};
 the assumption that for all $t\in Z$ it holds that $w(t)=0$}
{that for all $a,b\in Z$, $h\in(0,\infty)$ with $a<b$,
 $(a,b)\cap Z=\emptyset$, and $h<\min\blockset{(b-a)/2,(c/L)^{1/2}}$
 it holds that $w(a+h)<0<w(b-h)$\dott}
\argument{the intermediate value theorem; the extreme value theorem;
 the assumption that $I$ is convex;
 the assumption that $w\in C^1(I,\R)$;
 the fact that for all $a,b\in Z$ with $a<b$ and $(a,b)\cap Z=\emptyset$
 there exists $h\in(0,(b-a)/2)$ such that $w(a+h)<0<w(b-h)$}
{that for all $a,b\in Z$ with $a<b$ and $(a,b)\cap Z=\emptyset$
 there exist $\alpha,\tau,\beta\in(a,b)$ with $\alpha<\tau<\beta$,
 $w(\alpha)<0<w(\beta)$, and $\tau=\min\blockset{s\in[\alpha,\beta]\colon w(s)=0}$
 such that for all $t\in[\alpha,\tau)$ it holds that $w(t)<0$\dott}
\argument{the assumption that $w\in C^1(I,\R)$;
 the assumption that $I$ is convex;
 the assumption that for all $t\in I\backslash Z$ with $w(t)=0$
 it holds that $w'(t)<0$}
{that for all $\alpha,\tau\in I\backslash Z$ with $\alpha<\tau$ and
 $w(\tau)=0$ and with the property that for all $t\in[\alpha,\tau)$
 it holds that $w(t)<0$ we have that
 \begin{equation}\llabel{nri:s2:upward}
 0\le\lim_{t\nearrow\tau}\frac{w(\tau)-w(t)}{\tau-t}=w'(\tau)<0\dott
\end{equation}}
\argument{\cref{nri:s2:upward};
 the fact that for all $a,b\in Z$ with $a<b$ and $(a,b)\cap Z=\emptyset$
 there exist $\alpha,\tau\in I\backslash Z$ with $a<\alpha<\tau<b$ and $w(\tau)=0$
 such that for all $t\in[\alpha,\tau)$ it holds that $w(t)<0$}
{that for all $a,b\in Z$ with $a<b$ it holds that $(a,b)\cap Z\ne\emptyset$\dott}
\argument{the extreme value theorem; the fact that $Z$ is compact}
{that for all $a,b\in Z$, $t\in I\backslash Z$ with $a<t<b$
 there exist $\alpha,\beta\in Z$ such that
 $\alpha=\max(Z\cap[a,t])<t<\min(Z\cap[t,b])=\beta$
 and $(\alpha,\beta)\cap Z=\emptyset$\dott}
\argument{the fact that for all $\alpha,\beta\in Z$ with $\alpha<\beta$
 it holds that $(\alpha,\beta)\cap Z\ne\emptyset$;
 the fact that for all $a,b\in Z$, $t\in I\backslash Z$ with $a<t<b$
 there exist $\alpha,\beta\in Z$ such that $\alpha<t<\beta$ and
 $(\alpha,\beta)\cap Z=\emptyset$}
{that $Z$ is convex\dott}
\end{aproof}

\begin{athm}{lemma}{nri:s2:barrier}
Let $\mathcal S$ be an o-minimal structure, let $m\in\N\cup\blockset{0}$,
$k\in\N$, let $U\subseteq\R^m$ be open and definable,
let $D\subseteq U\times\R^k$ be open
and definable with $U\times\blockset{0}\subseteq D$, let
$G\in C^1(D,\R)$, $V,K\in C(U,[1,\infty))$ be definable,
and assume for all $b\in U$ that $G(b,0)=0$%
\cfadd{definition:o-minimal-structure}\cfadd{definition:definable-function}%
\cfadd{def:point}\cfadd{def:dimension}\cfadd{def:euclidean} \cfload.
Then there exist an open definable $W\subseteq U$ and a definable
$\rho\in C(W,(0,\infty))$ with $\dim(U\backslash W)<m$
such that for all $\ell\in\R$, $u\in(\ell,\infty)$, $\blockparen{B,n}\in C^1([\ell,u],D)$ with $B([\ell,u])\subseteq W$
and with the property that for all $t\in[\ell,u]$ it holds that
\begin{equation}\llabel{nri:s2:motion}
 \abs{n(t)}<\rho(B(t)),\qquad \abs{B'(t)}\le V(B(t)),
 \qquad\text{and}\qquad
 \abs{n'(t)+\nabla_yG(B(t),n(t))}\le K(B(t))\abs{n(t)}
\end{equation}
we have that $\blockset{t\in[\ell,u]\colon n(t)=0}$ is convex \cfout.
\end{athm}
\begin{aproof}
Throughout this proof let $p\colon D\to\R^k$ satisfy for all $\blockparen{b,y}\in D$
that $p(b,y)=\nabla_yG(b,y)$ and let $\varepsilon\colon U\to(0,\infty)$ satisfy for all $b\in U$
that $\varepsilon(b)=(4V(b))^{-1}$ \cfload.
\argument{the assumption that $V$ is definable;
 the assumption that $V\in C(U,[1,\infty))$;
 the fact that for all $b\in U$ it holds that $\varepsilon(b)=(4V(b))^{-1}$}
{that $\varepsilon$ is definable, that $\varepsilon\in C(U,(0,\infty))$, and that for all
 $b\in U$ it holds that $V(b)\varepsilon(b)=1/4$\dott}
\argument{\cref{nri:s2:quadratic};
 the assumption that $U$ and $D$ are open and definable;
 the assumption that $U\times\blockset{0}\subseteq D$;
 the assumption that $G\in C^1(D,\R)$;
 the assumption that $G$ is definable;
 the assumption that for all $b\in U$ it holds that $G(b,0)=0$;
 the assumption that $V$ is definable;
 the assumption that $V\in C(U,[1,\infty))$;
 the fact that $\varepsilon$ is definable;
 the fact that $\varepsilon\in C(U,(0,\infty))$;
 the fact that for all $\blockparen{b,y}\in D$ it holds that $p(b,y)=\nabla_yG(b,y)$;
 the fact that for all $b\in U$ it holds that $V(b)\varepsilon(b)=1/4$}
{that there exist an open definable $A\subseteq U$ and definable
 $H,R\in C(A,(0,\infty))$ with $\dim(U\backslash A)<m$
 such that for all $b\in A$, $y\in\R^k$ with $\abs{y}<R(b)$
 it holds that $\blockparen{b,y}\in D$ and
 \begin{equation}\llabel{nri:s2:energy-base}
 V(b)\norm{D_bG(b,y)}\le\tfrac14\abs{p(b,y)}^2+H(b)\abs{y}^2\dott
\end{equation}}
In the following let $L\colon A\to(0,\infty)$ satisfy for all $b\in A$
that $L(b)=H(b)+2(K(b))^2+V(b)+4+2K(b)$ and for every $b\in A$
let $Y_b\subseteq\R^k$ satisfy $Y_b=\blockset{y\in\R^k\colon\abs{y}<R(b)}$
and let $f_b\colon Y_b\to\R$ satisfy for all $y\in Y_b$ that $f_b(y)=G(b,y)$ \cfload.
\argument{the assumption that $K$ and $V$ are definable;
 the assumption that $V,K\in C(U,[1,\infty))$;
 the fact that $H$ is definable;
 the fact that $H\in C(A,(0,\infty))$;
 the fact that for all $b\in A$ it holds that
 $L(b)=H(b)+2(K(b))^2+V(b)+4+2K(b)$}
{that $L$ is definable and that $L\in C(A,(0,\infty))$\dott}
\argument{the assumption that $G$ is definable;
 the assumption that $G\in C^1(D,\R)$;
 the fact that for all $b\in A$ it holds that $Y_b=\blockset{y\in\R^k\colon\abs{y}<R(b)}$;
 the fact that for all $b\in A$, $y\in Y_b$ it holds that $\blockparen{b,y}\in D$ and $f_b(y)=G(b,y)$}
{that for all $b\in A$ it holds that $f_b$ is continuously differentiable and definable\dott}
\argument{\cref{nri:s2:angular}; the assumption that $G$ is definable;
 the fact that $R$ and $L$ are definable;
 the fact that $R\in C(A,(0,\infty))$;
 the fact that for all $b\in A$ it holds that $Y_b=\blockset{y\in\R^k\colon\abs{y}<R(b)}$;
 the fact that for all $b\in A$ it holds that $f_b$ is continuously differentiable and definable;
 the fact that for all $b\in A$ it holds that $16L(b)>0$;
 the chain rule;
 the fact that for all $b\in A$, $y\in Y_b$ it holds that $f_b(y)=G(b,y)$ and
 $p(b,y)=\nabla_yG(b,y)$;
 the fact that for all $\omega\in\R^k$
 with $\abs{\omega}=1$ it holds that
 $\norm{\mathrm{Id}-\omega\omega^{\mathsf T}}\le1$;
 definable choice; the cell decomposition theorem}
{that there exist an open definable $E\subseteq A$ and a definable
 $\kappa\in C(E,(0,1])$ with $\dim(A\backslash E)<m$
 such that for all $b\in E$, $a\in(0,\kappa(b))$ there exists
 $\eta\in(0,R(b))$ such that for all $y\in\R^k$ with
 $0<\abs{y}<\eta$ and $G(b,y)=-\abs{y}^2/a$ it holds that
 \begin{equation}\llabel{nri:s2:level-p}
 \abs{p(b,y)}^2\ge16L(b)a^{-2}\abs{y}^2\dott
\end{equation}}
In the following let $\alpha\colon E\to[0,\infty)$ satisfy for all $b\in E$ that
\begin{equation}\llabel{nri:s2:minorant}
 \alpha(b)=\tfrac12\inf_{z\in E}(\kappa(z)+\abs{b-z})\ifnocf.
\end{equation}
\cfload[.]
\argument{the triangle inequality; \cref{nri:s2:minorant};
 the fact that for all $b\in E$ there exists $\gamma\in(0,\infty)$
 such that for all $z\in E$ with $\abs{b-z}<\gamma$ it holds that
 $\kappa(z)\ge \kappa(b)/2$}
{that for all $b,c\in E$ it holds that
 $0<\alpha(b)\le \kappa(b)/2$ and
 $\abs{\alpha(b)-\alpha(c)}\le\abs{b-c}/2$\dott}
\argument{\cref{nri:s2:level-p}; \cref{nri:s2:minorant}; definable choice;
 the $C^1$ cell decomposition theorem; the chain rule; the dimension theorem;
 the fact that $\max\blockset{\dim(U\backslash A),\dim(A\backslash E)}<m$;
 the fact that $\kappa$ is definable;
 the fact that $E$ is open and definable;
 the fact that for all $b,c\in E$ it holds that
 $0<\alpha(b)\le\kappa(b)/2$ and
 $\abs{\alpha(b)-\alpha(c)}\le\abs{b-c}/2$}
{that there exist an open definable $W\subseteq E$, a definable
 $\rho\in C(W,(0,\infty))$, and a definable $q\in C^1(W,[1,\infty))$
 with $\dim(U\backslash W)<m$ such that for all $b\in W$ it holds that
 $q(b)=(\alpha(b))^{-1}$, $\norm{Dq(b)}\le(q(b))^2$, $\rho(b)<R(b)$, and
 \begin{equation}\llabel{nri:s2:cross}
 \forall\,y\in\blockset{z\in\R^k\colon 0<\abs{z}<\rho(b)}\colon
 (G(b,y)+q(b)\abs{y}^2=0)
 \implies (\abs{p(b,y)}^2\ge16L(b)(q(b))^2\abs{y}^2)\dott
\end{equation}}
In the following let $\ell\in\R$, $u\in(\ell,\infty)$, let $I=[\ell,u]$,
let $\blockparen{B,n}\in C^1(I,D)$ satisfy for all $t\in I$ that
$B(t)\in W$, $\abs{n(t)}<\rho(B(t))$, $\abs{B'(t)}\le V(B(t))$,
and $\abs{n'(t)+p(B(t),n(t))}\le K(B(t))\abs{n(t)}$,
and let $w\colon I\to\R$ satisfy for all $t\in I$ that
\begin{equation}\llabel{nri:s2:w}
 w(t)=G(B(t),n(t))+q(B(t))\abs{n(t)}^2\ifnocf.
\end{equation}
\cfload[.]
In the following let $\blockparen{r,Q}\colon I\to[0,\infty)\times[1,\infty)$
satisfy for all $t\in I$ that $r(t)=\abs{n(t)}$ and $Q(t)=q(B(t))$
and let $\blockparen{z,v}\colon I\to(\R^k)^2$ satisfy for all $t\in I$ that
$z(t)=p(B(t),n(t))$ and $v(t)=n'(t)$ \cfload.
\argument{\cref{nri:s2:w}; the chain rule; the product rule;
 the assumption that $G\in C^1(D,\R)$;
 the fact that $\blockparen{B,n}\in C^1(I,D)$;
 the fact that $q\in C^1(W,[1,\infty))$;
 the fact that $B(I)\subseteq W$;
 the fact that for all $\blockparen{b,y}\in D$ it holds that $p(b,y)=\nabla_yG(b,y)$;
 the fact that for all $t\in I$ it holds that $r(t)=\abs{n(t)}$,
 $Q(t)=q(B(t))$, $z(t)=p(B(t),n(t))$, and $v(t)=n'(t)$}
{that $w\in C^1(I,\R)$ and that for all $t\in I$ it holds that
 \begin{equation}\llabel{nri:s2:wprime}
 w'(t)=D_bG(B(t),n(t))B'(t)+z(t)^{\mathsf T}v(t)
 +Dq(B(t))B'(t)(r(t))^2+2Q(t)n(t)^{\mathsf T}v(t)\dott
 \end{equation}}
\argument{\cref{nri:s2:wprime}; \cref{nri:s2:energy-base};
 the Cauchy--Schwarz inequality; the triangle inequality;
 the fact that for all $b\in W$ it holds that $\norm{Dq(b)}\le(q(b))^2$ and $\rho(b)<R(b)$;
 the fact that for all $t\in I$ it holds that $Q(t)=q(B(t))$ and
 $z(t)=p(B(t),n(t))$;
 the fact that for all $t\in I$ it holds that $B(t)\in W$, $r(t)<\rho(B(t))$,
 $\abs{B'(t)}\le V(B(t))$, and $\abs{v(t)+z(t)}\le K(B(t))r(t)$}
{that for all $t\in I$ it holds that
 \begin{equation}\llabel{nri:s2:wprime-bound}
 \begin{aligned}
 w'(t)&\le-\tfrac34\abs{z(t)}^2+
       (H(B(t))+V(B(t))(Q(t))^2)(r(t))^2\\
 &\qquad+K(B(t))r(t)\abs{z(t)}
       +2Q(t)r(t)(\abs{z(t)}+K(B(t))r(t))\dott
 \end{aligned}
 \end{equation}}
\argument{Young's inequality; the triangle inequality;
 the fact that for all $t\in I$ it holds that $\abs{v(t)+z(t)}\le K(B(t))r(t)$}
{that for all $t\in I$ it holds that
 $K(B(t))r(t)\abs{z(t)}\le\tfrac14\abs{z(t)}^2+(K(B(t))r(t))^2$
 and that for all $s\in I$ it holds that
 \begin{equation}\llabel{nri:s2:young-mixed}
 2Q(s)r(s)\abs{z(s)}\le\tfrac14\abs{z(s)}^2+4(Q(s)r(s))^2
 \qquad\text{and}\qquad
 \abs{v(s)}^2\le2\abs{z(s)}^2+2(K(B(s))r(s))^2\dott
 \end{equation}}
\argument{\cref{nri:s2:wprime-bound,nri:s2:young-mixed};
 the fact that for all $t\in I$ it holds that
 $K(B(t))r(t)\abs{z(t)}\le\tfrac14\abs{z(t)}^2+(K(B(t))r(t))^2$;
 the fact that for all $t\in I$ it holds that $Q(t)\ge1$ and $B(t)\in W\subseteq A$;
 the fact that for all $b\in A$ it holds that $L(b)=H(b)+2(K(b))^2+V(b)+4+2K(b)$}
{that for all $t\in I$ it holds that
 \begin{equation}\llabel{nri:s2:decrease}
 w'(t)\le-\tfrac18\abs{z(t)}^2-\tfrac1{16}\abs{v(t)}^2
       +L(B(t))(Q(t)r(t))^2\dott
 \end{equation}}
\argument{\cref{nri:s2:w}; \cref{nri:s2:cross}; \cref{nri:s2:decrease};
 the fact that for all $s\in I$ it holds that
 $B(s)\in W$ and $\abs{n(s)}<\rho(B(s))$;
 the fact that for all $s\in I$ it holds that
 $r(s)=\abs{n(s)}$, $Q(s)=q(B(s))$, and $z(s)=p(B(s),n(s))$}
{that for all $s\in I$ with $n(s)\ne0$ and $w(s)=0$ it holds that
 $w'(s)\le-L(B(s))(q(B(s)))^2\abs{n(s)}^2<0$\dott}
\argument{the extreme value theorem; the fact that $I$ is compact;
 the fact that $B(I)\subseteq W\subseteq A$;
 the fact that $L\in C(A,(0,\infty))$;
 the fact that $q\in C^1(W,[1,\infty))$;
 the fact that $B$ is continuous}
{that there exists $M\in(0,\infty)$ such that
 $M=\max_{s\in I}L(B(s))(q(B(s)))^2$\dott}
\argument{\cref{nri:s2:decrease};
 the fact that for all $s\in I$ it holds that $L(B(s))(q(B(s)))^2\le M$;
 the fact that for all $s\in I$ it holds that
 $r(s)=\abs{n(s)}$, $Q(s)=q(B(s))$, and $v(s)=n'(s)$}
{that for all $s\in I$ it holds that
 $w'(s)\le M\abs{n(s)}^2-\tfrac1{16}\abs{n'(s)}^2$\dott}
\argument{\cref{nri:s2:w}; the assumption that for all $b\in U$ it holds that $G(b,0)=0$;
 the fact that $B(I)\subseteq W\subseteq U$}
{that for all $s\in I$ with $n(s)=0$ it holds that $w(s)=0$\dott}
\argument{\cref{nri:s2:criterion};
 the fact that $I=[\ell,u]$;
 the fact that $u>\ell$;
 the fact that for all $\blockparen{b,y}\in D$ it holds that $p(b,y)=\nabla_yG(b,y)$;
 the fact that $M\in(0,\infty)$;
 the fact that $n\in C^1(I,\R^k)$;
 the fact that $w\in C^1(I,\R)$;
 the fact that for all $s\in I$ it holds that
 $w'(s)\le M\abs{n(s)}^2-\tfrac1{16}\abs{n'(s)}^2$;
 the fact that for all $s\in I$ with $n(s)=0$ it holds that $w(s)=0$;
 the fact that for all $s\in I$ with $w(s)=0$ and $n(s)\ne0$ it holds that $w'(s)<0$}
{that for all $\ell\in\R$, $u\in(\ell,\infty)$, $\blockparen{B,n}\in C^1([\ell,u],D)$
 with $B([\ell,u])\subseteq W$ and with the property that for all $t\in[\ell,u]$ it holds that
 $\abs{n(t)}<\rho(B(t))$, $\abs{B'(t)}\le V(B(t))$, and
 $\abs{n'(t)+\nabla_yG(B(t),n(t))}\le K(B(t))\abs{n(t)}$
 we have that $\blockset{t\in[\ell,u]\colon n(t)=0}$ is convex\dott}
\end{aproof}

\begin{athm}{lemma}{nri:s2:noreturn}
Assume \cref{set:normal} \cfload.
Then there exist an open definable $W\subseteq U$ and a definable
$\sigma\in C(W,(0,\infty))$ with $B^{-1}(W)\in\mathcal D$
such that for every compact interval $I\subseteq B^{-1}(W)$
with the property that for all $t\in I$ it holds that
$\abs{n(t)}<\sigma(B(t))$ we have that
$\blockset{t\in I\colon n(t)=0}$ is convex\cfadd{definition:definable-function} \cfout.
\end{athm}
\begin{aproof}
Throughout this proof let
$O\subseteq U$ satisfy $O=\blockset{b\in U\colon P(b)\in\Omega\backslash\blockset{0}}$
and let $D\subseteq O\times\R^k$ satisfy
\begin{equation}\llabel{nri:s2:disk-domain}
 D=\blockset{\blockparen{b,y}\in T\colon (b\in O)\land(\Phi(b,y)\in\Omega)}\ifnocf.
\end{equation}
\cfload[.]
\argument{the assumption that $h$ and $N$ are definable\cfadd{definition:definable-function};
 the assumption that $h\in C^2(U,\R^k)$;
 the assumption that $T$ is definable;
 the assumption that for all $b\in U$ it holds that $P(b)=\blockparen{b,h(b)}$;
 the assumption that for all $\blockparen{b,y}\in T$ it holds that $\Phi(b,y)=P(b)+N(b)y$}
{that $P\in C^2(U,\mathbb B)$ and that $P$ and $\Phi$ are definable\dott}
\argument{\cref{nri:s2:disk-domain}; the assumption that $\Omega$ is open and definable;
 the assumption that $U$ is open and definable;
 the assumption that $\Phi\in C^1(T,V)$;
 the assumption that $T$ is open and definable;
 the assumption that $U\times\blockset{0}\subseteq T$;
 the fact that $O=\blockset{b\in U\colon P(b)\in\Omega\backslash\blockset{0}}$;
 the fact that $P$ is continuous and definable;
 the fact that $\Phi$ is definable;
 the fact that for all $b\in U$ it holds that $\Phi(b,0)=P(b)$}
{that $O$ and $D$ are open and definable and that $O\times\blockset{0}\subseteq D$\dott}
\argument{the chain rule; the assumption that $\Phi\in C^1(T,V)$;
 the assumption that $\Phi^{-1}\in C^1(V,T)$;
 the fact that $D\subseteq T$;
 the fact that $\Phi^{-1}\circ\Phi=\mathrm{Id}_T$}
{that for all $\blockparen{b,y}\in D$ it holds that $\det D\Phi(b,y)\ne0$\dott}
In the following let $\lambda\colon O\to[0,\infty)$ satisfy for all $b\in O$ that
\begin{equation}\llabel{nri:s2:radius}
 \lambda(b)=\tfrac12\inf\blockparen[\Big]{
 \blockset[\big]{1,\blockparen{1+\norm{N(b)}}^{-1}\abs{P(b)}}
 \cup\blockset{\abs{\blockparen{b,0}-z}\colon z\in\R^d\backslash D}}\ifnocf.
\end{equation}
\cfload[.]
\argument{\cref{nri:s2:radius}; \cref{nri:s2:disk-domain}; the triangle inequality;
 the fact that $D$ is open and definable; the fact that $O\times\blockset{0}\subseteq D$;
 the fact that $P$ and $N$ are continuous and definable;
 the fact that for all $b\in O$ it holds that $P(b)\ne0$;
 the assumption that for all $\blockparen{b,y}\in T$ it holds that $\Phi(b,y)=P(b)+N(b)y$}
{that $\lambda\in C(O,(0,\infty))$, that $\lambda$ is definable, and that for all $b\in O$,
 $y\in\R^k$ with $\abs{y}\le\lambda(b)$ it holds that
 $\blockparen{b,y}\in D$ and $\abs{\Phi(b,y)-P(b)}\le\abs{P(b)}/2$\dott}
In the following let $G\colon D\to\R$ satisfy for all $\blockparen{b,y}\in D$ that
$G(b,y)=F_{\rm phys}(\Phi(b,y))-F_{\rm phys}(P(b))$, let
$R\colon D\to\R^{k\times d}$ satisfy for all $\blockparen{b,y}\in D$ that
$R(b,y)=N(b)^{\mathsf T}\mathsf M(\Phi(b,y))D\Phi(b,y)$, and let
$\mathcal X=\blockparen{\xi,\nu}\colon D\to\R^m\times\R^k$ satisfy for all $\blockparen{b,y}\in D$ that
\begin{equation}\llabel{nri:s2:field}
 \mathcal X(b,y)=(D\Phi(b,y))^{-1}X(\Phi(b,y))\ifnocf.
\end{equation}
\cfload[.]
\argument{the chain rule; \cref{nri:s2:disk-domain};
 the assumption that $F_{\rm phys}\in C^1(\Omega,\R)$;
 the assumption that $F_{\rm phys}$ is definable;
 the assumption that $\Phi\in C^1(T,V)$;
 the fact that $P\in C^2(U,\mathbb B)$;
 the fact that $P$ and $\Phi$ are definable;
 the fact that for all $b\in O$ it holds that $P(b)\in\Omega$;
 the fact that for all $b\in U$ it holds that $\Phi(b,0)=P(b)$;
 the fact that for all $\blockparen{b,y}\in D$ it holds that
 $G(b,y)=F_{\rm phys}(\Phi(b,y))-F_{\rm phys}(P(b))$}
{that $G\in C^1(D,\R)$, that $G$ is definable, and that for all $b\in O$
 it holds that $G(b,0)=0$\dott}
\argument{the product rule;
 the assumption that $N\in C^1(U,\R^{d\times k})$;
 the fact that $P\in C^2(U,\mathbb B)$;
 the assumption that for all $\blockparen{b,y}\in T$ it holds that $\Phi(b,y)=P(b)+N(b)y$}
{that for all $\blockparen{b,y}\in D$, $v\in\R^m$, $w\in\R^k$ it holds that
 \begin{equation}\llabel{nri:s2:chart-variation}
 D\Phi(b,y)[v,w]=DP(b)v+DN(b)[v]y+N(b)w\dott
 \end{equation}}
\argument{\cref{nri:s2:field}; \cref{nri:s2:chart-variation}; the chain rule;
 the assumption that for all $z\in\Omega$ it holds that
 $X(z)=-(\mathsf M(z))^{-1}\nabla F_{\rm phys}(z)$;
 the assumption that $F_{\rm phys}\in C^1(\Omega,\R)$;
 the assumption that for all $b\in U$ it holds that $M_b=\mathsf M(P(b))$;
 the fact that for all $b\in O$ it holds that $\blockparen{b,0}\in D$ and $\Phi(b,0)=P(b)$;
 the fact that for all $\blockparen{b,y}\in D$ it holds that
 $\Phi(b,y)\in\Omega$ and $R(b,y)=N(b)^{\mathsf T}\mathsf M(\Phi(b,y))D\Phi(b,y)$;
 the fact that for all $\blockparen{b,y}\in D$ it holds that
 $G(b,y)=F_{\rm phys}(\Phi(b,y))-F_{\rm phys}(P(b))$;
 \cref{eq:normal-frame}}
{that for all $\blockparen{b,y}\in D$ it holds that
 \begin{equation}\llabel{nri:s2:row}
 R(b,0)=\blockparen{0,\mathrm{Id}_k}
 \qquad\text{and}\qquad R(b,y)\mathcal X(b,y)=-\nabla_yG(b,y)\dott
\end{equation}}
\argument{\cref{nri:s2:field};
 the assumption that $\Phi\in C^1(T,V)$;
 the assumption that $F_{\rm phys}\in C^1(\Omega,\R)$;
 the assumption that $F_{\rm phys}$ is definable;
 the assumption that $\mathsf M\in C(\mathbb B,\R^{d\times d})$;
 the assumption that $\mathsf M$ is definable;
 the assumption that for all $z\in\mathbb B$ it holds that $\mathsf M(z)$ is positive definite;
 the assumption that for all $z\in\Omega$ it holds that
 $X(z)=-(\mathsf M(z))^{-1}\nabla F_{\rm phys}(z)$;
 the fact that $\Phi$ is definable;
 the fact that for all $\blockparen{b,y}\in D$ it holds that $\det D\Phi(b,y)\ne0$}
{that $\mathcal X$ is continuous and definable\dott}
\argument{the extreme value theorem; Berge's maximum theorem;
 the fact that $\mathcal X$ and $\lambda$ are continuous and definable;
 the assumption that $\Phi\in C^1(T,V)$;
 the fact that $\Phi$ is definable;
 the fact that $\blockset{v\in\R^k\colon\abs{v}\le1}$ is nonempty and compact;
 the fact that for all $b\in O$, $v\in\R^k$ with $\abs{v}\le1$ it holds that
 $\blockparen{b,\lambda(b)v}\in D$}
{that there exists a definable $\mathcal V\in C(O,[1,\infty))$ such that
 for all $b\in O$ it holds that
 \begin{equation}\llabel{nri:s2:fiber-bound}
 \mathcal V(b)=1+\max_{v\in\blockset{z\in\R^k\colon\abs{z}\le1}}
 \blockparen[\big]{\abs{\mathcal X(b,\lambda(b)v)}+\norm{D\Phi(b,\lambda(b)v)}}\dott
 \end{equation}}
In the following let $K\colon O\to[1,\infty)$ satisfy for all $b\in O$ that
\begin{equation}\llabel{nri:s2:fiber-error}
 K(b)=1+\mathcal V(b)\norm{N(b)}
 \blockparen[\big]{L\abs{P(b)}^{\beta-1}\norm{N(b)}\mathcal V(b)
       +\norm{\mathsf M(P(b))}\norm{DN(b)}}\ifnocf.
\end{equation}
\cfload[.]
\argument{\cref{nri:s2:fiber-error};
 the fact that $\mathcal V$, $N$, $DN$, $P$, and $\mathsf M$ are continuous and definable;
 the fact that for all $b\in O$ it holds that $P(b)\ne0$;
 the assumption that $\beta\in\mathbb Q\cap(0,1]$}
{that $K\in C(O,[1,\infty))$ and that $K$ is definable\dott}
\argument{\cref{nri:s2:radius}; \cref{nri:s2:disk-domain};
 the fact that for all $b\in O$ it holds that $0<\abs{P(b)}<\epsilon$;
 the fact that for all $b\in O$, $y\in\R^k$ with $\abs{y}\le\lambda(b)$
 it holds that $\blockparen{b,y}\in D$ and $\abs{\Phi(b,y)-P(b)}\le\abs{P(b)}/2$;
 the assumption that for all $\blockparen{b,y}\in T$ it holds that $\Phi(b,y)=P(b)+N(b)y$;
 the assumption that $\mathsf M$ has the annular bound at $0$
 with parameters $\blockparen{L,\epsilon,\beta}$\cfadd{def:annular}}
{that for all $b\in O$, $y\in\R^k$ with $\abs{y}\le\lambda(b)$ it holds that
 \begin{equation}\llabel{nri:s2:fiber-metric}
 \norm{\mathsf M(\Phi(b,y))-\mathsf M(P(b))}
 \le L\abs{P(b)}^{\beta-1}\norm{N(b)}\abs{y}\dott
\end{equation}}
\argument{\cref{nri:s2:chart-variation};
 the fact that for all $b\in O$, $v\in\R^m$, $y\in\R^k$ it holds that
 $\abs{DN(b)[v]y}\le\norm{DN(b)}\abs{v}\abs{y}$}
{that for all $\blockparen{b,y}\in D$ it holds that
 $\norm{D\Phi(b,y)-D\Phi(b,0)}\le\norm{DN(b)}\abs{y}$\dott}
\argument{\cref{nri:s2:fiber-metric}; \cref{nri:s2:fiber-bound}; \cref{nri:s2:fiber-error};
 the fact that for all $b\in O$ it holds that $\Phi(b,0)=P(b)$;
 the fact that for all $\blockparen{b,y}\in D$ it holds that
 $R(b,y)=N(b)^{\mathsf T}\mathsf M(\Phi(b,y))D\Phi(b,y)$;
 the fact that for all $\blockparen{b,y}\in D$ it holds that
 $\norm{D\Phi(b,y)-D\Phi(b,0)}\le\norm{DN(b)}\abs{y}$}
{that for all $b\in O$, $y\in\R^k$ with $\abs{y}\le\lambda(b)$ it holds that
 \begin{equation}\llabel{nri:s2:row-error}
 \begin{aligned}
 \norm{R(b,y)-R(b,0)}
 &\le\norm{N(b)}\mathcal V(b)\norm{\mathsf M(\Phi(b,y))-\mathsf M(P(b))}\\
 &\qquad+\norm{N(b)}\norm{\mathsf M(P(b))}\norm{DN(b)}\abs{y}\\
 &\le(\mathcal V(b))^{-1}K(b)\abs{y}\dott
 \end{aligned}
 \end{equation}}
\argument{\cref{nri:s2:row}; \cref{nri:s2:row-error}; \cref{nri:s2:fiber-bound};
 the fact that for all $\blockparen{b,y}\in D$ it holds that $\mathcal X(b,y)=\blockparen{\xi(b,y),\nu(b,y)}$}
{that for all $b\in O$, $y\in\R^k$ with $\abs{y}\le\lambda(b)$ it holds that
 \begin{equation}\llabel{nri:s2:physical-motion}
 \abs{\xi(b,y)}\le \mathcal V(b)
 \qquad\text{and}\qquad
 \abs{\nu(b,y)+\nabla_yG(b,y)}
 =\abs{(R(b,0)-R(b,y))\mathcal X(b,y)}\le K(b)\abs{y}\dott
\end{equation}}
\argument{the chain rule;
 the assumption that $\Phi^{-1}\in C^1(V,T)$;
 the assumption that $x\in C^1(J,\Omega)$;
 the assumption that $J$ and $V$ are open;
 the fact that $\mathcal J=x^{-1}(V)$;
 the fact that $\blockparen{B,n}=\Phi^{-1}\circ x|_{\mathcal J}$}
{that $\mathcal J$ is open and that $\blockparen{B,n}\in C^1(\mathcal J,T)$\dott}
\argument{\cref{nri:s2:field}; \cref{eq:block-flow}; the chain rule;
 the fact that $\blockparen{B,n}\in C^1(\mathcal J,T)$;
 the fact that for all $t\in \mathcal J$
 it holds that $x(t)=\Phi(B(t),n(t))$}
{that for all $t\in \mathcal J$ with $\blockparen{B(t),n(t)}\in D$
 it holds that $\blockparen{B'(t),n'(t)}=\mathcal X(B(t),n(t))$\dott}
\argument{\cref{nri:s2:barrier}; \cref{nri:s2:physical-motion};
 the fact that $O$ and $D$ are open and definable;
 the fact that $O\times\blockset{0}\subseteq D$;
 the fact that $\lambda$ is continuous and definable;
 the fact that for all $b\in O$, $y\in\R^k$ with $\abs{y}\le\lambda(b)$
 it holds that $\blockparen{b,y}\in D$;
 the fact that $\blockparen{B,n}\in C^1(\mathcal J,T)$;
 the fact that for every compact interval $I\subseteq \mathcal J$ with
 $\operatorname{int}(I)=\emptyset$ it holds that $\blockset{t\in I\colon n(t)=0}$ is convex;
 the fact that for all $t\in \mathcal J$ with $\blockparen{B(t),n(t)}\in D$
 it holds that $\blockparen{B'(t),n'(t)}=\mathcal X(B(t),n(t))$;
 the fact that $G\in C^1(D,\R)$;
 the fact that $G$, $K$, and $\mathcal V$ are definable;
 the fact that $\mathcal V,K\in C(O,[1,\infty))$;
 the fact that for all $b\in O$ it holds that $G(b,0)=0$}
{that there exist an open definable $A\subseteq O$ and a definable
 $\mu\in C(A,(0,\infty))$ with $\dim(O\backslash A)<m$\cfadd{def:dimension}
 such that for every compact interval $I\subseteq B^{-1}(A)$
 with the property that for all $t\in I$ it holds that
 $\abs{n(t)}<\min\blockset{\mu(B(t)),\lambda(B(t))}$ we have that
 $\blockset{t\in I\colon n(t)=0}$ is convex\dott}
In the following let $\kappa\colon A\to(0,\infty)$ satisfy for all $b\in A$ that
$\kappa(b)=\min\blockset{\mu(b),\lambda(b)}$.
\argument{the fact that $\mu$ and $\lambda$ are continuous and definable;
 the fact that for all $b\in A$ it holds that $\kappa(b)=\min\blockset{\mu(b),\lambda(b)}$;
 the fact that for every compact interval $I\subseteq B^{-1}(A)$
 with the property that for all $t\in I$ it holds that
 $\abs{n(t)}<\min\blockset{\mu(B(t)),\lambda(B(t))}$ we have that
 $\blockset{t\in I\colon n(t)=0}$ is convex}
{that $\kappa$ is continuous and definable and that for every compact interval
 $I\subseteq B^{-1}(A)$ with the property that for all $t\in I$ it holds that
 $\abs{n(t)}<\kappa(B(t))$ we have that $\blockset{t\in I\colon n(t)=0}$ is convex\dott}

In the following let $Z=\operatorname{int}(U\backslash O)$ and let
$W=Z\cup A$.
\argument{the dimension theorem; the assumption that $U$ is open and definable;
 the fact that $O$ and $A$ are open and definable;
 the fact that $\dim(O\backslash A)<m$;
 the fact that $Z=\operatorname{int}(U\backslash O)$;
 the fact that $W=Z\cup A$}
{that $Z$ and $W$ are open and definable and that
 $\dim(U\backslash W)\le\max\blockset{\dim(\partial O),\dim(O\backslash A)}<m$\dott}
\argument{the assumption that $B$ has complete open type on $\mathcal D$\cfadd{def:base};
 the fact that $U\backslash W$ is definable; the fact that $\dim(U\backslash W)<m$}
{that $J\backslash B^{-1}(U\backslash W)\in\mathcal D$\dott}
\argument{the assumption that $\mathcal D$ is a time filter on $J$\cfadd{def:filter};
 the assumption that $\mathcal J\in\mathcal D$;
 the fact that $B^{-1}(U)=\mathcal J$;
 the fact that $J\backslash B^{-1}(U\backslash W)\in\mathcal D$}
{that $B^{-1}(W)=\mathcal J\cap(J\backslash B^{-1}(U\backslash W))$ and that
 $B^{-1}(W)\in\mathcal D$\dott}
\argument{the fact that $Z\subseteq U\backslash O$;
 the fact that $O=\blockset{b\in U\colon P(b)\in\Omega\backslash\blockset{0}}$;
 the fact that for all $t\in \mathcal J$ with $n(t)=0$ it holds that
 $x(t)=P(B(t))\in\Omega$}
{that for all $t\in B^{-1}(Z)$ with $n(t)=0$ it holds that
 $x(t)=P(B(t))=0$\dott}
\argument{the chain rule; the fundamental theorem of calculus;
 \cref{eq:block-flow};
 the assumption that for all $z\in\Omega$ it holds that
 $X(z)=-(\mathsf M(z))^{-1}\nabla F_{\rm phys}(z)$;
 the assumption that $F_{\rm phys}\in C^1(\Omega,\R)$;
 the assumption that $J$ is an interval; the assumption that $x\in C^1(J,\Omega)$;
 the fact that $B^{-1}(Z)\subseteq J$;
 the fact that for all $t\in B^{-1}(Z)$ with $n(t)=0$ it holds that
 $x(t)=P(B(t))=0$}
{that for all $s,t\in B^{-1}(Z)$ with $s<t$ and $n(s)=n(t)=0$
 it holds that
 \begin{equation}\llabel{nri:s2:point}
 \int_s^t x'(u)^{\mathsf T}\mathsf M(x(u))x'(u)\dd u
 =F_{\rm phys}(x(s))-F_{\rm phys}(x(t))=0\dott
\end{equation}}
\argument{\cref{nri:s2:point};
 the assumption that for all $z\in \mathbb B$ it holds that $\mathsf M(z)$ is positive definite;
 the fact that $x'$ and $\mathsf M$ are continuous}
{that for all $s,t\in B^{-1}(Z)$, $u\in J$ with
 $s<u<t$ and $n(s)=n(t)=0$ it holds that $x'(u)=0$\dott}
\argument{the fundamental theorem of calculus;
 the fact that for all $s,t\in B^{-1}(Z)$, $u\in J$ with
 $s<u<t$ and $n(s)=n(t)=0$ it holds that $x'(u)=0$;
 the fact that for all $t\in \mathcal J$ it holds that
 $\blockparen{B(t),n(t)}=\Phi^{-1}(x(t))$}
{that for every compact interval $I\subseteq B^{-1}(Z)$ it holds that
 $\blockset{t\in I\colon n(t)=0}$ is convex\dott}
In the following let $\sigma\colon W\to(0,\infty)$ satisfy
$\sigma|_{A}=\kappa$ and $\sigma|_{Z}=1$ \cfload.
\argument{the fact that $Z$ and $A$ are open and definable;
 the fact that $Z\cap A=\emptyset$;
 the fact that $W=Z\cup A$;
 the fact that $\kappa$ is continuous and definable;
 the fact that $\sigma|_A=\kappa$;
 the fact that $\sigma|_Z=1$;
 the fact that $B$ is continuous;
 the fact that for every compact interval $I\subseteq B^{-1}(W)$ it holds that $I$ is connected}
{that $\sigma$ is continuous and definable and that for every compact
 interval $I\subseteq B^{-1}(W)$ it holds that
 $(B(I)\subseteq Z)\lor(B(I)\subseteq A)$\dott}
\argument{the fact that $W$ is open and definable;
 the fact that $W\subseteq U$;
 the fact that $B^{-1}(W)\in\mathcal D$;
 the fact that $\sigma$ is definable;
 the fact that $\sigma\in C(W,(0,\infty))$;
 the fact that for every compact interval $I\subseteq B^{-1}(W)$
 it holds that $(B(I)\subseteq Z)\lor(B(I)\subseteq A)$;
 the fact that $\sigma|_A=\kappa$;
 the fact that for every compact interval $I\subseteq B^{-1}(Z)$
 it holds that $\blockset{t\in I\colon n(t)=0}$ is convex;
 the fact that for every compact interval $I\subseteq B^{-1}(A)$
 with the property that for all $t\in I$ it holds that
 $\abs{n(t)}<\kappa(B(t))$ we have that
 $\blockset{t\in I\colon n(t)=0}$ is convex}
{that there exist an open definable $Q\subseteq U$ and a definable
 $\tau\in C(Q,(0,\infty))$ with $B^{-1}(Q)\in\mathcal D$
 such that for every compact interval $I\subseteq B^{-1}(Q)$
 with the property that for all $t\in I$ it holds that
 $\abs{n(t)}<\tau(B(t))$ we have that
 $\blockset{t\in I\colon n(t)=0}$ is convex\dott}
\end{aproof}

\section{Energy comparison on bounded normal profiles}\label{pre:work}
In this section we use energy coordinates and comparison functions
to control motion on bounded normal profiles.
We refer to \cite{DJK,Ding2026}
for related normal-coordinate and energy-reparametrization constructions.

\subsection{Clearance and selection of differential rows}\label{nri:fi:select}

\begin{athm}{definition}{def:access}
Let $m\in\N\cup\blockset{0}$, let $J\subseteq\R$ be a nonempty open interval,
let $\mathcal D\subseteq\Power{J}$ be a time filter on $J$, let $\mathcal J\in\mathcal D$,
let $U\subseteq\R^m$, and let $B\colon\mathcal J\to U$ and
$\rho\colon\mathcal J\to[0,\infty)$ be functions\cfadd{def:point}\cfadd{def:filter} \cfload.
Then for every $a\colon U\to(0,\infty)$ we say that $a$ is accessed by
$\blockparen{B,\rho}$ on $\mathcal D$ if and only if there exist
$l,h\in(0,\infty)$ with $l<h$ such that
$\blockset{t\in\mathcal J\colon l a(B(t))\le\rho(t)\le h a(B(t))}$
is recurrent on $\mathcal D$\cfadd{def:late} \cfout.
\end{athm}

\begin{athm}{lemma}{lem:access}
Let $\mathcal S$ be an o-minimal structure, let $m\in\N\cup\blockset{0}$,
let $J\subseteq\R$ be a nonempty open interval, let $\mathcal D\subseteq\Power{J}$
be a time filter on $J$, let $\mathcal J\in\mathcal D$,
let $U\subseteq\R^m$ be definable, let $B\colon\mathcal J\to U$ have complete open type
on $\mathcal D$, let $\rho\colon\mathcal J\to[0,\infty)$ have clearance over $B$
on $\mathcal D$, assume $\rho\filterto{\mathcal D}0$, and let $a\colon U\to(0,\infty)$
be definable and accessed by $\blockparen{B,\rho}$ on $\mathcal D$%
\cfadd{definition:o-minimal-structure}\cfadd{definition:definable-function}%
\cfadd{def:point}\cfadd{def:filter}\cfadd{def:base}\cfadd{def:access} \cfload.
Then
\begin{enumerate}[label=(\roman*),ref=\roman*]
\item\llabel{it:access-dim}
it holds that $m\ge1$,
\item\llabel{it:access-limit}
it holds that $a\circ B\filterto{\mathcal D}0$,
and
\item\llabel{it:access-clear}
it holds that $a\circ B$ has clearance over $B$ on $\mathcal D$.
\end{enumerate}
\cfout
\end{athm}
\begin{aproof}
\argument{the assumption that $a$ is accessed by $\blockparen{B,\rho}$ on $\mathcal D$}{
that there exist $l,h\in(0,\infty)$ with $l<h$ such that
$\blockset{t\in\mathcal J\colon l a(B(t))\le\rho(t)\le h a(B(t))}$
is recurrent on $\mathcal D$\cfadd{def:late}\dott}
In the following let $E=\blockset{t\in\mathcal J\colon l a(B(t))\le\rho(t)\le h a(B(t))}$ \cfload.
\argument{the fact that $E$ is recurrent on $\mathcal D$;
the assumption that $B$ has complete open type on $\mathcal D$;
the fact that for all $D\in\mathcal D$ it holds that $D\cap E\ne\emptyset$}{
that for all definable $V_0\subseteq U$ and all $D\in\mathcal D$
with $D\cap E\subseteq B^{-1}(V_0)$ it holds that
\begin{equation}\llabel{eq:access-transfer}
 B^{-1}(V_0)\in\mathcal D\dott
\end{equation}}
\argument{the assumption that $\rho\filterto{\mathcal D}0$;
the fact that for all $\varepsilon\in(0,\infty)$ it holds that
$\blockset{t\in\mathcal J\colon\rho(t)<l\varepsilon}\in\mathcal D$;
the assumption that $a$ is definable;
the fact that for all $t\in E$ it holds that $l a(B(t))\le\rho(t)$;
\cref{eq:access-transfer}}{
that for all $\varepsilon\in(0,\infty)$ it holds that
$B^{-1}(\blockset{y\in U\colon a(y)<\varepsilon})\in\mathcal D$\dott}
\argument{the fact that $a\circ B\filterto{\mathcal D}0$;
the assumption that $a(U)\subseteq(0,\infty)$;
the fact that $(m=0)\implies(U=\blockset{0})$}{
that $m\ge1$\dott}
\argument{the assumption that $\rho$ has clearance over $B$ on $\mathcal D$;
the fact that for every wall $D\subseteq\R^m$ and every $\varepsilon\in(0,\infty)$ it holds that
$\blockset{t\in\mathcal J\colon\rho(t)<l\varepsilon\dist(B(t),D)}\in\mathcal D$;
the fact that for all $t\in E$ it holds that $l a(B(t))\le\rho(t)$;
the assumption that $a$ is definable;
the fact that for every wall $D\subseteq\R^m$ it holds that
$\dist(\cdot,D)$ is definable\cfadd{def:wall}; \cref{eq:access-transfer}}{
that for every wall $D\subseteq\R^m$ and every $\varepsilon\in(0,\infty)$ it holds that
$B^{-1}(\blockset{y\in U\colon a(y)<\varepsilon\dist(y,D)})\in\mathcal D$\dott}
\end{aproof}

\begin{athm}{definition}{def:base-family}
Let $\mathcal S$ be an o-minimal structure, let $m\in\N$,
let $U\subseteq\R^m$ be open and definable, let
$\mathcal A=\blockset{E\in\Power{U}\colon E\text{ is definable}}$,
and let $\mathcal T\subseteq\mathcal A$%
\cfadd{definition:o-minimal-structure}\cfadd{definition:definable-function} \cfload.
Then we say that $\mathcal T$ is a complete open family on $U$ if and only if it holds that
\begin{enumerate}[label=(\roman*),ref=\roman*]
\item\llabel{it:family-dim}
it holds for all $E\in\mathcal T$ that $\dim E=m$,
\item\llabel{it:family-filter}
it holds for all $E,F\in\mathcal T$, $D\in\mathcal A$ with $E\cap F\subseteq D$
that $D\in\mathcal T$,
and
\item\llabel{it:family-choice}
it holds for all $E\in\mathcal A$ that $(E\in\mathcal T)\lor(U\backslash E\in\mathcal T)$.
\end{enumerate}
\cfout
\end{athm}

\begin{athm}{definition}{def:uniform}
Let $m\in\N$, let $U\subseteq\R^m$, let $\mathcal T\subseteq\Power{U}$,
let $n\in\N\cup\blockset{0}$, let $D\subseteq\R^{m+n}$,
let $\pi\colon D\to U$ satisfy for all $x\in D$ that $\pi(x)=\blockparen{x_i}_{i=1}^m$,
let $\blockparen{Y,\blocknorm{\cdot}_Y}$ be a real normed vector space,
and let $f\colon D\to Y$ be a function\cfadd{def:point} \cfload.
Then
\begin{enumerate}[label=(\roman*),ref=\roman*]
\item\llabel{it:family-small}
for every $g\colon D\to[0,\infty)$ we say that $f=o_{\mathcal T}(g)$ if and only if for all $\varepsilon\in(0,\infty)$
there exists $V\in\mathcal T$ such that for all $x\in\pi^{-1}(V)$ it holds that
$\blocknorm{f(x)}_Y\le\varepsilon g(x)$,
\item\llabel{it:family-big}
for every $g\colon D\to[0,\infty)$ we say that $f=O_{\mathcal T}(g)$ if and only if there exist
$L\in(0,\infty)$, $V\in\mathcal T$ such that for all $x\in\pi^{-1}(V)$
it holds that $\blocknorm{f(x)}_Y\le Lg(x)$,
\item\llabel{it:family-mixed}
for every $g\colon D\to[0,\infty)$ and every $h\colon D\to[0,\infty)$ we say that $f=O_{\mathcal T}(g)+o_{\mathcal T}(h)$
if and only if there exists $L\in(0,\infty)$ such that for all $\varepsilon\in(0,\infty)$
there exists $V\in\mathcal T$ such that for all $x\in\pi^{-1}(V)$ it holds that
$\blocknorm{f(x)}_Y\le Lg(x)+\varepsilon h(x)$,
\item\llabel{it:family-difference}
for every $g\colon D\to[0,\infty)$ and every $h\colon D\to Y$ we say that $f=h+o_{\mathcal T}(g)$ if and only if
$f-h=o_{\mathcal T}(g)$,
and
\item\llabel{it:family-limit}
for every $p\in Y$ we say that $f\xrightarrow{\mathcal T}p$ if and only if
$f-p=o_{\mathcal T}(1)$.
\end{enumerate}
\cfout
\end{athm}

\begin{athm}{lemma}{lem:family}
Let $\mathcal S$ be an o-minimal structure, let $m,q\in\N$, let $U\subseteq\R^m$
be open and definable, let $\mathcal T$ be a complete open family on $U$,
let $V\in\mathcal T$, and let $f\colon V\to\R^q$ be bounded and definable%
\cfadd{definition:o-minimal-structure}\cfadd{definition:definable-function}\cfadd{def:base-family} \cfload.
Then
\begin{enumerate}[label=(\roman*),ref=\roman*]
\item\llabel{it:family-interior}
it holds that $\operatorname{int}(V)\in\mathcal T$
and
\item\llabel{it:family-convergence}
there exists $p\in\R^q$ such that $f\xrightarrow{\mathcal T}p$\cfadd{def:uniform}.
\end{enumerate}
\cfout
\end{athm}
\begin{aproof}
Throughout this proof let $K=\bigcap_{E\in\mathcal T}\overline{f(E\cap V)}$ \cfload.
\argument{the o-minimal dimension theorem;
the assumption that $V$ is definable;
the assumption that $\mathcal T$ is a complete open family on $U$;
the assumption that $V\in\mathcal T$}{
that $\dim(V\backslash\operatorname{int}(V))<m$ and $\operatorname{int}(V)\in\mathcal T$\dott}
\argument{the assumption that $f$ is bounded;
the assumption that $\mathcal T$ is a complete open family on $U$;
the assumption that $V\in\mathcal T$; the Heine--Borel theorem;
the finite intersection property of compact spaces}{
that $K\ne\emptyset$\dott}
In the following let $p\in K$, $\varepsilon\in(0,\infty)$ \cfload.
\argument{the fact that for all $E\in\mathcal T$ it holds that
$p\in\overline{f(E\cap V)}$;
the assumption that $f$ is definable;
the assumption that $\mathcal T$ is a complete open family on $U$}{
that $\blockset{y\in V\colon\abs{f(y)-p}<\varepsilon}\in\mathcal T$\dott}
\end{aproof}

\begin{athm}{lemma}{lem:width-restriction}
Assume \cref{set:normal}, assume $m\ge1$ and $0\notin U$, let
$\delta\colon U\to(0,\infty)$ satisfy for all $y\in U$ that
$\delta(y)=\dist(y,\R^m\backslash U)$, let $H\in[1,\infty)$, $\eta\in(0,1)$,
assume for all $y\in U$ that $\delta(y)\norm{DN(y)}\le H$,
assume $\blockset{\blockparen{y,v}\in U\times\R^k\colon\abs v<\eta\delta(y)}\subseteq T$,
and let $a\colon U\to(0,\infty)$ be definable\cfadd{definition:definable-function} \cfload.
Then
\begin{enumerate}[label=(\roman*),ref=\roman*]
\item\llabel{it:width-origin}
it holds that $P\circ B\filterto{\mathcal D}0$
and
\item\llabel{it:width-smooth}
there exists an open definable $\mathfrak U\subseteq U$
with $B^{-1}(\mathfrak U)\in\mathcal D$ such that $a|_{\mathfrak U}\in C^3(\mathfrak U,(0,\infty))$ and
\begin{equation}\llabel{eq:width-collar}
 \blockset{\blockparen{y,v}\in \mathfrak U\times\R^k\colon
 \abs v<\eta\dist(y,\R^m\backslash \mathfrak U)}\subseteq T\cap(\mathfrak U\times\R^k).
\end{equation}
\end{enumerate}
\cfout
\end{athm}
\begin{aproof}
Throughout this proof let $y_0\in U$ and for every $s\in(0,\delta(y_0))$ let
$K_s=\blockset{y\in U\colon\delta(y)\ge s}$ \cfload.
\argument{the fact that $U\subseteq\blockset{y\in\R^m\colon\abs y<1}$;
the fact that for all $s\in(0,\delta(y_0))$ it holds that $y_0\in K_s$ and that $K_s$ is closed;
the assumption that $N$ is continuous and definable;
the extreme value theorem; the definable choice theorem}{
that there exists a definable $z\colon(0,\delta(y_0))\to U$ such that for all
$s\in(0,\delta(y_0))$ it holds that
\begin{equation}\llabel{eq:width-max}
 z(s)\in K_s\qquad\text{and}\qquad\norm{N(z(s))}=\max_{y\in K_s}\norm{N(y)}\dott
\end{equation}}
\argument{the fact that $z$ is bounded and definable;
the o-minimal monotonicity theorem; the definable $C^1$ cell decomposition theorem;
the fundamental theorem of calculus}{
that there exists $t_0\in(0,\delta(y_0))$ such that
$z|_{(0,t_0]}\in C^1((0,t_0],U)$ and
$\int_0^{t_0}\abs{z'(t)}\dd t\le2m$\dott}
\argument{\cref{eq:width-max}; the assumption that for all $y\in U$ it holds that
$\delta(y)\norm{DN(y)}\le H$; the chain rule;
the fact that $\int_0^{t_0}\abs{z'(t)}\dd t\le2m$; the fundamental theorem of calculus}{
that for all $s\in(0,t_0]$ it holds that
\begin{equation}\llabel{eq:width-frame}
 s\max_{y\in K_s}\norm{N(y)}
 \le s\norm{N(z(t_0))}+\int_s^{t_0}s H(\delta(z(t)))^{-1}\abs{z'(t)}\dd t
 \le t_0\norm{N(z(t_0))}+2mH\dott
\end{equation}}
\argument{\cref{eq:width-frame};
the assumption that $B\filterto{\mathcal D}0$;
the fact that for all $y\in U$ it holds that $0<\delta(y)\le\abs y$;
the fact that $\partial U$ is a wall in $\R^m$\cfadd{def:wall};
the assumption that $\abs n$ has clearance over $B$ on $\mathcal D$;
the fact that for all $y\in U$ it holds that $\delta(y)=\dist(y,\partial U)$}{
that $\blockparen{t\mapsto N(B(t))n(t)}\filterto{\mathcal D}0$\dott}
\argument{\cref{eq:block-flow}; the assumption that $\mathcal D$ is a time filter on $J$;
the fact that $\blockparen{t\mapsto N(B(t))n(t)}\filterto{\mathcal D}0$;
the assumption that for all $t\in\mathcal J$ it holds that $P(B(t))=x(t)-N(B(t))n(t)$}{
that $P\circ B\filterto{\mathcal D}0$\dott}
\argument{the assumption that $a$ is definable;
the definable $C^3$ cell decomposition theorem;
the assumption that $B$ has complete open type on $\mathcal D$;
the fact that for all open $\mathfrak U\subseteq U$ and all $y\in \mathfrak U$ it holds that
$\dist(y,\R^m\backslash \mathfrak U)\le\delta(y)$;
the assumption that $\blockset{\blockparen{y,v}\in U\times\R^k\colon\abs v<\eta\delta(y)}\subseteq T$}{
that there exists an open definable $\mathfrak U\subseteq U$ with $B^{-1}(\mathfrak U)\in\mathcal D$
such that $a|_{\mathfrak U}\in C^3(\mathfrak U,(0,\infty))$ and
$\blockset{\blockparen{y,v}\in \mathfrak U\times\R^k\colon
\abs v<\eta\dist(y,\R^m\backslash \mathfrak U)}\subseteq T\cap(\mathfrak U\times\R^k)$\dott}
\end{aproof}

\begin{athm}{setting}{set:width}
Assume \cref{set:normal}, assume $m\ge1$, $0\notin U$, and $P\circ B\filterto{\mathcal D}0$,
assume $h\in C^3(U,\R^k)$ and $N\in C^2(U,\R^{d\times k})$,
assume $\mathsf M\circ P\in C^2(U,\R^{d\times d})$,
let $\delta\colon U\to(0,\infty)$ satisfy for all $y\in U$ that
$\delta(y)=\dist(y,\R^m\backslash U)$,
let $\eta\in(0,1)$ satisfy
$\blockset{\blockparen{y,v}\in U\times\R^k\colon\abs v<\eta\delta(y)}\subseteq T$,
let $a\in C^3(U,(0,\infty))$ be definable,
assume $a\circ B\filterto{\mathcal D}0$,
assume that $a\circ B$ has clearance over $B$ on $\mathcal D$,
and let
$\mathcal T=\blockset{E\in\Power{U}\colon (E\text{ is definable})\land(B^{-1}(E)\in\mathcal D)}$%
\cfadd{def:base}\cfadd{definition:definable-function} \cfload.
\end{athm}

\begin{athm}{lemma}{lem:clearance}
Assume \cref{set:width} and for every $R\in(0,\infty)$, $y\in U$ let
$K_R(y)=\blockset{z\in\R^m\colon\abs{z-y}\le R a(y)}$ \cfload.
Then the following statements hold:
\begin{enumerate}[label=(\roman*),ref=\roman*]
\item\llabel{it:clear-family}
It holds that $\mathcal T$ is a complete open family on $U$\cfadd{def:base-family}.
\item\llabel{it:clear-persist}
For all $R\in(0,\infty)$, $E\in\mathcal T$ there exists $D\in\mathcal T$
such that for all $y\in D$ it holds that $K_R(y)\subseteq E$.
\item\llabel{it:clear-ratio}
It holds that $a=o_{\mathcal T}(\delta)$, $a=o_{\mathcal T}(\abs{\cdot})$,
and $Da=o_{\mathcal T}(1)$\cfadd{def:uniform}.
\item\llabel{it:clear-observation}
For all $R,\varepsilon\in(0,\infty)$, $q\in\N$, all open $E\in\mathcal T$,
and all bounded definable $f\in C^1(E,\R^q)$ there exists $D\in\mathcal T$
such that for all $y\in D$, $z\in K_R(y)$ it holds that $z\in E$ and
\begin{equation}\llabel{eq:clear-observation}
 \abs{(a(y))^{-1}a(z)-1}+\norm{Da(z)}+a(y)\norm{Df(z)}\le\varepsilon.
\end{equation}
\end{enumerate}
\cfout
\end{athm}
\begin{aproof}
\argument{the assumption that $B$ has complete open type on $\mathcal D$;
the assumption that $\mathcal D$ is a time filter on $J$;
the assumption that $B^{-1}(U)\in\mathcal D$}{
that $\mathcal T$ is a complete open family on $U$\cfadd{def:base-family}\dott}
In the following let $R\in(0,\infty)$, $E\in\mathcal T$ \cfload.
\argument{the o-minimal dimension theorem;
the assumption that $E$ is definable;
the fact that $\emptyset\ne E\subseteq U\subseteq\R^m\backslash\blockset{0}$}{
that $\partial E$ is a wall in $\R^m$\cfadd{def:wall}\dott}
\argument{the assumption that $a\circ B$ has clearance over $B$ on $\mathcal D$;
the fact that $\partial E$ is a wall in $\R^m$;
the fact that $E\in\mathcal T$;
the intermediate value theorem}{
that for all $R\in(0,\infty)$, $E\in\mathcal T$ it holds that
\begin{equation}\llabel{eq:clear-persist}
 \blockset{y\in E\colon K_R(y)\subseteq E}
 \supseteq\blockset{y\in E\colon R a(y)<\dist(y,\partial E)}\in\mathcal T\dott
\end{equation}}
\argument{\cref{eq:clear-persist};
the fact that for all $y\in U$ it holds that
$\delta(y)=\dist(y,\partial U)\le\abs y$}{
that $a=o_{\mathcal T}(\delta)$ and $a=o_{\mathcal T}(\abs{\cdot})$\cfadd{def:uniform}\dott}
In the following let $\varepsilon\in(0,\infty)$ and let
$b\in\R^m$ satisfy $\abs b=1$ \cfload.
\argument{\cref{eq:clear-persist}; the mean value theorem;
the assumption that $a\in C^3(U,(0,\infty))$;
the fact that for all $y\in U$ with $K_{2/\varepsilon}(y)\subseteq
\blockset{z\in U\colon Da(z)b\le-\varepsilon}$ it holds that
$a(y+2\varepsilon^{-1}a(y)b)\le-a(y)$}{
that $\blockset{y\in U\colon Da(y)b\le-\varepsilon}\notin\mathcal T$\dott}
\argument{the fact that for all $\varepsilon\in(0,\infty)$, $b\in\R^m$ with $\abs b=1$
it holds that $\blockset{y\in U\colon Da(y)b\le-\varepsilon}\notin\mathcal T$;
the fact that $\mathcal T$ is a complete open family on $U$;
the fact that for all $w\in\R^m$ it holds that
$\abs w\le m^{1/2}\max_{i\in\N\cap[1,m]}\abs{w_i}$}{
that $Da=o_{\mathcal T}(1)$\dott}
\argument{the fact that $Da=o_{\mathcal T}(1)$; \cref{eq:clear-persist};
the mean value theorem}{
that for all $R,\tau\in(0,\infty)$ there exists $D\in\mathcal T$ such that
for all $y\in D$, $z\in K_R(y)$ it holds that $z\in U$ and
\begin{equation}\llabel{eq:clear-width}
 \abs{a(z)-a(y)}\le\tau a(y)\qquad\text{and}\qquad\norm{Da(z)}\le\tau\dott
\end{equation}}
In the following let $E_0\in\mathcal T$ be open and let $f\in C^1(E_0,\R)$ be bounded and definable \cfload.
\argument{\cref{lem:family}; the fact that $E_0\in\mathcal T$;
the fact that $f$ is bounded and definable}{
that there exists $p\in\R$ such that $f\xrightarrow{\mathcal T}p$\dott}
\argument{\cref{eq:clear-persist,eq:clear-width}; the mean value theorem;
the fact that for all $\varepsilon\in(0,\infty)$ it holds that
$\blockset{z\in E_0\colon\abs{f(z)-p}<\varepsilon/8}\in\mathcal T$;
the fact that for all $y,z\in U$, $\varepsilon\in(0,\infty)$, $b\in\R^m$ with
$z\in E_0$, $a(z)\le 2a(y)$, and $a(z)Df(z)b\ge\varepsilon$
it holds that $a(y)Df(z)b\ge\varepsilon/2$}{
that for all $\varepsilon\in(0,\infty)$, $b\in\R^m$ with $\abs b=1$ and
$\blockset{z\in E_0\colon a(z)Df(z)b\ge\varepsilon}\in\mathcal T$
there exists $D\in\mathcal T$ such that for all $y\in D$ it holds that
\begin{equation}\llabel{eq:clear-contradiction}
 K_1(y)\subseteq E_0\qquad\text{and}\qquad \varepsilon/2\le f(y+a(y)b)-f(y)\le\varepsilon/4\dott
\end{equation}}
\argument{\cref{eq:clear-contradiction};
the fact that $\emptyset\notin\mathcal T$;
the fact that $\mathcal T$ is a complete open family on $U$;
the fact that for all $q\in\N$, $L_0\in\R^{q\times m}$ it holds that
$\norm{L_0}\le (qm)^{1/2}\max_{i\in\N\cap[1,q],j\in\N\cap[1,m]}\abs{(L_0)_{ij}}$}{
that for all $q\in\N$, all open $E_1\in\mathcal T$, and all bounded definable
$F\in C^1(E_1,\R^q)$ it holds that $a DF=o_{\mathcal T}(1)$\dott}
\argument{the fact that for all $q\in\N$, all open $E_1\in\mathcal T$, and all bounded
definable $F\in C^1(E_1,\R^q)$ it holds that $a DF=o_{\mathcal T}(1)$;
\cref{eq:clear-persist,eq:clear-width}; the triangle inequality}{
that for all $R,\varepsilon\in(0,\infty)$, $q\in\N$, all open $E_1\in\mathcal T$,
and all bounded definable $F\in C^1(E_1,\R^q)$ there exists $D\in\mathcal T$
such that for all $y\in D$, $z\in K_R(y)$ it holds that $z\in E_1$ and
$\abs{(a(y))^{-1}a(z)-1}+\norm{Da(z)}+a(y)\norm{DF(z)}\le\varepsilon$\dott}
\end{aproof}

\begin{athm}{definition}{def:packet}
Let $\mathcal S$ be an o-minimal structure, let $m,p\in\N$, and let $V\subseteq\R^m$
be open and definable\cfadd{definition:o-minimal-structure}\cfadd{definition:definable-function} \cfload.
Then for every $j\colon V\to\R^p$ we say that $j$ is a packet on $V$
if and only if $j$ is bounded, continuously differentiable, and definable \cfout.
\end{athm}

\begin{athm}{lemma}{lem:rows}
Let $\mathcal S$ be an o-minimal structure, let $m,n,q\in\N$, let $U\subseteq\R^m$
be open and definable, let $\mathcal T$ be a complete open family on $U$,
let $Z\subseteq\R^n$ be nonempty, bounded, and definable,
let $D\subseteq U\times\R^n$ be open and definable with $U\times Z\subseteq D$,
let $f\in C^1(D,\R^q)$ be definable, assume that $f(U\times Z)$ is bounded,
let $\theta\colon U\times Z\to[1,\infty)$ be definable,
and assume for all $\blockparen{y,z}\in U\times Z$ that $\norm{D_z f(y,z)}\le\theta(y,z)$%
\cfadd{definition:o-minimal-structure}\cfadd{definition:definable-function}%
\cfadd{def:base-family} \cfload.
Then there exist an open $V\in\mathcal T$, $p\in\N$, and a bounded definable
$j\in C^2(V,\R^p)$ such that for all $y\in V$, $z\in Z$, $b\in\R^m$ it holds that
\begin{equation}\llabel{eq:selected-rows}
 \abs{D_y f(y,z)b}\le4m q^{1/2}\theta(y,z)\abs{Dj(y)b}\ifnocf.
\end{equation}
\cfout[.]
\end{athm}
\begin{aproof}
Throughout this proof let $I=\N\cap[1,q]$, for every $y\in U$, $i\in I$, $z\in Z$
let $R_i(y,z)=(\theta(y,z))^{-1}D_y f_i(y,z)$, for every $y\in U$
let $L_y=\blockset{R_i(y,z)\colon i\in I,\ z\in Z}$, and let
$E=\blockset{y\in U\colon\sup_{r\in L_y}\norm r=\infty}$ \cfload.
\argument{the definable choice theorem;
the assumption that $f$ and $\theta$ are definable;
the fact that for all $y\in E$, $t\in(0,1)$ it holds that
$\sup_{r\in L_y}\norm r>1/t$}{
that there exists a definable $v\colon\operatorname{int}(E)\times(0,1)\to Z$
such that for all $y\in\operatorname{int}(E)$, $t\in(0,1)$ it holds that
\begin{equation}\llabel{eq:row-witness}
 \norm{D_y f(y,v(y,t))}>t^{-1}\theta(y,v(y,t))\dott
\end{equation}}
In the following let $w\colon\operatorname{int}(E)\times(0,1)\to\R^{n+q}$
satisfy for all $\blockparen{y,t}\in\operatorname{int}(E)\times(0,1)$ that
$w(y,t)=\blockparen{v(y,t),f(y,v(y,t))}$ \cfload.
\argument{the o-minimal monotonicity theorem;
the fact that $w$ is bounded and definable}{
that there exists a definable $\omega\colon\operatorname{int}(E)\to\R^{n+q}$
such that for all $y\in\operatorname{int}(E)$ it holds that
$\limsup_{t\to0}\abs{w(y,t)-\omega(y)}=0$\dott}
\argument{\cref{nri:s2:diff};
the fact that $w$ and $\omega$ are definable;
the fact that for all $y\in\operatorname{int}(E)$ it holds that
$\limsup_{t\to0}\abs{w(y,t)-\omega(y)}=0$}{
that there exists an open definable $W\subseteq\operatorname{int}(E)$
with $\dim(\operatorname{int}(E)\backslash W)<m$ such that
for all $y\in W$ there exist $\delta\in(0,1)$, $\kappa\in(0,\infty)$ such that
for all $t\in(0,\delta)$ it holds that $w$ is differentiable at $\blockparen{y,t}$
and that $\norm{D_yw(y,t)}\le\kappa$\dott}
\argument{\cref{eq:row-witness}; the chain rule;
the assumption that for all $\blockparen{y,z}\in U\times Z$ it holds that
$\norm{D_z f(y,z)}\le\theta(y,z)$;
the assumption that $\theta\ge1$;
the fact that for all $\blockparen{y,t}\in\operatorname{int}(E)\times(0,1)$ it holds that
$w(y,t)=\blockparen{v(y,t),f(y,v(y,t))}$}{
that for all $y\in W$, $t\in(0,1)$ with the property that $w$ is differentiable at
$\blockparen{y,t}$ it holds that
\begin{equation}\llabel{eq:row-unbounded}
 t^{-1}<(\theta(y,v(y,t)))^{-1}\norm{D_y f(y,v(y,t))}
 \le 2\norm{D_y w(y,t)}\dott
\end{equation}}
\argument{\cref{eq:row-unbounded}; the fact that for all $y\in W$ there exist
$\delta\in(0,1)$, $\kappa\in(0,\infty)$ such that for all $t\in(0,\delta)$ it holds
that $w$ is differentiable at $\blockparen{y,t}$ and that $\norm{D_yw(y,t)}\le\kappa$}{
that $W=\emptyset$\dott}
\argument{the fact that $W=\emptyset$;
the fact that $\dim(\operatorname{int}(E)\backslash W)<m$;
the o-minimal dimension theorem; the assumption that $\mathcal T$ is a complete open family on $U$;
the fact that for all $y\in U$ it holds that $\dim(\operatorname{span}L_y)\in\N\cap[1,m]\cup\blockset{0}$}{
that there exist $\mathfrak V\in\mathcal T$, $r\in\N\cup\blockset{0}$ with $\mathfrak V\cap E=\emptyset$
such that for all $y\in \mathfrak V$ it holds that $\dim(\operatorname{span}L_y)=r$\dott}
In the following let $J_r=\N\cap(0,r+1)$, for every $\Xi\in\R^{r\times m}$ let
$\nu(\Xi)=(\det(\Xi \Xi^{\mathsf T}))^{1/2}$, and for every $y\in \mathfrak V$ let
$\mathcal R_y=(L_y)^r$\cfadd{def:dimension}\cfadd{def:point} \cfload.
\argument{the fact that for all $y\in \mathfrak V$ it holds that $L_y$ is bounded and
that $\dim(\operatorname{span}L_y)=r$;
the Gram determinant formula; the definable choice theorem;
the definable $C^2$ cell decomposition theorem;
the assumption that $\mathcal T$ is a complete open family on $U$}{
that there exist an open $V\in\mathcal T$,
$\blockparen{i_l}_{l=1}^r\in I^r$, and definable $z_l\in C^2(V,\R^n)$, $l\in J_r$,
with $V\subseteq \mathfrak V$ and $\forall\,l\in J_r\colon (z_l(V)\subseteq Z)\land
(f(\cdot,z_l(\cdot))\in C^2(V,\R^q))$ such that for all $y\in V$ it holds that
\begin{equation}\llabel{eq:row-volume}
 2\nu\blockparen{\blockparen{R_{i_l}(y,z_l(y))}_{l=1}^r}
 \ge\sup_{\Xi\in\mathcal R_y}\nu(\Xi)>0\dott
\end{equation}}
In the following let $p=1+r(n+q)$ and let $j\colon V\to\R^p$ satisfy for all $y\in V$ that
$j(y)=\blockparen{0,\blockparen{z_l(y),f(y,z_l(y))}_{l=1}^r}$ \cfload.
\argument{the fact that for all $l\in J_r$ it holds that $z_l(V)\subseteq Z$,
$z_l\in C^2(V,\R^n)$, and $f(\cdot,z_l(\cdot))\in C^2(V,\R^q)$;
the assumption that $Z$ and $f(U\times Z)$ are bounded;
the assumption that $f$ is definable;
the fact that for all $l\in J_r$ it holds that $z_l$ is definable;
the fact that for all $y\in V$ it holds that
$j(y)=\blockparen{0,\blockparen{z_l(y),f(y,z_l(y))}_{l=1}^r}$}{
that $j\in C^2(V,\R^p)$ and that $j$ is a packet on $V$\cfadd{def:packet}\dott}
In the following for every $y\in V$ let $A_y=\blockparen{R_{i_l}(y,z_l(y))}_{l=1}^r$
and for every $l\in J_r$, $\lambda\in\R^r$ let $T_{l,\lambda}\in\R^{r\times r}$
satisfy for all $\mu,\gamma\in J_r$ that
$(T_{l,\lambda})_{\mu\gamma}=\mathbf 1_{\blockset{\gamma}}(\mu)+\mathbf 1_{\blockset{l}}(\mu)
(\lambda_\gamma-\mathbf 1_{\blockset{\gamma}}(\mu))$ \cfload.
\argument{\cref{eq:row-volume}; the Gram determinant formula;
the fact that for all $y\in V$ it holds that $A_y\in\mathcal R_y$ and
$\dim(\operatorname{span}L_y)=r$}{
that for all $y\in V$, $\rho\in L_y$ there exists $\lambda\in\R^r$ such that
$\rho=\lambda^{\mathsf T}A_y$\dott}
\argument{the Laplace expansion of the determinant; the determinant product formula;
the fact that for all $l\in J_r$, $\lambda\in\R^r$, $y\in V$ it holds that
$(T_{l,\lambda}A_y)(T_{l,\lambda}A_y)^{\mathsf T}=T_{l,\lambda}A_y A_y^{\mathsf T}T_{l,\lambda}^{\mathsf T}$;
\cref{eq:row-volume}}{
that for all $y\in V$, $\lambda\in\R^r$, $l\in J_r$ with
$\lambda^{\mathsf T}A_y\in L_y$ it holds that $T_{l,\lambda}A_y\in\mathcal R_y$ and
\begin{equation}\llabel{eq:row-replacement}
 \abs{\lambda_l}\nu(A_y)=\abs{\det T_{l,\lambda}}\nu(A_y)
 =\nu(T_{l,\lambda}A_y)\le2\nu(A_y)\dott
\end{equation}}
\argument{\cref{eq:row-volume,eq:row-replacement};
the fact that for all $y\in V$, $\rho\in L_y$ there exists $\lambda\in\R^r$
such that $\rho=\lambda^{\mathsf T}A_y$}{
that for all $y\in V$, $\rho\in L_y$ there exists $\lambda\in[-2,2]^r$ such that
$\rho=\sum_{l=1}^r\lambda_l R_{i_l}(y,z_l(y))$\dott}
\argument{the chain rule; the fact that for all $y\in V$ it holds that
$j(y)=\blockparen{0,\blockparen{z_l(y),f(y,z_l(y))}_{l=1}^r}$;
the assumption that for all $\blockparen{y,z}\in U\times Z$ it holds that
$\norm{D_z f(y,z)}\le\theta(y,z)$;
the assumption that $\theta\ge1$}{
that for all $y\in V$, $b\in\R^m$, $l\in J_r$ it holds that
$\abs{R_{i_l}(y,z_l(y))b}\le2\abs{Dj(y)b}$\dott}
\argument{the fact that for all $y\in V$, $\rho\in L_y$ there exists $\lambda\in[-2,2]^r$
such that $\rho=\sum_{l=1}^r\lambda_l R_{i_l}(y,z_l(y))$;
the fact that for all $y\in V$, $b\in\R^m$, $l\in J_r$ it holds that
$\abs{R_{i_l}(y,z_l(y))b}\le2\abs{Dj(y)b}$;
the fact that $r\le m$; the triangle inequality}{
that for all $y\in V$, $z\in Z$, $b\in\R^m$ it holds that
$\abs{D_y f(y,z)b}\le4m q^{1/2}\theta(y,z)\abs{Dj(y)b}$\dott}
\end{aproof}

\subsection{A disk chart anchored at the physical boundary}

\begin{athm}{lemma}{nri:freezing}
Assume \cref{set:normal}, let $\mathcal M=\mathsf M\circ P$,
assume $\mathcal M\in C^1(U,\R^{d\times d})$,
assume for all $u\in U$ with $m=0$ that $P(u)=0$,
let $\Pi\colon\R^k\to\R^{k\times k}$ satisfy $\Pi(0)=0$ and
$\forall\,v\in\R^k\backslash\blockset{0}\colon
\Pi(v)=\mathrm{Id}_k-\abs v^{-2}vv^{\mathsf T}$,
and for every $\blockparen{u,v}\in\Phi^{-1}(\mathbb B)$ let
\begin{equation}\llabel{eq:disk:metric-error}
 \mathcal E_{u,v}
 =D\Phi(u,v)^{\mathsf T}\mathsf M(\Phi(u,v))D\Phi(u,v)
 -\operatorname{diag}(g(u),\mathrm{Id}_k)\ifnocf.
\end{equation}
\cfload[.]
Then
\begin{enumerate}[label=(\roman*),ref=\roman*]
\item\llabel{it:disk:zero}
it holds for all $u\in U$ that $\mathcal E_{u,0}=0$,
\item\llabel{it:disk:metric-derivative}
it holds for all $u\in U$ with $P(u)\ne0$ that
$\norm{D\mathcal M(u)}\le L\abs{P(u)}^{\beta-1}\norm{DP(u)}$,
and
\item\llabel{it:disk:shape}
there exists $H\in[1,\infty)$ such that for all
$\blockparen{u,v}\in\Phi^{-1}(\mathbb B)$, $b\in\R^m$, $q\in\R^k$
with $\abs{P(u)}\le\epsilon/2$,
$\abs u+\abs v>0$, $\abs v\norm{DN(u)}\le1$, and
$(m>0)\implies(H\abs v\le\abs u)$ it holds that
\begin{equation}\llabel{nri:fi:shape}
 \abs{\mathcal E_{u,v}\blockparen{b,q}}
 \le H\abs v\blockbracket[\big]{\norm{DN(u)[b]}
 +\weightchi(\blockparen{u,\abs v})(\abs b+\abs q)+\norm{DN(u)}\abs{\Pi(v)q}}.
\end{equation}
\end{enumerate}
\cfout
\end{athm}
\begin{aproof}
\argument{\cref{eq:normal-frame,eq:disk:metric-error};
the fact that for all $u\in U$ it holds that $D\Phi(u,0)=\blockparen{DP(u),N(u)}$,
$\Phi(u,0)=P(u)$, and $g(u)=DP(u)^{\mathsf T}M_uDP(u)$}{
that for all $u\in U$ it holds that $\mathcal E_{u,0}=0$\dott}
\argument{the assumption that $\mathsf M$ has the annular bound at $0$ with parameters
$\blockparen{L,\epsilon,\beta}$;
the fact that $P$ is continuous;
the assumption that $U$ is open;
the fact that $P(U)\subseteq\mathbb B$}{
that for all $u\in U$, $b\in\R^m$ with $P(u)\ne0$ there exists $\delta\in(0,\infty)$
such that for all $t\in(0,\delta)$ it holds that $u+tb\in U$, $2\abs{P(u+tb)-P(u)}\le\abs{P(u)}$, and
\begin{equation}\llabel{eq:disk:metric-quotient}
 t^{-1}\norm{\mathcal M(u+tb)-\mathcal M(u)}
 \le L\abs{P(u)}^{\beta-1}t^{-1}\abs{P(u+tb)-P(u)}\dott
\end{equation}}
\argument{\cref{eq:disk:metric-quotient};
the assumption that $\mathcal M\in C^1(U,\R^{d\times d})$;
the fact that $P\in C^1(U,\mathbb B)$;
the fact that for all $u\in U$, $b\in\R^m$ it holds that
$\lim_{t\to0}t^{-1}(\mathcal M(u+tb)-\mathcal M(u))=D\mathcal M(u)[b]$ and
$\lim_{t\to0}t^{-1}(P(u+tb)-P(u))=DP(u)b$}{
that for all $u\in U$ with $P(u)\ne0$ it holds that
$\norm{D\mathcal M(u)}\le L\abs{P(u)}^{\beta-1}\norm{DP(u)}$\dott}
\argument{the assumption that $h$ is Lipschitz continuous;
the assumption that $\mathsf M$ is continuous;
the assumption that for all $p\in\mathbb B$ it holds that $\mathsf M(p)$ is symmetric and positive definite;
\cref{eq:normal-frame}; the extreme value theorem}{
that there exists $A\in[2,\infty)$ such that for all $u\in U$ with $\abs{P(u)}\le\epsilon/2$ it holds that
\begin{equation}\llabel{eq:disk:frame-bound}
 \norm{DP(u)}+\norm{M_u}+\norm{(M_u)^{-1}}+\norm{N(u)}\le A\dott
\end{equation}}
In the following let $\blockparen{u,v}\in T$, $b\in\R^m$, $q\in\R^k$,
$\blockparen{f,l}\in\R^m\times\R^k$ satisfy
$\abs{P(u)}\le\epsilon/2$, $\Phi(u,v)\in\mathbb B$,
$\abs u+\abs v>0$, $\abs v\norm{DN(u)}\le1$,
$(m>0)\implies(2A\abs v\le\abs u)$, and $\abs{\blockparen{f,l}}=1$,
let $\tau=\weightchi(\blockparen{u,\abs v})$,
let $Y=\blockparen{DP(u),N(u)}$, and let $Z=D\Phi(u,v)$ \cfload.
\argument{the assumption that $\mathsf M$ has the annular bound at $0$ with parameters
$\blockparen{L,\epsilon,\beta}$;
\cref{eq:disk:frame-bound};
the fact that $(m>0)\implies(2\abs{N(u)v}\le\abs u\le\abs{P(u)})$;
the fact that $(m>0)\implies(\abs{P(u)}^{\beta-1}\le2\tau)$;
the fact that for all $y\in U$ with $P(y)\ne0$ it holds that
$\norm{D\mathcal M(y)}\le L\abs{P(y)}^{\beta-1}\norm{DP(y)}$}{
that
\begin{equation}\llabel{eq:disk:annular}
 (m>0)\implies
 \blockparen[\big]{(\norm{\mathsf M(\Phi(u,v))-M_u}\le2LA\tau\abs v)
 \land(\norm{D\mathcal M(u)}\le2LA\tau)}\dott
\end{equation}}
\argument{\cref{lem:at-origin.it:annular-decay} of \cref{lem:at-origin};
the assumption that for all $u\in U$ with $m=0$ it holds that $P(u)=0$;
\cref{eq:disk:frame-bound};
the fact that $(m=0)\implies(\abs v^\beta=\tau\abs v)$}{
that $(m=0)\implies(\norm{\mathsf M(\Phi(u,v))-M_u}
\le L A(1-2^{-\beta})^{-1}\tau\abs v)$ and $(m=0)\implies(D\mathcal M(u)=0)$\dott}
In the following let $\kappa=2LA(1-2^{-\beta})^{-1}$ \cfload.
\argument{\cref{eq:disk:annular};
the fact that $(m=0)\implies(\norm{\mathsf M(\Phi(u,v))-M_u}\le\kappa\tau\abs v)$;
the fact that $(m=0)\implies(D\mathcal M(u)=0)$;
the fact that $Z\blockparen{b,q}=Y\blockparen{b,q}+DN(u)[b]v$;
\cref{eq:disk:frame-bound}; the fact that $\abs v\norm{DN(u)}\le1$}{
that $\norm{D\mathcal M(u)}\le\kappa\tau$, $\norm Z\le 2A$, and
\begin{equation}\llabel{eq:disk:move-metric}
 \norm{Z^{\mathsf T}(\mathsf M(\Phi(u,v))-M_u)Z}
 \le 4A^2\kappa\tau\abs v\dott
\end{equation}}
\argument{\cref{eq:normal-frame}; the product rule;
the assumption that $\mathcal M\in C^1(U,\R^{d\times d})$;
Schwarz's theorem}{
that
\begin{equation}\llabel{eq:disk:tangent}
\begin{aligned}
 (DP(u)b)^{\mathsf T}M_u DN(u)[f]v
 &= (DP(u)f)^{\mathsf T}M_u DN(u)[b]v\\
 &\quad+((DP(u)f)^{\mathsf T}D\mathcal M(u)[b]-(DP(u)b)^{\mathsf T}D\mathcal M(u)[f])N(u)v
\end{aligned}\dott
\end{equation}}
\argument{\cref{eq:normal-frame}; the product rule; the fact that $M_u$ is symmetric}{
that
\begin{equation}\llabel{eq:disk:radial}
 2(N(u)v)^{\mathsf T}M_u DN(u)[f]v=-(N(u)v)^{\mathsf T}D\mathcal M(u)[f]N(u)v\dott
\end{equation}}
\argument{\cref{eq:disk:radial};
the fact that $(v\ne0)\implies(q-\Pi(v)q=\abs v^{-2}(v^{\mathsf T}q)v)$;
the fact that $\norm{D\mathcal M(u)}\le\kappa\tau$;
\cref{eq:disk:frame-bound}; the Cauchy--Schwarz inequality}{
that
\begin{equation}\llabel{eq:disk:perp}
 \abs{(N(u)q)^{\mathsf T}M_uDN(u)[f]v}
 \le A^2\abs v\blockparen{\kappa\tau\abs q+\norm{DN(u)}\abs{\Pi(v)q}}\dott
\end{equation}}
\argument{\cref{eq:normal-frame}; the fact that $g(u)=DP(u)^{\mathsf T}M_uDP(u)$;
the fact that $Z\blockparen{f,l}-Y\blockparen{f,l}=DN(u)[f]v$;
the fact that $Z\blockparen{b,q}-Y\blockparen{b,q}=DN(u)[b]v$}{
that
\begin{equation}\llabel{eq:disk:pair}
\begin{aligned}
 &\blockparen{f,l}^{\mathsf T}(Z^{\mathsf T}M_uZ-\operatorname{diag}(g(u),\mathrm{Id}_k))\blockparen{b,q}\\
 &\qquad=(Z\blockparen{f,l})^{\mathsf T}M_uDN(u)[b]v
 +(Y\blockparen{b,q})^{\mathsf T}M_uDN(u)[f]v\dott
\end{aligned}
\end{equation}}
\argument{\cref{eq:disk:metric-error,eq:disk:frame-bound,eq:disk:move-metric,eq:disk:tangent,eq:disk:perp,eq:disk:pair};
the fact that $\norm Z\le2A$;
the fact that $\norm{D\mathcal M(u)}\le\kappa\tau$;
Euclidean duality; the triangle inequality}{
that for all $H\in[10A^2(1+\kappa),\infty)$ it holds that
$\abs{\mathcal E_{u,v}\blockparen{b,q}}\le H\abs v(\norm{DN(u)[b]}+
\tau(\abs b+\abs q)+\norm{DN(u)}\abs{\Pi(v)q})$\dott}
\end{aproof}

\begin{athm}{setting}{set:disk}
Assume \cref{set:width}, let $K\in[1,\infty)$,
let $D=\blockset{z\in\R^k\colon\abs z<K+1}$,
let $e=\blockparen{\mathbf 1_{\blockset{1}}(i)}_{i=1}^k$,
let $\mathcal M=\mathsf M\circ P$,
let $G\colon U\to\R^{m\times m}$ satisfy for all $y\in U$ that
$G(y)=g(y)+\nabla a(y)Da(y)$,
let $\mathcal V=U\times(0,\infty)\times\R^m\times\R^k\times U$,
and let $\mathcal W\colon\mathcal V\to\R^d$,
$\Gamma\colon\mathcal V\to\R$, and $\mathcal R\colon\mathcal V\to\R^m$
satisfy for all $\xi=\blockparen{y,\lambda,p,z,u}\in\mathcal V$ that
\begin{equation}\llabel{eq:disk:jet}
\begin{gathered}
 \mathcal W(\xi)=\lambda^{-1}(P(u)-P(y)),\qquad
 \Gamma(\xi)=2^{-1}(1-\abs z^2-\mathcal W(\xi)^{\mathsf T}M_y\mathcal W(\xi)),\\
 \text{and}\qquad\mathcal R(\xi)=DP(y)^{\mathsf T}M_y\mathcal W(\xi)-\Gamma(\xi)p\ifnocf.
\end{gathered}
\end{equation}
\cfload[.]
\end{athm}

\begin{athm}{lemma}{nri:glorder:dual}
Assume \cref{set:disk} and let $\iota\colon U\times\R^k\times U\to\mathcal V$ satisfy
for all $y,u\in U$, $z\in\R^k$ that
$\iota(y,z,u)=\blockparen{y,a(y),\nabla a(y),z,u}$ \cfload.
Then there exist $H\in[1,\infty)$, an open $W\in\mathcal T$,
a definable $b\in C^2(W\times D,U)$, a definable $\theta\in C^2(W\times D,T)$,
and a definable $\Lambda\in C^2(W\times D,V)$ such that the following statements hold:
\begin{enumerate}[label=(\roman*),ref=\roman*]
\item\llabel{it:disk:root}
It holds for all $y\in W$, $z\in D$ that
\begin{equation}\llabel{nri:glorder:dualdef}
 \blockset{u\in U\colon(\abs{u-y}<a(y))\land(\mathcal R(\iota(y,z,u))=0)}
 =\blockset{b(y,z)}.
\end{equation}
\item\llabel{it:disk:simple}
It holds for all $y\in W$, $z\in D$ that $\det D_u\mathcal R(\iota(y,z,b(y,z)))\ne0$.
\item\llabel{it:disk:geometry}
It holds for all $y\in W$, $z\in D$ that
$\theta(y,z)=\blockparen{b(y,z),a(y)z}$ and $\Lambda(y,z)=\Phi(\theta(y,z))$.
\item\llabel{it:disk:invert}
It holds that $\theta$ and $\Lambda$ are injective.
\item\llabel{it:disk:open}
It holds that $\theta(W\times D)$ and $\Lambda(W\times D)$ are open.
\item\llabel{it:disk:inverse}
It holds that $\theta^{-1}\in C^2(\theta(W\times D),W\times D)$ and
$\Lambda^{-1}\in C^2(\Lambda(W\times D),W\times D)$.
\item\llabel{it:disk:condition}
It holds for all $y\in W$ that $\norm{G(y)}+\norm{(G(y))^{-1}}\le H$.
\item\llabel{it:disk:angular}
It holds for all $y\in W$, $z\in D$ that $b(y,z)=b(y,\abs z e)$.
\item\llabel{it:disk:sides}
It holds for all $y\in W$, $z\in D$ that
\begin{equation}\llabel{eq:disk:sides}
 (\abs z=1)\implies(b(y,z)=y)
 \quad\text{and}\quad
 \operatorname{sgn}(a(y)\abs z-a(b(y,z)))=\operatorname{sgn}(\abs z-1).
\end{equation}
\item\llabel{it:disk:est}
For all $\varepsilon\in(0,1)$ there exists $E\in\mathcal T$ with $E\subseteq W$
such that for all $y\in E$, $z\in D$ it holds that
\begin{equation}\llabel{eq:disk:est}
 (a(y))^{-1}\blockparen{\abs{b(y,z)-y}+\norm{D_zb(y,z)}}
 +\norm{D_yb(y,z)-\mathrm{Id}_m}
 +\abs{1-a(y)(a(b(y,z)))^{-1}}\le\varepsilon.
\end{equation}
\item\llabel{it:disk:cover}
There exists $E\in\mathcal T$ such that for all $u\in E$, $v\in\R^k$
with $\abs v\le K a(u)$ it holds that $\blockparen{u,v}\in\theta(W\times D)$.
\item\llabel{it:disk:type}
For all $E\in\mathcal T$, $\varepsilon\in(0,1)$ there exists $O\in\mathcal T$
such that for all $y\in W$, $z\in D$, $\blockparen{u,v}\in O\times\R^k$
with $\theta(y,z)=\blockparen{u,v}$ it holds that
\begin{equation}\llabel{eq:disk:type}
 y\in E\qquad\text{and}\qquad
 (a(u))^{-1}\abs{y-u}+\abs{z-(a(u))^{-1}v}\le\varepsilon.
\end{equation}
\end{enumerate}
\cfout
\end{athm}
\begin{aproof}
Throughout this proof let $\mathcal Z=\blockset{z\in\R^k\colon\abs z<K+2}$,
let $\mathcal P=\blockset{s\in\R^m\colon\abs s\le1}$,
let $\mathcal U=\blockset{y\in U\colon\delta(y)>2a(y)}$,
let $\mathcal Q=\blockset{s\in\R^m\colon\abs s<2}$,
let $f\colon\mathcal U\times\mathcal Z\times\mathcal Q\to\R^m$ and
$\mathfrak w\colon\mathcal U\times\mathcal Z\times\mathcal Q\to\R^d$ satisfy
for all $\blockparen{y,z,s}\in\mathcal U\times\mathcal Z\times\mathcal Q$ that
$f(y,z,s)=\mathcal R(\iota(y,z,y+a(y)s))$ and
$\mathfrak w(y,z,s)=\mathcal W(\iota(y,z,y+a(y)s))$%
\cfadd{def:uniform} \cfload.
\argument{\cref{lem:clearance};
the assumption that $a\circ B$ has clearance over $B$ on $\mathcal D$;
the assumption that for all $y\in U$ it holds that $\delta(y)=\dist(y,\R^m\backslash U)$}{
that $\mathcal U\in\mathcal T$, that $\mathcal U$ is open, and that for all
$y\in\mathcal U$, $s\in\mathcal Q$ it holds that $y+a(y)s\in U$\dott}
\argument{\cref{eq:disk:jet}; the chain rule;
the fact that $\mathcal U\times\mathcal Z\times\mathcal Q$ is open;
the fact that for all $y\in\mathcal U$, $s\in\mathcal Q$ it holds that $y+a(y)s\in U$;
the assumption that $a\in C^3(U,(0,\infty))$, $h\in C^3(U,\R^k)$, and $\mathcal M\in C^2(U,\R^{d\times d})$;
the fact that $a$, $P$, and $\mathcal M$ are definable}{
that $f$ and $\mathfrak w$ are definable and twice continuously differentiable\dott}
\argument{the assumption that $P\circ B\filterto{\mathcal D}0$;
the assumption that $h$ is Lipschitz continuous;
the fact that for all $y\in U$, $c\in\R^m$ it holds that $\abs{DP(y)c}\ge\abs c$;
\cref{eq:normal-frame,lem:clearance};
the assumption that $\mathsf M$ is continuous;
the extreme value theorem; Cramer's rule;
the fact that $Da=o_{\mathcal T}(1)$}{
that there exist $H\in[1,\infty)$ and an open $\mathfrak U\in\mathcal T$ with $\mathfrak U\subseteq\mathcal U$
such that for all $y\in \mathfrak U$ it holds that
\begin{equation}\llabel{eq:disk:coeff}
 \norm{DP(y)}+\norm{N(y)}+\norm{M_y}+\norm{(M_y)^{-1}}
 +\norm{(g(y))^{-1}}+\norm{G(y)}+\norm{(G(y))^{-1}}\le H\dott
\end{equation}}
\argument{\cref{lem:clearance,eq:disk:coeff};
the assumption that $\mathcal M\in C^2(U,\R^{d\times d})$;
the assumption that $a\in C^3(U,(0,\infty))$;
the fact that $Da=o_{\mathcal T}(1)$;
the fact that $DP|_{\mathfrak U}$, $N|_{\mathfrak U}$, and $\mathcal M|_{\mathfrak U}$ are bounded;
the mean value theorem}{
that for all $\varepsilon\in(0,1)$ there exists $E\in\mathcal T$ with $E\subseteq\mathfrak U$
such that for all $y\in E$, $s\in\mathcal P$, $u\in U$ with $u=y+a(y)s$ it holds that
\begin{equation}\llabel{eq:disk:small}
\begin{gathered}
 \norm{DP(u)-DP(y)}+\abs{1-a(u)(a(y))^{-1}}+\abs{\nabla a(u)}\\
 {}+a(y)\blockparen[\big]{\norm{D^2P(u)}+\norm{DN(u)}
 +\norm{D\mathcal M(u)}+\norm{\blockparen{\operatorname{Hess}a}(u)}}\le\varepsilon\dott
\end{gathered}
\end{equation}}
\argument{\cref{eq:disk:jet,eq:disk:coeff,eq:disk:small}; the chain rule;
the assumption that $h$ is Lipschitz continuous}{
that for all $y\in\mathfrak U$, $z\in\mathcal Z$, $s\in\mathcal P$ it holds that
\begin{equation}\llabel{eq:disk:jac}
 \begin{gathered}
 D_s f(y,z,s)=a(y)D_u\mathcal R(\iota(y,z,y+a(y)s))\\
 =\blockparen{DP(y)^{\mathsf T}+\nabla a(y)\mathfrak w(y,z,s)^{\mathsf T}}M_yDP(y+a(y)s)\dott
 \end{gathered}
\end{equation}}
\argument{\cref{eq:disk:jet,eq:disk:coeff,eq:disk:small};
the fact that for all $y\in\mathfrak U$, $z\in\mathcal Z$, $s\in\mathcal P$ it holds that
$D_s f(y,z,s)=a(y)D_u\mathcal R(\iota(y,z,y+a(y)s))$}{
that
\begin{equation}\llabel{eq:disk:jac-uniform}
 \blockparen{D_s f(y,z,s)-g(y)}_{\blockparen{y,z,s}\in\mathfrak U\times\mathcal Z\times\mathcal P}
 =o_{\mathcal T}(1)\dott
\end{equation}}
\argument{\cref{eq:disk:jac-uniform,eq:disk:coeff,eq:disk:small};
the fact that for all $y\in\mathfrak U$, $z\in\mathcal Z$ it holds that
$f(y,z,0)=2^{-1}(\abs z^2-1)\nabla a(y)$;
the fact that $\mathcal Z=\blockset{z\in\R^k\colon\abs z<K+2}$}{
that there exists an open $\mathfrak W\in\mathcal T$ with $\mathfrak W\subseteq \mathfrak U$ such that for all
$y\in \mathfrak W$, $z\in\mathcal Z$, $s\in\mathcal P$ it holds that
\begin{equation}\llabel{eq:disk:contraction}
 \abs{(g(y))^{-1}f(y,z,0)}\le1/4
 \quad\text{and}\quad
 \norm{\mathrm{Id}_m-(g(y))^{-1}D_sf(y,z,s)}\le1/2\dott
\end{equation}}
In the following let $\mathfrak T\colon \mathfrak W\times\mathcal Z\times\mathcal P\to\R^m$
satisfy for all $y\in \mathfrak W$, $z\in\mathcal Z$, $s\in\mathcal P$
that $\mathfrak T(y,z,s)=s-(g(y))^{-1}f(y,z,s)$ \cfload.
\argument{\cref{eq:disk:contraction}; the mean value theorem; the triangle inequality}{
that for all $y\in \mathfrak W$, $z\in\mathcal Z$, $s,t\in\mathcal P$ it holds that
\begin{equation}\llabel{eq:disk:contract-ball}
 \abs{\mathfrak T(y,z,s)-\mathfrak T(y,z,t)}\le\abs{s-t}/2
 \qquad\text{and}\qquad
 \abs{\mathfrak T(y,z,s)}\le1/4+\abs{s}/2<1\dott
\end{equation}}
\argument{\cref{eq:disk:coeff,eq:disk:contraction,eq:disk:contract-ball};
the fact that $\mathcal P$ is nonempty and compact;
the Banach fixed point theorem; the Neumann series theorem;
the fact that $\mathfrak W\times\mathcal Z\times\mathcal Q$ is open;
the fact that $\mathfrak W\subseteq\mathcal U$ and $\mathcal P\subseteq\mathcal Q$;
the fact that $f$ is definable and twice continuously differentiable;
the implicit function theorem}{
that there exists a definable $\psi\in C^2(\mathfrak W\times\mathcal Z,\R^m)$
such that for all $y\in \mathfrak W$, $z\in\mathcal Z$ it holds that
\begin{equation}\llabel{eq:disk:solution}
\begin{gathered}
 \blockset{s\in\mathcal P\colon s=s-(g(y))^{-1}f(y,z,s)}=\blockset{\psi(y,z)},\\
 \abs{\psi(y,z)}\le2\abs{(g(y))^{-1}f(y,z,0)}\le1/2,\\
 \text{and}\qquad\norm{(D_sf(y,z,\psi(y,z)))^{-1}}\le2H\dott
\end{gathered}
\end{equation}}
In the following let $\varphi\colon \mathfrak W\times\mathcal Z\to U$ satisfy for all
$y\in \mathfrak W$, $z\in\mathcal Z$ that $\varphi(y,z)=y+a(y)\psi(y,z)$ \cfload.
\argument{\cref{eq:disk:jet,eq:disk:solution};
the fact that for all $y\in\mathfrak U$, $z\in\mathcal Z$ it holds that
$f(y,z,0)=2^{-1}(\abs z^2-1)\nabla a(y)$;
the fact that $Da=o_{\mathcal T}(1)$}{
that $\psi=o_{\mathcal T}(1)$ and that
for all $y\in \mathfrak W$, $z\in\mathcal Z$ it holds that
$\varphi(y,z)=\varphi(y,\abs z e)$ and $(\abs z=1)\implies(\varphi(y,z)=y)$\dott}
\argument{\cref{eq:disk:jet}; the chain rule; the product rule;
the fact that for all $y\in\mathcal U$, $z\in\mathcal Z$, $s\in\mathcal Q$ it holds that
$\mathfrak w(y,z,s)=(a(y))^{-1}(P(y+a(y)s)-P(y))$}{
that for all $y\in\mathfrak U$, $z\in\mathcal Z$, $s\in\mathcal P$ it holds that
\begin{equation}\llabel{eq:disk:partial}
 \begin{gathered}
 a(y)D_y\mathfrak w(y,z,s)=DP(y+a(y)s)\blockparen{\mathrm{Id}_m+sDa(y)}\\
 {}-DP(y)-\mathfrak w(y,z,s)Da(y)\dott
 \end{gathered}
\end{equation}}
\argument{\cref{eq:disk:jet,eq:disk:coeff,eq:disk:small,eq:disk:partial};
the fact that $\blockparen{\abs{\mathfrak w(y,z,s)}}_{\blockparen{y,z,s}\in\mathfrak U\times\mathcal Z\times\mathcal P}=O_{\mathcal T}(1)$;
the fact that $\mathcal Z=\blockset{z\in\R^k\colon\abs z<K+2}$;
the product rule}{
that $\blockparen{a(y)D_y f(y,z,s)}_{\blockparen{y,z,s}\in\mathfrak U\times\mathcal Z\times\mathcal P}
=o_{\mathcal T}(1)$ and that for all $y\in\mathfrak U$, $z\in\mathcal Z$, $s\in\mathcal P$
it holds that $D_z f(y,z,s)=\nabla a(y)z^{\mathsf T}$\dott}
\argument{\cref{eq:disk:solution};
the fact that for all $y\in\mathfrak W$, $z\in\mathcal Z$ it holds that $f(y,z,\psi(y,z))=0$;
the fact that $\blockparen{a(y)D_yf(y,z,s)}_{\blockparen{y,z,s}\in\mathfrak U\times\mathcal Z\times\mathcal P}=o_{\mathcal T}(1)$;
the fact that for all $y\in\mathfrak U$, $z\in\mathcal Z$, $s\in\mathcal P$
it holds that $D_z f(y,z,s)=\nabla a(y)z^{\mathsf T}$;
the fact that $Da=o_{\mathcal T}(1)$; the fact that $\mathcal Z$ is bounded;
the fact that for all $y\in\mathfrak W$, $z\in\mathcal Z$ it holds that $\varphi(y,z)=y+a(y)\psi(y,z)$;
the chain rule}{
that
\begin{equation}\llabel{eq:disk:varphi}
 \blockparen{\norm{D_y\varphi(y,z)-\mathrm{Id}_m}
 +(a(y))^{-1}\norm{D_z\varphi(y,z)}}_{\blockparen{y,z}\in\mathfrak W\times\mathcal Z}
 =o_{\mathcal T}(1)\dott
\end{equation}}
In the following let $Y=\blockset{\blockparen{y,v}\in \mathfrak W\times\R^k\colon\abs v<(K+2)a(y)}$
and let $l\colon Y\to U$ satisfy for all $\blockparen{y,v}\in Y$ that
$l(y,v)=\varphi(y,(a(y))^{-1}v)$ \cfload.
\argument{\cref{eq:disk:small,eq:disk:varphi};
the fact that $\psi=o_{\mathcal T}(1)$;
the fact that for all $y\in\mathfrak W$, $z\in\mathcal Z$ it holds that
$\varphi(y,z)=y+a(y)\psi(y,z)$ and
$D_yl(y,a(y)z)=D_y\varphi(y,z)-(a(y))^{-1}D_z\varphi(y,z)zDa(y)$}{
that there exists an open $\mathfrak Y\in\mathcal T$ with $\mathfrak Y\subseteq \mathfrak W$
such that for all $y\in \mathfrak Y$, $z\in\mathcal Z$ it holds that
\begin{equation}\llabel{eq:disk:fixed}
 \abs{\varphi(y,z)-y}<a(y)/16,\quad
 \norm{D_yl(y,a(y)z)-\mathrm{Id}_m}<1/2,\quad\text{and}\quad
 \abs{1-a(y)(a(\varphi(y,z)))^{-1}}<1/4\dott
\end{equation}}
\argument{\cref{eq:disk:small,eq:disk:varphi};
the chain rule; the quotient rule;
the fact that for all $y\in\mathfrak Y$, $z\in\mathcal Z$ it holds that $\abs{\varphi(y,z)-y}\le a(y)$}{
that for all $\varepsilon\in(0,1)$ there exists $E\in\mathcal T$ with $E\subseteq\mathfrak Y$
such that for all $y\in E$, $R\in[0,K+1]$, $u\in U$ with $u=\varphi(y,Re)$ it holds that
\begin{equation}\llabel{eq:disk:ratio}
 \begin{gathered}
 \partial_R\blockbracket{a(y)R(a(\varphi(y,Re)))^{-1}}
 =a(y)(a(u))^{-1}-a(y)R(a(u))^{-2}Da(u)D_z\varphi(y,Re)e\\
 \text{and}\qquad
 \abs[\big]{\partial_R\blockbracket{a(y)R(a(\varphi(y,Re)))^{-1}}-1}\le\varepsilon\dott
 \end{gathered}
\end{equation}}
\argument{\cref{lem:clearance,eq:disk:fixed,eq:disk:ratio};
the fact that for all $y,u\in U$ it holds that $\abs{\delta(y)-\delta(u)}\le\abs{y-u}$;
the assumption that $\blockset{\blockparen{u,v}\in U\times\R^k\colon\abs v<\eta\delta(u)}\subseteq T$}{
that there exists an open $W\in\mathcal T$ with $W\subseteq \mathfrak Y$ such that
for all $y\in W$, $z\in D$, $R\in[0,K+1]$, $u\in\R^m$ with $\abs{u-y}\le a(y)$ it holds that
\begin{equation}\llabel{eq:disk:reserve}
\begin{gathered}
 u\in \mathfrak Y,\qquad (K+1)a(y)<(K+2)a(u),\qquad
 \blockparen{\varphi(y,z),a(y)z}\in T,\\
 \text{and}\qquad\partial_R\blockbracket{a(y)R(a(\varphi(y,Re)))^{-1}}>1/2\dott
\end{gathered}
\end{equation}}
In the following let $b=\varphi|_{W\times D}$,
let $\theta\colon W\times D\to T$ satisfy for all $y\in W$, $z\in D$
that $\theta(y,z)=\blockparen{b(y,z),a(y)z}$, and let $\Lambda=\Phi\circ\theta$ \cfload.
\argument{\cref{eq:disk:solution,eq:disk:jac,eq:disk:reserve};
the fact that for all $y\in\mathfrak W$, $z\in\mathcal Z$, $s\in\mathcal P$
it holds that $f(y,z,s)=\mathcal R(\iota(y,z,y+a(y)s))$;
the fact that for all $y\in\mathfrak W$, $z\in\mathcal Z$ it holds that
$\varphi(y,z)=\varphi(y,\abs z e)$ and $(\abs z=1)\implies(\varphi(y,z)=y)$;
the mean value theorem}{
that for all $y\in W$, $z\in D$ it holds that
$\blockset{u\in U\colon(\abs{u-y}<a(y))\land(\mathcal R(\iota(y,z,u))=0)}=\blockset{b(y,z)}$,
$\det D_u\mathcal R(\iota(y,z,b(y,z)))\ne0$, and
$\operatorname{sgn}(a(y)\abs z-a(b(y,z)))=\operatorname{sgn}(\abs z-1)$\dott}
In the following let $\mu,\mu'\in W$, $\varrho,\varrho'\in D$ satisfy
$\theta(\mu,\varrho)=\theta(\mu',\varrho')$ and $a(\mu)\ge a(\mu')$ and let $v=a(\mu)\varrho$ \cfload.
\argument{\cref{eq:disk:fixed,eq:disk:reserve};
the fact that $l(\mu,v)=l(\mu',v)$;
the fact that $v=a(\mu')\varrho'$;
the triangle inequality}{
that $\abs{\mu-\mu'}\le a(\mu)/8$ and that for all $u\in\R^m$ with
$\abs{u-\mu}\le a(\mu)$ it holds that $\blockparen{u,v}\in Y$ and
$\norm{\mathrm{Id}_m-D_yl(u,v)}\le1/2$\dott}
\argument{the mean value theorem;
the fact that $\abs{\mu-\mu'}\le a(\mu)/8$;
the fact that $l(\mu,v)=l(\mu',v)$;
the fact that for all $u\in\R^m$ with $\abs{u-\mu}\le a(\mu)$ it holds that
$\norm{\mathrm{Id}_m-D_yl(u,v)}\le1/2$}{
that $\abs{\mu-\mu'}\le\abs{\mu-\mu'}/2$, $\mu=\mu'$, and $\varrho=\varrho'$\dott}
\argument{the fact that for all $\mu,\mu'\in W$, $\varrho,\varrho'\in D$ with
$\theta(\mu,\varrho)=\theta(\mu',\varrho')$ and $a(\mu)\ge a(\mu')$ it holds that
$\mu=\mu'$ and $\varrho=\varrho'$;
the fact that for all $\mu,\mu'\in W$ it holds that
$(a(\mu)\ge a(\mu'))\lor(a(\mu')\ge a(\mu))$}{
that $\theta$ is injective\dott}
\argument{\cref{eq:disk:fixed,eq:disk:reserve};
the fact that $b=\varphi|_{W\times D}$ and $\Lambda=\Phi\circ\theta$;
the fact that $\psi$ is definable and twice continuously differentiable;
the fact that for all $y\in W$, $z\in D$ it holds that
$\varphi(y,z)=y+a(y)\psi(y,z)$ and $\theta(y,z)=\blockparen{l(y,a(y)z),a(y)z}$;
the fact that $a$ and $\Phi$ are definable and twice continuously differentiable;
the chain rule; the determinant formula for block triangular matrices; the Neumann series theorem}{
that $b$, $\theta$, and $\Lambda$ are definable and twice continuously differentiable
and that for all $y\in W$, $z\in D$ it holds that
\begin{equation}\llabel{eq:disk:jacobian}
 \det D\theta(y,z)=(a(y))^k\det D_y l(y,a(y)z)\ne0\dott
\end{equation}}
\argument{\cref{eq:disk:jacobian}; the fact that $\theta$ is injective;
the fact that $\theta$ and $\Lambda$ are twice continuously differentiable;
the fact that $\Lambda=\Phi\circ\theta$; the chain rule;
the assumption that $\Phi$ is bijective; the assumption that $\Phi^{-1}\in C^1(V,T)$;
the fact that $\Phi\in C^2(T,V)$; the inverse function theorem}{
that $\theta(W\times D)$ and $\Lambda(W\times D)$ are open, that $\Lambda$ is injective,
that $\theta^{-1}\in C^2(\theta(W\times D),W\times D)$,
and that $\Lambda^{-1}\in C^2(\Lambda(W\times D),W\times D)$\dott}
\argument{\cref{eq:disk:small,eq:disk:varphi};
the fact that $\psi=o_{\mathcal T}(1)$;
the fact that for all $y\in W$, $z\in D$ it holds that $b(y,z)=y+a(y)\psi(y,z)$}{
that
\begin{equation}\llabel{eq:disk:uniform-base}
 \blockparen{(a(y))^{-1}\blockparen{\abs{b(y,z)-y}+\norm{D_zb(y,z)}}
 +\norm{D_yb(y,z)-\mathrm{Id}_m}
 +\abs{1-a(y)(a(b(y,z)))^{-1}}}_{\blockparen{y,z}\in W\times D}=o_{\mathcal T}(1)\dott
\end{equation}}
\argument{\cref{eq:disk:uniform-base};
\cref{eq:disk:fixed}; the fact that $D=\blockset{z\in\R^k\colon\abs z<K+1}$;
\cref{lem:clearance}}{
that for all $E\in\mathcal T$, $\varepsilon\in(0,1)$ there exists $O\in\mathcal T$
such that for all $y\in W$, $z\in D$ with $b(y,z)\in O$ it holds that
$y\in E$ and $(a(b(y,z)))^{-1}\abs{y-b(y,z)}
+\abs{z-(a(b(y,z)))^{-1}a(y)z}\le\varepsilon$\dott}
\argument{\cref{lem:clearance,eq:disk:reserve};
the fact that $W\in\mathcal T$}{
that there exists $\mathfrak X\in\mathcal T$ with $\mathfrak X\subseteq W$ such that for all
$u'\in \mathfrak X$, $y\in\R^m$ with $\abs{y-u'}\le a(u')/4$ it holds that
$y\in W$ and $K a(u')<(K+1)a(y)$\dott}
In the following let $u'\in \mathfrak X$, $v'\in\R^k$ satisfy $\abs{v'}\le K a(u')$ and
let $A=\blockset{y\in\R^m\colon\abs{y-u'}\le a(u')/4}$ \cfload.
\argument{\cref{eq:disk:fixed};
the fact that for all $y\in A$ it holds that $y\in W$ and $\abs{v'}<(K+1)a(y)$;
the mean value theorem}{
that for all $y,y'\in A$ it holds that
$\abs{(y-l(y,v'))-(y'-l(y',v'))}\le\abs{y-y'}/2$
and $\abs{y-l(y,v')}\le a(u')/16+\abs{y-u'}/2<a(u')/4$\dott}
\argument{the Banach fixed point theorem; the fact that $A$ is nonempty and compact;
the fact that for all $y,y'\in A$ it holds that $u'+y-l(y,v')\in A$ and
$\abs{(y-l(y,v'))-(y'-l(y',v'))}\le\abs{y-y'}/2$}{
that there exists $y'\in A$ such that $l(y',v')=u'$ and
$\theta(y',(a(y'))^{-1}v')=\blockparen{u',v'}$\dott}
\end{aproof}

\begin{athm}{setting}{set:anchored}
Assume \cref{set:disk}, let $W\in\mathcal T$ be open,
let $b\in C^2(W\times D,U)$ be definable,
let $\xi\colon W\times D\to\mathcal V$ and
$\theta\colon W\times D\to T$ satisfy for all $y\in W$, $z\in D$ that
\begin{equation}\llabel{eq:disk:lift}
 \xi(y,z)=\blockparen{y,a(y),\nabla a(y),z,b(y,z)}
 \qquad\text{and}\qquad
 \theta(y,z)=\blockparen{b(y,z),a(y)z},
\end{equation}
assume for all $y\in W$, $z\in D$ that $\det D_u\mathcal R(\xi(y,z))\ne0$ and
\begin{equation}\llabel{eq:disk:branch}
 \blockset{u\in U\colon(\abs{u-y}<a(y))\land(\mathcal R(y,a(y),\nabla a(y),z,u)=0)}
 =\blockset{b(y,z)},
\end{equation}
let $\Lambda=\Phi\circ\theta$,
assume that $\theta$ and $\Lambda$ are injective,
assume that $\theta(W\times D)$ and $\Lambda(W\times D)$ are open,
assume $\theta^{-1}\in C^2(\theta(W\times D),W\times D)$ and
$\Lambda^{-1}\in C^2(\Lambda(W\times D),W\times D)$,
assume $\sup_{y\in W}(\norm{G(y)}+\norm{(G(y))^{-1}})<\infty$,
assume for all $y\in W$, $z\in D$ that
\begin{equation}\llabel{eq:disk:anchor}
 (\abs z=1)\implies(b(y,z)=y)\qquad\text{and}\qquad
 \operatorname{sgn}(a(y)\abs z-a(b(y,z)))=\operatorname{sgn}(\abs z-1),
\end{equation}
assume $\exists\,E\in\mathcal T\ \forall\,u\in E\ \forall\,v\in\R^k\colon
(\abs v\le K a(u))\implies(\blockparen{u,v}\in\theta(W\times D))$,
assume for all $E\in\mathcal T$, $\varepsilon\in(0,1)$ that
\begin{equation}\llabel{eq:disk:transfer}
\begin{gathered}
 \exists\,O\in\mathcal T\ \forall\,y\in W\ \forall\,z\in D\colon (b(y,z)\in O)\\
 \implies\blockparen[\big]{(y\in E)\land
 ((a(b(y,z)))^{-1}\abs{y-b(y,z)}+\abs{z-(a(b(y,z)))^{-1}a(y)z}\le\varepsilon)},
\end{gathered}
\end{equation}
let $\mathcal O=\Lambda^{-1}(\Omega)$, let $H=F_{\rm phys}\circ(\Lambda|_{\mathcal O})$,
let $I=(-K-1,K+1)$, and let $\zeta\colon W\times I\to U\times\R$
satisfy for all $y\in W$, $R\in I$ that $\zeta(y,R)=\blockparen{b(y,Re),a(y)R}$%
\cfadd{definition:definable-function} \cfload.
\end{athm}

\begin{athm}{lemma}{lem:disk-jet}
Assume \cref{set:anchored},
for every $y\in U$, $\lambda\in(0,\infty)$, $p\in\R^m$, $z\in\R^k$ let
$\mathcal B_{y,\lambda,p,z}=\blockset{v\in U\colon
(\abs{v-y}<\lambda)\land(\mathcal R(y,\lambda,p,z,v)=0)}$,
let $\mathcal A\subseteq\mathcal V$ satisfy
\begin{equation}\llabel{eq:disk:parameter}
 \mathcal A=\blockset{\blockparen{y,\lambda,p,z,u}\in\mathcal V\colon
 (\det D_u\mathcal R(y,\lambda,p,z,u)\ne0)\land
 (\mathcal B_{y,\lambda,p,z}=\blockset{u})},
\end{equation}
let $Y\colon\mathcal V\to\R^d$ satisfy for all
$\nu=\blockparen{y,\lambda,p,z,u}\in\mathcal V$ that $Y(\nu)=P(u)+\lambda N(u)z$,
let $\mathcal E=\mathcal A\cap Y^{-1}(\Omega)$, let $f=F_{\rm phys}\circ(Y|_{Y^{-1}(\Omega)})$,
and for every $\nu=\blockparen{y,\lambda,p,z,u}\in\mathcal E$, $S\in\R^{m\times m}$ let
$\mathcal L_{\nu,S}\colon\R^m\times\R^k\to\R^{2m+1+k}$ and
$Q_{\nu,S}\colon\R^m\times\R^k\to\R^{3m+1+k}$
satisfy for all $c\in\R^m$, $Z\in\R^k$ that
\begin{equation}\llabel{eq:disk:parameter-row}
\begin{gathered}
 \mathcal L_{\nu,S}(c,Z)=\blockparen{c,p^{\mathsf T}c,Sc,Z}\\
 \text{and}\qquad Q_{\nu,S}(c,Z)=\blockparen[\big]{\mathcal L_{\nu,S}(c,Z),
 -(D_u\mathcal R(\nu))^{-1} D_{y,\lambda,p,z}\mathcal R(\nu)\mathcal L_{\nu,S}(c,Z)}\ifnocf.
\end{gathered}
\end{equation}
\cfload[.]
Then the following statements hold:
\begin{enumerate}[label=(\roman*),ref=\roman*]
\item\llabel{it:disk:family}
It holds that $\mathcal A$ and $\mathcal E$ are definable.
\item\llabel{it:disk:data}
It holds that
$\blockset{\blockparen{\nu,S,f(\nu),Df(\nu)Q_{\nu,S}}\colon
\nu\in\mathcal E,\ S\in\R^{m\times m}}$ is definable.
\item\llabel{it:disk:admissible}
It holds for all $y\in W$, $z\in D$ that $\xi(y,z)\in\mathcal A$ and
$(\blockparen{y,z}\in\mathcal O)\Leftrightarrow(\xi(y,z)\in\mathcal E)$.
\item\llabel{it:disk:jet}
It holds for all $\blockparen{y,z}\in\mathcal O$, $S\in\R^{m\times m}$
with $S=\blockparen{\operatorname{Hess}a}(y)$ that
\begin{equation}\llabel{eq:disk:data}
 H(y,z)=f(\xi(y,z))\qquad\text{and}\qquad
 DH(y,z)=Df(\xi(y,z))Q_{\xi(y,z),S}.
\end{equation}
\end{enumerate}
\cfout
\end{athm}
\begin{aproof}
\argument{\cref{eq:disk:jet,eq:disk:parameter,eq:disk:parameter-row};
the assumption that $h$, $N$, $\mathsf M$, $F_{\rm phys}$, and $\Omega$ are definable;
the fact that $P$ and $\mathcal M$ are definable;
the fact that $D\mathcal R$ and $Df$ are definable;
Cramer's rule}{
that $\mathcal A$ and $\mathcal E$ are definable and that
$\blockset{\blockparen{\nu,S,f(\nu),Df(\nu)Q_{\nu,S}}\colon
\nu\in\mathcal E,\ S\in\R^{m\times m}}$ is definable\dott}
\argument{\cref{eq:disk:lift,eq:disk:branch,eq:disk:parameter};
the assumption that for all $y\in W$, $z\in D$ it holds that
$\det D_u\mathcal R(\xi(y,z))\ne0$;
the fact that $Y\circ\xi=\Lambda$}{
that $\xi(W\times D)\subseteq\mathcal A$, $\xi^{-1}(\mathcal E)=\mathcal O$, and
$H=f\circ(\xi|_{\mathcal O})$\dott}
In the following let $\blockparen{y,z}\in\mathcal O$,
let $\nu=\xi(y,z)$, and let $S=\blockparen{\operatorname{Hess}a}(y)$ \cfload.
\argument{\cref{eq:disk:lift,eq:disk:branch,eq:disk:parameter-row};
the fact that $\mathcal R\circ\xi=0$; the chain rule}{
that $D_u\mathcal R(\nu)Db(y,z)=-D_{y,\lambda,p,z}\mathcal R(\nu)\mathcal L_{\nu,S}$\dott}
\argument{the fact that $D_u\mathcal R(\nu)Db(y,z)=-D_{y,\lambda,p,z}\mathcal R(\nu)\mathcal L_{\nu,S}$;
the assumption that $\det D_u\mathcal R(\nu)\ne0$;
\cref{eq:disk:lift,eq:disk:parameter-row}; the fact that $H=f\circ(\xi|_{\mathcal O})$;
the chain rule}{
that $D\xi(y,z)=Q_{\nu,S}$ and $DH(y,z)=Df(\nu)Q_{\nu,S}$\dott}
\end{aproof}

\begin{athm}{lemma}{lem:disk-metric}
Assume \cref{set:anchored}, for every $y\in W$ let
$\mathfrak L_y=\operatorname{diag}((a(y))^{-1}\mathrm{Id}_m,(a(y))^{-2}\mathrm{Id}_k)$
and let $\mathfrak G_y=\operatorname{diag}(G(y),(a(y))^2\mathrm{Id}_k)$,
for every $y\in W$, $z\in D$ let
$\mathfrak B_{y,z}=D\theta(y,z)^{\mathsf T}\operatorname{diag}(g(b(y,z)),\mathrm{Id}_k)D\theta(y,z)$,
and for every $\blockparen{y,z}\in\mathcal O$ let
$\mathfrak M_{y,z}=D\Lambda(y,z)^{\mathsf T}\mathsf M(\Lambda(y,z))D\Lambda(y,z)$ \cfload.
Then there exist $l\in\N$, $\kappa\in[1,\infty)$, an open $E\in\mathcal T$, and a
bounded definable $j\in C^2(E,\R^l)$ with $E\subseteq W$ such that
for all $\varepsilon\in(0,1)$ there exists $O\in\mathcal T$ with $O\subseteq E$
such that for all $y\in O$, $c\in\R^m$, $Z\in\R^k$ the following statements hold:
\begin{enumerate}[label=(\roman*),ref=\roman*]
\item\llabel{it:disk:product}
It holds for all $z\in D$ that
$\abs{\mathfrak L_y(\mathfrak B_{y,z}-\mathfrak G_y)\blockparen{c,Z}}
\le\kappa\abs{Dj(y)c}+\varepsilon\abs Z$.
\item\llabel{it:disk:physical}
It holds for all $z\in D$ with $\blockparen{y,z}\in\mathcal O$ that
$\abs{\mathfrak L_y(\mathfrak M_{y,z}-\mathfrak G_y)\blockparen{c,Z}}
\le\kappa\abs{Dj(y)c}+\varepsilon\abs Z$.
\end{enumerate}
\cfout
\end{athm}
\begin{aproof}
Throughout this proof let $w=\mathcal W\circ\xi$, let $\gamma=\Gamma\circ\xi$,
let $v\colon W\times D\to\R^{d+k}$,
$\mathfrak t\colon W\times D\times\R^m\times\R^k\to\R^m$, and
$\mathfrak z\colon W\times D\times\R^m\times\R^k\to\R^k$ satisfy
for all $y\in W$, $z\in D$, $c\in\R^m$, $Z\in\R^k$ that
$v(y,z)=\blockparen{w(y,z),z}$, $\mathfrak t(y,z,c,Z)=Db(y,z)\blockparen{c,Z}$,
and $\mathfrak z(y,z,c,Z)=a(y)Z+zDa(y)c$\cfadd{def:uniform} \cfload.
\argument{\cref{nri:glorder:dual.it:disk:root,nri:glorder:dual.it:disk:est}
of \cref{nri:glorder:dual}}{
that there exist an open $\mathfrak V\in\mathcal T$ and a definable
$\varphi\in C^2(\mathfrak V\times D,U)$ such that
\begin{equation}\llabel{eq:disk:other-root}
 \begin{gathered}
 \forall\,y\in\mathfrak V\ \forall\,z\in D\colon
 \blockset{u\in U\colon(\abs{u-y}<a(y))\land(\mathcal R(y,a(y),\nabla a(y),z,u)=0)}
 =\blockset{\varphi(y,z)}\\
 \text{and}\qquad
 \forall\,\varepsilon\in(0,1)\ \exists\,F\in\mathcal T\colon(F\subseteq\mathfrak V)\land
 \big(\forall\,y\in F\ \forall\,z\in D\colon\\
 (a(y))^{-1}\blockparen{\abs{\varphi(y,z)-y}+\norm{D_z\varphi(y,z)}}
 +\norm{D_y\varphi(y,z)-\mathrm{Id}_m}\le\varepsilon\big)\dott
 \end{gathered}
\end{equation}}
\argument{\cref{eq:disk:other-root,eq:disk:branch,lem:clearance};
the assumption that $W\in\mathcal T$; the assumption that $W$ is open;
the fact that $\mathfrak V$ and $D$ are open;
the fact that $b$ and $\varphi$ are differentiable}{
that $W\cap\mathfrak V\in\mathcal T$ and that for all $y\in W\cap\mathfrak V$, $z\in D$
it holds that $b(y,z)=\varphi(y,z)$ and $Db(y,z)=D\varphi(y,z)$\dott}
\argument{\cref{eq:disk:other-root,lem:clearance};
the fact that $W\cap\mathfrak V\in\mathcal T$;
the fact that for all $y\in W\cap\mathfrak V$, $z\in D$ it holds that
$b(y,z)=\varphi(y,z)$ and $Db(y,z)=D\varphi(y,z)$;
the assumption that $h$ is Lipschitz continuous;
the assumption that $P\circ B\filterto{\mathcal D}0$; \cref{eq:normal-frame};
the assumption that $\mathsf M$ is continuous;
the assumption that for all $v'\in\mathbb B$ it holds that $\mathsf M(v')$ is positive definite}{
that
\begin{equation}\llabel{eq:disk:late}
\begin{gathered}
 \blockparen{\begin{gathered}
 \norm{D_y b(y,z)-\mathrm{Id}_m}+(a(y))^{-1}\norm{D_zb(y,z)}
 +(a(y))^{-1}\abs{b(y,z)-y}\\
 {}+\abs{\nabla a(y)}+a(y)\norm{DN(b(y,z))}+a(y)\weightchi(y)
 \end{gathered}}_{\blockparen{y,z}\in W\times D}=o_{\mathcal T}(1)\\
 \text{and}\qquad
 \blockparen{\norm{M_y}+\norm{M_{b(y,z)}}+\norm{N(b(y,z))}+\norm{DP(b(y,z))}+\norm{DP(y)}}_{\blockparen{y,z}\in W\times D}
 =O_{\mathcal T}(1)\dott
\end{gathered}
\end{equation}}
\argument{\cref{eq:disk:jet,eq:disk:late,lem:clearance};
the fact that for all $y\in W$, $z\in D$ it holds that $(a(y)) D_y w(y,z)=DP(b(y,z))D_y b(y,z)-(DP(y))-w(y,z) (\nabla a(y))^{\mathsf T}$;
the fact that for all $y\in W$, $z\in D$ it holds that $(a(y)) D_z w(y,z)=DP(b(y,z))D_z b(y,z)$;
the mean value theorem; the chain rule}{
that
\begin{equation}\llabel{eq:disk:small-w}
\blockparen{\abs{w(y,z)}+a(y)\norm{D_yw(y,z)}+\norm{D_zw(y,z)}
 +\norm{D_z(N\circ b)(y,z)}}_{\blockparen{y,z}\in W\times D}=o_{\mathcal T}(1)\dott
\end{equation}}
\argument{\cref{eq:disk:late,eq:disk:small-w,lem:family};
the fact that $D$ is bounded; the fact that $W\in\mathcal T$}{
that there exists an open $O\in\mathcal T$ with $O\subseteq W$ and
$\sup_{\blockparen{y,z}\in O\times D}\blockparen{\abs{w(y,z)}+\norm{N(b(y,z))}}<\infty$
such that for all $y\in O$, $z\in D$ it holds that $\abs{\nabla a(y)}\le1$ and
$\norm{D_z w(y,z)}+\norm{D_z(N\circ b)(y,z)}\le1$\dott}
In the following let $\mathfrak d=d(k+1)$, for every $\nu\in\N\cap[1,k]$ let
$\mathfrak u_\nu=\blockparen{\mathbf 1_{\blockset{\nu}}(h')}_{h'=1}^k$, and let
$F\colon O\times D\to\R^{\mathfrak d}$ satisfy for all $y\in O$, $z\in D$ that
$F(y,z)=\blockparen{w(y,z),\blockparen{N(b(y,z))\mathfrak u_\nu}_{\nu=1}^k}$ \cfload.
\argument{the fact that for all $y\in O$, $z\in D$ it holds that
$F(y,z)=\blockparen{w(y,z),\blockparen{N(b(y,z))\mathfrak u_\nu}_{\nu=1}^k}$;
the fact that for all $\Xi\in\R^{d\times k}$ it holds that
$\norm{\Xi}^2\le\sum_{\nu=1}^k\abs{\Xi\mathfrak u_\nu}^2\le k\norm{\Xi}^2$;
the fact that $w$ and $N\circ b$ are definable and continuously differentiable;
the fact that $D$ is nonempty, bounded, and definable;
the fact that for all $y\in O$, $z\in D$ it holds that $\abs{\nabla a(y)}\le1$ and
$\norm{D_z w(y,z)}+\norm{D_z(N\circ b)(y,z)}\le1$;
the fact that $w|_{O\times D}$ and $(N\circ b)|_{O\times D}$ are bounded}{
that $F$ is bounded, definable, and continuously differentiable and that
for all $y\in O$, $z\in D$, $c\in\R^m$ it holds that
\begin{equation}\llabel{eq:disk:stacked}
 \norm{D_zF(y,z)}\le(k+1)^{1/2}\qquad\text{and}\qquad
 \abs{D_yw(y,z)c}+\norm{D_y(N\circ b)(y,z)[c]}\le2\abs{D_yF(y,z)c}\dott
\end{equation}}
\argument{\cref{lem:rows,eq:disk:stacked};
the fact that $\blockset{F'\in\mathcal T\colon F'\subseteq O}$ is a complete open family on $O$;
the fact that $O$ is open and definable;
the fact that $D$ is nonempty, open, bounded, and definable;
the fact that $F$ is bounded, definable, and continuously differentiable;
the fact that for all $y\in O$ it holds that $\abs{\nabla a(y)}\le1$;
the fact that $(k+1)^{1/2}\ge1$}{
that there exist $i\in\N$, $\tau\in(0,\infty)$, an open $E\in\mathcal T$, and a
bounded definable $f\in C^2(E,\R^i)$ with $E\subseteq O$ and $\tau=8m(k+1)d^{1/2}$ such that for all
$y\in E$, $z\in D$, $c\in\R^m$ it holds that
\begin{equation}\llabel{eq:disk:selection}
 \abs{\nabla a(y)}\le1\qquad\text{and}\qquad
 \abs{D_yw(y,z)c}+\norm{D_y(N\circ b)(y,z)[c]}\le\tau\abs{Df(y)c}\dott
\end{equation}}
In the following let $\mathfrak X=E\times D\times\R^m\times\R^k$, let $l=i+dm+2m$, and let $j\colon E\to\R^l$ satisfy
for all $y\in E$ that
$j(y)=\blockparen{f(y),\blockparen{\blockparen{\partial_\nu P_\mu(y)}_{\nu=1}^m}_{\mu=1}^d,
\nabla a(y),\weightmap(y)}$ \cfload.
\argument{\cref{eq:disk:selection,eq:disk:small-w,eq:disk:late};
\cref{lem:weight.it:weight-speed} of \cref{lem:weight};
the assumption that $h$ is Lipschitz continuous;
the fact that for all $y\in E$ it holds that $\abs{\weightmap(y)}=\abs{y}^\beta\le1$;
the fact that $0\notin U$; the chain rule; the triangle inequality}{
that $j$ is bounded and definable,
that $j\in C^2(E,\R^l)$, and that
\begin{equation}\llabel{eq:disk:source}
\begin{gathered}
 \blockparen{\begin{gathered}
 \weightchi(y)\abs c+\norm{D(DP)(y)[c]}+\abs{\blockparen{\operatorname{Hess}a}(y)c}\\
 {}+\abs{Dw(y,z)\blockparen{c,Z}}+\norm{DN(b(y,z))[\mathfrak t(y,z,c,Z)]}
 \end{gathered}}_{\blockparen{y,z,c,Z}\in\mathfrak X}\\
 =O_{\mathcal T}\blockparen{\blockparen{\abs{Dj(y)c}}_{\blockparen{y,z,c,Z}\in\mathfrak X}}
 +o_{\mathcal T}\blockparen{\blockparen{\abs Z}_{\blockparen{y,z,c,Z}\in\mathfrak X}}\dott
\end{gathered}
\end{equation}}
In the following let $\mathcal A\colon E\to\R^{(d+k)\times(d+k)}$,
let $\mathcal Q\colon E\times D\to\R^{(d+k)\times m}$, and let
$\mathfrak S,\mathfrak R\colon E\times D\to\R^{m\times m}$ satisfy for all
$y\in E$, $z\in D$, $\nu\in\R^m$ that
\begin{equation}\llabel{eq:disk:remainder}
\begin{gathered}
 \mathcal A(y)=\operatorname{diag}(M_y,\mathrm{Id}_k),\qquad
 \mathcal Q(y,z)=\binom{DP(y)}0+v(y,z)Da(y),\\
 \mathfrak S(y,z)=\gamma(y,z)\blockparen{\operatorname{Hess}a}(y)
 -\textstyle\sum_{\mu=1}^d(M_y w(y,z))_\mu\blockparen{\operatorname{Hess}P_\mu}(y),\\
 \text{and}\qquad \mathfrak R(y,z) \nu=-(DP(y))^{\mathsf T}D\mathcal M(y)[\nu]w(y,z)-2^{-1}(\nabla a(y))(w(y,z)^{\mathsf T}D\mathcal M(y)[\nu]w(y,z))\ifnocf.
\end{gathered}
\end{equation}
\cfload[.]
\argument{\cref{eq:disk:lift,eq:disk:branch,eq:disk:jet};
the fact that for all $y\in E$ it holds that $G(y)=(DP(y))^{\mathsf T}M_y (DP(y))+(\nabla a(y)) (\nabla a(y))^{\mathsf T}$;
the fact that for all $y\in E$, $z\in D$ it holds that $\mathcal Q(y,z)=\binom{(DP(y))}{0}+v(y,z)(\nabla a(y))^{\mathsf T}$}{
that for all $y\in E$, $z\in D$ it holds that
\begin{equation}\llabel{eq:disk:orthogonal}
\begin{gathered}
 (DP(y))^{\mathsf T}M_yw(y,z)=\gamma(y,z)\nabla a(y),\\
 v(y,z)^{\mathsf T}\mathcal A(y)v(y,z)=1-2\gamma(y,z),\\
 \text{and}\qquad\mathcal Q(y,z)^{\mathsf T}\mathcal A(y)\mathcal Q(y,z)=G(y)\dott
\end{gathered}
\end{equation}}
\argument{\cref{eq:disk:orthogonal}; the product rule;
the fact that for all $y\in E$, $z\in D$ it holds that $D_z\blockparen{(y,z)\mapsto\nabla a(y)}=0$;
the fact that for all $y\in E$, $z\in D$ it holds that $D_z\blockparen{(y,z)\mapsto\mathcal A(y)}=0$}{
that for all $y\in E$, $z\in D$ it holds that $(DP(y))^{\mathsf T}M_yD_z w(y,z)=(\nabla a(y)) D_z\gamma(y,z)$,
$v(y,z)^{\mathsf T}\mathcal A(y) D_z v(y,z)=-D_z\gamma(y,z)$, and
$\mathcal Q(y,z)^{\mathsf T}\mathcal A(y) D_zv(y,z)=0$\dott}
\argument{\cref{eq:disk:orthogonal}; the product rule;
\cref{eq:disk:remainder}}{
that for all $y\in E$, $z\in D$, $c\in\R^m$, $Z\in\R^k$ it holds that
\begin{equation}\llabel{eq:disk:cancel}
\begin{gathered}
 \begin{aligned}
 (DP(y))^{\mathsf T}M_yD_yw(y,z)c
 &=\mathfrak S(y,z)c+\nabla a(y)D_y\gamma(y,z)c\\
 &\quad{}-(DP(y))^{\mathsf T}D\mathcal M(y)[c]w(y,z),
 \end{aligned}\\
 \text{and}\qquad
 v(y,z)^{\mathsf T}\mathcal A(y)D_yv(y,z)c
 =-D_y\gamma(y,z)c-2^{-1}w(y,z)^{\mathsf T}D\mathcal M(y)[c]w(y,z)\dott
\end{gathered}
\end{equation}}
\argument{\cref{eq:disk:remainder,eq:disk:cancel};
the fact that for all $y\in E$, $z\in D$ it holds that $\mathcal Q(y,z)=\binom{(DP(y))}{0}+v(y,z)(\nabla a(y))^{\mathsf T}$;
Schwarz's theorem}{
that for all $y\in E$, $z\in D$ it holds that $\mathcal Q(y,z)^{\mathsf T}\mathcal A(y) D_yv(y,z)=\mathfrak S(y,z)+\mathfrak R(y,z)$ and $\mathfrak S(y,z)=\mathfrak S(y,z)^{\mathsf T}$\dott}
In the following let $\mathfrak D\colon E\times D\to\R^{(d+k)\times(m+k)}$ satisfy
for all $y\in E$, $z\in D$ that
$\mathfrak D(y,z)=\blockparen{\mathcal Q(y,z)+a(y)D_y v(y,z),a(y)D_z v(y,z)}$ \cfload.
\argument{\cref{eq:disk:orthogonal}; the fact that for all $y\in E$, $z\in D$ it holds that $\mathcal Q(y,z)^{\mathsf T}\mathcal A(y) D_zv(y,z)=0$;
the fact that for all $y\in E$, $z\in D$ it holds that $\mathcal Q(y,z)^{\mathsf T}\mathcal A(y) D_yv(y,z)=\mathfrak S(y,z)+\mathfrak R(y,z)$;
the fact that for all $y\in E$, $z\in D$ it holds that $\mathfrak S(y,z)=\mathfrak S(y,z)^{\mathsf T}$;
the fact that for all $y\in E$, $z\in D$, $c\in \R^m$, $Z\in \R^k$ it holds that $Dv(y,z)\blockparen{c,Z}=\blockparen{Dw(y,z)\blockparen{c,Z},Z}$}{
that for all $y\in E$, $z\in D$, $c\in\R^m$, $Z\in\R^k$ it holds that
\begin{equation}\llabel{eq:disk:aux-rows}
\begin{gathered}
 \mathfrak L_y(\mathfrak D(y,z)^{\mathsf T}\mathcal A(y)\mathfrak D(y,z)-\mathfrak G_y)\blockparen{c,Z}\\
 =\begin{pmatrix}
  \begin{gathered}
  (2\mathfrak S(y,z)+\mathfrak R(y,z)+\mathfrak R(y,z)^{\mathsf T})c\\
  {}+a(y)D_yw(y,z)^{\mathsf T}M_yDw(y,z)\blockparen{c,Z}
  \end{gathered}\\
  D_zw(y,z)^{\mathsf T}M_yDw(y,z)\blockparen{c,Z}
 \end{pmatrix}\dott
\end{gathered}
\end{equation}}
\argument{the assumption that $\mathsf M$ has the annular bound at $0$ with parameters
$\blockparen{L,\epsilon,\beta}$;
the assumption that $P\circ B\filterto{\mathcal D}0$;
the fact that for all $y\in E$ it holds that $\abs{P(y)}\ge\abs{y}$;
the fact that for all $y\in E$, $z\in D$ it holds that $\abs{P(b(y,z))-P(y)}=(a(y))\abs{w(y,z)}$;
\cref{eq:disk:small-w,eq:disk:late,lem:clearance};
\cref{nri:freezing.it:disk:metric-derivative} of \cref{nri:freezing}}{
that
\begin{equation}\llabel{eq:disk:metric-change}
\blockparen{\norm{D\mathcal M(y)}+(a(y))^{-1}\norm{M_{b(y,z)}-M_y}}_{\blockparen{y,z}\in E\times D}
 =O_{\mathcal T}\blockparen{\blockparen{\weightchi(y)}_{\blockparen{y,z}\in E\times D}}\dott
\end{equation}}
\argument{\cref{eq:disk:metric-change,eq:disk:remainder,eq:disk:source,eq:disk:small-w,eq:disk:late};
the fact that $\gamma=O_{\mathcal T}(1)$;
the fact that for all $y\in E$, $z\in D$, $c\in \R^m$ it holds that $\mathfrak S(y,z) c=\gamma(y,z)\blockparen{\operatorname{Hess}a}(y)c-D(DP)(y)[c]^{\mathsf T}M_y w(y,z)$;
\cref{eq:disk:aux-rows}}{
that
\begin{equation}\llabel{eq:disk:aux-normalized}
\begin{gathered}
 \blockparen{\abs{\mathfrak L_y(\mathfrak D(y,z)^{\mathsf T}\mathcal A(y)\mathfrak D(y,z)-\mathfrak G_y)\blockparen{c,Z}}}_{\blockparen{y,z,c,Z}\in\mathfrak X}\\
 =O_{\mathcal T}\blockparen{\blockparen{\abs{Dj(y)c}}_{\blockparen{y,z,c,Z}\in\mathfrak X}}
 +o_{\mathcal T}\blockparen{\blockparen{\abs Z}_{\blockparen{y,z,c,Z}\in\mathfrak X}}\dott
\end{gathered}
\end{equation}}
\argument{\cref{eq:disk:jet,eq:disk:lift};
the fact that for all $y\in E$, $z\in D$ it holds that $\blockparen{P(b(y,z)),(a(y)) z}=\blockparen{P(y),0}+(a(y)) v(y,z)$;
the fact that for all $y\in E$, $z\in D$, $c\in \R^m$, $Z\in \R^k$ it holds that $D\theta(y,z)\blockparen{c,Z}=\blockparen{\mathfrak t(y,z,c,Z),\mathfrak z(y,z,c,Z)}$; the chain rule}{
that for all $y\in E$, $z\in D$ it holds that $\mathfrak D(y,z)=\operatorname{diag}(DP(b(y,z)),\mathrm{Id}_k)D\theta(y,z)$ and
$\mathfrak B_{y,z}=\mathfrak D(y,z)^{\mathsf T}\operatorname{diag}(M_{b(y,z)},\mathrm{Id}_k)\mathfrak D(y,z)$\dott}
\argument{\cref{eq:disk:late,eq:disk:lift};
the fact that for all $y\in E$, $z\in D$, $c\in \R^m$, $Z\in \R^k$ it holds that $\mathfrak t(y,z,c,Z)=D_y b(y,z)c+D_zb(y,z)Z$;
the fact that for all $y\in E$, $z\in D$, $c\in \R^m$, $Z\in \R^k$ it holds that $\mathfrak z(y,z,c,Z)=(a(y)) Z+zDa(y)c$;
the fact that for all $y\in E$, $z\in D$ it holds that $\mathfrak D(y,z)=\operatorname{diag}(DP(b(y,z)),\mathrm{Id}_k)D\theta(y,z)$}{
that
\begin{equation}\llabel{eq:disk:pull}
\begin{gathered}
 \blockparen{\abs{\mathfrak t(y,z,c,Z)}+\abs{\mathfrak z(y,z,c,Z)}}_{\blockparen{y,z,c,Z}\in\mathfrak X}
 =O_{\mathcal T}\blockparen{\blockparen{\abs c+a(y)\abs Z}_{\blockparen{y,z,c,Z}\in\mathfrak X}}\\
 \text{and}\qquad
 \blockparen{\norm{\mathfrak L_yD\theta(y,z)^{\mathsf T}}+\norm{\mathfrak L_y\mathfrak D(y,z)^{\mathsf T}}}_{\blockparen{y,z}\in E\times D}
 =O_{\mathcal T}\blockparen{\blockparen{(a(y))^{-1}}_{\blockparen{y,z}\in E\times D}}\dott
\end{gathered}
\end{equation}}
\argument{\cref{eq:disk:pull,eq:disk:late,eq:disk:metric-change,eq:disk:source,eq:disk:aux-normalized};
the fact that for all $y\in E$, $z\in D$ it holds that $\mathfrak B_{y,z}=\mathfrak D(y,z)^{\mathsf T}\operatorname{diag}(M_{b(y,z)},\mathrm{Id}_k)\mathfrak D(y,z)$;
the triangle inequality}{
that there exists $\kappa'\in[1,\infty)$ such that for all $\varepsilon\in(0,1)$
there exists $\mathfrak W\in\mathcal T$ with $\mathfrak W\subseteq E$ such that for all
$y\in \mathfrak W$, $z\in D$, $c\in\R^m$, $Z\in\R^k$ it holds that
\begin{equation}\llabel{eq:disk:product}
 \abs{\mathfrak L_y(\mathfrak B_{y,z}-\mathfrak G_y)\blockparen{c,Z}}
 \le\kappa'\abs{Dj(y)c}+\varepsilon\abs{Z}\dott
\end{equation}}
In the following let $\Delta\colon\mathcal O\cap(E\times D)\to\R^{(m+k)\times(m+k)}$
satisfy for all $\blockparen{y,z}\in\mathcal O\cap(E\times D)$ that
$\Delta(y,z)=D\Phi(b(y,z),(a(y)) z)^{\mathsf T}\mathsf M(\Lambda(y,z))D\Phi(b(y,z),(a(y)) z)
-\operatorname{diag}(g(b(y,z)),\mathrm{Id}_k)$ \cfload.
\argument{\cref{eq:disk:late,lem:clearance};
the fact that for all $z\in D$ it holds that $\abs{z}<K+1$;
the fact that $\blockparen{(a(y))^{-1}\abs{b(y,z)-y}}_{\blockparen{y,z}\in E\times D}=o_{\mathcal T}(1)$;
the fact that $a=o_{\mathcal T}(\abs{\cdot})$;
the fact that for all $y\in E$, $z\in D$, $c\in \R^m$, $Z\in \R^k$ it holds that $\mathfrak z(y,z,c,Z)=(a(y)) Z+zDa(y)c$;
the fact that for all $y\in E$, $z\in D$, $c\in \R^m$, $Z\in \R^k$ it holds that $(z\ne0)\implies(\abs{\mathfrak z(y,z,c,Z)-\abs{z}^{-2}(z^{\mathsf T}\mathfrak z(y,z,c,Z))z}\le(a(y))\abs{Z})$;
the fact that for all $y\in E$, $z\in D$ it holds that $(2\abs{b(y,z)-y}\le\abs{y})\implies
(\weightchi(\blockparen{b(y,z),(a(y))\abs{z}})\le2\weightchi(y))$;
the assumption that $P\circ B\filterto{\mathcal D}0$;
\cref{nri:freezing}}{
that
\begin{equation}\llabel{eq:disk:shape}
\begin{gathered}
 \blockparen{\abs{\Delta(y,z)\blockparen{\mathfrak t(y,z,c,Z),\mathfrak z(y,z,c,Z)}}}_
 {\substack{\blockparen{y,z,c,Z}\in\mathfrak X\\\blockparen{y,z}\in\mathcal O}}\\
 =O_{\mathcal T}\blockparen{
 \blockparen{\begin{gathered}
 a(y)\big(\norm{DN(b(y,z))[\mathfrak t(y,z,c,Z)]}
 +\weightchi(y)\blockparen{\abs{\mathfrak t(y,z,c,Z)}+\abs{\mathfrak z(y,z,c,Z)}}\\
 {}+a(y)\norm{DN(b(y,z))}\abs Z\big)
 \end{gathered}}_{\substack{\blockparen{y,z,c,Z}\in\mathfrak X\\\blockparen{y,z}\in\mathcal O}}}\dott
\end{gathered}
\end{equation}}
\argument{\cref{eq:disk:shape,eq:disk:late,eq:disk:source,eq:disk:pull,eq:disk:product};
the fact that for all $y\in E$, $z\in D$ with $\blockparen{y,z}\in\mathcal O$ it holds that $\mathfrak M_{y,z}-\mathfrak B_{y,z}=D\theta(y,z)^{\mathsf T}\Delta(y,z)D\theta(y,z)$;
the fact that for all $y\in E$, $z\in D$, $c\in \R^m$, $Z\in \R^k$ it holds that $D\theta(y,z)\blockparen{c,Z}=\blockparen{\mathfrak t(y,z,c,Z),\mathfrak z(y,z,c,Z)}$; the triangle inequality}{
that there exists $\kappa''\in[1,\infty)$ such that for all $\varepsilon\in(0,1)$
there exists $\mathfrak Y\in\mathcal T$ with $\mathfrak Y\subseteq E$ such that for all
$y\in \mathfrak Y$, $z\in D$, $c\in\R^m$, $Z\in\R^k$ with $\blockparen{y,z}\in\mathcal O$ it holds that
\begin{equation}\llabel{eq:disk:physical}
 \abs{\mathfrak L_y(\mathfrak M_{y,z}-\mathfrak G_y)\blockparen{c,Z}}
 \le\kappa''\abs{Dj(y)c}+\varepsilon\abs{Z}\dott
\end{equation}}
In the following let $\kappa=\max\blockset{\kappa',\kappa''}$ \cfload.
\argument{\cref{eq:disk:product,eq:disk:physical};
the fact that for all $\mathfrak W,\mathfrak Y\in\mathcal T$ it holds that $\mathfrak W\cap \mathfrak Y\in\mathcal T$;
the fact that $\kappa=\max\blockset{\kappa',\kappa''}$}{
that for all $\varepsilon\in(0,1)$ there exists $\mathfrak Z\in\mathcal T$ with $\mathfrak Z\subseteq E$
such that for all $y\in \mathfrak Z$, $c\in\R^m$, $Z\in\R^k$ it holds that
\begin{equation}\llabel{eq:disk:common}
 \begin{gathered}
 \forall\,z\in D\colon
 \abs{\mathfrak L_y(\mathfrak B_{y,z}-\mathfrak G_y)\blockparen{c,Z}}\le\kappa\abs{Dj(y)c}+\varepsilon\abs{Z}\\
 \text{and}\qquad\forall\,z\in\blockset{v'\in D\colon\blockparen{y,v'}\in\mathcal O}\colon
 \abs{\mathfrak L_y(\mathfrak M_{y,z}-\mathfrak G_y)\blockparen{c,Z}}\le\kappa\abs{Dj(y)c}+\varepsilon\abs{Z}\dott
 \end{gathered}
\end{equation}}
\end{aproof}

\begin{athm}{lemma}{lem:disk-rows}
Assume \cref{set:anchored} and let $A\colon\mathcal O\to\R^k$ satisfy
for all $\blockparen{y,z}\in\mathcal O$ that $A(y,z)=(a(y))^{-1}\nabla_z H(y,z)$ \cfload.
Then there exist $l\in\N$, $\kappa\in[1,\infty)$, an open $E\in\mathcal T$, and
a bounded definable $j\in C^2(E,\R^l)$ with $E\subseteq W$ such that
for all $\varepsilon\in(0,1)$ there exists $O\in\mathcal T$ with $O\subseteq E$
such that for all $y\in O$, $c\in\R^m$ the following statements hold:
\begin{enumerate}[label=(\roman*),ref=\roman*]
\item\llabel{it:disk:field}
It holds for all $z\in D$, $Z\in\R^k$ with $\blockparen{y,z}\in\mathcal O$ and
$D\Lambda(y,z)\blockparen{c,Z}=X(\Lambda(y,z))$ that
\begin{equation}\llabel{eq:disk:field}
\begin{gathered}
 \abs{c+(G(y))^{-1}\nabla_y H(y,z)}\le\varepsilon\abs{A(y,z)}+\kappa a(y)\abs{Dj(y)c}
\\
 \text{and}\qquad \abs{a(y)Z+A(y,z)}\le\varepsilon\abs{A(y,z)}+\kappa a(y)\abs{Dj(y)c}.
\end{gathered}
\end{equation}
\item\llabel{it:disk:radial}
It holds for all $R\in I$ that $\det D\zeta(y,R)\ne0$.
\item\llabel{it:disk:aux}
It holds for all $R\in I$, $s\in\R$, all open $\mathcal P\subseteq U\times\R$,
and all $f\in C^1(\mathcal P,\R)$ with $\zeta(y,R)\in \mathcal P$ and
\begin{equation}\llabel{eq:disk:radial-field}
 \operatorname{diag}(g(b(y,Re)),1)D\zeta(y,R)\blockparen{c,s}
 =-\nabla f(\zeta(y,R))
\end{equation}
that
\begin{equation}\llabel{nri:aux}
\begin{gathered}
 \abs{c+(G(y))^{-1}\nabla_y(f\circ\zeta)(y,R)}
 \le a(y)(\kappa\abs{Dj(y)c}+\varepsilon\abs s)\\
 \text{and}\qquad \abs{(a(y))^2s+\partial_R(f\circ\zeta)(y,R)}
 \le (a(y))^2(\kappa\abs{Dj(y)c}+\varepsilon\abs s).
\end{gathered}
\end{equation}
\end{enumerate}
\cfout
\end{athm}
\begin{aproof}
Throughout this proof let $i\colon\R^m\times\R\to\R^m\times\R^k$ satisfy
for all $c\in\R^m$, $s\in\R$ that $i(c,s)=\blockparen{c,se}$,
let $\tau=\max\blockset{1,\sup_{y\in W}\norm{(G(y))^{-1}}}$,
for every $y\in W$ let
$\mathfrak L_y=\operatorname{diag}((a(y))^{-1}\mathrm{Id}_m,(a(y))^{-2}\mathrm{Id}_k)$
and let $\mathfrak G_y=\operatorname{diag}(G(y),(a(y))^2\mathrm{Id}_k)$,
for every $y\in W$, $z\in D$ let
$\mathfrak B_{y,z}=D\theta(y,z)^{\mathsf T}\operatorname{diag}(g(b(y,z)),\mathrm{Id}_k)D\theta(y,z)$,
for every $\blockparen{y,z}\in\mathcal O$ let
$\mathfrak M_{y,z}=D\Lambda(y,z)^{\mathsf T}\mathsf M(\Lambda(y,z))D\Lambda(y,z)$,
and for every $y\in W$, $z\in D$ let
$\mathcal B_{y,z}=\blockset{\mathfrak B_{y,z}}\cup
\blockset{\mathfrak M_{u,v}\colon\blockparen{u,v}\in\mathcal O,\ \blockparen{u,v}=\blockparen{y,z}}$ \cfload.
\argument{\cref{lem:disk-metric};
the fact that for all $y\in W$, $z\in D$ it holds that
$\mathcal B_{y,z}=\blockset{\mathfrak B_{y,z}}\cup
\blockset{\mathfrak M_{u,v}\colon\blockparen{u,v}\in\mathcal O,\ \blockparen{u,v}=\blockparen{y,z}}$}{
that there exist $l\in\N$, $\alpha\in[1,\infty)$, an open $E\in\mathcal T$, and
a bounded definable $j\in C^2(E,\R^l)$ with $E\subseteq W$ such that for all
$\sigma\in(0,1)$ there exists $O_\sigma\in\mathcal T$ with $O_\sigma\subseteq E$ such that for all
$y\in O_\sigma$, $z\in D$, $c\in\R^m$, $Z\in\R^k$, $\Upsilon\in\mathcal B_{y,z}$ it holds that
\begin{equation}\llabel{eq:disk:both}
 \abs{\mathfrak L_y(\Upsilon-\mathfrak G_y)\blockparen{c,Z}}
 \le\alpha\abs{Dj(y)c}+\sigma\abs Z\dott
\end{equation}}
In the following let $\kappa=2\tau\alpha$, let $\varepsilon\in(0,1)$,
let $\sigma=(2\tau)^{-1}\varepsilon$, let $y\in O_\sigma$, $c\in\R^m$,
and let $\lambda=a(y)$ \cfload.
\argument{the fact that for all $u\in\Omega$ it holds that $\mathsf M(u) X(u)=-\nabla F_{\rm phys}(u)$;
the assumption that $H=F_{\rm phys}\circ(\Lambda|_{\mathcal O})$;
the chain rule}{
that for all $z\in D$, $Z\in\R^k$ with $\blockparen{y,z}\in\mathcal O$ and
$D\Lambda(y,z)\blockparen{c,Z}=X(\Lambda(y,z))$ it holds that
\begin{equation}\llabel{eq:disk:physical-pull}
 \mathfrak M_{y,z}\blockparen{c,Z}
 =-D\Lambda(y,z)^{\mathsf T}\nabla F_{\rm phys}(\Lambda(y,z))
 =-\blockparen{\nabla_y H(y,z),\lambda A(y,z)}\dott
\end{equation}}
\argument{\cref{eq:disk:both,eq:disk:physical-pull};
the fact that for all $z\in D$ with $\blockparen{y,z}\in\mathcal O$
it holds that $\mathfrak M_{y,z}\in\mathcal B_{y,z}$}{
that for all $z\in D$, $Z\in\R^k$ with
$\blockparen{y,z}\in\mathcal O$ and $D\Lambda(y,z)\blockparen{c,Z}=X(\Lambda(y,z))$ it holds that
\begin{equation}\llabel{eq:disk:field-source}
 \max\blockset{\abs{G(y)c+\nabla_yH(y,z)},\abs{\lambda Z+A(y,z)}}
 \le\lambda\blockparen{\alpha\abs{Dj(y)c}+\sigma\abs Z}\dott
\end{equation}}
\argument{\cref{eq:disk:field-source}; the fact that $\sigma\le1/2$;
the triangle inequality}{
that for all $z\in D$, $Z\in\R^k$ with
$\blockparen{y,z}\in\mathcal O$ and $D\Lambda(y,z)\blockparen{c,Z}=X(\Lambda(y,z))$
it holds that $\lambda\abs Z\le2\abs{A(y,z)}+2\alpha\lambda\abs{Dj(y)c}$\dott}
\argument{\cref{eq:disk:field-source};
the fact that for all $z\in D$, $Z\in\R^k$ with
$\blockparen{y,z}\in\mathcal O$ and $D\Lambda(y,z)\blockparen{c,Z}=X(\Lambda(y,z))$
it holds that $\lambda\abs Z\le2\abs{A(y,z)}+2\alpha\lambda\abs{Dj(y)c}$;
the fact that $\norm{(G(y))^{-1}}\le\tau$;
the fact that $2\tau\sigma=\varepsilon$;
the fact that $\kappa=2\tau\alpha$}{
that for all $z\in D$, $Z\in\R^k$ with
$\blockparen{y,z}\in\mathcal O$ and $D\Lambda(y,z)\blockparen{c,Z}=X(\Lambda(y,z))$
it holds that
\begin{equation}\llabel{eq:disk:absorbed}
 \max\blockset{\abs{c+(G(y))^{-1}\nabla_yH(y,z)},\abs{\lambda Z+A(y,z)}}
 \le\varepsilon\abs{A(y,z)}+\kappa\lambda\abs{Dj(y)c}\dott
\end{equation}}
In the following let $R\in I$ and let $Y=\operatorname{diag}(g(b(y,Re)),1)$ \cfload.
\argument{\cref{eq:disk:lift};
the fact that $\theta\circ(i|_{W\times I})=i\circ\zeta$;
the fact that $i^{\mathsf T}i=\mathrm{Id}_{m+1}$;
the assumption that $\theta^{-1}\in C^2(\theta(W\times D),W\times D)$;
the chain rule}{
that
\begin{equation}\llabel{eq:disk:radial-pull}
 D\theta(y,Re)i=iD\zeta(y,R),\qquad \det D\zeta(y,R)\ne0,\qquad\text{and}\qquad
 i^{\mathsf T}\mathfrak B_{y,Re}i=D\zeta(y,R)^{\mathsf T}Y D\zeta(y,R)\dott
\end{equation}}
In the following let $s\in\R$, let $\mathcal P\subseteq U\times\R$ be open,
let $f\in C^1(\mathcal P,\R)$, and assume
$\zeta(y,R)\in\mathcal P$ and $Y D\zeta(y,R)\blockparen{c,s}=-\nabla f(\zeta(y,R))$ \cfload.
\argument{\cref{eq:disk:radial-pull};
the assumption that $Y D\zeta(y,R)\blockparen{c,s}=-\nabla f(\zeta(y,R))$;
the fact that $i^{\mathsf T}\mathfrak L_y=\operatorname{diag}(\lambda^{-1}\mathrm{Id}_m,\lambda^{-2})i^{\mathsf T}$;
the chain rule}{
that
\begin{equation}\llabel{eq:disk:product-source}
 i^{\mathsf T}\mathfrak L_y(\mathfrak B_{y,Re}-\mathfrak G_y)i(c,s)
 =-\begin{pmatrix}
 \lambda^{-1}(G(y)c+\nabla_y(f\circ\zeta)(y,R))\\
 s+\lambda^{-2}\partial_R(f\circ\zeta)(y,R)
 \end{pmatrix}\dott
\end{equation}}
\argument{\cref{eq:disk:both,eq:disk:product-source};
the fact that $\mathfrak B_{y,Re}\in\mathcal B_{y,Re}$;
the fact that $\norm{i^{\mathsf T}}=\abs e=1$;
the fact that $\norm{(G(y))^{-1}}\le\tau$;
the fact that $2\tau\sigma=\varepsilon$;
the fact that $\kappa=2\tau\alpha$}{
that
\begin{equation}\llabel{eq:disk:aux-end}
 \max\blockset{\lambda^{-1}\abs{c+(G(y))^{-1}\nabla_y(f\circ\zeta)(y,R)},
 \abs{s+\lambda^{-2}\partial_R(f\circ\zeta)(y,R)}}\le\kappa\abs{Dj(y)c}+\varepsilon\abs s\dott
\end{equation}}
\end{aproof}

\subsection{A comparison on full energy levels}\label{nri:fi:full}

\begin{athm}{definition}{def:profile-lex}
Let $n\in\N$, $v,w\in\R^n$.
Then we say that $v\preceq_{\rm lex} w$ if and only if
\begin{equation}\llabel{eq:profile-lex}
 (v=w)\lor\blockparen[\big]{\exists\,i\in\N\cap[1,n]\colon
 (v_i<w_i)\land(\forall\,j\in\N\cap(0,i)\colon v_j=w_j)}\ifnocf.
\end{equation}
\cfout[.]
\end{athm}

\begin{athm}{lemma}{lem:minimum}
Let $\mathcal S$ be an o-minimal structure, let $p,n\in\N$,
let $T\subseteq\R^p$ be definable, let $L\subseteq T\times\R^n$ be definable,
let $f\colon L\to\R$ be definable, for every $t\in T$ let
$L_t=\blockset{w\in\R^n\colon\blockparen{t,w}\in L}$,
assume for all $t\in T$ that $L_t$ is nonempty,
and assume for all $t\in T$, $b\in\R$ that
$\blockset{w\in L_t\colon f(t,w)\le b}$ is compact%
\cfadd{definition:o-minimal-structure}\cfadd{definition:definable-function} \cfload.
Then there exists a unique definable $Z\colon T\to\R^n$ such that for all $t\in T$,
$w\in L_t$ it holds that $Z(t)\in L_t$ and
$\blockparen{f(t,Z(t)),Z(t)}\preceq_{\rm lex}\blockparen{f(t,w),w}$\cfadd{def:profile-lex} \cfout.
\end{athm}
\begin{aproof}
Throughout this proof let $t\in T$, $b\in L_t$,
for every $s\in\R$ let $F_s=\blockset{w\in L_t\colon f(t,w)\le s}$,
and let $\mu=\inf_{w\in L_t}f(t,w)$ \cfload.
\argument{the assumption that for all $s\in\R$ it holds that $F_s$ is compact;
the fact that $b\in F_{f(t,b)}$;
the fact that for all $s,r\in\R$ with $\mu<s\le r$ it holds that
$\emptyset\ne F_s\subseteq F_r$;
the finite intersection property of compact sets}{
that $\bigcap_{s\in\blockset{r\in\R\colon r>\mu}}F_s\ne\emptyset$\dott}
\argument{the fact that $\mu=\inf_{w\in L_t}f(t,w)$;
the fact that $\bigcap_{s\in\blockset{r\in\R\colon r>\mu}}F_s\ne\emptyset$;
the fact that for all $w\in L_t$ it holds that $f(t,w)\in\R$}{
that $\mu\in\R$ and $F_\mu=\blockset{w\in L_t\colon f(t,w)=\mu}\ne\emptyset$\dott}
In the following for every $i\in\N\cap[1,n]$ let
$\pi_i\colon\R^n\to\R^i$ satisfy for all $w\in\R^n$ that
$\pi_i(w)=\blockparen{w_j}_{j=1}^i$ and let
\begin{equation}\llabel{eq:profile-prefix}
 I=\blockset[\big]{i\in\N\cap[1,n]\colon
 \exists\,u\in F_\mu\ \forall\,w\in F_\mu\colon
 \pi_i(u)\preceq_{\rm lex}\pi_i(w)}\cfadd{def:profile-lex}\ifnocf.
\end{equation}
\cfload[.]
\argument{the fact that $F_\mu$ is nonempty and compact;
the extreme value theorem; \cref{eq:profile-prefix}}{
that $1\in I$\dott}
In the following let $i\in I$, $u\in F_\mu$ satisfy $i<n$ and
$\forall\,w\in F_\mu\colon\pi_i(u)\preceq_{\rm lex}\pi_i(w)$
and let $B=\blockset{v\in F_\mu\colon\pi_i(v)=\pi_i(u)}$ \cfload.
\argument{the fact that $u\in B$;
the fact that $F_\mu$ is compact;
the fact that $\pi_i$ is continuous;
the extreme value theorem}{
that there exists $v\in B$ such that $v_{i+1}=\min_{w\in B}w_{i+1}$\dott}
\argument{the fact that $v\in B$;
the fact that $v_{i+1}=\min_{w\in B}w_{i+1}$;
the fact that for all $w\in F_\mu$ it holds that $\pi_i(u)\preceq_{\rm lex}\pi_i(w)$;
the fact that $B=\blockset{w\in F_\mu\colon\pi_i(w)=\pi_i(u)}$;
\cref{eq:profile-prefix}}{
that for all $i\in I$ with $i<n$ it holds that $i+1\in I$\dott}
\argument{the fact that $1\in I$;
the fact that for all $i\in I$ with $i<n$ it holds that $i+1\in I$;
the fact that $\max I\le n$; \cref{eq:profile-prefix};
the fact that $F_\mu=\blockset{w\in L_t\colon f(t,w)=\inf_{v\in L_t}f(t,v)}$}{
that for all $t\in T$ there exists $z\in L_t$ such that for all $w\in L_t$ it holds that
$\blockparen{f(t,z),z}\preceq_{\rm lex}\blockparen{f(t,w),w}$\dott}
\argument{the fact that for all $t\in T$ there exists $z\in L_t$ such that for all $w\in L_t$
it holds that $\blockparen{f(t,z),z}\preceq_{\rm lex}\blockparen{f(t,w),w}$;
the fact that $\blockset{\blockparen{u,v}\in\R^{n+1}\times\R^{n+1}\colon
 u\preceq_{\rm lex} v}$ is definable;
the fact that for all $u,v\in\R^{n+1}$ with $u\preceq_{\rm lex} v$ and
$v\preceq_{\rm lex} u$ it holds that $u=v$;
the assumption that $L$ and $f$ are definable}{
that there exists a unique definable $Z\colon T\to\R^n$ such that
\begin{equation}\llabel{eq:profile-min-graph}
 \operatorname{Graph}(Z)=\blockset[\big]{\blockparen{t,z}\in L\colon
 \forall\,w\in L_t\colon\blockparen{f(t,z),z}\preceq_{\rm lex}\blockparen{f(t,w),w}}\dott
\end{equation}}
\end{aproof}

\begin{athm}{setting}{set:level-data}
Let $\mathcal S$ be an o-minimal structure, let $m,k\in\N$, $\Lambda\in[1,\infty)$,
let $U\subseteq\R^m$ be open and definable,
let $K\subseteq\R^k$ be nonempty, compact, and definable,
let $\Pi\colon K\to\R^{k\times k}$ satisfy
\begin{equation}\llabel{eq:full-projection}
 (\forall\,u\in K\colon\Pi(u)=\mathrm{Id}_k)
 \lor(\forall\,u\in K\colon(\abs u=1)\land(\Pi(u)=\mathrm{Id}_k-uu^{\mathsf T})),
\end{equation}
let $D\subseteq U\times\R^k$ be open and definable, let $D_K=D\cap(U\times K)$,
for every $y\in U$ let $\mathcal A_y=\blockset{u\in K\colon\blockparen{y,u}\in D_K}$,
let $H\in C^1(D,\R)$ be bounded and definable,
let $a\in C^2(U,(0,\infty))$, $G\in C^2(U,\R^{m\times m})$ be definable,
assume for all $y\in U$ that $G(y)$ is symmetric and positive definite and that
$\max\blockset{\norm{G(y)},\norm{(G(y))^{-1}}}\le\Lambda$,
let $q\colon D_K\to\R^m$ and $A\colon D_K\to\R^k$ satisfy for all
$\blockparen{y,u}\in D_K$ that
\begin{equation}\llabel{eq:full-derivatives}
 q(y,u)=\nabla_y H(y,u)
 \qquad\text{and}\qquad
 A(y,u)=(a(y))^{-1}\Pi(u)\nabla_u H(y,u),
\end{equation}
let $\mathcal E=\blockset{\blockparen{y,E}\in U\times\R\colon
 \exists\,u\in\mathcal A_y\colon H(y,u)=E}$,
let $\mathfrak z\colon D_K\to K\times\R^m\times\R^k$ satisfy for all
$\blockparen{y,u}\in D_K$ that $\mathfrak z(y,u)=\blockparen{u,q(y,u),A(y,u)}$,
for every $\blockparen{y,E}\in\mathcal E$ let
\begin{equation}\llabel{eq:fixed-level-closure}
 \mathcal K_{y,E}=\overline{\blockset[\big]{z\in K\times\R^m\times\R^k\colon
 \exists\,u\in\mathcal A_y\colon(H(y,u)=E)\land(z=\mathfrak z(y,u))}},
\end{equation}
and let $F\colon U\times K\times\R^m\times\R^k\to\R$ satisfy for all
$y\in U$, $\blockparen{u,b,c}\in K\times\R^m\times\R^k$ that
$F(y,u,b,c)=b^{\mathsf T}(G(y))^{-1}b+\abs c^2$%
\cfadd{definition:o-minimal-structure}\cfadd{definition:definable-function}%
\cfadd{def:euclidean} \cfload.
\end{athm}

\begin{athm}{lemma}{lem:level-choice}
Assume \cref{set:level-data} \cfload.
Then there exists a unique definable $\mathfrak m\colon\mathcal E\to K\times\R^m\times\R^k$
such that for all $\blockparen{y,E}\in\mathcal E$, $z\in\mathcal K_{y,E}$ it holds that
$\mathfrak m(y,E)\in\mathcal K_{y,E}$ and
$\blockparen{F(y,\mathfrak m(y,E)),\mathfrak m(y,E)}\preceq_{\rm lex}\blockparen{F(y,z),z}$%
\cfadd{def:profile-lex} \cfout.
\end{athm}
\begin{aproof}
Throughout this proof let $L=\blockset{\blockparen{y,E,z}\in
 \mathcal E\times(K\times\R^m\times\R^k)\colon z\in\mathcal K_{y,E}}$
and let $f\colon L\to\R$ satisfy for all $\blockparen{y,E,z}\in L$
that $f(y,E,z)=F(y,z)$ \cfload.
\argument{\cref{eq:fixed-level-closure};
the fact that for all $\blockparen{y,E}\in\mathcal E$ there exists $u\in K$
such that $\blockparen{y,u}\in D_K$ and $H(y,u)=E$;
the assumption that $K$ is compact}{
that for all $\blockparen{y,E}\in\mathcal E$ it holds that
$\emptyset\ne\mathcal K_{y,E}\subseteq K\times\R^m\times\R^k$
and that $\mathcal K_{y,E}$ is closed\dott}
\argument{\cref{eq:full-projection,eq:full-derivatives};
the assumption that $D$, $K$, $H$, $a$, and $G$ are definable;
the fact that for all $\blockparen{y,u}\in D_K$ it holds that
$\mathfrak z(y,u)=\blockparen{u,q(y,u),A(y,u)}$;
the fact that for all $\blockparen{y,E}\in\mathcal E$, $z\in K\times\R^m\times\R^k$
it holds that
$(z\in\mathcal K_{y,E})\Leftrightarrow
 (\forall\,\eta\in(0,\infty)\ \exists\,u\in\mathcal A_y\colon
 (H(y,u)=E)\land(\abs{\mathfrak z(y,u)-z}<\eta))$}{
that $\mathcal E$, $L$, and $f$ are definable\cfadd{definition:definable-function}\dott}
\argument{the assumption that for all $y\in U$ it holds that $G(y)$ is symmetric and positive definite;
the assumption that for all $y\in U$ it holds that $\norm{G(y)}\le\Lambda$;
the spectral theorem}{
that for all $\blockparen{y,E,u,b,c}\in L$ it holds that
$\Lambda^{-1}\abs b^2+\abs c^2\le f(y,E,u,b,c)$\dott}
\argument{the fact that for all $\blockparen{y,E,u,b,c}\in L$ it holds that
$\Lambda^{-1}\abs b^2+\abs c^2\le f(y,E,u,b,c)$;
the assumption that $K$ is compact;
the fact that for all $\blockparen{y,E}\in\mathcal E$ it holds that
$\mathcal K_{y,E}$ is closed;
the fact that $F$ is continuous; the Heine--Borel theorem}{
that for all $\blockparen{y,E}\in\mathcal E$, $s\in\R$ it holds that
$\blockset{z\in\mathcal K_{y,E}\colon f(y,E,z)\le s}$ is compact\dott}
\argument{the fact that $\mathcal E$, $L$, and $f$ are definable;
the fact that for all $\blockparen{y,E}\in\mathcal E$ it holds that
$\emptyset\ne\mathcal K_{y,E}\subseteq K\times\R^m\times\R^k$;
the fact that for all $\blockparen{y,E}\in\mathcal E$, $s\in\R$ it holds that
$\blockset{z\in\mathcal K_{y,E}\colon f(y,E,z)\le s}$ is compact;
\cref{lem:minimum}}{
that there exists a unique definable $\mathfrak m\colon\mathcal E\to K\times\R^m\times\R^k$
such that for all $\blockparen{y,E}\in\mathcal E$, $z\in\mathcal K_{y,E}$
it holds that $\mathfrak m(y,E)\in\mathcal K_{y,E}$ and
$\blockparen{F(y,\mathfrak m(y,E)),\mathfrak m(y,E)}\preceq_{\rm lex}\blockparen{F(y,z),z}$%
\cfadd{def:profile-lex}\dott}
\end{aproof}

\begin{athm}{setting}{set:profile}
Assume \cref{set:level-data},
let $\widehat\sigma\colon\mathcal E\to K$, $q^*\colon\mathcal E\to\R^m$,
$A^*\colon\mathcal E\to\R^k$, and $\mathfrak m\colon\mathcal E\to K\times\R^m\times\R^k$
be definable, and assume for all $\blockparen{y,E}\in\mathcal E$, $z\in\mathcal K_{y,E}$
that
\begin{equation}\llabel{eq:profile-selection}
 \mathfrak m(y,E)=\blockparen{\widehat\sigma(y,E),q^*(y,E),A^*(y,E)}\in\mathcal K_{y,E}
 \quad\text{and}\quad
 \blockparen{F(y,\mathfrak m(y,E)),\mathfrak m(y,E)}\preceq_{\rm lex}\blockparen{F(y,z),z}\cfadd{lem:level-choice}%
 \cfadd{def:profile-lex}\cfadd{definition:definable-function}\ifnocf.
 \end{equation}
\cfload[.]
\end{athm}

\begin{athm}{lemma}{lem:level-chain}
Assume \cref{set:profile}, let $p\in\N$, let $O\subseteq\R^p$ be open and definable,
let $Y\in C^1(O,U)$, $f\in C^1(O,\R)$ be definable,
let $b\colon O\to\mathcal E$ satisfy for all $z\in O$ that $b(z)=\blockparen{Y(z),f(z)}$,
let $\theta=\widehat\sigma\circ b$,
and assume $\mathfrak m\circ b\in C^1(O,\R^{2k+m})$%
\cfadd{definition:definable-function} \cfload.
Then it holds for all $z\in O$ that
\begin{equation}\llabel{eq:level-chain}
 Df(z)=q^*(b(z))^{\mathsf T}DY(z)+a(Y(z))A^*(b(z))^{\mathsf T}D\theta(z)\ifnocf.
\end{equation}
\cfout[.]
\end{athm}
\begin{aproof}
\argument{the fact that for all $z\in O$ it holds that $b(z)\in\mathcal E$;
\cref{eq:fixed-level-closure,eq:profile-selection};
the fact that for all $\blockparen{y,E}\in\mathcal E$ it holds that $\mathcal K_{y,E}\ne\emptyset$}{
that for all $z\in O$, $s\in(0,\infty)$ there exists $u\in K$ such that
$\blockparen{Y(z),u}\in D_K$, $H(Y(z),u)=f(z)$, and
$\abs{\mathfrak z(Y(z),u)-\mathfrak m(b(z))}<s$\dott}
\argument{the fact that for all $z\in O$, $s\in(0,\infty)$ there exists $u\in K$ such that
$\blockparen{Y(z),u}\in D_K$, $H(Y(z),u)=f(z)$, and
$\abs{\mathfrak z(Y(z),u)-\mathfrak m(b(z))}<s$;
the fact that $D_K$, $H$, $Y$, $f$, $\mathfrak z$, $\mathfrak m$, and $b$ are definable;
the definable choice theorem}{
that there exists a definable $v\colon O\times(0,\infty)\to K$ such that
for all $z\in O$, $s\in(0,\infty)$ it holds that
\begin{equation}\llabel{eq:level-approximation}
 \blockparen{Y(z),v(z,s)}\in D_K,\qquad H(Y(z),v(z,s))=f(z),
 \qquad\text{and}\qquad
 \abs{\mathfrak z(Y(z),v(z,s))-\mathfrak m(b(z))}<s\dott
\end{equation}}
\argument{\cref{eq:level-approximation,eq:profile-selection};
the fact that for all $\blockparen{y,u}\in D_K$ it holds that
$\mathfrak z(y,u)=\blockparen{u,q(y,u),A(y,u)}$;
the fact that $\theta=\widehat\sigma\circ b$}{
that for all $z\in O$, $s\in(0,\infty)$ it holds that
\begin{equation}\llabel{eq:level-error}
 \abs{v(z,s)-\theta(z)}+\abs{q(Y(z),v(z,s))-q^*(b(z))}
 +\abs{A(Y(z),v(z,s))-A^*(b(z))}<3s\dott
\end{equation}}
\argument{\cref{eq:level-error};
the assumption that $O$ is open and definable;
the fact that $v$ and $\theta$ are definable;
\cref{nri:s2:diff}}{
that there exist an open definable $V\subseteq O$
and an open definable $W\subseteq O\times(0,\infty)$
with $\dim(O\backslash V)<p$ and $v|_W\in C^1(W,\R^k)$ such that
for all $z\in V$ there exists $\delta\in(0,\infty)$ with
$\blockset{z}\times(0,\delta)\subseteq W$ such that
$\limsup_{s\to0}\norm{D_zv(z,s)-D\theta(z)}=0$\cfadd{def:dimension}\dott}
\argument{the fact that $v|_W\in C^1(W,\R^k)$;
the fact that $v(W)\subseteq K$; \cref{eq:full-projection};
the product rule;
the fact that for all $\blockparen{z,s}\in W$ with
$\forall\,u\in K\colon\abs u=1$ it holds that
$2v(z,s)^{\mathsf T}D_zv(z,s)=D_z(\abs{v(z,s)}^2)=0$}{
that for all $\blockparen{z,s}\in W$ it holds that
$\Pi(v(z,s))D_zv(z,s)=D_zv(z,s)$\dott}
\argument{the assumption that $Y$ and $H$ are continuously differentiable;
the fact that $v|_W\in C^1(W,\R^k)$;
\cref{eq:level-approximation,eq:full-projection,eq:full-derivatives};
the fact that for all $\blockparen{z,s}\in W$ it holds that
$\Pi(v(z,s))D_zv(z,s)=D_zv(z,s)$; the chain rule}{
that for all $\blockparen{z,s}\in W$ it holds that
\begin{equation}\llabel{eq:level-approx-chain}
 Df(z)=q(Y(z),v(z,s))^{\mathsf T}DY(z)
 +a(Y(z))A(Y(z),v(z,s))^{\mathsf T}D_zv(z,s)\dott
\end{equation}}
\argument{\cref{eq:level-approx-chain,eq:level-error};
the fact that for all $z\in V$ there exists $\delta\in(0,\infty)$ with
$\blockset{z}\times(0,\delta)\subseteq W$ such that
$\limsup_{s\to0}\norm{D_zv(z,s)-D\theta(z)}=0$;
the limit laws for sums and products}{
that for all $z\in V$ it holds that
$Df(z)=q^*(b(z))^{\mathsf T}DY(z)+a(Y(z))A^*(b(z))^{\mathsf T}D\theta(z)$\dott}
\argument{the fact that for all $z\in V$ it holds that
$Df(z)=q^*(b(z))^{\mathsf T}DY(z)+a(Y(z))A^*(b(z))^{\mathsf T}D\theta(z)$;
the fact that $\dim(O\backslash V)<p$;
the assumption that $O$ is open;
the assumption that $f$, $Y$, and $\mathfrak m\circ b$ are continuously differentiable;
the assumption that $a$ is continuous;
\cref{eq:profile-selection}}{
that for all $z\in O$ it holds that
$Df(z)=q^*(b(z))^{\mathsf T}DY(z)+a(Y(z))A^*(b(z))^{\mathsf T}D\theta(z)$\dott}
\end{aproof}

\begin{athm}{lemma}{lem:band-cells}
Let $\mathcal S$ be an o-minimal structure, let $p,m,k,n\in\N$ satisfy $k\le n$,
let $T\subseteq\R^p$ be definable, let $U\subseteq\R^m$ be open and definable,
let $L\subseteq T\times U\times\R$ be definable,
let $f\colon L\to\R^n$ be definable, let $b\colon L\to\R^k$ satisfy
for all $z\in L$ that $b(z)=\blockparen{f(z)_j}_{j=1}^k$,
assume that $b$ is bounded,
for every $\blockparen{t,y}\in T\times U$ let
$L_{t,y}=\blockset{E\in\R\colon\blockparen{t,y,E}\in L}$,
assume for all $\blockparen{t,y}\in T\times U$ that $L_{t,y}$ is bounded,
and for every $V\subseteq T\times U$ and every $t\in T$ let
$V_t=\blockset{y\in U\colon\blockparen{t,y}\in V}$%
\cfadd{definition:o-minimal-structure}\cfadd{definition:definable-function} \cfload.
Then there exists a finite $\mathcal V\subseteq\Power{T\times U}$ such that
the following statements hold:
\begin{enumerate}[label=(\roman*),ref=\roman*]
\item\llabel{it:parameter-cover}
It holds for all $V,W\in\mathcal V$ with $V\ne W$ that $V\cap W=\emptyset$.
\item\llabel{it:parameter-open}
It holds for all $t\in T$ that $\dim(U\backslash\bigcup_{V\in\mathcal V}V_t)<m$%
\cfadd{def:dimension}.
\item\llabel{it:parameter-def}
It holds for all $V\in\mathcal V$ that $V$ is definable.
\item\llabel{it:parameter-data}
For all $V\in\mathcal V$ there exist $r,s\in\N\cup\blockset{0}$,
$\blockparen{\epsilon_i}_{i=1}^r\in(\blockset{-1,1}^k)^r$,
a definable $\alpha\colon V\to\R^r$, a definable $\beta\colon V\to\R^r$, a definable $\lambda\colon V\to\R^s$,
a definable $l\colon V\to(\R^k)^r$, and a definable $h\colon V\to(\R^k)^r$ such that for all $t\in T$ the following statements hold:
\begin{enumerate}[label=(\alph*),ref=\alph*]
\item\llabel{it:parameter-open-fiber}
It holds that $V_t$ is open.
\item\llabel{it:parameter-endpoints}
It holds that $\alpha(t,\cdot),\beta(t,\cdot)\in C^2(V_t,\R^r)$,
$\lambda(t,\cdot)\in C^2(V_t,\R^s)$, and
$l(t,\cdot),h(t,\cdot)\in C^2(V_t,(\R^k)^r)$.
\item\llabel{it:parameter-band-order}
It holds for all $y\in V_t$ that
$\forall\,i\in\N\cap(0,r+1)\colon\alpha_i(t,y)<\beta_i(t,y)$ and
$\forall\,i\in\N\cap(0,r)\colon\beta_i(t,y)\le\alpha_{i+1}(t,y)$.
\item\llabel{it:parameter-graph-order}
It holds for all $y\in V_t$ that
$\forall\,j\in\N\cap(0,s)\colon\lambda_j(t,y)<\lambda_{j+1}(t,y)$ and
$\forall\,j\in\N\cap(0,s+1)\colon\lambda_j(t,y)\notin\bigcup_{i=1}^r(\alpha_i(t,y),\beta_i(t,y))$.
\item\llabel{it:parameter-levels}
It holds for all $y\in V_t$ that
\begin{equation}\llabel{eq:parameter-pieces}
 L_{t,y}=\bigcup_{i=1}^r(\alpha_i(t,y),\beta_i(t,y))
 \cup\bigcup_{j=1}^s\blockset{\lambda_j(t,y)}.
\end{equation}
\item\llabel{it:parameter-graph}
It holds for all $j\in\N\cap(0,s+1)$ that
$\blockparen{f(t,y,\lambda_j(t,y))}_{y\in V_t}\in C^2(V_t,\R^n)$.
\item\llabel{it:parameter-smooth}
For all $i\in\N\cap(0,r+1)$ there exists an open definable
$B\subseteq V_t\times\R$ with $B=\blockset{\blockparen{y,E}\in V_t\times\R\colon
 \alpha_i(t,y)<E<\beta_i(t,y)}$ such that
$f(t,\cdot,\cdot)|_B\in C^2(B,\R^n)$.
\item\llabel{it:parameter-monotone}
It holds for all $i\in\N\cap(0,r+1)$, $y\in V_t$, $E\in(\alpha_i(t,y),\beta_i(t,y))$ that
$\epsilon_i^{\mathsf T}\partial_E b(t,y,E)=\sum_{\nu=1}^k\abs{\partial_E b_\nu(t,y,E)}$.
\item\llabel{it:parameter-ends}
It holds for all $i\in\N\cap(0,r+1)$, $y\in V_t$ that
\begin{equation}\llabel{eq:parameter-increments}
 \limsup_{x\searrow\alpha_i(t,y)}\abs{b(t,y,x)-l_i(t,y)}=0
 \qquad\text{and}\qquad
 \limsup_{x\nearrow\beta_i(t,y)}\abs{b(t,y,x)-h_i(t,y)}=0.
\end{equation}
\end{enumerate}
\end{enumerate}
\cfout
\end{athm}
\begin{aproof}
Throughout this proof let $I=\N\cap[1,k]$ and for every $\nu\in I$ let
\begin{equation}\llabel{eq:parameter-sign}
 P_\nu=\blockset[\bigg]{\blockparen{t,y,E}\in L\colon
 \begin{gathered}
 \exists\,\delta\in(0,\infty)\colon ((E,E+\delta)\subseteq L_{t,y})\\
 {}\land\big(\forall\,x\in(E,E+\delta)\cap L_{t,y}\colon b_\nu(t,y,x)\ge b_\nu(t,y,E)\big)
 \end{gathered}}\ifnocf.
\end{equation}
\cfload[.]
\argument{the assumption that $T$, $U$, $L$, and $f$ are definable;
the fact that for all $\nu\in I$ it holds that $P_\nu$ is definable;
the cylindrical $C^2$ cell decomposition theorem}{
that there exists a finite cylindrical $C^2$ cell decomposition
$\mathcal P\in\operatorname{Part}(T\times U\times\R)$\cfadd{def:partition}
such that for all $B\in\mathcal P$ with
$B\cap L\ne\emptyset$ it holds that $B\subseteq L$,
$f|_B\in C^2(B,\R^n)$, and
$\forall\,\nu\in I\colon(B\subseteq P_\nu)\lor(B\cap P_\nu=\emptyset)$\dott}
In the following let $\pi\colon\R^p\times\R^m\times\R\to\R^p\times\R^m$
satisfy for all $\blockparen{t,y,E}\in\R^p\times\R^m\times\R$ that
$\pi(t,y,E)=\blockparen{t,y}$, let
$\mathcal Q=\blockset{V\in\Power{T\times U}\colon
 \exists\,B\in\mathcal P\colon V=\pi(B)}$,
and for every $V\in\mathcal Q$ let
$\mathcal B_V=\blockset{B\in\mathcal P\colon(\pi(B)=V)\land(B\subseteq L)}$ \cfload.
\argument{the fact that for all $B\in\mathcal P$ with $B\cap L\ne\emptyset$
it holds that $B\subseteq L$;
the fact that $L\subseteq T\times U\times\R$;
the cylindrical cell decomposition theorem}{
that $\bigcup_{V\in\mathcal Q}V=T\times U$, that $L=\bigcup_{V\in\mathcal Q}\bigcup_{B\in\mathcal B_V}B$, and that
for all $V,W\in\mathcal Q$ with $V\ne W$ it holds that $V\cap W=\emptyset$\dott}
\argument{the fact that for all $V\in\mathcal Q$ it holds that
$\mathcal B_V=\blockset{B\in\mathcal P\colon(\pi(B)=V)\land(B\subseteq L)}$;
the assumption that for all $\blockparen{t,y}\in T\times U$ it holds that $L_{t,y}$ is bounded;
the cylindrical $C^2$ cell decomposition theorem}{
that for all $V\in\mathcal Q$ there exist $r_V,s_V\in\N\cup\blockset{0}$,
$\mathcal I_V,\mathcal J_V\in\Power{\N}$,
$\blockparen{B_{V,i}}_{i=1}^{r_V}\in(\Power L)^{r_V}$,
a definable $\blockparen{\alpha_{V,i}}_{i=1}^{r_V}\in(C^2(V,\R))^{r_V}$,
a definable $\blockparen{\beta_{V,i}}_{i=1}^{r_V}\in(C^2(V,\R))^{r_V}$,
and a definable $\blockparen{\lambda_{V,j}}_{j=1}^{s_V}\in(C^2(V,\R))^{s_V}$
with $\mathcal I_V=\N\cap(0,r_V+1)$ and $\mathcal J_V=\N\cap(0,s_V+1)$ such that
\begin{equation}\llabel{eq:parameter-cylinders}
 \begin{gathered}
 \mathcal B_V=\blockset{B_{V,i}\colon i\in\mathcal I_V}
 \cup\blockset{\operatorname{Graph}(\lambda_{V,j})\colon j\in\mathcal J_V},\\
 \forall\,i\in\mathcal I_V\colon
 B_{V,i}=\blockset{\blockparen{t,y,E}\in V\times\R\colon\alpha_{V,i}(t,y)<E<\beta_{V,i}(t,y)},\\
 \forall\,\blockparen{t,y}\in V\ \forall\,i\in\mathcal I_V\colon
 \alpha_{V,i}(t,y)<\beta_{V,i}(t,y),\\
 \forall\,\blockparen{t,y}\in V\ \forall\,i\in\N\cap(0,r_V)\colon
 \beta_{V,i}(t,y)\le\alpha_{V,i+1}(t,y),\\
 \text{and}\qquad \forall\,\blockparen{t,y}\in V\ \forall\,j\in\N\cap(0,s_V)\colon
 \lambda_{V,j}(t,y)<\lambda_{V,j+1}(t,y)\dott
 \end{gathered}
\end{equation}}
In the following for every $V\in\mathcal Q$, $i\in\mathcal I_V$ let
$\epsilon_{V,i}=\blockparen{2\mathbf 1_{\blockset{\emptyset}}(B_{V,i}\backslash P_\nu)-1}_{\nu=1}^k$ \cfload.
\argument{\cref{eq:parameter-cylinders,eq:parameter-sign};
the fact that for all $V\in\mathcal Q$, $i\in\mathcal I_V$, $\nu\in I$ it holds that
$f|_{B_{V,i}}\in C^2(B_{V,i},\R^n)$ and
$(B_{V,i}\subseteq P_\nu)\lor(B_{V,i}\cap P_\nu=\emptyset)$;
the fact that for all $V\in\mathcal Q$, $i\in\mathcal I_V$, $\nu\in I$ it holds that
$(\epsilon_{V,i})_\nu=2\mathbf 1_{\blockset{\emptyset}}(B_{V,i}\backslash P_\nu)-1$}{
that for all $V\in\mathcal Q$, $i\in\mathcal I_V$, $\blockparen{t,y,E}\in B_{V,i}$, $\nu\in I$
it holds that
\begin{equation}\llabel{eq:parameter-derivative}
 (\epsilon_{V,i})_\nu\partial_E b_\nu(t,y,E)=\abs{\partial_E b_\nu(t,y,E)}\dott
\end{equation}}
\argument{\cref{eq:parameter-cylinders,eq:parameter-derivative};
the mean value theorem; the assumption that $b$ is bounded;
the monotone convergence theorem for real functions;
the fact that $b$ is definable;
the fact that for all $V\in\mathcal Q$, $i\in\mathcal I_V$ it holds that
$\alpha_{V,i}$ and $\beta_{V,i}$ are definable}{
that for all $V\in\mathcal Q$, $i\in\mathcal I_V$ there exist a definable
$l_{V,i}\colon V\to\R^k$ and a definable $h_{V,i}\colon V\to\R^k$ such that
for all $\blockparen{t,y}\in V$ it holds that
$\limsup_{x\searrow\alpha_{V,i}(t,y)}\abs{b(t,y,x)-l_{V,i}(t,y)}=0$
and $\limsup_{x\nearrow\beta_{V,i}(t,y)}\abs{b(t,y,x)-h_{V,i}(t,y)}=0$\dott}
\argument{the fact that for all $V\in\mathcal Q$, $i\in\mathcal I_V$ it holds that
$l_{V,i}$ and $h_{V,i}$ are definable;
the fact that for all $V\in\mathcal Q$ it holds that $V$ is definable;
the cylindrical $C^2$ cell decomposition theorem}{
that for all $V\in\mathcal Q$ there exists a finite cylindrical $C^2$ cell decomposition
$\mathcal A_V\in\operatorname{Part}(V)$ such that for all $W\in\mathcal A_V$,
$i\in\mathcal I_V$ it holds that $l_{V,i}|_W,h_{V,i}|_W\in C^2(W,\R^k)$\dott}
\argument{\cref{eq:parameter-cylinders};
the fact that $L=\bigcup_{W\in\mathcal Q}\bigcup_{B\in\mathcal B_W}B$;
the fact that for all $B,E\in\mathcal P$ with $B\ne E$ it holds that $B\cap E=\emptyset$;
the fact that for all $V\in\mathcal Q$, $B\in\mathcal B_V$ it holds that $f|_B\in C^2(B,\R^n)$;
the fact that for all $V\in\mathcal Q$, $j\in\mathcal J_V$ it holds that
$\lambda_{V,j}\in C^2(V,\R)$; the chain rule}{
that for all $V\in\mathcal Q$, $W\in\mathcal A_V$, $t\in T$, $j\in\mathcal J_V$ it holds that
$\blockparen{f(t,y,\lambda_{V,j}(t,y))}_{y\in W_t}\in C^2(W_t,\R^n)$
and that for all $V\in\mathcal Q$, $\blockparen{t,y}\in V$ it holds that
\begin{equation}\llabel{eq:parameter-fibres}
 \begin{gathered}
 L_{t,y}=\bigcup_{i=1}^{r_V}(\alpha_{V,i}(t,y),\beta_{V,i}(t,y))
 \cup\bigcup_{j=1}^{s_V}\blockset{\lambda_{V,j}(t,y)}
 \\
 \text{and}\qquad
 \forall\,j\in\mathcal J_V\colon\lambda_{V,j}(t,y)\notin
 \bigcup_{i=1}^{r_V}(\alpha_{V,i}(t,y),\beta_{V,i}(t,y))\dott
 \end{gathered}
\end{equation}}
In the following let $\mathcal C=\bigcup_{V\in\mathcal Q}\mathcal A_V$
and let $\mathcal V=\blockset{W\in\mathcal C\colon\exists\,t\in T\colon\dim W_t=m}$ \cfload.
\argument{the fact that $\bigcup_{V\in\mathcal Q}V=T\times U$;
the fact that $\#\mathcal Q<\infty$;
the fact that for all $V,W\in\mathcal Q$ with $V\ne W$ it holds that $V\cap W=\emptyset$;
the fact that for all $V\in\mathcal Q$ it holds that
$\mathcal A_V\in\operatorname{Part}(V)$ and $\#\mathcal A_V<\infty$;
the fact that for all $W\in\mathcal C$, $t,u\in T$ with $W_t\ne\emptyset$ and $W_u\ne\emptyset$
it holds that $\dim W_t=\dim W_u$;
the fact that for all $W\in\mathcal C$, $t\in T$ with $\dim W_t=m$ it holds that $W_t$ is open;
the o-minimal dimension theorem;
the fact that $\mathcal V=\blockset{W\in\mathcal C\colon\exists\,t\in T\colon\dim W_t=m}$}{
that $\#\mathcal V\in\N\cup\blockset{0}$,
that for all $W,W'\in\mathcal V$ with $W\ne W'$ it holds that $W\cap W'=\emptyset$,
that for all $t\in T$ it holds that $\dim(U\backslash\bigcup_{W\in\mathcal V}W_t)<m$,
that for all $W\in\mathcal V$ it holds that $W$ is definable,
and that for all $W\in\mathcal V$, $t\in T$ it holds that $W_t$ is open\dott}
\argument{\cref{eq:parameter-cylinders,eq:parameter-derivative};
the fact that for all $W\in\mathcal V$, $t\in T$ it holds that $W_t$ is open;
the fact that for all $V\in\mathcal Q$, $i\in\mathcal I_V$ it holds that
$f|_{B_{V,i}}\in C^2(B_{V,i},\R^n)$;
the fact that for all $V\in\mathcal Q$, $W\in\mathcal A_V$ it holds that $W\subseteq V$;
the chain rule}{
that for all $V\in\mathcal Q$, $W\in\mathcal A_V\cap\mathcal V$, $t\in T$, $i\in\mathcal I_V$
there exists an open definable $B'\subseteq W_t\times\R$
with $B'=\blockset{\blockparen{y,E}\in W_t\times\R\colon\blockparen{t,y,E}\in B_{V,i}}$
such that $f(t,\cdot,\cdot)|_{B'}\in C^2(B',\R^n)$ and
\begin{equation}\llabel{eq:parameter-slice}
 \forall\,\blockparen{y,E}\in B'\colon
 \epsilon_{V,i}^{\mathsf T}\partial_E b(t,y,E)=\sum_{\nu=1}^k\abs{\partial_E b_\nu(t,y,E)}\dott
\end{equation}}
\end{aproof}

\begin{athm}{lemma}{lem:bands}
Assume \cref{set:profile} \cfload.
Then there exists a finite $\mathcal V\subseteq\Power{U}$ with
$\dim(U\backslash\bigcup_{V\in\mathcal V}V)<m$ and
$\forall\,V,W\in\mathcal V\colon(V\ne W)\implies(V\cap W=\emptyset)$
such that for all $V\in\mathcal V$ there exist $r,s\in\N\cup\blockset{0}$,
$\blockparen{\alpha_i}_{i=1}^r,\blockparen{\beta_i}_{i=1}^r\in(C^2(V,\R))^r$,
$\blockparen{\lambda_j}_{j=1}^s\in(C^2(V,\R))^s$,
$\blockparen{e_i}_{i=1}^r\in(C^2(V\times(0,1),\R))^r$,
$\blockparen{\sigma_i}_{i=1}^r\in(C^2(V\times(0,1),K))^r$,
$\blockparen{\tau_j}_{j=1}^s\in(C^2(V,K))^s$ such that
the following statements hold:
\cfadd{def:dimension}\cfadd{def:point}\cfadd{definition:definable-function}%
\begin{enumerate}[label=(\roman*),ref=\roman*]
\item\llabel{it:band-base}
It holds that $V$ is open and definable.
\item\llabel{it:band-functions}
It holds for all $i\in\N\cap(0,r+1)$ that
$\alpha_i$, $\beta_i$, $e_i$, and $\sigma_i$ are definable.
\item\llabel{it:band-graphs}
It holds for all $j\in\N\cap(0,s+1)$ that $\lambda_j$ and $\tau_j$ are definable.
\item\llabel{it:band-order}
It holds for all $y\in V$ that
$\forall\,i\in\N\cap(0,r+1)\colon\alpha_i(y)<\beta_i(y)$ and
$\forall\,i\in\N\cap(0,r)\colon\beta_i(y)\le\alpha_{i+1}(y)$.
\item\llabel{it:graph-order}
It holds for all $y\in V$ that
$\forall\,j\in\N\cap(0,s)\colon\lambda_j(y)<\lambda_{j+1}(y)$ and
$\forall\,j\in\N\cap(0,s+1)\colon\lambda_j(y)\notin\bigcup_{i=1}^r(\alpha_i(y),\beta_i(y))$.
\item\llabel{it:band-range}
It holds for all $y\in V$ that
\begin{equation}\llabel{eq:band-range}
 \blockset{E\in\R\colon\blockparen{y,E}\in\mathcal E}
 =\bigcup_{i=1}^r(\alpha_i(y),\beta_i(y))\cup\bigcup_{j=1}^s\blockset{\lambda_j(y)}.
\end{equation}
\item\llabel{it:band-inverse}
It holds for all $y\in V$, $i\in\N\cap(0,r+1)$ that
$e_i(y,\cdot)\colon(0,1)\to(\alpha_i(y),\beta_i(y))$ is strictly increasing and bijective.
\item\llabel{it:band-triple}
It holds for all $i\in\N\cap(0,r+1)$ that
$\blockparen{\mathfrak m(y,e_i(y,v))}_{\blockparen{y,v}\in V\times(0,1)}
\in C^2(V\times(0,1),\R^{2k+m})$.
\item\llabel{it:band-position}
It holds for all $i\in\N\cap(0,r+1)$, $y\in V$, $v\in(0,1)$ that
$\sigma_i(y,v)=\widehat\sigma(y,e_i(y,v))$ and
$\abs{\partial_v\sigma_i(y,v)}\le k\operatorname{diam}(K)$.
\item\llabel{it:band-chain}
It holds for all $i\in\N\cap(0,r+1)$, $y\in V$, $v\in(0,1)$, $E\in\R$ with
$E=e_i(y,v)$ that
\begin{equation}\llabel{eq:band-chain}
 \begin{gathered}
 0<\partial_v e_i(y,v)=a(y)A^*(y,E)^{\mathsf T}\partial_v\sigma_i(y,v)
\\
 \text{and}\qquad \nabla_y e_i(y,v)=q^*(y,E)+a(y)D_y\sigma_i(y,v)^{\mathsf T}A^*(y,E).
 \end{gathered}
\end{equation}
\item\llabel{it:graph-triple}
It holds for all $j\in\N\cap(0,s+1)$ that
$\blockparen{\mathfrak m(y,\lambda_j(y))}_{y\in V}\in C^2(V,\R^{2k+m})$.
\item\llabel{it:graph-chain}
It holds for all $j\in\N\cap(0,s+1)$, $y\in V$, $E\in\R$ with $E=\lambda_j(y)$ that
\begin{equation}\llabel{eq:graph-chain}
 \tau_j(y)=\widehat\sigma(y,E)\qquad\text{and}\qquad
 \nabla\lambda_j(y)=q^*(y,E)+a(y)D\tau_j(y)^{\mathsf T}A^*(y,E).
\end{equation}
\end{enumerate}
\cfout
\end{athm}
\begin{aproof}
Throughout this proof let $T=\blockset{0}$, let $L=T\times\mathcal E$,
let $f\colon L\to\R^{2k+m}$ satisfy for all $\blockparen{y,E}\in\mathcal E$
that $f(0,y,E)=\mathfrak m(y,E)$, and let
$\mathcal O=\blockset{V\in\Power U\colon V\text{ is open and definable}}$%
\cfadd{definition:definable-function} \cfload.
\argument{the assumption that $H$ is bounded and definable;
the fact that $\mathcal E$ is definable;
the fact that $\mathfrak m$ is definable;
the fact that $\widehat\sigma(\mathcal E)\subseteq K$;
the assumption that $K$ is compact;
\cref{eq:profile-selection};
the fact that $T=\blockset{0}$;
the fact that $L=T\times\mathcal E$;
the fact that for all $\blockparen{y,E}\in\mathcal E$ it holds that $f(0,y,E)=\mathfrak m(y,E)$;
\cref{lem:band-cells}}{
that there exists a finite $\mathcal V\subseteq\mathcal O$ with
$\dim(U\backslash\bigcup_{V\in\mathcal V}V)<m$ and
$\forall\,V,W\in\mathcal V\colon(V\ne W)\implies(V\cap W=\emptyset)$
such that for all $V\in\mathcal V$ there exist $r,s\in\N\cup\blockset{0}$,
$\blockparen{B_i}_{i=1}^r\in(\Power{\mathcal E})^r$,
$\blockparen{\epsilon_i}_{i=1}^r\in(\blockset{-1,1}^k)^r$,
a definable $\alpha\in C^2(V,\R^r)$, a definable $\beta\in C^2(V,\R^r)$,
a definable $\lambda\in C^2(V,\R^s)$, a definable $l\in C^2(V,(\R^k)^r)$,
and a definable $h\in C^2(V,(\R^k)^r)$ such that
\begin{equation}\llabel{eq:band-cover}
 \begin{gathered}
 \forall\,y\in V\colon\blockset{E\in\R\colon\blockparen{y,E}\in\mathcal E}
 =\bigcup_{i=1}^r(\alpha_i(y),\beta_i(y))\cup\bigcup_{j=1}^s\blockset{\lambda_j(y)},\\
 \forall\,y\in V\ \forall\,i\in\N\cap(0,r+1)\colon
 \alpha_i(y)<\beta_i(y),\qquad
 \forall\,y\in V\ \forall\,i\in\N\cap(0,r)\colon\beta_i(y)\le\alpha_{i+1}(y),\\
 \forall\,y\in V\ \forall\,j\in\N\cap(0,s)\colon\lambda_j(y)<\lambda_{j+1}(y),\\
 \forall\,y\in V\ \forall\,j\in\N\cap(0,s+1)\colon
 \lambda_j(y)\notin\bigcup_{i=1}^r(\alpha_i(y),\beta_i(y)),\\
 \forall\,j\in\N\cap(0,s+1)\colon
 \blockparen{\mathfrak m(y,\lambda_j(y))}_{y\in V}\in C^2(V,\R^{2k+m}),\\
 \forall\,i\in\N\cap(0,r+1)\colon
 B_i=\blockset{\blockparen{y,E}\in V\times\R\colon\alpha_i(y)<E<\beta_i(y)},\\
 \forall\,i\in\N\cap(0,r+1)\colon\mathfrak m|_{B_i}\in C^2(B_i,\R^{2k+m}),\\
 \forall\,i\in\N\cap(0,r+1)\ \forall\,\blockparen{y,E}\in B_i\colon
 \epsilon_i^{\mathsf T}\partial_E\widehat\sigma(y,E)
 =\sum_{\nu=1}^k\abs{\partial_E\widehat\sigma_\nu(y,E)},
\\
 \text{and}\qquad \forall\,i\in\N\cap(0,r+1)\ \forall\,y\in V\colon
 \limsup_{x\searrow\alpha_i(y)}\abs{\widehat\sigma(y,x)-l_i(y)}
 +\limsup_{x\nearrow\beta_i(y)}\abs{\widehat\sigma(y,x)-h_i(y)}=0%
 \cfadd{def:dimension}\dott
 \end{gathered}
\end{equation}}
In the following let $V\in\mathcal V$ \cfload.
In the following for every $j\in\N\cap(0,s+1)$ let $\tau_j\colon V\to K$ satisfy
for all $y\in V$ that $\tau_j(y)=\widehat\sigma(y,\lambda_j(y))$ \cfload.
\argument{\cref{lem:band-cells.it:parameter-graph} of \cref{lem:band-cells};
\cref{eq:profile-selection,eq:band-cover};
the fact that $\widehat\sigma$ and $\lambda$ are definable}{
that for all $j\in\N\cap(0,s+1)$ it holds that
$\blockparen{\mathfrak m(y,\lambda_j(y))}_{y\in V}\in C^2(V,\R^{2k+m})$,
that $\tau_j\in C^2(V,K)$, and that $\tau_j$ is definable\dott}
\argument{\cref{eq:band-cover};
the fact that for all $j\in\N\cap(0,s+1)$ it holds that
$\lambda_j\in C^2(V,\R)$ and
$\blockparen{\mathfrak m(y,\lambda_j(y))}_{y\in V}\in C^2(V,\R^{2k+m})$;
the fact that for all $j\in\N\cap(0,s+1)$, $y\in V$ it holds that
$\tau_j(y)=\widehat\sigma(y,\lambda_j(y))$;
\cref{lem:level-chain}}{
that for all $j\in\N\cap(0,s+1)$, $y\in V$ it holds that
$\nabla\lambda_j(y)=q^*(y,\lambda_j(y))+a(y)D\tau_j(y)^{\mathsf T}A^*(y,\lambda_j(y))$\dott}
In the following let $i\in\N\cap(0,r+1)$ \cfload.
\argument{\cref{eq:band-cover};
the fact that $\alpha$ and $\beta$ are continuous and definable;
the fact that $V$ is open and definable}{
that $B_i$ is open and definable and that $B_i\subseteq\mathcal E$\dott}
\argument{the fact that $B_i$ is open and definable; the fact that $B_i\subseteq\mathcal E$;
the fact that $\mathfrak m|_{B_i}\in C^2(B_i,\R^{2k+m})$;
\cref{lem:level-chain}; the chain rule}{
that for all $\blockparen{y,E}\in B_i$ it holds that
\begin{equation}\llabel{eq:band-unit}
 1=a(y)A^*(y,E)^{\mathsf T}\partial_E\widehat\sigma(y,E)\dott
\end{equation}}
In the following let $g\colon B_i\to\R$ and $\ell\colon V\to\R$
satisfy for all $\blockparen{y,E}\in B_i$ that
$g(y,E)=\epsilon_i^{\mathsf T}(\widehat\sigma(y,E)-l_i(y))$ and
$\ell(y)=\epsilon_i^{\mathsf T}(h_i(y)-l_i(y))$ \cfload.
\argument{\cref{eq:band-unit,eq:band-cover};
the fact that for all $\blockparen{y,E}\in B_i$ it holds that
$g(y,E)=\epsilon_i^{\mathsf T}(\widehat\sigma(y,E)-l_i(y))$}{
that for all $\blockparen{y,E}\in B_i$ it holds that
\begin{equation}\llabel{eq:band-increasing}
 0<\abs{\partial_E\widehat\sigma(y,E)}
 \le\sum_{\nu=1}^k\abs{\partial_E\widehat\sigma_\nu(y,E)}
 =\partial_E g(y,E)\dott
\end{equation}}
\argument{\cref{eq:band-increasing,eq:band-cover};
the fact that for all $y\in V$ it holds that $\ell(y)=\epsilon_i^{\mathsf T}(h_i(y)-l_i(y))$;
the fact that $\widehat\sigma(B_i)\subseteq K$;
the fact that $\epsilon_i\in\blockset{-1,1}^k$;
the assumption that $K$ is compact;
the mean value theorem; the intermediate value theorem}{
that for all $y\in V$ it holds that $l_i(y),h_i(y)\in K$, that $0<\ell(y)\le k\operatorname{diam}(K)$,
and that $g(y,\cdot)\colon(\alpha_i(y),\beta_i(y))\to(0,\ell(y))$ is strictly increasing and bijective\dott}
\argument{the fact that $g$ and $\ell$ are definable;
the fact that for all $y\in V$ it holds that $0<\ell(y)$
and that $g(y,\cdot)\colon(\alpha_i(y),\beta_i(y))\to(0,\ell(y))$ is strictly increasing and bijective;
the fact that $g\in C^2(B_i,\R)$;
the fact that $\ell\in C^2(V,\R)$;
\cref{eq:band-increasing}; the implicit function theorem}{
that there exists a definable $e_i\in C^2(V\times(0,1),\R)$ such that for all $y\in V$,
$v\in(0,1)$ it holds that
\begin{equation}\llabel{eq:band-coordinate}
 \blockparen{y,e_i(y,v)}\in B_i,\quad
 g(y,e_i(y,v))=v\ell(y),\quad\text{and}\quad
 \partial_v e_i(y,v)=(\partial_E g(y,e_i(y,v)))^{-1}\ell(y)>0\dott
\end{equation}}
In the following let $\sigma_i\colon V\times(0,1)\to K$ satisfy for all $y\in V$,
$v\in(0,1)$ that $\sigma_i(y,v)=\widehat\sigma(y,e_i(y,v))$ \cfload.
\argument{\cref{eq:band-coordinate,eq:profile-selection};
the fact that $e_i$ and $\mathfrak m$ are definable;
the fact that $e_i\in C^2(V\times(0,1),\R)$;
the fact that $\mathfrak m|_{B_i}\in C^2(B_i,\R^{2k+m})$;
the fact that for all $y\in V$ it holds that
$g(y,\cdot)\colon(\alpha_i(y),\beta_i(y))\to(0,\ell(y))$ is bijective;
the chain rule}{
that $\sigma_i$ is definable, that $\sigma_i\in C^2(V\times(0,1),K)$,
that $\blockparen{\mathfrak m(y,e_i(y,v))}_{\blockparen{y,v}\in V\times(0,1)}
\in C^2(V\times(0,1),\R^{2k+m})$, and that for all $y\in V$ it holds that
$e_i(y,\cdot)\colon(0,1)\to(\alpha_i(y),\beta_i(y))$ is strictly increasing and bijective\dott}
\argument{\cref{eq:band-coordinate,eq:band-increasing};
the fact that for all $y\in V$ it holds that $\ell(y)\le k\operatorname{diam}(K)$;
the fact that for all $y\in V$, $v\in(0,1)$ it holds that
$\sigma_i(y,v)=\widehat\sigma(y,e_i(y,v))$; the chain rule}{
that for all $y\in V$, $v\in(0,1)$ it holds that
\begin{equation}\llabel{eq:band-speed}
 \abs{\partial_v\sigma_i(y,v)}
 =\abs{\partial_E\widehat\sigma(y,e_i(y,v))}\partial_v e_i(y,v)
 \le\ell(y)\le k\operatorname{diam}(K)\dott
\end{equation}}
\argument{\cref{eq:band-coordinate};
the fact that for all $y\in V$, $v\in(0,1)$ it holds that
$\sigma_i(y,v)=\widehat\sigma(y,e_i(y,v))$;
the fact that $\blockparen{\mathfrak m(y,e_i(y,v))}_{\blockparen{y,v}\in V\times(0,1)}
\in C^2(V\times(0,1),\R^{2k+m})$;
the fact that $e_i$ is definable and twice continuously differentiable;
\cref{lem:level-chain}}{
that for all $y\in V$, $v\in(0,1)$, $E\in\R$ with $E=e_i(y,v)$
it holds that $0<\partial_v e_i(y,v)=a(y)A^*(y,E)^{\mathsf T}\partial_v\sigma_i(y,v)$ and
$\nabla_y e_i(y,v)=q^*(y,E)+a(y)D_y\sigma_i(y,v)^{\mathsf T}A^*(y,E)$\dott}
\end{aproof}

\begin{athm}{setting}{set:comparison}
Assume \cref{set:profile}, let $\mathcal T$ be a complete open family on $U$,
assume for all open $V\in\mathcal T$ and all bounded definable $f\in C^1(V,\R)$
that $a Df=o_{\mathcal T}(1)$,
let $\mathfrak p\in\N$, $L\in[1,\infty)$, let $\psi\in C^2(U,\R^{\mathfrak p})$ be bounded and definable,
let $Y\colon D_K\to\R^m$ and $Z\colon D_K\to\R^k$ be functions,
assume for all $\blockparen{y,u}\in D_K$ that $\Pi(u)Z(y,u)=Z(y,u)$,
for every $V\subseteq U$ let $\mathcal U(V)=D_K\cap(V\times K)$,
for every $\blockparen{y,u}\in D_K$ let $p(y,u)=\abs{D\psi(y)Y(y,u)}$,
and assume for all $\varepsilon\in(0,\infty)$ that
\begin{equation}\llabel{nri:tilted:actual}
 \begin{gathered}
 \exists\,V\in\mathcal T\ \forall\,\blockparen{y,u}\in \mathcal U(V)\colon\\
 \max\blockset{\abs{Y(y,u)+(G(y))^{-1}q(y,u)},\abs{a(y)Z(y,u)+A(y,u)}}
 \le\varepsilon\abs{A(y,u)}+L a(y)p(y,u)
 \end{gathered}\cfadd{def:base-family}\cfadd{def:uniform}%
 \cfadd{definition:definable-function}\ifnocf.
\end{equation}
\cfload[.]
\end{athm}

\begin{athm}{setting}{set:reserve}
Assume \cref{set:comparison}, let $V\in\mathcal T$ be open, let $n\in\N$,
let $j\in C^2(V,\R^n)$ be bounded and definable,
assume for all $y\in V$, $b\in\R^m$ that $\abs{D\psi(y)b}\le\abs{Dj(y)b}$,
let $\mathcal H=\mathcal E\cap(V\times\R)$,
let $X\colon\mathcal H\to\R^m$, $P\colon\mathcal H\to[0,\infty)$, and
$\mu\colon\mathcal H\to[0,\infty)$ satisfy for all $\blockparen{y,E}\in\mathcal H$ that
\begin{equation}\llabel{eq:reserve}
 \begin{gathered}
 X(y,E)=-(G(y))^{-1}q^*(y,E),\qquad P(y,E)=\abs{Dj(y)X(y,E)},\\
 \text{and}\qquad \mu(y,E)=\blockparen{\abs{A^*(y,E)}^2+(a(y)P(y,E))^2}^{1/2},
 \end{gathered}
\end{equation}
and let $S\colon \mathcal U(V)\to[0,\infty)$, $Q\colon \mathcal U(V)\to\R$, and
$b\colon \mathcal U(V)\to\R^m$ satisfy for all $\blockparen{y,u}\in \mathcal U(V)$,
$E\in\R$ with $E=H(y,u)$ that
\begin{equation}\llabel{eq:work-square}
 \begin{gathered}
 b(y,u)=q(y,u)-q^*(y,E),\qquad
 (S(y,u))^2=b(y,u)^{\mathsf T}(G(y))^{-1}b(y,u)+\abs{A(y,u)}^2+\abs{A^*(y,E)}^2,\\
 \text{and}\qquad Q(y,u)=-b(y,u)^{\mathsf T}Y(y,u)-a(y)A(y,u)^{\mathsf T}Z(y,u)
 \end{gathered}\cfadd{definition:definable-function}\ifnocf.
\end{equation}
\cfload[.]
\end{athm}

\begin{athm}{lemma}{lem:work-square}
Assume \cref{set:reserve} and let $B=4L(1+\Lambda)$ \cfload.
Then there exist $R\in[1,\infty)$, $W\in\mathcal T$ with $W\subseteq V$
such that for all $\blockparen{y,u}\in \mathcal U(W)$, $E\in\R$ with $E=H(y,u)$
the following statements hold:
\begin{enumerate}[label=(\roman*),ref=\roman*]
\item\llabel{it:work-raw}
It holds that
\begin{equation}\llabel{eq:work-raw}
 Q(y,u)\ge 7(S(y,u))^2/16-Ba(y)p(y,u)S(y,u).
\end{equation}
\item\llabel{it:work-speed}
It holds that $a(y)\abs{Z(y,u)}\le2S(y,u)+La(y)p(y,u)$.
\item\llabel{it:work-source}
It holds that $a(y)\abs{Dj(y)Y(y,u)}\le 2a(y)P(y,E)+S(y,u)$.
\item\llabel{it:work-divided}
It holds that
\begin{equation}\llabel{eq:work-divided}
 Q(y,u)\ge\mu(y,E)\blockparen{S(y,u)/8-R a(y)\abs{Dj(y)Y(y,u)}}.
\end{equation}
\end{enumerate}
\cfout
\end{athm}
\begin{aproof}
Throughout this proof let $\mathfrak R=1+8B^2$, let $R=2\mathfrak R$,
let $\delta=(64B\mathfrak R)^{-1}$, and let $\varepsilon=(16B)^{-1}$ \cfload.
\argument{\cref{nri:tilted:actual};
the assumption that for all open $V_0\in\mathcal T$ and all bounded definable
$f\in C^1(V_0,\R)$ it holds that $a Df=o_{\mathcal T}(1)$;
the assumption that $j$ is bounded, definable, and twice continuously differentiable;
the assumption that $\mathcal T$ is a complete open family on $U$}{
that there exists $W\in\mathcal T$ with $W\subseteq V$ such that
for all $\blockparen{y,u}\in \mathcal U(W)$ it holds that
\begin{equation}\llabel{eq:work-cut}
 \begin{gathered}
 B a(y)\norm{Dj(y)}\le\delta\\
 \text{and}\qquad \max\blockset{\abs{Y(y,u)+(G(y))^{-1}q(y,u)},\abs{a(y)Z(y,u)+A(y,u)}}
 \le\varepsilon\abs{A(y,u)}+La(y)p(y,u)\dott
 \end{gathered}
\end{equation}}
In the following let $\blockparen{y,u}\in \mathcal U(W)$, let $E=H(y,u)$,
let $s=S(y,u)$, let $t=a(y)p(y,u)$, let $v=a(y)\abs{Dj(y)Y(y,u)}$,
let $w=a(y)P(y,E)$, and let $M=(G(y))^{-1}$ \cfload.
\argument{\cref{eq:fixed-level-closure};
the fact that $\blockparen{y,u}\in D_K$; the fact that $E=H(y,u)$}{
that $\blockparen{y,E}\in\mathcal E$ and $\mathfrak z(y,u)\in\mathcal K_{y,E}$\dott}
\argument{\cref{eq:profile-selection};
the fact that $\mathfrak z(y,u)\in\mathcal K_{y,E}$;
the fact that for all $\alpha,\beta\in\R$, $c,d\in\R^{2k+m}$ with
$\blockparen{\alpha,c}\preceq_{\rm lex}\blockparen{\beta,d}$ it holds that $\alpha\le\beta$}{
that $F(y,\mathfrak m(y,E))\le F(y,\mathfrak z(y,u))$\cfadd{def:profile-lex}\dott}
\argument{the fact that $F(y,\mathfrak m(y,E))\le F(y,\mathfrak z(y,u))$;
\cref{eq:profile-selection};
the fact that $\mathfrak z(y,u)=\blockparen{u,q(y,u),A(y,u)}$;
the assumption that for all $\blockparen{z,c,d}\in K\times\R^m\times\R^k$ it holds that
$F(y,z,c,d)=c^{\mathsf T}(G(y))^{-1}c+\abs d^2$}{
that
\begin{equation}\llabel{eq:profile-min}
 q^*(y,E)^{\mathsf T}M q^*(y,E)+\abs{A^*(y,E)}^2
 \le q(y,u)^{\mathsf T}M q(y,u)+\abs{A(y,u)}^2\dott
\end{equation}}
\argument{\cref{eq:work-square,eq:profile-min}; the fact that $M=M^{\mathsf T}$;
the fact that $E=H(y,u)$}{
that
\begin{equation}\llabel{eq:work-polarization}
 2b(y,u)^{\mathsf T}M q(y,u)+2\abs{A(y,u)}^2
 =s^2+F(y,\mathfrak z(y,u))-F(y,\mathfrak m(y,E))\ge s^2\dott
\end{equation}}
\argument{\cref{eq:work-square}; the fact that $M=(G(y))^{-1}$;
the assumption that $G(y)$ is symmetric and positive definite;
the assumption that $\max\blockset{\norm{G(y)},\norm M}\le\Lambda$;
the spectral theorem}{
that $\abs{b(y,u)}\le\Lambda^{1/2}s$ and $\abs{M b(y,u)}\le\Lambda^{1/2}s$\dott}
\argument{\cref{eq:work-cut,eq:work-square,eq:work-polarization,eq:reserve};
the fact that $\abs{b(y,u)}\le\Lambda^{1/2}s$;
the fact that $\abs{M b(y,u)}\le\Lambda^{1/2}s$;
the fact that $B=4L(1+\Lambda)$;
the fact that $\varepsilon=(16B)^{-1}$;
the fact that $t=a(y)p(y,u)$;
the Cauchy--Schwarz inequality; the triangle inequality}{
that
\begin{equation}\llabel{eq:work-error}
 \begin{gathered}
 Q(y,u)\ge s^2/2-(1+\Lambda^{1/2})s(\varepsilon s+Lt)\ge 7s^2/16-Bts,\\
 a(y)\abs{Z(y,u)}\le 2s+Lt,\\
 \text{and}\qquad\abs{Y(y,u)-X(y,E)}\le B(s+t)\dott
 \end{gathered}
\end{equation}}
\argument{\cref{eq:work-cut,eq:work-error,eq:reserve};
the assumption that $\abs{D\psi(y)Y(y,u)}\le\abs{Dj(y)Y(y,u)}$;
the reverse triangle inequality}{
that $t\le v$, $\abs{v-w}\le\delta(s+v)$, $v\le2w+2\delta s$,
and $w\le2v+\delta s$\dott}
\argument{\cref{eq:work-error}; the fact that $t\le2w+2\delta s$;
the fact that $2B\delta\le1/16$; Young's inequality}{
that
\begin{equation}\llabel{eq:work-young}
 Q(y,u)\ge 3s^2/8-2Bws\ge s^2/4-8B^2w^2\dott
\end{equation}}
\argument{\cref{eq:reserve,eq:work-square,eq:work-young};
the fact that $w\le\mu(y,E)\le s+w$;
the fact that $s^2\ge(s-w)\mu(y,E)$;
the fact that $w\le2v+\delta s$; the fact that $\mathfrak R\delta\le1/8$;
the fact that $R=2\mathfrak R$}{
that $Q(y,u)\ge\mu(y,E)(s/4-\mathfrak R w)\ge\mu(y,E)(s/8-Rv)$\dott}
\end{aproof}

\begin{athm}{lemma}{lem:work-primitive}
Let $\mathcal S$ be an o-minimal structure, let $m\in\N$, $M\in[1,\infty)$,
let $U\subseteq\R^m$ be open and definable, let $\mathcal T$ be a complete open family
on $U$, let $V\in\mathcal T$ be open,
let $f\in C^1(V\times(0,1),(0,M])$ be definable, and let
$D\colon V\times[0,1]\to\R$ satisfy for all $y\in V$, $t\in[0,1]$ that
$D(y,t)=\int_0^t f(y,v)\dd v$%
\cfadd{definition:o-minimal-structure}\cfadd{definition:definable-function}\cfadd{def:base-family} \cfload.
Then there exist an open $W\in\mathcal T$, $p\in\N$, $L\in[1,\infty)$,
a bounded definable $j\in C^2(W,\R^p)$, and a nondecreasing
$d\in C([0,1],[0,M])$ with $W\subseteq V$ such that the following statements hold:
\begin{enumerate}[label=(\roman*),ref=\roman*]
\item\llabel{it:primitive-cont}
It holds that $D$ is continuous.
\item\llabel{it:primitive-increments}
It holds for all $y\in V$, $s,t\in[0,1]$
with $s\le t$ that $0\le D(y,t)-D(y,s)\le M(t-s)$.
\item\llabel{it:primitive-limit}
It holds that $\blockparen{\sup_{t\in[0,1]}\abs{D(y,t)-d(t)}}_{y\in V}=o_{\mathcal T}(1)$%
\cfadd{def:uniform}.
\item\llabel{it:primitive-row}
It holds for all $y\in W$, $b\in\R^m$ that
$\int_0^1\abs{D_y f(y,v)b}\dd v\le L\abs{Dj(y)b}$.
\item\llabel{it:primitive-strip}
For all $s,t\in[0,1]$ with $s<t$ and $d(s)<d(t)$ there exist
$l,h\in(s,t)$, $\theta\in(0,\infty)$, $E\in\mathcal T$ with $l<h$ and $E\subseteq W$
such that for all $y\in E$, $v\in[l,h]$ it holds that $f(y,v)\ge\theta$.
\end{enumerate}
\cfout
\end{athm}
\begin{aproof}
\argument{the assumption that $f$ is continuous;
the assumption that $0<f\le M$; the dominated convergence theorem;
the assumption that for all $y\in V$, $t\in[0,1]$ it holds that $D(y,t)=\int_0^t f(y,v)\dd v$}{
that $D$ is continuous and that for all $y\in V$, $s,t\in[0,1]$ with $s\le t$
it holds that $0\le D(y,t)-D(y,s)\le M(t-s)$\dott}
In the following for every $y\in V$ let
$\mathcal I_y=\blockset{J\in\Power{(0,1)}\colon J\text{ is a connected component of }
\blockset{v\in(0,1)\colon\partial_v f(y,v)\ne0}}$ \cfload.
\argument{the fact that $\blockset{\blockparen{y,v}\in V\times(0,1)\colon\partial_v f(y,v)\ne0}$ is definable;
the o-minimal uniform finiteness theorem}{
that there exists $N\in\N$ such that for all $y\in V$ it holds that $\#\mathcal I_y\le N$\dott}
\argument{the assumption that $f$ is continuously differentiable;
the intermediate value theorem;
the fact that for all $y\in V$, $J\in\mathcal I_y$, $v\in J$ it holds that $\partial_v f(y,v)\ne0$;
the fundamental theorem of calculus; the assumption that $0<f\le M$}{
that for all $y\in V$, $J\in\mathcal I_y$, $l,h\in J$ with $l<h$ it holds that
$\int_l^h\abs{\partial_v f(y,v)}\dd v=\abs{f(y,h)-f(y,l)}\le M$\dott}
\argument{the monotone convergence theorem;
the fact that for all $y\in V$ it holds that $\#\mathcal I_y\le N$;
the fact that for all $y\in V$, $J\in\mathcal I_y$, $l,h\in J$ with $l<h$ it holds that
$\int_l^h\abs{\partial_v f(y,v)}\dd v\le M$;
the fact that for all $y\in V$, $v\in(0,1)\backslash\bigcup_{J\in\mathcal I_y}J$ it holds that
$\partial_v f(y,v)=0$}{
that for all $y\in V$ it holds that
\begin{equation}\llabel{eq:kernel-variation}
 \int_0^1\abs{\partial_v f(y,v)}\dd v\le NM\dott
\end{equation}}
\argument{\cref{lem:rows,eq:kernel-variation};
the assumption that $f$ is bounded and definable;
the fact that for all $y\in V$, $v\in(0,1)$ it holds that
$\abs{\partial_v f(y,v)}\le1+\abs{\partial_v f(y,v)}$;
the fact that $\blockset{E\in\mathcal T\colon E\subseteq V}$ is a complete open family on $V$}{
that there exist an open $W\in\mathcal T$, $p\in\N$, $L\in[1,\infty)$,
and a bounded definable $j\in C^2(W,\R^p)$ with $W\subseteq V$ and $L=4m(1+NM)$ such that for all $y\in W$, $b\in\R^m$
it holds that
\begin{equation}\llabel{eq:kernel-payment}
 \int_0^1\abs{D_y f(y,v)b}\dd v
 \le 4m\abs{Dj(y)b}\int_0^1(1+\abs{\partial_v f(y,v)})\dd v
 \le4m(1+NM)\abs{Dj(y)b}=L\abs{Dj(y)b}\dott
\end{equation}}
In the following for every $n\in\N$, $i\in\N\cap[1,n]$ let
$\xi_{n,i}=(2i-1)/(2n)$ and for every $n\in\N$ let
$R_n\colon V\times[0,1]\to\R$ satisfy for all $y\in V$, $s\in[0,1]$ that
\begin{equation}\llabel{eq:kernel-mesh}
 R_n(y,s)=\sum_{i=1}^n f(y,\xi_{n,i})\max\blockset{0,\min\blockset{s,i/n}-(i-1)/n}\ifnocf.
\end{equation}
\cfload[.]
\argument{\cref{eq:kernel-variation,eq:kernel-mesh};
the fundamental theorem of calculus; the triangle inequality}{
that for all $n\in\N$, $y\in V$ it holds that
\begin{equation}\llabel{eq:kernel-approx}
 \sup_{s\in[0,1]}\abs{D(y,s)-R_n(y,s)}
 \le n^{-1}\sum_{i=1}^n\int_{(i-1)/n}^{i/n}\abs{\partial_v f(y,v)}\dd v\le NM/n\dott
\end{equation}}
\argument{\cref{lem:family,eq:kernel-mesh,eq:kernel-approx};
the assumption that $f$ is bounded and definable;
the fact that for all $n\in\N$ it holds that $\sum_{i=1}^n n^{-1}=1$}{
that for all $\varepsilon\in(0,\infty)$ there exists $E\in\mathcal T$
with $E\subseteq V$ such that for all $y,z\in E$ it holds that
$\sup_{s\in[0,1]}\abs{D(y,s)-D(z,s)}\le\varepsilon$\dott}
\argument{the completeness theorem for the uniform norm;
the fact that for all $\varepsilon\in(0,\infty)$ there exists $E\in\mathcal T$ with $E\subseteq V$
such that for all $y,z\in E$ it holds that $\sup_{s\in[0,1]}\abs{D(y,s)-D(z,s)}\le\varepsilon$;
the fact that for all $y\in V$ it holds that $D(y,\cdot)$ is nondecreasing and continuous
and that $D(y,[0,1])\subseteq[0,M]$}{
that there exists a nondecreasing $d\in C([0,1],[0,M])$ such that
\begin{equation}\llabel{eq:kernel-limit}
 \blockparen{\sup_{s\in[0,1]}\abs{D(y,s)-d(s)}}_{y\in V}=o_{\mathcal T}(1)\cfadd{def:uniform}\dott
\end{equation}}
In the following let $s,t\in[0,1]$ satisfy $s<t$ and $d(s)<d(t)$,
let $\theta=(d(t)-d(s))/4$, and for every $y\in W$ let
$A_y=\blockset{v\in(s,t)\colon f(y,v)>\theta}$ and let
$\mathcal P_y=\blockset{B\in\Power{A_y}\colon B\text{ is a connected component of }A_y}$ \cfload.
\argument{\cref{eq:kernel-limit}; the fact that $d(t)-d(s)=4\theta$;
the assumption that $0<f\le M$; the o-minimal uniform finiteness theorem}{
that there exist $\mathfrak U\in\mathcal T$, $r\in\N$ with $\mathfrak U\subseteq W$ such that
for all $y\in \mathfrak U$ it holds that
\begin{equation}\llabel{eq:kernel-mass}
 2\theta\le D(y,t)-D(y,s)\le\theta+M\int_s^t\mathbf 1_{A_y}(v)\dd v
 \quad\text{and}\quad \#\mathcal P_y\le r\dott
\end{equation}}
\argument{\cref{eq:kernel-mass}; the definable choice theorem;
the fact that for all $y\in \mathfrak U$ it holds that $A_y$ is open}{
that there exist a definable $a\colon \mathfrak U\to(s,t)$ and a definable $b\colon \mathfrak U\to(s,t)$ such that for all $y\in \mathfrak U$
it holds that $[a(y),b(y)]\subseteq A_y$ and $b(y)-a(y)\ge\theta/(2Mr)$\dott}
\argument{\cref{lem:family}; the fact that $a$ and $b$ are bounded and definable;
the fact that for all $y\in \mathfrak U$ it holds that $[a(y),b(y)]\subseteq A_y$ and
$b(y)-a(y)\ge\theta/(2Mr)$}{
that there exist $l,h\in(s,t)$, $E\in\mathcal T$ with $l<h$ and $E\subseteq \mathfrak U$
such that for all $y\in E$ it holds that $[l,h]\subseteq A_y$\dott}
\end{aproof}

\subsection{Strict crossing and the cost of displacement}

\begin{athm}{theorem}{nri:tilted:strict}
Assume \cref{set:reserve}, let $M\in[1,\infty)$,
let $e\in C^2(V\times(0,1),\R)$, $\sigma\in C^2(V\times(0,1),\R^k)$ be definable,
assume for all $y\in V$, $v\in(0,1)$, $E\in\R$ with $E=e(y,v)$
that
\begin{equation}\llabel{eq:strict-chain}
 \begin{gathered}
 \blockparen{y,E}\in\mathcal H,\qquad\abs{\partial_v\sigma(y,v)}\le M,\\
 0<\partial_v e(y,v)=a(y)A^*(y,E)^{\mathsf T}\partial_v\sigma(y,v),\\
 \text{and}\qquad\nabla_y e(y,v)=q^*(y,E)+a(y)D_y\sigma(y,v)^{\mathsf T}A^*(y,E),
 \end{gathered}
\end{equation}
assume for all $\varepsilon\in(0,\infty)$ that
\begin{equation}\llabel{eq:strict-small}
 \begin{gathered}
 \exists\,W\in\mathcal T\colon (W\subseteq V)\land
 \big(\forall\,y\in W\ \forall\,v\in(0,1)\ \forall\,c\in\R^m\colon\\
 \abs{D\psi(y)c}+\abs{D_y\sigma(y,v)c}\le\varepsilon\abs{Dj(y)c}\big),
 \end{gathered}
\end{equation}
let $f\in C^1(V\times(0,1),(0,M])$ be definable,
assume for all $y\in V$, $v\in(0,1)$ that
$\partial_v e(y,v)=a(y)\mu(y,e(y,v))f(y,v)$,
let $d\in C([0,1],\R)$ satisfy
$\blockparen{\sup_{s\in[0,1]}\abs{\int_0^s f(y,v)\dd v-d(s)}}_{y\in V}=o_{\mathcal T}(1)$,
and let $s,t\in[0,1]$ satisfy $s<t$ and $d(s)<d(t)$%
\cfadd{def:uniform}\cfadd{definition:definable-function} \cfload.
Then there exist $l,h\in(s,t)$, $W\in\mathcal T$ with $l<h$ and $W\subseteq V$
such that for all $\blockparen{y,u}\in \mathcal U(W)$, $v\in[l,h]$
with $H(y,u)=e(y,v)$ it holds that
\begin{equation}\llabel{eq:strict-contact}
 DH(y,u)\blockparen{Y(y,u),Z(y,u)}-D_y e(y,v)Y(y,u)
 \le -(S(y,u))^2/4<0\ifnocf.
\end{equation}
\cfout[.]
\end{athm}
\begin{aproof}
\argument{\cref{lem:work-primitive.it:primitive-strip} of \cref{lem:work-primitive};
the assumption that $d(s)<d(t)$;
the assumption that $s<t$;
the assumption that $\blockparen{\sup_{\xi\in[0,1]}\abs{\int_0^\xi f(y,v)\dd v-d(\xi)}}_{y\in V}=o_{\mathcal T}(1)$;
the uniqueness of limits in Hausdorff spaces}{
that there exist $l,h\in(s,t)$, $\theta\in(0,\infty)$, $W_0\in\mathcal T$
with $l<h$ and $W_0\subseteq V$ such that for all $y\in W_0$, $v\in[l,h]$
it holds that $f(y,v)\ge\theta$\dott}
In the following let $B=4L(1+\Lambda)$, let $\varepsilon=(16B(1+2M/\theta))^{-1}$,
and for every $W\subseteq V$ let
$T_W=\blockset{\blockparen{y,u,v}\in \mathcal U(W)\times[l,h]\colon H(y,u)=e(y,v)}$ \cfload.
\argument{\cref{eq:strict-chain,eq:reserve,eq:work-square};
the assumption that for all $y\in V$, $v\in(0,1)$ it holds that
$\partial_v e(y,v)=a(y)\mu(y,e(y,v))f(y,v)$ and $\abs{\partial_v\sigma(y,v)}\le M$;
the fact that for all $y\in W_0$, $v\in[l,h]$ it holds that $f(y,v)\ge\theta$;
the Cauchy--Schwarz inequality}{
that for all $\blockparen{y,u,v}\in T_{W_0}$, $E\in\R$ with $E=e(y,v)$ it holds that
\begin{equation}\llabel{eq:strict-source}
 0<\abs{A^*(y,E)}\le S(y,u)\qquad\text{and}\qquad
 a(y)P(y,E)\le\mu(y,E)\le M\theta^{-1}\abs{A^*(y,E)}\dott
\end{equation}}
\argument{\cref{lem:work-square.it:work-source,lem:work-square.it:work-raw} of \cref{lem:work-square};
\cref{eq:strict-source,eq:strict-small};
the fact that $B(1+2M/\theta)\varepsilon=1/16$;
the assumption that $\mathcal T$ is a complete open family on $U$}{
that there exists $W\in\mathcal T$ with $W\subseteq W_0$ such that for all
$\blockparen{y,u,v}\in T_W$ it holds that
\begin{equation}\llabel{eq:strict-cost}
 Ba(y)\blockparen{p(y,u)+\abs{D_y\sigma(y,v)Y(y,u)}}\le S(y,u)/16
 \qquad\text{and}\qquad Q(y,u)\ge3(S(y,u))^2/8\dott
\end{equation}}
\argument{\cref{eq:strict-chain,eq:work-square,eq:full-derivatives,eq:full-projection};
the assumption that for all $\blockparen{y,u}\in D_K$ it holds that $\Pi(u)Z(y,u)=Z(y,u)$}{
that for all $\blockparen{y,u,v}\in T_W$, $E\in\R$ with $E=e(y,v)$ it holds that
\begin{equation}\llabel{eq:strict-identity}
 \begin{aligned}
 &DH(y,u)\blockparen{Y(y,u),Z(y,u)}-D_y e(y,v)Y(y,u)\\
 &\qquad=-Q(y,u)-a(y)A^*(y,E)^{\mathsf T}D_y\sigma(y,v)Y(y,u)\dott
 \end{aligned}
\end{equation}}
\argument{\cref{eq:strict-source,eq:strict-cost,eq:strict-identity};
the Cauchy--Schwarz inequality; the fact that $B\ge1$}{
that for all $\blockparen{y,u,v}\in T_W$ it holds that
$DH(y,u)\blockparen{Y(y,u),Z(y,u)}-D_y e(y,v)Y(y,u)\le-(S(y,u))^2/4<0$\dott}
\end{aproof}

\begin{athm}{definition}{def:profile-arc}
Let $m,k\in\N$, let $D\subseteq\R^m\times\R^k$, let $Y\colon D\to\R^m$
and $Z\colon D\to\R^k$ be functions, and let $V\subseteq\R^m$ \cfload.
Then for every $s\in\R$, $t\in(s,\infty)$ and every $\gamma\colon[s,t]\to D$
we say that $\gamma$ is a profile trajectory over $V$ for $\blockparen{Y,Z}$
if and only if $\gamma\in C^1([s,t],D)$, $\gamma([s,t])\subseteq V\times\R^k$,
and $\forall\,b\in(s,t)\colon\gamma'(b)=\blockparen{Y(\gamma(b)),Z(\gamma(b))}$ \cfout.
\end{athm}

\begin{athm}{theorem}{nri:tilted:order}
Assume \cref{set:comparison} and let $M=1+k\operatorname{diam}(K)$ \cfload.
Then there exist an open $V\in\mathcal T$, $n,\mathfrak q\in\N$, $r,\mathfrak s\in\N\cup\blockset{0}$,
$R\in[1,\infty)$, a bounded definable $j\in C^2(V,\R^n)$,
a bounded definable $\ell\in C^2(V,\R^{\mathfrak q})$,
a bounded $w\in C(V\times\R,\R)$,
and $\blockparen{e_i}_{i=1}^r\in(C^2(V\times(0,1),\R))^r$,
$\blockparen{v_i}_{i=1}^r\in(C(V\times\R,[0,1]))^r$,
$\blockparen{f_i}_{i=1}^r\in(C^1(V\times(0,1),(0,M]))^r$,
$\blockparen{d_i}_{i=1}^r\in(C([0,1],[0,M]))^r$
such that the following statements hold:
\cfadd{definition:definable-function}\cfadd{def:profile-arc}\cfadd{def:uniform}%
\begin{enumerate}[label=(\roman*),ref=\roman*]
\item\llabel{it:work-amplified}
For all $\varepsilon\in(0,\infty)$ there exists $W\in\mathcal T$ with $W\subseteq V$
such that for all $y\in W$, $c\in\R^m$ it holds that
$\abs{D\psi(y)c}\le\varepsilon\abs{Dj(y)c}$.
\item\llabel{it:work-labels}
It holds for all $i\in\N\cap(0,r+1)$ that $e_i$, $v_i$, and $f_i$ are definable
and that $d_i$ is nondecreasing.
\item\llabel{it:work-inverse}
It holds for all $i\in\N\cap(0,r+1)$, $y\in V$, $v\in(0,1)$ that
$\blockparen{y,e_i(y,v)}\in\mathcal E$, $\partial_v e_i(y,v)>0$, and $v_i(y,e_i(y,v))=v$.
\item\llabel{it:work-monotone}
It holds for all $i\in\N\cap(0,r+1)$, $y\in V$ that $v_i(y,\cdot)$ is nondecreasing.
\item\llabel{it:work-ranges}
It holds for all $y\in V$ that
\begin{equation}\llabel{eq:work-ranges}
 \#\blockparen[\bigg]{\blockset{E\in\R\colon\blockparen{y,E}\in\mathcal E}
 \backslash\bigcup_{i=1}^r e_i(y,(0,1))}\le \mathfrak s.
\end{equation}
\item\llabel{it:work-range-order}
It holds for all $y\in V$, $i,j'\in\N\cap(0,r+1)$, $v,v'\in(0,1)$
with $i<j'$ that $e_i(y,v)<e_{j'}(y,v')$.
\item\llabel{it:work-length}
For all $i\in\N\cap(0,r+1)$ there exists a definable $\sigma_i\in C^2(V\times(0,1),K)$
such that for all $y\in V$, $v\in(0,1)$ it holds that
\begin{equation}\llabel{eq:work-length}
 \sigma_i(y,v)=\widehat\sigma(y,e_i(y,v))\qquad\text{and}\qquad
 f_i(y,v)\le\abs{\partial_v\sigma_i(y,v)}\le k\operatorname{diam}(K).
\end{equation}
\item\llabel{it:work-density}
It holds for all $i\in\N\cap(0,r+1)$, $y\in V$, $v\in(0,1)$, $E\in\R$
with $E=e_i(y,v)$ that
\begin{equation}\llabel{eq:work-density}
 \partial_v e_i(y,v)=a(y) f_i(y,v)
 \blockparen[\big]{\abs{A^*(y,E)}^2+(a(y))^2\abs{Dj(y)(G(y))^{-1}q^*(y,E)}^2}^{1/2}.
\end{equation}
\item\llabel{it:work-stack}
It holds for all $y\in V$, $E\in\R$ that
\begin{equation}\llabel{eq:work-stack}
 w(y,E)=\sum_{i=1}^r\int_0^{v_i(y,E)} f_i(y,v)\dd v.
\end{equation}
\item\llabel{it:work-uniform}
It holds for all $i\in\N\cap(0,r+1)$ that
$\blockparen{\sup_{t\in[0,1]}\abs{\int_0^t f_i(y,v)\dd v-d_i(t)}}_{y\in V}=o_{\mathcal T}(1)$.
\item\llabel{it:work-gaps}
It holds for all $y\in V$, $s,t\in\R$ with $s<t$ that $w(y,s)\le w(y,t)$ and
$((\blockset{y}\times(s,t))\cap\mathcal E=\emptyset)\implies(w(y,s)=w(y,t))$.
\item\llabel{it:work-section}
For all $W\in\mathcal T$ and all definable $E\colon W\to\R$ with $W\subseteq V$
there exists $b\in\R$ such that $\blockparen{w(y,E(y))}_{y\in W}\xrightarrow{\mathcal T}b$.
\item\llabel{it:work-barrier}
For all $W\in\mathcal T$, $c\in(0,\infty)$ and all definable $\mathfrak h_-\colon W\to\R$
and $\mathfrak h_+\colon W\to\R$ with $W\subseteq V$ and
$\forall\,y\in W\colon w(y,\mathfrak h_+ (y))-w(y,\mathfrak h_-(y))\ge c$
there exist $i\in\N\cap(0,r+1)$, $l,h\in(0,1)$, $\mathfrak A\in\mathcal T$
with $l<h$, $\mathfrak A\subseteq W$, and
$\forall\,y\in \mathfrak A\ \forall\,v\in[l,h]\colon \mathfrak h_-(y)<e_i(y,v)<\mathfrak h_+(y)$
such that for all $\blockparen{y,u}\in\mathcal U(\mathfrak A)$, $v\in[l,h]$
with $H(y,u)=e_i(y,v)$ it holds that
\begin{equation}\llabel{eq:work-barrier}
 DH(y,u)\blockparen{Y(y,u),Z(y,u)}-D_y e_i(y,v)Y(y,u)
 \le-\abs{A^*(y,e_i(y,v))}^2/4<0.
\end{equation}
\item\llabel{it:work-cost}
It holds for all $s\in\R$, $t\in(s,\infty)$ and all $\gamma=\blockparen{y,u}\colon[s,t]\to D_K$
with the property that $\gamma$ is a profile trajectory over $V$
for $\blockparen{Y,Z}$ that
\begin{equation}\llabel{nri:tilted:work}
 w(y(t),H(\gamma(t)))-w(y(s),H(\gamma(s)))
 \le-2^{-4}\int_s^t\abs{u'(b)}\dd b+R\int_s^t\abs{(\ell\circ y)'(b)}\dd b.
\end{equation}
\item\llabel{it:work-no-up}
For all $\varepsilon\in(0,\infty)$ there exists $W\in\mathcal T$ with $W\subseteq V$
such that for all $s\in\R$, $t\in(s,\infty)$ and all $\gamma=\blockparen{y,u}\colon[s,t]\to D_K$
with the property that $\gamma$ is a profile trajectory over $W$
for $\blockparen{Y,Z}$ it holds that
\begin{equation}\llabel{nri:tilted:no-up}
 w(y(t),H(\gamma(t)))-w(y(s),H(\gamma(s)))\le\varepsilon.
\end{equation}
\end{enumerate}
\cfout
\end{athm}
\begin{aproof}
\argument{\cref{lem:bands}; the assumption that $\mathcal T$ is a complete open family on $U$;
the fact that for all finite $\mathcal V\subseteq\Power{U}$ with
$\dim(U\backslash\bigcup_{V\in\mathcal V}V)<m$ and with the property that
for all $V\in\mathcal V$ it holds that $V$ is definable we have that
$\mathcal V\cap\mathcal T\ne\emptyset$}{
that there exist an open $\mathfrak V\in\mathcal T$, $r,\mathfrak s\in\N\cup\blockset{0}$, $I,J\in\Power{\N}$,
a definable $\alpha\in C^2(\mathfrak V,\R^r)$, a definable $\beta\in C^2(\mathfrak V,\R^r)$,
a definable $\lambda\in C^2(\mathfrak V,\R^{\mathfrak s})$, a definable $e\in C^2(\mathfrak V\times(0,1),\R^r)$,
a definable $\sigma\in C^2(\mathfrak V\times(0,1),K^r)$,
and a definable $\tau\in C^2(\mathfrak V,K^{\mathfrak s})$ with $I=\N\cap(0,r+1)$ and $J=\N\cap(0,\mathfrak s+1)$ such that
\begin{equation}\llabel{eq:work-pieces}
 \begin{gathered}
 \forall\,y\in \mathfrak V\colon \blockset{E\in\R\colon\blockparen{y,E}\in\mathcal E}
 =\bigcup_{i=1}^r(\alpha_i(y),\beta_i(y))\cup\bigcup_{\nu=1}^{\mathfrak s}\blockset{\lambda_\nu(y)},\\
 \forall\,y\in \mathfrak V\ \forall\,i\in I\colon e_i(y,(0,1))=(\alpha_i(y),\beta_i(y)),\\
 \forall\,y\in \mathfrak V\ \forall\,i\in\N\cap(0,r)\colon \beta_i(y)\le\alpha_{i+1}(y),\\
 \forall\,y\in \mathfrak V\ \forall\,\nu\in J\colon\lambda_\nu(y)\notin\bigcup_{i=1}^r(\alpha_i(y),\beta_i(y)),
 \end{gathered}
\end{equation}
\begin{equation}\llabel{eq:work-bands}
 \begin{gathered}
 \forall\,i\in I\colon
 \blockparen{\mathfrak m(y,e_i(y,v))}_{\blockparen{y,v}\in \mathfrak V\times(0,1)}
 \in C^2(\mathfrak V\times(0,1),\R^{2k+m}),\\
 \forall\,i\in I\ \forall\,y\in \mathfrak V\ \forall\,v\in(0,1)\colon
 (\sigma_i(y,v)=\widehat\sigma(y,e_i(y,v)))\land(\abs{\partial_v\sigma_i(y,v)}\le k\operatorname{diam}(K)),\\
 \forall\,i\in I\ \forall\,y\in \mathfrak V\ \forall\,v\in(0,1)\colon
 0<\partial_v e_i(y,v)=a(y)A^*(y,e_i(y,v))^{\mathsf T}\partial_v\sigma_i(y,v),\\
 \forall\,i\in I\ \forall\,y\in \mathfrak V\ \forall\,v\in(0,1)\colon
 \nabla_y e_i(y,v)=q^*(y,e_i(y,v))+a(y)D_y\sigma_i(y,v)^{\mathsf T}A^*(y,e_i(y,v)),
 \end{gathered}
\end{equation}
\begin{equation}\llabel{eq:work-graphs}
 \begin{gathered}
 \forall\,y\in \mathfrak V\ \forall\,\nu\in J\colon\tau_\nu(y)=\widehat\sigma(y,\lambda_\nu(y)),\\
 \text{and}\qquad\forall\,y\in \mathfrak V\ \forall\,\nu\in J\colon
 \nabla\lambda_\nu(y)=q^*(y,\lambda_\nu(y))+a(y)D\tau_\nu(y)^{\mathsf T}A^*(y,\lambda_\nu(y))\dott
 \end{gathered}
\end{equation}}
\argument{\cref{eq:work-pieces,eq:work-bands}; the mean value theorem;
the assumption that $M=1+k\operatorname{diam}(K)$}{
that for all $i\in I$, $y\in \mathfrak V$ it holds that
$e_i(y,\cdot)\colon(0,1)\to(\alpha_i(y),\beta_i(y))$ is strictly increasing and bijective
and that for all $i\in I$, $y\in \mathfrak V$, $v\in(0,1)$ it holds that
$\abs{\partial_v\sigma_i(y,v)}\le M$\dott}
\argument{\cref{lem:rows}; the fact that $\#I=r$;
the fact that $\sigma$ is definable and twice continuously differentiable;
the fact that $K$ is compact;
the fact that $\sigma(\mathfrak V\times(0,1))\subseteq K^r$;
the fact that for all $i\in I$, $y\in \mathfrak V$, $v\in(0,1)$ it holds that
$\abs{\partial_v\sigma_i(y,v)}\le M$;
the fact that $\blockset{E\in\mathcal T\colon E\subseteq \mathfrak V}$ is a complete open family on $\mathfrak V$}{
that there exist an open $\mathfrak W\in\mathcal T$,
$\blockparen{\mathfrak d_i}_{i=1}^r\in\N^r$, and bounded definable
$\varphi_i\in C^2(\mathfrak W,\R^{\mathfrak d_i})$, $i\in I$, with $\mathfrak W\subseteq \mathfrak V$ such that
for all $i\in I$, $y\in \mathfrak W$, $v\in(0,1)$, $c\in\R^m$ it holds that
\begin{equation}\llabel{eq:work-position-rows}
 \abs{D_y\sigma_i(y,v)c}\le4m k^{1/2}M\abs{D\varphi_i(y)c}\dott
\end{equation}}
In the following let $\mathfrak n=\mathfrak p+k\mathfrak s+\sum_{i=1}^r \mathfrak d_i$ and let
$\varrho\colon \mathfrak W\to\R^{\mathfrak n}$ satisfy for all $y\in \mathfrak W$ that
\begin{equation}\llabel{eq:work-position-packet}
 \varrho(y)=(1+\mathfrak s+r)^{1/2}\blockparen{\psi(y),\tau(y),
 \blockparen{4m k^{1/2}M\varphi_i(y)}_{i=1}^r}\ifnocf.
\end{equation}
\cfload[.]
\argument{\cref{eq:work-position-rows,eq:work-position-packet};
the assumption that $\psi$ is bounded, definable, and twice continuously differentiable;
the fact that $\tau$ is definable and twice continuously differentiable;
the fact that $K^{\mathfrak s}$ is compact;
the fact that $\tau(\mathfrak W)\subseteq K^{\mathfrak s}$;
the fact that for all $i\in I$ it holds that $\varphi_i$ is bounded, definable, and twice continuously differentiable;
the Cauchy--Schwarz inequality}{
that $\varrho\in C^2(\mathfrak W,\R^{\mathfrak n})$, that $\varrho$ is bounded and definable, and that for all
$y\in \mathfrak W$, $c\in\R^m$, $v\in(0,1)$ it holds that
\begin{equation}\llabel{eq:work-first-packet}
 \abs{D\psi(y)c}+\sum_{\nu=1}^{\mathfrak s}\abs{D\tau_\nu(y)c}
 +\sum_{i=1}^r\abs{D_y\sigma_i(y,v)c}\le\abs{D\varrho(y)c}\dott
\end{equation}}
\argument{\cref{lem:family.it:family-convergence} of \cref{lem:family};
the fact that $\mathfrak W\in\mathcal T$; the fact that $\varrho$ is bounded and definable}{
that there exists $\zeta\in\R^{\mathfrak n}$ such that $\varrho\xrightarrow{\mathcal T}\zeta$\dott}
\argument{\cref{lem:family.it:family-interior} of \cref{lem:family};
the fact that $\varrho$ is definable;
the assumption that $\mathcal T$ is a complete open family on $U$}{
that there exists an open $\mathfrak Y\in\mathcal T$ with $\mathfrak Y\subseteq \mathfrak W$ such that for all
$\nu\in\N\cap[1,\mathfrak n]$ it holds that
$(\varrho_\nu(\mathfrak Y)=\blockset{\zeta_\nu})\lor(\zeta_\nu\notin\varrho_\nu(\mathfrak Y))$\dott}
In the following let $n=2\mathfrak n$ and let $j\colon \mathfrak Y\to\R^n$ satisfy for all $y\in \mathfrak Y$ that
$j(y)=\blockparen{\varrho(y),\blockparen{\abs{\varrho_\nu(y)-\zeta_\nu}^{1/2}}_{\nu=1}^{\mathfrak n}}$ \cfload.
\argument{the fact that $\varrho$ is bounded, definable, and twice continuously differentiable;
the fact that for all $\nu\in\N\cap[1,\mathfrak n]$ it holds that
$(\varrho_\nu(\mathfrak Y)=\blockset{\zeta_\nu})\lor(\zeta_\nu\notin\varrho_\nu(\mathfrak Y))$;
the chain rule}{
that $j\in C^2(\mathfrak Y,\R^n)$, that $j$ is bounded and definable, and that for all
$y\in \mathfrak Y$, $c\in\R^m$, $\nu\in\N\cap[1,\mathfrak n]$ it holds that
\begin{equation}\llabel{eq:root-row}
 \abs{D\varrho_\nu(y)c}=\abs{Dj_\nu(y)c}
 =2\abs{\varrho_\nu(y)-\zeta_\nu}^{1/2}\abs{Dj_{\mathfrak n+\nu}(y)c}\dott
\end{equation}}
\argument{\cref{eq:root-row}; the fact that $\varrho\xrightarrow{\mathcal T}\zeta$;
the fact that $\mathfrak Y\in\mathcal T$}{
that for all $y\in \mathfrak Y$, $c\in\R^m$ it holds that $\abs{D\varrho(y)c}\le\abs{Dj(y)c}$
and that for all $\varepsilon\in(0,\infty)$ there exists $W\in\mathcal T$
with $W\subseteq \mathfrak Y$ such that for all $y\in W$, $c\in\R^m$ it holds that
\begin{equation}\llabel{eq:work-second-packet}
 \abs{D\varrho(y)c}\le\varepsilon\abs{Dj(y)c}\dott
\end{equation}}
In the following let $\mathcal H=\mathcal E\cap(\mathfrak Y\times\R)$,
let $X\colon\mathcal H\to\R^m$, $P\colon\mathcal H\to[0,\infty)$, and
$\mu\colon\mathcal H\to[0,\infty)$ satisfy for all $\blockparen{y,E}\in\mathcal H$ that
$X(y,E)=-(G(y))^{-1}q^*(y,E)$, $P(y,E)=\abs{Dj(y)X(y,E)}$, and
$\mu(y,E)=(\abs{A^*(y,E)}^2+(a(y)P(y,E))^2)^{1/2}$, and let
$b\colon\mathcal U(\mathfrak Y)\to\R^m$, $Q\colon\mathcal U(\mathfrak Y)\to\R$, and
$S\colon\mathcal U(\mathfrak Y)\to[0,\infty)$ satisfy for all $\blockparen{y,u}\in\mathcal U(\mathfrak Y)$ that
\begin{equation}\llabel{eq:work-state}
 \begin{gathered}
 b(y,u)=q(y,u)-q^*(y,H(y,u)),\qquad
 Q(y,u)=-b(y,u)^{\mathsf T}Y(y,u)-a(y)A(y,u)^{\mathsf T}Z(y,u),\\
 \text{and}\qquad
 S(y,u)=\blockparen{b(y,u)^{\mathsf T}(G(y))^{-1}b(y,u)+\abs{A(y,u)}^2+\abs{A^*(y,H(y,u))}^2}^{1/2}\ifnocf.
 \end{gathered}
\end{equation}
\cfload[.]
\argument{\cref{eq:work-bands}; the Cauchy--Schwarz inequality;
the fact that for all $i\in I$, $y\in \mathfrak Y$, $v\in(0,1)$ it holds that
$\abs{\partial_v\sigma_i(y,v)}\le M$;
the fact that for all $\blockparen{y,E}\in\mathcal E\cap(\mathfrak Y\times\R)$ it holds that
$\mu(y,E)\ge\abs{A^*(y,E)}$}{
that for all $i\in I$, $y\in \mathfrak Y$, $v\in(0,1)$, $E\in\R$ with $E=e_i(y,v)$
it holds that
\begin{equation}\llabel{eq:work-positive}
 0<\partial_v e_i(y,v)\le Ma(y)\abs{A^*(y,E)}\le Ma(y)\mu(y,E)\dott
\end{equation}}
In the following for every $i\in I$ let $f_i\colon \mathfrak Y\times(0,1)\to(0,M]$
and $D_i\colon \mathfrak Y\times[0,1]\to[0,M]$ satisfy for all $y\in \mathfrak Y$, $v\in(0,1)$,
$t\in[0,1]$ that
\begin{equation}\llabel{eq:work-kernel}
 f_i(y,v)=\partial_v e_i(y,v)\blockparen{a(y)\mu(y,e_i(y,v))}^{-1}
 \qquad\text{and}\qquad D_i(y,t)=\int_0^t f_i(y,\xi)\dd\xi\ifnocf.
\end{equation}
\cfload[.]
\argument{\cref{eq:work-positive,eq:work-kernel};
\cref{eq:work-bands};
the fact that $j\in C^2(\mathfrak Y,\R^n)$; the fact that $j$ is definable;
the assumption that $G$ and $a$ are definable and twice continuously differentiable;
the chain rule}{
that for all $i\in I$ it holds that $f_i\in C^1(\mathfrak Y\times(0,1),(0,M])$ and
that $f_i$ is definable\dott}
\argument{\cref{eq:work-kernel,eq:work-positive,eq:work-bands,eq:work-pieces};
the Cauchy--Schwarz inequality}{
that for all $i\in I$, $y\in \mathfrak Y$, $v\in(0,1)$ it holds that
$\sigma_i(y,v)=\widehat\sigma(y,e_i(y,v))$ and
$f_i(y,v)\le\abs{\partial_v\sigma_i(y,v)}\le k\operatorname{diam}(K)$,
that for all $i,j'\in I$, $y\in \mathfrak Y$, $v,v'\in(0,1)$ with $i<j'$ it holds that
$e_i(y,v)<e_{j'}(y,v')$, and that for all $y\in \mathfrak Y$ it holds that
$\#(\blockset{E\in\R\colon\blockparen{y,E}\in\mathcal E}\backslash
\bigcup_{i=1}^r e_i(y,(0,1)))\le \mathfrak s$\dott}
\argument{\cref{lem:work-square,eq:work-state,eq:work-first-packet};
the fact that for all $y\in \mathfrak Y$, $c\in\R^m$ it holds that
$\abs{D\varrho(y)c}\le\abs{Dj(y)c}$;
the fact that $j$ is bounded, definable, and twice continuously differentiable}{
that there exist $\mathfrak R\in[1,\infty)$, $\mathfrak Z\in\mathcal T$ with $\mathfrak Z\subseteq \mathfrak Y$
such that for all $\blockparen{y,u}\in \mathcal U(\mathfrak Z)$, $E\in\R$ with $E=H(y,u)$ it holds that
\begin{equation}\llabel{eq:work-onset}
 \begin{gathered}
 Q(y,u)\ge7(S(y,u))^2/16-4L(1+\Lambda)a(y)p(y,u)S(y,u),\\
 a(y)\abs{Z(y,u)}\le2S(y,u)+La(y)p(y,u),\\
 \text{and}\qquad Q(y,u)\ge\mu(y,E)\blockparen{S(y,u)/8-\mathfrak R a(y)\abs{Dj(y)Y(y,u)}}\dott
 \end{gathered}
\end{equation}}

\argument{\cref{lem:work-primitive.it:primitive-cont,lem:work-primitive.it:primitive-limit} of \cref{lem:work-primitive};
\cref{eq:work-kernel}; the fact that $\#I=r$;
the fact that for all $i\in I$ it holds that $f_i$ is definable and continuously differentiable}{
that there exists $\blockparen{d_i}_{i=1}^r\in(C([0,1],[0,M]))^r$
such that for all $i\in I$ it holds that $D_i$ is continuous, that $d_i$ is nondecreasing,
and that
\begin{equation}\llabel{eq:work-uniform-limit}
 \blockparen{\sup_{t\in[0,1]}\abs{D_i(y,t)-d_i(t)}}_{y\in \mathfrak Y}=o_{\mathcal T}(1)\dott
\end{equation}}
\argument{\cref{lem:work-primitive.it:primitive-row} of \cref{lem:work-primitive};
\cref{eq:work-kernel}; the fact that $\#I=r$;
the fact that for all $i\in I$ it holds that $f_i$ is definable and continuously differentiable;
the fact that $\mathfrak Z\in\mathcal T$;
\cref{lem:family.it:family-interior} of \cref{lem:family};
the assumption that $\mathcal T$ is a complete open family on $U$}{
that there exist an open $V\in\mathcal T$,
$\blockparen{\rho_i}_{i=1}^r\in\N^r$, $\blockparen{\upsilon_i}_{i=1}^r\in[1,\infty)^r$,
and bounded definable $h_i\in C^2(V,\R^{\rho_i})$, $i\in I$, with $V\subseteq \mathfrak Z$ such that
for all $i\in I$, $y\in V$, $c\in\R^m$ it holds that
\begin{equation}\llabel{eq:work-kernel-rows}
 \int_0^1\abs{D_y f_i(y,v)c}\dd v\le \upsilon_i\abs{Dh_i(y)c}\dott
\end{equation}}
In the following let $\mathfrak q=n+\sum_{i=1}^r \rho_i$ and let $\ell\colon V\to\R^{\mathfrak q}$
satisfy for all $y\in V$ that
$\ell(y)=(1+r)^{1/2}\blockparen{j(y),\blockparen{\upsilon_i h_i(y)}_{i=1}^r}$ \cfload.
\argument{\cref{eq:work-kernel-rows}; the Cauchy--Schwarz inequality;
the fact that for all $y\in V$ it holds that
$\ell(y)=(1+r)^{1/2}\blockparen{j(y),\blockparen{\upsilon_i h_i(y)}_{i=1}^r}$;
the fact that $j$ is bounded, definable, and twice continuously differentiable;
the fact that for all $i\in I$ it holds that $h_i$ is bounded, definable, and twice continuously differentiable}{
that $\ell\in C^2(V,\R^{\mathfrak q})$, that $\ell$ is bounded and definable,
and that for all $y\in V$, $c\in\R^m$ it holds that
\begin{equation}\llabel{eq:work-last-packet}
 \abs{Dj(y)c}+\sum_{i=1}^r\int_0^1\abs{D_y f_i(y,v)c}\dd v\le\abs{D\ell(y)c}\dott
\end{equation}}
\argument{\cref{lem:work-primitive.it:primitive-increments} of \cref{lem:work-primitive};
\cref{eq:work-uniform-limit}; the triangle inequality}{
that for all $i\in I$, $\xi,\xi'\in[0,1]$ with $\xi\le \xi'$ it holds that
$0\le d_i(\xi')-d_i(\xi)\le M(\xi'-\xi)$\dott}
In the following for every $i\in I$ let $v_i\colon V\times\R\to[0,1]$ satisfy
for all $y\in V$, $E\in\R$ that
\begin{equation}\llabel{eq:work-inverse}
 v_i(y,E)=
 \begin{cases}
 0 &\colon E\le\alpha_i(y)\\
 (e_i(y,\cdot))^{-1}(E) &\colon \alpha_i(y)<E<\beta_i(y)\\
 1 &\colon E\ge\beta_i(y)
 \end{cases}
\end{equation}
and let $w\colon V\times\R\to\R$ satisfy for all $y\in V$, $E\in\R$ that
$w(y,E)=\sum_{i=1}^r D_i(y,v_i(y,E))$ \cfload.
\argument{\cref{eq:work-inverse,eq:work-positive};
the fact that for all $i\in I$, $y\in V$ it holds that
$e_i(y,\cdot)\colon(0,1)\to(\alpha_i(y),\beta_i(y))$ is strictly increasing and bijective;
the inverse function theorem}{
that for all $i\in I$ it holds that $v_i$ is definable and that for all
$i\in I$, $y\in V$, $E\in\R$, $v\in(0,1)$ it holds that
\begin{equation}\llabel{eq:work-cuts}
 (v_i(y,E)<v)\Leftrightarrow(E<e_i(y,v))
 \qquad\text{and}\qquad (v_i(y,E)>v)\Leftrightarrow(E>e_i(y,v))\dott
\end{equation}}
\argument{\cref{eq:work-cuts}; the fact that for all $i\in I$, $v\in(0,1)$
it holds that $e_i(\cdot,v)$ is continuous;
the open set characterization of continuity}{
that for all $i\in I$ it holds that $v_i$ is continuous
and that for all $i\in I$, $y\in V$ it holds that $v_i(y,\cdot)$ is nondecreasing\dott}
\argument{\cref{eq:work-pieces,eq:work-inverse,eq:work-kernel};
the fact that for all $i\in I$ it holds that $v_i$ and $D_i$ are continuous;
the fact that for all $i\in I$, $y\in V$ it holds that $v_i(y,\cdot)$
and $D_i(y,\cdot)$ are nondecreasing;
the fact that for all $\blockparen{y,E}\in V\times\R$ it holds that $w(y,E)=\sum_{i=1}^rD_i(y,v_i(y,E))$}{
that $w\in C(V\times\R,[0,rM])$ and that for all $y\in V$, $\omega,\omega'\in\R$
with $\omega<\omega'$ it holds that $w(y,\omega)\le w(y,\omega')$ and
$((\blockset{y}\times(\omega,\omega'))\cap\mathcal E=\emptyset)\implies(w(y,\omega)=w(y,\omega'))$\dott}
In the following let $W\in\mathcal T$ satisfy $W\subseteq V$ and
let $\mathfrak f\colon W\to\R$ be definable \cfload.
\argument{\cref{lem:family}; the fact that for all $i\in I$ it holds that
$v_i$ is definable and that $v_i(V\times\R)\subseteq[0,1]$;
the fact that $\mathfrak f$ is definable}{
that there exists $\eta\in[0,1]^r$ such that for all $i\in I$ it holds that
$\blockparen{v_i(y,\mathfrak f(y))}_{y\in W}\xrightarrow{\mathcal T}\eta_i$\dott}
\argument{the fact that for all $i\in I$ it holds that
$\blockparen{v_i(y,\mathfrak f(y))}_{y\in W}\xrightarrow{\mathcal T}\eta_i$;
\cref{eq:work-uniform-limit};
the fact that for all $i\in I$ it holds that $d_i$ is continuous;
the fact that for all $y\in W$ it holds that $w(y,\mathfrak f(y))=\sum_{i=1}^rD_i(y,v_i(y,\mathfrak f(y)))$;
the triangle inequality}{
that for all $W\in\mathcal T$ and all definable $\mathfrak f\colon W\to\R$ with $W\subseteq V$
there exists $\eta\in[0,1]^r$ such that
\begin{equation}\llabel{eq:work-limit}
 \blockparen{\blockparen{v_i(y,\mathfrak f(y))}_{i=1}^r}_{y\in W}\xrightarrow{\mathcal T}\eta
 \qquad\text{and}\qquad
 \blockparen{w(y,\mathfrak f(y))}_{y\in W}\xrightarrow{\mathcal T}\sum_{i=1}^r d_i(\eta_i)\dott
\end{equation}}
\argument{\cref{nri:tilted:strict,eq:work-first-packet,eq:work-second-packet,eq:work-kernel,eq:work-positive,eq:work-bands,eq:work-state};
\cref{eq:work-uniform-limit};
the fact that for all $i\in I$, $y\in V$, $v\in(0,1)$ it holds that
$\abs{\partial_v\sigma_i(y,v)}\le M$}{
that for all $i\in I$, $\vartheta,\varpi\in[0,1]$ with $\vartheta<\varpi$ and
$d_i(\vartheta)<d_i(\varpi)$ there exist $l,h\in(\vartheta,\varpi)$, $\mathfrak B\in\mathcal T$
with $l<h$ and $\mathfrak B\subseteq V$ such that for all $\blockparen{y,u}\in \mathcal U(\mathfrak B)$,
$v\in[l,h]$ with $H(y,u)=e_i(y,v)$ it holds that
\begin{equation}\llabel{eq:work-contact}
 DH(y,u)\blockparen{Y(y,u),Z(y,u)}-D_y e_i(y,v)Y(y,u)
 \le-\abs{A^*(y,e_i(y,v))}^2/4<0\dott
\end{equation}}
In the following let $W\in\mathcal T$ satisfy $W\subseteq V$, let $c\in(0,\infty)$, let $\mathfrak h_-\colon W\to\R$ and $\mathfrak h_+\colon W\to\R$
be definable, and assume for all $y\in W$ that $w(y,\mathfrak h_+(y))-w(y,\mathfrak h_-(y))\ge c$ \cfload.
\argument{\cref{lem:family,eq:work-limit}; the assumption that for all $y\in W$
it holds that $w(y,\mathfrak h_+(y))-w(y,\mathfrak h_-(y))\ge c$;
the fact that $c>0$; the fact that for all $i\in I$ it holds that $d_i$ is nondecreasing}{
that there exist $i\in I$, $\vartheta,\varpi\in[0,1]$ with $\vartheta<\varpi$ and
$d_i(\vartheta)<d_i(\varpi)$ such that
$\blockparen{v_i(y,\mathfrak h_-(y))}_{y\in W}\xrightarrow{\mathcal T}\vartheta$ and
$\blockparen{v_i(y,\mathfrak h_+(y))}_{y\in W}\xrightarrow{\mathcal T}\varpi$\dott}
\argument{\cref{eq:work-contact,eq:work-cuts};
the fact that $\blockparen{v_i(y,\mathfrak h_-(y))}_{y\in W}\xrightarrow{\mathcal T}\vartheta$;
the fact that $\blockparen{v_i(y,\mathfrak h_+(y))}_{y\in W}\xrightarrow{\mathcal T}\varpi$;
the fact that $d_i(\vartheta)<d_i(\varpi)$;
the assumption that $\mathcal T$ is a complete open family on $U$}{
that for all $W\in\mathcal T$, $c\in(0,\infty)$ and all definable $\mathfrak h_-\colon W\to\R$
and $\mathfrak h_+\colon W\to\R$ with $W\subseteq V$ and
$\forall\,y\in W\colon w(y,\mathfrak h_+(y))-w(y,\mathfrak h_-(y))\ge c$
there exist $i\in I$, $l,h\in(0,1)$, $\mathfrak A\in\mathcal T$
with $l<h$, $\mathfrak A\subseteq W$, and
$\forall\,y\in \mathfrak A\ \forall\,v\in[l,h]\colon \mathfrak h_-(y)<e_i(y,v)<\mathfrak h_+(y)$
such that for all $\blockparen{y,u}\in\mathcal U(\mathfrak A)$, $v\in[l,h]$
with $H(y,u)=e_i(y,v)$ it holds that
$DH(y,u)\blockparen{Y(y,u),Z(y,u)}-D_y e_i(y,v)Y(y,u)\le-\abs{A^*(y,e_i(y,v))}^2/4<0$\dott}
In the following let $\mathfrak b=4L(1+\Lambda)$ and let $R=\mathfrak R+16(\mathfrak b+1)+L+3$ \cfload.
In the following let $\varepsilon\in(0,\infty)$, $N\in\N\cap(4(r+1)M/\varepsilon,\infty)$,
let $\mathcal J=\N\cap[1,N]$, and let
\begin{equation}\llabel{eq:work-grid}
 \mathcal G=\blockset{\blockparen{i,j'}\in I\times \mathcal J\colon
 d_i((j'-1)/N)<d_i(j'/N)}\ifnocf.
\end{equation}
\cfload[.]
\argument{\cref{eq:work-contact,eq:work-grid};
the fact that $\#\mathcal G\le rN$; the fact that $\#I=r$;
\cref{eq:work-uniform-limit};
the assumption that $\mathcal T$ is a complete open family on $U$}{
that there exist $\mathfrak C\in\mathcal T$,
$\blockparen{\theta_{i,j'}}_{\blockparen{i,j'}\in\mathcal G}\in(0,1)^{\mathcal G}$
with $\mathfrak C\subseteq V$, $\forall\,i\in I\ \forall\,z\in \mathfrak C\colon
\sup_{v\in[0,1]}\abs{D_i(z,v)-d_i(v)}\le M/N$, and
$\forall\,\blockparen{i,j'}\in\mathcal G\colon(j'-1)/N<\theta_{i,j'}<j'/N$
such that for all $\blockparen{i,j'}\in\mathcal G$, $\blockparen{z,w_0}\in\mathcal U(\mathfrak C)$
with $H(z,w_0)=e_i(z,\theta_{i,j'})$ it holds that
\begin{equation}\llabel{eq:work-grid-sign}
 DH(z,w_0)\blockparen{Y(z,w_0),Z(z,w_0)}
 -D_y e_i(z,\theta_{i,j'})Y(z,w_0)<0\dott
\end{equation}}
In the following let $s,t\in\R$ satisfy $s<t$, let $\gamma=\blockparen{y,u}\colon[s,t]\to D_K$
be a profile trajectory over $V$ for $\blockparen{Y,Z}$, let $E=H\circ\gamma$,
let $g\colon[s,t]\to[0,\infty)$ satisfy for all $x\in[s,t]$ that
$g(x)=\abs{(\ell\circ y)'(x)}$, for every $i\in I$ let
$\xi_i\colon[s,t]\to[0,1]$ satisfy for all $x\in[s,t]$ that
$\xi_i(x)=v_i(y(x),E(x))$ and let $\mathfrak J_i=\xi_i^{-1}((0,1))$,
and for every $\nu\in J$ let
$T_\nu=\blockset{x\in(s,t)\colon E(x)=\lambda_\nu(y(x))}$\cfadd{def:profile-arc} \cfload.
\argument{\cref{eq:work-pieces,eq:work-inverse,eq:work-positive};
the inverse function theorem; the chain rule}{
that $(s,t)\subseteq\bigcup_{i=1}^r\mathfrak J_i\cup\bigcup_{\nu=1}^{\mathfrak s}T_\nu$,
that for all $i,j'\in I$ with $i\ne j'$ it holds that $\mathfrak J_i\cap \mathfrak J_{j'}=\emptyset$,
that for all $i\in I$, $\nu\in J$ it holds that $\mathfrak J_i\cap T_\nu=\emptyset$,
and that for all $i\in I$ it holds that $\xi_i|_{\mathfrak J_i}\in C^1(\mathfrak J_i,(0,1))$\dott}
\argument{\cref{eq:work-first-packet,eq:work-last-packet};
the fact that for all $z\in V$, $c\in\R^m$ it holds that $\abs{D\varrho(z)c}\le\abs{Dj(z)c}$;
the fact that for all $\blockparen{z,b'}\in D_K$ it holds that $p(z,b')=\abs{D\psi(z)Y(z,b')}$;
the fact that $\gamma$ is a profile trajectory over $V$ for $\blockparen{Y,Z}$;
the fact that for all $x\in[s,t]$ it holds that $g(x)=\abs{(\ell\circ y)'(x)}$; the chain rule}{
that for all $x\in(s,t)$ it holds that
\begin{equation}\llabel{eq:work-velocities}
 \begin{gathered}
 y'(x)=Y(\gamma(x)),\qquad u'(x)=Z(\gamma(x)),\\
 \text{and}\qquad
 p(\gamma(x))\le\abs{D\varrho(y(x))y'(x)}\le\abs{Dj(y(x))y'(x)}\le g(x)\dott
 \end{gathered}
\end{equation}}
\argument{\cref{eq:work-state,eq:work-bands,eq:full-derivatives,eq:full-projection};
the fact that for all $i\in I$, $x\in \mathfrak J_i$ it holds that $E(x)=e_i(y(x),\xi_i(x))$;
the fact that for all $x\in(s,t)$ it holds that $\gamma'(x)=\blockparen{Y(\gamma(x)),Z(\gamma(x))}$;
the assumption that for all $\blockparen{y,u}\in D_K$ it holds that $\Pi(u)Z(y,u)=Z(y,u)$;
the chain rule}{
that for all $i\in I$, $x\in \mathfrak J_i\cap(s,t)$, $z\in V$, $v\in(0,1)$
with $z=y(x)$ and $v=\xi_i(x)$ it holds that
\begin{equation}\llabel{eq:work-active}
 \partial_v e_i(z,v)\xi_i'(x)=-Q(\gamma(x))
 -a(z)A^*(z,E(x))^{\mathsf T}D_y\sigma_i(z,v)y'(x)\dott
\end{equation}}
\argument{\cref{eq:work-active,eq:work-kernel,eq:work-positive,eq:work-onset,eq:work-first-packet,eq:work-last-packet};
\cref{eq:work-velocities};
the Cauchy--Schwarz inequality}{
that for all $i\in I$, $x\in \mathfrak J_i\cap(s,t)$ it holds that
\begin{equation}\llabel{eq:work-active-cost}
 f_i(y(x),\xi_i(x))\xi_i'(x)
 \le-\frac{S(\gamma(x))}{8a(y(x))}+(\mathfrak R+1)g(x)
 \le-\frac{\abs{u'(x)}}{16}+(\mathfrak R+1+L)g(x)\dott
\end{equation}}
\argument{the fact that for all $\nu\in J$ it holds that $E-\lambda_\nu\circ y\in C^1([s,t],\R)$;
the fact that for all $\nu\in J$ it holds that
$\#\blockset{x\in T_\nu\colon x\notin\overline{T_\nu\backslash\blockset{x}}}\le\aleph_0$;
the fact that for all $\nu\in J$, $x\in T_\nu$ with
$x\in\overline{T_\nu\backslash\blockset{x}}$ it holds that $(E-\lambda_\nu\circ y)'(x)=0$;
the fact that for all $x\in(s,t)$ it holds that $\gamma'(x)=\blockparen{Y(\gamma(x)),Z(\gamma(x))}$; \cref{eq:work-graphs,eq:work-state,eq:full-derivatives};
the assumption that for all $\blockparen{y,u}\in D_K$ it holds that $\Pi(u)Z(y,u)=Z(y,u)$;
the chain rule}{
that for all $\nu\in J$ and Lebesgue almost all $x\in T_\nu$ it holds that
\begin{equation}\llabel{eq:work-graph}
 Q(\gamma(x))=-a(y(x))A^*(y(x),E(x))^{\mathsf T}D\tau_\nu(y(x))y'(x)\dott
\end{equation}}
\argument{\cref{eq:work-graph,eq:work-onset,eq:work-first-packet,eq:work-last-packet,eq:work-state};
\cref{eq:work-velocities};
the Cauchy--Schwarz inequality}{
that for all $\nu\in J$ and Lebesgue almost all $x\in T_\nu$ it holds that
\begin{equation}\llabel{eq:work-graph-bound}
 \begin{gathered}
 7(S(\gamma(x)))^2/16\le (\mathfrak b+1)a(y(x))g(x)S(\gamma(x))\\
 \text{and}\qquad \abs{u'(x)}\le\blockparen{32(\mathfrak b+1)/7+L}g(x)\dott
 \end{gathered}
\end{equation}}
In the following for every $\delta\in(0,1/2)$ let $\chi_\delta\colon[0,1]\to[\delta,1-\delta]$ satisfy for all $v\in[0,1]$ that
$\chi_\delta(v)=\max\blockset{\delta,\min\blockset{v,1-\delta}}$,
let $\mathfrak I_\delta=\bigcup_{i=1}^r\xi_i^{-1}((\delta,1-\delta))\cup\bigcup_{\nu=1}^{\mathfrak s}T_\nu$,
and let $\mathfrak w_\delta\colon[s,t]\to\R$ satisfy for all $x\in[s,t]$ that
\begin{equation}\llabel{eq:work-clipped}
 \mathfrak w_\delta(x)=\sum_{i=1}^r\int_\delta^{\chi_\delta(\xi_i(x))} f_i(y(x),v)\dd v\ifnocf.
\end{equation}
\cfload[.]
\argument{\cref{eq:work-clipped};
the fact that for all $i\in I$ it holds that $\xi_i$ is continuous and that $\xi_i|_{\mathfrak J_i}$ is continuously differentiable;
the fact that for all $\delta\in(0,1/2)$ it holds that $\chi_\delta$ is Lipschitz continuous;
the fact that for all $\delta\in(0,1/2)$ it holds that $\chi_\delta([0,\delta])=\blockset{\delta}$;
the fact that for all $\delta\in(0,1/2)$ it holds that $\chi_\delta([1-\delta,1])=\blockset{1-\delta}$;
the Heine--Borel theorem; the mean value theorem}{
that for all $\delta\in(0,1/2)$, $i\in I$ it holds that $\chi_\delta\circ\xi_i$ is Lipschitz continuous\dott}
\argument{Rademacher's theorem;
the fact that for all $\delta\in(0,1/2)$, $i\in I$ it holds that $\chi_\delta\circ\xi_i$ is Lipschitz continuous;
Fermat's stationary point theorem;
the fact that for all $\delta\in(0,1/2)$, $i\in I$ it holds that $(\chi_\delta\circ\xi_i)([s,t])\subseteq[\delta,1-\delta]$}{
that for all $\delta\in(0,1/2)$, $i\in I$ and Lebesgue almost all $x\in(s,t)$ with
$\xi_i(x)\notin(\delta,1-\delta)$ it holds that $(\chi_\delta\circ\xi_i)'(x)=0$\dott}
\argument{\cref{eq:work-clipped}; the Leibniz integral rule; the chain rule;
the fact that $\gamma$ is continuously differentiable;
the fact that for all $i\in I$ it holds that $f_i$ is continuously differentiable;
the fact that for all $\delta\in(0,1/2)$, $i\in I$ it holds that $\chi_\delta\circ\xi_i$ is Lipschitz continuous;
the fact that for all $\delta\in(0,1/2)$, $i\in I$ and Lebesgue almost all $x\in(s,t)$ with
$\xi_i(x)\notin(\delta,1-\delta)$ it holds that $(\chi_\delta\circ\xi_i)'(x)=0$;
the fact that for all $\delta\in(0,1/2)$ it holds that
$\chi_\delta|_{(\delta,1-\delta)}=\mathrm{Id}_{(\delta,1-\delta)}$}{
that for all $\delta\in(0,1/2)$ it holds that $\mathfrak w_\delta$ is Lipschitz continuous
and that for all $\delta\in(0,1/2)$ and Lebesgue almost all $x\in(s,t)$ it holds that
\begin{equation}\llabel{eq:work-derivative}
 \mathfrak w_\delta'(x)=\sum_{i=1}^r\int_\delta^{\chi_\delta(\xi_i(x))}D_y f_i(y(x),v)y'(x)\dd v
 +\sum_{i\in\blockset{j'\in I\colon\delta<\xi_{j'}(x)<1-\delta}}
 f_i(y(x),\xi_i(x))\xi_i'(x)\dott
\end{equation}}
\argument{\cref{eq:work-derivative,eq:work-active-cost,eq:work-graph-bound,eq:work-last-packet};
the fact that for all $i,j'\in I$ with $i\ne j'$ it holds that $\mathfrak J_i\cap \mathfrak J_{j'}=\emptyset$;
the fact that for all $i\in I$, $\nu\in J$ it holds that $\mathfrak J_i\cap T_\nu=\emptyset$;
the fact that $R=\mathfrak R+16(\mathfrak b+1)+L+3$}{
that for all $\delta\in(0,1/2)$ and Lebesgue almost all $x\in(s,t)$ it holds that
\begin{equation}\llabel{eq:work-integrand}
 \mathfrak w_\delta'(x)\le-2^{-4}\mathbf 1_{\mathfrak I_\delta}(x)\abs{u'(x)}+R g(x)\dott
\end{equation}}
\argument{\cref{eq:work-clipped,eq:work-kernel};
the fact that for all $i\in I$ it holds that $0<f_i\le M$;
the fact that for all $i\in I$, $x\in[s,t]$ it holds that $\xi_i(x)=v_i(y(x),E(x))$;
the triangle inequality}{
that for all $\delta\in(0,1/2)$, $x\in[s,t]$ it holds that
$\abs{\mathfrak w_\delta(x)-w(y(x),E(x))}\le2rM\delta$\dott}
\argument{\cref{eq:work-integrand}; the fundamental theorem of calculus for absolutely continuous functions;
the fact that for all $\delta\in(0,1/2)$ it holds that $\mathfrak w_\delta$ is Lipschitz continuous;
the fact that for all $\delta\in(0,1/2)$, $x\in[s,t]$ it holds that
$\abs{\mathfrak w_\delta(x)-w(y(x),E(x))}\le2rM\delta$;
the fact that $(s,t)\subseteq\bigcup_{i=1}^r \mathfrak J_i\cup\bigcup_{\nu=1}^{\mathfrak s}T_\nu$;
the fact that for all $x\in(s,t)$ it holds that $\limsup_{\delta\searrow0}\abs{\mathbf 1_{\mathfrak I_\delta}(x)-1}=0$;
the fact that $u'$ is continuous; the dominated convergence theorem}{
that for all $s\in\R$, $t\in(s,\infty)$ and all $\gamma=\blockparen{y,u}\colon[s,t]\to D_K$
with the property that $\gamma$ is a profile trajectory over $V$
for $\blockparen{Y,Z}$ it holds that
\begin{equation}\llabel{eq:work-recovered}
 w(y(t),H(\gamma(t)))-w(y(s),H(\gamma(s)))
 \le-2^{-4}\int_s^t\abs{u'(x)}\dd x+R\int_s^t\abs{(\ell\circ y)'(x)}\dd x\dott
\end{equation}}

In the following assume $y([s,t])\subseteq \mathfrak C$ and for every
$\blockparen{i,j'}\in\mathcal G$ let
$F_{i,j'}=E-e_i(y(\cdot),\theta_{i,j'})$ \cfload.
\argument{\cref{eq:work-grid-sign}; the chain rule;
the fact that for all $x\in(s,t)$ it holds that $\gamma'(x)=\blockparen{Y(\gamma(x)),Z(\gamma(x))}$;
the assumption that $y([s,t])\subseteq \mathfrak C$}{
that for all $\blockparen{i,j'}\in\mathcal G$, $x\in(s,t)$ with $F_{i,j'}(x)=0$
it holds that $F_{i,j'}'(x)<0$\dott}
\argument{the intermediate value theorem;
the fact that for all $\blockparen{i,j'}\in\mathcal G$ it holds that $F_{i,j'}$ is continuous;
the fact that for all $\blockparen{i,j'}\in\mathcal G$ with $F_{i,j'}(s)<0<F_{i,j'}(t)$
there exists $x\in(s,t)$ such that $x=\min F_{i,j'}^{-1}(\blockset{0})$ and $F_{i,j'}'(x)\ge0$;
the fact that for all $\blockparen{i,j'}\in\mathcal G$, $x\in(s,t)$ with $F_{i,j'}(x)=0$
it holds that $F_{i,j'}'(x)<0$; \cref{eq:work-cuts}}{
that for all $\blockparen{i,j'}\in\mathcal G$ it holds that
\begin{equation}\llabel{eq:work-grid-exclusion}
 \neg\blockparen{\xi_i(s)<\theta_{i,j'}<\xi_i(t)}\dott
\end{equation}}
\argument{\cref{eq:work-grid-exclusion,eq:work-grid};
the fact that for all $\blockparen{i,j'}\in\mathcal G$ it holds that
$(j'-1)/N<\theta_{i,j'}<j'/N$;
the fact that for all $i\in I$ it holds that $d_i$ is nondecreasing}{
that for all $i\in I$, $j'\in \mathcal J$ with $\xi_i(s)\le(j'-1)/N$ and $j'/N\le\xi_i(t)$
it holds that $d_i((j'-1)/N)=d_i(j'/N)$\dott}
\argument{the fact that for all $i\in I$, $j'\in \mathcal J$ with
$\xi_i(s)\le(j'-1)/N$ and $j'/N\le\xi_i(t)$ it holds that
$d_i((j'-1)/N)=d_i(j'/N)$;
the fact that for all $i\in I$, $\xi,\xi'\in[0,1]$ with $\xi\le \xi'$ it holds that
$0\le d_i(\xi')-d_i(\xi)\le M(\xi'-\xi)$;
the fact that for all $v\in[0,1]$ it holds that
$\#\blockset{j'\in \mathcal J\colon(j'-1)/N<v<j'/N}\le1$}{
that for all $i\in I$ it holds that $d_i(\xi_i(t))-d_i(\xi_i(s))\le2M/N$\dott}
\argument{the fact that for all $i\in I$ it holds that $d_i(\xi_i(t))-d_i(\xi_i(s))\le2M/N$;
the fact that for all $i\in I$, $z\in \mathfrak C$ it holds that
$\sup_{v\in[0,1]}\abs{D_i(z,v)-d_i(v)}\le M/N$;
the fact that for all $x\in[s,t]$ it holds that $w(y(x),E(x))=\sum_{i=1}^r D_i(y(x),\xi_i(x))$;
the assumption that $y([s,t])\subseteq \mathfrak C$; the fact that $4(r+1)M<N\varepsilon$}{
that for all $s\in\R$, $t\in(s,\infty)$ and all $\gamma=\blockparen{y,u}\colon[s,t]\to D_K$
with the property that $\gamma$ is a profile trajectory over $\mathfrak C$
for $\blockparen{Y,Z}$ it holds that
$w(y(t),H(\gamma(t)))-w(y(s),H(\gamma(s)))\le4rM/N<\varepsilon$\dott}
\end{aproof}

\subsection{The induction step for a bounded profile}

\begin{athm}{lemma}{lem:s3-lift}
Assume \cref{set:width}, let $p,e\in\R^k$, $H\in[1,\infty)$ satisfy $\abs e=1$,
let $E\subseteq\R^{m+1}$ be definable, and let
$Y\colon U\times\R\to\R^{m+1}$ satisfy for all $b\in U$, $s\in\R$ that
\begin{equation}\llabel{eq:s3-lift}
 Y(b,s)=\blockparen{b,e^{\mathsf T}h(b)+a(b)(e^{\mathsf T}p+s)}%
 \cfadd{definition:definable-function}\ifnocf.
\end{equation}
\cfload[.]
Then there exist $D\in\mathcal D$, $\vartheta,\kappa\in(0,1)$, $\lambda\in\blockset{0,1}$
and a definable $f\colon U\to[0,1]$ with
$D\subseteq\mathcal J$, $f\circ B\filterto{\mathcal D}0$, and
$(\dim E<m+1)\implies(\lambda=0)$ such that for all
$t\in D$, $b\in U$, $s\in(0,\vartheta)$, $q\in\R^{m+1}$
with $f(B(t))<s$, $\abs{b-B(t)}\le H a(B(t))$, and $\abs{q-Y(b,s)}\le\kappa a(B(t))s$
it holds that $\mathbf 1_E(q)=\lambda$\cfadd{def:dimension} \cfout.
\end{athm}
\begin{aproof}
\argument{\cref{lem:clearance.it:clear-family} of \cref{lem:clearance};
the fact that for all $A\in\mathcal T$ it holds that $\dim A=m$;
the fact that for all $A,A'\in\mathcal T$ it holds that $A\cap A'\in\mathcal T$;
the fact that for all definable $A\subseteq U$ it holds that $(A\in\mathcal T)\lor(U\backslash A\in\mathcal T)$}{
that for all finite $\mathcal P\subseteq\Power{U}$ with
$\dim(U\backslash\bigcup_{A\in\mathcal P}A)<m$ and with the property that
for all $A\in\mathcal P$ it holds that $A$ is definable we have that
$\mathcal P\cap\mathcal T\ne\emptyset$\cfadd{def:base-family}\cfadd{def:dimension}\dott}
\argument{\cref{eq:s3-lift}; the assumption that $a$ and $h$ are definable;
the assumption that $E$ is definable; the assumption that $a(U)\subseteq(0,\infty)$;
the fact that for all finite $\mathcal P\subseteq\Power{U}$ with
$\dim(U\backslash\bigcup_{A\in\mathcal P}A)<m$ and with the property that
for all $A\in\mathcal P$ it holds that $A$ is definable we have that $\mathcal P\cap\mathcal T\ne\emptyset$;
the fact that for all cells $A\subseteq U$ with $\dim A=m$ it holds that $A$ is open;
the cylindrical cell decomposition theorem \cite{vdD}}{
that there exist an open $O\in\mathcal T$, $l\in\N$,
a definable $\alpha\colon O\to[0,1]^{l+1}$, and $\tau\in\blockset{0,1}^l$
such that for all $y\in O$, $i\in\N\cap[1,l]$, $s\in\R$ it holds that
\begin{equation}\llabel{eq:s3-cuts}
 \alpha_1(y)=0,\quad \alpha_{l+1}(y)=1,\quad
 \alpha_i(y)<\alpha_{i+1}(y),\quad\text{and}\quad
 (s\in(\alpha_i(y),\alpha_{i+1}(y)))\implies(\mathbf 1_E(Y(y,s))=\tau_i)\dott
\end{equation}}
\argument{\cref{lem:family.it:family-convergence} of \cref{lem:family};
\cref{lem:clearance.it:clear-family} of \cref{lem:clearance}; \cref{eq:s3-cuts};
the fact that $O\in\mathcal T$; the fact that $\alpha$ is bounded and definable;
the fact that $\blockset{w\in[0,1]^{l+1}\colon\forall\,j\in\N\cap[1,l]\colon w_j\le w_{j+1}}$ is closed}{
that there exists $v\in[0,1]^{l+1}$ such that $\alpha\xrightarrow{\mathcal T}v$\cfadd{def:uniform},
$v_1=0$, $v_{l+1}=1$, and $\forall\,i\in\N\cap[1,l]\colon v_i\le v_{i+1}$\dott}
In the following let $i=\max\blockset{j\in\N\cap[1,l]\colon v_j=0}$,
let $\vartheta=v_{i+1}/4$, let $\lambda=\tau_i$, let $A\in[1,\infty)$ satisfy for all $y,b\in U$
that $\abs{h(y)-h(b)}\le A\abs{y-b}$,
let $\kappa=(8(2+A+\abs p))^{-1}$,
for every $y\in U$ let $L_y=\blockset{b\in\R^m\colon\abs{b-y}\le(H+1)a(y)}$,
and let $f\colon U\to[0,1]$ satisfy for all $y\in U$ that
\begin{equation}\llabel{eq:s3-cut-envelope}
 f(y)=\min\blockset{1,2\sup\blockparen{\blockset{0}\cup\blockset{\alpha_i(b)\colon b\in L_y\cap O}}}\ifnocf.
\end{equation}
\cfload[.]
\argument{\cref{eq:s3-cut-envelope,lem:clearance};
the fact that $\alpha_i$ is definable;
the fact that for all $\nu\in(0,1)$ it holds that
$\blockset{y\in O\colon\alpha_i(y)<\nu/4}\in\mathcal T$}{
that $f$ is definable and that $f\circ B\filterto{\mathcal D}0$\dott}
\argument{\cref{lem:clearance};
the fact that $\blockset{y\in O\colon\alpha_{i+1}(y)>2\vartheta}\in\mathcal T$;
the fact that $H+1\in(0,\infty)$}{
that there exists $D\in\mathcal D$ with $D\subseteq\mathcal J$ such that
for all $t\in D$, $b\in L_{B(t)}$ it holds that
\begin{equation}\llabel{eq:s3-cut-ball}
 b\in O,\qquad \alpha_{i+1}(b)>2\vartheta,\qquad
 2a(b)\ge a(B(t)),\qquad\text{and}\qquad\norm{Da(b)}\le1\dott
\end{equation}}
\argument{\cref{eq:s3-lift,eq:s3-cuts};
the fact that $O$ is open and nonempty; the assumption that $a$ is positive;
the fact that $\lambda=\tau_i$; the o-minimal dimension theorem \cite{vdD}}{
that $(\lambda=1)\implies(\dim E=m+1)$\cfadd{def:dimension}\dott}
In the following let $t\in D$, let $y=B(t)$, and let $s\in(0,\vartheta)$,
$b\in U$, $\widetilde b\in\R^m$, $r_0\in\R$, $q=\blockparen{\widetilde b,r_0}\in\R^{m+1}$
satisfy $f(y)<s$, $\abs{b-y}\le Ha(y)$, and $\abs{q-Y(b,s)}\le\kappa a(y)s$ \cfload.
\argument{the fact that $\abs{\widetilde b-b}\le\kappa a(y)s<a(y)$;
the fact that $\abs{b-y}\le Ha(y)$; the fact that $L_y$ is convex;
\cref{eq:s3-cut-ball}; the mean value theorem}{
that $b,\widetilde b\in O\cap L_y$ and $\abs{a(b)-a(\widetilde b)}\le\kappa a(y)s$\dott}
In the following let $\widetilde s=(a(\widetilde b))^{-1}(r_0-e^{\mathsf T}h(\widetilde b))-e^{\mathsf T}p$ \cfload.
\argument{\cref{eq:s3-lift,eq:s3-cut-ball};
the fact that $\abs{q-Y(b,s)}\le\kappa a(y)s$;
the fact that $\abs{h(b)-h(\widetilde b)}\le A\abs{b-\widetilde b}$;
the fact that $\abs{a(b)-a(\widetilde b)}\le\kappa a(y)s$;
the assumption that $\abs e=1$; the fact that $0<s<1$}{
that $Y(\widetilde b,\widetilde s)=q$ and
\begin{equation}\llabel{eq:s3-cut-coordinate}
 a(\widetilde b)\abs{\widetilde s-s}
 \le\kappa a(y)s(1+A+\abs p+s)\le 4^{-1}a(\widetilde b)s\dott
\end{equation}}
\argument{\cref{eq:s3-cut-coordinate,eq:s3-cut-envelope,eq:s3-cut-ball,eq:s3-cuts};
the fact that $f(y)<s<\vartheta$; the fact that $\widetilde b\in L_y$;
the fact that $Y(\widetilde b,\widetilde s)=q$; the fact that $\lambda=\tau_i$}{
that $\alpha_i(\widetilde b)<s/2<\widetilde s<2\vartheta<\alpha_{i+1}(\widetilde b)$ and
$\mathbf 1_E(q)=\lambda$\dott}
\end{aproof}

\begin{athm}{definition}{def:s3-pieces}
Let $d\in\N$, let $J\subseteq\R$ be a nonempty interval,
let $x\colon J\to\R^d$ be a function,
let $\mathcal A\in\operatorname{Part}(\R^d)$ satisfy $\#\mathcal A\in\N$,
let $\mathcal V=\blockset{Z\in\Power{J}\colon Z\text{ is convex}}$,
and let $\mathcal B=\blockset{I\subseteq J\colon I\text{ is a block}}$%
\cfadd{def:partition}\cfadd{def:blocks} \cfload.
Then we denote by $\mathfrak P(x,\mathcal A,\cdot)\colon\N\to\Power{\mathcal B}$
the function which satisfies for all $l\in\N$ that
\begin{equation}\llabel{eq:s3-pieces}
 \mathfrak P(x,\mathcal A,l)=
 \blockset[\bigg]{I\in\mathcal B\colon
 \begin{gathered}
 \exists\,\mathcal P\in\operatorname{Part}(I)\colon
 (\#\mathcal P\le l)\land(\mathcal P\subseteq\mathcal V)\land{}\\
 (\forall\,Z\in\mathcal P\ \exists\,A\in\mathcal A\colon x(Z)\subseteq A)
 \end{gathered}}\ifnocf.
\end{equation}
\cfout[.]
\end{athm}

\begin{athm}{lemma}{nri:r3:good}
Assume \cref{set:width}, assume $k\ge2$, assume that $x$ has the block bound
$\mathcal I_{k-1}$ in $\mathcal S$, let $K\in[1,\infty)$,
let $\mathcal A\in\operatorname{Part}(\R^d)$ satisfy $\#\mathcal A\in\N$,
assume for all $A\in\mathcal A$ that $A$ is definable,
let $\blockparen{b,\zeta}\colon J\to\R^m\times\R^k$ satisfy $\blockparen{b,\zeta}=x$,
let $u=\frac{n}{a\circ B}$, let $S=\blockset{w\in\R^k\colon\abs w\le K}$,
let $\mathcal L=u^{-1}(S)$, and let $v\colon b^{-1}(U)\to\R^k$
satisfy for all $t\in b^{-1}(U)$ that $a(b(t))v(t)=\zeta(t)-h(b(t))$%
\cfadd{def:rank-bound}\cfadd{def:partition}\cfadd{def:quotient}\cfadd{definition:definable-function} \cfload.
Then there exist $A_*\in\R^{k\times k}$ and a finite $\Gamma\subseteq S$
such that the following statements hold:
\begin{enumerate}[label=(\roman*),ref=\roman*]
\item\llabel{it:s3-vertical-limit}
It holds that $\det A_*\ne0$ and
\begin{equation}\llabel{eq:s3-vertical-limit}
 \blockparen{t\mapsto\norm{\blockparen{-Dh(B(t)),\mathrm{Id}_k}N(B(t))-A_*}}
 \filterto{\mathcal D}0.
\end{equation}
\item\llabel{it:s3-vertical-profile}
For all $\varepsilon\in(0,\infty)$ there exists $D\in\mathcal D$ with
$D\cap\mathcal L\subseteq b^{-1}(U)$ such that for all $t\in D\cap\mathcal L$
it holds that $\abs{v(t)-A_*u(t)}<\varepsilon$.
\item\llabel{it:s3-pieces}
For all $w\in S\backslash\Gamma$ there exist $D\in\mathcal D$, $l\in\N$, $\varepsilon\in(0,\infty)$
such that for every block $I\subseteq D\cap\mathcal L$ with
$\sup_{t\in I}\abs{u(t)-w}<\varepsilon$ it holds that
$I\in\mathfrak P(x,\mathcal A,l)$\cfadd{def:s3-pieces}\cfadd{def:blocks}.
\end{enumerate}
\cfout
\end{athm}
\begin{aproof}
Throughout this proof let $E\in\R^{d\times k}$ satisfy for all $w\in\R^k$
that $Ew=\blockparen{0,w}$ and let $F\colon U\to\R^{k\times k}$ satisfy for all $y\in U$
that $F(y)=\blockparen{-Dh(y),\mathrm{Id}_k}N(y)$ \cfload.
\argument{\cref{eq:normal-frame}; the fact that for all $y\in U$ it holds that
$N(y)-EF(y)=DP(y)\blockparen{\mathrm{Id}_m,0}N(y)$}{
that for all $y\in U$ it holds that
\begin{equation}\llabel{eq:s3-left-inverse}
 (N(y)^{\mathsf T}M_y E)F(y)=\mathrm{Id}_k\dott
\end{equation}}
\argument{\cref{eq:normal-frame,eq:s3-left-inverse};
the assumption that $P\circ B\filterto{\mathcal D}0$;
the assumption that $\mathsf M$ is continuous at $0$;
the assumption that $\mathsf M(0)$ is positive definite;
the assumption that $h$ is Lipschitz continuous;
the fact that $\norm E=1$}{
that there exist $H\in[1,\infty)$, $O\in\mathcal T$
such that for all $y\in O$ it holds that
\begin{equation}\llabel{eq:s3-frame-bound}
 K\norm{N(y)}+\norm{Dh(y)}+\norm{F(y)}+\norm{(F(y))^{-1}}\le H\dott
\end{equation}}
\argument{\cref{lem:clearance.it:clear-family} of \cref{lem:clearance};
\cref{lem:family.it:family-convergence} of \cref{lem:family}; \cref{eq:s3-frame-bound};
the fact that $O\in\mathcal T$;
the fact that $F|_O$ and $Dh|_O$ are bounded and definable;
the equivalence of norms on finite-dimensional real vector spaces}{
that there exist $A_*\in\R^{k\times k}$, $R\in\R^{k\times m}$ such that
$F|_O\xrightarrow{\mathcal T}A_*$ and $Dh|_O\xrightarrow{\mathcal T}R$\cfadd{def:uniform}\dott}
\argument{the fact that $F|_O\xrightarrow{\mathcal T}A_*$ and $Dh|_O\xrightarrow{\mathcal T}R$;
the fact that $O\in\mathcal T$;
the fact that for all $A'\in\mathcal T$ it holds that $B^{-1}(A')\in\mathcal D$;
the assumption that $\mathcal D$ is a time filter on $J$}{
that
\begin{equation}\llabel{eq:s3-frame-limit}
 \blockparen{t\mapsto\norm{F(B(t))-A_*}+\norm{Dh(B(t))-R}}\filterto{\mathcal D}0\dott
\end{equation}}
\argument{\cref{eq:s3-frame-limit,eq:s3-frame-bound};
the fact that for all $y\in O$, $w\in\R^k$ it holds that
$\abs w\le\norm{(F(y))^{-1}}\abs{F(y)w}$}{
that for all $w\in\R^k$ it holds that $\abs w\le H\abs{A_*w}$ and that $\det A_*\ne0$\dott}
In the following for every $y\in U$ let $\mathcal K_y=\blockset{b_0\in\R^m\colon\abs{b_0-y}\le Ha(y)}$ \cfload.
\argument{\cref{eq:s3-frame-bound}; the assumption that for all $t\in\mathcal J$ it holds that
$x(t)=P(B(t))+N(B(t))n(t)$;
the fact that for all $t\in\mathcal L$ it holds that $\abs{n(t)}\le K a(B(t))$}{
that for all $t\in B^{-1}(O)\cap\mathcal L$ it holds that
\begin{equation}\llabel{eq:s3-horizontal}
 b(t)\in \mathcal K_{B(t)}\qquad\text{and}\qquad
 \zeta(t)-h(B(t))=a(B(t))F(B(t))u(t)+Dh(B(t))(b(t)-B(t))\dott
\end{equation}}
\argument{\cref{lem:clearance,eq:s3-frame-limit};
the fact that $Dh$ and $F$ are definable; the fact that $O\in\mathcal T$}{
that for all $\tau\in(0,1/2)$ there exists $D\in\mathcal D$ with
$D\subseteq B^{-1}(O)$ such that for all $t\in D$, $y\in \mathcal K_{B(t)}$ it holds that
\begin{equation}\llabel{eq:s3-flat}
 y\in O,\qquad \norm{Dh(y)-R}<\tau,\qquad \norm{F(y)-A_*}<\tau,\qquad\text{and}\qquad
 \abs{a(y)-a(B(t))}<\tau a(B(t))\dott
\end{equation}}
In the following let $\varepsilon\in(0,\infty)$,
let $\tau=\min\blockset{1/4,\varepsilon(4(2H+K+K\norm{A_*}))^{-1}}$,
and let $D\in\mathcal D$ satisfy
$D\subseteq B^{-1}(O)$ and
$\forall\,t\in D\ \forall\,y\in \mathcal K_{B(t)}\colon
(y\in O)\land(\norm{Dh(y)-R}<\tau)\land(\norm{F(y)-A_*}<\tau)
\land(\abs{a(y)-a(B(t))}<\tau a(B(t)))$ \cfload.
\argument{\cref{eq:s3-horizontal}; the fact that for all $t\in D$ it holds that $\mathcal K_{B(t)}$ is convex;
the fact that for all $t\in D$, $y\in \mathcal K_{B(t)}$ it holds that
$y\in O$ and $\norm{Dh(y)-Dh(B(t))}\le2\tau$; the mean value theorem}{
that for all $t\in D\cap\mathcal L$ it holds that
\begin{equation}\llabel{eq:s3-remainder}
 \abs{h(b(t))-h(B(t))-Dh(B(t))(b(t)-B(t))}\le 2\tau H a(B(t))\dott
\end{equation}}
\argument{\cref{eq:s3-horizontal,eq:s3-remainder};
the assumption that for all $t\in b^{-1}(U)$ it holds that $a(b(t))v(t)=\zeta(t)-h(b(t))$;
the fact that for all $t\in D\cap\mathcal L$ it holds that
$\abs{u(t)}\le K$, $\norm{F(B(t))-A_*}<\tau$, and
$\abs{a(b(t))-a(B(t))}<\tau a(B(t))$}{
that for all $t\in D\cap\mathcal L$ it holds that
$\abs{v(t)-A_*u(t)}\le 2\tau(2H+K+K\norm{A_*})$\dott}
In the following let $\mathfrak U=\mathcal J\cap\blockset{t\in b^{-1}(U)\colon a(b(t))\le1}$ \cfload.
\argument{\cref{eq:s3-flat,eq:s3-horizontal};
the assumption that $a\circ B\filterto{\mathcal D}0$;
the fact that $2\tau(2H+K+K\norm{A_*})\le\varepsilon/2$;
the fact that for all $t\in D\cap\mathcal L$ it holds that
$\abs{v(t)-A_*u(t)}\le 2\tau(2H+K+K\norm{A_*})$}{
that for all $\varepsilon\in(0,\infty)$ there exists $\mathfrak V\in\mathcal D$ with
$\mathfrak V\cap\mathcal L\subseteq \mathfrak U$ such that for all $t\in \mathfrak V\cap\mathcal L$ it holds that
\begin{equation}\llabel{eq:s3-vertical}
 b(t)\in \mathcal K_{B(t)},\qquad a(b(t))\le2a(B(t)),\qquad\text{and}\qquad \abs{v(t)-A_*u(t)}<\varepsilon\dott
\end{equation}}
In the following let $\mathcal B=\blockset{I\subseteq\mathcal L\colon I\text{ is a block}}$
and let $\Gamma\subseteq S$ satisfy
\begin{equation}\llabel{eq:s3-exceptional}
 \Gamma=\blockset[\bigg]{w\in S\colon
 \begin{gathered}
 \forall\,\mathfrak W\in\mathcal D\ \forall\,l\in\N\ \forall\,\varepsilon\in(0,\infty)\
 \exists\,I\in\mathcal B\backslash\mathfrak P(x,\mathcal A,l)\colon{}\\
 (I\subseteq \mathfrak W)\land\big(\sup_{t\in I}\abs{u(t)-w}<\varepsilon\big)
 \end{gathered}}\cfadd{def:blocks}\cfadd{def:s3-pieces}\ifnocf.
\end{equation}
\cfload[.]
We claim that
\begin{equation}\llabel{eq:s3-finite-exceptional}
 \#\Gamma\in\N\cup\blockset{0}\dott
\end{equation}
To prove \cref{eq:s3-finite-exceptional}, we distinguish between the case
$\#\Gamma\in\N\cup\blockset{0}$ and the case $\#\Gamma\notin\N\cup\blockset{0}$.
\argument{the law of excluded middle}{
that $(\#\Gamma\in\N\cup\blockset{0})\lor(\#\Gamma\notin\N\cup\blockset{0})$\dott}
We first prove \cref{eq:s3-finite-exceptional} in the case $\#\Gamma\in\N\cup\blockset{0}$.
\argument{the assumption that $\#\Gamma\in\N\cup\blockset{0}$}{
that $\#\Gamma\in\N\cup\blockset{0}$\dott}
This proves \cref{eq:s3-finite-exceptional} in the case $\#\Gamma\in\N\cup\blockset{0}$.
Finally, we prove \cref{eq:s3-finite-exceptional} in the case $\#\Gamma\notin\N\cup\blockset{0}$.
\argument{the assumption that $\#\Gamma\notin\N\cup\blockset{0}$; the fact that $S$ is compact;
the fact that $\Gamma\subseteq S$; the fact that $\det A_*\ne0$;
the Bolzano--Weierstrass theorem}{
that there exist $p,e\in\R^k$, $\blockparen{w_i}_{i\in\N}\in\Gamma^{\N}$
with $\abs e=1$ and $\forall\,i\in\N\colon A_*w_i\ne p$ such that
\begin{equation}\llabel{eq:s3-secant}
 \limsup_{i\to\infty}\blockparen[\big]{\abs{A_*w_i-p}
 +\abs{\abs{A_*w_i-p}^{-1}(A_*w_i-p)-e}}=0\dott
\end{equation}}
In the following let $\Pi=\mathrm{Id}_k-ee^{\mathsf T}$,
let $\sigma\colon \mathfrak U\to\R$ and $\psi\colon \mathfrak U\to\R^k$ satisfy for all $t\in \mathfrak U$
that $\sigma(t)=e^{\mathsf T}(v(t)-p)$ and $\psi(t)=\Pi(v(t)-p)$,
let $\mathcal Z=\blockset{f\in[0,1]^U\colon f\text{ is definable}}\cap
\blockset{f\in[0,1]^U\colon f\circ B\filterto{\mathcal D}0}$,
for every $\theta\in(0,1)$, $f\in\mathcal Z$ let
\begin{equation}\llabel{eq:s3-tests}
 Z_{\theta,f}=\blockset{t\in \mathfrak U\cap\mathcal L\colon
 (f(B(t))<\sigma(t)<\theta)\land(\abs{\psi(t)}<\theta\sigma(t))},
\end{equation}
and let
\begin{equation}\llabel{eq:s3-refinement}
 \mathcal F=\blockset{\mathfrak W\in\Power{J}\colon
 \exists\,\mathfrak X\in\mathcal D\ \exists\,\theta\in(0,1)\ \exists\,f\in\mathcal Z\colon
 \mathfrak X\cap Z_{\theta,f}\subseteq \mathfrak W}\ifnocf.
\end{equation}
\cfload[.]
In the following let $\mathfrak X\in\mathcal D$, $\theta\in(0,1)$, $f\in\mathcal Z$, $l\in\N$ \cfload.
\argument{\cref{eq:s3-secant};
the fact that $e^{\mathsf T}e=1$;
the fact that $\Pi e=0$;
the fact that $\blockparen{w\mapsto e^{\mathsf T}(w-p)}$ and
$\blockparen{w\mapsto\abs{\Pi(w-p)}}$ are continuous}{
that there exist $i\in\N$, $\alpha\in(0,\theta)$ such that for all $w\in\R^k$
with $\abs{w-A_*w_i}<\alpha$ it holds that
\begin{equation}\llabel{eq:s3-cone}
 \alpha<e^{\mathsf T}(w-p)<\theta\qquad\text{and}\qquad
 \abs{\Pi(w-p)}<\theta e^{\mathsf T}(w-p)\dott
\end{equation}}
\argument{\cref{eq:s3-vertical,eq:s3-exceptional};
the fact that $w_i\in\Gamma$; the fact that $\mathfrak X\in\mathcal D$;
the fact that $\blockset{t\in\mathcal J\colon f(B(t))<\alpha}\in\mathcal D$;
the assumption that $\mathcal D$ is a time filter on $J$\cfadd{def:filter};
the triangle inequality}{
that there exists $I\in\mathcal B\backslash\mathfrak P(x,\mathcal A,l)$
with $I\subseteq \mathfrak U\cap \mathfrak X$ and $\sup_{t\in I}\abs{u(t)-w_i}<\alpha(2+2\norm{A_*})^{-1}$
such that for all $t\in I$ it holds that
\begin{equation}\llabel{eq:s3-cone-block}
 f(B(t))<\alpha,\qquad\abs{v(t)-A_*u(t)}<\alpha/2,\qquad\text{and}\qquad
 \abs{v(t)-A_*w_i}<\alpha\dott
\end{equation}}
\argument{\cref{eq:s3-tests,eq:s3-cone,eq:s3-cone-block,eq:s3-refinement};
the fact that $I\in\mathcal B\backslash\mathfrak P(x,\mathcal A,l)$;
the fact that $I\subseteq \mathfrak U\cap \mathfrak X$}{
that for all $\mathfrak W\in\mathcal F$, $l\in\N$ there exists
$I\in\mathcal B\backslash\mathfrak P(x,\mathcal A,l)$ such that $I\subseteq \mathfrak W$\dott}
\argument{\cref{eq:s3-tests,eq:s3-refinement};
the fact that $0\in\mathcal Z$;
the fact that for all $f_1,f_2\in\mathcal Z$ it holds that
$\blockparen{y\mapsto\max\blockset{f_1(y),f_2(y)}}\in\mathcal Z$;
the fact that for all $\mathfrak W\in\mathcal F$ there exists $I\in\mathcal B$ such that $I\subseteq \mathfrak W$;
the assumption that $\mathcal D$ is a time filter on $J$}{
that $\mathcal F$ is a time filter on $J$, that $\mathcal D\subseteq\mathcal F$,
and that $\mathfrak U\cap\mathcal L\in\mathcal F$\dott}
In the following let $E'=\blockparen{U\cap a^{-1}((0,1])}\times[-1,1]$,
let $\gamma\colon E'\to\R^d$ satisfy for all $\blockparen{y,\mathfrak r}\in E'$ that
\begin{equation}\llabel{eq:s3-graph}
 \gamma(y,\mathfrak r)=\blockparen{y,e \mathfrak r+\Pi(h(y)+a(y)p)},
\end{equation}
and let $\varphi\colon J\to\R^{m+1}$ satisfy for all $t\in J$ that
$\varphi(t)=\blockparen{b(t),e^{\mathsf T}\zeta(t)}$ \cfload.
\argument{the assumption that $x(J)\subseteq\mathbb B$;
the fact that for all $t\in J$ it holds that $\abs{e^{\mathsf T}\zeta(t)}\le\abs{x(t)}<\epsilon\le1$;
the fact that for all $t\in \mathfrak U$ it holds that $b(t)\in U$ and $a(b(t))\le1$;
the fact that $\mathfrak U\cap\mathcal L\in\mathcal F$;
the fact that $\emptyset\notin\mathcal F$}{
that $\varphi(\mathfrak U)\subseteq E'$ and that there exists $Q\colon J\to E'$ such that
$Q|_{\mathfrak U}=\varphi|_{\mathfrak U}$\dott}
In the following let
$\xi\colon J\to[0,\infty)$ satisfy for all $t\in J$ that
$\xi(t)=\abs{x(t)-\gamma(Q(t))}$ \cfload.
\argument{\cref{eq:s3-graph}; the fact that $\Pi=\mathrm{Id}_k-ee^{\mathsf T}$;
the fact that $\abs e=1$;
the assumption that $P(U)\subseteq\mathbb B$;
the assumption that $a$ and $h$ are definable; the fact that $a(U\cap a^{-1}((0,1]))\subseteq(0,1]$}{
that $\gamma$ is bounded and definable and that for all
$\blockparen{y,\mathfrak r},\blockparen{z,\mathfrak s}\in E'$ it holds that
$\abs{\gamma(y,\mathfrak r)-\gamma(z,\mathfrak s)}^2\ge\abs{y-z}^2+\abs{\mathfrak r-\mathfrak s}^2$\dott}
\argument{\cref{eq:s3-graph};
the fact that $Q|_{\mathfrak U}=\varphi|_{\mathfrak U}$;
the fact that for all $t\in \mathfrak U$ it holds that
$\zeta(t)=h(b(t))+a(b(t))v(t)$, $\psi(t)=\Pi(v(t)-p)$, and
$\sigma(t)=e^{\mathsf T}(v(t)-p)$}{
that for all $t\in \mathfrak U$ it holds that
\begin{equation}\llabel{eq:s3-graph-error}
 Q(t)=\blockparen{b(t),e^{\mathsf T}h(b(t))+a(b(t))(e^{\mathsf T}p+\sigma(t))}
 \qquad\text{and}\qquad \xi(t)=a(b(t))\abs{\psi(t)}\dott
\end{equation}}
\argument{\cref{lem:s3-lift,eq:s3-graph-error,eq:s3-refinement,eq:s3-tests,eq:s3-vertical};
the fact that $\abs e=1$; the fact that $\mathcal F$ is a time filter on $J$;
the fact that $\mathcal D\subseteq\mathcal F$;
the fact that $Z_{1/2,0}\in\mathcal F$}{
that for all definable $E_1\subseteq\R^{m+1}$ there exist
$\mathfrak Y\in\mathcal F$, $\kappa\in(0,1)$, $\lambda\in\blockset{0,1}$
with $\mathfrak Y\subseteq Z_{1/2,0}$ and $(\dim E_1<m+1)\implies(\lambda=0)$
such that for all $t\in \mathfrak Y$, $q\in\R^{m+1}$ with
$\abs{q-Q(t)}\le\kappa a(B(t))\sigma(t)$ it holds that
\begin{equation}\llabel{eq:s3-expanded-test}
 \sigma(t)>0\qquad\text{and}\qquad\mathbf 1_{E_1}(q)=\lambda\dott
\end{equation}}
\argument{\cref{eq:s3-expanded-test,eq:s3-tests};
the fact that $\mathcal F$ is a time filter on $J$;
the fact that for all $t\in \mathfrak U$ it holds that $a(B(t))>0$}{
that $Q$ has complete open type on $\mathcal F$ and that for every wall
$E_2\subseteq\R^{m+1}$\cfadd{def:wall} there exist $\mathfrak Z\in\mathcal F$, $\kappa\in(0,1)$
with $\mathfrak Z\subseteq \mathfrak U$ such that for all $t\in \mathfrak Z$ it holds that
\begin{equation}\llabel{eq:s3-distance}
 \dist(Q(t),E_2)\ge\kappa a(B(t))\sigma(t)>0\dott
\end{equation}}
\argument{\cref{eq:s3-graph-error,eq:s3-vertical,eq:s3-refinement,eq:s3-tests};
the fact that $\mathcal D\subseteq\mathcal F$; the fact that $0\in\mathcal Z$}{
that for all $\theta\in(0,1)$ there exists $\mathfrak B\in\mathcal F$ with $\mathfrak B\subseteq \mathfrak U$
such that for all $t\in \mathfrak B$ it holds that
\begin{equation}\llabel{eq:s3-error-bound}
 \xi(t)\le 2\theta a(B(t))\sigma(t)\le 2\theta a(B(t))\dott
\end{equation}}
\argument{\cref{eq:s3-distance,eq:s3-error-bound};
the assumption that $a\circ B\filterto{\mathcal D}0$;
the fact that $\mathcal F$ is a time filter on $J$;
the fact that $\mathcal D\subseteq\mathcal F$}{
that $\xi\filterto{\mathcal F}0$ and that $\xi$ has clearance over $Q$ on $\mathcal F$\dott}
\argument{the assumption that $x$ has the block bound $\mathcal I_{k-1}$ in $\mathcal S$;
the assumption that for all $A\in\mathcal A$ it holds that $A$ is definable;
the fact that $m+1=d-(k-1)$;
the fact that $E'$ is definable;
the fact that $\gamma$ is bounded, injective, and definable;
the fact that $\gamma^{-1}\colon\gamma(E')\to E'$ is Lipschitz continuous;
the fact that $\mathcal F$ is a time filter on $J$;
the fact that $Q$ has complete open type on $\mathcal F$;
the fact that $\xi$ has clearance over $Q$ on $\mathcal F$;
the fact that $\xi\filterto{\mathcal F}0$;
the fact that for all $t\in J$ it holds that $\abs{x(t)-\gamma(Q(t))}=\xi(t)$}{
that for all $A\in\mathcal A$ it holds that $\mathcal F$ is not a time filter on $J$
with unbounded alternation for $A$ along $x$\cfadd{def:unbounded}\dott}
\argument{\cref{cor:block-partition}; the fact that $\mathcal F$ is a time filter on $J$;
the assumption that $\#\mathcal A\in\N$;
the assumption that $\mathcal A\in\operatorname{Part}(\R^d)$;
the fact that for all $A\in\mathcal A$ it holds that $\mathcal F$ is not a time filter on $J$
with unbounded alternation for $A$ along $x$}{
that there exist $\mathfrak C\in\mathcal F$, $\ell\in\N$ such that for every block
$I\subseteq \mathfrak C$ it holds that $I\in\mathfrak P(x,\mathcal A,\ell)$\dott}
\argument{the fact that for all $\mathfrak W\in\mathcal F$, $l\in\N$ there exists
$I\in\mathcal B\backslash\mathfrak P(x,\mathcal A,l)$ such that $I\subseteq \mathfrak W$;
the fact that $\mathfrak C\in\mathcal F$;
the fact that for every block $I\subseteq \mathfrak C$ it holds that $I\in\mathfrak P(x,\mathcal A,\ell)$}{
that there exists $I\in\mathcal B\backslash\mathfrak P(x,\mathcal A,\ell)$
such that $I\subseteq \mathfrak C$ and $I\in\mathfrak P(x,\mathcal A,\ell)$\dott}
\argument{the assumption that $\#\Gamma\notin\N\cup\blockset{0}$;
the fact that there exists $I\in\mathcal B\backslash\mathfrak P(x,\mathcal A,\ell)$
such that $I\in\mathfrak P(x,\mathcal A,\ell)$;
the fact that $(\mathcal B\backslash\mathfrak P(x,\mathcal A,\ell))\cap
\mathfrak P(x,\mathcal A,\ell)=\emptyset$}{
that $\#\Gamma\in\N\cup\blockset{0}$\dott}
This proves \cref{eq:s3-finite-exceptional} in the case $\#\Gamma\notin\N\cup\blockset{0}$.
We have thus proved \cref{eq:s3-finite-exceptional}.
\argument{\cref{eq:s3-exceptional,eq:s3-finite-exceptional};
the fact that $\mathcal B=\blockset{I\subseteq\mathcal L\colon I\text{ is a block}}$}{
that for all $w\in S\backslash\Gamma$ there exist $D\in\mathcal D$, $l\in\N$, $\varepsilon\in(0,\infty)$
such that for every block $I\subseteq D\cap\mathcal L$ with
$\sup_{t\in I}\abs{u(t)-w}<\varepsilon$ it holds that $I\in\mathfrak P(x,\mathcal A,l)$\dott}
\end{aproof}

\begin{athm}{lemma}{lem:s3-grid}
Let $k\in\N$, $K,c\in(0,\infty)$, let $S=\blockset{w\in\R^k\colon\abs w\le K}$,
let $\Gamma\subseteq S$ satisfy $\#\Gamma\in\N\cup\blockset{0}$, let $J\subseteq\R$ be a nonempty open interval,
let $\mathcal F\subseteq\Power{J}$ be a time filter on $J$, let $H\subseteq J$,
let $u\in C(H,S)$, let $W\colon H\to\R$ be a function, assume for all $\tau\in(0,\infty)$ that
\begin{equation}\llabel{eq:s3-grid-noup}
 \exists\,D\in\mathcal F\ \forall\,s\in H\ \forall\,t\in H\cap[s,\infty)\colon
 ([s,t]\subseteq D\cap H)\implies(W(t)-W(s)\le\tau),
\end{equation}
and assume for all $w\in S\backslash\Gamma$ that
\begin{equation}\llabel{eq:s3-grid-local}
 \begin{gathered}
 \exists\,r\in(0,\infty)\ \forall\,\tau\in(0,\infty)\ \exists\,D\in\mathcal F\
 \forall\,s\in H\ \forall\,t\in H\cap[s,\infty)\colon\\
 \big(([s,t]\subseteq D\cap H)\land(\sup_{b\in[s,t]\cap H}\abs{u(b)-w}<r)\big)
 \implies\big(W(t)-W(s)\le\tau-c\abs{u(t)-u(s)}\big)%
 \cfadd{def:filter}\ifnocf.
 \end{gathered}
\end{equation}
\cfload[.]
Then for all $\varepsilon\in(0,\infty)$ there exists $D\in\mathcal F$ such that
for all $s,t\in H$ with $s\le t$ and $[s,t]\subseteq D\cap H$ it holds that
$W(t)-W(s)\le\varepsilon-c\operatorname{diam}(u([s,t]))$ \cfout.
\end{athm}
\begin{aproof}
Throughout this proof let $\varepsilon\in(0,\infty)$,
let $\alpha=\varepsilon(2c(1+4\#\Gamma))^{-1}$, and let
$\mathfrak S=\blockset{w\in S\colon\forall\,p\in\Gamma\colon\abs{w-p}\ge\alpha}$ \cfload.
\argument{\cref{eq:s3-grid-local};
the fact that $\mathfrak S\subseteq S\backslash\Gamma$; the Heine--Borel theorem;
the fact that $\mathfrak S$ is closed and bounded}{
that there exist a finite $P\subseteq \mathfrak S$ and $\blockparen{r_w}_{w\in P}\in(0,\infty)^P$
with $\mathfrak S\subseteq\bigcup_{w\in P}\blockset{v\in S\colon2\abs{v-w}<r_w}$ such that
for all $w\in P$, $\tau\in(0,\infty)$ there exists $V\in\mathcal F$
such that for all $s,t\in H$ with $s\le t$, $[s,t]\subseteq V\cap H$, and
$\sup_{b\in[s,t]}\abs{u(b)-w}<r_w$ it holds that
\begin{equation}\llabel{eq:s3-grid-cover}
 W(t)-W(s)\le\tau-c\abs{u(t)-u(s)}\dott
\end{equation}}
In the following let $\lambda=2^{-1}\min(\blockset{\alpha}\cup\blockset{r_w\colon w\in P})$,
let $L=\lceil 2K/\lambda\rceil$, and let $\tau=\varepsilon(4L+4)^{-1}$ \cfload.
\argument{\cref{eq:s3-grid-cover,eq:s3-grid-noup};
the fact that $\#P\in\N\cup\blockset{0}$;
the fact that for all $v\in \mathfrak S$ there exists $w\in P$ such that
$\abs{v-w}+\lambda<r_w$;
the assumption that $\mathcal F$ is a time filter on $J$; the triangle inequality}{
that there exists $D\in\mathcal F$ such that for all $s,t\in H$
with $s\le t$ and $[s,t]\subseteq D\cap H$ it holds that
\begin{equation}\llabel{eq:s3-grid-uniform}
 \begin{gathered}
 W(t)-W(s)\le\tau\\
 \text{and}\qquad \big((u(s)\in \mathfrak S)\land(\sup_{b\in[s,t]}\abs{u(b)-u(s)}\le\lambda)\big)
 \implies\big(W(t)-W(s)\le\tau-c\abs{u(t)-u(s)}\big)\dott
 \end{gathered}
\end{equation}}
In the following let $s,t\in H$ satisfy $s\le t$ and $[s,t]\subseteq D\cap H$,
let $l=\operatorname{diam}(u([s,t]))$, and let $n_0=\lfloor l/\lambda\rfloor$ \cfload.
\argument{the assumption that $u\in C(H,S)$; the fact that $[s,t]\subseteq H$;
the fact that $\operatorname{diam}(S)=2K$; the extreme value theorem}{
that $n_0\le L$ and that there exist $\sigma,\theta\in[s,t]$ such that
$\sigma\le \theta$ and $\abs{u(\theta)-u(\sigma)}=l$\dott}
In the following let $f\colon[\sigma,\theta]\to[0,l]$ satisfy for all $b\in[\sigma,\theta]$ that
$f(b)=\abs{u(b)-u(\sigma)}$ and let $I=\blockset{j\in\N\colon j\le n_0}$ \cfload.
In the following let
\begin{equation}\llabel{eq:s3-grid-retain}
 \mathfrak I=\blockset{j\in I\colon\forall\,p\in\Gamma\colon
 \abs{(j-1)\lambda-\abs{p-u(\sigma)}}\ge\alpha}\ifnocf.
\end{equation}
\cfload[.]
\argument{\cref{eq:s3-grid-retain};
the fact that for all $b\in\R$ it holds that
$\lambda\#\blockset{j\in I\colon\abs{(j-1)\lambda-b}<\alpha}\le2\alpha+\lambda$;
the fact that $\lambda\le\alpha$; the fact that $l<(n_0+1)\lambda$}{
that
\begin{equation}\llabel{eq:s3-grid-loss}
 l-\lambda\# \mathfrak I\le\lambda+(2\alpha+\lambda)\#\Gamma\le(2c)^{-1}\varepsilon\dott
\end{equation}}
\argument{the fact that $f$ is continuous; the fact that $f(\sigma)=0$;
the fact that $f(\theta)=l$;
the intermediate value theorem; the fact that $[\sigma,\theta]$ is compact}{
that for all $j\in I$ it holds that
$\emptyset\ne f^{-1}(\blockset{j\lambda})$ and that $f^{-1}(\blockset{j\lambda})$ is compact\dott}
In the following let $b_0=\sigma$ and for every $j\in I$ let
$b_j=\min f^{-1}(\blockset{j\lambda})$ \cfload.
\argument{the fact that for all $j\in I$ it holds that $b_j=\min f^{-1}(\blockset{j\lambda})$;
the fact that $f(\sigma)=0$; the intermediate value theorem;
the reverse triangle inequality}{
that for all $j\in I$ it holds that
$b_{j-1}<b_j$ and $\abs{u(b_j)-u(b_{j-1})}\ge f(b_j)-f(b_{j-1})=\lambda$\dott}
In the following for every $j\in \mathfrak I$ let
$Z_j=\blockset{r\in[b_{j-1},b_j]\colon\abs{u(r)-u(b_{j-1})}=\lambda}$ \cfload.
\argument{\cref{eq:s3-grid-retain}; the reverse triangle inequality;
the fact that for all $j\in \mathfrak I$ it holds that
$f(b_{j-1})=(j-1)\lambda$ and $\abs{u(b_j)-u(b_{j-1})}\ge\lambda$;
the assumption that $u$ is continuous; the intermediate value theorem}{
that for all $j\in \mathfrak I$ it holds that $u(b_{j-1})\in \mathfrak S$, that $Z_j$ is nonempty,
and that $Z_j$ is compact\dott}
In the following for every $j\in \mathfrak I$ let $a_j=\min Z_j$ \cfload.
\argument{\cref{eq:s3-grid-uniform}; the intermediate value theorem;
the fact that for all $j\in \mathfrak I$ it holds that $u(b_{j-1})\in \mathfrak S$,
$a_j=\min Z_j$, and $\abs{u(a_j)-u(b_{j-1})}=\lambda$;
the fact that $[s,t]\subseteq D\cap H$}{
that for all $j\in \mathfrak I$ it holds that
\begin{equation}\llabel{eq:s3-grid-crossing}
 W(a_j)-W(b_{j-1})\le\tau-c\lambda
 \qquad\text{and}\qquad W(b_j)-W(a_j)\le\tau\dott
\end{equation}}
\argument{\cref{eq:s3-grid-crossing,eq:s3-grid-uniform};
the fact that $s\le b_0\le b_{n_0}\le t$;
the fact that $[s,t]\subseteq D\cap H$;
the fact that for all $j\in I\backslash \mathfrak I$ it holds that $b_{j-1}<b_j$}{
that
\begin{equation}\llabel{eq:s3-grid-sum}
 W(t)-W(s)\le (2n_0+2)\tau-c\lambda\# \mathfrak I\dott
\end{equation}}
\argument{\cref{eq:s3-grid-sum,eq:s3-grid-loss};
the fact that $n_0\le L$; the fact that $(2L+2)\tau=\varepsilon/2$}{
that $W(t)-W(s)\le\varepsilon-c\operatorname{diam}(u([s,t]))$\dott}
\end{aproof}

\begin{athm}{lemma}{nri:debit}
Assume \cref{set:width}, assume $k\ge2$, assume that $x$ has the block bound
$\mathcal I_{k-1}$ in $\mathcal S$, let $p\in\N$, $K\in[1,\infty)$, $c,R\in(0,\infty)$,
let $u=\frac{n}{a\circ B}$, let $O\subseteq\mathcal J$ be open,
let $H\subseteq O$ satisfy $\forall\,t\in H\colon\abs{u(t)}\le K$,
let $z\in C^1(O,\R^k)$, $j\in C^1(O,\R^p)$, $\alpha\in\R^p$,
let $W\colon H\to\R$ be a function, let $f\colon\R^d\to\R^p$ be definable,
assume for all $t\in O$ that $j'(t)=f(x(t))$,
assume for all $s,t\in H$ with $s\le t$ and $[s,t]\subseteq H$ that
\begin{equation}\llabel{eq:s3-work-input}
 W(t)-W(s)\le -c\int_s^t\abs{z'(b)}\dd b+R\int_s^t\abs{j'(b)}\dd b,
\end{equation}
and assume for all $\tau\in(0,\infty)$ that
\begin{equation}\llabel{eq:s3-error-input}
 \begin{gathered}
 \exists\,D\in\mathcal D\ \forall\,s,t\in D\cap H\colon
 (\abs{j(s)-\alpha}+\abs{z(s)-u(s)}\le\tau)\\
 {}\land\big(((s\le t)\land([s,t]\subseteq D\cap H))\implies(W(t)-W(s)\le\tau)\big)%
 \cfadd{def:rank-bound}\cfadd{def:quotient}\cfadd{definition:definable-function}\ifnocf.
 \end{gathered}
\end{equation}
\cfload[.]
Then for all $\varepsilon\in(0,\infty)$ there exists $D\in\mathcal D$ such that
for all $s,t\in H$ with $s\le t$ and $[s,t]\subseteq D\cap H$ it holds that
\begin{equation}\llabel{nri:r3:debit}
 W(t)-W(s)\le\varepsilon-c\max\blockset{\operatorname{diam}(u([s,t])),\operatorname{diam}(z([s,t]))}\ifnocf.
\end{equation}
\cfout[.]
\end{athm}
\begin{aproof}
Throughout this proof let $S=\blockset{w\in\R^k\colon\abs w\le K}$,
let $\varphi\colon\R^d\to\blockset{-1,0,1}^p$ satisfy for all $v\in\R^d$ that
$\varphi(v)=\blockparen{\operatorname{sgn}(f_i(v))}_{i=1}^p$,
and let $\mathcal A=\blockset{\varphi^{-1}(\blockset{v})\colon v\in \varphi(\R^d)}$ \cfload.
\argument{the assumption that $f$ is definable;
the fact that $\varphi(\R^d)\subseteq\blockset{-1,0,1}^p$;
the fact that $\mathcal A=\blockset{\varphi^{-1}(\blockset{v})\colon v\in \varphi(\R^d)}$}{
that $\#\mathcal A\in\N$, that $\mathcal A\in\operatorname{Part}(\R^d)$\cfadd{def:partition}, and that
for all $A\in\mathcal A$ it holds that $A$ is definable\dott}
\argument{\cref{nri:r3:good.it:s3-pieces} of \cref{nri:r3:good};
the assumption that $k\ge2$;
the assumption that $x$ has the block bound $\mathcal I_{k-1}$ in $\mathcal S$;
the assumption that $H\subseteq u^{-1}(S)$;
the fact that $\#\mathcal A\in\N$;
the fact that $\mathcal A\in\operatorname{Part}(\R^d)$;
the fact that for all $A\in\mathcal A$ it holds that $A$ is definable}{
that there exists a finite $\Gamma\subseteq S$ such that for all $w\in S\backslash\Gamma$
there exist $\mathfrak U\in\mathcal D$, $l\in\N$, $\vartheta\in(0,\infty)$ such that
for all $s,t\in H$ with $s\le t$, $[s,t]\subseteq \mathfrak U\cap H$, and
$\sup_{b\in[s,t]}\abs{u(b)-w}<\vartheta$ it holds that
\begin{equation}\llabel{eq:s3-sign-pieces}
 [s,t]\in\mathfrak P(x,\mathcal A,l)\cfadd{def:s3-pieces}\dott
\end{equation}}
In the following let $s,t\in H$, $l\in\N$, $\tau\in(0,\infty)$
satisfy $s\le t$, $[s,t]\subseteq H$, $[s,t]\in\mathfrak P(x,\mathcal A,l)$,
and $\sup_{b\in[s,t]}(\abs{j(b)-\alpha}+\abs{z(b)-u(b)})\le\tau$ \cfload.
\argument{the fact that $[s,t]\in\mathfrak P(x,\mathcal A,l)$;
the fact that for all $A\in\mathcal A$ it holds that $\#\varphi(A)=1$;
the assumption that for all $b\in O$ it holds that $j'(b)=f(x(b))$;
the fact that $[s,t]\subseteq H\subseteq O$}{
that there exists $\mathcal P\in\operatorname{Part}([s,t])$ with $\#\mathcal P\le l$
such that for all $Z\in\mathcal P$, $i\in\N\cap[1,p]$ it holds that
$Z$ is convex and that $\#\blockset{\operatorname{sgn}(j_i'(b))\colon b\in Z}=1$\dott}
\argument{the fact that for all $Z\in\mathcal P$, $i\in\N\cap[1,p]$ it holds that
$Z$ is convex and that $\#\blockset{\operatorname{sgn}(j_i'(b))\colon b\in Z}=1$;
the assumption that $j\in C^1(O,\R^p)$;
the fact that $\sup_{b\in[s,t]}\abs{j(b)-\alpha}\le\tau$;
the fundamental theorem of calculus}{
that for all $Z\in\mathcal P$, $i\in\N\cap[1,p]$ it holds that
\begin{equation}\llabel{eq:s3-sign-integral}
 \int_{\inf Z}^{\sup Z}\abs{j_i'(b)}\dd b
 =\abs{j_i(\sup Z)-j_i(\inf Z)}\le 2\tau\dott
\end{equation}}
\argument{\cref{eq:s3-sign-integral,eq:s3-work-input};
the fact that $\mathcal P\in\operatorname{Part}([s,t])$;
the fact that $\#\mathcal P\le l$;
the fact that for all $Z\in\mathcal P$ it holds that $Z$ is convex;
the fact that for all $b\in[s,t]$ it holds that
$\abs{j'(b)}\le\sum_{i=1}^p\abs{j_i'(b)}$ and $\abs{z(b)-u(b)}\le\tau$;
the fundamental theorem of calculus; the triangle inequality}{
that
\begin{equation}\llabel{eq:s3-local-cost}
 W(t)-W(s)\le -c\abs{z(t)-z(s)}+2Rpl\tau
 \le -c\abs{u(t)-u(s)}+2(c+Rpl)\tau\dott
\end{equation}}
\argument{\cref{eq:s3-sign-pieces,eq:s3-error-input,eq:s3-local-cost};
the assumption that $\mathcal D$ is a time filter on $J$\cfadd{def:filter};
the fact that for all $l\in\N$, $\lambda\in(0,\infty)$ it holds that
$\lambda(2(c+Rpl))^{-1}>0$}{
that for all $w\in S\backslash\Gamma$ there exists $\vartheta\in(0,\infty)$
such that for all $\lambda\in(0,\infty)$ there exists $\mathfrak V\in\mathcal D$
such that for all $s,t\in H$ with $s\le t$, $[s,t]\subseteq \mathfrak V\cap H$,
and $\sup_{b\in[s,t]}\abs{u(b)-w}<\vartheta$ it holds that
\begin{equation}\llabel{eq:s3-local-result}
 W(t)-W(s)\le\lambda-c\abs{u(t)-u(s)}\dott
\end{equation}}
In the following let $\varepsilon\in(0,\infty)$ and let $\nu=\varepsilon(1+2c)^{-1}$ \cfload.
\argument{\cref{lem:s3-grid,eq:s3-local-result,eq:s3-error-input};
the fact that $(1+2c)\nu=\varepsilon$;
the fact that $\#\Gamma\in\N\cup\blockset{0}$;
the fact that $u|_H\in C(H,S)$; the assumption that $\mathcal D$ is a time filter on $J$;
the fact that for all $s,t\in H$ with $s\le t$ and $[s,t]\subseteq H$ it holds that
$\operatorname{diam}(z([s,t]))\le\operatorname{diam}(u([s,t]))+2\sup_{b\in[s,t]}\abs{z(b)-u(b)}$}{
that for all $\varepsilon\in(0,\infty)$ there exists $D\in\mathcal D$ such that
for all $s,t\in H$ with $s\le t$ and $[s,t]\subseteq D\cap H$ it holds that
$W(t)-W(s)+c\max\blockset{\operatorname{diam}(u([s,t])),\operatorname{diam}(z([s,t]))}\le\varepsilon$\dott}
\end{aproof}

\begin{athm}{setting}{set:s3-visits}
Assume \cref{set:anchored}, let $S=\blockset{v\in\R^k\colon\abs v\le K}$,
let $\mathcal H=x^{-1}(\Lambda(W\times D))$, let
$\blockparen{y,z}\colon\mathcal H\to W\times D$ satisfy
$\blockparen{y,z}=\Lambda^{-1}\circ(x|_{\mathcal H})$,
let $\mathcal L=z^{-1}(S)$, let $u=\frac{n}{a\circ B}$, and let
$\mathfrak e=F_{\rm phys}\circ x$\cfadd{def:quotient} \cfload.
\end{athm}

\begin{athm}{lemma}{lem:s3-visits}
Assume \cref{set:s3-visits} \cfload.
Then the following statements hold:
\begin{enumerate}[label=(\roman*),ref=\roman*]
\item\llabel{it:s3-open}
It holds that $\mathcal H$ is open, that $\mathcal H\subseteq\mathcal J$,
and that $\blockparen{y,z}\in C^1(\mathcal H,W\times D)$.
\item\llabel{it:s3-motion}
It holds for all $t\in\mathcal H$ that
\begin{equation}\llabel{eq:s3-velocity}
 D\Lambda(y(t),z(t))\blockparen{y'(t),z'(t)}=X(x(t))
 \qquad\text{and}\qquad
 \mathfrak e(t)=H(y(t),z(t)).
\end{equation}
\item\llabel{it:s3-boundary}
It holds for all $t\in\mathcal H$ with $\rho(t)=a(B(t))$ that $y(t)=B(t)$ and $\abs{z(t)}=1$.
\item\llabel{it:s3-inclusion}
For all $O\in\mathcal T$, $\tau\in(0,1)$ there exists $\mathcal B_0\in\mathcal D$
with $\mathcal B_0\subseteq\mathcal J$ such that
\begin{equation}\llabel{eq:s3-domain}
 \blockset{t\in \mathcal B_0\colon\abs{u(t)}\le K-\tau}\subseteq\mathcal L
 \quad\text{and}\quad
 \mathcal B_0\cap\mathcal H\subseteq
 \blockset{t\in\mathcal H\colon(y(t)\in O)\land(\abs{u(t)-z(t)}\le\tau)}.
\end{equation}
\end{enumerate}
\cfout
\end{athm}
\begin{aproof}
\argument{the assumption that $\Lambda(W\times D)$ is open;
the assumption that $\Lambda^{-1}\in C^2(\Lambda(W\times D),W\times D)$;
the assumption that $x\in C^1(J,\Omega)$;
the fact that $\Lambda(W\times D)\subseteq V$;
the assumption that $\mathcal J=x^{-1}(V)$;
the fact that $\mathcal H=x^{-1}(\Lambda(W\times D))$;
the fact that $\blockparen{y,z}=\Lambda^{-1}\circ(x|_{\mathcal H})$; the chain rule}{
that $\mathcal H$ is open, that $\mathcal H\subseteq\mathcal J$, and that
$\blockparen{y,z}\in C^1(\mathcal H,W\times D)$\dott}
\argument{\cref{eq:block-flow,eq:disk:lift};
the fact that $\Lambda=\Phi\circ\theta$;
the fact that $\Lambda\circ\blockparen{y,z}=x|_{\mathcal H}$;
the fact that $H=F_{\rm phys}\circ(\Lambda|_{\mathcal O})$;
the assumption that $\Phi^{-1}\circ(x|_{\mathcal J})=\blockparen{B,n}$; the chain rule}{
that for all $t\in\mathcal H$ it holds that
\begin{equation}\llabel{eq:s3-identities}
 \begin{gathered}
 B(t)=b(y(t),z(t)),\qquad n(t)=a(y(t))z(t),\qquad \mathfrak e(t)=H(y(t),z(t)),\\
 \text{and}\qquad D\Lambda(y(t),z(t))\blockparen{y'(t),z'(t)}=X(x(t))\dott
 \end{gathered}
\end{equation}}
\argument{\cref{eq:s3-identities,eq:disk:anchor};
the assumption that $\rho=\abs n$}{
that for all $t\in\mathcal H$ with $\rho(t)=a(B(t))$ it holds that
$\abs{z(t)}=1$ and $B(t)=y(t)$\dott}
\argument{the assumption that there exists $E\in\mathcal T$ such that for all
$v\in E$, $w\in\R^k$ with $\abs w\le K a(v)$ it holds that
$\blockparen{v,w}\in\theta(W\times D)$;
the fact that $\Lambda=\Phi\circ\theta$;
the assumption that $x|_{\mathcal J}=\Phi\circ\blockparen{B,n}$;
the fact that for all $E\in\mathcal T$ it holds that $B^{-1}(E)\in\mathcal D$;
the fact that $u=\frac{n}{a\circ B}$}{
that there exists $\mathcal B_1\in\mathcal D$ with $\mathcal B_1\subseteq\mathcal J$ such that
$\blockset{t\in \mathcal B_1\colon\abs{u(t)}\le K}\subseteq\mathcal H$\dott}
\argument{\cref{eq:s3-identities,eq:disk:transfer};
the fact that for all $O_0\in\mathcal T$ it holds that $B^{-1}(O_0)\in\mathcal D$;
the fact that $\mathcal B_1\in\mathcal D$;
the fact that $\blockset{t\in \mathcal B_1\colon\abs{u(t)}\le K}\subseteq\mathcal H$;
the assumption that $\mathcal D$ is a time filter on $J$\cfadd{def:filter};
the triangle inequality}{
that for all $O\in\mathcal T$, $\tau\in(0,1)$ there exists $\mathcal B_0\in\mathcal D$
with $\mathcal B_0\subseteq \mathcal B_1$ such that for all $t\in \mathcal B_0\cap\mathcal H$ it holds that
$y(t)\in O$, $\abs{u(t)-z(t)}\le\tau$, and
$(\abs{u(t)}\le K-\tau)\implies(t\in\mathcal L)$\dott}
\end{aproof}

\begin{athm}{proposition}{nri:glorder:toll}
Assume \cref{set:s3-visits}, assume $k\ge2$, assume that $x$ has the block bound
$\mathcal I_{k-1}$ in $\mathcal S$, let $p\in\N$, $R\in(0,\infty)$,
let $E\in\mathcal T$ be open, assume $E\subseteq W$,
let $\ell\in C^1(E,\R^p)$ be bounded and definable,
let $\mathcal L_E=\mathcal L\cap y^{-1}(E)$, let $F\colon\mathcal L_E\to\R$ be a function,
and assume for all $\tau\in(0,\infty)$ that
\begin{equation}\llabel{eq:s3-toll-input}
 \begin{gathered}
 \exists\,\mathcal B_0\in\mathcal D\ \forall\,s,t\in\mathcal L_E\colon
 ((s\le t)\land([s,t]\subseteq\mathcal L_E\cap\mathcal B_0))\\
 \implies\bigg(F(t)-F(s)\le\min\blockset[\bigg]{\tau,
 R\int_s^t\abs{D\ell(y(v))y'(v)}\dd v-16^{-1}\int_s^t\abs{z'(v)}\dd v}\bigg)
 \end{gathered}%
 \cfadd{def:rank-bound}\cfadd{definition:definable-function}\ifnocf.
\end{equation}
\cfload[.]
Then for all $\varepsilon\in(0,\infty)$ there exists $\mathcal B_1\in\mathcal D$
with $\mathcal B_1\cap\mathcal L\subseteq\mathcal L_E$ such that for all $s,t\in\mathcal L_E$
with $s\le t$ and $[s,t]\subseteq\mathcal L_E\cap \mathcal B_1$ it holds that
\begin{equation}\llabel{nri:glorder:diameter}
 F(t)-F(s)\le\varepsilon-16^{-1}
 \max\blockset{\operatorname{diam}(u([s,t])),\operatorname{diam}(z([s,t]))}\ifnocf.
\end{equation}
\cfout[.]
\end{athm}
\begin{aproof}
Throughout this proof let $O=y^{-1}(E)$, let $j=\ell\circ(y|_O)$,
let $V_0=\Omega\cap\Lambda(E\times D)$, and let
$\pi\colon V_0\to E$ satisfy for all $v\in E$, $w\in D$ with $\Lambda(v,w)\in V_0$
that $\pi(\Lambda(v,w))=v$ \cfload.
\argument{\cref{lem:s3-visits.it:s3-open} of \cref{lem:s3-visits};
the assumption that $E$ is open;
the fact that $y|_O=\pi\circ(x|_O)$;
the assumption that $\Lambda^{-1}\in C^2(\Lambda(W\times D),W\times D)$;
the assumption that $\ell\in C^1(E,\R^p)$; the chain rule}{
that $O$ is open, that $O\subseteq\mathcal J$, that $j\in C^1(O,\R^p)$,
and that $z|_O\in C^1(O,\R^k)$\dott}
\argument{\cref{eq:block-flow};
the fact that $V_0$ is open and definable;
the fact that $\pi\in C^2(V_0,E)$;
the fact that $\pi$ is definable;
the assumption that $\ell$ is definable;
the fact that $X$ is definable;
the fact that $j=\ell\circ\pi\circ(x|_O)$; the chain rule}{
that there exists a definable $f\colon\R^d\to\R^p$ such that
\begin{equation}\llabel{eq:s3-native-derivative}
 f(\R^d\backslash V_0)\subseteq\blockset{0},\qquad
 \forall\,v\in V_0\colon f(v)=D(\ell\circ\pi)(v)X(v),\qquad\text{and}\qquad
 j'=f\circ(x|_O)\dott
\end{equation}}
\argument{\cref{lem:clearance,lem:family};
the assumption that $E\in\mathcal T$;
the assumption that $\ell$ is bounded and definable}{
that there exists $\alpha\in\R^p$ such that $\ell\xrightarrow{\mathcal T}\alpha$\cfadd{def:uniform}\dott}
\argument{\cref{eq:s3-domain}; the fact that $\ell\xrightarrow{\mathcal T}\alpha$;
the fact that $j=\ell\circ(y|_O)$; the fact that $\mathcal L_E=\mathcal L\cap O$}{
that for all $\tau\in(0,1)$ there exists $\mathcal B_2\in\mathcal D$
with $\mathcal B_2\cap\mathcal L\subseteq\mathcal L_E$ such that for all $v\in \mathcal B_2\cap\mathcal L$
it holds that
\begin{equation}\llabel{eq:s3-source-limit}
 \abs{u(v)}\le K+1\qquad\text{and}\qquad
 \abs{j(v)-\alpha}+\abs{z(v)-u(v)}\le\tau\dott
\end{equation}}
\argument{\cref{eq:s3-source-limit,eq:s3-toll-input};
the fact that $j=\ell\circ(y|_O)$; the assumption that $\mathcal D$ is a time filter on $J$;
the chain rule}{
that there exists $\mathcal B_3\in\mathcal D$ with $\mathcal B_3\cap\mathcal L\subseteq\mathcal L_E$
such that for all $s,t\in \mathcal B_3\cap\mathcal L$ with $s\le t$ and
$[s,t]\subseteq \mathcal B_3\cap\mathcal L$ it holds that
\begin{equation}\llabel{eq:s3-source-integral}
 \abs{u(s)}\le K+1\qquad\text{and}\qquad
 F(t)-F(s)\le R\int_s^t\abs{j'(v)}\dd v-16^{-1}\int_s^t\abs{z'(v)}\dd v\dott
\end{equation}}
\argument{\cref{nri:debit,eq:s3-source-integral,eq:s3-source-limit,eq:s3-toll-input,eq:s3-native-derivative};
the assumption that $k\ge2$;
the assumption that $x$ has the block bound $\mathcal I_{k-1}$ in $\mathcal S$;
the fact that $\mathcal B_3\cap\mathcal L\subseteq\mathcal L_E\subseteq O$;
the fact that $O$ is open; the fact that $O\subseteq\mathcal J$;
the fact that $j\in C^1(O,\R^p)$;
the fact that $z|_O\in C^1(O,\R^k)$;
the assumption that $\mathcal D$ is a time filter on $J$;
the fact that $\mathcal B_3\in\mathcal D$}{
that for all $\varepsilon\in(0,\infty)$ there exists $\mathcal B_1\in\mathcal D$ with
$\mathcal B_1\subseteq \mathcal B_3$ such that for all $s,t\in \mathcal B_1\cap\mathcal L$
with $s\le t$ and $[s,t]\subseteq \mathcal B_1\cap\mathcal L$ it holds that
$16(F(t)-F(s)-\varepsilon)\le-\max\blockset{\operatorname{diam}(u([s,t])),\operatorname{diam}(z([s,t]))}$\dott}
\end{aproof}

\begin{athm}{lemma}{lem:s3-work}
Assume \cref{set:s3-visits}, assume $k\ge2$, assume that $x$ has the block bound
$\mathcal I_{k-1}$ in $\mathcal S$, let $p\in\N$, let $O\in\mathcal T$ be open,
and let $\phi\in C^2(O,\R^p)$ be bounded and definable%
\cfadd{def:rank-bound}\cfadd{definition:definable-function} \cfload.
Then there exist an open $E\in\mathcal T$, $l\in\N$, a bounded definable $j\in C^2(E,\R^l)$,
and a bounded $w\in C(E\times\R,\R)$ with $E\subseteq O\cap W$ such that
the following statements hold:
\begin{enumerate}[label=(\roman*),ref=\roman*]
\item\llabel{it:s3-amplify}
For all $\tau\in(0,\infty)$ there exists $\mathfrak A\in\mathcal T$ with $\mathfrak A\subseteq E$
such that for all $v\in \mathfrak A$, $c\in\R^m$ it holds that
$\abs{D\phi(v)c}\le\tau\abs{Dj(v)c}$.
\item\llabel{it:s3-order}
It holds for all $v\in E$, $r_1,r_2\in\R$ with $r_1\le r_2$ that $w(v,r_1)\le w(v,r_2)$.
\item\llabel{it:s3-sections}
For all definable $f\colon E\to\R$ there exists $r_0\in\R$
such that $\blockparen{v\mapsto w(v,f(v))}\xrightarrow{\mathcal T}r_0$\cfadd{def:uniform}.
\item\llabel{it:s3-work-diam}
For all $\varepsilon\in(0,\infty)$ there exists $\mathcal B_1\in\mathcal D$ with
$\mathcal B_1\cap\mathcal L\subseteq y^{-1}(E)$ such that for all $s,t\in \mathcal B_1\cap\mathcal L$
with $s\le t$ and $[s,t]\subseteq \mathcal B_1\cap\mathcal L$ it holds that
\begin{equation}\llabel{eq:s3-work-diameter}
 w(y(t),\mathfrak e(t))-w(y(s),\mathfrak e(s))
 \le\varepsilon-16^{-1}\max\blockset{\operatorname{diam}(u([s,t])),\operatorname{diam}(z([s,t]))}.
\end{equation}
\end{enumerate}
\cfout
\end{athm}
\begin{aproof}
Throughout this proof let $\blockparen{Y,Z}\colon\mathcal O\to\R^m\times\R^k$
and $A\colon\mathcal O\to\R^k$ satisfy for all $\blockparen{v,\upsilon}\in\mathcal O$ that
\begin{equation}\llabel{eq:s3-pulled}
 \blockparen{Y(v,\upsilon),Z(v,\upsilon)}=(D\Lambda(v,\upsilon))^{-1}X(\Lambda(v,\upsilon))
 \quad\text{and}\quad A(v,\upsilon)=(a(v))^{-1}\nabla_z H(v,\upsilon)\ifnocf.
\end{equation}
\cfload[.]
\argument{\cref{eq:s3-pulled}; \cref{lem:disk-rows.it:disk:field} of \cref{lem:disk-rows};
the assumption that $\Lambda^{-1}\in C^2(\Lambda(W\times D),W\times D)$;
the fact that $\Lambda\in C^2(W\times D,V)$; the fact that $S\subseteq D$; the chain rule}{
that there exist $\mathfrak p\in\N$, $\kappa\in[1,\infty)$, an open $\mathfrak W\in\mathcal T$,
and a bounded definable $\chi\in C^2(\mathfrak W,\R^{\mathfrak p})$ with $\mathfrak W\subseteq W$ such that
for all $\varepsilon\in(0,1)$ there exists $V'\in\mathcal T$ with $V'\subseteq\mathfrak W$ such that
for all $\blockparen{v,\upsilon}\in\mathcal O\cap(V'\times S)$, $c\in\R^m$, $q\in\R^k$
with $c=Y(v,\upsilon)$ and $q=Z(v,\upsilon)$ it holds that
\begin{equation}\llabel{eq:s3-field-rows}
 \max\blockset{\abs{c+(G(v))^{-1}\nabla_y H(v,\upsilon)},\abs{a(v)q+A(v,\upsilon)}}
 \le \varepsilon\abs{A(v,\upsilon)}+\kappa a(v)\abs{D\chi(v)c}\dott
\end{equation}}
In the following let $\mathfrak U=\mathfrak W\cap O$, let $\mathfrak n=\mathfrak p+p$, and let
$\psi\colon\mathfrak U\to\R^{\mathfrak n}$ satisfy for all $v\in\mathfrak U$ that
$\psi(v)=\blockparen{\chi(v),\phi(v)}$ \cfload.
\argument{\cref{eq:s3-field-rows,lem:clearance};
the fact that for all $\tau\in(0,\infty)$ it holds that $\min\blockset{\tau,1/2}\in(0,1)$;
the fact that $\mathfrak W\in\mathcal T$ and $\mathfrak W\subseteq W$;
the fact that $\mathfrak W$ is open;
the fact that for all $V'\in\mathcal T$ it holds that $V'\cap O\in\mathcal T$;
the fact that $\chi\in C^2(\mathfrak W,\R^{\mathfrak p})$; the fact that $\chi$ is bounded and definable;
the fact that for all $v\in\mathfrak U$ it holds that $\psi(v)=\blockparen{\chi(v),\phi(v)}$;
the assumption that $O\in\mathcal T$;
the assumption that $O$ is open;
the assumption that $\phi\in C^2(O,\R^p)$;
the assumption that $\phi$ is bounded and definable;
the fact that for all $l_0\in\N$, $v_0\in\R^{l_0}$, $v_1\in\R^p$ it holds that
$\max\blockset{\abs{v_0},\abs{v_1}}\le\abs{\blockparen{v_0,v_1}}$}{
that $\mathfrak U\in\mathcal T$, that $\mathfrak U$ is open, that $\mathfrak U\subseteq W\cap O$,
that $\psi\in C^2(\mathfrak U,\R^{\mathfrak n})$, that $\psi$ is bounded and definable,
that for all $v\in\mathfrak U$, $c\in\R^m$ it holds that $\abs{D\phi(v)c}\le\abs{D\psi(v)c}$,
and that for all $\tau\in(0,\infty)$ there exists $\mathfrak V\in\mathcal T$
with $\mathfrak V\subseteq \mathfrak U$ such that for all
$\blockparen{v,\upsilon}\in\mathcal O\cap(\mathfrak V\times S)$, $c\in\R^m$, $q\in\R^k$
with $c=Y(v,\upsilon)$ and $q=Z(v,\upsilon)$ it holds that
\begin{equation}\llabel{eq:s3-packet-rows}
 \max\blockset{\abs{c+(G(v))^{-1}\nabla_y H(v,\upsilon)},\abs{a(v)q+A(v,\upsilon)}}
 \le \tau\abs{A(v,\upsilon)}+\kappa a(v)\abs{D\psi(v)c}\dott
\end{equation}}
In the following let $\mathfrak T=\blockset{\mathfrak A\in\mathcal T\colon \mathfrak A\subseteq \mathfrak U}$,
let $\mathfrak O=\mathcal O\cap(\mathfrak U\times D)$, and let $\Pi\colon S\to\R^{k\times k}$
satisfy for all $v\in S$ that $\Pi(v)=\mathrm{Id}_k$ \cfload.
\argument{\cref{lem:clearance}; the fact that $\mathfrak U\in\mathcal T$; the fact that $\mathfrak U$ is open;
the fact that $\mathfrak T=\blockset{\mathfrak A\in\mathcal T\colon \mathfrak A\subseteq \mathfrak U}$}{
that $\mathfrak T$ is a complete open family on $\mathfrak U$\cfadd{def:base-family}
and that for all open $\mathfrak V\in\mathfrak T$ and all bounded definable $f\in C^1(\mathfrak V,\R)$
it holds that $a Df=o_{\mathfrak T}(1)$\cfadd{def:uniform}\dott}
\argument{the assumption that $G=g+\nabla a Da$;
the assumption that for all $v\in U$ it holds that $M_v$ is symmetric and positive definite;
the fact that for all $v\in U$ it holds that $g(v)=DP(v)^{\mathsf T}M_v DP(v)$ and
$\operatorname{rank}(DP(v))=m$;
the assumption that $\sup_{v\in W}(\norm{G(v)}+\norm{(G(v))^{-1}})<\infty$;
the assumption that $h\in C^3(U,\R^k)$;
the assumption that $a\in C^3(U,(0,\infty))$;
the assumption that $\mathcal M\in C^2(U,\R^{d\times d})$}{
that $G|_{\mathfrak U}\in C^2(\mathfrak U,\R^{m\times m})$, that $G|_{\mathfrak U}$ is definable, and that there exists
$\mathfrak k\in[1,\infty)$ such that for all $v\in \mathfrak U$ it holds that
$G(v)$ is symmetric and positive definite and that
$\norm{G(v)}+\norm{(G(v))^{-1}}\le\mathfrak k$\dott}
\argument{the assumption that $\Lambda=\Phi\circ\theta$;
the fact that $\Phi$ and $\theta$ are definable and continuously differentiable;
the assumption that $\Omega$ is open and definable;
the assumption that $F_{\rm phys}\in C^1(\Omega,\R)$;
the assumption that $F_{\rm phys}$ is bounded and definable;
the fact that $H=F_{\rm phys}\circ(\Lambda|_{\mathcal O})$; the chain rule}{
that $\mathfrak O$ is open and definable, that $H|_{\mathfrak O}\in C^1(\mathfrak O,\R)$,
and that $H|_{\mathfrak O}$ is bounded and definable\dott}
\argument{\cref{eq:s3-velocity,eq:s3-pulled};
the fact that $x|_{\mathcal H}=\Lambda\circ\blockparen{y,z}$;
the fact that $\Lambda^{-1}\in C^2(\Lambda(W\times D),W\times D)$}{
that for all $v\in\mathcal L\cap y^{-1}(\mathfrak U)$ it holds that
\begin{equation}\llabel{eq:s3-work-field}
 \blockparen{y(v),z(v)}\in\mathfrak O\cap(\mathfrak U\times S)
 \quad\text{and}\quad
 \blockparen{y'(v),z'(v)}=\blockparen{Y(y(v),z(v)),Z(y(v),z(v))}\dott
\end{equation}}
In the following for every $E\in\mathfrak T$ let $\mathcal A_E=\blockset{f\in\R^E\colon f\text{ is definable}}$ \cfload.
\argument{\cref{eq:s3-work-field,lem:s3-visits}; the fact that $\mathcal L=z^{-1}(S)$}{
that for all $E\in\mathfrak T$, $s,t\in\mathcal L$ with $s<t$ and
$[s,t]\subseteq\mathcal L\cap y^{-1}(E)$ it holds that
$\blockparen{y|_{[s,t]},z|_{[s,t]}}$ is a profile trajectory over $E$ for
$\blockparen{Y,Z}$\cfadd{def:profile-arc}\dott}
\argument{\cref{eq:s3-domain}; the fact that $\mathfrak T\subseteq\mathcal T$;
the fact that $\mathcal L\subseteq\mathcal H$; the fact that $1/2\in(0,1)$}{
that for all $V'\in\mathfrak T$ there exists $\mathcal B_0\in\mathcal D$ such that
$\mathcal B_0\cap\mathcal L\subseteq y^{-1}(V')$\dott}
\argument{\cref{lem:level-choice,nri:tilted:order,nri:tilted:work,nri:tilted:no-up,eq:s3-packet-rows,eq:s3-velocity};
the fact that $\mathfrak T\subseteq\mathcal T$;
the fact that for all $V'\in\mathfrak T$ there exists $\mathcal B_0\in\mathcal D$ such that
$\mathcal B_0\cap\mathcal L\subseteq y^{-1}(V')$;
the chain rule; the fact that for all $s\in\R$ and all continuous $f\colon[s,s]\to\R$
it holds that $\int_s^s f(v)\dd v=0$;
the fact that for all $E\in\mathfrak T$, $s,t\in\mathcal L$ with $s<t$ and
$[s,t]\subseteq\mathcal L\cap y^{-1}(E)$ it holds that
$\blockparen{y|_{[s,t]},z|_{[s,t]}}$ is a profile trajectory over $E$ for $\blockparen{Y,Z}$;
the fact that $S$ is nonempty, compact, and definable;
the fact that for all $v\in S$ it holds that $\Pi(v)=\mathrm{Id}_k$;
the fact that $\mathfrak T$ is a complete open family on $\mathfrak U$;
the fact that for all open $\mathfrak V\in\mathfrak T$ and all bounded definable $f\in C^1(\mathfrak V,\R)$
it holds that $a Df=o_{\mathfrak T}(1)$;
the fact that $\mathfrak O$ is open and definable;
the fact that $H|_{\mathfrak O}\in C^1(\mathfrak O,\R)$;
the fact that $H|_{\mathfrak O}$ is bounded and definable;
the fact that $a|_{\mathfrak U}\in C^2(\mathfrak U,(0,\infty))$;
the fact that $G|_{\mathfrak U}\in C^2(\mathfrak U,\R^{m\times m})$;
the fact that $a$ and $G$ are definable;
the fact that for all $v\in \mathfrak U$ it holds that $G(v)$ is symmetric and positive definite and that
$\norm{G(v)}+\norm{(G(v))^{-1}}\le\mathfrak k$;
the fact that $\psi\in C^2(\mathfrak U,\R^{\mathfrak n})$;
the fact that $\psi$ is bounded and definable}{
that there exist $l,q_0\in\N$, $R\in(0,\infty)$,
an open $E\in\mathfrak T$, a bounded definable $j\in C^2(E,\R^l)$,
a bounded definable $\ell\in C^2(E,\R^{q_0})$, and a bounded $w\in C(E\times\R,\R)$
with $\forall\,v\in E\ \forall\,r_1,r_2\in\R\colon(r_1\le r_2)\implies(w(v,r_1)\le w(v,r_2))$
such that
\begin{equation}\llabel{eq:s3-work-choice}
 \begin{gathered}
 \forall\,\tau\in(0,\infty)\ \exists\,\mathfrak A\in\mathfrak T\colon
 (\mathfrak A\subseteq E)\land
 (\forall\,v\in \mathfrak A\ \forall\,c\in\R^m\colon\abs{D\psi(v)c}\le\tau\abs{Dj(v)c}),\\
 \forall\,f\in\mathcal A_E\ \exists\,r_1\in\R\colon\blockparen{v\mapsto w(v,f(v))}\xrightarrow{\mathcal T}r_1,
\\
 \text{and}\qquad \forall\,\tau\in(0,\infty)\ \exists\,\mathcal B_0\in\mathcal D\ \forall\,s,t\in \mathcal B_0\cap\mathcal L\cap y^{-1}(E)\colon
 ((s\le t)\land([s,t]\subseteq \mathcal B_0\cap\mathcal L\cap y^{-1}(E)))\\
 {}\implies\bigg(w(y(t),\mathfrak e(t))-w(y(s),\mathfrak e(s))\le
 \min\blockset[\Big]{\tau,R\int_s^t\abs{D\ell(y(v))y'(v)}\dd v-16^{-1}\int_s^t\abs{z'(v)}\dd v}\bigg)\dott
 \end{gathered}
\end{equation}}
\argument{\cref{eq:s3-work-choice};
the fact that $\mathfrak T\subseteq\mathcal T$; the fact that $E\subseteq \mathfrak U$;
the fact that for all $v\in \mathfrak U$, $c\in\R^m$ it holds that
$\abs{D\phi(v)c}\le\abs{D\psi(v)c}$}{
that for all $\tau\in(0,\infty)$ there exists $\mathfrak A\in\mathcal T$ with $\mathfrak A\subseteq E$
such that for all $v\in \mathfrak A$, $c\in\R^m$ it holds that
$\abs{D\phi(v)c}\le\tau\abs{Dj(v)c}$\dott}
\argument{\cref{nri:glorder:toll,eq:s3-work-choice};
the assumption that $k\ge2$;
the assumption that $x$ has the block bound $\mathcal I_{k-1}$ in $\mathcal S$;
the fact that $\mathfrak T\subseteq\mathcal T$; the fact that $E\subseteq \mathfrak U\subseteq W\cap O$;
the fact that $\ell\in C^2(E,\R^{q_0})$;
the fact that $\ell$ is bounded and definable;
the chain rule}{
that for all $\varepsilon\in(0,\infty)$ there exists $\mathcal B_1\in\mathcal D$
with $\mathcal B_1\cap\mathcal L\subseteq y^{-1}(E)$ such that
for all $s,t\in \mathcal B_1\cap\mathcal L$ with $s\le t$ and $[s,t]\subseteq \mathcal B_1\cap\mathcal L$
it holds that
$w(y(t),\mathfrak e(t))-w(y(s),\mathfrak e(s))\le
\varepsilon-16^{-1}\max\blockset{\operatorname{diam}(u([s,t])),\operatorname{diam}(z([s,t]))}$\dott}
\end{aproof}

\begin{athm}{corollary}{nri:fi:boundary}
Assume \cref{set:s3-visits}, assume $k\ge2$, assume that $x$ has the block bound
$\mathcal I_{k-1}$ in $\mathcal S$, let $O\in\mathcal T$, and let
$f\colon O\to\R$ be definable\cfadd{def:rank-bound}\cfadd{definition:definable-function} \cfload.
Then for all $\varepsilon\in(0,\infty)$ there exists $\mathcal B_0\in\mathcal D$
with $\mathcal B_0\subseteq B^{-1}(O)$ such that for all $s,t\in \mathcal B_0\cap\mathcal L$
with $s\le t$, $[s,t]\subseteq \mathcal B_0\cap\mathcal L$,
$\rho(s)=a(B(s))$, $\rho(t)=a(B(t))$,
$\mathfrak e(s)\le f(B(s))$, and $\mathfrak e(t)\ge f(B(t))$
it holds that
$\max\blockset{\operatorname{diam}(u([s,t])),\operatorname{diam}(z([s,t]))}\le\varepsilon$ \cfout.
\end{athm}
\begin{aproof}
Throughout this proof let $\varepsilon\in(0,\infty)$ and let $\tau=\varepsilon/48$ \cfload.
\argument{\cref{lem:s3-work,lem:family,lem:clearance};
the assumption that $k\ge2$;
the assumption that $x$ has the block bound $\mathcal I_{k-1}$ in $\mathcal S$;
the assumption that $O\in\mathcal T$;
the fact that $\operatorname{int}(O)\in\mathcal T$;
the fact that $\blockparen{v\mapsto0}\in C^2(\operatorname{int}(O),\R)$;
the fact that $\blockparen{v\mapsto0}$ is bounded and definable;
the assumption that $f$ is definable}{
that there exist an open $E\in\mathcal T$, $r_0\in\R$, $\mathcal B_1\in\mathcal D$,
and a bounded $w\in C(E\times\R,\R)$ with $E\subseteq O\cap W$,
$\mathcal B_1\cap\mathcal L\subseteq y^{-1}(E)$, and
$\blockparen{v\mapsto w(v,f(v))}\xrightarrow{\mathcal T}r_0$\cfadd{def:uniform}
such that
\begin{equation}\llabel{eq:s3-order-data}
 \begin{gathered}
 \forall\,v\in E\ \forall\,r_1,r_2\in\R\colon(r_1\le r_2)\implies(w(v,r_1)\le w(v,r_2))\\
 \text{and}\qquad \forall\,s,t\in \mathcal B_1\cap\mathcal L\colon
 ((s\le t)\land([s,t]\subseteq \mathcal B_1\cap\mathcal L))\implies{}\\
 \big(w(y(t),\mathfrak e(t))-w(y(s),\mathfrak e(s))
 \le\tau-16^{-1}\max\blockset{\operatorname{diam}(u([s,t])),\operatorname{diam}(z([s,t]))}\big)\dott
 \end{gathered}
\end{equation}}
\argument{the fact that $\blockparen{v\mapsto w(v,f(v))}\xrightarrow{\mathcal T}r_0$;
the fact that $\tau>0$; the fact that $E\subseteq O$;
the fact that for all $E_0\in\mathcal T$ it holds that $B^{-1}(E_0)\in\mathcal D$;
the fact that $\mathcal B_1\in\mathcal D$; the assumption that $\mathcal D$ is a time filter on $J$}{
that there exists $\mathcal B_0\in\mathcal D$ with $\mathcal B_0\subseteq \mathcal B_1\cap B^{-1}(E)$
such that for all $v\in \mathcal B_0$ it holds that
\begin{equation}\llabel{eq:s3-section-gap}
 \abs{w(B(v),f(B(v)))-r_0}\le\tau\dott
\end{equation}}
In the following let $s,t\in \mathcal B_0\cap\mathcal L$ satisfy $s\le t$,
$[s,t]\subseteq \mathcal B_0\cap\mathcal L$, $\rho(s)=a(B(s))$, $\rho(t)=a(B(t))$,
$\mathfrak e(s)\le f(B(s))$, and $\mathfrak e(t)\ge f(B(t))$ \cfload.
\argument{\cref{lem:s3-visits.it:s3-boundary} of \cref{lem:s3-visits};
the fact that $\rho(s)=a(B(s))$;
the fact that $\rho(t)=a(B(t))$;
the fact that $\mathfrak e(s)\le f(B(s))$;
the fact that $\mathfrak e(t)\ge f(B(t))$;
\cref{eq:s3-order-data,eq:s3-section-gap}}{
that
\begin{equation}\llabel{eq:s3-end-cost}
 -2\tau\le w(B(t),f(B(t)))-w(B(s),f(B(s)))
 \le w(y(t),\mathfrak e(t))-w(y(s),\mathfrak e(s))\dott
\end{equation}}
\argument{\cref{eq:s3-end-cost,eq:s3-order-data};
the fact that $[s,t]\subseteq \mathcal B_1\cap\mathcal L$;
the fact that $48\tau=\varepsilon$}{
that $\max\blockset{\operatorname{diam}(u([s,t])),\operatorname{diam}(z([s,t]))}\le\varepsilon$\dott}
\end{aproof}

\section{Excursions beyond the comparison widths}\label{pre:exterior}
\subsection{The upper polar type}\label{nri:upper}

\begin{athm}{setting}{set:exterior}
Assume \cref{set:normal}, assume $k\ge2$, assume that $x$ has the block bound
$\mathcal I_{k-1}$ in $\mathcal S$, let $\mathfrak A\subseteq\R^d$ be definable,
assume that $\mathcal D$ is a time filter on $J$ with unbounded alternation for $\mathfrak A$ along $x$,
assume for all $\mathcal G\subseteq\Power{J}$ with $\mathcal D\subseteq\mathcal G$
and with the property that $\mathcal G$ is a time filter on $J$ with unbounded
alternation for $\mathfrak A$ along $x$ that $\mathcal G=\mathcal D$,
assume $n^{-1}(\blockset{0})\notin\mathcal D$,
assume that $n$ has no limiting direction along $\mathcal D$,
assume $(m>0)\implies(0\notin U)$ and $P\circ B\filterto{\mathcal D}0$,
assume $h\in C^4(U,\R^k)$, $N\in C^3(U,\R^{d\times k})$, and
$\mathsf M\circ P\in C^3(U,\R^{d\times d})$,
let $\delta\colon U\to(0,1]$ satisfy for all $b\in U$ that
$\delta(b)=\inf(\blockset{1}\cup\blockset{\abs{b-y}\colon y\in\R^m\backslash U})$,
let $H\in[1,\infty)$, $\eta\in(0,1)$ satisfy
$\blockset{\blockparen{b,v}\in U\times\R^k\colon\abs v<\eta\delta(b)}\subseteq T$,
assume for all $b\in U$ that
\begin{equation}\llabel{eq:exterior-chart}
 \norm{g(b)}+\norm{(g(b))^{-1}}+\norm{N(b)}+\norm{DP(b)}
 +\delta(b)\blockparen{\norm{D^2P(b)}+\norm{DN(b)}}\le H,
\end{equation}
assume for all $b\in U\backslash\blockset{0}$ that
$\norm{D(\mathsf M\circ P)(b)}\le H\weightchi(b)$,
let $\mathfrak J=\rho^{-1}((0,\infty))$, let $\mathcal U=U\times(0,\infty)$,
let $Q\colon\mathfrak J\to\mathcal U$ satisfy for all $t\in\mathfrak J$ that
$Q(t)=\blockparen{B(t),\rho(t)}$, let $\mathfrak e=F_{\rm phys}\circ x$,
let $\mathcal P=\blockset{a\in(0,\infty)^U\colon a\text{ is definable}}$,
let $\mathcal W=\blockset{a\in\mathcal P\colon a\text{ is accessed by }\blockparen{B,\rho}\text{ on }\mathcal D}$,
let $\mathbf 0\colon U\to\R$ satisfy for all $b\in U$ that $\mathbf 0(b)=0$,
for every $a\in\mathcal P\cup\blockset{\mathbf 0}$, $c\in(0,\infty)$ let
$\mathcal R_{a,c}=\blockset{t\in\mathcal J\colon\rho(t)\ge c a(B(t))}$,
let $\mathcal F\subseteq\Power{J}$ satisfy
\begin{equation}\llabel{eq:exterior-filter}
 \mathcal F=\blockset[\big]{D\in\Power{J}\colon
 \exists\,a\in\mathcal W\cup\blockset{\mathbf 0}\ \exists\,G\in\mathcal D\colon
 G\cap\mathcal R_{a,1}\subseteq D},
\end{equation}
for every $Y\in\blockset{U,\mathcal U}$ let
$\mathfrak E_Y=\blockset{E\in\Power{Y}\colon E\text{ is definable}}$,
let $\mathfrak T=\blockset{E\in\mathfrak E_U\colon B^{-1}(E)\in\mathcal D}$,
and let $\mathcal T=\blockset{E\in\mathfrak E_{\mathcal U}\colon Q^{-1}(E)\in\mathcal F}$%
\cfadd{def:rank-bound}\cfadd{definition:definable-function}\cfadd{def:unbounded}%
\cfadd{def:filter}\cfadd{def:graph-direction}\cfadd{def:access} \cfload.
\end{athm}

\begin{athm}{lemma}{lem:exterior-visits}
Assume \cref{set:exterior}, let $a\in\mathcal W$, and let $u\colon\mathcal J\to\R^k$
satisfy for all $t\in\mathcal J$ that $u(t)=(a(B(t)))^{-1}n(t)$%
\cfadd{def:access} \cfload.
Then the following statements hold:
\begin{enumerate}[label=(\roman*),ref=\roman*]
\item\llabel{it:exterior-large}
It holds for all $c\in(0,\infty)$ that $\blockset{t\in\mathcal J\colon\abs{u(t)}>c}$
is recurrent on $\mathcal D$\cfadd{def:late}.
\item\llabel{it:exterior-boundary}
For all $O\in\mathfrak T$ and all definable $f\colon O\to\R$
there exists $D\in\mathcal D$ with $D\subseteq B^{-1}(O)$
such that for all $s,t\in D$ with $s<t$, $[s,t]\subseteq D$,
$\abs{u(s)}=\abs{u(t)}=1$, $\sup_{v\in[s,t]}\abs{u(v)}\le1$,
$\mathfrak e(s)\le f(B(s))$, and $\mathfrak e(t)\ge f(B(t))$ it holds that
$\min_{v\in[s,t]}\abs{u(v)}>1/2$\cfadd{definition:definable-function}.
\end{enumerate}
\cfout
\end{athm}
\begin{aproof}
Throughout this proof let $K\in[2,\infty)$ and let
$G=\blockset{t\in\mathcal J\colon\abs{u(t)}\le K-1}$ \cfload.
\argument{\cref{lem:access}; the assumption that $a\in\mathcal W$;
the assumption that $B$ has complete open type on $\mathcal D$;
the assumption that $\rho$ has clearance over $B$ on $\mathcal D$;
the fact that $\rho\filterto{\mathcal D}0$}{
that $m\ge1$, that $a\circ B\filterto{\mathcal D}0$, and that
$a\circ B$ has clearance over $B$ on $\mathcal D$\cfadd{def:base}\dott}
\argument{\cref{lem:width-restriction,eq:exterior-chart};
the fact that $m\ge1$;
the fact that $0\notin U$; the fact that $U\subseteq\blockset{b\in\R^m\colon\abs b<1}$;
the fact that for all $b\in U$ it holds that $\delta(b)=\dist(b,\R^m\backslash U)$;
the assumption that $\blockset{\blockparen{b,v}\in U\times\R^k\colon\abs v<\eta\delta(b)}\subseteq T$;
the fact that $a$ is definable}{
that there exists an open $\mathfrak O\in\mathfrak T$ such that
\begin{equation}\llabel{eq:exterior-smooth}
 a|_{\mathfrak O}\in C^3(\mathfrak O,(0,\infty))
 \quad\text{and}\quad
 \blockset{\blockparen{b,v}\in \mathfrak O\times\R^k\colon
 \abs v<\eta\dist(b,\R^m\backslash \mathfrak O)}\subseteq T\dott
\end{equation}}
In the following let $\mathfrak V=T\cap(\mathfrak O\times\R^k)$ and let
$\mathfrak B=\blockset{E\in\mathfrak T\colon E\subseteq \mathfrak O}$ \cfload.
\argument{\cref{eq:exterior-smooth}; the fact that $\Phi(\mathfrak V)$ is open;
the fact that $x^{-1}(\Phi(\mathfrak V))=B^{-1}(\mathfrak O)\in\mathcal D$;
the fact that $a\circ B$ has clearance over $B$ on $\mathcal D$;
the fact that $a\circ B\filterto{\mathcal D}0$;
the assumption that $P\circ B\filterto{\mathcal D}0$; \cref{lem:clearance}}{
that $\mathfrak B$ is a complete open family on $\mathfrak O$\cfadd{def:base-family}
and that $a|_{\mathfrak O}=o_{\mathfrak B}(\dist(\cdot,\R^m\backslash \mathfrak O))$\cfadd{def:uniform}\dott}
\argument{\cref{eq:exterior-smooth,nri:glorder:dual};
\cref{lem:s3-visits.it:s3-inclusion} of \cref{lem:s3-visits};
\cref{lem:s3-work.it:s3-work-diam} of \cref{lem:s3-work};
the fact that $x^{-1}(\Phi(\mathfrak V))=B^{-1}(\mathfrak O)\in\mathcal D$;
the fact that $K\ge2$;
the fact that for all $t\in G$ it holds that $\abs{u(t)}\le K-1<K-1/2$;
the fact that $\mathbf 0|_{\mathfrak O}\in C^2(\mathfrak O,\R)$; the fact that $\mathbf 0|_{\mathfrak O}$ is bounded and definable;
the assumption that $k\ge2$; the assumption that $x$ has the block bound $\mathcal I_{k-1}$ in $\mathcal S$}{
that there exist $\mathcal B_1\in\mathcal D$ and a bounded $w\colon G\cap \mathcal B_1\to\R$
with $\mathcal B_1\subseteq B^{-1}(\mathfrak O)$ such that for all $\varepsilon\in(0,\infty)$
there exists $\mathcal B_2\in\mathcal D$ with $\mathcal B_2\subseteq \mathcal B_1$ such that for all $s,t\in G\cap \mathcal B_2$
with $s\le t$ and $[s,t]\subseteq G\cap \mathcal B_2$ it holds that
\begin{equation}\llabel{eq:exterior-diameter}
 w(t)-w(s)\le\varepsilon-16^{-1}\operatorname{diam}(u([s,t]))\dott
\end{equation}}
\argument{\cref{eq:exterior-diameter,lem:block-limit};
\cref{lem:recurrence.it:ordered} of \cref{lem:recurrence};
the fact that $w$ and $u|_{G\cap \mathcal B_1}$ are bounded;
the fact that $\mathcal B_1\in\mathcal D$}{
that
\begin{equation}\llabel{eq:exterior-bounded}
 (G\in\mathcal D)\implies
 \blockparen{\exists\,v\in\R^k\colon u|_{G\cap \mathcal B_1}\filterto{\mathcal D}v}\dott
\end{equation}}
\argument{\cref{eq:exterior-bounded}; the assumption that $a\in\mathcal W$;
the fact that there exists $l\in(0,\infty)$ such that
$\blockset{t\in\mathcal J\colon\abs{u(t)}\ge l}$ is recurrent on $\mathcal D$;
the fact that for all $t\in\mathcal J$ with $n(t)\ne0$ it holds that
$\unitmap_k(n(t))=\unitmap_k(u(t))$;
the fact that $\unitmap_k$ is continuous on $\R^k\backslash\blockset{0}$;
the assumption that $n$ has no limiting direction along $\mathcal D$}{
that $G\notin\mathcal D$\cfadd{def:graph-direction}\dott}
\argument{the fact that for all $K\in[2,\infty)$ it holds that
$\blockset{t\in\mathcal J\colon\abs{u(t)}\le K-1}\notin\mathcal D$;
the assumption that $\mathcal J\in\mathcal D$}{
that for all $c\in(0,\infty)$ it holds that
$\blockset{t\in\mathcal J\colon\abs{u(t)}>c}$ is recurrent on $\mathcal D$\dott}
In the following let $O\in\mathfrak T$ and let $f\colon O\to\R$ be definable \cfload.
\argument{\cref{eq:exterior-smooth,nri:glorder:dual,nri:fi:boundary};
\cref{lem:s3-visits.it:s3-inclusion} of \cref{lem:s3-visits};
the fact that $O\cap \mathfrak O\in\mathfrak B$; the fact that $f|_{O\cap \mathfrak O}$ is definable;
the fact that $K-1/2>1$; the assumption that $k\ge2$;
the assumption that $x$ has the block bound $\mathcal I_{k-1}$ in $\mathcal S$}{
that there exists $D\in\mathcal D$ with $D\subseteq B^{-1}(O\cap \mathfrak O)$
such that for all $s,t\in D$ with $s<t$, $[s,t]\subseteq D$,
$\abs{u(s)}=\abs{u(t)}=1$, $\sup_{v\in[s,t]}\abs{u(v)}\le1$,
$\mathfrak e(s)\le f(B(s))$, and $\mathfrak e(t)\ge f(B(t))$ it holds that
\begin{equation}\llabel{eq:exterior-return}
 \operatorname{diam}(u([s,t]))\le1/4\dott
\end{equation}}
\argument{\cref{eq:exterior-return}; the reverse triangle inequality;
the fact that $u|_{B^{-1}(\mathfrak O)}$ is continuous}{
that for all $s,t\in D$ with $s<t$, $[s,t]\subseteq D$,
$\abs{u(s)}=\abs{u(t)}=1$, $\sup_{v\in[s,t]}\abs{u(v)}\le1$,
$\mathfrak e(s)\le f(B(s))$, and $\mathfrak e(t)\ge f(B(t))$ it holds that
$\min_{v\in[s,t]}\abs{u(v)}\ge3/4>1/2$\dott}
\end{aproof}

\begin{athm}{lemma}{lem:exterior}
Assume \cref{set:exterior} \cfload.
Then the following statements hold:
\begin{enumerate}[label=(\roman*),ref=\roman*]
\item\llabel{it:exterior-filter}
It holds that $\mathcal F$ is a time filter on $J$\cfadd{def:filter},
that $\mathcal D\subseteq\mathcal F$, that $\mathfrak J\in\mathcal F$,
and that $(\mathcal W=\emptyset)\implies(\mathcal F=\mathcal D)$.
\item\llabel{it:exterior-cuts}
It holds for all $a\in\mathcal P$ that
\begin{equation}\llabel{eq:exterior-cuts}
 \blockparen{\forall\,c\in(0,\infty)\colon\mathcal R_{a,c}\in\mathcal F}
 \lor\blockparen{\forall\,c\in(0,\infty)\colon J\backslash\mathcal R_{a,c}\in\mathcal F}.
\end{equation}
\item\llabel{it:exterior-scale}
It holds for all $a\in\mathcal W$, $c\in(0,\infty)$ that $ca\in\mathcal W$.
\item\llabel{it:exterior-high}
For all $D\in\mathcal F$, $c\in(0,\infty)$ with $\mathcal W\ne\emptyset$
there exist $a\in\mathcal W$, $G\in\mathcal D$ with $G\cap\mathcal R_{a,c}\subseteq D$
such that $J\backslash\mathcal R_{a,1/16}$ is recurrent on $\mathcal D$\cfadd{def:late}.
\end{enumerate}
\cfout
\end{athm}
\begin{aproof}
\argument{the assumption that $B$ has complete open type on $\mathcal D$;
the definable $C^3$ cell decomposition theorem;
the fact that for all $E\in\mathfrak T$ it holds that $\dim E=m$}{
that for all $a\in\mathcal P$ there exists an open $O\in\mathfrak T$
such that $a|_O\in C^3(O,(0,\infty))$\cfadd{def:dimension}\dott}
\argument{\cref{lem:recurrence.it:ordered} of \cref{lem:recurrence};
the intermediate value theorem; the fact that $B$ and $\rho$ are continuous;
the fact that for all $a\in\mathcal P$ there exists an open $O\in\mathfrak T$
such that $a|_O$ is continuous}{
that for all $a\in\mathcal P$, $l,p\in(0,\infty)$ with $l<p$,
$J\backslash\mathcal R_{a,l}\notin\mathcal D$, and $\mathcal R_{a,p}\notin\mathcal D$
it holds that
\begin{equation}\llabel{eq:exterior-intermediate}
 J\backslash\blockset{t\in\mathcal J\colon l a(B(t))\le\rho(t)\le p a(B(t))}\notin\mathcal D
 \qquad\text{and}\qquad a\in\mathcal W\dott
\end{equation}}
\argument{\cref{eq:exterior-intermediate};
the fact that for all $a\in\mathcal P$, $l,p\in(0,\infty)$ with $l<p$
it holds that $\mathcal R_{a,p}\subseteq\mathcal R_{a,l}$}{
that for all $a\in\mathcal P\backslash\mathcal W$ it holds that
\begin{equation}\llabel{eq:exterior-no-cut}
 \blockparen{\forall\,c\in(0,\infty)\colon\mathcal R_{a,c}\in\mathcal D}
 \lor\blockparen{\forall\,c\in(0,\infty)\colon J\backslash\mathcal R_{a,c}\in\mathcal D}\dott
\end{equation}}
\argument{the fact that for all $a\in\mathcal P$, $c,l,p\in(0,\infty)$, $t\in\mathcal J$ it holds that
$(l a(B(t))\le\rho(t)\le p a(B(t)))\iff((l/c)c a(B(t))\le\rho(t)\le(p/c)c a(B(t)))$;
the assumption that $B$ has complete open type on $\mathcal D$;
the fact that for all $a,b\in\mathcal W$ it holds that
$\blockset{y\in U\colon a(y)\le b(y)}$ is definable}{
that for all $a,b\in\mathcal W$, $c\in(0,\infty)$ it holds that
\begin{equation}\llabel{eq:exterior-max}
 ca\in\mathcal W\qquad\text{and}\qquad
 \blockparen{y\mapsto\max\blockset{a(y),b(y)}}\in\mathcal W\cfadd{def:access}\dott
\end{equation}}
\argument{\cref{eq:exterior-filter,eq:exterior-max};
\cref{lem:exterior-visits.it:exterior-large} of \cref{lem:exterior-visits};
the fact that $\mathcal R_{\mathbf 0,1}=\mathcal J\in\mathcal D$;
the fact that for all $a,b\in\mathcal W$ it holds that
$\mathcal R_{a,1}\cap\mathcal R_{b,1}=\mathcal R_{(y\mapsto\max\blockset{a(y),b(y)}),1}$;
the assumption that $\mathcal D$ is a time filter on $J$}{
that $\mathcal F$ is a time filter on $J$\cfadd{def:filter}, that $\mathcal D\subseteq\mathcal F$,
that $(\mathcal W=\emptyset)\implies(\mathcal F=\mathcal D)$,
and that for all $a\in\mathcal W$, $c\in(0,\infty)$ it holds that $\mathcal R_{a,c}\in\mathcal F$\dott}
\argument{\cref{eq:exterior-no-cut}; the fact that $\mathcal D\subseteq\mathcal F$;
the fact that for all $a\in\mathcal W$, $c\in(0,\infty)$ it holds that $\mathcal R_{a,c}\in\mathcal F$}{
that for all $a\in\mathcal P$ it holds that
$\blockparen{\forall\,c\in(0,\infty)\colon\mathcal R_{a,c}\in\mathcal F}
 \lor\blockparen{\forall\,c\in(0,\infty)\colon J\backslash\mathcal R_{a,c}\in\mathcal F}$\dott}
\argument{\cref{nri:s2:noreturn}; the fact that for all definable $W\subseteq U$ and all definable $f\colon W\to(0,\infty)$
there exists $b\in\mathcal P$ such that $b|_W=f$}{
that there exist an open $O\in\mathfrak T$ and $a\in\mathcal P$
with $a|_O\in C(O,(0,\infty))$ such that for every compact interval
$I\subseteq B^{-1}(O)\backslash\mathcal R_{a,1}$ it holds that $I\cap n^{-1}(\blockset{0})$ is convex\dott}
\argument{\cref{lem:recurrence.it:ordered} of \cref{lem:recurrence};
the assumption that $n^{-1}(\blockset{0})\notin\mathcal D$;
the fact that $\mathcal J\in\mathcal D$; the fact that $B^{-1}(O)\in\mathcal D$;
the fact that for all $s,t,v\in\mathcal J$ with $s<t<v$, $n(s)=n(v)=0$, and $n(t)\ne0$
it holds that $[s,v]\cap n^{-1}(\blockset{0})$ is not convex;
the fact that for every compact interval $I\subseteq B^{-1}(O)\backslash\mathcal R_{a,1}$
it holds that $I\cap n^{-1}(\blockset{0})$ is convex}{
that
\begin{equation}\llabel{eq:exterior-puncture}
 (\mathfrak J\notin\mathcal D)\implies
 \blockparen[\big]{(J\backslash\mathcal R_{a,1}\notin\mathcal D)
 \land(\mathcal R_{a,1}\notin\mathcal D)}\dott
\end{equation}}
\argument{\cref{eq:exterior-puncture,eq:exterior-no-cut};
the fact that $\mathcal D\subseteq\mathcal F$;
the fact that for all $b\in\mathcal W$ it holds that $\mathcal R_{b,1}\in\mathcal F$;
the fact that $\mathcal R_{a,1}\subseteq\mathfrak J$}{
that $\mathfrak J\in\mathcal F$\dott}
In the following let $D\in\mathcal F$, $c\in(0,\infty)$ and assume $\mathcal W\ne\emptyset$ \cfload.
\argument{\cref{eq:exterior-filter}; the fact that $D\in\mathcal F$;
the assumption that $\mathcal W\ne\emptyset$; the fact that $\mathcal R_{\mathbf 0,1}=\mathcal J$;
the fact that for all $b\in\mathcal W$ there exist $l,\theta\in(0,\infty)$ with $l<\theta$ such that
$\blockset{v\in\mathcal J\colon l b(B(v))\le\rho(v)\le\theta b(B(v))}$ is recurrent on $\mathcal D$;
the fact that for all $b\in\mathcal W$, $p\in(0,\infty)$ it holds that
$\blockset{v\in\mathcal J\colon\rho(v)\le p b(B(v))}\subseteq J\backslash\mathcal R_{b,2p}$}{
that there exist $b\in\mathcal W$, $G\in\mathcal D$, $p\in(0,\infty)$
with $G\cap\mathcal R_{b,1}\subseteq D$ such that
$J\backslash\mathcal R_{b,p}$ is recurrent on $\mathcal D$\cfadd{def:late}\dott}
In the following let $\lambda=16p+c^{-1}$ \cfload.
\argument{\cref{eq:exterior-max}; the fact that $\lambda c\ge1$;
the fact that $\lambda/16\ge p$; the fact that $G\cap\mathcal R_{b,1}\subseteq D$;
the fact that $J\backslash\mathcal R_{b,p}$ is recurrent on $\mathcal D$}{
that $\lambda b\in\mathcal W$, that $G\cap\mathcal R_{\lambda b,c}\subseteq D$,
and that $J\backslash\mathcal R_{\lambda b,1/16}$ is recurrent on $\mathcal D$\dott}
\end{aproof}

\begin{athm}{lemma}{lem:polar-type}
Assume \cref{set:exterior} \cfload.
Then the following statements hold:
\begin{enumerate}[label=(\roman*),ref=\roman*]
\item\llabel{it:polar-family}
It holds that $\mathcal T$ is a complete open family on $\mathcal U$\cfadd{def:base-family}.
\item\llabel{it:polar-persistence}
For all $R\in(1,\infty)$ and all definable $E\subseteq\R^{m+1}$
there exist $D\in\mathcal F$, $\lambda\in\blockset{0,1}$ with $D\subseteq\mathfrak J$
and $(\dim E<m+1)\implies(\lambda=0)$ such that for all
$t\in D$, $b\in\R^m$, $s\in(0,\infty)$ with
$\abs{b-B(t)}\le R\rho(t)$ and $\rho(t)/R\le s\le R\rho(t)$
it holds that $b\in U$ and $\mathbf 1_E(b,s)=\lambda$\cfadd{def:dimension}\cfadd{definition:definable-set}.
\item\llabel{it:polar-gradient}
It holds for all open $O\in\mathcal T$ and all bounded definable $j\in C^1(O,\R)$ that
\begin{equation}\llabel{nri:glorder:polargrad}
 \blockparen{s Dj(b,s)}_{\blockparen{b,s}\in O}=o_{\mathcal T}(1)\cfadd{def:uniform}.
\end{equation}
\end{enumerate}
\cfout
\end{athm}
\begin{aproof}
Throughout this proof let $R\in(1,\infty)$ and for every $t\in\mathfrak J$, $p\in(0,\infty)$ let
$K_{t,p}=\blockset{b\in\R^m\colon\abs{b-B(t)}\le p\rho(t)}$ \cfload.
\argument{\cref{lem:exterior.it:exterior-filter} of \cref{lem:exterior};
the assumption that $\rho$ has clearance over $B$ on $\mathcal D$;
the o-minimal dimension theorem; the fact that for all $O\in\mathfrak T$
with $\partial O\ne\emptyset$ it holds that $\partial O$ is a wall in $\R^m$\cfadd{def:wall};
the intermediate value theorem}{
that for all $O\in\mathfrak T$, $p\in(0,\infty)$ it holds that
\begin{equation}\llabel{eq:polar-base-ball}
 \blockset{t\in\mathfrak J\colon K_{t,p}\subseteq O}\in\mathcal F\dott
\end{equation}}
In the following let $W\in\mathfrak T$ be open, let $a\in\mathcal P$ satisfy
$a|_W\in C^1(W,(0,\infty))$, and let $\tau\in(0,\infty)$ \cfload.
\argument{the assumption that $B$ has complete open type on $\mathcal D$;
the fact that $a|_W$ is definable;
the fact that $a|_W\in C^1(W,(0,\infty))$; the extreme value theorem;
the fact that for all $b\in W$ with $\norm{Da(b)}>(m+1)\tau$ there exist
$i\in\N\cap(0,m+1)$, $\sigma\in\blockset{-1,1}$ such that $\sigma\partial_i a(b)>\tau$;
\cref{eq:polar-base-ball}}{
that there exists $G\in\mathcal F$ with $G\subseteq\mathfrak J$
and $\forall\,t\in G\colon K_{t,R+1}\subseteq W$ such that for all $t\in G$ it holds that
\begin{equation}\llabel{eq:polar-slope}
 \blockparen{\sup_{b\in K_{t,R+1}}\norm{Da(b)}\le(m+1)\tau}
 \lor\blockparen[\big]{\exists\,\blockparen{i,\sigma}\in(\N\cap(0,m+1))\times\blockset{-1,1}\colon
 \min_{b\in K_{t,R+1}}\sigma\partial_i a(b)>\tau}\dott
\end{equation}}
\argument{\cref{eq:polar-slope}; the mean value theorem;
the fact that for all $t\in G$, $b\in K_{t,R}$, $v\in\R^m$ with $\abs v\le1$
it holds that $b-\rho(t)v\in K_{t,R+1}$ and $a(b-\rho(t)v)>0$}{
that for all $\tau\in(0,\infty)$ there exists $G\in\mathcal F$ with $G\subseteq\mathfrak J$
and $\forall\,t\in G\colon K_{t,R}\subseteq W$ such that for all $t\in G$ it holds that
\begin{equation}\llabel{eq:polar-positive}
 \blockparen{\sup_{b\in K_{t,R}}\abs{a(b)-a(B(t))}\le(m+1)R\tau\rho(t)}
 \lor\blockparen{\min_{b\in K_{t,R}}a(b)>\tau\rho(t)}\dott
\end{equation}}
In the following let $\alpha=(4(m+1)R^2)^{-1}$ and let $\zeta=2R+2(m+1)R^2$ \cfload.
\argument{\cref{eq:polar-positive};
the fact that $\alpha,2R\in(0,\infty)$; the fact that $(m+1)R\alpha=(4R)^{-1}$;
the fact that $\zeta-2(m+1)R^2=2R$;
the fact that $\mathcal F$ is a time filter on $J$}{
that there exists $\mathcal B\in\mathcal F$ with $\mathcal B\subseteq\mathfrak J$
and $\forall\,t\in\mathcal B\colon K_{t,R}\subseteq W$ such that for all
$t\in\mathcal B$, $b\in K_{t,R}$ it holds that
\begin{equation}\llabel{eq:polar-both}
 (a(B(t))\le\alpha\rho(t))\implies(a(b)<\rho(t)/R)\qquad\text{and}\qquad
 (a(B(t))\ge\zeta\rho(t))\implies(a(b)>R\rho(t))\dott
\end{equation}}
\argument{\cref{eq:polar-both,eq:exterior-cuts};
the fact that for all open $W\in\mathfrak T$ and all definable $f\in C^1(W,(0,\infty))$
there exists $a\in\mathcal P$ such that $a|_W=f$;
the fact that for all $t\in\mathfrak J$ it holds that
$(t\in\mathcal R_{a,1/\alpha})\iff(a(B(t))\le\alpha\rho(t))$ and
$(t\notin\mathcal R_{a,1/\zeta})\iff(a(B(t))>\zeta\rho(t))$;
the fact that $\mathcal F$ is a time filter on $J$}{
that for all open $W\in\mathfrak T$ and all definable $f\in C^1(W,(0,\infty))$
there exists $\mathfrak G\in\mathcal F$ with $\mathfrak G\subseteq\mathfrak J\cap B^{-1}(W)$
and $\forall\,t\in\mathfrak G\colon K_{t,R}\subseteq W$ such that
\begin{equation}\llabel{eq:polar-graph-free}
 \blockparen{\forall\,t\in \mathfrak G\ \forall\,b\in K_{t,R}\colon f(b)<\rho(t)/R}
 \lor\blockparen{\forall\,t\in \mathfrak G\ \forall\,b\in K_{t,R}\colon f(b)>R\rho(t)}\dott
\end{equation}}
In the following let $E\subseteq\R^{m+1}$ be definable \cfload.
\argument{the cylindrical $C^1$ cell decomposition theorem \cite{vdD};
the assumption that $B$ has complete open type on $\mathcal D$;
the fact that $E$ and $\mathcal U$ are definable}{
that there exist an open $O\in\mathfrak T$, $l\in\N\cup\blockset{0}$,
a definable $f\in C^1(O,(0,\infty)^l)$, and $\xi\in\blockset{0,1}^{l+1}$
such that for all $b\in O$, $s\in(0,\infty)$ with
$s\notin\blockset{f_i(b)\colon i\in\N\cap(0,l+1)}$ it holds that
\begin{equation}\llabel{eq:polar-cylinders}
 \mathbf 1_E(b,s)=\xi_{1+\#\blockset{i\in\N\cap(0,l+1)\colon f_i(b)<s}}
 \qquad\text{and}\qquad(\dim E<m+1)\implies(\xi=0)\cfadd{def:dimension}\dott
\end{equation}}
\argument{\cref{eq:polar-base-ball,eq:polar-graph-free,eq:polar-cylinders};
the fact that $\mathcal F$ is a time filter on $J$;
the fact that $l\in\N\cup\blockset{0}$}{
that for all $R\in(1,\infty)$ and all definable $E\subseteq\R^{m+1}$
there exist $D\in\mathcal F$, $\lambda\in\blockset{0,1}$ with $D\subseteq\mathfrak J$
and $(\dim E<m+1)\implies(\lambda=0)$ such that for all
$t\in D$, $b\in K_{t,R}$, $s\in[\rho(t)/R,R\rho(t)]$ it holds that
\begin{equation}\llabel{eq:polar-test}
 b\in U\qquad\text{and}\qquad\mathbf 1_E(b,s)=\lambda\dott
\end{equation}}
\argument{\cref{eq:polar-test}; the fact that $\mathcal F$ is a time filter on $J$;
the fact that for all $t\in\mathfrak J$ it holds that $Q(t)=\blockparen{B(t),\rho(t)}$}{
that $\mathcal T$ is a complete open family on $\mathcal U$\cfadd{def:base-family}\dott}
In the following let $A\in\mathcal T$ be open, let $j\in C^1(A,\R)$ be bounded and definable,
let $\varepsilon\in(0,\infty)$, $i\in\N\cap[1,m+1]$, $\sigma\in\blockset{-1,1}$,
let $e_i=\blockparen{\mathbf 1_{\blockset{i}}(l)}_{l=1}^{m+1}$, and let
$Y=\blockset{\blockparen{b,s}\in A\colon\sigma s\partial_i j(b,s)\ge\varepsilon}$ \cfload.
\argument{\cref{lem:family.it:family-convergence} of \cref{lem:family};
the fact that $\mathcal T$ is a complete open family on $\mathcal U$;
the fact that $j$ is bounded and definable}{
that there exists $z\in\R$ such that $j\xrightarrow{\mathcal T}z$\cfadd{def:uniform}\dott}
\argument{\cref{eq:polar-test}; the fact that $j\xrightarrow{\mathcal T}z$;
the fact that $\blockset{y\in A\colon\abs{j(y)-z}<\varepsilon/16}\in\mathcal T$;
the fact that $Y$ is definable; the fact that $Q^{-1}(A)\in\mathcal F$;
the fact that $\emptyset\notin\mathcal F$}{
that
\begin{equation}\llabel{eq:polar-segment}
 (Y\in\mathcal T)\implies
 \blockparen[\big]{\exists\,t\in\mathfrak J\ \forall\,v\in[0,1/2]\colon
 (Q(t)+v\rho(t)e_i\in Y)\land(\abs{j(Q(t)+v\rho(t)e_i)-z}<\varepsilon/16)}\dott
\end{equation}}
\argument{\cref{eq:polar-segment}; the mean value theorem;
the fact that for all $t\in\mathfrak J$, $v\in[0,1/2]$ with $Q(t)+v\rho(t)e_i\in Y$
it holds that $\sigma\rho(t)\partial_i j(Q(t)+v\rho(t)e_i)\ge\varepsilon/2$;
the fact that $\varepsilon/4>2\varepsilon/16$}{
that $Y\notin\mathcal T$\dott}
\argument{the fact that $\mathcal T$ is a complete open family on $\mathcal U$;
the fact that for all $\varepsilon\in(0,\infty)$, $i\in\N\cap[1,m+1]$, $\sigma\in\blockset{-1,1}$
it holds that $\blockset{\blockparen{b,s}\in A\colon\sigma s\partial_i j(b,s)\ge\varepsilon}\notin\mathcal T$;
the fact that for all $v\in\R^{m+1}$ it holds that
$\abs v\le(m+1)\max_{i\in\N\cap[1,m+1]}\abs{v_i}$}{
that $\blockparen{s Dj(b,s)}_{\blockparen{b,s}\in A}=o_{\mathcal T}(1)$\dott}
\end{aproof}

\begin{athm}{lemma}{nri:glorder:transfer}
Assume \cref{set:exterior}, let $O\in\mathcal T$ be open, let $f\in C^1(O,\R)$ be definable,
let $\Delta\colon Q^{-1}(O)\to\R$ satisfy for all $t\in Q^{-1}(O)$ that
$\Delta(t)=\mathfrak e(t)-f(Q(t))$, and let $D\in\mathcal F$ satisfy $D\subseteq Q^{-1}(O)$
and $\forall\,t\in D\colon(\Delta(t)=0)\implies(\Delta'(t)<0)$%
\cfadd{definition:definable-function} \cfload.
Then
\begin{equation}\llabel{eq:exterior-sign}
 \blockparen{\Delta^{-1}((-\infty,0))\in\mathcal F}
 \lor\blockparen{\Delta^{-1}((0,\infty))\in\mathcal F}\ifnocf.
\end{equation}
\cfout[.]
\end{athm}
\begin{aproof}
\argument{\cref{eq:exterior-filter}; \cref{lem:exterior.it:exterior-scale} of \cref{lem:exterior};
the assumption that $D\in\mathcal F$;
the fact that for all $b\in\mathcal W$ it holds that $\mathcal R_{2b,1/2}=\mathcal R_{b,1}$;
the fact that $\mathcal R_{\mathbf 0,1/2}=\mathcal J$;
the assumption that $B$ has complete open type on $\mathcal D$;
the definable $C^1$ cell decomposition theorem}{
that there exist $a\in\mathcal W\cup\blockset{\mathbf 0}$, $G\in\mathcal D$
and an open $W\in\mathfrak T$ such that
\begin{equation}\llabel{eq:threshold-buffer}
 a|_W\in C^1(W,\R),\qquad G\subseteq B^{-1}(W),
 \qquad\text{and}\qquad G\cap\mathcal R_{a,1/2}\subseteq D\dott
\end{equation}}
In the following let $\mathcal A=\blockset{b\in W\colon\blockparen{b,a(b)}\in O}$,
let $\varphi\colon W\to\R$ satisfy
\begin{equation}\llabel{eq:threshold-section}
 \forall\,b\in\mathcal A\colon\varphi(b)=f(b,a(b))
 \qquad\text{and}\qquad
 \forall\,b\in W\backslash\mathcal A\colon\varphi(b)=0,
\end{equation}
and let $\xi=\rho-a\circ B$ \cfload.
\argument{\cref{eq:threshold-buffer,eq:threshold-section};
\cref{lem:exterior-visits.it:exterior-boundary} of \cref{lem:exterior-visits};
the fact that $\varphi$ is definable;
the fact that for all $v\in G$ with $\xi(v)=0$ it holds that $v\in D$ and $B(v)\in \mathcal A$;
the fact that $(a=\mathbf 0)\implies(G\subseteq D\subseteq\mathfrak J)$}{
that there exists $\mathfrak G\in\mathcal D$ with $\mathfrak G\subseteq G$ such that for all $s,t\in \mathfrak G$
with $s<t$, $[s,t]\subseteq \mathfrak G$, $\xi(s)=\xi(t)=0$, $\sup_{v\in[s,t]}\xi(v)\le0$,
$\Delta(s)\le0$, and $\Delta(t)\ge0$ it holds that
\begin{equation}\llabel{eq:threshold-deep}
 [s,t]\subseteq\mathcal R_{a,1/2}\dott
\end{equation}}
\argument{the assumption that $f\in C^1(O,\R)$; the assumption that $O$ is open;
the assumption that for all $t\in Q^{-1}(O)$ it holds that $\Delta(t)=\mathfrak e(t)-f(Q(t))$;
the assumption that $\Phi^{-1}\in C^1(V,T)$;
the assumption that $x\in C^1(J,\Omega)$;
the fact that $\mathfrak J$ is open;
the fact that $Q\in C^1(\mathfrak J,\mathcal U)$;
the fact that $\mathfrak e\in C^1(J,\R)$; the chain rule;
the assumption that for all $v\in D$ with $\Delta(v)=0$ it holds that $\Delta'(v)<0$;
the mean value theorem}{
that $\Delta\in C^1(Q^{-1}(O),\R)$ and that for all $v\in D$ with $\Delta(v)=0$
there exists $\varepsilon\in(0,\infty)$ with $(v-\varepsilon,v+\varepsilon)\subseteq Q^{-1}(O)$
such that for all $s,t\in(v-\varepsilon,v+\varepsilon)$ with $s<t$ it holds that
\begin{equation}\llabel{eq:threshold-decrease}
 \Delta(s)>\Delta(t)\dott
\end{equation}}
\argument{\cref{eq:threshold-decrease}; the fact that $\Delta$ is continuous;
the intermediate value theorem; the extreme value theorem}{
that for all $s,t\in D$ with $s<t$, $[s,t]\subseteq D$, $\Delta(s)\le0$, and $\Delta(t)\ge0$
there exist $v\in(s,t)$, $w\in(v,t]$ such that
\begin{equation}\llabel{eq:threshold-first-zero}
 \Delta(v)<0,\qquad w=\min\blockset{b\in[v,t]\colon\Delta(b)=0},
 \qquad\text{and}\qquad \forall\,b\in[v,w)\colon\Delta(b)<0\dott
\end{equation}}
\argument{\cref{eq:threshold-first-zero,eq:threshold-decrease};
the fact that for all $v,w\in\R$, $\varepsilon\in(0,\infty)$ with $v<w$
it holds that $(v,w)\cap(w-\varepsilon,w)\ne\emptyset$}{
that for all $s,t\in D$ with $s<t$, $[s,t]\subseteq D$, and $\Delta(s)\le0$ it holds that
\begin{equation}\llabel{eq:threshold-local}
 \Delta(t)<0\dott
\end{equation}}
In the following let $\mathfrak D = \mathfrak G\cap\mathcal R_{a,1}$,
let $A_-=\blockset{v\in \mathfrak D\colon\Delta(v)\le0}$,
let $A_+=\blockset{v\in \mathfrak D\colon\Delta(v)\ge0}$,
and for every $s\in A_-$, $t\in A_+\cap(s,\infty)$ let
$\mathcal K_{s,t}=\blockset{\blockparen{v,w}\in[s,t]^2\cap(A_-\times A_+)\colon v<w}$ \cfload.
\argument{\cref{eq:threshold-buffer,eq:threshold-decrease};
the fact that $\mathfrak G\subseteq G$; the fact that $\xi|_{B^{-1}(W)}$ is continuous;
the fact that $\Delta$ is continuous;
the fact that for all $s\in A_-$, $t\in A_+\cap(s,\infty)$, $v\in[s,t]$ with $[s,t]\subseteq\mathfrak G$
and $\blockparen{v,v}\in\overline{\mathcal K_{s,t}}$ it holds that $v\in\mathfrak D$ and $\Delta(v)=0$;
the Heine--Borel theorem; the extreme value theorem}{
that for all $s\in A_-$, $t\in A_+$ with $s<t$ and $[s,t]\subseteq \mathfrak G$
it holds that
\begin{equation}\llabel{eq:threshold-pairs}
 \blockparen{s,t}\in\mathcal K_{s,t}=\overline{\mathcal K_{s,t}}\subseteq[s,t]^2
 \qquad\text{and}\qquad
 \min_{\blockparen{v,w}\in\mathcal K_{s,t}}(w-v)>0\dott
\end{equation}}
\argument{\cref{eq:threshold-pairs}; the extreme value theorem;
the fact that $\xi|_{B^{-1}(W)}$ is continuous;
the fact that $\mathfrak D=A_-\cup A_+$;
the fact that $\mathfrak D=\blockset{v\in \mathfrak G\colon\xi(v)\ge0}$; the intermediate value theorem}{
that for all $s\in A_-$, $t\in A_+$ with $s<t$ and $[s,t]\subseteq \mathfrak G$
there exist $v\in[s,t]\cap A_-$, $w\in[s,t]\cap A_+$ such that
\begin{equation}\llabel{eq:threshold-gap}
 w-v=\min_{\blockparen{\alpha,\gamma}\in\mathcal K_{s,t}}(\gamma-\alpha)>0,\qquad (v,w)\cap\mathfrak D=\emptyset,\qquad
 \text{and}\qquad \xi(v)=\xi(w)=\sup_{b\in[v,w]}\xi(b)=0\dott
\end{equation}}
\argument{\cref{eq:threshold-buffer,eq:threshold-deep,eq:threshold-local,eq:threshold-gap};
the fact that $\mathfrak G\subseteq G$}{
that for all $s\in A_-$, $t\in A_+$ with $s<t$ it holds that $[s,t]\nsubseteq\mathfrak G$\dott}
\argument{\cref{lem:recurrence.it:ordered} of \cref{lem:recurrence};
the fact that $\mathfrak G\in\mathcal D$;
the fact that for all $s\in A_-$, $t\in A_+$ with $s<t$ it holds that $[s,t]\nsubseteq\mathfrak G$}{
that $(J\backslash A_-\in\mathcal D)\lor(J\backslash A_+\in\mathcal D)$\dott}
\argument{\cref{eq:exterior-filter,lem:exterior};
the fact that $\mathfrak D\in\mathcal F$;
the fact that $(J\backslash A_-\in\mathcal D)\lor(J\backslash A_+\in\mathcal D)$;
the fact that $\mathfrak D\backslash A_-\subseteq\Delta^{-1}((0,\infty))$;
the fact that $\mathfrak D\backslash A_+\subseteq\Delta^{-1}((-\infty,0))$}{
that $(\Delta^{-1}((-\infty,0))\in\mathcal F)\lor(\Delta^{-1}((0,\infty))\in\mathcal F)$\dott}
\end{aproof}

\begin{athm}{setting}{set:sphere}
Assume \cref{set:exterior}, let $\mathcal O=U\times(0,1)$,
let $K=\blockset{z\in\R^k\colon\abs z=1}$,
let $\Pi\colon K\to\R^{k\times k}$ satisfy for all $z\in K$ that
$\Pi(z)=\mathrm{Id}_k-zz^{\mathsf T}$,
let $a\colon\mathcal U\to(0,\infty)$, $\bar g\colon\mathcal U\to\R^{(m+1)\times(m+1)}$, and
$\psi\colon\mathcal U\to\R^{dk+m+1}$ satisfy for all $y=\blockparen{b,s}\in\mathcal U$ that
\begin{equation}\llabel{eq:sphere-metric}
 a(y)=s,\qquad \bar g(y)=\operatorname{diag}(g(b),1),\qquad\text{and}\qquad
 \psi(y)=\blockparen{\blockparen{N_{ij}(b)}_{1\le i\le d,1\le j\le k},\weightmap(y)},
\end{equation}
let $D=\blockset{\blockparen{\blockparen{b,s},z}\in\mathcal U\times\R^k\colon
\blockparen{b,sz}\in\Phi^{-1}(\Omega)}$, let $\mathfrak S=D\cap(\mathcal U\times K)$,
let $f\colon D\to\R$ satisfy for all $\blockparen{\blockparen{b,s},z}\in D$ that
$f(\blockparen{b,s},z)=F_{\rm phys}(\Phi(b,sz))$,
let $q\colon \mathfrak S\to\R^{m+1}$ and $p\colon \mathfrak S\to\R^k$ satisfy for all $\blockparen{y,z}\in \mathfrak S$ that
\begin{equation}\llabel{eq:sphere-gradients}
 q(y,z)=\nabla_y f(y,z)\qquad\text{and}\qquad p(y,z)=\Pi(z)\nabla_z f(y,z),
\end{equation}
let $\blockparen{\mathfrak b,\mathfrak v}\colon \mathfrak S\to\R^m\times\R^k$ satisfy
for all $\blockparen{\blockparen{b,s},z}\in \mathfrak S$ that
\begin{equation}\llabel{eq:sphere-inverse}
 \blockparen{\mathfrak b(\blockparen{b,s},z),\mathfrak v(\blockparen{b,s},z)}
 =(D\Phi(b,sz))^{-1}X(\Phi(b,sz)),
\end{equation}
let $Y\colon \mathfrak S\to\R^{m+1}$ and $Z\colon \mathfrak S\to\R^k$ satisfy
for all $\blockparen{y,z}\in \mathfrak S$ that
\begin{equation}\llabel{eq:sphere-velocities}
 Y(y,z)=\blockparen{\mathfrak b(y,z),z^{\mathsf T}\mathfrak v(y,z)}
 \qquad\text{and}\qquad a(y)Z(y,z)=\Pi(z)\mathfrak v(y,z),
\end{equation}
and let $e_\parallel\colon \mathfrak S\to\R^{m+1}$ and $e_\perp\colon \mathfrak S\to\R^k$ satisfy
for all $\blockparen{y,z}\in \mathfrak S$ that
\begin{equation}\llabel{eq:sphere-errors}
 Y(y,z)=-(\bar g(y))^{-1}q(y,z)+e_\parallel(y,z)
 \qquad\text{and}\qquad
 a(y)Z(y,z)=-(a(y))^{-1}p(y,z)+e_\perp(y,z)\ifnocf.
\end{equation}
\cfload[.]
\end{athm}

\begin{athm}{lemma}{lem:sphere-field}
Assume \cref{set:sphere} \cfload.
Then there exist $\kappa\in[1,\infty)$, $W\in\mathcal T$ with $W\subseteq\mathcal O$
such that the following statements hold:
\cfadd{definition:definable-function}%
\begin{enumerate}[label=(\roman*),ref=\roman*]
\item\llabel{it:sphere-data}
It holds that $\mathcal O\in\mathcal T$, that $D$ is open and definable,
that $f\in C^1(D,\R)$, that $f$ is bounded and definable,
that $a\in C^2(\mathcal U,(0,\infty))$,
that $\bar g\in C^2(\mathcal U,\R^{(m+1)\times(m+1)})$,
that $\psi\in C^2(\mathcal U,\R^{dk+m+1})$,
that $\psi|_{\mathcal O}$ is bounded,
and that $a$, $\bar g$, $\psi$, $Y$, and $Z$ are definable.
\item\llabel{it:sphere-metric}
It holds for all $y\in\mathcal U$ that $\bar g(y)$ is symmetric and positive definite
and that $\max\blockset{\norm{\bar g(y)},\norm{(\bar g(y))^{-1}}}\le H$.
\item\llabel{it:sphere-tangent}
It holds for all $\blockparen{y,z}\in \mathfrak S$ that
$\Pi(z)Z(y,z)=Z(y,z)$ and $\Pi(z)e_\perp(y,z)=e_\perp(y,z)$.
\item\llabel{it:sphere-error}
It holds for all $y=\blockparen{b,s}\in W$, $z\in K$ with $\blockparen{y,z}\in \mathfrak S$ that
\begin{equation}\llabel{nri:cap:field}
 \begin{aligned}
 \abs{e_\parallel(y,z)}+\abs{e_\perp(y,z)}
 &\le\kappa s\blockparen{\norm{DN(b)[\mathfrak b(y,z)]}+\weightchi(y)\abs{Y(y,z)}}\\
 &\quad+\kappa s\blockparen{\weightchi(y)+\norm{DN(b)}}s^{-1}\abs{p(y,z)}.
 \end{aligned}
\end{equation}
\item\llabel{it:sphere-comparison}
For all $\varepsilon\in(0,\infty)$ there exists $E\in\mathcal T$ with $E\subseteq W$
such that for all $\blockparen{y,z}\in \mathfrak S\cap(E\times K)$ it holds that
\begin{equation}\llabel{eq:sphere-packet}
 \abs{e_\parallel(y,z)}+\abs{e_\perp(y,z)}
 \le\varepsilon(a(y))^{-1}\abs{p(y,z)}+\kappa a(y)\abs{D\psi(y)Y(y,z)}.
\end{equation}
\item\llabel{it:sphere-path}
It holds that $\mathfrak J$ is open, that
$\blockparen{Q,\omega}\in C^1(\mathfrak J,\mathfrak S)$,
that $\mathfrak e|_{\mathfrak J}=f\circ\blockparen{Q,\omega}$, and that
$\blockparen{Q',\omega'}=\blockparen{Y,Z}\circ\blockparen{Q,\omega}$.
\end{enumerate}
\cfout
\end{athm}
\begin{aproof}
Throughout this proof for every $z\in K$ let
$R_z\colon\R^m\times\R^k\to\R^{m+1}\times\R^k$ satisfy for all $u\in\R^m$, $v\in\R^k$ that
$R_z(u,v)=\blockparen{\blockparen{u,z^{\mathsf T}v},\Pi(z)v}$,
let $\alpha\colon\mathcal U\to(0,\infty)$ satisfy for all $y=\blockparen{b,s}\in\mathcal U$
that $\alpha(y)=s(\weightchi(y)+\norm{DN(b)})$,
and let $\Delta\colon \mathfrak S\to\R^{d\times d}$ satisfy for all
$\blockparen{\blockparen{b,s},z}\in \mathfrak S$ that
\begin{equation}\llabel{eq:sphere-defect}
 \Delta(\blockparen{b,s},z)
 =D\Phi(b,sz)^{\mathsf T}\mathsf M(\Phi(b,sz))D\Phi(b,sz)-\operatorname{diag}(g(b),\mathrm{Id}_k)\ifnocf.
\end{equation}
\cfload[.]
\argument{the assumption that $\Omega$ is open and definable;
the assumption that $T$ is open and definable;
the assumption that $F_{\rm phys}\in C^1(\Omega,\R)$;
the assumption that $F_{\rm phys}$ is bounded and definable;
the fact that $\Phi$ is continuously differentiable and definable;
the fact that $X$ is definable;
the fact that for all $\blockparen{\blockparen{b,s},z}\in D$ it holds that
$f(\blockparen{b,s},z)=F_{\rm phys}(\Phi(b,sz))$;
\cref{eq:sphere-metric,eq:sphere-inverse,eq:sphere-velocities}; the chain rule}{
that $D$ is open and definable, that $f\in C^1(D,\R)$, that $f$ is bounded and definable,
and that $Y$ and $Z$ are definable\cfadd{definition:definable-function}\dott}
\argument{\cref{eq:sphere-metric,eq:exterior-chart,lem:weight};
the fact that $\blockparen{y\mapsto(y^{\mathsf T}y)^{(\beta-1)/2}y}\in C^2(\mathcal U,\R^{m+1})$;
the fact that for all $y\in\mathcal U$ it holds that $\weightmap(y)=(y^{\mathsf T}y)^{(\beta-1)/2}y$;
the assumption that $h\in C^4(U,\R^k)$;
the assumption that $N\in C^3(U,\R^{d\times k})$;
the assumption that $\mathsf M\circ P\in C^3(U,\R^{d\times d})$;
the fact that $h$, $N$, and $\mathsf M\circ P$ are definable;
the fact that for all $b\in U$ it holds that $\abs b\le\abs{P(b)}<1$,
$g(b)=DP(b)^{\mathsf T}M_bDP(b)$, and $\operatorname{rank}(DP(b))=m$;
the fact that for all $b\in U$ it holds that $M_b$ is symmetric and positive definite;
the assumption that $H\ge1$}{
that $a\in C^2(\mathcal U,(0,\infty))$,
that $\bar g\in C^2(\mathcal U,\R^{(m+1)\times(m+1)})$,
that $\psi\in C^2(\mathcal U,\R^{dk+m+1})$,
that $a$, $\bar g$, and $\psi$ are definable,
that $\psi|_{\mathcal O}$ is bounded, and that for all $y\in\mathcal U$ it holds that
$\bar g(y)$ is symmetric and positive definite and that
$\max\blockset{\norm{\bar g(y)},\norm{(\bar g(y))^{-1}}}\le H$\dott}
\argument{\cref{eq:sphere-gradients,eq:sphere-velocities,eq:sphere-errors};
the fact that for all $z\in K$ it holds that $\abs z=1$ and $\Pi(z)=\mathrm{Id}_k-zz^{\mathsf T}$;
the Pythagorean theorem}{
that for all $z\in K$, $u\in\R^m$, $v\in\R^k$ it holds that
$\abs{R_z(u,v)}=\abs{\blockparen{u,v}}$
and that for all $\blockparen{y,z}\in \mathfrak S$ it holds that
$\Pi(z)Z(y,z)=Z(y,z)$ and $\Pi(z)e_\perp(y,z)=e_\perp(y,z)$\dott}
\argument{\cref{eq:sphere-gradients}; the chain rule;
the fact that for all $\blockparen{\blockparen{b,s},z}\in D$ it holds that
$f(\blockparen{b,s},z)=F_{\rm phys}(\Phi(b,sz))$}{
that for all $y=\blockparen{b,s}\in\mathcal U$, $z\in K$ with $\blockparen{y,z}\in \mathfrak S$ it holds that
\begin{equation}\llabel{eq:sphere-covector}
 R_z D\Phi(b,sz)^{\mathsf T}\nabla F_{\rm phys}(\Phi(b,sz))
 =\blockparen{q(y,z),s^{-1}p(y,z)}\dott
\end{equation}}
\argument{\cref{eq:sphere-inverse,eq:sphere-velocities,eq:sphere-metric,eq:sphere-defect,eq:sphere-covector,eq:sphere-errors};
the fact that for all $w\in\Omega$ it holds that $\mathsf M(w)X(w)=-\nabla F_{\rm phys}(w)$}{
that for all $\blockparen{y,z}\in \mathfrak S$ it holds that
\begin{equation}\llabel{eq:sphere-pull}
 \blockparen{\bar g(y)e_\parallel(y,z),e_\perp(y,z)}
 =-R_z\Delta(y,z)\blockparen{\mathfrak b(y,z),\mathfrak v(y,z)}\dott
\end{equation}}
\argument{the assumption that $P\circ B\filterto{\mathcal D}0$;
the fact that $(m=0)\implies(\# U=1)$}{
that for all $b\in U$ with $m=0$ it holds that $P(b)=0$\dott}
\argument{the fact that for all $b\in U$ with $m=0$ it holds that $P(b)=0$;
the assumption that $\mathsf M\circ P\in C^3(U,\R^{d\times d})$;
the fact that for all $y=\blockparen{b,s}\in\mathcal U$ it holds that $s\norm{DN(b)}\le\alpha(y)$;
\cref{nri:freezing.it:disk:shape} of \cref{nri:freezing};
\cref{eq:sphere-defect,eq:sphere-velocities,eq:sphere-metric};
the fact that for all $z\in K$, $s\in(0,\infty)$ it holds that
$\abs{sz}=s$ and $\mathrm{Id}_k-s^{-2}(sz)(sz)^{\mathsf T}=\Pi(z)$}{
that there exists $\theta\in[1,\infty)$ such that for all
$y=\blockparen{b,s}\in\mathcal U$, $z\in K$ with $\blockparen{y,z}\in \mathfrak S$, $\abs{P(b)}\le\epsilon/2$,
$\alpha(y)\le1$, and $(m>0)\implies(\theta s\le\abs b)$ it holds that
\begin{equation}\llabel{eq:sphere-shape}
 \begin{aligned}
 \abs{\Delta(y,z)\blockparen{\mathfrak b(y,z),\mathfrak v(y,z)}}
 &\le\theta s\blockparen{\norm{DN(b)[\mathfrak b(y,z)]}+s\norm{DN(b)}\abs{Z(y,z)}}\\
 &\quad+\theta s\weightchi(y)\blockparen{\abs{\mathfrak b(y,z)}+\abs{\mathfrak v(y,z)}}\dott
 \end{aligned}
\end{equation}}
In the following let $\lambda=4H\theta$ and let $\kappa=2\lambda(1+\beta^{-1})$ \cfload.
\argument{\cref{lem:exterior,lem:polar-type,eq:sphere-metric};
the assumption that $\blockparen{B,n}\filterto{\mathcal D}\blockparen{0,0}$;
the fact that $\mathfrak J\in\mathcal F$;
the fact that for all $t\in\mathfrak J$ it holds that $Q(t)=\blockparen{B(t),\abs{n(t)}}$;
the fact that $\mathcal O=U\times(0,1)$}{
that $\mathcal O\in\mathcal T$ and $a=o_{\mathcal T}(1)$\cfadd{def:uniform}\dott}
\argument{\cref{nri:glorder:polargrad}; the fact that $N$ is bounded and definable;
the assumption that $N\in C^3(U,\R^{d\times k})$;
the fact that for all $y=\blockparen{b,s}\in\mathcal U$ it holds that
$\alpha(y)=s(\weightchi(y)+\norm{DN(b)})$, $s\weightchi(y)\le s^\beta$, and
$\norm{DN(b)}\le\sum_{i=1}^d\sum_{j=1}^k\norm{DN_{ij}(b)}$;
the fact that $a=o_{\mathcal T}(1)$;
the fact that $\beta>0$; \cref{eq:sphere-metric,lem:polar-type}}{
that $\alpha=o_{\mathcal T}(1)$\dott}
\argument{\cref{lem:exterior,lem:polar-type};
the fact that $\mathcal O\in\mathcal T$; the fact that $\alpha=o_{\mathcal T}(1)$;
the assumption that $P\circ B\filterto{\mathcal D}0$;
the assumption that $\abs{n}$ has clearance over $B$ on $\mathcal D$\cfadd{def:base};
the fact that $\rho=\abs{n}$;
the fact that for all $l\in\N$ it holds that $\blockset{0}$ is a wall in $\R^l$\cfadd{def:wall};
the fact that $\lambda\ge1$; the fact that $\theta\ge1$}{
that there exists $W\in\mathcal T$ with $W\subseteq\mathcal O$ such that
for all $y=\blockparen{b,s}\in W$ it holds that
\begin{equation}\llabel{eq:sphere-small}
 \abs{P(b)}\le\epsilon/2,\qquad 2\lambda\alpha(y)\le1,
 \qquad\text{and}\qquad(m>0)\implies(\theta s\le\abs b)\dott
\end{equation}}
\argument{\cref{eq:sphere-pull,eq:sphere-shape,eq:sphere-small,eq:sphere-velocities};
the fact that for all $z\in K$, $u\in\R^m$, $v\in\R^k$ it holds that
$\abs{R_z(u,v)}=\abs{\blockparen{u,v}}$ and
$\abs v\le\abs{z^{\mathsf T}v}+\abs{\Pi(z)v}$;
the fact that for all $y\in\mathcal U$ it holds that $\norm{(\bar g(y))^{-1}}\le H$;
the fact that for all $y=\blockparen{b,s}\in\mathcal U$ it holds that
$\alpha(y)=s(\weightchi(y)+\norm{DN(b)})$;
the fact that $\lambda=4H\theta$; the triangle inequality}{
that for all $y=\blockparen{b,s}\in W$, $z\in K$ with $\blockparen{y,z}\in \mathfrak S$ it holds that
\begin{equation}\llabel{eq:sphere-first}
 \begin{aligned}
 \abs{e_\parallel(y,z)}+\abs{e_\perp(y,z)}
 &\le 2H\abs{\Delta(y,z)\blockparen{\mathfrak b(y,z),\mathfrak v(y,z)}}\\
 &\le\lambda s\blockparen{\norm{DN(b)[\mathfrak b(y,z)]}+\weightchi(y)\abs{Y(y,z)}}\\
 &\quad+\lambda\alpha(y)s\abs{Z(y,z)}\dott
 \end{aligned}
\end{equation}}
\argument{\cref{eq:sphere-first,eq:sphere-small,eq:sphere-errors,eq:sphere-metric};
the fact that for all $\blockparen{y,z}\in \mathfrak S$ it holds that
$a(y)\abs{Z(y,z)}\le(a(y))^{-1}\abs{p(y,z)}+\abs{e_\perp(y,z)}$;
the triangle inequality}{
that for all $y=\blockparen{b,s}\in W$, $z\in K$, $\tau\in[2\lambda,\infty)$
with $\blockparen{y,z}\in \mathfrak S$ it holds that
\begin{equation}\llabel{eq:sphere-absorbed}
 \begin{aligned}
 \abs{e_\parallel(y,z)}+\abs{e_\perp(y,z)}
 &\le\tau s\blockparen{\norm{DN(b)[\mathfrak b(y,z)]}+\weightchi(y)\abs{Y(y,z)}}\\
 &\quad+\tau\alpha(y)s^{-1}\abs{p(y,z)}\dott
 \end{aligned}
\end{equation}}
\argument{\cref{eq:sphere-metric,eq:sphere-velocities};
\cref{lem:weight.it:weight-speed} of \cref{lem:weight};
the fact that for all $A\in\R^{d\times k}$ it holds that
$\norm A\le(\sum_{i=1}^d\sum_{j=1}^k(A_{ij})^2)^{1/2}$}{
that for all $y=\blockparen{b,s}\in\mathcal U$, $z\in K$ with $\blockparen{y,z}\in \mathfrak S$ it holds that
\begin{equation}\llabel{eq:sphere-speed}
 \norm{DN(b)[\mathfrak b(y,z)]}+\weightchi(y)\abs{Y(y,z)}
 \le(1+\beta^{-1})\abs{D\psi(y)Y(y,z)}\dott
\end{equation}}
\argument{\cref{eq:sphere-absorbed,eq:sphere-speed,eq:sphere-metric,lem:polar-type};
the fact that $\kappa=2\lambda(1+\beta^{-1})\ge2\lambda$;
the fact that $\alpha=o_{\mathcal T}(1)$;
the fact that $W\in\mathcal T$}{
that for all $\varepsilon\in(0,\infty)$ there exists $E\in\mathcal T$
with $E\subseteq W$ and $\forall\,y\in E\colon 2\lambda\alpha(y)\le\varepsilon$
such that for all $\blockparen{y,z}\in \mathfrak S\cap(E\times K)$ it holds that
$\abs{e_\parallel(y,z)}+\abs{e_\perp(y,z)}
\le\varepsilon(a(y))^{-1}\abs{p(y,z)}+\kappa a(y)\abs{D\psi(y)Y(y,z)}$\dott}
\argument{\cref{eq:block-flow,eq:sphere-inverse};
the assumption that $\mathcal J=x^{-1}(V)$;
the assumption that $V$ is open;
the assumption that $\Phi^{-1}\in C^1(V,T)$;
the assumption that $\blockparen{B,n}=\Phi^{-1}\circ x|_{\mathcal J}$;
the fact that $\mathfrak J=\blockset{t\in\mathcal J\colon\abs{n(t)}>0}$;
the fact that for all $t\in\mathfrak J$ it holds that
$Q(t)=\blockparen{B(t),\rho(t)}$, $\rho(t)=\abs{n(t)}$, and $n(t)=\rho(t)\omega(t)$;
the chain rule}{
that $\mathfrak J$ is open, that $\blockparen{Q,\omega}\in C^1(\mathfrak J,\mathfrak S)$,
and that for all $t\in\mathfrak J$ it holds that
\begin{equation}\llabel{eq:sphere-chain}
 \blockparen{B'(t),n'(t)}
 =\blockparen{\mathfrak b(Q(t),\omega(t)),\mathfrak v(Q(t),\omega(t))}
 \qquad\text{and}\qquad \rho'(t)=\omega(t)^{\mathsf T}n'(t)\dott
\end{equation}}
\argument{\cref{eq:sphere-chain,eq:sphere-velocities,eq:sphere-metric};
the fact that for all $t\in\mathfrak J$ it holds that
$\omega(t)=(\rho(t))^{-1}n(t)$ and $x(t)=\Phi(B(t),\rho(t)\omega(t))$;
the fact that for all $\blockparen{\blockparen{b,s},z}\in D$ it holds that
$f(\blockparen{b,s},z)=F_{\rm phys}(\Phi(b,sz))$;
the fact that $\mathfrak e=F_{\rm phys}\circ x$; the quotient rule}{
that $\mathfrak e|_{\mathfrak J}=f\circ\blockparen{Q,\omega}$
and $\blockparen{Q',\omega'}=\blockparen{Y,Z}\circ\blockparen{Q,\omega}$\dott}
\end{aproof}

\begin{athm}{theorem}{nri:polar}
Assume \cref{set:sphere} \cfload.
Then there exist an open $E\in\mathcal T$, $\mathfrak n,\mathfrak q\in\N$, $R\in[1,\infty)$,
$\alpha\in\R$, a bounded definable $j\in C^2(E,\R^{\mathfrak n})$,
a bounded definable $\ell\in C^2(E,\R^{\mathfrak q})$,
a bounded $w\in C(E\times\R,\R)$, and a bounded $W\colon Q^{-1}(E)\to\R$
with $E\subseteq\mathcal O$ such that the following statements hold:
\cfadd{definition:definable-function}\cfadd{def:late}\cfadd{def:partition}\cfadd{def:s3-pieces}%
\begin{enumerate}[label=(\roman*),ref=\roman*]
\item\llabel{it:polar-amplify}
For all $\tau\in(0,\infty)$ there exists $O\in\mathcal T$ with $O\subseteq E$
such that for all $y\in O$, $c\in\R^{m+1}$ it holds that
$\abs{D\psi(y)c}\le\tau\abs{Dj(y)c}$.
\item\llabel{it:polar-order}
It holds for all $y\in E$, $u,v\in\R$ with $u\le v$ that $w(y,u)\le w(y,v)$.
\item\llabel{it:polar-work}
It holds that $W=\blockparen{w(Q(t),\mathfrak e(t))}_{t\in Q^{-1}(E)}$
and $W\filterto{\mathcal F}\alpha$.
\item\llabel{it:polar-cost}
It holds for all $s,t\in Q^{-1}(E)$ with $s\le t$ and $[s,t]\subseteq Q^{-1}(E)$ that
\begin{equation}\llabel{eq:polar-cost}
 W(t)-W(s)\le-16^{-1}\int_s^t\abs{\omega'(b)}\dd b+R\int_s^t\abs{(\ell\circ Q)'(b)}\dd b.
\end{equation}
\item\llabel{it:polar-itinerary}
For all $\mathcal A\in\operatorname{Part}(\R^d)$ with $\#\mathcal A\in\N$ and with the property
that for all $A\in\mathcal A$ it holds that $A$ is definable we have that
there exists $\mathfrak m\in\N$ such that for all $\varepsilon\in(0,\infty)$
there exists $\mathcal B\in\mathcal F$ with $\mathcal B\subseteq Q^{-1}(E)$ such that
for all $s,t\in\mathcal B$ with $s\le t$ and $[s,t]\subseteq\mathcal B$ it holds that
\begin{equation}\llabel{eq:polar-itinerary}
 [s,t]\in\mathfrak P(x,\mathcal A,\mathfrak m)\qquad\text{and}\qquad
 \int_s^t\abs{\omega'(b)}\dd b<\varepsilon.
\end{equation}
\item\llabel{it:polar-access}
It holds that $\mathcal W\ne\emptyset$ and $m\ge1$.
\end{enumerate}
\cfout
\end{athm}
\begin{aproof}
Throughout this proof let $\mathfrak R=\blockset{O\in\mathcal T\colon O\subseteq\mathcal O}$,
for every open $O\in\mathfrak R$ let $\mathcal H_O=\blockset{\phi\in C^1(O,\R)\colon \phi\text{ is definable}}$,
and let $\mathcal X=\blockset{I\subseteq\mathfrak J\colon I\text{ is a block}}$%
\cfadd{definition:definable-function}\cfadd{def:blocks} \cfload.
\argument{\cref{lem:polar-type,lem:sphere-field,eq:sphere-metric};
the fact that $\mathfrak R=\blockset{O\in\mathcal T\colon O\subseteq\mathcal O}$;
the fact that $\mathcal O$ is open}{
that $\mathfrak R$ is a complete open family on $\mathcal O$\cfadd{def:base-family}
and that for all open $O\in\mathfrak R$ and all bounded definable $\phi\in C^1(O,\R)$
it holds that $aD\phi=o_{\mathfrak R}(1)$\cfadd{def:uniform}\dott}
\argument{\cref{lem:sphere-field.it:sphere-path} of \cref{lem:sphere-field};
the chain rule}{
that for all $O\in\mathfrak R$, $s,t\in Q^{-1}(O)$ with $s<t$ and $[s,t]\subseteq Q^{-1}(O)$
it holds that $\blockparen{Q|_{[s,t]},\omega|_{[s,t]}}$ is a profile trajectory
over $O$ for $\blockparen{Y,Z}$\cfadd{def:profile-arc}
and that for all open $O\in\mathfrak R$ and all $\phi\in\mathcal H_O$, $b\in Q^{-1}(O)$ it holds that
\begin{equation}\llabel{eq:polar-derivative}
 (\mathfrak e-\phi\circ Q)'(b)
 =Df(Q(b),\omega(b))\blockparen{Q'(b),\omega'(b)}-D\phi(Q(b))Q'(b)\dott
\end{equation}}
\argument{\cref{lem:sphere-field,eq:sphere-errors,eq:sphere-gradients,lem:level-choice,nri:tilted:order,eq:work-stack,eq:work-barrier,nri:tilted:work,eq:polar-derivative};
the fact that $\mathfrak R$ is a complete open family on $\mathcal O$;
the fact that for all open $O\in\mathfrak R$ and all bounded definable $\phi\in C^1(O,\R)$ it holds that
$aD\phi=o_{\mathfrak R}(1)$;
the fact that $K$ is nonempty, compact, and definable;
the fact that for all $z\in K$ it holds that $\Pi(z)=\mathrm{Id}_k-zz^{\mathsf T}$;
the fact that for all $O\in\mathfrak R$, $s,t\in Q^{-1}(O)$ with $s<t$ and $[s,t]\subseteq Q^{-1}(O)$
it holds that $\blockparen{Q|_{[s,t]},\omega|_{[s,t]}}$ is a profile trajectory over $O$
for $\blockparen{Y,Z}$;
the dominated convergence theorem;
the fact that for all $s\in\R$ and all continuous $\phi\colon[s,s]\to\R$
it holds that $\int_s^s\phi(b)\dd b=0$}{
that there exist an open $E\in\mathfrak R$, $\mathfrak n,\mathfrak q\in\N$, $R\in[1,\infty)$,
$l\in\N\cup\blockset{0}$, a bounded definable $j\in C^2(E,\R^{\mathfrak n})$,
a bounded definable $\ell\in C^2(E,\R^{\mathfrak q})$, a bounded $w\in C(E\times\R,\R)$,
a bounded $W\colon Q^{-1}(E)\to\R$,
and $\blockparen{\theta_i}_{i=1}^l\in(C^2(E\times(0,1),\R))^l$,
$\blockparen{\pi_i}_{i=1}^l\in(C(E\times\R,[0,1]))^l$,
$\blockparen{\mu_i}_{i=1}^l\in(C(E\times[0,1],\R))^l$,
$\blockparen{\lambda_i}_{i=1}^l\in(C([0,1],\R))^l$
such that
\begin{equation}\llabel{eq:polar-amplification}
 \forall\,\tau\in(0,\infty)\ \exists\,O\in\mathfrak R\colon
 (O\subseteq E)\land(\forall\,y\in O\ \forall\,c\in\R^{m+1}\colon\abs{D\psi(y)c}\le\tau\abs{Dj(y)c}),
\end{equation}
\begin{equation}\llabel{eq:polar-completed-work}
 \forall\,y\in E\ \forall\,u\in\R\colon w(y,u)=\sum_{i=1}^l\mu_i(y,\pi_i(y,u)),\qquad
 \forall\,t\in Q^{-1}(E)\colon W(t)=w(Q(t),\mathfrak e(t)),
\end{equation}
\begin{equation}\llabel{eq:polar-labels}
 \forall\,i\in\N\cap(0,l+1)\ \forall\,y\in E\ \forall\,u\in(0,1)\colon
 (\pi_i(y,\theta_i(y,u))=u)\land(\theta_i(\cdot,u)\in\mathcal H_E),
\end{equation}
\begin{equation}\llabel{eq:polar-projection-order}
 \forall\,i\in\N\cap(0,l+1)\ \forall\,y\in E\ \forall\,u,v\in\R\colon
 (u\le v)\implies(\pi_i(y,u)\le \pi_i(y,v)),
\end{equation}
\begin{equation}\llabel{eq:polar-level-order}
 \forall\,i\in\N\cap(0,l+1)\ \forall\,y\in E\ \forall\,u,v\in[0,1]\colon
 (u\le v)\implies\blockparen{(\mu_i(y,u)\le\mu_i(y,v))\land(\lambda_i(u)\le\lambda_i(v))},
\end{equation}
\begin{equation}\llabel{eq:polar-uniform}
 \forall\,i\in\N\cap(0,l+1)\colon
 \blockparen{\sup_{u\in[0,1]}\abs{\mu_i(y,u)-\lambda_i(u)}}_{y\in E}=o_{\mathfrak R}(1),
\end{equation}
\begin{equation}\llabel{eq:polar-barrier}
 \begin{gathered}
 \forall\,O\in\blockset{A\in\mathfrak R\colon A\subseteq E}\ \forall\,c\in(0,\infty)\
 \forall\,\sigma_-,\sigma_+\in\mathcal H_E\colon\\
 \blockparen{\forall\,y\in O\colon w(y,\sigma_+(y))-w(y,\sigma_-(y))\ge c}\implies{}\\
 \blockparen[\Bigg]{\begin{gathered}
 \exists\,A\in\mathfrak R\ \exists\,\phi\in\mathcal H_E\colon(A\subseteq O)\land
 (\forall\,y\in A\colon \sigma_-(y)<\phi(y)<\sigma_+(y))\\
 {}\land(\forall\,t\in Q^{-1}(A)\colon(\mathfrak e(t)=\phi(Q(t)))\implies
 ((\mathfrak e-\phi\circ Q)'(t)<0))
 \end{gathered}},
 \end{gathered}
\end{equation}
\begin{equation}\llabel{eq:polar-interval}
 \begin{gathered}
 \text{and}\qquad \forall\,s\in Q^{-1}(E)\ \forall\,t\in Q^{-1}(E)\cap[s,\infty)\colon
 ([s,t]\subseteq Q^{-1}(E))\implies{}\\
 \blockparen[\bigg]{W(t)-W(s)\le-16^{-1}\int_s^t\abs{\omega'(b)}\dd b
 +R\int_s^t\abs{(\ell\circ Q)'(b)}\dd b}\dott
 \end{gathered}
\end{equation}}
In the following let $\mathcal L=Q^{-1}(E)$, let $\mathfrak I=\N\cap(0,l+1)$,
let $\zeta\colon\mathcal L\to[0,1]^{l+1}$ satisfy for all $t\in\mathcal L$ that
$\zeta(t)=\blockparen{\blockparen{\pi_i(Q(t),\mathfrak e(t))}_{i=1}^l,0}$,
and let $\Gamma=\bigcap_{\mathcal B\in\mathcal F}\overline{\zeta(\mathcal B\cap\mathcal L)}$ \cfload.
\argument{\cref{lem:exterior,lem:compact-filter};
the fact that $E\in\mathcal T$;
the fact that $\zeta(\mathcal L)\subseteq[0,1]^{l+1}$}{
that $\mathcal L\in\mathcal F$, that $\emptyset\ne\Gamma\subseteq[0,1]^{l+1}$,
and that for all open $O\subseteq\R^{l+1}$ with $O\cap\Gamma\ne\emptyset$ it holds that
$\zeta^{-1}(O)$ is recurrent on $\mathcal F$\cfadd{def:late}\dott}
\argument{\cref{eq:polar-completed-work,eq:polar-labels,eq:polar-projection-order,eq:polar-level-order,eq:polar-uniform};
the fact that for all $i\in\mathfrak I$, $y\in E$, $s,t\in(0,1)$ with $s<t$
and $\theta_i(y,s)\ge\theta_i(y,t)$ it holds that $s=\pi_i(y,\theta_i(y,s))\ge\pi_i(y,\theta_i(y,t))=t$}{
that for all $y\in E$, $u,v\in\R$ with $u\le v$ it holds that $w(y,u)\le w(y,v)$
and that for all $i\in\mathfrak I$, $s,t\in(0,1)$ with $s<t$ and $\lambda_i(s)<\lambda_i(t)$
there exists $O\in\mathfrak R$ with $O\subseteq E$ such that for all $y\in O$ it holds that
\begin{equation}\llabel{eq:polar-band-gap}
 w(y,\theta_i(y,t))-w(y,\theta_i(y,s))\ge\mu_i(y,t)-\mu_i(y,s)
 \ge(\lambda_i(t)-\lambda_i(s))/2>0\dott
\end{equation}}
\argument{\cref{eq:polar-labels,eq:polar-projection-order,eq:polar-band-gap,eq:polar-barrier,nri:glorder:transfer};
the fact that $E$ is open;
the fact that for all $A\in\mathfrak R$ it holds that $Q^{-1}(A)\in\mathcal F$;
the fact that $\mathcal F$ is a time filter on $J$\cfadd{def:filter};
the fact that for all $i\in\mathfrak I$, $b\in\mathcal L$ it holds that
$\zeta_i(b)=\pi_i(Q(b),\mathfrak e(b))$}{
that for all $i\in\mathfrak I$, $s,t\in(0,1)$ with $s<t$ and $\lambda_i(s)<\lambda_i(t)$
it holds that
\begin{equation}\llabel{eq:polar-cut}
 \blockparen[\big]{\blockset{b\in\mathcal L\colon\zeta_i(b)\le t}\in\mathcal F}
 \lor\blockparen[\big]{\blockset{b\in\mathcal L\colon\zeta_i(b)\ge s}\in\mathcal F}\dott
\end{equation}}
\argument{\cref{eq:polar-cut};
the fact that for all open $O\subseteq\R^{l+1}$ with $O\cap\Gamma\ne\emptyset$
it holds that $\zeta^{-1}(O)$ is recurrent on $\mathcal F$;
the fact that $\Gamma\subseteq[0,1]^{l+1}$}{
that for all $u,v\in\Gamma$, $i\in\mathfrak I$, $s,t\in(0,1)$ with $u_i<s<t<v_i$
it holds that $\lambda_i(s)\ge\lambda_i(t)$\dott}
\argument{\cref{eq:polar-level-order};
the fact that for all $u,v\in\Gamma$, $i\in\mathfrak I$, $s,t\in(0,1)$ with $u_i<s<t<v_i$
it holds that $\lambda_i(s)\ge\lambda_i(t)$;
the fact that for all $i\in\mathfrak I$ it holds that $\lambda_i\in C([0,1],\R)$}{
that for all $u,v\in\Gamma$, $i\in\mathfrak I$ it holds that $\lambda_i(u_i)=\lambda_i(v_i)$\dott}
In the following let $\mathfrak z\in\Gamma$, let $\alpha=\sum_{i=1}^l\lambda_i((\mathfrak z)_i)$,
and let $\Lambda\colon[0,1]^{l+1}\to\R$ satisfy for all $u\in[0,1]^{l+1}$ that
$\Lambda(u)=\sum_{i=1}^l\lambda_i(u_i)$ \cfload.
\argument{the fact that $\Lambda\in C([0,1]^{l+1},\R)$;
the fact that $\Lambda(\Gamma)=\blockset{\alpha}$;
the fact that $\Gamma=\bigcap_{\mathcal B\in\mathcal F}\overline{\zeta(\mathcal B\cap\mathcal L)}$;
the fact that $\mathcal F$ is a time filter on $J$;
the fact that $[0,1]^{l+1}$ is compact;
the finite intersection property of compact spaces}{
that $\Lambda\circ\zeta\filterto{\mathcal F}\alpha$\dott}
\argument{\cref{eq:polar-completed-work,eq:polar-uniform};
the fact that for all $A\in\mathfrak R$ it holds that $Q^{-1}(A)\in\mathcal F$;
the fact that for all $t\in\mathcal L$ it holds that
$\Lambda(\zeta(t))=\sum_{i=1}^l\lambda_i(\pi_i(Q(t),\mathfrak e(t)))$;
the fact that $\Lambda\circ\zeta\filterto{\mathcal F}\alpha$; the triangle inequality}{
that $W\filterto{\mathcal F}\alpha$\dott}

In the following let $\blockparen{\mathfrak x,\mathfrak y}\colon J\to\R^m\times\R^k$ satisfy $\blockparen{\mathfrak x,\mathfrak y}=x$,
let $\iota\colon\R^k\to\R^d$ satisfy for all $u\in\R^k$ that $\iota u=\blockparen{0,u}$,
and let $\mathsf V\colon U\to\R^{k\times k}$ satisfy for all $y\in U$ that
$\mathsf V(y)=\blockparen{-Dh(y),\mathrm{Id}_k}N(y)$ \cfload.
\argument{\cref{eq:normal-frame,eq:exterior-chart};
the fact that for all $y\in U$ it holds that
$N(y)-\iota \mathsf V(y)=DP(y)\blockparen{\mathrm{Id}_m,0}N(y)$;
the fact that for all $t\in\mathfrak J$ it holds that
$x(t)=P(B(t))+\rho(t)N(B(t))\omega(t)$}{
that for all $y\in U$ it holds that
$(N(y)^{\mathsf T}M_y\iota)\mathsf V(y)=\mathrm{Id}_k$
and that for all $t\in\mathfrak J$ it holds that
\begin{equation}\llabel{eq:polar-horizontal}
 \abs{\mathfrak x(t)-B(t)}\le H\rho(t)\qquad
 \text{and}\qquad \mathfrak y(t)-h(B(t))=Dh(B(t))(\mathfrak x(t)-B(t))+\rho(t)\mathsf V(B(t))\omega(t)\dott
\end{equation}}
\argument{\cref{lem:polar-type,lem:family,eq:exterior-chart};
the fact that $\blockparen{\blockparen{\mathsf V(y),Dh(y)}}_{\blockparen{y,s}\in\mathcal U}$ is bounded and definable;
the fact that $kd\in\N$;
the equivalence of norms on finite-dimensional real vector spaces;
the fact that $H+1>1$}{
that there exist $\Xi\in\R^{k\times k}$, $S\in\R^{k\times m}$ such that for all
$\tau\in(0,\infty)$ there exists $\mathcal B\in\mathcal F$ with $\mathcal B\subseteq\mathfrak J$
such that for all $t\in\mathcal B$, $y\in\R^m$ with $\abs{y-B(t)}\le H\rho(t)$ it holds that
\begin{equation}\llabel{eq:polar-flat}
 y\in U\qquad\text{and}\qquad\norm{\mathsf V(y)-\Xi}+\norm{Dh(y)-S}<\tau\dott
\end{equation}}
\argument{\cref{eq:polar-flat,eq:exterior-chart};
the fact that for all $y\in U$ it holds that $(N(y)^{\mathsf T}M_y\iota)\mathsf V(y)=\mathrm{Id}_k$;
the assumption that $P\circ B\filterto{\mathcal D}0$;
the assumption that $\mathsf M$ is continuous at $0$;
the fact that $\mathcal D\subseteq\mathcal F$;
the fact that $\norm{\iota}=1$}{
that for all $u\in\R^k$ it holds that $\abs u\le H\norm{\mathsf M(0)}\abs{\Xi u}$\dott}
In the following let $\mathfrak U=\blockset{t\in\mathcal L\colon \mathfrak x(t)\in U}$
and let $\mathfrak u\colon\mathfrak U\to\R^k$ satisfy for all $t\in\mathfrak U$ that
$\rho(t)\mathfrak u(t)=\mathfrak y(t)-h(\mathfrak x(t))$ \cfload.
\argument{\cref{eq:polar-horizontal,eq:polar-flat};
the fact that $\mathcal L\in\mathcal F$;
the fact that for all $t\in\mathcal L$ it holds that $\abs{\omega(t)}=1$;
the fact that for all $t\in\mathfrak U$ it holds that $\rho(t)\mathfrak u(t)=\mathfrak y(t)-h(\mathfrak x(t))$;
the mean value theorem; the triangle inequality}{
that $\mathfrak U\in\mathcal F$ and that for all $\tau\in(0,\infty)$
there exists $\mathcal B\in\mathcal F$ with $\mathcal B\subseteq\mathfrak U$
such that for all $t\in\mathcal B$ it holds that
\begin{equation}\llabel{eq:polar-remainder}
 \abs{h(\mathfrak x(t))-h(B(t))-Dh(B(t))(\mathfrak x(t)-B(t))}\le2\tau H\rho(t)\qquad
 \text{and}\qquad\abs{\mathfrak u(t)-\Xi\omega(t)}\le(2H+1)\tau\dott
\end{equation}}
\argument{\cref{eq:polar-horizontal,lem:polar-type};
the fact that $\mathfrak U\in\mathcal F$;
the fact that $H+1\ge2$;
the fact that for all $t\in\mathfrak U$ it holds that $0<\rho(t)<1$;
the triangle inequality}{
that there exists $\varphi\colon J\to\mathcal O$ with
$\forall\,t\in\mathfrak U\colon\varphi(t)=\blockparen{\mathfrak x(t),\rho(t)}$ such that for all
definable $A\subseteq\R^{m+1}$ there exist $\mathcal B\in\mathcal F$, $\kappa\in\blockset{0,1}$
with $\mathcal B\subseteq\mathfrak U$ and $(\dim A<m+1)\implies(\kappa=0)$ such that
for all $t\in\mathcal B$, $y\in\R^{m+1}$ with $\abs{y-\varphi(t)}\le\rho(t)/2$ it holds that
$\mathbf 1_A(y)=\kappa$\cfadd{def:dimension}\dott}
\argument{the fact that for all definable $A\subseteq\R^{m+1}$ there exist
$\mathcal B\in\mathcal F$, $\kappa\in\blockset{0,1}$ with $\mathcal B\subseteq\mathfrak U$
and $(\dim A<m+1)\implies(\kappa=0)$ such that for all $t\in\mathcal B$, $y\in\R^{m+1}$
with $\abs{y-\varphi(t)}\le\rho(t)/2$ it holds that $\mathbf 1_A(y)=\kappa$;
the fact that $\mathcal F$ is a time filter on $J$}{
that $\varphi$ has complete open type on $\mathcal F$\cfadd{def:base}
and that for every wall $A\subseteq\R^{m+1}$ there exists $\mathcal B\in\mathcal F$
with $\mathcal B\subseteq\mathfrak U$ such that for all $t\in\mathcal B$ it holds that
$\dist(\varphi(t),A)\ge\rho(t)/2$\cfadd{def:wall}\dott}
In the following let $\mathcal A\in\operatorname{Part}(\R^d)$ satisfy $\#\mathcal A\in\N$,
assume for all $A\in\mathcal A$ that $A$ is definable, let $u=\ell\circ(Q|_{\mathcal L})$,
and let $\Delta=\bigcap_{\mathcal B\in\mathcal F}\overline{\omega(\mathcal B\cap\mathfrak U)}$%
\cfadd{def:partition} \cfload.
\argument{\cref{lem:sphere-field,eq:block-flow};
the fact that $\mathcal L=Q^{-1}(E)$; the fact that $E$ is open and definable;
the fact that $\ell\in C^2(E,\R^{\mathfrak q})$; the fact that $\ell$ is definable;
the fact that $\Phi^{-1}$ and $X$ are definable;
the fact that for all $t\in\mathfrak J$ it holds that
$Q(t)=\blockparen{B(t),\abs{n(t)}}$ and $\Phi^{-1}(x(t))=\blockparen{B(t),n(t)}$;
the chain rule}{
that $u\in C^1(\mathcal L,\R^{\mathfrak q})$ and that
there exists a definable $\vartheta\colon\R^d\to\blockset{-1,0,1}^{\mathfrak q}$
such that for all $t\in\mathcal L$, $i\in\N\cap[1,\mathfrak q]$ it holds that
\begin{equation}\llabel{eq:polar-sign}
 \vartheta_i(x(t))=\operatorname{sgn}(u_i'(t))\dott
\end{equation}}
In the following let
$\mathfrak C=\blockset{A\cap\vartheta^{-1}(\blockset{\mathfrak d})\colon A\in\mathcal A,\mathfrak d\in\vartheta(A)}$ \cfload.
\argument{\cref{lem:compact-filter};
the fact that $\mathfrak U\in\mathcal F$;
the fact that $\omega(\mathfrak U)\subseteq K$;
the fact that $K$ is compact;
the fact that $\mathcal F$ is a time filter on $J$}{
that $\emptyset\ne\Delta\subseteq K$, that $\Delta$ is compact, and that for all
$\varpi\in\Delta$, $\tau\in(0,\infty)$ it holds that $\blockset{t\in\mathfrak U\colon\abs{\omega(t)-\varpi}<\tau}$
is recurrent on $\mathcal F$\dott}
In the following let $\varpi\in\Delta$, for every $\tau\in(0,\infty)$ let
$\mathcal Z_\tau=\blockset{t\in\mathfrak U\colon\abs{\omega(t)-\varpi}<\tau}$,
let $\mathcal G=\blockset{G\in\Power{J}\colon
\exists\,\mathcal B\in\mathcal F\ \exists\,\tau\in(0,\infty)\colon\mathcal B\cap\mathcal Z_\tau\subseteq G}$,
let $\gamma\colon\mathcal O\to\R^d$ satisfy for all $\blockparen{y,s}\in\mathcal O$ that
$\gamma(y,s)=\blockparen{y,h(y)+s \Xi\varpi}$,
and let $\xi\colon J\to[0,\infty)$ satisfy for all $t\in J$ that
$\xi(t)=\abs{x(t)-\gamma(\varphi(t))}$ \cfload.
\argument{the fact that for all $\tau\in(0,\infty)$ it holds that $\mathcal Z_\tau$ is recurrent on $\mathcal F$;
the fact that for all $\tau',\tau\in(0,\infty)$ with $\tau'\le\tau$ it holds that $\mathcal Z_{\tau'}\subseteq\mathcal Z_\tau$;
the fact that $\mathcal F$ is a time filter on $J$}{
that $\mathcal G$ is a time filter on $J$, that $\mathcal F\subseteq\mathcal G$,
and that $\omega|_{\mathfrak U}\filterto{\mathcal G}\varpi$\dott}
\argument{the fact that $\abs{\varpi}=1$;
the fact that $\abs{\varpi}\le H\norm{\mathsf M(0)}\abs{\Xi\varpi}$;
the fact that $P(U)\subseteq\mathbb B$;
the fact that for all $\blockparen{y,s},\blockparen{y',s'}\in\mathcal O$ it holds that
$\abs{s-s'}\abs{\Xi\varpi}\le\abs{\gamma(y,s)-\gamma(y',s')}+\abs{h(y)-h(y')}$;
the fact that for all $\blockparen{y,s}\in\mathcal O$ it holds that
$\gamma(y,s)=\blockparen{y,h(y)+s \Xi\varpi}$;
the assumption that $h$ is definable and Lipschitz continuous;
the triangle inequality}{
that $\gamma$ is bounded, injective, and definable and that
$\gamma^{-1}\colon\gamma(\mathcal O)\to\mathcal O$ is Lipschitz continuous\dott}
\argument{\cref{eq:polar-remainder};
the fact that for all $t\in\mathfrak U$ it holds that
$\xi(t)=\rho(t)\abs{\mathfrak u(t)-\Xi\varpi}$;
the fact that $\mathcal F\subseteq\mathcal G$;
the fact that $\omega|_{\mathfrak U}\filterto{\mathcal G}\varpi$;
the triangle inequality}{
that $\blockparen{(\rho(t))^{-1}\xi(t)}_{t\in\mathfrak U}\filterto{\mathcal G}0$\dott}
\argument{the fact that $\blockparen{(\rho(t))^{-1}\xi(t)}_{t\in\mathfrak U}\filterto{\mathcal G}0$;
the fact that $\rho\filterto{\mathcal D}0$;
the fact that $\mathcal D\subseteq\mathcal F\subseteq\mathcal G$;
the fact that $\mathcal G$ is a time filter on $J$;
the fact that $\varphi$ has complete open type on $\mathcal F$;
the fact that for every wall $A\subseteq\R^{m+1}$ there exists $\mathcal B\in\mathcal F$
with $\mathcal B\subseteq\mathfrak U$ such that for all $t\in\mathcal B$ it holds that
$\dist(\varphi(t),A)\ge\rho(t)/2$}{
that $\varphi$ has complete open type on $\mathcal G$, that $\xi\filterto{\mathcal G}0$,
and that $\xi$ has clearance over $\varphi$ on $\mathcal G$\dott}
\argument{the assumption that $x$ has the block bound $\mathcal I_{k-1}$ in $\mathcal S$\cfadd{def:rank-bound};
the fact that $d-(k-1)=m+1$;
the fact that $\mathcal O$ is definable;
the fact that $\gamma$ is bounded, injective, and definable;
the fact that $\gamma^{-1}\colon\gamma(\mathcal O)\to\mathcal O$ is Lipschitz continuous;
the fact that $\mathcal G$ is a time filter on $J$;
the fact that $\varphi$ has complete open type on $\mathcal G$;
the fact that $\xi\filterto{\mathcal G}0$;
the fact that $\xi$ has clearance over $\varphi$ on $\mathcal G$;
the fact that for all $t\in J$ it holds that $\xi(t)=\abs{x(t)-\gamma(\varphi(t))}$;
the fact that $\vartheta$ is definable;
the assumption that for all $A\in\mathcal A$ it holds that $A$ is definable}{
that for all $A\in\mathfrak C$ it holds that $\mathcal G$ is not a time filter on $J$
with unbounded alternation for $A$ along $x$\cfadd{def:unbounded}\dott}
\argument{\cref{cor:block-partition};
the fact that $\mathcal G$ is a time filter on $J$;
the fact that $\mathfrak C\in\operatorname{Part}(\R^d)$;
the fact that $\#\mathfrak C\in\N$;
the fact that for all $A\in\mathfrak C$ it holds that $\mathcal G$ is not a time filter on $J$
with unbounded alternation for $A$ along $x$}{
that there exist $G\in\mathcal G$, $\mathfrak p\in\N$ such that for every block $I\subseteq G$
it holds that $I\in\mathfrak P(x,\mathfrak C,\mathfrak p)$\cfadd{def:s3-pieces}\dott}
\argument{the fact that $G\in\mathcal G$;
the fact that for every block $I\subseteq G$ it holds that $I\in\mathfrak P(x,\mathfrak C,\mathfrak p)$;
the fact that there exist $\mathcal B\in\mathcal F$, $\tau\in(0,\infty)$ such that
$\mathcal B\cap\mathcal Z_\tau\subseteq G$;
the fact that $\mathfrak U\in\mathcal F$}{
that for all $\varpi\in\Delta$ there exist $\mathcal B\in\mathcal F$, $\tau\in(0,\infty)$, $\mathfrak p\in\N$
with $\mathcal B\subseteq\mathfrak U$ such that for all $I\in\mathcal X$ with
$I\subseteq\mathcal B$ and $\sup_{t\in I}\abs{\omega(t)-\varpi}<\tau$ it holds that
\begin{equation}\llabel{eq:polar-local}
 I\in\mathfrak P(x,\mathfrak C,\mathfrak p)\dott
\end{equation}}

\argument{\cref{eq:polar-local};
the fact that $\Delta$ is nonempty and compact;
the fact that for all $I\in\mathcal X$, $i_1,i_2\in\N$ with $i_1\le i_2$
and $I\in\mathfrak P(x,\mathfrak C,i_1)$ it holds that $I\in\mathfrak P(x,\mathfrak C,i_2)$;
the fact that $\mathcal F$ is a time filter on $J$}{
that there exist $\mathfrak D\in\mathcal F$, $\mathfrak m\in\N$, $\tau\in(0,\infty)$,
a finite nonempty $\mathcal Y\subseteq\Delta$, and $\upsilon\colon\mathcal Y\to[2\tau,\infty)$
with $\mathfrak D\subseteq\mathfrak U$ such that
\begin{equation}\llabel{eq:polar-cover}
 \Delta\subseteq\bigcup_{\varpi\in\mathcal Y}\blockset{y\in\R^k\colon\abs{y-\varpi}<\upsilon(\varpi)/2}
\end{equation}
\begin{equation}\llabel{eq:polar-blocks}
 \text{and}\qquad
 \forall\,\varpi\in\mathcal Y\ \forall\,I\in\mathcal X\colon
 \blockparen[\big]{(I\subseteq\mathfrak D)\land(\sup_{t\in I}\abs{\omega(t)-\varpi}<\upsilon(\varpi))}
 \implies(I\in\mathfrak P(x,\mathfrak C,\mathfrak m))\dott
\end{equation}}
\argument{\cref{eq:polar-cover};
the fact that $\Delta=\bigcap_{\mathcal B\in\mathcal F}\overline{\omega(\mathcal B\cap\mathfrak U)}$;
the fact that $\omega(\mathfrak U)\subseteq K$;
the fact that $K$ is compact;
the fact that $\mathcal F$ is a time filter on $J$;
the finite intersection property of compact spaces}{
that there exists $\mathfrak B\in\mathcal F$ with $\mathfrak B\subseteq\mathfrak D$ such that
$\omega(\mathfrak B)\subseteq\bigcup_{\varpi\in\mathcal Y}\blockset{y\in\R^k\colon\abs{y-\varpi}<\upsilon(\varpi)/2}$\dott}
\argument{\cref{eq:polar-blocks};
the fact that $\omega(\mathfrak B)\subseteq\bigcup_{\varpi\in\mathcal Y}\blockset{y\in\R^k\colon\abs{y-\varpi}<\upsilon(\varpi)/2}$;
the fact that $\mathfrak B\subseteq\mathfrak D$;
the fact that for all $\varpi\in\mathcal Y$ it holds that $\tau\le\upsilon(\varpi)/2$;
the fundamental theorem of calculus; the triangle inequality}{
that for all $s,t\in\mathfrak B$ with $s\le t$ and $[s,t]\subseteq\mathfrak B$ it holds that
\begin{equation}\llabel{eq:polar-short}
 \blockparen[\bigg]{\int_s^t\abs{\omega'(b)}\dd b\le\tau}\implies
 \blockparen[\big]{[s,t]\in\mathfrak P(x,\mathfrak C,\mathfrak m)}\dott
\end{equation}}
\argument{\cref{lem:polar-type,lem:family};
the fact that $E\in\mathcal T$; the fact that $\ell$ is bounded and definable;
the fact that for all $O\in\mathcal T$ it holds that $Q^{-1}(O)\in\mathcal F$;
the fact that $u=\ell\circ(Q|_{\mathcal L})$}{
that there exists $\mathfrak a\in\R^{\mathfrak q}$ such that $u\filterto{\mathcal F}\mathfrak a$\dott}
In the following let $\varepsilon\in(0,\infty)$, let $\kappa=\min\blockset{\varepsilon,\tau}$,
and let $\varrho=\blockbracket{64(1+R\mathfrak m\mathfrak q)}^{-1}\kappa$ \cfload.
\argument{the fact that $\mathfrak B\in\mathcal F$;
the fact that $\varrho>0$; the fact that $\mathcal F$ is a time filter on $J$;
the fact that $W\filterto{\mathcal F}\alpha$; the fact that $u\filterto{\mathcal F}\mathfrak a$}{
that there exists $\mathcal B\in\mathcal F$ with $\mathcal B\subseteq\mathfrak B$
such that for all $t\in\mathcal B$ it holds that
$\abs{W(t)-\alpha}+\abs{u(t)-\mathfrak a}<\varrho$\dott}
In the following let $s,t\in\mathcal B$ satisfy $s\le t$, $[s,t]\subseteq\mathcal B$,
and $\int_s^t\abs{\omega'(b)}\dd b\le\kappa$ \cfload.
\argument{\cref{eq:polar-sign,eq:polar-short};
the fact that $\kappa\le\tau$;
the fact that $\mathcal B\subseteq\mathfrak B$;
the fact that for all $A\in\mathfrak C$ it holds that $\#\vartheta(A)=1$}{
that there exists $\mathcal V\in\operatorname{Part}([s,t])$ with $\#\mathcal V\le\mathfrak m$
such that for all $I\in\mathcal V$, $i\in\N\cap[1,\mathfrak q]$ it holds that $I$ is convex
and that $\#\blockset{\operatorname{sgn}(u_i'(b))\colon b\in I}=1$\dott}
\argument{the fact that for all $I\in\mathcal V$, $i\in\N\cap[1,\mathfrak q]$ it holds that
$I$ is convex and that $\#\blockset{\operatorname{sgn}(u_i'(b))\colon b\in I}=1$;
the fact that $u\in C^1(\mathcal L,\R^{\mathfrak q})$;
the fact that for all $b\in[s,t]$ it holds that $\abs{u(b)-\mathfrak a}<\varrho$;
the fundamental theorem of calculus}{
that for all $I\in\mathcal V$, $i\in\N\cap[1,\mathfrak q]$ it holds that
\begin{equation}\llabel{eq:polar-sign-integral}
 \int_{\inf I}^{\sup I}\abs{u_i'(b)}\dd b=\abs{u_i(\sup I)-u_i(\inf I)}\le2\varrho\dott
\end{equation}}
\argument{\cref{eq:polar-sign-integral,eq:polar-interval};
the fact that $\mathcal V\in\operatorname{Part}([s,t])$;
the fact that $\#\mathcal V\le\mathfrak m$;
the fact that for all $b\in[s,t]$ it holds that
$\abs{u'(b)}\le\sum_{i=1}^{\mathfrak q}\abs{u_i'(b)}$ and $\abs{W(b)-\alpha}<\varrho$;
the fact that $64(1+R\mathfrak m\mathfrak q)\varrho=\kappa$}{
that for all $s,t\in\mathcal B$ with $s\le t$, $[s,t]\subseteq\mathcal B$,
and $\int_s^t\abs{\omega'(b)}\dd b\le\kappa$ it holds that
\begin{equation}\llabel{eq:polar-stop}
 \int_s^t\abs{\omega'(b)}\dd b\le16\blockparen[\bigg]{W(s)-W(t)+R\int_s^t\abs{u'(b)}\dd b}
 \le32(1+R\mathfrak m\mathfrak q)\varrho=\kappa/2\dott
\end{equation}}
\argument{\cref{eq:polar-stop,eq:polar-short};
the fact that $0<\kappa\le\min\blockset{\varepsilon,\tau}$;
the fact that $\mathcal B\subseteq\mathfrak B$;
the fact that for all $s,t\in\mathcal B$ with $s\le t$ and $[s,t]\subseteq\mathcal B$
it holds that $\blockparen{c\mapsto\int_s^c\abs{\omega'(b)}\dd b}\in C([s,t],\R)$;
the fact that for all $A\in\mathfrak C$ there exists $A'\in\mathcal A$ such that $A\subseteq A'$;
the intermediate value theorem}{
that for all $\mathcal A\in\operatorname{Part}(\R^d)$ with $\#\mathcal A\in\N$ and with the property
that for all $A\in\mathcal A$ it holds that $A$ is definable we have that
there exists $\mathfrak m\in\N$ such that for all $\varepsilon\in(0,\infty)$
there exists $\mathcal B\in\mathcal F$ with $\mathcal B\subseteq\mathcal L$
such that for all $s,t\in\mathcal B$ with $s\le t$ and $[s,t]\subseteq\mathcal B$ it holds that
\begin{equation}\llabel{eq:polar-small}
 [s,t]\in\mathfrak P(x,\mathcal A,\mathfrak m)\qquad\text{and}\qquad
 \int_s^t\abs{\omega'(b)}\dd b<\varepsilon\dott
\end{equation}}

\argument{\cref{eq:polar-small,lem:pieces};
the assumption that $\mathfrak A$ is definable;
the fact that $\blockset{\mathfrak A,\R^d\backslash\mathfrak A}\backslash\blockset{\emptyset}\in\operatorname{Part}(\R^d)$;
the fact that for all $A\in\blockset{\mathfrak A,\R^d\backslash\mathfrak A}\backslash\blockset{\emptyset}$
it holds that $\#\mathbf 1_{\mathfrak A}(A)=1$}{
that there exist $\mathfrak V\in\mathcal F$, $\mathfrak r\in\N$ such that for every block $I\subseteq\mathfrak V$
it holds that $\chains_{\mathfrak r+1}(x,\mathfrak A,I)=\emptyset$\dott}
\argument{\cref{lem:exterior.it:exterior-filter} of \cref{lem:exterior};
the fact that there exist $\mathfrak V\in\mathcal F$, $\mathfrak r\in\N$ such that for every block $I\subseteq\mathfrak V$
it holds that $\chains_{\mathfrak r+1}(x,\mathfrak A,I)=\emptyset$;
the assumption that $\mathcal D$ is a time filter on $J$ with unbounded alternation for $\mathfrak A$ along $x$}{
that $\mathcal F\ne\mathcal D$ and $\mathcal W\ne\emptyset$\dott}
\argument{\cref{lem:access.it:access-dim} of \cref{lem:access};
the fact that $\mathcal W\ne\emptyset$;
the assumption that $B$ has complete open type on $\mathcal D$;
the assumption that $\rho$ has clearance over $B$ on $\mathcal D$;
the fact that $\rho\filterto{\mathcal D}0$}{
that $m\ge1$\dott}
\end{aproof}

\subsection{A finite system of polar covectors}

\begin{athm}{lemma}{lem:annulus-transfer}
Assume \cref{set:exterior}, let $D\in\mathcal F$, $E\in\mathcal T$, $q\in\N$,
let $p=m+1$, let $O\in\mathcal T$ be open, and let
$j\in C^1(O,\R^q)$ be bounded and definable\cfadd{definition:definable-function} \cfload.
Then there exist $a\in\mathcal W$, $G\in\mathcal D$, open $W,A\in\mathfrak T$,
a bounded open definable $Y\subseteq O\cap(A\times(0,1))$, and
a bounded definable $f\in C^1(Y,\R^{2p+d^2+q+1})$
with $W\subseteq A$, $G\subseteq B^{-1}(W)$, and $a|_A\in C^3(A,(0,\infty))$
such that the following statements hold:
\begin{enumerate}[label=(\roman*),ref=\roman*]
\item\llabel{it:annulus-high}
It holds that $G\cap\mathcal R_{a,1/8}\subseteq D$ and
that $J\backslash\mathcal R_{a,1/16}$ is recurrent on $\mathcal D$\cfadd{def:late}.
\item\llabel{it:annulus-clear}
It holds that $a\circ B\filterto{\mathcal D}0$ and
that $a\circ B$ has clearance over $B$ on $\mathcal D$\cfadd{def:base}.
\item\llabel{it:annulus-domain}
It holds for all $b\in W$, $v\in[3/5,9/10]$ that $\blockparen{b,va(b)}\in E\cap Y$.
\item\llabel{it:annulus-list}
It holds for all $y=\blockparen{b,s}\in Y$ that
\begin{equation}\llabel{eq:annulus-list}
 f(y)=\blockparen[\bigg]{y,\blockparen{\blockparen{DP(b),N(b)}_{il}}_{1\le i,l\le d},
 \weightmap(y),j(y),\frac{s}{(s^2+(a(b))^2)^{1/2}}}.
\end{equation}
\item\llabel{it:annulus-bounds}
It holds for all $b\in W$, $v\in[3/5,9/10]$, $i\in\N\cap[1,2p+d^2+q+1]$ that
$a(b)\norm{Df_i(b,va(b))}\le1$.
\item\llabel{it:annulus-divide}
It holds for all $u\in C^1(Y,\R)$, $y\in Y$ with $\forall\,\blockparen{b,s}\in Y\colon u(b,s)=(a(b))^{-1}s$ that
\begin{equation}\llabel{nri:fi:divide}
 Du(y)=(1+(u(y))^2)^{3/2}Df_{2p+d^2+q+1}(y).
\end{equation}
\end{enumerate}
\cfout
\end{athm}
\begin{aproof}
Throughout this proof let $l=2p+d^2+q$, let $\mathfrak O=O\cap(U\times(0,1))$,
and let $\phi\colon \mathfrak O\to\R^l$ satisfy for all $y=\blockparen{b,s}\in \mathfrak O$ that
\begin{equation}\llabel{eq:annulus-input}
 \phi(y)=\blockparen{y,\blockparen{\blockparen{DP(b),N(b)}_{it}}_{1\le i,t\le d},\weightmap(y),j(y)}\ifnocf.
\end{equation}
\cfload[.]
\argument{\cref{nri:polar.it:polar-access} of \cref{nri:polar};
\cref{lem:sphere-field,eq:annulus-input,eq:exterior-chart,lem:weight,lem:polar-type};
the assumption that $O\in\mathcal T$; the assumption that $O$ is open;
the assumption that $j$ is bounded and definable; the assumption that $j\in C^1(O,\R^q)$}{
that $m\ge1$, that $\mathcal W\ne\emptyset$, that $\mathfrak O\in\mathcal T$,
that $\mathfrak O$ is bounded and open, that $\phi\in C^1(\mathfrak O,\R^l)$,
and that $\phi$ is bounded and definable\dott}
In the following let $Z\subseteq E\cap\mathfrak O$ satisfy
\begin{equation}\llabel{eq:annulus-test}
 Z=\blockset[\big]{\blockparen{b,s}\in E\cap\mathfrak O\colon
 \forall\,i\in\N\cap[1,l]\colon s\norm{D\phi_i(b,s)}<1/2}\ifnocf.
\end{equation}
\cfload[.]
\argument{\cref{nri:glorder:polargrad,eq:annulus-test,lem:polar-type,lem:exterior};
the fact that $\mathfrak O\in\mathcal T$; the fact that $\phi\in C^1(\mathfrak O,\R^l)$;
the fact that $\phi$ is bounded and definable; the assumption that $E\in\mathcal T$;
the assumption that $D\in\mathcal F$; the fact that $\mathcal W\ne\emptyset$}{
that $Z\in\mathcal T$ and that there exist $a\in\mathcal W$, $\mathfrak G\in\mathcal D$
with
\begin{equation}\llabel{eq:annulus-buffer}
 \mathfrak G\cap\mathcal R_{a,1/8}\subseteq D\cap Q^{-1}(Z)
\end{equation}
such that $J\backslash\mathcal R_{a,1/16}$ is recurrent on $\mathcal D$\cfadd{def:late}\dott}
\argument{\cref{lem:access,lem:width-restriction,eq:exterior-chart};
the fact that $m\ge1$; the fact that $0\notin U$;
the fact that for all $b\in U$ it holds that $\delta(b)=\dist(b,\R^m\backslash U)$;
the assumption that $\blockset{\blockparen{b,v}\in U\times\R^k\colon\abs v<\eta\delta(b)}\subseteq T$;
the fact that $a\in\mathcal W$; the fact that $\rho\filterto{\mathcal D}0$;
the assumption that $\rho$ has clearance over $B$ on $\mathcal D$}{
that $a\circ B\filterto{\mathcal D}0$, that $a\circ B$ has clearance over $B$ on $\mathcal D$\cfadd{def:base},
and that there exists an open $A\in\mathfrak T$ such that $a|_A\in C^3(A,(0,\infty))$\dott}
In the following let $Y=\mathfrak O\cap(A\times(0,1))$,
let $u\colon Y\to(0,\infty)$ satisfy for all $\blockparen{b,s}\in Y$ that $u(b,s)=(a(b))^{-1}s$,
let $f\colon Y\to\R^{l+1}$ satisfy for all $y\in Y$ that
$f(y)=\blockparen{\phi(y),u(y)(1+(u(y))^2)^{-1/2}}$,
and let $S=\blockset{b\in A\colon\exists\,v\in[3/5,9/10]\colon\blockparen{b,va(b)}\notin Z}$ \cfload.
\argument{the fact that $S$ is definable; the fact that $Z$ and $a$ are definable;
the definable choice theorem; the definable $C^1$ cell decomposition theorem}{
that there exist an open definable $\mathfrak S\subseteq S$ and a definable $\theta\in C^1(\mathfrak S,[3/5,9/10])$
with $\dim(S\backslash \mathfrak S)<m$ such that for all $b\in \mathfrak S$ it holds that
\begin{equation}\llabel{eq:annulus-bad}
 \blockparen{b,\theta(b)a(b)}\notin Z\cfadd{def:dimension}\dott
\end{equation}}
\argument{\cref{lem:recurrence.it:ordered} of \cref{lem:recurrence};
\cref{lem:exterior-visits.it:exterior-large} of \cref{lem:exterior-visits};
the fact that $a\in\mathcal W$;
the fact that $J\backslash\mathcal R_{a,1/16}$ is recurrent on $\mathcal D$;
the fact that $\mathfrak G\in\mathcal D$;
the fact that $\theta(\mathfrak S)\subseteq[3/5,9/10]\subseteq(1/16,1)$;
the fact that $a|_{\mathfrak S}$, $\theta$, $B$, and $\rho$ are continuous;
the intermediate value theorem}{
that
\begin{equation}\llabel{eq:annulus-hit}
 (\mathfrak S\in\mathfrak T)\implies
 \blockparen{\exists\,t\in \mathfrak G\cap B^{-1}(\mathfrak S)\colon\rho(t)=\theta(B(t))a(B(t))}\dott
\end{equation}}
\argument{\cref{eq:annulus-hit,eq:annulus-bad,eq:annulus-buffer};
the fact that $\theta(\mathfrak S)\subseteq[3/5,9/10]\subseteq[1/8,\infty)$;
the fact that $A\in\mathfrak T$;
the fact that $\dim(S\backslash \mathfrak S)<m$;
the assumption that $B$ has complete open type on $\mathcal D$}{
that $\mathfrak S\notin\mathfrak T$ and $A\backslash S\in\mathfrak T$\dott}
In the following let $\mathfrak V=T\cap(A\times\R^k)$
and let $\mathfrak B=\blockset{E'\in\mathfrak T\colon E'\subseteq A}$ \cfload.
\argument{the fact that $A$ is open; the fact that $A\in\mathfrak T$;
the fact that $\Phi$ is continuous and bijective; the fact that $\Phi^{-1}$ is continuous;
the assumption that $\mathcal J=x^{-1}(V)$;
the assumption that $\blockparen{B,n}=\Phi^{-1}\circ x|_{\mathcal J}$;
the fact that for all $b\in A$ it holds that $\dist(b,\R^m\backslash A)\le\delta(b)$;
the assumption that $\blockset{\blockparen{b,v}\in U\times\R^k\colon\abs v<\eta\delta(b)}\subseteq T$}{
that $\Phi(\mathfrak V)$ is open, that $x^{-1}(\Phi(\mathfrak V))=B^{-1}(A)\in\mathcal D$, and that
\begin{equation}\llabel{eq:annulus-restriction}
 \blockset{\blockparen{b,v}\in A\times\R^k\colon\abs v<\eta\dist(b,\R^m\backslash A)}\subseteq\mathfrak V\dott
\end{equation}}
\argument{\cref{eq:annulus-restriction};
\cref{lem:clearance.it:clear-family,lem:clearance.it:clear-ratio} of \cref{lem:clearance};
the fact that $\Phi(\mathfrak V)$ is open;
the fact that $x^{-1}(\Phi(\mathfrak V))=B^{-1}(A)\in\mathcal D$;
the fact that $\mathfrak B=\blockset{E'\in\mathfrak T\colon E'\subseteq A}$;
the fact that $A\backslash S\in\mathfrak T$;
the fact that $a|_A\in C^3(A,(0,\infty))$;
the fact that $a\circ B$ has clearance over $B$ on $\mathcal D$;
the fact that $a\circ B\filterto{\mathcal D}0$;
the fact that for all $b\in A$ it holds that $\dist(b,\R^m\backslash A)\le\delta(b)$;
the o-minimal dimension theorem}{
that there exists an open $W\in\mathfrak T$ with $W\subseteq A\backslash S$ such that for all
$b\in W$, $v\in[3/5,9/10]$ it holds that
\begin{equation}\llabel{eq:annulus-ready}
 \norm{Da(b)}\le1\qquad\text{and}\qquad\blockparen{b,va(b)}\in Z\cap Y\dott
\end{equation}}
In the following let $G=\mathfrak G\cap B^{-1}(W)$ \cfload.
\argument{\cref{eq:annulus-buffer,eq:annulus-input};
the fact that $W\in\mathfrak T$; the fact that $\mathfrak G\in\mathcal D$;
the fact that $\phi\in C^1(\mathfrak O,\R^l)$; the fact that $\phi$ is bounded and definable;
the fact that for all $y=\blockparen{b,s}\in Y$ it holds that $u(y)=(a(b))^{-1}s$
and $f(y)=\blockparen{\phi(y),u(y)(1+(u(y))^2)^{-1/2}}$;
the fact that $a|_A\in C^3(A,(0,\infty))$; the chain rule}{
that $G\in\mathcal D$, that $G\cap\mathcal R_{a,1/8}\subseteq D$,
that $f\in C^1(Y,\R^{l+1})$, that $f$ is bounded and definable, and that for all
$y=\blockparen{b,s}\in Y$ it holds that
\begin{equation}\llabel{eq:annulus-last}
 f_{l+1}(y)=s(s^2+(a(b))^2)^{-1/2}
 \qquad\text{and}\qquad Du(y)=(1+(u(y))^2)^{3/2}Df_{l+1}(y)\dott
\end{equation}}
\argument{\cref{eq:annulus-last,eq:annulus-ready,eq:annulus-test};
the fact that for all $y\in Y$, $i\in\N\cap[1,l]$ it holds that $f_i(y)=\phi_i(y)$;
the fact that for all $y=\blockparen{b,s}\in Y$ it holds that
$a(b)Du(y)=\blockparen{-u(y)Da(b),1}$; the quotient rule}{
that for all $b\in W$, $v\in[3/5,9/10]$, $i\in\N\cap[1,l]$ it holds that
\begin{equation}\llabel{eq:annulus-gradient}
 a(b)\norm{Df_i(b,va(b))}\le(2v)^{-1}\le5/6\quad
 \text{and}\quad
 a(b)\norm{Df_{l+1}(b,va(b))}
 =\frac{(1+v^2\norm{Da(b)}^2)^{1/2}}{(1+v^2)^{3/2}}\le1\dott
\end{equation}}
\end{aproof}

\begin{athm}{setting}{set:lift}
Assume \cref{set:width}, let $p=m+1$, let $q\in\N\cap[p,\infty)$,
let $I=\N\cap[1,p]$, let $\mathfrak I=\N\cap[1,q]$, let $D=\N\cap[1,m]$,
let $W\in\mathcal T$ be open, let $u\colon U\times(0,\infty)\to(0,\infty)$
satisfy for all $\blockparen{b,s}\in U\times(0,\infty)$ that $u(b,s)=(a(b))^{-1}s$,
let $\mathfrak A=\blockset{\blockparen{b,s}\in W\times(0,\infty)\colon 3/5\le u(b,s)\le9/10}$,
let $O\subseteq U\times(0,\infty)$ be bounded, open, and definable,
assume $\mathfrak A\subseteq O$,
let $f=\blockparen{f_i}_{i=1}^q\in C^1(O,\R^q)$ be bounded and definable,
assume for all $y\in O$, $i\in I$ that $f_i(y)=y_i$,
assume for all $\blockparen{b,s}\in\mathfrak A$, $i\in\mathfrak I$ that $a(b)\norm{Df_i(b,s)}\le1$,
let $\kappa=16p^{1/2}$, let $K=p(4p(400p)^2)^p$, and
for every $\blockparen{b,s}\in U\times(0,\infty)$ let $\mathsf P_{b,s}\in\R^{p\times p}$
satisfy for all $\blockparen{c,\lambda}\in\R^m\times\R$ that
$\mathsf P_{b,s}\blockparen{c,\lambda}=\blockparen{sc-\lambda b,\lambda}$%
\cfadd{definition:definable-function} \cfload.
\end{athm}

\begin{athm}{lemma}{nri:pk:lift}
Assume \cref{set:lift} \cfload.
Then there exist an open $G\in\mathcal T$, a definable $E\in C^1(G,\R^{p\times p})$,
a definable $\mathsf L\in C^1(G\times(0,\infty),\R^{p\times p})$,
and a bounded definable $Z\in C^1(G,\R^{p(p+1)})$ with
$G\subseteq W$, $\forall\,b\in G\colon\det E(b)>0$,
$\forall\,b\in G\ \forall\,i,j\in I\colon (E_{ii}(b)>0)\land((i>j)\implies(E_{ij}(b)=0))$, and
$\forall\,\blockparen{b,s}\in G\times(0,\infty)\colon\mathsf L(b,s)=E(b)\mathsf P_{b,s}$
such that the following statements hold:
\cfadd{definition:definable-function}%
\begin{enumerate}[label=(\roman*),ref=\roman*]
\item\llabel{it:lift-jet}
It holds for all $\blockparen{b,s}\in\mathfrak A$, $l\in D$ with $b\in G$ that
\begin{equation}\llabel{nri:pk:jet}
 \norm{\mathsf L(b,s)}\le\kappa
 \qquad\text{and}\qquad
 a(b)\norm{\partial_l E(b)(E(b))^{-1}}\le K.
\end{equation}
\item\llabel{it:lift-cover}
It holds for all $\blockparen{b,s}\in\mathfrak A$, $v\in\R^p$, $i\in\mathfrak I$ with $b\in G$ that
\begin{equation}\llabel{nri:pk:cover}
 s\abs{Df_i(b,s)v}\le\kappa\abs{\mathsf L(b,s)v}.
\end{equation}
\item\llabel{it:lift-payment}
It holds for all $\blockparen{b,s}\in\mathfrak A$,
$v=\blockparen{c,\lambda}\in\R^m\times\R$ with $b\in G$ that
\begin{equation}\llabel{nri:pk:pay}
 \abs{\mathsf L(b,s)v}\le\kappa s\blockparen{\abs{DZ(b)c}+\abs{Du(b,s)v}}.
\end{equation}
\end{enumerate}
\cfout
\end{athm}
\begin{aproof}
Throughout this proof let $\iota\colon\R^m\to\R^p$ satisfy for all $c\in\R^m$
that $\iota(c)=\blockparen{c,0}$,
let $\xi\colon U\times O\to\R^p$ satisfy for all $b\in U$, $z\in O$ that
$\xi(b,z)=(a(b))^{-1}(z-\iota(b))$,
for every $i\in\mathfrak I$, $z\in O$ let $A_{i,z}\in\R^{1\times p}$
satisfy for all $v=\blockparen{c,\lambda}\in\R^m\times\R$ that
$A_{i,z}v=Df_i(z)(\iota(c)+\lambda z)$,
and for every $i\in\mathfrak I$ let $w_i\colon U\times O\to(0,1]$
satisfy for all $b\in U$, $z\in O$ that
\begin{equation}\llabel{eq:lift-weight}
 w_i(b,z)=\frac{(1+\abs{\xi(b,z)}^2)^{-2}}{1+a(b)\norm{Df_i(z)}}\ifnocf.
\end{equation}
\cfload[.]
In the following for every $b\in U$ let
$\mathcal R_b=\blockset{w_i(b,z) A_{i,z}\colon i\in\mathfrak I,z\in O}$
and let $\mathcal H_b=\blockset{Y\in\R^{p\times p}\colon\forall\,j\in I\colon Y_{j,\cdot}\in\mathcal R_b}$ \cfload.
\argument{\cref{eq:lift-weight};
the fact that for all $i\in\mathfrak I$, $z\in O$ it holds that
$\norm{A_{i,z}}\le(1+\abs z)\norm{Df_i(z)}$;
the assumption that $O$ is bounded;
the assumption that for all $z\in O$, $i\in I$ it holds that $f_i(z)=z_i$;
the fact that for all $z\in O$ it holds that $\det(\blockparen{A_{i,z}}_{i=1}^p)=z_p>0$;
\cref{lem:clearance.it:clear-family} of \cref{lem:clearance};
the assumption that $W\in\mathcal T$; the assumption that $\mathfrak A\subseteq O$;
the Hadamard determinant inequality}{
that for all $b\in U$ it holds that $0<\sup_{Y\in\mathcal H_b}\abs{\det Y}<\infty$\dott}
\argument{the fact that for all $b\in U$ it holds that $0<\sup_{Y\in\mathcal H_b}\abs{\det Y}<\infty$;
the assumption that $a$ and $f$ are definable;
\cref{eq:lift-weight}; the definable choice theorem; the definable $C^1$ cell decomposition theorem;
\cref{lem:clearance.it:clear-family} of \cref{lem:clearance}; the assumption that $W\in\mathcal T$}{
that there exist an open $\mathfrak U\in\mathcal T$, $\blockparen{\pi_j}_{j=1}^p\in(\mathfrak I)^p$,
a definable $Y\in C^1(\mathfrak U,\R^{p\times p})$, and definable $\upsilon_j\in C^1(\mathfrak U,O)$, $j\in I$,
with $\mathfrak U\subseteq W$ such that for all $b\in \mathfrak U$, $j\in I$ it holds that
\begin{equation}\llabel{eq:lift-select}
 Y_{j,\cdot}(b)=w_{\pi_j}(b,\upsilon_j(b))A_{\pi_j,\upsilon_j(b)}
 \qquad\text{and}\qquad
 2\abs{\det Y(b)}\ge\sup_{Q\in\mathcal H_b}\abs{\det Q}>0\dott
\end{equation}}
\argument{\cref{eq:lift-select}; Cramer's rule;
the Cholesky decomposition theorem;
the fact that $Y$ is definable; the fact that $Y\in C^1(\mathfrak U,\R^{p\times p})$}{
that there exists a definable $E\in C^1(\mathfrak U,\R^{p\times p})$ such that for all $b\in \mathfrak U$,
$i,j\in I$, $\ell\in\mathcal R_b$ it holds that
\begin{equation}\llabel{eq:lift-factor}
 E(b)^{\mathsf T}E(b)=Y(b)^{\mathsf T}Y(b),\qquad
 E_{jj}(b)>0,\qquad(i>j)\implies(E_{ij}(b)=0),
\end{equation}
\begin{equation}\llabel{eq:lift-coefficients}
 \text{and}\qquad
 \abs{(\ell(Y(b))^{-1})_j}\le
 \frac{\sup_{Q\in\mathcal H_b}\abs{\det Q}}{\abs{\det Y(b)}}\le2\dott
\end{equation}}
In the following for every $b\in U$, $v\in\R^p$ let
$\mathcal N_b(v)=\sup_{\ell\in\mathcal R_b}\abs{\ell v}$
and let $\mathsf L\colon \mathfrak U\times(0,\infty)\to\R^{p\times p}$
satisfy for all $\blockparen{b,s}\in \mathfrak U\times(0,\infty)$ that
$\mathsf L(b,s)=E(b)\mathsf P_{b,s}$ \cfload.
\argument{\cref{eq:lift-select,eq:lift-factor,eq:lift-coefficients};
the fact that for all $b\in \mathfrak U$, $\ell\in\mathcal R_b$ it holds that
$\ell=(\ell(Y(b))^{-1})Y(b)$; the Cauchy--Schwarz inequality}{
that for all $b\in \mathfrak U$, $v\in\R^p$ it holds that
\begin{equation}\llabel{eq:lift-norm}
 (2p^{1/2})^{-1}\mathcal N_b(v)\le\abs{E(b)v}=\abs{Y(b)v}\le p^{1/2}\mathcal N_b(v)\dott
\end{equation}}
\argument{the fact that for all $i\in\mathfrak I$, $z\in O$, $v=\blockparen{c,\lambda}\in\R^m\times\R$
it holds that $A_{i,z}v=Df_i(z)(\iota(c)+\lambda z)$;
the assumption that for all $\blockparen{b,s}\in U\times(0,\infty)$, $\blockparen{c,\lambda}\in\R^m\times\R$
it holds that $\mathsf P_{b,s}\blockparen{c,\lambda}=\blockparen{sc-\lambda b,\lambda}$}{
that for all $\blockparen{b,s}\in\mathfrak A$, $v=\blockparen{c,\lambda}\in\R^m\times\R$,
$i\in\mathfrak I$, $z\in O$ it holds that
\begin{equation}\llabel{eq:lift-sample}
 A_{i,z}\mathsf P_{b,s}v=Df_i(z)\blockparen{s\iota(c)+\lambda(z-\iota(b))}\dott
\end{equation}}
\argument{\cref{eq:lift-sample,eq:lift-weight};
the fact that for all $\blockparen{b,s}\in\mathfrak A$ it holds that
$s\le a(b)$ and $\abs{\xi(b,\blockparen{b,s})}\le1$;
the assumption that for all $\blockparen{b,s}\in\mathfrak A$, $i\in\mathfrak I$ it holds that
$a(b)\norm{Df_i(b,s)}\le1$; the triangle inequality}{
that for all $y=\blockparen{b,s}\in\mathfrak A$, $v\in\R^p$, $i\in\mathfrak I$, $z\in O$ it holds that
\begin{equation}\llabel{eq:lift-two-samples}
 w_i(b,z)\abs{A_{i,z}\mathsf P_{b,s}v}
 \le \frac{(1+\abs{\xi(b,z)})\abs v}{(1+\abs{\xi(b,z)}^2)^2}\le2\abs v\qquad
 \text{and}\qquad
 s\abs{Df_i(y)v}=\abs{A_{i,y}\mathsf P_{b,s}v}\le8\mathcal N_b(\mathsf P_{b,s}v)\dott
\end{equation}}
\argument{\cref{eq:lift-two-samples,eq:lift-norm}; the fact that $\kappa=16p^{1/2}$;
the fact that for all $\blockparen{b,s}\in \mathfrak U\times(0,\infty)$ it holds that $\mathsf L(b,s)=E(b)\mathsf P_{b,s}$}{
that for all $\blockparen{b,s}\in\mathfrak A$, $i\in\mathfrak I$, $v\in\R^p$ with $b\in \mathfrak U$ it holds that
$\norm{\mathsf L(b,s)}\le\kappa$ and $s\abs{Df_i(b,s)v}\le\kappa\abs{\mathsf L(b,s)v}$\dott}
In the following let $\mu=400p$, let $R=4p\mu^2$, and
for every $b\in U$ let $Q_b=\blockset{z\in\R^m\colon\abs{z-b}\le a(b)}$ \cfload.
\argument{\cref{lem:clearance.it:clear-observation} of \cref{lem:clearance};
the fact that $\mathfrak U\in\mathcal T$; the fact that $\mathfrak U$ is open;
the fact that $\blockparen{b\mapsto0}\in C^1(\mathfrak U,\R)$;
the fact that $\blockparen{b\mapsto0}$ is bounded and definable}{
that there exists $S\in\mathcal T$ with $S\subseteq \mathfrak U$ such that for all $b\in S$ it holds that
\begin{equation}\llabel{eq:lift-ball}
 Q_b\subseteq \mathfrak U\qquad\text{and}\qquad
 \forall\,y\in Q_b\colon 1/2\le (a(b))^{-1}a(y)\le2\dott
\end{equation}}
\argument{\cref{eq:lift-ball,eq:lift-weight}; the triangle inequality;
the fact that for all $t\in[0,\infty)$ it holds that $1+4(1+t)^2\le 9(1+t^2)$}{
that for all $b\in S$, $y\in Q_b$, $z\in O$, $i\in\mathfrak I$ it holds that
\begin{equation}\llabel{eq:lift-displacements}
 \abs{\xi(y,z)}\le 2(1+\abs{\xi(b,z)}),\qquad
 \abs{\xi(b,z)}\le 2(1+\abs{\xi(y,z)}),
\end{equation}
\begin{equation}\llabel{eq:lift-ratio}
 \text{and}\qquad 200^{-1}\le (w_i(b,z))^{-1}w_i(y,z)\le200\dott
\end{equation}}
In the following for every $b,y\in \mathfrak U$ let $\mathsf T(b,y)=E(y)(E(b))^{-1}$
and for every $b\in \mathfrak U$, $l\in D$ let $\Delta_l(b)=a(b)\partial_l E(b)(E(b))^{-1}$ \cfload.
\argument{\cref{eq:lift-ratio};
the fact that for all $b\in \mathfrak U$, $v\in\R^p$ it holds that
$\mathcal N_b(v)=\sup_{\blockparen{i,z}\in\mathfrak I\times O}w_i(b,z)\abs{A_{i,z}v}$}{
that for all $b\in S$, $y\in Q_b$, $v\in\R^p$ it holds that
$200^{-1}\mathcal N_b(v)\le\mathcal N_y(v)\le200\mathcal N_b(v)$\dott}
\argument{\cref{eq:lift-norm,eq:lift-factor};
the fact that for all $b\in S$, $y\in Q_b$, $v\in\R^p$ it holds that
$200^{-1}\mathcal N_b(v)\le\mathcal N_y(v)\le200\mathcal N_b(v)$;
the fact that $\mu=400p$}{
that for all $b\in S$, $y\in Q_b$, $i,j\in I$, $l\in D$ it holds that
\begin{equation}\llabel{eq:lift-transition}
 \max\blockset{\norm{\mathsf T(b,y)},\norm{(\mathsf T(b,y))^{-1}}}\le\mu,\qquad
 \mathsf T_{jj}(b,y)\ge\mu^{-1},
\end{equation}
\begin{equation}\llabel{eq:lift-triangular}
 \text{and}\qquad
 (i>j)\implies(\mathsf T_{ij}(b,y)=(\Delta_l(y))_{ij}=0)\dott
\end{equation}}
In the following let $\blockparen{e_l}_{l=1}^m\in(\R^m)^m$ satisfy for all $l,i\in D$ that
$(e_l)_i=\mathbf 1_{\blockset{l}}(i)$,
for every $b\in S$, $l\in D$ let $\gamma_{b,l}\colon[0,1]\to Q_b$ satisfy for all $t\in[0,1]$
that $\gamma_{b,l}(t)=b+ta(b)e_l$,
let $\mathcal I=\blockset{\blockparen{l,i,j,\sigma}\in D\times I^2\times\blockset{-1,1}\colon i\le j}$,
let $\alpha\colon\mathfrak U\to[0,\infty)$ satisfy for all $y\in\mathfrak U$ that
$\alpha(y)=\max_{\blockparen{l,i,j,\sigma}\in\mathcal I} R^{i-j}\sigma(\Delta_l(y))_{ij}$,
and for every $\nu=\blockparen{l,i,j,\sigma}\in\mathcal I$ let
$\mathcal B_\nu=\blockset{y\in \mathfrak U\colon R^{i-j}\sigma(\Delta_l(y))_{ij}=\alpha(y)>R}$ \cfload.
\argument{\cref{eq:lift-triangular,eq:lift-ball}; the chain rule;
the fact that for all $b\in S$, $l\in D$, $t\in[0,1]$ it holds that $\gamma_{b,l}'(t)=a(b)e_l$;
the fact that for all $y\in \mathfrak U$, $l\in D$ it holds that
$\partial_l E(y)=(a(y))^{-1}\Delta_l(y)E(y)$}{
that for all $b\in S$, $\nu=\blockparen{l,i,j,\sigma}\in\mathcal I$, $t\in[0,1]$,
$y\in Q_b$ with $y=\gamma_{b,l}(t)$ it holds that
\begin{equation}\llabel{eq:lift-transition-derivative}
 \frac{\mathrm d}{\mathrm d t}\mathsf T_{ij}(b,\gamma_{b,l}(t))
 =\frac{a(b)}{a(y)}\sum_{\varrho=i}^j(\Delta_l(y))_{i\varrho}\mathsf T_{\varrho j}(b,y)\dott
\end{equation}}
\argument{the fact that for all $\nu=\blockparen{l,i,j,\sigma}\in\mathcal I$, $y\in\mathcal B_\nu$,
$\varrho\in I$ with $i\le \varrho<j$ it holds that
$\abs{(\Delta_l(y))_{i\varrho}}\le R^{\varrho-i}\alpha(y)\le R^{-1}\sigma(\Delta_l(y))_{ij}$;
\cref{eq:lift-transition-derivative,eq:lift-transition,eq:lift-ball};
the fact that for all $\nu=\blockparen{l,i,j,\sigma}\in\mathcal I$, $y\in\mathcal B_\nu$
it holds that $\sigma(\Delta_l(y))_{ij}=R^{j-i}\alpha(y)>R$;
the fact that $R=4p\mu^2$; the fact that $p\ge2$; the triangle inequality}{
that for all $b\in S$, $\nu=\blockparen{l,i,j,\sigma}\in\mathcal I$, $t\in[0,1]$
with $Q_b\subseteq\mathcal B_\nu$ it holds that
\begin{equation}\llabel{eq:lift-growth}
 \sigma\frac{\mathrm d}{\mathrm d t}\mathsf T_{ij}(b,\gamma_{b,l}(t))
 \ge2^{-1}R\blockparen{\mu^{-1}-p\mu/R}>2\mu\dott
\end{equation}}
\argument{\cref{eq:lift-growth,eq:lift-transition};
the fact that for all $b\in S$, $l\in D$, $i,j\in I$ it holds that
$\mathsf T_{ij}(b,\gamma_{b,l}(\cdot))\in C^1([0,1],\R)$; the mean value theorem}{
that for all $\nu\in\mathcal I$, $b\in S$ it holds that $Q_b\nsubseteq\mathcal B_\nu$\dott}
In the following let $\mathfrak S=S\backslash\bigcup_{\nu\in\mathcal I}\mathcal B_\nu$
and let $G=\operatorname{int}(\mathfrak S)$ \cfload.
\argument{\cref{lem:clearance.it:clear-persist,lem:clearance.it:clear-family} of \cref{lem:clearance};
the fact that $S\in\mathcal T$;
the fact that for all $b\in U$ it holds that $Q_b=\blockset{z\in\R^m\colon\abs{z-b}\le a(b)}$;
the fact that for all $\nu\in\mathcal I$ it holds that $\mathcal B_\nu$ is definable;
the fact that for all $\nu\in\mathcal I$, $b\in S$ it holds that $Q_b\nsubseteq\mathcal B_\nu$;
the fact that $\#\mathcal I<\infty$}{
that for all $\nu\in\mathcal I$ it holds that $U\backslash\mathcal B_\nu\in\mathcal T$
and that $\mathfrak S\in\mathcal T$\dott}
\argument{\cref{lem:clearance.it:clear-family} of \cref{lem:clearance};
the fact that $\mathfrak S\in\mathcal T$; the fact that $G=\operatorname{int}(\mathfrak S)$;
the o-minimal dimension theorem;
the fact that $\blockset{b\in S\colon\alpha(b)>R}\subseteq\bigcup_{\nu\in\mathcal I}\mathcal B_\nu$}{
that $G$ is open, that $G\in\mathcal T$, and that for all $b\in G$ it holds that $\alpha(b)\le R$\dott}
\argument{the fact that for all $b\in G$ it holds that $\alpha(b)\le R$;
\cref{eq:lift-triangular}; the fact that $K=pR^p$; the Cauchy--Schwarz inequality}{
that for all $b\in G$, $l\in D$ it holds that
$a(b)\norm{\partial_l E(b)(E(b))^{-1}}=\norm{\Delta_l(b)}\le
p\max_{i,j\in I}\abs{(\Delta_l(b))_{ij}}\le pR^p=K$\dott}
In the following let $\zeta\colon\R^p\to\R^p$ satisfy for all $z\in\R^p$ that
$\zeta(z)=(1+\abs z^2)^{-1/2}z$
and for every $j\in I$ let $\varphi_j=f_{\pi_j}\circ \upsilon_j$
and let $\tau_j\colon \mathfrak U\to\R^p$ and $\theta_j\colon \mathfrak U\times(0,\infty)\to\R^p$
satisfy for all $\blockparen{b,s}\in \mathfrak U\times(0,\infty)$ that
\begin{equation}\llabel{eq:lift-compact}
 \tau_j(b)=\xi(b,\upsilon_j(b))
 \qquad\text{and}\qquad
 \theta_j(b,s)=\frac{\tau_j(b)}{u(b,s)}=\frac{\upsilon_j(b)-\iota(b)}{s}\ifnocf.
\end{equation}
\cfload[.]
In the following let $Z\colon \mathfrak U\to\R^{p(p+1)}$ satisfy for all $b\in \mathfrak U$ that
$Z(b)=\blockparen{\varphi_j(b),\zeta(\tau_j(b))}_{j=1}^p$ \cfload.
\argument{the assumption that $f\in C^1(O,\R^q)$; the assumption that $f$ is bounded and definable;
the fact that for all $j\in I$ it holds that $\upsilon_j\in C^1(\mathfrak U,O)$ and that $\upsilon_j$ is definable;
\cref{eq:lift-compact}; the assumption that $a\in C^3(U,(0,\infty))$; the assumption that $a$ is definable;
the fact that for all $z\in\R^p$ it holds that $\zeta(z)=(1+\abs z^2)^{-1/2}z$;
the product rule; the chain rule; the Cauchy--Schwarz inequality}{
that $Z$ is bounded and definable, that $Z\in C^1(\mathfrak U,\R^{p(p+1)})$,
and that for all $z,v\in\R^p$ it holds that
\begin{equation}\llabel{eq:lift-compression}
 \abs v\abs{D\zeta(z)v}\ge v^{\mathsf T}D\zeta(z)v
 =\frac{(1+\abs z^2)\abs v^2-(z^{\mathsf T}v)^2}{(1+\abs z^2)^{3/2}}
 \ge (1+\abs z^2)^{-3/2}\abs v^2\dott
\end{equation}}
\argument{\cref{eq:lift-compact,eq:lift-compression,eq:lift-weight}; the chain rule;
the fact that for all $y\in\mathfrak A$ it holds that $u(y)\ge3/5$;
the fact that for all $z\in\R^p$ it holds that $\abs z\le(1+\abs z^2)^2$;
the triangle inequality}{
that for all $y=\blockparen{b,s}\in\mathfrak A$, $v=\blockparen{c,\lambda}\in\R^m\times\R$,
$j\in I$ with $b\in \mathfrak U$ it holds that
\begin{equation}\llabel{eq:lift-controlled}
 \begin{aligned}
 w_{\pi_j}(b,\upsilon_j(b))s\norm{Df_{\pi_j}(\upsilon_j(b))}\abs{D\theta_j(y)v}
 &\le\frac{\abs{D\tau_j(b)c}+(u(y))^{-1}\abs{\tau_j(b)}\abs{Du(y)v}}{(1+\abs{\tau_j(b)}^2)^2}\\
 &\le\abs{D(\zeta\circ\tau_j)(b)c}+2\abs{Du(y)v}\dott
 \end{aligned}
\end{equation}}
\argument{\cref{eq:lift-compact,eq:lift-sample};
the fact that for all $j\in I$ it holds that $\varphi_j=f_{\pi_j}\circ \upsilon_j$;
the chain rule; the product rule}{
that for all $y=\blockparen{b,s}\in\mathfrak A$, $v=\blockparen{c,\lambda}\in\R^m\times\R$,
$j\in I$ with $b\in \mathfrak U$ it holds that
\begin{equation}\llabel{eq:lift-pay-identity}
 A_{\pi_j,\upsilon_j(b)}\mathsf P_{b,s}v
 =sD\varphi_j(b)c-s^2Df_{\pi_j}(\upsilon_j(b))D\theta_j(y)v\dott
\end{equation}}
\argument{\cref{eq:lift-pay-identity,eq:lift-controlled,eq:lift-select,eq:lift-weight,eq:lift-norm};
the fact that for all $b\in \mathfrak U$ it holds that $Z(b)=\blockparen{\varphi_j(b),\zeta(\tau_j(b))}_{j=1}^p$;
the fact that $G\subseteq \mathfrak U$; the triangle inequality}{
that for all $y=\blockparen{b,s}\in\mathfrak A$, $v=\blockparen{c,\lambda}\in\R^m\times\R$
with $b\in G$ it holds that
\begin{equation}\llabel{eq:lift-paid}
 \abs{\mathsf L(y)v}=\abs{Y(b)\mathsf P_{b,s}v}
 \le 2p^{1/2}s\blockparen{\abs{DZ(b)c}+\abs{Du(y)v}}\dott
\end{equation}}
\argument{\cref{eq:lift-factor,eq:lift-paid};
the fact that $G\subseteq\mathfrak U\subseteq W$; the fact that $E\in C^1(\mathfrak U,\R^{p\times p})$;
the fact that $E$ and $Z$ are definable;
the fact that for all $\blockparen{b,s}\in \mathfrak U\times(0,\infty)$ it holds that
$\mathsf L(b,s)=E(b)\mathsf P_{b,s}$;
the fact that $Z$ is bounded;
the fact that $Z\in C^1(\mathfrak U,\R^{p(p+1)})$;
the fact that $2p^{1/2}\le\kappa$}{
that $\mathsf L|_{G\times(0,\infty)}\in C^1(G\times(0,\infty),\R^{p\times p})$,
that $E|_G$, $\mathsf L|_{G\times(0,\infty)}$, and $Z|_G$ are definable,
and that for all $y=\blockparen{b,s}\in\mathfrak A$, $v=\blockparen{c,\lambda}\in\R^m\times\R$
with $b\in G$ it holds that $\det E(b)>0$ and
$\abs{\mathsf L(y)v}\le\kappa s\blockparen{\abs{DZ(b)c}+\abs{Du(y)v}}$\dott}
\end{aproof}

\begin{athm}{lemma}{nri:rows}
Assume \cref{set:lift}, let $\mathcal M=\mathsf M\circ P$, let $\Lambda\in[1,\infty)$
satisfy for all $b\in W$ that
\begin{equation}\llabel{eq:lift-metric}
 \max\blockset{\norm{DP(b)},\norm{\mathcal M(b)},\norm{(g(b))^{-1}}}\le\Lambda
 \qquad\text{and}\qquad
 \norm{D\mathcal M(b)}\le\Lambda\weightchi(b),
\end{equation}
let $\sigma\in(\mathfrak I)^{d\times m}$, $\tau\in(\mathfrak I)^p$
satisfy for all $y=\blockparen{b,s}\in O$, $i\in\N\cap[1,d]$, $l\in D$, $j\in I$ that
\begin{equation}\llabel{eq:lift-entries}
 f_{\sigma_{il}}(y)=(DP(b))_{il}
 \qquad\text{and}\qquad
 f_{\tau_j}(y)=(\weightmap(y))_j,
\end{equation}
let $G\in\mathcal T$ be open, assume $G\subseteq W$,
let $E\in C^1(G,\R^{p\times p})$ satisfy for all $b\in G$ that $\det E(b)>0$,
let $\mathsf L\colon G\times(0,\infty)\to\R^{p\times p}$ satisfy for all
$\blockparen{b,s}\in G\times(0,\infty)$ that $\mathsf L(b,s)=E(b)\mathsf P_{b,s}$,
assume for all $y=\blockparen{b,s}\in\mathfrak A$, $v\in\R^p$, $i\in\mathfrak I$, $l\in D$
with $b\in G$ that
\begin{equation}\llabel{eq:lift-estimates}
 \norm{\mathsf L(y)}\le\kappa,\qquad
 a(b)\norm{\partial_l E(b)(E(b))^{-1}}\le K,\qquad\text{and}\qquad
 s\abs{Df_i(y)v}\le\kappa\abs{\mathsf L(y)v},
\end{equation}
let $\bar g\colon U\times(0,\infty)\to\R^{p\times p}$
satisfy for all $\blockparen{b,s}\in U\times(0,\infty)$ that
$\bar g(b,s)=\operatorname{diag}(g(b),1)$,
for every $j\in I$ let $H_j\colon G\times(0,\infty)\to\R^{1\times p}$
satisfy for all $y\in G\times(0,\infty)$ that $H_j(y)=\mathsf L_{j,\cdot}(y)$,
for every $j\in I$, $y\in G\times(0,\infty)$, $v\in\R^p$ let
$(\nabla H_j)^*(y)v\in\R^{1\times p}$ satisfy for all $z\in\R^p$ that
$((\nabla H_j)^*(y)v)z=(\nabla^{\bar g}_z H_j)(y)v$,
let $A=\Lambda^{1/2}\kappa$, and let
$\mathfrak K=(p\Lambda)^{1/2}\blockparen{1+m^{1/2}K+\Lambda^4\kappa^2((dm)^{1/2}+3p^{1/2}/\beta)}$ \cfload.
Then there exists an open $\mathfrak G\in\mathcal T$ with $\mathfrak G\subseteq G$ such that
for all $y=\blockparen{b,s}\in\mathfrak A$, $v=\blockparen{c,\lambda}\in\R^m\times\R$,
$z\in\R^p$, $j\in I$ with $b\in \mathfrak G$ and $z^{\mathsf T}\bar g(y)z\le1$ it holds that
\begin{equation}\llabel{nri:stable}
 \abs{H_j(y)z}\le A
 \qquad\text{and}\qquad
 \abs{\blockparen{s(\nabla H_j)^*(y)v+\lambda H_j(y)}z}
 \le\mathfrak K\max_{i\in I}\abs{H_i(y)v}\ifnocf.
\end{equation}
\cfout[.]
\end{athm}
\begin{aproof}
Throughout this proof let $\mathfrak G=\blockset{b\in G\colon a(b)<\abs b}$ \cfload.
\argument{\cref{lem:clearance.it:clear-ratio,lem:clearance.it:clear-family} of \cref{lem:clearance};
the assumption that $G\in\mathcal T$; the assumption that $G$ is open;
the fact that $a$ is continuous and definable; the assumption that $0\notin U$;
the fact that for all $y=\blockparen{b,s}\in\mathfrak A$ it holds that $s\le a(b)$;
the assumption that $\beta\in(0,1]$; the triangle inequality}{
that $\mathfrak G$ is open, that $\mathfrak G\in\mathcal T$, and that for all
$y=\blockparen{b,s}\in\mathfrak A$ with $b\in\mathfrak G$ it holds that
$\abs y\le2\abs b$ and $\weightchi(b)\le2\weightchi(y)$\dott}
In the following let $y=\blockparen{b,s}\in\mathfrak A$, $v=\blockparen{c,\lambda}\in\R^m\times\R$,
$z=\blockparen{w,\nu}\in\R^m\times\R$, $j\in I$ satisfy $b\in \mathfrak G$ and $z^{\mathsf T}\bar g(y)z\le1$ \cfload.
\argument{the fact that $M_b$ is symmetric and positive definite;
the fact that $\operatorname{rank}(DP(b))=m$;
the assumption that $g(b)=DP(b)^{\mathsf T}M_bDP(b)$}{
that $g(b)$ is symmetric and positive definite\dott}
\argument{\cref{eq:lift-metric,eq:lift-estimates};
the fact that $g(b)$ is symmetric and positive definite; the assumption that $\Lambda\ge1$;
the fact that $b\in G\subseteq W$; the fact that $H_j(y)=\mathsf L_{j,\cdot}(y)$;
the fact that $z^{\mathsf T}\bar g(y)z\le1$; the fact that $\bar g(y)=\operatorname{diag}(g(b),1)$;
the spectral theorem}{
that $\abs w\le\abs z\le\Lambda^{1/2}$ and $\abs{H_j(y)z}\le\kappa\Lambda^{1/2}=A$\dott}
\argument{the assumption that for all $\blockparen{b',s'}\in G\times(0,\infty)$ it holds that
$\mathsf L(b',s')=E(b')\mathsf P_{b',s'}$;
the fact that for all $\blockparen{b',s'}\in G\times(0,\infty)$ it holds that
$\mathsf P_{b',s'}v=\blockparen{s'c-\lambda b',\lambda}$;
the fact that $s\blockparen{\nu c-\lambda w,0}+\lambda\mathsf P_{b,s}z=\nu\mathsf P_{b,s}v$;
the product rule}{
that
\begin{equation}\llabel{eq:lift-cancel}
 sD\mathsf L(y)[z]v+\lambda\mathsf L(y)z
 =\blockparen{sDE(b)[w](E(b))^{-1}+\nu\mathrm{Id}_p}\mathsf L(y)v\dott
\end{equation}}
\argument{\cref{eq:lift-cancel,eq:lift-estimates};
the fact that $s\le a(b)$; the Cauchy--Schwarz inequality; the triangle inequality}{
that
\begin{equation}\llabel{eq:lift-ordinary}
 \abs{sDH_j(y)[z]v+\lambda H_j(y)z}\le(1+m^{1/2}K)\abs z\abs{\mathsf L(y)v}\dott
\end{equation}}
\argument{\cref{eq:lift-entries,eq:lift-estimates};
\cref{lem:weight.it:weight-speed} of \cref{lem:weight};
the assumption that $O$ is open; the fact that $y\in\mathfrak A\subseteq O$;
the fact that $\weightchi(b)\le2\weightchi(y)$;
the Cauchy--Schwarz inequality; the chain rule}{
that
\begin{equation}\llabel{eq:lift-test}
 s\norm{D(DP)(b)[c]}\le (dm)^{1/2}\kappa\abs{\mathsf L(y)v}\qquad
 \text{and}\qquad
 s\weightchi(b)\abs c\le 2s\abs{D\weightmap(y)v}/\beta
 \le 2p^{1/2}\kappa\abs{\mathsf L(y)v}/\beta\dott
\end{equation}}
In the following let $\Gamma\in\R^m$ satisfy for all $\xi\in\R^m$ that
\begin{equation}\llabel{eq:lift-christoffel}
 2\xi^{\mathsf T}g(b)\Gamma
 =\xi^{\mathsf T}Dg(b)[w]c+\xi^{\mathsf T}Dg(b)[c]w-w^{\mathsf T}Dg(b)[\xi]c\ifnocf.
\end{equation}
\cfload[.]
\argument{\cref{eq:lift-christoffel};
the assumption that $\mathcal M=\mathsf M\circ P$;
the assumption that for all $b'\in U$ it holds that
$g(b')=DP(b')^{\mathsf T}M_{b'}DP(b')$;
the fact that for all $b'\in U$ it holds that $M_{b'}=\mathcal M(b')$;
the fact that for all $b'\in U$ it holds that $\mathcal M(b')$ is symmetric;
the product rule; Schwarz's theorem}{
that for all $\xi\in\R^m$ it holds that
\begin{equation}\llabel{eq:lift-koszul}
 \begin{aligned}
 2\xi^{\mathsf T}g(b)\Gamma
 &=2(DP(b)\xi)^{\mathsf T}\mathcal M(b)D^2P(b)[w,c]
   +(DP(b)\xi)^{\mathsf T}D\mathcal M(b)[w]DP(b)c\\
 &\quad +(DP(b)\xi)^{\mathsf T}D\mathcal M(b)[c]DP(b)w
   -(DP(b)w)^{\mathsf T}D\mathcal M(b)[\xi]DP(b)c\dott
 \end{aligned}
\end{equation}}
\argument{\cref{eq:lift-koszul,eq:lift-metric,eq:lift-test};
the fact that $D^2P(b)[w,c]=D(DP)(b)[c]w$; the assumption that $\Lambda\ge1$;
the triangle inequality; the Cauchy--Schwarz inequality}{
that
\begin{equation}\llabel{eq:lift-correction}
 \begin{aligned}
 s\abs\Gamma
 &\le s\Lambda^4\abs w\blockparen{\norm{D(DP)(b)[c]}+3\weightchi(b)\abs c/2}\\
 &\le \Lambda^4\kappa\abs w\blockparen{(dm)^{1/2}+3p^{1/2}/\beta}\abs{\mathsf L(y)v}\dott
 \end{aligned}
\end{equation}}
\argument{\cref{eq:lift-christoffel};
the assumption that for all $\blockparen{b',s'}\in U\times(0,\infty)$ it holds that
$\bar g(b',s')=\operatorname{diag}(g(b'),1)$; the Koszul formula; the product rule}{
that $(\nabla^{\bar g}_z H_j)(y)v=DH_j(y)[z]v-H_j(y)\blockparen{\Gamma,0}$\dott}
\argument{the fact that $(\nabla^{\bar g}_z H_j)(y)v=DH_j(y)[z]v-H_j(y)\blockparen{\Gamma,0}$;
\cref{eq:lift-ordinary,eq:lift-correction,eq:lift-estimates};
the assumption that $((\nabla H_j)^*(y)v)z=(\nabla^{\bar g}_z H_j)(y)v$;
the fact that $\abs w\le\abs z\le\Lambda^{1/2}$;
the fact that $\abs{\mathsf L(y)v}\le p^{1/2}\max_{i\in I}\abs{H_i(y)v}$; the triangle inequality}{
that $\abs{\blockparen{s(\nabla H_j)^*(y)v+\lambda H_j(y)}z}\le\mathfrak K\max_{i\in I}\abs{H_i(y)v}$\dott}
\end{aproof}

\section{Separating energy levels on a spherical cap}\label{pre:cap}
\subsection{Scalar energy labels on a small spherical cap}\label{nri:cap:atlas}

\begin{athm}{setting}{set:cap}
Assume \cref{set:sphere}, let $\mathfrak C=K\times(0,1/4)$,
for every $\nu=\blockparen{w,b}\in\mathfrak C$ let
$\mathcal A_\nu=\blockset{z\in K\colon\abs{z-w}\le b}$,
for every $y\in\mathcal U$ let $\mathsf A_y=\blockset{z\in K\colon\blockparen{y,z}\in\mathfrak S}$,
for every $\nu\in\mathfrak C$, $y\in\mathcal U$ let $\mathcal B_{\nu,y}=\mathcal A_\nu\cap\mathsf A_y$
and let
\begin{equation}\llabel{eq:cap-range}
 \mathcal L_{\nu,y}=\blockset{E\in\R\colon\exists\,z\in\mathcal B_{\nu,y}\colon f(y,z)=E},
\end{equation}
let $\mathfrak L=\blockset{\blockparen{\nu,y,E}\in\mathfrak C\times\mathcal U\times\R\colon E\in\mathcal L_{\nu,y}}$,
for every $\blockparen{\nu,y,E}\in\mathfrak L$ let
\begin{equation}\llabel{eq:cap-level}
 \mathcal Z_{\nu,y,E}=\overline{\blockset[\Bigg]{\gamma\in\R^{m+1+2k}\colon
 \begin{gathered}
 \exists\,z\in\mathcal B_{\nu,y}\colon (f(y,z)=E)\\
 {}\land(\gamma=\blockparen{z,q(y,z),(a(y))^{-1}p(y,z)})
 \end{gathered}}},
\end{equation}
let $\mathsf V\colon\mathfrak S\to\R^{m+1}$ and $\mathcal M\colon\mathfrak S\to[0,\infty)$
satisfy for all $\blockparen{y,z}\in\mathfrak S$ that
\begin{equation}\llabel{eq:cap-metric}
 \mathsf V(y,z)=(\bar g(y))^{-1}q(y,z)\qquad\text{and}\qquad
 \mathcal M(y,z)=\mathsf V(y,z)^{\mathsf T}\bar g(y)\mathsf V(y,z)+(a(y))^{-2}\abs{p(y,z)}^2,
\end{equation}
let $\mathfrak z\in K$, $\varrho\in(0,1/4)$, let $\mathfrak c=\blockparen{\mathfrak z,\varrho}$,
let $\mathcal C=\mathcal A_{\mathfrak c}$,
for every $A\subseteq K$ and every $y\in\mathcal U$ let
$\mathcal E_A(y)=\blockset{E\in\R\colon\exists\,z\in A\cap\mathsf A_y\colon f(y,z)=E}$,
and for every $y\in\mathcal U$, $E\in\mathcal E_{\mathcal C}(y)$ let
$\mathcal K_{y,E}=\mathcal Z_{\mathfrak c,y,E}$ \cfload.
\end{athm}

\begin{athm}{lemma}{lem:cap-components}
Assume \cref{set:cap} \cfload.
Then there exist an open $O\in\mathcal T$, $l\in\N\cup\blockset{0}$,
definable $\alpha=\blockparen{\alpha_i}_{i=1}^l$, $\vartheta=\blockparen{\vartheta_i}_{i=1}^l\in C(O,\R^l)$,
and $\varsigma=\blockparen{\varsigma_i}_{i=1}^l$, $\tau=\blockparen{\tau_i}_{i=1}^l\in\blockset{0,1}^l$,
$\blockparen{I_i}_{i=1}^l\in((\Power{\R})^O)^l$,
$\blockparen{\gamma_i}_{i=1}^{\max\blockset{0,l-1}}\in(C(O,\R))^{\max\blockset{0,l-1}}$
with $O\subseteq\mathcal O$ such that the following statements hold:
\cfadd{definition:definable-function}%
\begin{enumerate}[label=(\roman*),ref=\roman*]
\item\llabel{it:cap-components}
It holds for all $y\in O$ that $\mathcal E_{\mathcal C}(y)=\bigcup_{i=1}^l I_i(y)$.
\item\llabel{it:cap-inclusions}
It holds for all $y\in O$, $i\in\N\cap(0,l+1)$ that $I_i(y)\ne\emptyset$,
$\alpha_i(y)\le\vartheta_i(y)$, and
\begin{equation}\llabel{eq:cap-inclusions}
 \begin{aligned}
 I_i(y)={}&(\alpha_i(y),\vartheta_i(y))
 \cup\blockset{E\in\R\colon(E=\alpha_i(y))\land(\varsigma_i=1)}\\
 &{}\cup\blockset{E\in\R\colon(E=\vartheta_i(y))\land(\tau_i=1)}.
 \end{aligned}
\end{equation}
\item\llabel{it:cap-missing}
It holds for all $i\in\N\cap(0,l)$, $y\in O$ that
$\vartheta_i(y)\le\alpha_{i+1}(y)$ and
$\gamma_i(y)=2^{-1}(\vartheta_i(y)+\alpha_{i+1}(y))\notin\mathcal E_{\mathcal C}(y)$.
\item\llabel{it:cap-index}
For every interval $\mathfrak I\subseteq Q^{-1}(O)$ with $\mathfrak I\ne\emptyset$ and $\omega(\mathfrak I)\subseteq\mathcal C$
there exists $i\in\N\cap(0,l+1)$ such that for all $t\in \mathfrak I$ it holds that
$\mathfrak e(t)\in I_i(Q(t))$.
\end{enumerate}
\cfout
\end{athm}
\begin{aproof}
\argument{the assumption that $\mathcal C=\mathcal A_{\mathfrak c}$;
the assumption that for all $y\in\mathcal U$ it holds that
$\mathcal B_{\mathfrak c,y}=\mathcal A_{\mathfrak c}\cap\mathsf A_y$;
\cref{eq:cap-range}}{
that for all $y\in\mathcal U$ it holds that $\mathcal E_{\mathcal C}(y)=\mathcal L_{\mathfrak c,y}$\dott}
\argument{\cref{eq:cap-range}; \cref{lem:sphere-field.it:sphere-data} of \cref{lem:sphere-field};
the fact that $\mathcal C$ is definable;
the fact that for all $y\in\mathcal U$ it holds that $\mathcal E_{\mathcal C}(y)=\mathcal L_{\mathfrak c,y}$}{
that $\blockset{\blockparen{y,E}\in\mathcal O\times\R\colon E\in\mathcal E_{\mathcal C}(y)}$ is definable
and that for all $y\in\mathcal O$ it holds that $\mathcal E_{\mathcal C}(y)$ is bounded\dott}
\argument{the fact that $\blockset{\blockparen{y,E}\in\mathcal O\times\R\colon E\in\mathcal E_{\mathcal C}(y)}$ is definable;
the fact that for all $y\in\mathcal O$ it holds that $\mathcal E_{\mathcal C}(y)$ is bounded;
the cylindrical cell decomposition theorem; the o-minimal dimension theorem;
\cref{lem:polar-type.it:polar-family} of \cref{lem:polar-type};
the fact that $\mathcal O\in\mathcal T$}{
that there exist an open $O\in\mathcal T$, $j\in\N\cup\blockset{0}$,
a definable $\theta=\blockparen{\theta_i}_{i=1}^j\in C(O,\R^j)$, $A\subseteq\N\cap(0,j+1)$, and $\mathfrak B\subseteq\N\cap(0,j)$
with $O\subseteq\mathcal O$ such that for all $y\in O$ it holds that $\forall\,i\in\N\cap(0,j)\colon\theta_i(y)<\theta_{i+1}(y)$ and
\begin{equation}\llabel{eq:cap-cells}
 \mathcal E_{\mathcal C}(y)=\bigcup_{i\in A}\blockset{\theta_i(y)}
 \cup\bigcup_{i\in \mathfrak B}(\theta_i(y),\theta_{i+1}(y))\dott
\end{equation}}
In the following let $R=\blockset{c\in\N\colon\exists\,i\in A\colon c=2i}\cup\blockset{c\in\N\colon\exists\,i\in \mathfrak B\colon c=2i+1}$
and let $l=\#\blockset{\iota\in R\colon \iota-1\notin R}$ \cfload.
\argument{the fact that $R\subseteq\blockset{i\in\N\colon 2\le i\le2j}$;
the fact that $l=\#\blockset{\iota\in R\colon\iota-1\notin R}$;
the fact that for all nonempty finite $\mathsf B\subseteq\N$ it holds that $\min\mathsf B,\max\mathsf B\in\mathsf B$}{
that there exist $\blockparen{\mathsf a_i}_{i=1}^l,\blockparen{\mathsf b_i}_{i=1}^l\in(\N\cap(0,j+1))^l$,
$\varsigma=\blockparen{\varsigma_i}_{i=1}^l$, $\tau=\blockparen{\tau_i}_{i=1}^l\in\blockset{0,1}^l$
such that
\begin{equation}\llabel{eq:cap-runs}
 R=\bigcup_{i=1}^l\blockset{\iota\in\N\colon 2\mathsf a_i+1-\varsigma_i\le\iota\le2\mathsf b_i-1+\tau_i},
\end{equation}
\begin{equation}\llabel{eq:cap-run-order}
 \forall\,i\in\N\cap(0,l+1)\colon 2\mathsf a_i+1-\varsigma_i\le2\mathsf b_i-1+\tau_i,
 \quad\text{and}\quad
 \forall\,i\in\N\cap(0,l)\colon 2\mathsf b_i+\tau_i<2\mathsf a_{i+1}+1-\varsigma_{i+1}\dott
\end{equation}}
In the following let $\alpha=\blockparen{\alpha_i}_{i=1}^l$, $\vartheta=\blockparen{\vartheta_i}_{i=1}^l\in C(O,\R^l)$
satisfy for all $i\in\N\cap(0,l+1)$ that $\alpha_i=\theta_{\mathsf a_i}$ and $\vartheta_i=\theta_{\mathsf b_i}$
and for every $i\in\N\cap(0,l+1)$ let $I_i\colon O\to\Power{\R}$ satisfy for all $y\in O$ that
\begin{equation}\llabel{eq:cap-run-image}
 \begin{aligned}
 I_i(y)={}&(\alpha_i(y),\vartheta_i(y))
 \cup\blockset{E\in\R\colon(E=\alpha_i(y))\land(\varsigma_i=1)}\\
 &{}\cup\blockset{E\in\R\colon(E=\vartheta_i(y))\land(\tau_i=1)}\ifnocf.
 \end{aligned}
\end{equation}
\cfload[.]
\argument{\cref{eq:cap-cells,eq:cap-runs,eq:cap-run-order,eq:cap-run-image};
the fact that for all $i\in\N\cap(0,l+1)$ it holds that $\alpha_i=\theta_{\mathsf a_i}$ and $\vartheta_i=\theta_{\mathsf b_i}$;
the fact that for all $i\in\N\cap(0,j+1)$ it holds that $(2i\in R)\iff(i\in A)$;
the fact that for all $i\in\N\cap(0,j)$ it holds that $(2i+1\in R)\iff(i\in\mathfrak B)$;
the fact that for all $y\in O$ it holds that $\forall\,i\in\N\cap(0,j)\colon\theta_i(y)<\theta_{i+1}(y)$;
the fact that $\theta$ is continuous and definable}{
that $\alpha$ and $\vartheta$ are continuous and definable and that for all $y\in O$ it holds that
\begin{equation}\llabel{eq:cap-blocks}
 \mathcal E_{\mathcal C}(y)=\bigcup_{i=1}^l I_i(y),
\end{equation}
\begin{equation}\llabel{eq:cap-component-edges}
 \forall\,i\in\N\cap(0,l+1)\colon
 \blockparen{\emptyset\ne I_i(y)\subseteq[\alpha_i(y),\vartheta_i(y)]}
 \land\blockparen{(\alpha_i(y),\vartheta_i(y))\subseteq I_i(y)},
\end{equation}
\begin{equation}\llabel{eq:cap-component-flags}
 \forall\,i\in\N\cap(0,l+1)\colon
 (\mathbf 1_{I_i(y)}(\alpha_i(y))=\varsigma_i)\land(\mathbf 1_{I_i(y)}(\vartheta_i(y))=\tau_i),
\end{equation}
\begin{equation}\llabel{eq:cap-component-gaps}
 \text{and}\qquad
 \forall\,i\in\N\cap(0,l)\colon
 (\vartheta_i(y)<\alpha_{i+1}(y))\lor
 \blockparen{(\vartheta_i(y)=\alpha_{i+1}(y))\land(\tau_i=\varsigma_{i+1}=0)}\dott
\end{equation}}
In the following for every $i\in\N\cap(0,l)$ let $\gamma_i=2^{-1}(\vartheta_i+\alpha_{i+1})$ \cfload.
\argument{\cref{eq:cap-component-edges,eq:cap-component-flags,eq:cap-component-gaps}; the fact that $\alpha$ and $\vartheta$ are continuous and definable;
the fact that for all $i\in\N\cap(0,l)$ it holds that $\gamma_i=2^{-1}(\vartheta_i+\alpha_{i+1})$}{
that for all $i\in\N\cap(0,l)$ it holds that $\gamma_i$ is continuous and definable
and that for all $y\in O$, $i\in\N\cap(0,l)$, $\iota\in\N\cap(0,l+1)$, $E\in I_{\iota}(y)$
it holds that $(E<\gamma_i(y))\iff(\iota\le i)$ and $E\ne\gamma_i(y)$\dott}
In the following let $\mathfrak I\subseteq Q^{-1}(O)$ be an interval, assume $\mathfrak I\ne\emptyset$,
assume $\omega(\mathfrak I)\subseteq\mathcal C$, and let $v\in \mathfrak I$ \cfload.
\argument{\cref{lem:sphere-field.it:sphere-path} of \cref{lem:sphere-field};
\cref{lem:sphere-field.it:sphere-data} of \cref{lem:sphere-field};
the assumption that $\omega(\mathfrak I)\subseteq\mathcal C$; \cref{eq:cap-range,eq:cap-blocks}}{
that $Q|_{\mathfrak I}$ and $\mathfrak e|_{\mathfrak I}$ are continuous and that for all $t\in \mathfrak I$
there exists $i\in\N\cap(0,l+1)$ such that $\mathfrak e(t)\in I_i(Q(t))$\dott}
\argument{the fact that for all $t\in \mathfrak I$ there exists $i\in\N\cap(0,l+1)$ such that
$\mathfrak e(t)\in I_i(Q(t))$;
the fact that for all $i\in\N\cap(0,l)$ it holds that $\mathfrak e|_{\mathfrak I}-\gamma_i\circ Q|_{\mathfrak I}$ is continuous;
the fact that for all $y\in O$, $i\in\N\cap(0,l)$, $\iota\in\N\cap(0,l+1)$, $E\in I_{\iota}(y)$
it holds that $(E<\gamma_i(y))\iff(\iota\le i)$ and $E\ne\gamma_i(y)$;
the fact that $v\in\mathfrak I$; the intermediate value theorem}{
that there exists $i\in\N\cap(0,l+1)$ with $\mathfrak e(v)\in I_i(Q(v))$
such that for all $t\in\mathfrak I$ it holds that $\mathfrak e(t)\in I_i(Q(t))$\dott}
\end{aproof}

\begin{athm}{lemma}{lem:cap-extension}
Let $\mathcal S$ be an o-minimal structure, let $j,l\in\N$, let $O\subseteq\R^j$ be open and definable,
let $b\in(0,\infty)$, $\varpi\in\blockset{0,b}$,
and let $G\in C^1(O\times(0,b),\R^l)$ be bounded and definable%
\cfadd{definition:o-minimal-structure}\cfadd{definition:definable-function} \cfload.
Then there exist an open definable $W\subseteq O$ and a definable $L\in C^2(W,\R^l)$
with $\dim(O\backslash W)<j$ such that for all $y\in W$ it holds that
\begin{equation}\llabel{eq:cap-extension}
 \limsup_{\blockparen{u,s}\to\blockparen{y,\varpi}}\abs{G(u,s)-L(y)}=0
 \qquad\text{and}\qquad
 \limsup_{s\to \varpi}\norm{D_yG(y,s)-DL(y)}=0\cfadd{def:dimension}\ifnocf.
\end{equation}
\cfout[.]
\end{athm}
\begin{aproof}
Throughout this proof let $\theta\colon(0,b)\to(0,b)$ satisfy for all $t\in(0,b)$
that $\theta(t)=\varpi+(1-2\varpi b^{-1})t$ \cfload.
\argument{the assumption that $G$ is bounded and definable;
the o-minimal monotonicity theorem}{
that there exists a definable $A\colon O\to\R^l$ such that for all $y\in O$ it holds that
$\limsup_{t\to0}\abs{G(y,\theta(t))-A(y)}=0$\dott}
In the following let $\Delta\colon O\to[0,\infty)$ satisfy for all $y\in O$ that
\begin{equation}\llabel{eq:cap-oscillation}
 \Delta(y)=\limsup_{\blockparen{u,s}\to\blockparen{y,\varpi}}\abs{G(u,s)-A(y)}\ifnocf.
\end{equation}
\cfload[.]
\argument{\cref{eq:cap-oscillation};
the assumption that $G$ is bounded and definable; the fact that $A$ is definable;
the fact that for all $y\in O$ it holds that $\limsup_{s\to \varpi}\abs{G(y,s)-A(y)}=0$;
the definable choice theorem}{
that $\Delta$ is definable and that there exists a definable $\tau\colon O\to(0,b)$
such that for all $u\in O$, $s\in(0,b)$ with $\Delta(u)>0$ and $\abs{s-\varpi}<\tau(u)$
it holds that $2\abs{G(u,s)-A(u)}<\Delta(u)$\dott}
\argument{the fact that $\Delta$, $\tau$, and $A$ are definable;
the assumption that $O$ is open and definable;
the fact that $\blockparen{G(y,\theta(t))}_{\blockparen{y,t}\in O\times(0,b)}$ is definable;
the fact that for all $y\in O$ it holds that $\limsup_{t\to0}\abs{G(y,\theta(t))-A(y)}=0$;
the definable $C^2$ cell decomposition theorem; \cref{nri:s2:diff}; the chain rule}{
that there exists an open definable $W\subseteq O$ with $\dim(O\backslash W)<j$
such that $A|_W\in C^2(W,\R^l)$, that $\Delta|_W$ and $\tau|_W$ are continuous,
and that $\forall\,y\in W\colon\limsup_{s\to \varpi}\norm{D_yG(y,s)-D(A|_W)(y)}=0$\dott}
\argument{the fact that $W$ is open; the fact that $A|_W$, $\Delta|_W$, and $\tau|_W$ are continuous;
the fact that for all $y\in W$ it holds that $\tau(y)>0$;
the fact that for all $u\in O$, $s\in(0,b)$ with $\Delta(u)>0$ and $\abs{s-\varpi}<\tau(u)$
it holds that $2\abs{G(u,s)-A(u)}<\Delta(u)$;
the triangle inequality; \cref{eq:cap-oscillation}}{
that for all $y\in W$ with $\Delta(y)>0$ it holds that
\begin{equation}\llabel{eq:cap-vanishing}
 2\Delta(y)\le\limsup_{u\to y}\blockparen{\Delta(u)+2\abs{A(u)-A(y)}}=\Delta(y)\dott
\end{equation}}
In the following let $L=A|_W$ \cfload.
\argument{\cref{eq:cap-vanishing,eq:cap-oscillation}; the fact that $\Delta(O)\subseteq[0,\infty)$;
the fact that $A$ is definable; the fact that $W$ is open and definable;
the fact that $A|_W\in C^2(W,\R^l)$;
the fact that for all $y\in W$ it holds that $\limsup_{s\to \varpi}\norm{D_yG(y,s)-D(A|_W)(y)}=0$}{
that $L$ is definable, that $L\in C^2(W,\R^l)$, and that for all $y\in W$ it holds that
$\limsup_{\blockparen{u,s}\to\blockparen{y,\varpi}}\abs{G(u,s)-L(y)}=0$
and $\limsup_{s\to \varpi}\norm{D_yG(y,s)-DL(y)}=0$\dott}
\end{aproof}

\begin{athm}{lemma}{lem:cap-atlas}
Assume \cref{set:cap}, let $\mathfrak n=m+1+2k$, and let
$\mathfrak q\colon\mathcal U\times\R^{\mathfrak n}\to[0,\infty)$,
$\mathfrak d\colon\mathcal U\times\R^{\mathfrak n}\to\R^{m+1+k}$, and
$\mathfrak p\colon\mathcal U\times\R^{\mathfrak n}\to\R^{\mathfrak n}$ satisfy for all $y\in\mathcal U$,
$\gamma=\blockparen{z,c,\iota}\in\R^k\times\R^{m+1}\times\R^k$ that
\begin{equation}\llabel{eq:cap-transform}
 \mathfrak q(y,\gamma)=c^{\mathsf T}(\bar g(y))^{-1}c+\abs{\iota}^2,\qquad
 \mathfrak d(y,\gamma)=\blockparen{(\bar g(y))^{-1}c,a(y)\iota},
\end{equation}
\begin{equation}\llabel{eq:cap-compactify}
 \text{and}\qquad
 \mathfrak p(y,\gamma)=\blockparen{z,(1+\abs{\mathfrak d(y,\gamma)}^2)^{-1/2}\mathfrak d(y,\gamma)}\ifnocf.
\end{equation}
\cfload[.]
Then there exist $\mathsf n\in\N$, a definable
$\mathfrak m=\blockparen{\widehat\sigma,\widehat q,\widehat A}\colon
\mathfrak L\to K\times\R^{m+1}\times\R^k$, and a definable
$S\colon\mathfrak L\to[0,1/4)$ such that for all $\nu=\blockparen{w,b}\in\mathfrak C$
there exist an open $O\in\mathcal T$, $j,l\in\N\cup\blockset{0}$, definable
$\alpha=\blockparen{\alpha_i}_{i=1}^j$, $\vartheta=\blockparen{\vartheta_i}_{i=1}^j\in C^2(O,\R^j)$,
a definable $\lambda=\blockparen{\lambda_i}_{i=1}^l\in C^2(O,\R^l)$, and
$\blockparen{\mathsf F_i}_{i=1}^j\in(C^2(O\times(0,b),\R))^j$
with $O\subseteq\mathcal O$ and $j+l\le\mathsf n$ such that the following statements hold:
\cfadd{definition:definable-function}%
\begin{enumerate}[label=(\roman*),ref=\roman*]
\item\llabel{it:cap-selected}
It holds for all $y\in\mathcal U$, $E\in\mathcal L_{\nu,y}$, $\gamma\in\mathcal Z_{\nu,y,E}$ that
$\mathfrak m(\nu,y,E)\in\mathcal Z_{\nu,y,E}$ and $\mathfrak q(y,\mathfrak m(\nu,y,E))\le\mathfrak q(y,\gamma)$.
\item\llabel{it:cap-atlas}
It holds for all $y\in O$ that
\begin{equation}\llabel{eq:cap-band-order}
 \forall\,i\in\N\cap(0,j+1)\colon\alpha_i(y)<\vartheta_i(y),\qquad
 \forall\,i\in\N\cap(0,j)\colon\vartheta_i(y)\le\alpha_{i+1}(y),
\end{equation}
\begin{equation}\llabel{eq:cap-isolated-order}
 \forall\,i\in\N\cap(0,l)\colon\lambda_i(y)<\lambda_{i+1}(y),\qquad \forall\,i\in\N\cap(0,l+1)\colon\lambda_i(y)\notin\bigcup_{\iota=1}^j(\alpha_{\iota}(y),\vartheta_{\iota}(y)),
\end{equation}
\begin{equation}\llabel{eq:cap-atlas}
 \text{and}\qquad
 \mathcal L_{\nu,y}=\bigcup_{i=1}^j(\alpha_i(y),\vartheta_i(y))
 \cup\bigcup_{i=1}^l\blockset{\lambda_i(y)}.
\end{equation}
\item\llabel{it:cap-coordinate}
It holds for all $i\in\N\cap(0,j+1)$, $y\in O$ that
$\mathsf F_i(y,\cdot)\colon(0,b)\to(\alpha_i(y),\vartheta_i(y))$ is strictly increasing and bijective
and that $\forall\,s\in(0,b)\colon S(\nu,y,\mathsf F_i(y,s))=s$.
\item\llabel{it:cap-smooth}
It holds for all $i\in\N\cap(0,j+1)$ that $\mathsf F_i$ is definable and that
$\blockparen{\mathfrak m(\nu,y,\mathsf F_i(y,s))}_{\blockparen{y,s}\in O\times(0,b)}
\in C^2(O\times(0,b),\R^{\mathfrak n})$.
\item\llabel{it:cap-monotone}
For all $i\in\N\cap(0,j+1)$ there exists $\varsigma\in\blockset{-1,1}^k$
such that for all $y\in O$, $E\in(\alpha_i(y),\vartheta_i(y))$ it holds that
$\varsigma^{\mathsf T}\partial_E\widehat\sigma(\nu,y,E)
=\sum_{\iota=1}^k\abs{(\partial_E\widehat\sigma(\nu,y,E))_\iota}$.
\item\llabel{it:cap-identities}
It holds for all $i\in\N\cap(0,j+1)$, $y\in O$, $s\in(0,b)$, $E\in\R$
and all $\theta\colon O\times(0,b)\to K$ with
$\theta=\blockparen{\widehat\sigma(\nu,u,\mathsf F_i(u,v))}_{\blockparen{u,v}\in O\times(0,b)}$
and $E=\mathsf F_i(y,s)$ that
\begin{equation}\llabel{eq:cap-angular-derivative}
 \abs{\partial_s\theta(y,s)}\le2k,\qquad
 0<\partial_s \mathsf F_i(y,s)=a(y)\widehat A(\nu,y,E)^{\mathsf T}\partial_s\theta(y,s),
\end{equation}
\begin{equation}\llabel{eq:cap-uniform}
 \text{and}\qquad
 \nabla_y \mathsf F_i(y,s)=\widehat q(\nu,y,E)+a(y)D_y\theta(y,s)^{\mathsf T}\widehat A(\nu,y,E).
\end{equation}
\item\llabel{it:cap-extensions}
For all $i\in\N\cap(0,j+1)$, $\varpi\in\blockset{0,b}$ and all
$G\colon O\times(0,b)\to\R^{1+\mathfrak n}$ with
\begin{equation}\llabel{eq:cap-extension-data}
 G=\blockparen{\blockparen{\mathsf F_i(y,s),\mathfrak p(y,\mathfrak m(\nu,y,\mathsf F_i(y,s)))}}_{\blockparen{y,s}\in O\times(0,b)}
\end{equation}
there exist an open $O'\in\mathcal T$ and a definable
$A\in C^2(O',\R^{1+\mathfrak n})$ with $O'\subseteq O$ such that for all $y\in O'$ it holds that
\begin{equation}\llabel{eq:cap-selected-limit}
 \limsup_{\blockparen{u,s}\to\blockparen{y,\varpi}}\abs{G(u,s)-A(y)}=0
 \qquad\text{and}\qquad
 \limsup_{s\to \varpi}\norm{D_yG(y,s)-DA(y)}=0.
\end{equation}
\end{enumerate}
\cfout
\end{athm}
\begin{aproof}
\argument{\cref{lem:sphere-field.it:sphere-data,lem:sphere-field.it:sphere-metric} of \cref{lem:sphere-field};
\cref{eq:sphere-gradients,eq:cap-range,eq:cap-level};
\cref{eq:cap-transform}; the fact that $\mathcal U$ is open and definable;
the fact that for all $\nu=\blockparen{w,b}\in\mathfrak C$ it holds that
$w\in\mathcal A_\nu$, that $\mathcal A_\nu$ is compact and definable, and that
$\forall\,z\in\mathcal A_\nu\colon(\abs z=1)\land(\Pi(z)=\mathrm{Id}_k-zz^{\mathsf T})$;
\cref{lem:level-choice}}{
that for all $\blockparen{\nu,y,E}\in\mathfrak L$ there exists a unique
$\gamma\in\mathcal Z_{\nu,y,E}$ such that for all $\gamma'\in\mathcal Z_{\nu,y,E}$ it holds that
$\blockparen{\mathfrak q(y,\gamma),\gamma}\preceq_{\rm lex}\blockparen{\mathfrak q(y,\gamma'),\gamma'}$\cfadd{def:profile-lex}\dott}
\argument{\cref{eq:cap-range,eq:cap-level,eq:sphere-gradients};
\cref{eq:cap-transform}; the fact that $f$, $a$, $\bar g$, and $\Pi$ are definable;
the fact that for all $\blockparen{\nu,y,E}\in\mathfrak L$ there exists a unique
$\gamma\in\mathcal Z_{\nu,y,E}$ such that for all $\gamma'\in\mathcal Z_{\nu,y,E}$ it holds that
$\blockparen{\mathfrak q(y,\gamma),\gamma}\preceq_{\rm lex}\blockparen{\mathfrak q(y,\gamma'),\gamma'}$}{
that $\mathfrak L$ is definable and that there exists a definable
$\mathfrak m=\blockparen{\widehat\sigma,\widehat q,\widehat A}\colon
\mathfrak L\to K\times\R^{m+1}\times\R^k$ such that for all
$\blockparen{\nu,y,E}\in\mathfrak L$, $\gamma\in\mathcal Z_{\nu,y,E}$ it holds that
\begin{equation}\llabel{eq:cap-selected}
 \mathfrak m(\nu,y,E)\in\mathcal Z_{\nu,y,E}
\end{equation}
\begin{equation}\llabel{eq:cap-lex}
 \text{and}\qquad
 \blockparen{\mathfrak q(y,\mathfrak m(\nu,y,E)),\mathfrak m(\nu,y,E)}
 \preceq_{\rm lex}\blockparen{\mathfrak q(y,\gamma),\gamma}\dott
\end{equation}}
In the following let $\mathfrak P=\mathfrak L\cap(\mathfrak C\times\mathcal O\times\R)$,
for every $W\subseteq\mathfrak C\times\mathcal O$ and every $\nu\in\mathfrak C$ let
$W_\nu=\blockset{y\in\mathcal O\colon\blockparen{\nu,y}\in W}$,
and for every $\mathfrak B\subseteq\mathfrak P$ and every $\nu\in\mathfrak C$ let
$\mathfrak B_\nu=\blockset{\blockparen{y,E}\in\mathcal O\times\R\colon\blockparen{\nu,y,E}\in\mathfrak B}$ \cfload.
\argument{\cref{eq:cap-range};
\cref{lem:sphere-field.it:sphere-data} of \cref{lem:sphere-field};
the fact that $\mathfrak C$, $\mathfrak L$, $\mathfrak m$, and $\mathcal O$ are definable;
the fact that $\mathfrak P=\mathfrak L\cap(\mathfrak C\times\mathcal O\times\R)$;
the fact that $\widehat\sigma(\mathfrak L)\subseteq K$; the fact that $K$ is bounded}{
that $\mathfrak P$ and $\mathfrak m|_{\mathfrak P}$ are definable,
that $\widehat\sigma|_{\mathfrak P}$ is bounded,
and that for all $\nu\in\mathfrak C$, $y\in\mathcal O$ it holds that
\begin{equation}\llabel{eq:cap-restricted-range}
 \mathcal L_{\nu,y}=\blockset{E\in\R\colon\blockparen{\nu,y,E}\in\mathfrak P}\subseteq f(D)\dott
\end{equation}}
\argument{\cref{eq:cap-restricted-range};
\cref{lem:polar-type.it:polar-family} of \cref{lem:polar-type};
the fact that $\mathcal O\in\mathcal T$; the fact that $\mathcal O$ is open and definable;
the fact that $\mathfrak C$, $\mathfrak P$, and $\mathfrak m|_{\mathfrak P}$ are definable;
the fact that $\mathfrak P\subseteq\mathfrak C\times\mathcal O\times\R$;
the fact that $\widehat\sigma|_{\mathfrak P}$ and $f$ are bounded; \cref{lem:band-cells}}{
that there exists $\mathcal V\subseteq\blockset{W\in\Power{\mathfrak C\times\mathcal O}\colon W\text{ is definable}}$
with $0<\#\mathcal V<\infty$, $\forall\,W,W'\in\mathcal V\colon(W\ne W')\implies(W\cap W'=\emptyset)$, and
$\forall\,\nu\in\mathfrak C\colon\dim(\mathcal O\backslash\bigcup_{W\in\mathcal V}W_\nu)<m+1$
such that for all $W\in\mathcal V$ there exist
$j_W,l_W\in\N\cup\blockset{0}$,
$\varsigma_W=\blockparen{\varsigma_{W,i}}_{i=1}^{j_W}\in(\blockset{-1,1}^k)^{j_W}$,
a definable $\alpha_W=\blockparen{\alpha_{W,i}}_{i=1}^{j_W}\colon W\to\R^{j_W}$,
a definable $\vartheta_W=\blockparen{\vartheta_{W,i}}_{i=1}^{j_W}\colon W\to\R^{j_W}$,
a definable $\lambda_W=\blockparen{\lambda_{W,i}}_{i=1}^{l_W}\colon W\to\R^{l_W}$,
a definable $\Lambda_W=\blockparen{\Lambda_{W,i}}_{i=1}^{j_W}\colon W\to(\R^k)^{j_W}$,
a definable $R_W=\blockparen{R_{W,i}}_{i=1}^{j_W}\colon W\to(\R^k)^{j_W}$, and
$\blockparen{\mathfrak D_{W,i}}_{i=1}^{j_W}\in(\Power{\mathfrak P})^{j_W}$
with $\forall\,\nu\in\mathfrak C\colon W_\nu=\operatorname{int}(W_\nu)$,
$\forall\,\nu\in\mathfrak C\colon\alpha_W(\nu,\cdot),\vartheta_W(\nu,\cdot)\in C^2(W_\nu,\R^{j_W})$,
$\forall\,\nu\in\mathfrak C\colon\lambda_W(\nu,\cdot)\in C^2(W_\nu,\R^{l_W})$, and
$\forall\,\nu\in\mathfrak C\colon\Lambda_W(\nu,\cdot),R_W(\nu,\cdot)\in C^2(W_\nu,(\R^k)^{j_W})$
such that for all $\nu\in\mathfrak C$ it holds that
\begin{equation}\llabel{eq:cap-intervals}
 \forall\,y\in W_\nu\colon
 \mathcal L_{\nu,y}=\bigcup_{i=1}^{j_W}(\alpha_{W,i}(\nu,y),\vartheta_{W,i}(\nu,y))
 \cup\bigcup_{i=1}^{l_W}\blockset{\lambda_{W,i}(\nu,y)},
\end{equation}
\begin{equation}\llabel{eq:cap-interval-length}
 \forall\,y\in W_\nu\ \forall\,i\in\N\cap(0,j_W+1)\colon\alpha_{W,i}(\nu,y)<\vartheta_{W,i}(\nu,y),
\end{equation}
\begin{equation}\llabel{eq:cap-ordered-bands}
 \forall\,y\in W_\nu\ \forall\,i\in\N\cap(0,j_W)\colon\vartheta_{W,i}(\nu,y)\le\alpha_{W,i+1}(\nu,y),
\end{equation}
\begin{equation}\llabel{eq:cap-ordered-cuts}
 \forall\,y\in W_\nu\ \forall\,i\in\N\cap(0,l_W)\colon\lambda_{W,i}(\nu,y)<\lambda_{W,i+1}(\nu,y),
\end{equation}
\begin{equation}\llabel{eq:cap-isolated-cuts}
 \forall\,y\in W_\nu\ \forall\,i\in\N\cap(0,l_W+1)\colon
 \lambda_{W,i}(\nu,y)\notin\bigcup_{\iota=1}^{j_W}(\alpha_{W,\iota}(\nu,y),\vartheta_{W,\iota}(\nu,y)),
\end{equation}
\begin{equation}\llabel{eq:cap-cells-domain}
 \begin{gathered}
 \forall\,i\in\N\cap(0,j_W+1)\colon\\
 (\mathfrak D_{W,i})_\nu=\blockset{\blockparen{y,E}\in W_\nu\times\R\colon\alpha_{W,i}(\nu,y)<E<\vartheta_{W,i}(\nu,y)},
 \end{gathered}
\end{equation}
\begin{equation}\llabel{eq:cap-cells-smooth}
 \forall\,i\in\N\cap(0,j_W+1)\colon
 \mathfrak m(\nu,\cdot,\cdot)|_{(\mathfrak D_{W,i})_\nu}
 \in C^2((\mathfrak D_{W,i})_\nu,\R^{\mathfrak n}),
\end{equation}
\begin{equation}\llabel{eq:cap-cells-sign}
 \begin{gathered}
 \forall\,i\in\N\cap(0,j_W+1)\ \forall\,\blockparen{y,E}\in(\mathfrak D_{W,i})_\nu\colon\\
 \varsigma_{W,i}^{\mathsf T}\partial_E\widehat\sigma(\nu,y,E)
 =\sum_{\iota=1}^k\abs{(\partial_E\widehat\sigma(\nu,y,E))_\iota},
 \end{gathered}
\end{equation}
\begin{equation}\llabel{eq:cap-cells-ends}
 \begin{gathered}
 \text{and}\qquad\forall\,i\in\N\cap(0,j_W+1)\ \forall\,y\in W_\nu\colon\\
 \limsup_{v\searrow\alpha_{W,i}(\nu,y)}\abs{\widehat\sigma(\nu,y,v)-\Lambda_{W,i}(\nu,y)}
 +\limsup_{v\nearrow\vartheta_{W,i}(\nu,y)}\abs{\widehat\sigma(\nu,y,v)-R_{W,i}(\nu,y)}=0\cfadd{def:dimension}\dott
 \end{gathered}
\end{equation}}
In the following let $\mathsf n=1+\max_{W\in\mathcal V}(j_W+l_W)$,
let $\mathfrak R=\bigcup_{W\in\mathcal V}\bigcup_{i=1}^{j_W}\mathfrak D_{W,i}$,
and let $u\colon\mathfrak R\to\R$ and $v\colon\mathfrak R\to\R$ satisfy for all $W\in\mathcal V$, $i\in\N\cap(0,j_W+1)$,
$\blockparen{\nu,y,E}\in\mathfrak D_{W,i}$ that
\begin{equation}\llabel{eq:cap-increment}
 u(\nu,y,E)=\varsigma_{W,i}^{\mathsf T}(\widehat\sigma(\nu,y,E)-\Lambda_{W,i}(\nu,y))
\end{equation}
\begin{equation}\llabel{eq:cap-span}
 \text{and}\qquad
 v(\nu,y,E)=\varsigma_{W,i}^{\mathsf T}(R_{W,i}(\nu,y)-\Lambda_{W,i}(\nu,y))\ifnocf.
\end{equation}
\cfload[.]
\argument{\cref{eq:cap-interval-length,eq:cap-ordered-bands,eq:cap-cells-domain,eq:cap-cells-smooth};
the fact that for all $W,W'\in\mathcal V$ with $W\ne W'$ it holds that $W\cap W'=\emptyset$;
the fact that for all $W\in\mathcal V$, $\nu\in\mathfrak C$ it holds that $W_\nu$ is open
and that $\alpha_W(\nu,\cdot)$ and $\vartheta_W(\nu,\cdot)$ are continuous;
the fact that $\#\mathcal V<\infty$;
the fact that for all $W\in\mathcal V$, $\nu\in\mathfrak C$ it holds that
$\Lambda_W(\nu,\cdot),R_W(\nu,\cdot)\in C^2(W_\nu,(\R^k)^{j_W})$;
the fact that for all $W\in\mathcal V$ it holds that $W$, $\alpha_W$, $\vartheta_W$, $\Lambda_W$, and $R_W$ are definable;
\cref{eq:cap-increment,eq:cap-span}; the fact that $\mathfrak m$ is definable}{
that $\mathfrak R$, $u$, and $v$ are definable and that for all $\nu\in\mathfrak C$
it holds that $\mathfrak R_\nu$ is open, that $u(\nu,\cdot,\cdot),v(\nu,\cdot,\cdot)\in C^2(\mathfrak R_\nu,\R)$,
that $\mathfrak m(\nu,\cdot,\cdot)|_{\mathfrak R_\nu}\in C^2(\mathfrak R_\nu,\R^{\mathfrak n})$,
and that $\partial_E v(\nu,\cdot,\cdot)=0$\dott}
\argument{\cref{eq:cap-selected,eq:cap-lex,eq:cap-intervals,eq:cap-cells-domain};
the fact that for all $\nu\in\mathfrak C$ it holds that $\mathfrak R_\nu$ is open and definable,
that $\mathfrak m(\nu,\cdot,\cdot)|_{\mathfrak R_\nu}\in C^2(\mathfrak R_\nu,\R^{\mathfrak n})$,
and that $\forall\,\blockparen{y,E}\in\mathfrak R_\nu\colon E\in\mathcal L_{\nu,y}$;
the fact that for all $\nu\in\mathfrak C$ it holds that
$\blockparen{y}_{\blockparen{y,E}\in\mathfrak R_\nu}$ and
$\blockparen{E}_{\blockparen{y,E}\in\mathfrak R_\nu}$ are continuously differentiable and definable;
\cref{lem:level-chain}}{
that for all $\blockparen{\nu,y,E}\in\mathfrak R$, $w'\in\R^{m+1}$, $r\in\R$ it holds that
\begin{equation}\llabel{eq:cap-level-differential}
 r=\widehat q(\nu,y,E)^{\mathsf T}w'
 +a(y)\widehat A(\nu,y,E)^{\mathsf T}
 \blockparen{D_y\widehat\sigma(\nu,y,E)w'+r\partial_E\widehat\sigma(\nu,y,E)}\dott
\end{equation}}
\argument{\cref{eq:cap-level-differential,eq:cap-cells-sign,eq:cap-increment};
the fact that $\blockparen{0,1}\in\R^{m+1}\times\R$;
the fact that for all $c=\blockparen{c_\iota}_{\iota=1}^k\in\R^k$ it holds that $\abs c\le\sum_{\iota=1}^k\abs{c_\iota}$}{
that for all $\blockparen{\nu,y,E}\in\mathfrak R$ it holds that
\begin{equation}\llabel{eq:cap-unit}
 a(y)\widehat A(\nu,y,E)^{\mathsf T}\partial_E\widehat\sigma(\nu,y,E)=1
 \qquad\text{and}\qquad
 0<\abs{\partial_E\widehat\sigma(\nu,y,E)}\le\partial_E u(\nu,y,E)\dott
\end{equation}}
\argument{\cref{eq:cap-unit,eq:cap-increment,eq:cap-span,eq:cap-cells-domain,eq:cap-cells-ends,eq:cap-selected,eq:cap-lex,eq:cap-level};
the fact that for all $\nu=\blockparen{w,b}\in\mathfrak C$ it holds that $\mathcal A_\nu$ is closed
and that $\operatorname{diam}(\mathcal A_\nu)\le2b$;
the fact that for all $W\in\mathcal V$, $i\in\N\cap(0,j_W+1)$ it holds that $\varsigma_{W,i}\in\blockset{-1,1}^k$;
the mean value theorem; the intermediate value theorem}{
that for all $W\in\mathcal V$, $i\in\N\cap(0,j_W+1)$, $\nu=\blockparen{w,b}\in\mathfrak C$,
$\blockparen{y,E}\in(\mathfrak D_{W,i})_\nu$ it holds that
$\Lambda_{W,i}(\nu,y),R_{W,i}(\nu,y)\in\mathcal A_\nu$, that $0<v(\nu,y,E)\le2kb$,
and that $u(\nu,y,\cdot)\colon(\alpha_{W,i}(\nu,y),\vartheta_{W,i}(\nu,y))\to(0,v(\nu,y,E))$
is strictly increasing and bijective\dott}
In the following let $S\colon\mathfrak L\to[0,1/4)$ satisfy
$S|_{\mathfrak L\backslash\mathfrak R}=0$ and
$\forall\,\blockparen{\blockparen{w,b},y,E}\in\mathfrak R\colon
 S(\blockparen{w,b},y,E)=b(v(\blockparen{w,b},y,E))^{-1}u(\blockparen{w,b},y,E)$
and let $\nu=\blockparen{w,b}\in\mathfrak C$ \cfload.
\argument{\cref{lem:polar-type.it:polar-family} of \cref{lem:polar-type};
the fact that $\mathcal O\in\mathcal T$; the fact that $\#\mathcal V<\infty$;
the fact that for all $W\in\mathcal V$ it holds that $W_\nu$ is open and definable;
the fact that $\dim(\mathcal O\backslash\bigcup_{W\in\mathcal V}W_\nu)<m+1$}{
that there exists $W\in\mathcal V$ such that $W_\nu\in\mathcal T$\dott}
In the following let $O=W_\nu$ \cfload.
\argument{\cref{eq:cap-intervals,eq:cap-interval-length,eq:cap-ordered-bands,eq:cap-ordered-cuts,eq:cap-isolated-cuts}; the fact that $\mathsf n=1+\max_{W'\in\mathcal V}(j_{W'}+l_{W'})$;
the fact that $W\in\mathcal V$;
the fact that $\mathfrak R$, $u$, $v$, and $\mathfrak L$ are definable;
the fact that $S|_{\mathfrak L\backslash\mathfrak R}=0$;
the fact that for all $\blockparen{\blockparen{w',b'},y,E}\in\mathfrak R$ it holds that
$S(\blockparen{w',b'},y,E)=b'(v(\blockparen{w',b'},y,E))^{-1}u(\blockparen{w',b'},y,E)$}{
that $j_W+l_W\le \mathsf n$ and that $S$ is definable\dott}
In the following let $i\in\N\cap(0,j_W+1)$ \cfload.
\argument{\cref{eq:cap-unit,eq:cap-interval-length,eq:cap-ordered-bands,eq:cap-cells-domain};
the fact that $O=W_\nu$; the fact that $O$ is open and definable;
the fact that $\alpha_W(\nu,\cdot),\vartheta_W(\nu,\cdot)\in C^2(O,\R^{j_W})$;
the fact that $(\mathfrak D_{W,i})_\nu$ is open and definable;
the fact that $\mathfrak R$, $u$, $v$, and $\mathfrak L$ are definable;
the fact that $u(\nu,\cdot,\cdot),v(\nu,\cdot,\cdot)\in C^2(\mathfrak R_\nu,\R)$;
the fact that $\partial_E v(\nu,\cdot,\cdot)=0$;
the fact that for all $\blockparen{y,E}\in(\mathfrak D_{W,i})_\nu$ it holds that
$0<v(\nu,y,E)\le2kb$, that $S(\nu,y,E)=b(v(\nu,y,E))^{-1}u(\nu,y,E)$,
and that $u(\nu,y,\cdot)\colon(\alpha_{W,i}(\nu,y),\vartheta_{W,i}(\nu,y))\to(0,v(\nu,y,E))$
is strictly increasing and bijective; the implicit function theorem}{
that there exists a definable $\mathsf F_i\in C^2(O\times(0,b),\R)$
such that for all $y\in O$, $s\in(0,b)$ it holds that
$\mathsf F_i(y,\cdot)\colon(0,b)\to(\alpha_{W,i}(\nu,y),\vartheta_{W,i}(\nu,y))$
is strictly increasing and bijective, that $S(\nu,y,\mathsf F_i(y,s))=s$, and that
\begin{equation}\llabel{eq:cap-inverse}
 0<b\,\partial_E u(\nu,y,\mathsf F_i(y,s))\partial_s \mathsf F_i(y,s)=v(\nu,y,\mathsf F_i(y,s))\le2kb\dott
\end{equation}}
In the following let $\theta=\blockparen{\widehat\sigma(\nu,y,\mathsf F_i(y,s))}_{\blockparen{y,s}\in O\times(0,b)}$ \cfload.
\argument{\cref{eq:cap-inverse,eq:cap-cells-smooth,eq:cap-cells-domain,eq:cap-unit};
the fact that $\mathsf F_i\in C^2(O\times(0,b),\R)$; the chain rule}{
that $\blockparen{\mathfrak m(\nu,y,\mathsf F_i(y,s))}_{\blockparen{y,s}\in O\times(0,b)}\in C^2(O\times(0,b),\R^{\mathfrak n})$
and that for all $y\in O$, $s\in(0,b)$ it holds that
$\abs{\partial_s\theta(y,s)}\le\partial_E u(\nu,y,\mathsf F_i(y,s))\partial_s \mathsf F_i(y,s)\le2k$\dott}
\argument{\cref{eq:cap-inverse,eq:cap-unit,eq:cap-selected,eq:cap-lex};
the fact that $O$ is open and definable;
the fact that $\blockparen{y}_{\blockparen{y,s}\in O\times(0,b)}$ is continuously differentiable and definable;
the fact that for all $y\in O$, $s\in(0,b)$ it holds that $\mathsf F_i(y,s)\in\mathcal L_{\nu,y}$;
the fact that $\mathsf F_i\in C^2(O\times(0,b),\R)$; the fact that $\mathsf F_i$ is definable;
the fact that $\blockparen{\mathfrak m(\nu,y,\mathsf F_i(y,s))}_{\blockparen{y,s}\in O\times(0,b)}
\in C^2(O\times(0,b),\R^{\mathfrak n})$; \cref{lem:level-chain}}{
that for all $y\in O$, $s\in(0,b)$, $E\in\R$ with $E=\mathsf F_i(y,s)$ it holds that
$0<\partial_s \mathsf F_i(y,s)=a(y)\widehat A(\nu,y,E)^{\mathsf T}\partial_s\theta(y,s)$ and
$\nabla_y \mathsf F_i(y,s)=\widehat q(\nu,y,E)+a(y)D_y\theta(y,s)^{\mathsf T}\widehat A(\nu,y,E)$\dott}
In the following let $\varpi\in\blockset{0,b}$
and let $G=\blockparen{\blockparen{\mathsf F_i(y,s),\mathfrak p(y,\mathfrak m(\nu,y,\mathsf F_i(y,s)))}}_{\blockparen{y,s}\in O\times(0,b)}$ \cfload.
\argument{\cref{eq:cap-transform,eq:cap-compactify,eq:cap-restricted-range,eq:cap-intervals};
\cref{lem:sphere-field.it:sphere-data,lem:sphere-field.it:sphere-metric} of \cref{lem:sphere-field};
the fact that $\mathfrak m$ and $\mathsf F_i$ are definable;
the fact that $\mathsf F_i\in C^2(O\times(0,b),\R)$;
the fact that for all $y\in O$, $s\in(0,b)$ it holds that $\mathsf F_i(y,s)\in\mathcal L_{\nu,y}$;
the fact that $\widehat\sigma(\mathfrak L)\subseteq K$;
the fact that $\blockparen{\mathfrak m(\nu,y,\mathsf F_i(y,s))}_{\blockparen{y,s}\in O\times(0,b)}
\in C^2(O\times(0,b),\R^{\mathfrak n})$; the chain rule}{
that $G$ is bounded and definable and that $G\in C^2(O\times(0,b),\R^{1+\mathfrak n})$\dott}
\argument{the fact that $G$ is bounded and definable; the fact that $G\in C^2(O\times(0,b),\R^{1+\mathfrak n})$;
the fact that $O$ is open and definable; the fact that $O\in\mathcal T$;
\cref{lem:cap-extension}; \cref{lem:polar-type.it:polar-family} of \cref{lem:polar-type}}{
that there exist an open $O'\in\mathcal T$ and a definable
$A\in C^2(O',\R^{1+\mathfrak n})$ with $O'\subseteq O$ such that for all $y\in O'$ it holds that
$\limsup_{\blockparen{u,s}\to\blockparen{y,\varpi}}\abs{G(u,s)-A(y)}=0$ and
$\limsup_{s\to \varpi}\norm{D_yG(y,s)-DA(y)}=0$\dott}
\end{aproof}

\begin{athm}{setting}{set:band}
Assume \cref{set:cap}, let $O\in\mathcal T$ be open, assume $O\subseteq\mathcal O$,
let $\mathcal H=O\times(0,\varrho)$,
let $\mathsf F\in C^2(\mathcal H,\R)$, $\sigma\in C^2(\mathcal H,\mathcal C)$,
$\widehat V_*\in C^2(\mathcal H,\R^{m+1})$, $\widehat p_*\in C^2(\mathcal H,\R^k)$ be definable,
let $\mathfrak m_*\colon\mathcal H\to[0,\infty)$ and
$\mathfrak h_*\colon\mathcal H\to\R^{m+1+k}$ satisfy for all $\blockparen{y,s}\in\mathcal H$ that
\begin{equation}\llabel{eq:cap-star}
 \mathfrak m_*(y,s)=\widehat V_*(y,s)^{\mathsf T}\bar g(y)\widehat V_*(y,s)+(a(y))^{-2}\abs{\widehat p_*(y,s)}^2
\end{equation}
\begin{equation}\llabel{eq:cap-compact-gradient}
 \text{and}\qquad
 \mathfrak h_*(y,s)=\blockparen{1+\abs{\blockparen{\widehat V_*(y,s),\widehat p_*(y,s)}}^2}^{-1/2}
 \blockparen{\widehat V_*(y,s),\widehat p_*(y,s)},
\end{equation}
for every $\varpi\in\blockset{0,\varrho}$ let $E_\varpi\in C^2(O,\R)$, $\Sigma_\varpi\in C^2(O,\mathcal C)$,
$\mathfrak h_\varpi\in C^2(O,\R^{m+1+k})$ be definable,
assume for all $y\in O$ that $E_0(y)<E_\varrho(y)$, that
$\mathsf F(y,\cdot)\colon(0,\varrho)\to(E_0(y),E_\varrho(y))$ is strictly increasing and bijective, and that
\begin{equation}\llabel{eq:cap-labels}
 (E_0(y),E_\varrho(y))\subseteq\mathcal E_{\mathcal C}(y),
\end{equation}
assume for all $\blockparen{y,s}\in\mathcal H$ that
\begin{equation}\llabel{eq:cap-closure}
 \blockparen{\sigma(y,s),\bar g(y)\widehat V_*(y,s),(a(y))^{-1}\widehat p_*(y,s)}
 \in\mathcal K_{y,\mathsf F(y,s)},
\end{equation}
assume for all $\blockparen{y,s}\in\mathcal H$, $z\in\mathcal B_{\mathfrak c,y}$ with $f(y,z)=\mathsf F(y,s)$ that
\begin{equation}\llabel{eq:cap-minimum}
 \mathfrak m_*(y,s)\le\mathcal M(y,z),
\end{equation}
assume for all $\blockparen{y,s}\in\mathcal H$ that
\begin{equation}\llabel{eq:cap-base-gradient}
 \nabla_y \mathsf F(y,s)=\bar g(y)\widehat V_*(y,s)+D_y\sigma(y,s)^{\mathsf T}\widehat p_*(y,s),
\end{equation}
\begin{equation}\llabel{nri:cap:selector}
 0<\partial_s \mathsf F(y,s)=\widehat p_*(y,s)^{\mathsf T}\partial_s\sigma(y,s),
 \qquad\text{and}\qquad
 \abs{\partial_s\sigma(y,s)}\le2k,
\end{equation}
assume for all $y\in O$, $\varpi\in\blockset{0,\varrho}$ that
\begin{equation}\llabel{eq:cap-joint}
 \limsup_{\blockparen{u,s}\to\blockparen{y,\varpi}}
 \abs{\blockparen{\mathsf F(u,s),\sigma(u,s),\mathfrak h_*(u,s)}
 -\blockparen{E_\varpi(y),\Sigma_\varpi(y),\mathfrak h_\varpi(y)}}=0
\end{equation}
\begin{equation}\llabel{eq:cap-differentiated}
 \text{and}\qquad
 \limsup_{s\to \varpi}\blockparen{\abs{\nabla_y \mathsf F(y,s)-\nabla E_\varpi(y)}
 +\norm{D_y\sigma(y,s)-D\Sigma_\varpi(y)}}=0,
\end{equation}
and for every $\varpi\in\blockset{0,\varrho}$ let $\widehat V_\varpi\colon O\to\R^{m+1}$, $\widehat p_\varpi\colon O\to\R^k$,
and $\mathfrak m_\varpi\colon O\to[0,\infty)$ satisfy for all $y\in O$ that
\begin{equation}\llabel{eq:cap-trace}
 \begin{gathered}
 \blockparen{\widehat V_\varpi(y),\widehat p_\varpi(y)}=
 \begin{cases}
 (1-\abs{\mathfrak h_\varpi(y)}^2)^{-1/2}\mathfrak h_\varpi(y)
      &\colon\abs{\mathfrak h_\varpi(y)}<1\\
 0 &\colon\abs{\mathfrak h_\varpi(y)}\ge1
 \end{cases}
 \end{gathered}
\end{equation}
\begin{equation}\llabel{eq:cap-end-norm}
 \text{and}\qquad
 \mathfrak m_\varpi(y)=\widehat V_\varpi(y)^{\mathsf T}\bar g(y)\widehat V_\varpi(y)+(a(y))^{-2}\abs{\widehat p_\varpi(y)}^2%
 \cfadd{lem:cap-atlas}\cfadd{definition:definable-function}\ifnocf.
\end{equation}
\cfload[.]
\end{athm}

\begin{athm}{lemma}{lem:cap-limits}
Assume \cref{set:band} and let $y\in O$, $\varpi\in\blockset{0,\varrho}$ \cfload.
Then the following statements hold:
\begin{enumerate}[label=(\roman*),ref=\roman*]
\item\llabel{it:cap-label-limit}
It holds for all $\blockparen{u_i,s_i}_{i\in\N}\in\mathcal H^\N$
with $\limsup_{i\to\infty}\abs{u_i-y}=0$ and $\limsup_{i\to\infty}\abs{\mathsf F(u_i,s_i)-E_\varpi(y)}=0$ that $\limsup_{i\to\infty}\abs{s_i-\varpi}=0$.
\item\llabel{it:cap-divergence}
It holds that $\abs{\mathfrak h_\varpi(y)}\le1$ and
$(\abs{\mathfrak h_\varpi(y)}=1)\implies
 \blockparen{\liminf_{\blockparen{u,s}\to\blockparen{y,\varpi}}\mathfrak m_*(u,s)=+\infty}$.
\item\llabel{it:cap-finite}
It holds that
\begin{equation}\llabel{eq:cap-finite}
 \begin{gathered}
 (\abs{\mathfrak h_\varpi(y)}<1)\implies\\
 \blockparen[\Big]{\limsup_{\blockparen{u,s}\to\blockparen{y,\varpi}}
 \abs{\blockparen{\widehat V_*(u,s),\widehat p_*(u,s),\mathfrak m_*(u,s)}
 -\blockparen{\widehat V_\varpi(y),\widehat p_\varpi(y),\mathfrak m_\varpi(y)}}=0}
 \end{gathered}
\end{equation}
\begin{equation}\llabel{eq:cap-endpoint}
 \text{and}\qquad
 (\abs{\mathfrak h_\varpi(y)}<1)\implies
 \blockparen{\nabla E_\varpi(y)=\bar g(y)\widehat V_\varpi(y)+D\Sigma_\varpi(y)^{\mathsf T}\widehat p_\varpi(y)}.
\end{equation}
\end{enumerate}
\cfout
\end{athm}
\begin{aproof}
Throughout this proof let $\varepsilon=1-2\varpi/\varrho$ \cfload.
\argument{the assumption that for all $u\in O$ it holds that
$\mathsf F(u,\cdot)\colon(0,\varrho)\to(E_0(u),E_\varrho(u))$ is strictly increasing and bijective;
the assumption that $\varpi\in\blockset{0,\varrho}$;
the fact that $\varepsilon=1-2\varpi/\varrho$}{
that for all $u\in O$, $s,t\in(0,\varrho)$ with $\abs{s-\varpi}\ge t$ it holds that
\begin{equation}\llabel{eq:cap-distance}
 \varepsilon(\mathsf F(u,s)-E_\varpi(u))\ge\varepsilon(\mathsf F(u,\varpi+\varepsilon t)-E_\varpi(u))>0\dott
\end{equation}}
\argument{\cref{eq:cap-distance};
the assumption that $\mathsf F$ and $E_\varpi$ are continuous;
the fact that for all $t\in(0,\varrho)$ it holds that $\varpi+\varepsilon t\in(0,\varrho)$}{
that for all $\blockparen{u_i,s_i}_{i\in\N}\in\mathcal H^\N$
with $\limsup_{i\to\infty}\abs{u_i-y}=0$ and $\limsup_{i\to\infty}\abs{\mathsf F(u_i,s_i)-E_\varpi(y)}=0$ it holds that
$\forall\,t\in(0,\varrho)\colon\#\blockset{i\in\N\colon\abs{s_i-\varpi}\ge t}<\infty$
and $\limsup_{i\to\infty}\abs{s_i-\varpi}=0$\dott}
\argument{\cref{eq:cap-star,eq:cap-compact-gradient,eq:cap-joint,eq:sphere-metric};
\cref{lem:sphere-field.it:sphere-metric} of \cref{lem:sphere-field};
the assumption that $O\subseteq\mathcal O$;
the fact that $H\ge1$; the spectral theorem}{
that $\abs{\mathfrak h_\varpi(y)}\le1$ and that for all $\blockparen{u,s}\in\mathcal H$ it holds that
\begin{equation}\llabel{eq:cap-recover}
 \abs{\mathfrak h_*(u,s)}<1,\qquad
 \blockparen{\widehat V_*(u,s),\widehat p_*(u,s)}
 =(1-\abs{\mathfrak h_*(u,s)}^2)^{-1/2}\mathfrak h_*(u,s),
\end{equation}
\begin{equation}\llabel{eq:cap-coercive}
 \text{and}\qquad
 H\mathfrak m_*(u,s)\ge(1-\abs{\mathfrak h_*(u,s)}^2)^{-1}\abs{\mathfrak h_*(u,s)}^2\dott
\end{equation}}
\argument{\cref{eq:cap-coercive,eq:cap-joint}; the fact that $H\in[1,\infty)$}{
that
\begin{equation}\llabel{eq:cap-blowup}
 (\abs{\mathfrak h_\varpi(y)}=1)\implies
 \blockparen[\Big]{\liminf_{\blockparen{u,s}\to\blockparen{y,\varpi}}\mathfrak m_*(u,s)=+\infty}\dott
\end{equation}}
In the following assume $\abs{\mathfrak h_\varpi(y)}<1$ \cfload.
\argument{\cref{eq:cap-recover,eq:cap-joint,eq:cap-trace};
the assumption that $\abs{\mathfrak h_\varpi(y)}<1$}{
that $\limsup_{\blockparen{u,s}\to\blockparen{y,\varpi}}
\abs{\blockparen{\widehat V_*(u,s),\widehat p_*(u,s)}-\blockparen{\widehat V_\varpi(y),\widehat p_\varpi(y)}}=0$\dott}
\argument{the fact that $\limsup_{\blockparen{u,s}\to\blockparen{y,\varpi}}
\abs{\blockparen{\widehat V_*(u,s),\widehat p_*(u,s)}-\blockparen{\widehat V_\varpi(y),\widehat p_\varpi(y)}}=0$;
\cref{lem:sphere-field.it:sphere-data} of \cref{lem:sphere-field};
the fact that $a(y)>0$; \cref{eq:cap-star,eq:cap-end-norm,eq:cap-differentiated,eq:cap-base-gradient}}{
that $\limsup_{\blockparen{u,s}\to\blockparen{y,\varpi}}\abs{\mathfrak m_*(u,s)-\mathfrak m_\varpi(y)}=0$
and $\nabla E_\varpi(y)=\bar g(y)\widehat V_\varpi(y)+D\Sigma_\varpi(y)^{\mathsf T}\widehat p_\varpi(y)$\dott}
\end{aproof}

\begin{athm}{setting}{set:cap-sections}
Assume \cref{set:band}, let $\mathfrak I\subseteq\N$ satisfy $\#\mathfrak I\in\N\cup\blockset{0}$,
for every $i\in\mathfrak I$ let $\alpha_i\in C^1(O,(0,\varrho))$ be definable,
let $\mathsf K_1=48(m+1)^{1/2}$, and let
$\Gamma\colon O\times(0,\varrho)\times\R^{m+1}\to[0,\infty)$ satisfy for all
$y=\blockparen{\xi,t}\in O$, $s\in(0,\varrho)$, $v=\blockparen{c,\lambda}\in\R^m\times\R$ that
\begin{equation}\llabel{eq:cap-derivatives}
 \Gamma(y,s,v)=\max\blockparen[\bigg]{\begin{gathered}
 \blockset{\norm{DN(\xi)[c]},\weightchi(y)\abs v,\abs{D_y\sigma(y,s)v}}\\
 {}\cup\blockset{\abs{D\Sigma_\varpi(y)v}\colon \varpi\in\blockset{0,\varrho}}
 \cup\blockset{\abs{D\alpha_i(y)v}\colon i\in\mathfrak I}
 \end{gathered}}\cfadd{definition:definable-function}\ifnocf.
\end{equation}
\cfload[.]
\end{athm}

\begin{athm}{lemma}{lem:cap-controls}
Assume \cref{set:cap-sections}, let $\zeta\in(0,\infty)$, and let $\ell=m+1$ \cfload.
Then there exist an open $O'\in\mathcal T$, $\nu\in\N$, and a bounded definable
$j=\blockparen{j_i}_{i=1}^\nu\in C^1(O',\R^\nu)$ with $O'\subseteq O$
such that for all open $W\subseteq U$ and all
$\mathfrak a\in C^1(W,(0,\infty))$, $u,\theta\in C^1(W\times(0,\infty),\R)$,
$\mathsf L\in C(W\times(0,\infty),\R^{\ell\times\ell})$,
$y\in O'\cap(W\times(0,\infty))$, $s\in(0,\varrho)$, $v\in\R^\ell$
with
\begin{equation}\llabel{eq:cap-division}
 3/5\le u(y)\le9/10,\qquad
 \forall\,\blockparen{\xi,t}\in W\times(0,\infty)\colon u(\xi,t)=(\mathfrak a(\xi))^{-1}t,
\end{equation}
\begin{equation}\llabel{eq:cap-normalized-radius}
 \forall\,w\in W\times(0,\infty)\colon\theta(w)=(1+(u(w))^2)^{-1/2}u(w),
\end{equation}
\begin{equation}\llabel{eq:cap-cover}
 \text{and}\qquad \forall\,b\in\R^\ell\colon
 a(y)\max\blockset[\bigg]{\abs{D\theta(y)b},\max_{i\in\N\cap[1,\nu]}\abs{Dj_i(y)b}}
 \le16\ell^{1/2}\abs{\mathsf L(y)b}
\end{equation}
the following statements hold:
\cfadd{definition:definable-function}%
\begin{enumerate}[label=(\roman*),ref=\roman*]
\item\llabel{it:cap-control}
It holds that
$a(y)\Gamma(y,s,v)\le\min\blockset{\zeta\abs v,\mathsf K_1\abs{\mathsf L(y)v}}$ and $a(y)\abs{Du(y)v}\le\mathsf K_1\abs{\mathsf L(y)v}$.
\item\llabel{it:cap-pairs}
It holds for all $z,w\in\mathsf A_y$ with $f(y,z)=f(y,w)$ that
\begin{equation}\llabel{nri:r3:connorm}
 \begin{aligned}
 &a(y)\abs{(\mathsf V(y,z)-\mathsf V(y,w))^{\mathsf T}\bar g(y)v}\\
 &\quad\le H^{-1}\blockparen{\abs{p(y,z)}+\abs{p(y,w)}}
 \min\blockset{\zeta\abs v,\mathsf K_1\abs{\mathsf L(y)v}}.
 \end{aligned}
\end{equation}
\item\llabel{it:cap-minimum-comparison}
It holds for all $z\in\mathcal B_{\mathfrak c,y}$ with $f(y,z)=\mathsf F(y,s)$ that
\begin{equation}\llabel{eq:cap-minimum-comparison}
 a(y)\abs{\mathsf V(y,z)-\widehat V_*(y,s)}
 \le\mathsf K_1\zeta\blockparen{\abs{p(y,z)}+\abs{\widehat p_*(y,s)}}
\end{equation}
\begin{equation}\llabel{eq:cap-minimum-covector}
 \text{and}\qquad a(y)\abs{(\mathsf V(y,z)-\widehat V_*(y,s))^{\mathsf T}\bar g(y)v}
 \le\mathsf K_1\blockparen{\abs{p(y,z)}+\abs{\widehat p_*(y,s)}}\abs{\mathsf L(y)v}.
\end{equation}
\end{enumerate}
\cfout
\end{athm}
\begin{aproof}
Throughout this proof for every $y\in O$ let
$\mathsf P_y=\blockset{\blockparen{z,w}\in(\mathsf A_y)^2\colon f(y,z)=f(y,w)}$,
let $\mathcal Q=\blockset{\blockparen{y,z,w}\in O\times K^2\colon\blockparen{z,w}\in\mathsf P_y}$,
let $\mathfrak p\colon\mathcal Q\to[0,\infty)$ and $\Delta\colon\mathcal Q\to\R^{1\times\ell}$
satisfy for all $\blockparen{y,z,w}\in\mathcal Q$ that
\begin{equation}\llabel{eq:cap-difference}
 \mathfrak p(y,z,w)=\abs{p(y,z)}+\abs{p(y,w)}
 \qquad\text{and}\qquad
 \Delta(y,z,w)=(q(y,z)-q(y,w))^{\mathsf T},
\end{equation}
and let
\begin{equation}\llabel{eq:cap-exceptional}
 \mathfrak X=\blockset[\big]{y\in O\colon
 \forall\,\tau\in(0,1)\ \exists\,\blockparen{z,w}\in\mathsf P_y\colon
 \tau\norm{\Delta(y,z,w)}>\mathfrak p(y,z,w)}\ifnocf.
\end{equation}
\cfload[.]
\argument{\cref{lem:polar-type.it:polar-family} of \cref{lem:polar-type};
\cref{lem:sphere-field.it:sphere-data} of \cref{lem:sphere-field};
\cref{eq:sphere-gradients,eq:cap-difference,eq:cap-exceptional};
the assumption that $O\in\mathcal T$; the assumption that $O$ is open;
the definable choice theorem}{
that $\mathcal T$ is a complete open family on $\mathcal U$\cfadd{def:base-family},
that $\mathcal Q$, $\mathfrak p$, $\Delta$, and $\mathfrak X$ are definable, and that there exists a definable
$\vartheta\colon\operatorname{int}(\mathfrak X)\times(0,1)\to K^2$
such that for all $\blockparen{y,\tau}\in\operatorname{int}(\mathfrak X)\times(0,1)$ it holds that
\begin{equation}\llabel{eq:cap-pair-choice}
 \blockparen{y,\vartheta(y,\tau)}\in\mathcal Q
 \qquad\text{and}\qquad
 \tau\norm{\Delta(y,\vartheta(y,\tau))}>\mathfrak p(y,\vartheta(y,\tau))\dott
\end{equation}}
\argument{\cref{lem:sphere-field.it:sphere-data} of \cref{lem:sphere-field};
\cref{eq:sphere-gradients,eq:cap-difference};
the fact that for all $\blockparen{y,z,w}\in\mathcal Q$ it holds that
$f(y,z)=f(y,w)$ and $\abs z=\abs w=1$;
the assumption that for all $z\in K$ it holds that $\Pi(z)=\mathrm{Id}_k-zz^{\mathsf T}$;
the chain rule; the product rule; the Cauchy--Schwarz inequality}{
that for all open $G\subseteq O$, all $\varphi=\blockparen{\varphi_1,\varphi_2}\colon G\to K^2$,
and all $y\in G$, $v\in\R^\ell$ with $\forall\,b\in G\colon\blockparen{b,\varphi(b)}\in\mathcal Q$
and with the property that $\varphi$ is differentiable at $y$ it holds that
\begin{equation}\llabel{eq:cap-pair-identity}
 \Delta(y,\varphi(y))v
 =p(y,\varphi_2(y))^{\mathsf T}D\varphi_2(y)v
   -p(y,\varphi_1(y))^{\mathsf T}D\varphi_1(y)v
\end{equation}
\begin{equation}\llabel{eq:cap-pair-chain}
 \text{and}\qquad \abs{\Delta(y,\varphi(y))v}\le\mathfrak p(y,\varphi(y))\abs{D\varphi(y)v}\dott
\end{equation}}
\argument{the o-minimal monotonicity theorem;
the fact that $\vartheta$ is bounded and definable}{
that there exists a definable $\Upsilon\colon\operatorname{int}(\mathfrak X)\to\R^{2k}$
such that for all $y\in\operatorname{int}(\mathfrak X)$ it holds that
$\limsup_{\tau\to0}\abs{\vartheta(y,\tau)-\Upsilon(y)}=0$\dott}
\argument{\cref{nri:s2:diff};
the fact that $\vartheta$ and $\Upsilon$ are definable;
the fact that for all $y\in\operatorname{int}(\mathfrak X)$ it holds that
$\limsup_{\tau\to0}\abs{\vartheta(y,\tau)-\Upsilon(y)}=0$}{
that there exists an open definable $G\subseteq\operatorname{int}(\mathfrak X)$
with $\dim(\operatorname{int}(\mathfrak X)\backslash G)<\ell$
such that for all $y\in G$ there exists $\varepsilon\in(0,1)$ such that
for all $\tau\in(0,\varepsilon)$ it holds that $\vartheta$ is differentiable at
$\blockparen{y,\tau}$ and that $\tau\norm{D_y\vartheta(y,\tau)}<1$\cfadd{def:dimension}\dott}
\argument{\cref{eq:cap-pair-choice,eq:cap-pair-chain};
the fact that $G\subseteq\operatorname{int}(\mathfrak X)$}{
that for all $y\in G$, $\tau\in(0,1)$ with the property that $\vartheta$ is differentiable at
$\blockparen{y,\tau}$ it holds that
\begin{equation}\llabel{eq:cap-pair-contradiction}
 \mathfrak p(y,\vartheta(y,\tau))<\tau\norm{\Delta(y,\vartheta(y,\tau))}
 \le\tau\mathfrak p(y,\vartheta(y,\tau))\norm{D_y\vartheta(y,\tau)}\dott
\end{equation}}
\argument{\cref{eq:cap-pair-contradiction};
the fact that for all $y\in G$ there exists $\varepsilon\in(0,1)$ such that
for all $\tau\in(0,\varepsilon)$ it holds that $\vartheta$ is differentiable at
$\blockparen{y,\tau}$ and that $\tau\norm{D_y\vartheta(y,\tau)}<1$;
the fact that for all $\blockparen{y,z,w}\in\mathcal Q$ it holds that $\mathfrak p(y,z,w)\ge0$}{
that $G=\emptyset$\dott}
\argument{the fact that $G=\emptyset$;
the fact that $\dim(\operatorname{int}(\mathfrak X)\backslash G)<\ell$;
the fact that $\mathfrak X$ is definable; the o-minimal dimension theorem;
the fact that $\mathcal T$ is a complete open family on $\mathcal U$;
the assumption that $O\in\mathcal T$;
\cref{eq:cap-exceptional}}{
that $O\backslash\mathfrak X\in\mathcal T$ and that for all $y\in O\backslash\mathfrak X$
there exists $b\in(1,\infty)$ such that for all $\blockparen{z,w}\in\mathsf P_y$ it holds that
\begin{equation}\llabel{eq:cap-pair-bounded}
 \norm{\Delta(y,z,w)}\le b\mathfrak p(y,z,w)\dott
\end{equation}}
In the following for every $y\in O\backslash\mathfrak X$ let
\begin{equation}\llabel{eq:cap-pair-rows}
 \mathsf R_y=\blockset[\big]{R\in\R^{1\times\ell}\colon
 \exists\,\blockparen{z,w}\in\mathsf P_y\colon
 (\mathfrak p(y,z,w)>0)\land
 (\mathfrak p(y,z,w)R=\Delta(y,z,w))}\ifnocf.
\end{equation}
\cfload[.]
\argument{\cref{eq:cap-pair-rows,eq:cap-pair-bounded};
the fact that $O\backslash\mathfrak X\in\mathcal T$;
the fact that $\mathcal T$ is a complete open family on $\mathcal U$;
the fact that $\mathcal Q$, $\mathfrak p$, and $\Delta$ are definable;
the fact that for all $y\in O\backslash\mathfrak X$ it holds that
$\dim(\operatorname{span}\mathsf R_y)\in\N\cap[1,\ell]\cup\blockset{0}$}{
that there exist $\mathfrak r\in\N\cap[1,\ell]\cup\blockset{0}$, $\mathfrak V\in\mathcal T$
with $\mathfrak V\subseteq O\backslash\mathfrak X$ such that for all $y\in\mathfrak V$
it holds that $\mathsf R_y$ is bounded and that $\dim(\operatorname{span}\mathsf R_y)=\mathfrak r$\dott}
\argument{\cref{eq:cap-pair-rows,eq:cap-pair-bounded};
the fact that $\mathfrak V\subseteq O\backslash\mathfrak X$;
the fact that for all $y\in\mathfrak V$ it holds that $\dim(\operatorname{span}\mathsf R_y)=\mathfrak r$}{
that for all $\blockparen{y,z,w}\in\mathcal Q$ with $y\in\mathfrak V$ it holds that
\begin{equation}\llabel{eq:cap-zero-rows}
 \blockparen{(\mathfrak p(y,z,w)=0)\lor(\mathfrak r=0)}
 \implies\blockparen{\Delta(y,z,w)=0}
\end{equation}
and that for all $\blockparen{y,z,w}\in\mathcal Q$ with $y\in\mathfrak V$
and $\mathfrak p(y,z,w)>0$ it holds that
$(\mathfrak p(y,z,w))^{-1}\Delta(y,z,w)\in\mathsf R_y$\dott}
In the following let $I=\N\cap(0,\mathfrak r+1)$ and for every $\Theta\in\R^{\mathfrak r\times\ell}$
let $\Lambda(\Theta)=(\det(\Theta\Theta^{\mathsf T}))^{1/2}$\cfadd{def:point}\cfadd{def:dimension} \cfload.
\argument{\cref{eq:cap-pair-rows};
the fact that for all $y\in\mathfrak V$ it holds that $\mathsf R_y$ is bounded and that
$\dim(\operatorname{span}\mathsf R_y)=\mathfrak r$;
the fact that $\mathfrak V\in\mathcal T$;
the fact that $\mathcal T$ is a complete open family on $\mathcal U$;
the fact that $\mathcal Q$, $\mathfrak p$, and $\Delta$ are definable;
the fact that for all $B'\in\R^{0\times0}$ it holds that $\det B'=1$;
the Gram determinant formula; the definable choice theorem; the definable $C^1$ cell decomposition theorem}{
that there exist an open $\mathfrak G\in\mathcal T$,
$A=\blockparen{A_i}_{i=1}^{\mathfrak r}\colon\mathfrak G\to\R^{\mathfrak r\times\ell}$,
and definable $\gamma_i\in C^1(\mathfrak G,K^2)$, $i\in I$,
with $\mathfrak G\subseteq\mathfrak V$ such that for all $y\in\mathfrak G$ it holds that
\begin{equation}\llabel{eq:cap-pair-volume}
 A(y)\in(\mathsf R_y)^{\mathfrak r},\qquad
 2\Lambda(A(y))\ge\sup_{R\in(\mathsf R_y)^{\mathfrak r}}\Lambda(R)>0,
\end{equation}
\begin{equation}\llabel{eq:cap-realizing-pairs}
 \text{and}\qquad
 \forall\,i\in I\colon(\blockparen{y,\gamma_i(y)}\in\mathcal Q)\land
 (\mathfrak p(y,\gamma_i(y))>0)\land(\mathfrak p(y,\gamma_i(y))A_i(y)=\Delta(y,\gamma_i(y)))\dott
\end{equation}}
In the following for every $y\in\mathfrak G$, $i\in I$, $R\in\mathsf R_y$ let
$\Xi_{y,i,R}\in\R^{\mathfrak r\times\ell}$ satisfy for all $l\in I$ that
$(\Xi_{y,i,R})_{l,\cdot}=\mathbf 1_{\blockset{i}}(l)R+(1-\mathbf 1_{\blockset{i}}(l))A_l(y)$ \cfload.
\argument{\cref{eq:cap-pair-volume};
the fact that for all $y\in\mathfrak G$ it holds that $\dim(\operatorname{span}\mathsf R_y)=\mathfrak r$;
the fact that for all $y\in\mathfrak G$, $i\in I$, $R\in\mathsf R_y$, $l\in I$ it holds that
$(\Xi_{y,i,R})_{l,\cdot}=\mathbf 1_{\blockset{i}}(l)R+(1-\mathbf 1_{\blockset{i}}(l))A_l(y)$;
the determinant product formula; the Laplace expansion of the determinant}{
that for all $y\in\mathfrak G$, $R\in\mathsf R_y$ there exists $\lambda\in\R^{\mathfrak r}$
with $R=\lambda^{\mathsf T}A(y)$ such that for all $i\in I$ it holds that
\begin{equation}\llabel{eq:cap-row-replace}
 \abs{\lambda_i}\Lambda(A(y))=\Lambda(\Xi_{y,i,R})\le2\Lambda(A(y))\dott
\end{equation}}
\argument{\cref{eq:cap-pair-volume,eq:cap-row-replace,eq:cap-zero-rows};
the fact that $\mathfrak G\subseteq\mathfrak V$;
the fact that for all $\blockparen{y,z,w}\in\mathcal Q$ with $y\in\mathfrak V$
and $\mathfrak p(y,z,w)>0$ it holds that $(\mathfrak p(y,z,w))^{-1}\Delta(y,z,w)\in\mathsf R_y$;
the fact that for all $\blockparen{y,z,w}\in\mathcal Q$ it holds that $\mathfrak p(y,z,w)\ge0$;
the fact that $0\in[-2,2]^{\mathfrak r}$}{
that for all $\blockparen{y,z,w}\in\mathcal Q$ with $y\in\mathfrak G$
there exists $\lambda\in[-2,2]^{\mathfrak r}$ such that
\begin{equation}\llabel{eq:cap-row-coefficients}
 \Delta(y,z,w)=\mathfrak p(y,z,w)\lambda^{\mathsf T}A(y)\dott
\end{equation}}
\argument{\cref{eq:cap-realizing-pairs,eq:cap-pair-chain,eq:cap-row-coefficients};
the fact that $\mathfrak G$ is open;
the fact that for all $i\in I$ it holds that $\gamma_i\in C^1(\mathfrak G,K^2)$;
the triangle inequality}{
that for all $\blockparen{y,z,w}\in\mathcal Q$, $v\in\R^\ell$ with $y\in\mathfrak G$ it holds that
\begin{equation}\llabel{eq:cap-pair-estimate}
 \abs{\Delta(y,z,w)v}\le2\mathfrak p(y,z,w)\sum_{i=1}^{\mathfrak r}\abs{D\gamma_i(y)v}\dott
\end{equation}}
\argument{\cref{nri:cap:selector};
the assumption that $\sigma\in C^2(\mathcal H,\mathcal C)$;
the assumption that $\sigma$ is definable;
the fact that $\mathcal C\subseteq K$; the fact that $K$ is bounded;
the fact that $\mathfrak G\subseteq O$; the fact that $\mathfrak G$ is open and definable}{
that $\sigma|_{\mathfrak G\times(0,\varrho)}$ is bounded and definable,
that $\sigma|_{\mathfrak G\times(0,\varrho)}\in C^1(\mathfrak G\times(0,\varrho),\R^k)$,
and that for all $y\in\mathfrak G$, $s\in(0,\varrho)$ it holds that
$\abs{\partial_s\sigma(y,s)}\le2k$\dott}
\argument{the fact that $\mathfrak G$ is open and definable;
the fact that $\blockset{G'\in\mathcal T\colon G'\subseteq\mathfrak G}$ is a complete open family on $\mathfrak G$;
the assumption that $\varrho\in(0,1/4)$; the fact that $2k\ge1$;
the fact that $\sigma|_{\mathfrak G\times(0,\varrho)}$ is bounded and definable;
the fact that $\sigma|_{\mathfrak G\times(0,\varrho)}\in C^1(\mathfrak G\times(0,\varrho),\R^k)$;
the fact that for all $y\in\mathfrak G$, $s\in(0,\varrho)$ it holds that $\abs{\partial_s\sigma(y,s)}\le2k$;
\cref{lem:rows}}{
that there exist an open $\mathfrak O\in\mathcal T$, $\iota\in\N$, and a bounded definable
$\phi\in C^2(\mathfrak O,\R^\iota)$ with $\mathfrak O\subseteq\mathfrak G$ such that
for all $y\in\mathfrak O$, $s\in(0,\varrho)$, $v\in\R^\ell$ it holds that
\begin{equation}\llabel{eq:cap-band-rows}
 \abs{D_y\sigma(y,s)v}\le8\ell k^{3/2}\abs{D\phi(y)v}\dott
\end{equation}}
In the following let $\nu=dk+\ell+\iota+2k+\#\mathfrak I+2k\mathfrak r$ and let
$\mathfrak j=\blockparen{\mathfrak j_i}_{i=1}^\nu\colon\mathfrak O\to\R^\nu$
satisfy for all $y\in\mathfrak O$ that
\begin{equation}\llabel{eq:cap-observations}
 \mathfrak j(y)=\nu^{1/2}\blockparen[\bigg]{\begin{gathered}
 \beta^{-1}\psi(y),8\ell k^{3/2}\phi(y),\Sigma_0(y),\Sigma_\varrho(y),\\
 \blockparen{\alpha_i(y)}_{i\in\mathfrak I},
 2H\ell^{1/2}\blockparen{\gamma_i(y)}_{i=1}^{\mathfrak r}
 \end{gathered}}\ifnocf.
\end{equation}
\cfload[.]
\argument{\cref{eq:cap-observations};
\cref{lem:sphere-field.it:sphere-data} of \cref{lem:sphere-field};
the fact that $\mathfrak O\subseteq O\subseteq\mathcal O$;
the fact that $\phi$ is bounded and definable; the fact that $\phi\in C^2(\mathfrak O,\R^\iota)$;
the fact that for all $i\in I$ it holds that $\gamma_i$ is definable and that $\gamma_i\in C^1(\mathfrak G,K^2)$;
the assumption that for all $\varpi\in\blockset{0,\varrho}$ it holds that $\Sigma_\varpi$ is definable and that
$\Sigma_\varpi\in C^2(O,\mathcal C)$;
the assumption that for all $i\in\mathfrak I$ it holds that $\alpha_i$ is definable and that $\alpha_i\in C^1(O,(0,\varrho))$;
the fact that $\mathcal C$ and $K$ are bounded; the assumption that $\#\mathfrak I\in\N\cup\blockset{0}$}{
that $\mathfrak j\in C^1(\mathfrak O,\R^\nu)$ and that $\mathfrak j$ is bounded and definable\dott}
\argument{\cref{eq:cap-derivatives,eq:cap-observations,eq:cap-band-rows,eq:sphere-metric};
\cref{lem:weight.it:weight-speed} of \cref{lem:weight};
the assumption that $\beta\in\mathbb Q\cap(0,1]$; the fact that $0\notin\mathcal U$;
the fact that $\mathfrak r\le\ell$; the Cauchy--Schwarz inequality;
the fact that for all $R\in\R^{d\times k}$ it holds that $\norm R^2\le\sum_{i=1}^d\sum_{l=1}^k(R_{il})^2$}{
that for all $y\in\mathfrak O$, $s\in(0,\varrho)$, $v\in\R^\ell$ it holds that
\begin{equation}\llabel{eq:cap-observed}
 \max\blockset[\bigg]{\Gamma(y,s,v),2H\sum_{i=1}^{\mathfrak r}\abs{D\gamma_i(y)v}}
 \le\nu^{-1/2}\abs{D\mathfrak j(y)v}
 \le\max_{i\in\N\cap[1,\nu]}\abs{D\mathfrak j_i(y)v}\dott
\end{equation}}
In the following for every $i\in\N\cap[1,\nu]$ let
$\mathsf E_i=\blockset{y\in\mathfrak O\colon a(y)\norm{D\mathfrak j_i(y)}<\zeta}$ \cfload.
\argument{the fact that $\mathfrak j\in C^1(\mathfrak O,\R^\nu)$;
the fact that $\mathfrak j$ is bounded and definable}{
that for all $i\in\N\cap[1,\nu]$ it holds that $\mathfrak j_i\in C^1(\mathfrak O,\R)$
and that $\mathfrak j_i$ is bounded and definable\dott}
\argument{\cref{lem:polar-type.it:polar-gradient} of \cref{lem:polar-type};
\cref{eq:sphere-metric}; the fact that $\mathcal T$ is a complete open family on $\mathcal U$;
the fact that $\mathfrak O\in\mathcal T$; the fact that $\mathfrak O$ is open;
the fact that for all $i\in\N\cap[1,\nu]$ it holds that $\mathfrak j_i\in C^1(\mathfrak O,\R)$
and that $\mathfrak j_i$ is bounded and definable;
the assumption that $\zeta>0$}{
that for all $i\in\N\cap[1,\nu]$ there exists $V\in\mathcal T$ with $V\subseteq\mathfrak O$
such that for all $y\in V$ it holds that
$a(y)\norm{D\mathfrak j_i(y)}\le\zeta/2$\cfadd{def:uniform}\dott}
\argument{the fact that $\mathcal T$ is a complete open family on $\mathcal U$;
the fact that $\mathfrak O$ is open and definable;
the fact that $a$ and $D\mathfrak j$ are continuous and definable;
the fact that for all $i\in\N\cap[1,\nu]$ it holds that
$\mathsf E_i=\blockset{y\in\mathfrak O\colon a(y)\norm{D\mathfrak j_i(y)}<\zeta}$;
the fact that for all $i\in\N\cap[1,\nu]$ there exists $V\in\mathcal T$ with $V\subseteq\mathfrak O$
such that for all $y\in V$ it holds that $a(y)\norm{D\mathfrak j_i(y)}\le\zeta/2$;
the fact that $\zeta/2<\zeta$}{
that for all $i\in\N\cap[1,\nu]$ it holds that $\mathsf E_i\in\mathcal T$
and that $\mathsf E_i$ is open\dott}
In the following let $O'=\bigcap_{i=1}^\nu\mathsf E_i$ \cfload.
\argument{the fact that $\mathcal T$ is a complete open family on $\mathcal U$;
the fact that $\nu\in\N$; the fact that $O'=\bigcap_{i=1}^\nu\mathsf E_i$;
the fact that for all $i\in\N\cap[1,\nu]$ it holds that $\mathsf E_i\in\mathcal T$,
that $\mathsf E_i$ is open, and that $\mathsf E_i=\blockset{y\in\mathfrak O\colon a(y)\norm{D\mathfrak j_i(y)}<\zeta}$}{
that $O'$ is open, that $O'\in\mathcal T$, that $O'\subseteq\mathfrak O$,
and that for all $y\in O'$ it holds that
\begin{equation}\llabel{eq:cap-small-j}
 a(y)\max_{i\in\N\cap[1,\nu]}\norm{D\mathfrak j_i(y)}\le\zeta\dott
\end{equation}}
In the following let $j=\blockparen{j_i}_{i=1}^\nu\in C^1(O',\R^\nu)$ satisfy $j=\mathfrak j|_{O'}$,
let $W\subseteq U$ be open, and let
$\mathfrak a\in C^1(W,(0,\infty))$, $u,\theta\in C^1(W\times(0,\infty),\R)$,
$\mathsf L\in C(W\times(0,\infty),\R^{\ell\times\ell})$,
$y\in O'\cap(W\times(0,\infty))$, $s\in(0,\varrho)$
satisfy $3/5\le u(y)\le9/10$,
$\forall\,\blockparen{\xi,t}\in W\times(0,\infty)\colon u(\xi,t)=(\mathfrak a(\xi))^{-1}t$,
$\forall\,w\in W\times(0,\infty)\colon\theta(w)=(1+(u(w))^2)^{-1/2}u(w)$, and
\begin{equation}\llabel{eq:cap-lift-input}
 \forall\,b\in\R^\ell\colon
 a(y)\max\blockset[\bigg]{\abs{D\theta(y)b},\max_{i\in\N\cap[1,\nu]}\abs{Dj_i(y)b}}
 \le16\ell^{1/2}\abs{\mathsf L(y)b}\ifnocf.
\end{equation}
\cfload[.]
\argument{\cref{eq:cap-lift-input,eq:cap-small-j,eq:cap-observed};
the fact that $j=\mathfrak j|_{O'}$; the fact that $O'$ is open;
the fact that $\mathfrak j$ is bounded and definable;
the fact that $y\in O'\subseteq\mathfrak O$; the fact that $\mathsf K_1=48\ell^{1/2}$}{
that $j$ is bounded and definable and that for all $v\in\R^\ell$ it holds that
\begin{equation}\llabel{eq:cap-lifted}
 a(y)\max\blockset[\bigg]{\Gamma(y,s,v),2H\sum_{i=1}^{\mathfrak r}\abs{D\gamma_i(y)v}}
 \le\min\blockset{\zeta\abs v,\mathsf K_1\abs{\mathsf L(y)v}}\dott
\end{equation}}
\argument{\cref{eq:cap-lift-input};
the fact that for all $w\in W\times(0,\infty)$ it holds that
$\theta(w)=(1+(u(w))^2)^{-1/2}u(w)$;
the fact that $3/5\le u(y)\le9/10$; the fact that $\mathsf K_1=48\ell^{1/2}$; the chain rule}{
that for all $v\in\R^\ell$ it holds that
$a(y)\abs{Du(y)v}=a(y)(1+(u(y))^2)^{3/2}\abs{D\theta(y)v}\le\mathsf K_1\abs{\mathsf L(y)v}$\dott}
\argument{\cref{eq:cap-pair-estimate,eq:cap-lifted,eq:cap-difference,eq:cap-metric};
\cref{lem:sphere-field.it:sphere-metric} of \cref{lem:sphere-field};
the fact that $y\in\mathfrak G$; the assumption that $H\ge1$}{
that for all $v\in\R^\ell$, $\blockparen{z,w}\in\mathsf P_y$ it holds that
\begin{equation}\llabel{eq:cap-level-bound}
 \begin{aligned}
 &a(y)\abs{(\mathsf V(y,z)-\mathsf V(y,w))^{\mathsf T}\bar g(y)v}\\
 &\quad=a(y)\abs{(q(y,z)-q(y,w))^{\mathsf T}v}\\
 &\quad\le H^{-1}\mathfrak p(y,z,w)\min\blockset{\zeta\abs v,\mathsf K_1\abs{\mathsf L(y)v}}\dott
 \end{aligned}
\end{equation}}
In the following let $z\in\mathcal B_{\mathfrak c,y}$ satisfy $f(y,z)=\mathsf F(y,s)$ \cfload.
\argument{\cref{eq:cap-range,eq:cap-level,eq:cap-closure};
the assumption that $\mathcal K_{y,\mathsf F(y,s)}=\mathcal Z_{\mathfrak c,y,\mathsf F(y,s)}$;
the fact that $a(y)>0$; the fact that $y\in O$; the fact that $s\in(0,\varrho)$}{
that for all $\varepsilon\in(0,\infty)$ there exists $w\in\mathcal B_{\mathfrak c,y}$
with $f(y,w)=\mathsf F(y,s)$ such that
\begin{equation}\llabel{eq:cap-approximate}
 \abs{q(y,w)-\bar g(y)\widehat V_*(y,s)}+\abs{p(y,w)-\widehat p_*(y,s)}<\varepsilon\dott
\end{equation}}
\argument{\cref{eq:cap-approximate,eq:cap-metric,eq:cap-difference,eq:cap-level-bound};
\cref{lem:sphere-field.it:sphere-metric} of \cref{lem:sphere-field};
the fact that for all $w\in\mathcal B_{\mathfrak c,y}$ with $f(y,w)=\mathsf F(y,s)$ it holds that
$\blockparen{z,w}\in\mathsf P_y$;
the fact that $a(y)>0$; the reverse triangle inequality; the Cauchy--Schwarz inequality}{
that for all $v\in\R^\ell$ it holds that
\begin{equation}\llabel{eq:cap-limit-bound}
 \begin{aligned}
 &a(y)\abs{(\mathsf V(y,z)-\widehat V_*(y,s))^{\mathsf T}\bar g(y)v}\\
 &\quad\le H^{-1}\blockparen{\abs{p(y,z)}+\abs{\widehat p_*(y,s)}}
 \min\blockset{\zeta\abs v,\mathsf K_1\abs{\mathsf L(y)v}}\dott
 \end{aligned}
\end{equation}}
\argument{\cref{eq:cap-limit-bound};
\cref{lem:sphere-field.it:sphere-metric} of \cref{lem:sphere-field};
the fact that $\mathsf K_1\ge1$; the assumption that $H\ge1$; the spectral theorem;
the fact that for all $w\in\R^\ell$ it holds that
$\abs w^2\le H w^{\mathsf T}\bar g(y)w$}{
that $a(y)\abs{\mathsf V(y,z)-\widehat V_*(y,s)}\le\zeta\blockparen{\abs{p(y,z)}+\abs{\widehat p_*(y,s)}}$
and that for all $v\in\R^\ell$ it holds that
\begin{equation}\llabel{eq:cap-limit-lift}
 a(y)\abs{(\mathsf V(y,z)-\widehat V_*(y,s))^{\mathsf T}\bar g(y)v}
 \le\mathsf K_1\blockparen{\abs{p(y,z)}+\abs{\widehat p_*(y,s)}}\abs{\mathsf L(y)v}\dott
\end{equation}}
\end{aproof}

\subsection{A downward crossing test on the entire cap level}

\begin{athm}{setting}{set:cap-tests}
Assume \cref{set:cap-sections}, let $\mathsf I=\blockset{0,\varrho}$,
for every $i\in\mathfrak I$ let $\mathsf G_i\colon O\to\R$ satisfy for all $y\in O$ that
$\mathsf G_i(y)=\mathsf F(y,\alpha_i(y))$,
let $\mathcal G=\blockset{\mathsf G_i\colon i\in\mathfrak I}\cup\blockset{E_\varpi\colon \varpi\in\mathsf I}$,
let $\mathsf d\colon\mathfrak S\to\R$ satisfy for all $\blockparen{y,z}\in\mathfrak S$ that
\begin{equation}\llabel{eq:cap-rate}
 \mathsf d(y,z)=q(y,z)^{\mathsf T}Y(y,z)+p(y,z)^{\mathsf T}Z(y,z),
\end{equation}
for every $G\in\mathcal G$, $y\in O$ let
$\mathcal Y_{G,y}=\blockset{z\in\mathcal B_{\mathfrak c,y}\colon f(y,z)=G(y)}$,
for every $i\in\mathfrak I$ let
\begin{equation}\llabel{eq:cap-section-test}
 \mathcal X_i=\blockset[\big]{y\in O\colon
 \forall\,z\in\mathcal Y_{\mathsf G_i,y}\colon\mathsf d(y,z)<D\mathsf G_i(y)Y(y,z)},
\end{equation}
for every $\varpi\in\mathsf I$ let
$\mathfrak U_\varpi=\blockset{y\in O\colon\abs{\mathfrak h_\varpi(y)}=1}$,
let $\mathfrak Z_\varpi=\blockset{y\in O\backslash\mathfrak U_\varpi\colon\mathfrak m_\varpi(y)=0}$, and let
\begin{equation}\llabel{eq:cap-end-test}
 \mathcal N_\varpi=\blockset[\Big]{y\in O\backslash\mathfrak U_\varpi\colon
 \forall\,z\in\mathcal Y_{E_\varpi,y}\colon
 (\mathcal M(y,z)\ge\mathfrak m_\varpi(y))\implies(\mathsf d(y,z)<DE_\varpi(y)Y(y,z))},
\end{equation}
and let $\mathsf R=\blockset{\mathcal X_i\colon i\in\mathfrak I}
\cup\bigcup_{\varpi\in\mathsf I}\blockset{\mathfrak U_\varpi,\mathfrak Z_\varpi,\mathcal N_\varpi}$ \cfload.
\end{athm}

\begin{athm}{lemma}{lem:cap-tests}
Assume \cref{set:cap-tests} \cfload.
Then the following statements hold:
\begin{enumerate}[label=(\roman*),ref=\roman*]
\item\llabel{it:cap-decide}
There exists an open $\mathfrak O\in\mathcal T$ with $\mathfrak O\subseteq O$
such that for all $D'\in\mathsf R$ it holds that
$(\mathfrak O\subseteq D')\lor(\mathfrak O\cap D'=\emptyset)$.
\item\llabel{it:cap-path}
It holds for all $G\in\mathcal G$, $t\in Q^{-1}(O)$ that
\begin{equation}\llabel{eq:cap-path}
 \mathfrak e'(t)=\mathsf d(Q(t),\omega(t))\le0
 \qquad\text{and}\qquad
 (G\circ Q)'(t)=DG(Q(t))Y(Q(t),\omega(t)).
\end{equation}
\end{enumerate}
\cfout
\end{athm}
\begin{aproof}
Throughout this proof let
$W=\blockset{y\in O\colon\forall\,D'\in\mathsf R\colon(y\in D')\iff(D'\in\mathcal T)}$
and let $\mathfrak O=\operatorname{int}(W)$ \cfload.
\argument{\cref{lem:sphere-field.it:sphere-data} of \cref{lem:sphere-field};
\cref{eq:sphere-gradients,eq:cap-metric,eq:cap-trace,eq:cap-end-norm,eq:cap-rate,eq:cap-section-test,eq:cap-end-test};
the fact that for all $G\in\mathcal G$ it holds that $G$ is continuously differentiable and definable;
the assumption that $\#\mathfrak I\in\N\cup\blockset{0}$}{
that $\#\mathsf R<\infty$ and that for all $D'\in\mathsf R$ it holds that
$D'\subseteq O$ and that $D'$ is definable\cfadd{definition:definable-function}\dott}
\argument{\cref{lem:polar-type.it:polar-family} of \cref{lem:polar-type};
the assumption that $O\in\mathcal T$; the fact that $\#\mathsf R<\infty$;
the fact that for all $D'\in\mathsf R$ it holds that $D'\subseteq O$ and that $D'$ is definable;
the fact that $W=\blockset{y\in O\colon\forall\,D'\in\mathsf R\colon(y\in D')\iff(D'\in\mathcal T)}$}{
that $W\in\mathcal T$, that $W\subseteq O$, and that for all $D'\in\mathsf R$ it holds that
$(W\subseteq D')\lor(W\cap D'=\emptyset)$\cfadd{def:base-family}\dott}
\argument{the fact that $W\in\mathcal T$; the fact that $W\subseteq O$;
the fact that $\mathcal T$ is a complete open family on $\mathcal U$;
the fact that $\mathfrak O=\operatorname{int}(W)$;
the fact that for all $D'\in\mathsf R$ it holds that $(W\subseteq D')\lor(W\cap D'=\emptyset)$;
the o-minimal dimension theorem}{
that $\dim(W\backslash\mathfrak O)<m+1$, that $\mathfrak O\in\mathcal T$, that $\mathfrak O\subseteq O$,
and that for all $D'\in\mathsf R$ it holds that
$(\mathfrak O\subseteq D')\lor(\mathfrak O\cap D'=\emptyset)$\cfadd{def:dimension}\dott}
In the following let $G\in\mathcal G$, $t\in Q^{-1}(O)$ \cfload.
\argument{\cref{eq:block-flow}; the chain rule;
the fact that $X(x(t))=-(\mathsf M(x(t)))^{-1}\nabla F_{\rm phys}(x(t))$;
the assumption that $\mathsf M(x(t))$ is symmetric and positive definite}{
that $\mathfrak e'(t)=-X(x(t))^{\mathsf T}\mathsf M(x(t))X(x(t))\le0$\dott}
\argument{\cref{lem:sphere-field.it:sphere-path,lem:sphere-field.it:sphere-tangent} of \cref{lem:sphere-field};
\cref{eq:sphere-gradients,eq:cap-rate};
the fact that $G\in C^1(O,\R)$; the chain rule}{
that $\mathfrak e'(t)=\mathsf d(Q(t),\omega(t))$
and $(G\circ Q)'(t)=DG(Q(t))Y(Q(t),\omega(t))$\dott}
\end{aproof}

\begin{athm}{setting}{set:cap-comparison}
Assume \cref{set:cap-tests}, let $\kappa\in[1,\infty)$,
let $\Lambda=\max\blockset{8,H,\kappa,2k,\mathsf K_1}$, let $b=\Lambda^{-16}$,
let $\mathfrak O\in\mathcal T$ be open, assume $\mathfrak O\subseteq O$,
assume for all $D'\in\mathsf R$ that
$(\mathfrak O\subseteq D')\lor(\mathfrak O\cap D'=\emptyset)$,
let $\mathsf J=Q^{-1}(\mathfrak O)\cap\omega^{-1}(\mathcal C)$,
let $\mathsf D=\blockset{\blockparen{t_1,t_2}\in\mathsf J^2\colon t_1<t_2}$,
let $O'\subseteq\mathfrak O$ be open, let $u\in C^1(O',\R)$,
let $\mathfrak B\subseteq O'$ satisfy $u(\mathfrak B)\subseteq[3/5,9/10]$,
let $I=\N\cap[1,m+1]$, let $\mathsf L\in C^1(O',\R^{(m+1)\times(m+1)})$,
for every $j\in I$ let $\mathsf H_j\colon O'\to\R^{1\times(m+1)}$ satisfy for all
$y\in O'$ that $\mathsf H_j(y)=\mathsf L_{j,\cdot}(y)$,
let $\mathsf W\colon O\times(0,\varrho)\to\R^{m+1}$ satisfy for all
$y\in O$, $s\in(0,\varrho)$ that $\mathsf W(y,s)=(\bar g(y))^{-1}\nabla_y \mathsf F(y,s)$,
for every $j\in I$ let $\phi_j\colon O'\times(0,\varrho)\to\R$ satisfy for all
$y\in O'$, $s\in(0,\varrho)$ that
\begin{equation}\llabel{eq:cap-row}
 \phi_j(y,s)=\frac{a(y)\mathsf H_j(y)\mathsf W(y,s)}{\partial_s \mathsf F(y,s)},
\end{equation}
let $\mathsf U\colon O'\times(0,\varrho)\to[0,\infty)$ satisfy for all
$y\in O'$, $s\in(0,\varrho)$ that $\mathsf U(y,s)=\max_{j\in I}\abs{\phi_j(y,s)}$,
assume for all $y\in\mathfrak B$, $s\in(0,\varrho)$, $v\in\R^{m+1}$ that
\begin{equation}\llabel{eq:cap-bounds}
 \det\mathsf L(y)\ne0,\qquad \norm{\mathsf L(y)}\le\Lambda,\qquad
 a(y)\abs{Du(y)v}\le\Lambda\abs{\mathsf L(y)v},
\end{equation}
\begin{equation}\llabel{eq:cap-observation-control}
 \text{and}\qquad a(y)\Gamma(y,s,v)\le\min\blockset{b\abs v,\Lambda\abs{\mathsf L(y)v}},
\end{equation}
assume for all $y=\blockparen{\xi,t}\in\mathfrak B$, $z\in\mathcal B_{\mathfrak c,y}$ that
\begin{equation}\llabel{eq:cap-field-bound}
 \begin{aligned}
 \abs{e_\parallel(y,z)}+\abs{e_\perp(y,z)}
 &\le\kappa t\blockparen{\norm{DN(\xi)[\mathfrak b(y,z)]}+\weightchi(y)\abs{Y(y,z)}}\\
 &\quad+\kappa\blockparen{\weightchi(y)+\norm{DN(\xi)}}\abs{p(y,z)},
 \end{aligned}
\end{equation}
assume for all $y\in\mathfrak B$, $s\in(0,\varrho)$, $z\in\mathcal B_{\mathfrak c,y}$,
$v\in\R^{m+1}$ with $f(y,z)=\mathsf F(y,s)$ that
\begin{equation}\llabel{eq:cap-pair-bound}
 a(y)\abs{\mathsf V(y,z)-\widehat V_*(y,s)}
 \le\Lambda b\blockparen{\abs{p(y,z)}+\abs{\widehat p_*(y,s)}}
\end{equation}
\begin{equation}\llabel{eq:cap-projected-difference}
 \text{and}\qquad
 a(y)\abs{(\mathsf V(y,z)-\widehat V_*(y,s))^{\mathsf T}\bar g(y)v}
 \le\Lambda\blockparen{\abs{p(y,z)}+\abs{\widehat p_*(y,s)}}\abs{\mathsf L(y)v},
\end{equation}
let $A,\mathfrak K\in[1,\infty)$,
for every $j\in I$, $y\in O'$, $v\in\R^{m+1}$ let
$(\nabla\mathsf H_j)^*(y)v\in\R^{1\times(m+1)}$ satisfy for all $w\in\R^{m+1}$
that $((\nabla\mathsf H_j)^*(y)v)w=(\nabla^{\bar g}_w\mathsf H_j)(y)v$,
and assume for all $y\in\mathfrak B$, $j\in I$,
$v=\blockparen{c,\lambda}\in\R^m\times\R$, $w\in\R^{m+1}$
with $w^{\mathsf T}\bar g(y)w\le1$ that
\begin{equation}\llabel{eq:cap-stable}
 \abs{\mathsf H_j(y)w}\le A
 \qquad\text{and}\qquad
 \abs{\blockparen{a(y)(\nabla\mathsf H_j)^*(y)v+\lambda\mathsf H_j(y)}w}
 \le\mathfrak K\max_{i\in I}\abs{\mathsf H_i(y)v}\ifnocf.
\end{equation}
\cfload[.]
\end{athm}

\begin{athm}{lemma}{lem:cap-square}
Assume \cref{set:cap-comparison}, let $y\in\mathfrak B$, $s\in(0,\varrho)$,
$z\in\mathcal B_{\mathfrak c,y}$, let $t=a(y)$, let $v\in\R^{m+1}$, $w\in\R^k$,
$R\in\R^{k\times(m+1)}$, assume for all $c\in\R^{m+1}$ that
$\abs{Rc}\le\Gamma(y,s,c)$, assume
\begin{equation}\llabel{eq:cap-trial}
 t\abs{\mathsf L(y)v}\le\Lambda^4 b\abs w
 \qquad\text{and}\qquad
 \mathcal M(y,z)\ge v^{\mathsf T}\bar g(y)v+t^{-2}\abs w^2,
\end{equation}
let $\Delta=\mathsf V(y,z)-v$, and let $S\in[0,\infty)$ satisfy
\begin{equation}\llabel{eq:cap-square}
 S^2=\Delta^{\mathsf T}\bar g(y)\Delta+t^{-2}\blockparen{\abs{p(y,z)}^2+\abs w^2}\ifnocf.
\end{equation}
\cfload[.]
Then the following statements hold:
\begin{enumerate}[label=(\roman*),ref=\roman*]
\item\llabel{it:cap-errors}
It holds that
\begin{equation}\llabel{nri:cap:errors}
 \abs{e_\parallel(y,z)}+\abs{e_\perp(y,z)}\le\Lambda^7 bS,\quad
 t\Gamma(y,s,Y(y,z))\le\Lambda^6 bS,\quad\text{and}\quad t\abs{Du(y)Y(y,z)}\le\Lambda^4 S.
\end{equation}
\item\llabel{it:cap-loss}
It holds that
$\mathsf d(y,z)-\blockparen{v^{\mathsf T}\bar g(y)+w^{\mathsf T}R}Y(y,z)\le-S^2/4$.
\end{enumerate}
\cfout
\end{athm}
\begin{aproof}
Throughout this proof let $\theta=\abs{e_\parallel(y,z)}+\abs{e_\perp(y,z)}$
and let $\gamma=t\Gamma(y,s,Y(y,z))$ \cfload.
\argument{\cref{lem:sphere-field.it:sphere-metric} of \cref{lem:sphere-field};
\cref{eq:cap-square,eq:sphere-errors,eq:cap-metric};
the fact that $H\le\Lambda$}{
that $\abs\Delta\le\Lambda S$, $\max\blockset{\abs{p(y,z)},\abs w}\le tS$,
and $Y(y,z)+v=-\Delta+e_\parallel(y,z)$\dott}
\argument{\cref{eq:cap-derivatives,eq:cap-observation-control,eq:cap-trial};
the fact that $\abs{Y(y,z)+v}\le\Lambda S+\theta$;
the fact that $\abs w\le tS$; the triangle inequality}{
that
\begin{equation}\llabel{eq:cap-absorb}
 \gamma\le t\Gamma(y,s,-v)+t\Gamma(y,s,Y(y,z)+v)
 \le\Lambda^5 b S+b(\Lambda S+\theta)\le2\Lambda^5 bS+b\theta\dott
\end{equation}}
\argument{\cref{eq:cap-derivatives,eq:cap-observation-control};
the fact that $t=a(y)$; the fact that for all $c\in\R^m$ it holds that $\abs{\blockparen{c,0}}=\abs c$}{
that for all $\xi\in U$ with $y=\blockparen{\xi,t}$ it holds that
$t\max\blockset{\norm{DN(\xi)},\weightchi(y)}\le b$\dott}
\argument{\cref{eq:cap-field-bound,eq:cap-derivatives,eq:sphere-velocities};
the fact that $t=a(y)$;
the fact that for all $\xi\in U$ with $y=\blockparen{\xi,t}$ it holds that
$t\max\blockset{\norm{DN(\xi)},\weightchi(y)}\le b$;
the fact that $\gamma=t\Gamma(y,s,Y(y,z))$}{
that $\theta\le2\kappa(\gamma+bt^{-1}\abs{p(y,z)})$\dott}
\argument{\cref{eq:cap-absorb};
the fact that $\theta\le2\kappa(\gamma+bt^{-1}\abs{p(y,z)})$;
the fact that $\kappa\le\Lambda$;
the fact that $\abs{p(y,z)}\le tS$;
the fact that $\Lambda\ge8$;
the fact that $b=\Lambda^{-16}$}{
that $(1-2\Lambda b)\theta\le(4\Lambda^6+2\Lambda)bS$,
$\theta\le\Lambda^7 bS$, and $\gamma\le\Lambda^6 bS$\dott}
\argument{\cref{eq:cap-bounds,eq:cap-trial};
the fact that $\abs w\le tS$; the fact that $\abs{Y(y,z)+v}\le\Lambda S+\Lambda^7 bS$;
the triangle inequality}{
that $t\abs{Du(y)Y(y,z)}\le\Lambda\abs{\mathsf L(y)Y(y,z)}
\le\Lambda(\Lambda^4 b+\Lambda(\Lambda+\Lambda^7 b))S\le\Lambda^4 S$\dott}
In the following let $J'=\Delta^{\mathsf T}\bar g(y)\mathsf V(y,z)+t^{-2}\abs{p(y,z)}^2$ \cfload.
\argument{\cref{eq:cap-metric,eq:cap-trial,eq:cap-square};
the fact that $\Delta=\mathsf V(y,z)-v$; the fact that $\bar g(y)$ is symmetric}{
that $2J'=S^2+\mathcal M(y,z)-v^{\mathsf T}\bar g(y)v-t^{-2}\abs w^2\ge S^2$\dott}
\argument{\cref{eq:cap-rate,eq:sphere-errors,eq:cap-metric};
the fact that $\Delta=\mathsf V(y,z)-v$}{
that
\begin{equation}\llabel{eq:cap-cancel}
 \begin{aligned}
 &\mathsf d(y,z)-\blockparen{v^{\mathsf T}\bar g(y)+w^{\mathsf T}R}Y(y,z)\\
 &\quad=-J'+\Delta^{\mathsf T}\bar g(y)e_\parallel(y,z)
 +t^{-1}p(y,z)^{\mathsf T}e_\perp(y,z)-w^{\mathsf T}RY(y,z)\dott
 \end{aligned}
\end{equation}}
\argument{\cref{eq:cap-cancel}; \cref{lem:sphere-field.it:sphere-metric} of \cref{lem:sphere-field};
the assumption that for all $c\in\R^{m+1}$ it holds that $\abs{Rc}\le\Gamma(y,s,c)$;
the fact that $2J'\ge S^2$;
the fact that $\abs\Delta\le\Lambda S$;
the fact that $\max\blockset{\abs{p(y,z)},\abs w}\le tS$;
the fact that $\theta\le\Lambda^7 bS$;
the fact that $\gamma\le\Lambda^6 bS$; the Cauchy--Schwarz inequality}{
that
\begin{equation}\llabel{eq:cap-loss}
 \mathsf d(y,z)-\blockparen{v^{\mathsf T}\bar g(y)+w^{\mathsf T}R}Y(y,z)
 \le-S^2/2+S(\Lambda^2\theta+\gamma)\le-S^2/4\dott
\end{equation}}
\end{aproof}

\begin{athm}{lemma}{nri:cap:sign}
Assume \cref{set:cap-comparison}, let $y\in\mathfrak B$, $s\in(0,\varrho)$,
assume $\mathsf U(y,s)\le2b$, let $t=a(y)$, and let
$\ell\colon\mathcal B_{\mathfrak c,y}\to\R$ satisfy for all $z\in\mathcal B_{\mathfrak c,y}$ that
\begin{equation}\llabel{eq:cap-label-rate}
 \partial_s \mathsf F(y,s)\ell(z)=\mathsf d(y,z)-D_y \mathsf F(y,s)Y(y,z)\ifnocf.
\end{equation}
\cfload[.]
Then the following statements hold:
\begin{enumerate}[label=(\roman*),ref=\roman*]
\item\llabel{it:cap-small}
It holds that
$t\abs{\mathsf W(y,s)-\widehat V_*(y,s)}\le Hb\abs{\widehat p_*(y,s)}$ and $t\abs{\mathsf L(y)\widehat V_*(y,s)}\le\Lambda^4 b\abs{\widehat p_*(y,s)}$.
\item\llabel{it:cap-rate}
It holds for all $z\in\mathcal B_{\mathfrak c,y}$ with $f(y,z)=\mathsf F(y,s)$ that
$\ell(z)<0$ and $-\ell(z)\ge(4\Lambda^5)^{-1}\abs{Du(y)Y(y,z)}$.
\item\llabel{it:cap-trajectory-label}
For all $c\in Q^{-1}(\blockset{y})$ with $\omega(c)\in\mathcal C$ and
$\mathfrak e(c)=\mathsf F(y,s)$ there exist an open interval $J'\subseteq Q^{-1}(O)$
and $\vartheta\in C^1(J',(0,\varrho))$ with $c\in J'$ and $\vartheta(c)=s$
such that $\mathfrak e|_{J'}=\mathsf F\circ\blockparen{Q|_{J'},\vartheta}$
and $\vartheta'(c)=\ell(\omega(c))$.
\item\llabel{it:cap-strict}
It holds for all $i\in\mathfrak I$, $z\in\mathcal B_{\mathfrak c,y}$
with $\alpha_i(y)=s$ and $f(y,z)=\mathsf F(y,s)$ that
$\ell(z)<D\alpha_i(y)Y(y,z)$ and $\mathfrak O\subseteq\mathcal X_i$.
\end{enumerate}
\cfout
\end{athm}
\begin{aproof}
Throughout this proof let $v=\widehat V_*(y,s)$, let $w=\widehat p_*(y,s)$, and let $R=D_y\sigma(y,s)$ \cfload.
\argument{\cref{eq:cap-base-gradient,nri:cap:selector,eq:cap-derivatives,eq:cap-bounds,eq:cap-observation-control};
the fact that $\bar g(y)\mathsf W(y,s)=\nabla_y \mathsf F(y,s)$;
\cref{lem:sphere-field.it:sphere-metric} of \cref{lem:sphere-field};
the fact that $2k\le\Lambda$; the Cauchy--Schwarz inequality}{
that $\bar g(y)(\mathsf W(y,s)-v)=R^{\mathsf T}w$, $t\norm R\le b$,
$t\abs{\mathsf W(y,s)-v}\le Hb\abs w$, and $0<\partial_s \mathsf F(y,s)\le\Lambda\abs w$\dott}
\argument{\cref{eq:cap-row,eq:cap-bounds};
the fact that $0<\partial_s\mathsf F(y,s)\le\Lambda\abs w$;
the fact that $\max\blockset{8,H}\le\Lambda$;
\cref{lem:sphere-field.it:sphere-metric} of \cref{lem:sphere-field};
the assumption that $\mathsf U(y,s)\le2b$;
the fact that $(m+1)^{1/2}\le\Lambda$;
the fact that $t\abs{\mathsf W(y,s)-v}\le Hb\abs w$;
the triangle inequality}{
that
\begin{equation}\llabel{eq:cap-project}
 t\abs{\mathsf L(y)v}\le2(m+1)^{1/2}b\partial_s \mathsf F(y,s)+\Lambda H b\abs w
 \le\Lambda^4 b\abs w\dott
\end{equation}}
\argument{\cref{lem:sphere-field.it:sphere-path} of \cref{lem:sphere-field};
the fact that $\mathcal B_{\mathfrak c,y}=\mathcal C\cap\mathsf A_y$;
the fact that $\mathsf A_y=\blockset{z\in K\colon\blockparen{y,z}\in\mathfrak S}$}{
that for all $c\in Q^{-1}(\blockset{y})$ with $\omega(c)\in\mathcal C$ it holds that
$\omega(c)\in\mathcal B_{\mathfrak c,y}$ and $f(y,\omega(c))=\mathfrak e(c)$\dott}
\argument{\cref{lem:sphere-field.it:sphere-path} of \cref{lem:sphere-field};
\cref{eq:cap-path,eq:cap-label-rate,nri:cap:selector};
the fact that for all $c\in Q^{-1}(\blockset{y})$ with $\omega(c)\in\mathcal C$ it holds that
$\omega(c)\in\mathcal B_{\mathfrak c,y}$ and $f(y,\omega(c))=\mathfrak e(c)$;
the assumption that $\mathsf F\in C^2(\mathcal H,\R)$;
the assumption that $O$ is open; the fact that $y\in O$;
the fact that $\partial_s\mathsf F(y,s)>0$;
the implicit function theorem; the chain rule}{
that for all $c\in Q^{-1}(\blockset{y})$ with $\omega(c)\in\mathcal C$
and $\mathfrak e(c)=\mathsf F(y,s)$ there exist an open interval $J'\subseteq Q^{-1}(O)$
and $\vartheta\in C^1(J',(0,\varrho))$ with $c\in J'$ and $\vartheta(c)=s$
such that $\mathfrak e|_{J'}=\mathsf F\circ\blockparen{Q|_{J'},\vartheta}$ and
\begin{equation}\llabel{eq:cap-label-path}
 \vartheta'(c)
 =(\partial_s\mathsf F(y,s))^{-1}\blockparen{\mathfrak e'(c)-D_y\mathsf F(y,s)Q'(c)}
 =\ell(\omega(c))\dott
\end{equation}}
In the following let $z\in\mathcal B_{\mathfrak c,y}$ satisfy $f(y,z)=\mathsf F(y,s)$,
let $\Delta=\mathsf V(y,z)-v$, and let
$S=(\Delta^{\mathsf T}\bar g(y)\Delta+t^{-2}(\abs{p(y,z)}^2+\abs w^2))^{1/2}$ \cfload.
\argument{\cref{lem:sphere-field.it:sphere-metric} of \cref{lem:sphere-field};
the fact that $0<\partial_s \mathsf F(y,s)\le\Lambda\abs w$; the fact that $t>0$}{
that $S\ge t^{-1}\abs w>0$\dott}
\argument{\cref{eq:cap-star,eq:cap-minimum,eq:cap-derivatives,eq:cap-project,eq:cap-label-rate,eq:cap-base-gradient};
the fact that $\mathcal M(y,z)\ge\mathfrak m_*(y,s)$;
the fact that $\abs w>0$; \cref{lem:cap-square}}{
that
\begin{equation}\llabel{eq:cap-label-loss}
 \partial_s \mathsf F(y,s)\ell(z)\le-4^{-1}S^2,\qquad
 t\Gamma(y,s,Y(y,z))\le\Lambda^6 bS,\qquad\text{and}\qquad
 t\abs{Du(y)Y(y,z)}\le\Lambda^4 S\dott
\end{equation}}
\argument{\cref{eq:cap-label-loss};
the fact that $0<\partial_s \mathsf F(y,s)\le\Lambda t S$;
the fact that $\Lambda^6 b<(4\Lambda)^{-1}$}{
that for all $z'\in\mathcal B_{\mathfrak c,y}$ with $f(y,z')=\mathsf F(y,s)$ it holds that
$\ell(z')<-\Gamma(y,s,Y(y,z'))$
and $-\ell(z')\ge(4\Lambda^5)^{-1}\abs{Du(y)Y(y,z')}$\dott}
In the following let $i\in\mathfrak I$ satisfy $\alpha_i(y)=s$ \cfload.
\argument{\cref{eq:cap-label-rate,eq:cap-derivatives}; the chain rule;
the fact that for all $z'\in\mathcal B_{\mathfrak c,y}$ with $f(y,z')=\mathsf F(y,s)$ it holds that
$\ell(z')<-\Gamma(y,s,Y(y,z'))$;
the fact that for all $y'\in O$ it holds that $\mathsf G_i(y')=\mathsf F(y',\alpha_i(y'))$;
the fact that $\alpha_i(y)=s$;
the fact that $\partial_s \mathsf F(y,s)>0$}{
that for all $z'\in\mathcal B_{\mathfrak c,y}$ with $f(y,z')=\mathsf F(y,s)$ it holds that
$\ell(z')<D\alpha_i(y)Y(y,z')$ and
\begin{equation}\llabel{eq:cap-contact}
 \mathsf d(y,z')-D\mathsf G_i(y)Y(y,z')
 =\partial_s \mathsf F(y,s)\blockparen{\ell(z')-D\alpha_i(y)Y(y,z')}<0\dott
\end{equation}}
\argument{\cref{eq:cap-contact};
the fact that $\mathcal Y_{\mathsf G_i,y}=\blockset{w'\in\mathcal B_{\mathfrak c,y}\colon f(y,w')=\mathsf F(y,s)}$}{
that for all $w'\in\mathcal Y_{\mathsf G_i,y}$ it holds that
$\mathsf d(y,w')<D\mathsf G_i(y)Y(y,w')$\dott}
\argument{\cref{eq:cap-section-test};
the fact that for all $w'\in\mathcal Y_{\mathsf G_i,y}$ it holds that
$\mathsf d(y,w')<D\mathsf G_i(y)Y(y,w')$;
the fact that $\mathcal X_i\in\mathsf R$;
the fact that $y\in\mathfrak O$;
the assumption that for all $D'\in\mathsf R$ it holds that
$(\mathfrak O\subseteq D')\lor(\mathfrak O\cap D'=\emptyset)$}{
that $y\in\mathcal X_i$ and $\mathfrak O\subseteq\mathcal X_i$\dott}
\end{aproof}

\begin{athm}{lemma}{nri:speed}
Assume \cref{set:cap-comparison}, let $y\in\mathfrak B$, $s\in(0,\varrho)$,
$z\in\mathcal B_{\mathfrak c,y}$, and assume $f(y,z)=\mathsf F(y,s)$ and $\mathsf U(y,s)\le2b$ \cfload.
Then $\abs{Z(y,z)}>\abs{Du(y)Y(y,z)}$ \cfout.
\end{athm}
\begin{aproof}
Throughout this proof let $t=a(y)$, let $v=\widehat V_*(y,s)$, let $w=\widehat p_*(y,s)$,
let $\Delta=\mathsf V(y,z)-v$, let $\pi=\abs{p(y,z)}$, let $\gamma=\pi+\abs w$,
and let $S=(\Delta^{\mathsf T}\bar g(y)\Delta+t^{-2}(\pi^2+\abs w^2))^{1/2}$ \cfload.
\argument{\cref{nri:cap:sign.it:cap-small} of \cref{nri:cap:sign};
\cref{eq:cap-pair-bound,eq:cap-projected-difference,nri:cap:selector};
the assumption that $f(y,z)=\mathsf F(y,s)$;
the assumption that $\mathsf U(y,s)\le2b$}{
that $\abs w>0$, $t\abs{\mathsf L(y)v}\le\Lambda^4 b\abs w$,
$t\abs\Delta\le\Lambda b\gamma$, and
$t^2\abs{\Delta^{\mathsf T}\bar g(y)v}\le\Lambda^5 b\gamma\abs w$\dott}
\argument{\cref{eq:cap-metric,eq:cap-star,eq:cap-minimum};
\cref{lem:sphere-field.it:sphere-metric} of \cref{lem:sphere-field};
the fact that $\mathcal M(y,z)\ge\mathfrak m_*(y,s)$;
the fact that $t\abs\Delta\le\Lambda b\gamma$;
the fact that $t^2\abs{\Delta^{\mathsf T}\bar g(y)v}\le\Lambda^5 b\gamma\abs w$}{
that
\begin{equation}\llabel{eq:cap-momentum}
 (\abs w-\pi)\gamma\le2t^2\Delta^{\mathsf T}\bar g(y)v+t^2\Delta^{\mathsf T}\bar g(y)\Delta
 \le(2\Lambda^5 b+\Lambda^3 b^2)\gamma^2\le\Lambda^6 b\gamma^2\dott
\end{equation}}
\argument{\cref{eq:cap-momentum}; the fact that $\gamma=\pi+\abs w>0$;
the fact that $\Lambda^6 b<1/3$; the fact that $t\abs\Delta\le\Lambda b\gamma$;
the fact that $\norm{\bar g(y)}\le\Lambda$}{
that $0<\abs w\le2\pi$, $\gamma\le3\pi$, and $tS\le4\pi$\dott}
\argument{the fact that for all $c\in\R^{m+1}$ it holds that $\abs{D_y\sigma(y,s)c}\le\Gamma(y,s,c)$;
\cref{lem:cap-square.it:cap-errors} of \cref{lem:cap-square};
\cref{eq:cap-derivatives,eq:cap-star,eq:cap-minimum};
the fact that $t\abs{\mathsf L(y)v}\le\Lambda^4 b\abs w$;
the fact that $\mathcal M(y,z)\ge\mathfrak m_*(y,s)$; the fact that $tS\le4\pi$}{
that $t(\abs{e_\parallel(y,z)}+\abs{e_\perp(y,z)})\le4\Lambda^7 b\pi$\dott}
\argument{\cref{eq:sphere-errors,eq:cap-bounds,eq:cap-metric};
the fact that $t\abs{\mathsf L(y)v}\le2\Lambda^4 b\pi$;
the fact that $t\abs\Delta\le3\Lambda b\pi$;
the fact that $t(\abs{e_\parallel(y,z)}+\abs{e_\perp(y,z)})\le4\Lambda^7 b\pi$;
the triangle inequality}{
that
\begin{equation}\llabel{eq:cap-speeds}
 \begin{aligned}
 t^2\abs{Du(y)Y(y,z)}
 &\le\Lambda t\abs{\mathsf L(y)Y(y,z)}
 \le\Lambda(2\Lambda^4+3\Lambda^2+4\Lambda^8)b\pi\\
 &\le\Lambda^{10} b\pi<(1-4\Lambda^7 b)\pi\le t^2\abs{Z(y,z)}\dott
 \end{aligned}
\end{equation}}
\end{aproof}

\begin{athm}{lemma}{nri:cap:end}
Assume \cref{set:cap-comparison}, let $y\in\mathfrak B$, $\varpi\in\mathsf I$,
assume $\varpi\in\overline{\blockset{s\in(0,\varrho)\colon\mathsf U(y,s)\le2b}}$,
let $\Delta=\mathfrak e|_{Q^{-1}(\mathfrak O)}-E_\varpi\circ Q|_{Q^{-1}(\mathfrak O)}$,
and let
\begin{equation}\llabel{eq:cap-passage}
 \mathcal Q=\blockset[\bigg]{\blockparen{t_1,t_2}\in\mathsf D\colon
 \begin{gathered}
 ([t_1,t_2]\subseteq\mathsf J)\\
 {}\land\blockparen[\big]{((\varpi=0)\land(\Delta(t_1)\le0<\Delta(t_2)))
 \lor((\varpi=\varrho)\land(\Delta(t_1)<0\le\Delta(t_2)))}
 \end{gathered}}\ifnocf.
\end{equation}
\cfload[.]
Then
\begin{enumerate}[label=(\roman*),ref=\roman*]
\item\llabel{it:cap-alternatives}
it holds that $(\mathfrak O\subseteq\mathfrak U_\varpi)\lor(\mathfrak O\subseteq\mathfrak Z_\varpi)\lor(\mathfrak O\subseteq\mathcal N_\varpi)$
and
\item\llabel{it:cap-no-passage}
it holds that $\mathcal Q=\emptyset$.
\end{enumerate}
\cfout
\end{athm}
\begin{aproof}
Throughout this proof let $v=\widehat V_\varpi(y)$, let $w=\widehat p_\varpi(y)$,
and let $R=D\Sigma_\varpi(y)$ \cfload.
\argument{\cref{lem:cap-limits.it:cap-divergence} of \cref{lem:cap-limits};
the fact that $\mathfrak U_\varpi=\blockset{u\in O\colon\abs{\mathfrak h_\varpi(u)}=1}$}{
that for all $u\in O\backslash\mathfrak U_\varpi$ it holds that $\abs{\mathfrak h_\varpi(u)}<1$\dott}
\argument{\cref{nri:cap:sign.it:cap-small} of \cref{nri:cap:sign};
\cref{eq:cap-trace,eq:cap-end-norm,eq:cap-finite};
the fact that for all $u\in O\backslash\mathfrak U_\varpi$ it holds that $\abs{\mathfrak h_\varpi(u)}<1$;
the assumption that $\varpi\in\overline{\blockset{s\in(0,\varrho)\colon\mathsf U(y,s)\le2b}}$;
the fact that $y\in\mathfrak B$; the sequential criterion for closure}{
that $(y\notin\mathfrak U_\varpi)\implies(a(y)\abs{\mathsf L(y)v}\le\Lambda^4 b\abs w)$\dott}
\argument{\cref{eq:cap-bounds,eq:cap-end-norm};
the fact that $(y\notin\mathfrak U_\varpi)\implies(a(y)\abs{\mathsf L(y)v}\le\Lambda^4 b\abs w)$;
the fact that $a(y)>0$}{
that $(y\notin\mathfrak U_\varpi\cup\mathfrak Z_\varpi)\implies(\abs w>0)$\dott}
\argument{\cref{eq:cap-derivatives,eq:cap-endpoint,eq:cap-end-norm};
the fact that for all $u\in O\backslash\mathfrak U_\varpi$ it holds that $\abs{\mathfrak h_\varpi(u)}<1$;
the fact that for all $c\in\R^{m+1}$ it holds that $\abs{Rc}\le\Gamma(y,\varrho/2,c)$;
the fact that $(y\notin\mathfrak U_\varpi)\implies(a(y)\abs{\mathsf L(y)v}\le\Lambda^4 b\abs w)$;
the fact that $(y\notin\mathfrak U_\varpi\cup\mathfrak Z_\varpi)\implies(\abs w>0)$;
\cref{lem:cap-square.it:cap-loss} of \cref{lem:cap-square}}{
that for all $z\in\mathcal Y_{E_\varpi,y}$ with $y\notin\mathfrak U_\varpi\cup\mathfrak Z_\varpi$
and $\mathcal M(y,z)\ge\mathfrak m_\varpi(y)$ it holds that
\begin{equation}\llabel{eq:cap-end-loss}
 \mathsf d(y,z)-DE_\varpi(y)Y(y,z)\le-4^{-1}(a(y))^{-2}\abs w^2<0\dott
\end{equation}}
\argument{\cref{eq:cap-end-test,eq:cap-end-loss};
the fact that $y\in\mathfrak O$; the fact that $\mathfrak U_\varpi,\mathfrak Z_\varpi,\mathcal N_\varpi\in\mathsf R$;
the assumption that for all $D'\in\mathsf R$ it holds that
$(\mathfrak O\subseteq D')\lor(\mathfrak O\cap D'=\emptyset)$}{
that
\begin{equation}\llabel{eq:cap-end-decision}
 (\mathfrak O\subseteq\mathfrak U_\varpi)\lor(\mathfrak O\subseteq\mathfrak Z_\varpi)
 \lor(\mathfrak O\subseteq\mathcal N_\varpi)\dott
\end{equation}}
In the following let $\blockparen{t_1,t_2}\in\mathcal Q$,
let $\varepsilon=1-2\varpi/\varrho$, and let $D'=\blockset{c\in[t_1,t_2]\colon\Delta(c)=0}$ \cfload.
\argument{\cref{eq:cap-passage,eq:cap-path,eq:cap-end-norm,eq:cap-endpoint};
the fact that for all $u\in O\backslash\mathfrak U_\varpi$ it holds that $\abs{\mathfrak h_\varpi(u)}<1$;
\cref{lem:sphere-field.it:sphere-metric} of \cref{lem:sphere-field};
the fact that for all $y'\in\mathfrak Z_\varpi$ it holds that $\widehat V_\varpi(y')=0$ and $\widehat p_\varpi(y')=0$;
the mean value theorem}{
that $(\mathfrak O\subseteq\mathfrak Z_\varpi)\implies(\Delta(t_2)\le\Delta(t_1))$
and $\mathfrak O\not\subseteq\mathfrak Z_\varpi$\dott}
\argument{\cref{eq:cap-passage,eq:cap-path};
the assumption that $\varpi\in\mathsf I$;
the fact that $\mathsf I=\blockset{0,\varrho}$;
the fact that $\varepsilon=1-2\varpi/\varrho$;
the fact that $\Delta$ is continuous;
the intermediate value theorem; the extreme value theorem}{
that there exist $c\in D'$, $\gamma\in(0,\infty)$ with $\varepsilon c=\max_{d'\in D'}\varepsilon d'$
such that for all $\iota\in(0,\gamma)$ it holds that
$c+\varepsilon \iota\in[t_1,t_2]$ and $\varepsilon\Delta(c+\varepsilon \iota)>0$\dott}
\argument{\cref{eq:cap-path}; the fact that $\Delta(c)=0$;
the fact that for all $\iota\in(0,\gamma)$ it holds that $\varepsilon\Delta(c+\varepsilon \iota)>0$;
the fact that $\varepsilon^2=1$}{
that $\Delta'(c)\ge0$\dott}
In the following let $y'=Q(c)$ and let $z'=\omega(c)$ \cfload.
\argument{\cref{eq:cap-passage,eq:cap-path};
\cref{lem:sphere-field.it:sphere-path} of \cref{lem:sphere-field};
the assumption that for all $u\in O$ it holds that
$\mathsf F(u,\cdot)\colon(0,\varrho)\to(E_0(u),E_\varrho(u))$ is strictly increasing and bijective;
the fact that $\varepsilon=1-2\varpi/\varrho$;
the fact that $E_0(y')<E_\varrho(y')$;
the fact that $\mathfrak e(c)=E_\varpi(y')$;
the fact that $E_0$ and $E_\varrho$ are continuous;
the fact that for all $\iota\in(0,\gamma)$ it holds that $\varepsilon\Delta(c+\varepsilon \iota)>0$;
the intermediate value theorem}{
that $z'\in\mathcal Y_{E_\varpi,y'}$ and that there exist
$\blockparen{\tau_i}_{i\in\N}\in[t_1,t_2]^\N$, $\blockparen{s_i}_{i\in\N}\in(0,\varrho)^\N$
with $\limsup_{i\to\infty}\abs{\tau_i-c}=0$ such that for all $i\in\N$ it holds that
$E_0(Q(\tau_i))<\mathfrak e(\tau_i)=\mathsf F(Q(\tau_i),s_i)<E_\varrho(Q(\tau_i))$\dott}
\argument{\cref{lem:cap-limits.it:cap-label-limit} of \cref{lem:cap-limits};
\cref{eq:cap-minimum,eq:cap-passage};
\cref{lem:sphere-field.it:sphere-path} of \cref{lem:sphere-field};
the fact that $\limsup_{i\to\infty}\abs{\tau_i-c}=0$;
the fact that $\mathfrak e(c)=E_\varpi(y')$;
the fact that for all $i\in\N$ it holds that $\mathfrak e(\tau_i)=\mathsf F(Q(\tau_i),s_i)$}{
that $\limsup_{i\to\infty}\abs{s_i-\varpi}=0$ and that for all $i\in\N$ it holds that
$\mathfrak m_*(Q(\tau_i),s_i)\le\mathcal M(Q(\tau_i),\omega(\tau_i))$\dott}
\argument{\cref{eq:cap-metric,eq:sphere-gradients,eq:cap-finite};
\cref{lem:cap-limits.it:cap-divergence} of \cref{lem:cap-limits};
the fact that for all $u\in O\backslash\mathfrak U_\varpi$ it holds that $\abs{\mathfrak h_\varpi(u)}<1$;
\cref{lem:sphere-field.it:sphere-data,lem:sphere-field.it:sphere-path} of \cref{lem:sphere-field};
the fact that $\limsup_{i\to\infty}\abs{\tau_i-c}=0$;
the fact that $\limsup_{i\to\infty}\abs{s_i-\varpi}=0$;
the fact that for all $i\in\N$ it holds that
$\mathfrak m_*(Q(\tau_i),s_i)\le\mathcal M(Q(\tau_i),\omega(\tau_i))$;
the fact that $\mathcal M$ is continuous;
the fact that $\mathcal M(y',z')<\infty$}{
that $y'\notin\mathfrak U_\varpi$ and $\mathcal M(y',z')\ge\mathfrak m_\varpi(y')$\dott}
\argument{\cref{eq:cap-end-decision,eq:cap-end-test,eq:cap-path};
the fact that $\mathfrak O\not\subseteq\mathfrak Z_\varpi$;
the fact that $y'\in\mathfrak O\backslash\mathfrak U_\varpi$;
the fact that $z'\in\mathcal Y_{E_\varpi,y'}$;
the fact that $\mathcal M(y',z')\ge\mathfrak m_\varpi(y')$}{
that $y'\in\mathcal N_\varpi$ and $\Delta'(c)<0$\dott}
\argument{the fact that $\blockparen{t_1,t_2}\in\mathcal Q$;
the fact that $\Delta'(c)\ge0$; the fact that $\Delta'(c)<0$}{
that $\mathcal Q=\emptyset$\dott}
\end{aproof}

\subsection{A scalar comparison from the Hessian of a band energy}\label{nri:recsection}

\begin{athm}{lemma}{lem:cap-hessian}
Let $\mathcal S$ be an o-minimal structure, let $n\in\N$, $\varrho,\mathfrak Y,\vartheta\in(0,\infty)$
satisfy $\mathfrak Y\vartheta<1$, let $U\subseteq\R^n$ be open and definable,
let $\mathcal T$ be a complete open family on $U$, let $O\in\mathcal T$ be open,
let $D=O\times(0,\varrho)$, let $G\in C(O,\R^{n\times n})$,
$\mathsf B\in C(D,\R^{n\times n})$, $\mu\in C(D,\R^{1\times n})$,
$\nu\in C(D,\R)$ be definable,
assume for all $y\in O$ that $G(y)$ is symmetric and positive definite,
assume for all $\blockparen{y,s}\in D$ that $\mathsf B(y,s)$ is symmetric,
for every $y\in O$ let $\blockabs{\cdot}_y\colon\R^n\to[0,\infty)$ and
$\blockabs{\cdot}_{y,*}\colon\R^{1\times n}\to[0,\infty)$ satisfy
for all $v\in\R^n$, $w\in\R^{1\times n}$ that
\begin{equation}\llabel{eq:cap-sign-norms}
 \blockabs{v}_y=(v^{\mathsf T}G(y)v)^{1/2}
 \qquad\text{and}\qquad
 \blockabs{w}_{y,*}=(w(G(y))^{-1}w^{\mathsf T})^{1/2},
\end{equation}
let $\Theta\colon D\times\R^n\to\R$ satisfy for all $\blockparen{y,s,v}\in D\times\R^n$
that $\Theta(y,s,v)=\mu(y,s)v-\nu(y,s)$,
and for every $y\in O$, $\varepsilon\in\blockset{-1,1}$ let
\begin{equation}\llabel{eq:cap-sign-test}
 \mathcal V_\varepsilon(y)=\blockset[\bigg]{s\in(0,\varrho)\colon
 \begin{gathered}
 \exists\,v\in\R^n\colon(\blockabs{v}_y<\mathfrak Y)\land(\varepsilon\Theta(y,s,v)>0)\\
 {}\land\blockparen[\big]{\blockabs{v^{\mathsf T}\mathsf B(y,s)-\mu(y,s)}_{y,*}<\vartheta\abs{\Theta(y,s,v)}}
 \end{gathered}}%
 \cfadd{definition:o-minimal-structure}\cfadd{definition:definable-function}\cfadd{def:base-family}\ifnocf.
\end{equation}
\cfload[.]
Then the following statements hold:
\begin{enumerate}[label=(\roman*),ref=\roman*]
\item\llabel{it:cap-open}
It holds for all $y\in O$, $\varepsilon\in\blockset{-1,1}$ that
$\mathcal V_\varepsilon(y)$ is open and definable.
\item\llabel{it:cap-disjoint}
It holds for all $y\in O$ that $\mathcal V_1(y)\cap\mathcal V_{-1}(y)=\emptyset$.
\item\llabel{it:cap-sections}
There exist an open $O'\in\mathcal T$, $r\in\N\cup\blockset{0}$, and
a definable $\alpha=\blockparen{\alpha_i}_{i=1}^r\in C^2(O',(0,\varrho)^r)$ with $O'\subseteq O$
such that for all $y\in O'$ it holds that
\begin{equation}\llabel{eq:cap-sections}
 \partial\mathcal V_1(y)\cap(0,\varrho)
 =\blockset{\alpha_i(y)\colon i\in\N\cap(0,r+1)}
 \qquad\text{and}\qquad
 \forall\,i\in\N\cap(0,r)\colon\alpha_i(y)<\alpha_{i+1}(y)\cfadd{def:point}.
\end{equation}
\end{enumerate}
\cfout
\end{athm}
\begin{aproof}
Throughout this proof let $R\colon D\times\R^n\to\R^{1\times n}$ satisfy for all
$\blockparen{y,s,v}\in D\times\R^n$ that $R(y,s,v)=v^{\mathsf T}\mathsf B(y,s)-\mu(y,s)$
and let $E=\blockset{\blockparen{y,s}\in D\colon s\in\partial\mathcal V_1(y)}$ \cfload.
\argument{the assumption that $G$, $\mathsf B$, $\mu$, and $\nu$ are continuous and definable;
the assumption that for all $y\in O$ it holds that $G(y)$ is symmetric and positive definite;
the fact that for all $\blockparen{y,s,v}\in D\times\R^n$ it holds that $\Theta(y,s,v)=\mu(y,s)v-\nu(y,s)$;
\cref{eq:cap-sign-norms,eq:cap-sign-test}; the open mapping theorem}{
that for all $\varepsilon\in\blockset{-1,1}$, $y\in O$ it holds that
$\blockset{\blockparen{x,s}\in D\colon s\in\mathcal V_\varepsilon(x)}$ and
$\mathcal V_\varepsilon(y)$ are open and definable\dott}
\argument{the assumption that for all $\blockparen{y,s}\in D$ it holds that $\mathsf B(y,s)$ is symmetric;
the fact that for all $\blockparen{y,s,v}\in D\times\R^n$ it holds that
$R(y,s,v)=v^{\mathsf T}\mathsf B(y,s)-\mu(y,s)$ and $\Theta(y,s,v)=\mu(y,s)v-\nu(y,s)$;
\cref{eq:cap-sign-norms}; the triangle inequality; the Cauchy--Schwarz inequality}{
that for all $\blockparen{y,s}\in D$, $v,w\in\R^n$ it holds that
\begin{equation}\llabel{eq:cap-sign-difference}
 \begin{aligned}
 \abs{\Theta(y,s,v)-\Theta(y,s,w)}
 &=\abs{R(y,s,v)w-R(y,s,w)v}\\
 &\le\blockabs{R(y,s,v)}_{y,*}\blockabs{w}_y+\blockabs{R(y,s,w)}_{y,*}\blockabs{v}_y\dott
 \end{aligned}
\end{equation}}
\argument{\cref{eq:cap-sign-test,eq:cap-sign-difference};
the assumption that $\mathfrak Y\vartheta<1$;
the fact that for all $u\in(0,\infty)$, $t\in(-\infty,0)$ it holds that
$\abs{u-t}=\abs u+\abs t>0$}{
that for all $y\in O$ it holds that $\mathcal V_1(y)\cap\mathcal V_{-1}(y)=\emptyset$\dott}
\argument{the fact that $\blockset{\blockparen{y,s}\in D\colon s\in\mathcal V_1(y)}$ is definable;
the fact that $E=\blockset{\blockparen{y,s}\in D\colon s\in\partial\mathcal V_1(y)}$;
the o-minimal dimension theorem}{
that $E$ is definable and that for all $y\in O$ it holds that
$\#\blockset{s\in(0,\varrho)\colon\blockparen{y,s}\in E}<\infty$\dott}
In the following let $\mathcal P=\blockset{V\in\Power{O}\colon V\text{ is open and definable}}$ \cfload.
\argument{the fact that $E$ is definable;
the fact that for all $y\in O$ it holds that
$\#\blockset{s\in(0,\varrho)\colon\blockparen{y,s}\in E}<\infty$;
the fact that $\mathcal P=\blockset{V\in\Power{O}\colon V\text{ is open and definable}}$;
the cylindrical $C^2$ cell decomposition theorem; the o-minimal dimension theorem}{
that there exists $\mathcal A\subseteq\mathcal P$ with $\#\mathcal A<\infty$ and
$\dim(O\backslash\bigcup_{V\in\mathcal A}V)<n$ such that for all $V\in\mathcal A$
there exist $r\in\N\cup\blockset{0}$ and
a definable $\alpha=\blockparen{\alpha_i}_{i=1}^r\in C^2(V,(0,\varrho)^r)$
such that for all $y\in V$ it holds that
\begin{equation}\llabel{eq:cap-finite-fibers}
 \blockset{s\in(0,\varrho)\colon\blockparen{y,s}\in E}
 =\blockset{\alpha_i(y)\colon i\in\N\cap(0,r+1)}
 \quad\text{and}\quad
 \forall\,i\in\N\cap(0,r)\colon\alpha_i(y)<\alpha_{i+1}(y)\cfadd{def:point}\dott
\end{equation}}
\argument{the assumption that $O\in\mathcal T$;
the assumption that $\mathcal T$ is a complete open family on $U$;
the fact that $\#\mathcal A<\infty$;
the fact that for all $V\in\mathcal A$ it holds that $V$ is open and definable;
the fact that $\dim(O\backslash\bigcup_{V\in\mathcal A}V)<n$}{
that $\mathcal T\cap\mathcal A\ne\emptyset$\dott}
\argument{the fact that $\mathcal T\cap\mathcal A\ne\emptyset$;
the fact that $\mathcal A\subseteq\mathcal P$;
the fact that $\mathcal P=\blockset{V\in\Power{O}\colon V\text{ is open and definable}}$;
the fact that $E=\blockset{\blockparen{y,s}\in D\colon s\in\partial\mathcal V_1(y)}$;
\cref{eq:cap-finite-fibers}}{
that there exist an open $O'\in\mathcal T$, $r\in\N\cup\blockset{0}$, and
a definable $\alpha=\blockparen{\alpha_i}_{i=1}^r\in C^2(O',(0,\varrho)^r)$ with $O'\subseteq O$
such that for all $y\in O'$ it holds that
\begin{equation}\llabel{eq:cap-chosen-sections}
 \partial\mathcal V_1(y)\cap(0,\varrho)
 =\blockset{\alpha_i(y)\colon i\in\N\cap(0,r+1)}
 \qquad\text{and}\qquad
 \forall\,i\in\N\cap(0,r)\colon\alpha_i(y)<\alpha_{i+1}(y)\cfadd{def:point}\dott
\end{equation}}
\end{aproof}

\begin{athm}{setting}{set:hessian}
Assume \cref{set:cap-comparison}, let $\mathfrak Y=1+A/b$, let $\vartheta=(8\mathfrak Y)^{-1}$,
let $\tau,\mathfrak l\in(0,\infty)$ satisfy
\begin{equation}\llabel{eq:cap-regularity}
 \tau+2b(\mathfrak K+1)/\mathfrak l<\vartheta,
\end{equation}
for every $y\in O$ let $\blockabs{\cdot}_y\colon\R^{m+1}\to[0,\infty)$ and
$\blockabs{\cdot}_{y,*}\colon\R^{1\times(m+1)}\to[0,\infty)$ satisfy
for all $v\in\R^{m+1}$, $w\in\R^{1\times(m+1)}$ that
\begin{equation}\llabel{eq:cap-hessian-norms}
 \blockabs{v}_y=(v^{\mathsf T}\bar g(y)v)^{1/2}
 \qquad\text{and}\qquad
 \blockabs{w}_{y,*}=(w(\bar g(y))^{-1}w^{\mathsf T})^{1/2},
\end{equation}
let $\mathsf B\colon O\times(0,\varrho)\to\R^{(m+1)\times(m+1)}$,
$\mu\colon O\times(0,\varrho)\to\R^{1\times(m+1)}$, and
$\nu\colon O\times(0,\varrho)\to\R$ satisfy for all
$y=\blockparen{\xi,t}\in O$, $s\in(0,\varrho)$ that
\begin{equation}\llabel{eq:cap-hessian}
 \mathsf B(y,s)=t^2\blockparen{\operatorname{Hess}^{\bar g}_y \mathsf F}(y,s)
 -t\partial_t \mathsf F(y,s)\bar g(y),
\end{equation}
\begin{equation}\llabel{eq:cap-mixed}
 \mu(y,s)=tD_y\partial_s \mathsf F(y,s),
 \qquad\text{and}\qquad \nu(y,s)=\partial_s^2 \mathsf F(y,s),
\end{equation}
let $\Theta\colon O\times(0,\varrho)\times\R^{m+1}\to\R$ satisfy for all
$\blockparen{y,s,v}\in O\times(0,\varrho)\times\R^{m+1}$ that
$\Theta(y,s,v)=\mu(y,s)v-\nu(y,s)$,
for every $y\in O$, $\varepsilon\in\blockset{-1,1}$ let
\begin{equation}\llabel{nri:rec}
 \mathcal V_\varepsilon(y)=\blockset[\bigg]{s\in(0,\varrho)\colon
 \begin{gathered}
 \exists\,v\in\R^{m+1}\colon(\blockabs{v}_y<\mathfrak Y)\land(\varepsilon\Theta(y,s,v)>0)\\
 {}\land\blockparen[\big]{\blockabs{v^{\mathsf T}\mathsf B(y,s)-\mu(y,s)}_{y,*}<\vartheta\abs{\Theta(y,s,v)}}
 \end{gathered}},
\end{equation}
and assume for all $y\in O'$ that
\begin{equation}\llabel{eq:cap-hessian-boundary}
 \partial\mathcal V_1(y)\cap(0,\varrho)\subseteq
 \blockset{\alpha_i(y)\colon i\in\mathfrak I}\ifnocf.
\end{equation}
\cfload[.]
\end{athm}

\begin{athm}{lemma}{nri:detect}
Assume \cref{set:hessian}, let $y=\blockparen{\xi,t}\in\mathfrak B$,
$s\in(0,\varrho)$, $j\in I$ satisfy $\abs{\phi_j(y,s)}=\mathsf U(y,s)\in[b,2b]$,
and assume
\begin{equation}\llabel{nri:regular}
 \abs{\partial_s\phi_j(y,s)}\ge\mathfrak l
 \qquad\text{and}\qquad
 a(y)\blockabs{D_y\phi_j(y,s)}_{y,*}\le\tau\abs{\partial_s\phi_j(y,s)}\ifnocf.
\end{equation}
\cfload[.]
Then
\begin{equation}\llabel{eq:cap-detect}
 \partial_s\abs{\phi_j}(y,s)\ne0
 \qquad\text{and}\qquad
 s\in\mathcal V_{\operatorname{sgn}(\partial_s\abs{\phi_j}(y,s))}(y)\ifnocf.
\end{equation}
\cfout[.]
\end{athm}
\begin{aproof}
Throughout this proof let $\zeta=\phi_j(y,s)$, let $\gamma=\partial_s \mathsf F(y,s)$,
let $w=\mathsf W(y,s)$, let $\upsilon=(\bar g(y))^{-1}\mathsf H_j(y)^{\mathsf T}$,
and let $v=\zeta^{-1}\upsilon$ \cfload.
\argument{\cref{eq:sphere-metric,eq:cap-hessian-norms};
the fact that $w=(\bar g(y))^{-1}\nabla_y \mathsf F(y,s)$;
the fact that $\upsilon=(\bar g(y))^{-1}\mathsf H_j(y)^{\mathsf T}$;
\cref{lem:sphere-field.it:sphere-metric} of \cref{lem:sphere-field};
the Cauchy--Schwarz inequality}{
that $a(y)=t$, $\blockabs{Da(y)}_{y,*}=1$, $Da(y)w=\partial_t \mathsf F(y,s)$,
$\upsilon^{\mathsf T}\bar g(y)=\mathsf H_j(y)$, and
\begin{equation}\llabel{eq:cap-dual}
 \forall\,w'\in\R^{1\times(m+1)}\colon
 \blockabs{w'}_{y,*}
 =\sup_{z\in\blockset{c\in\R^{m+1}\colon c^{\mathsf T}\bar g(y)c\le1}}\abs{w'z}\dott
\end{equation}}
\argument{\cref{eq:cap-stable,eq:cap-dual,eq:cap-hessian-norms,eq:cap-row};
the fact that $a(y)=t$; the fact that $v=\zeta^{-1}\upsilon$;
the fact that $\mathfrak Y=1+A/b$;
the fact that $Da(y)w=\partial_t \mathsf F(y,s)$;
the fact that $\upsilon^{\mathsf T}\bar g(y)=\mathsf H_j(y)$;
the assumption that $\partial_s \mathsf F(y,s)>0$; the fact that $\gamma=\partial_s \mathsf F(y,s)$;
the assumption that $\abs{\zeta}=\max_{i\in I}\abs{\phi_i(y,s)}\in[b,2b]$}{
that $\blockabs{\upsilon}_y=\blockabs{\mathsf H_j(y)}_{y,*}\le A$,
$\blockabs v_y\le A/b<\mathfrak Y$, and
\begin{equation}\llabel{eq:cap-connection-error}
 t\blockabs{t(\nabla\mathsf H_j)^*(y)w+\partial_t \mathsf F(y,s)\mathsf H_j(y)}_{y,*}
 \le\mathfrak K\gamma\abs{\zeta}\dott
\end{equation}}
\argument{the fact that for all $\blockparen{y',s'}\in O'\times(0,\varrho)$ it holds that
$\bar g(y')\mathsf W(y',s')=\nabla_y \mathsf F(y',s')$;
the assumption that $\mathsf F\in C^2(O\times(0,\varrho),\R)$;
\cref{lem:sphere-field.it:sphere-data} of \cref{lem:sphere-field};
the fact that $\mathsf H_j\in C^1(O',\R^{1\times(m+1)})$;
the fact that $\upsilon^{\mathsf T}\bar g(y)=\mathsf H_j(y)$;
the assumption that for all $c\in\R^{m+1}$ it holds that
$((\nabla\mathsf H_j)^*(y)w)c=(\nabla^{\bar g}_c\mathsf H_j)(y)w$;
the product rule for covariant derivatives; the Koszul formula; Schwarz's theorem}{
that
\begin{equation}\llabel{eq:cap-row-differentiation}
 D_y\blockparen{\mathsf H_j(\cdot)\mathsf W(\cdot,s)}(y)
 =(\nabla\mathsf H_j)^*(y)w+\upsilon^{\mathsf T}\blockparen{\operatorname{Hess}^{\bar g}_y \mathsf F}(y,s)
\end{equation}
\begin{equation}\llabel{eq:cap-row-label-derivative}
 \text{and}\qquad
 \mathsf H_j(y)\partial_s\mathsf W(y,s)=D_y\partial_s \mathsf F(y,s)\upsilon\dott
\end{equation}}
\argument{\cref{eq:cap-row-differentiation,eq:cap-row-label-derivative,eq:cap-hessian,eq:cap-mixed,eq:cap-row};
the fact that $a(y)=t$;
the fact that $\gamma=\partial_s \mathsf F(y,s)$; the fact that $\zeta=\phi_j(y,s)$;
the fact that $\upsilon^{\mathsf T}\bar g(y)=\mathsf H_j(y)$; the product rule}{
that
\begin{equation}\llabel{eq:cap-row-shift}
 \begin{aligned}
 \upsilon^{\mathsf T}\mathsf B(y,s)-\zeta\mu(y,s)
 &=t\gamma D_y\phi_j(y,s)-\gamma\zeta Da(y)\\
 &\quad-t\blockparen{t(\nabla\mathsf H_j)^*(y)w+\partial_t \mathsf F(y,s)\mathsf H_j(y)}
 \end{aligned}
\end{equation}
\begin{equation}\llabel{eq:cap-row-label}
 \text{and}\qquad \mu(y,s)\upsilon=\gamma\partial_s\phi_j(y,s)+\zeta\nu(y,s)\dott
\end{equation}}
\argument{\cref{eq:cap-row-label,nri:regular};
the fact that $v=\zeta^{-1}\upsilon$;
the fact that $\Theta(y,s,v)=\mu(y,s)v-\nu(y,s)$;
the fact that $\abs{\zeta}\ge b>0$; the fact that $\gamma>0$;
the assumption that $\mathfrak l>0$; the chain rule}{
that
\begin{equation}\llabel{eq:cap-row-sign}
 \Theta(y,s,v)=\gamma\zeta^{-1}\partial_s\phi_j(y,s)
 =\gamma\abs{\zeta}^{-1}\partial_s\abs{\phi_j}(y,s)\ne0\dott
\end{equation}}
\argument{\cref{eq:cap-row-shift,eq:cap-connection-error,eq:cap-row-sign,nri:regular,eq:cap-regularity};
the fact that $v=\zeta^{-1}\upsilon$; the fact that $\blockabs{Da(y)}_{y,*}=1$;
the fact that $t=a(y)$; the fact that $\abs\zeta\le2b$; the triangle inequality}{
that
\begin{equation}\llabel{eq:cap-row-residual}
 \begin{aligned}
 \blockabs{v^{\mathsf T}\mathsf B(y,s)-\mu(y,s)}_{y,*}
 &\le\tau\abs{\Theta(y,s,v)}+(\mathfrak K+1)\gamma\\
 &\le\blockparen{\tau+2b(\mathfrak K+1)/\mathfrak l}\abs{\Theta(y,s,v)}
 <\vartheta\abs{\Theta(y,s,v)}\dott
 \end{aligned}
\end{equation}}
\argument{\cref{nri:rec,eq:cap-row-sign,eq:cap-row-residual};
the fact that $\blockabs v_y<\mathfrak Y$;
the fact that $\gamma>0$}{
that $\partial_s\abs{\phi_j}(y,s)\ne0$ and
$s\in\mathcal V_{\operatorname{sgn}(\partial_s\abs{\phi_j}(y,s))}(y)$\dott}
\end{aproof}

\begin{athm}{lemma}{nri:separator}
Assume \cref{set:hessian}, let $y\in\mathfrak B$, $\varsigma\in(0,\varrho)$, $\lambda\in(b,2b)$,
for every $i\in\blockset{1,2}$ let $z_i\in\mathcal B_{\mathfrak c,y}$ satisfy
$\abs{Z(y,z_i)}\le\abs{Du(y)Y(y,z_i)}$,
assume $f(y,z_1)<\mathsf F(y,\varsigma)<f(y,z_2)$ and $\mathsf U(y,\varsigma)<b$,
assume for all $s\in(0,\varrho)$, $j\in I$ with $\abs{\phi_j(y,s)}=\lambda$ that
\begin{equation}\llabel{eq:cap-height}
 \abs{\partial_s\phi_j(y,s)}\ge\mathfrak l
 \qquad\text{and}\qquad
 a(y)\blockabs{D_y\phi_j(y,s)}_{y,*}\le\tau\abs{\partial_s\phi_j(y,s)},
\end{equation}
for every $G\in\mathcal G$ let $\Delta_G=\mathfrak e|_{Q^{-1}(\mathfrak O)}-G\circ Q|_{Q^{-1}(\mathfrak O)}$,
and let
\begin{equation}\llabel{eq:cap-order}
 \mathcal Q=\blockset[\bigg]{\blockparen{t_1,t_2}\in\mathsf D\colon
 \begin{gathered}
 ([t_1,t_2]\subseteq\mathsf J)\\
 {}\land\blockparen[\big]{\forall\,G\in\mathcal G\ \forall\,i\in\blockset{1,2}\colon
 \operatorname{sgn}(\Delta_G(t_i))=\operatorname{sgn}(f(y,z_i)-G(y))}
 \end{gathered}}\ifnocf.
\end{equation}
\cfload[.]
Then $\mathcal Q=\emptyset$ \cfout.
\end{athm}
\begin{aproof}
Throughout this proof let $\blockparen{t_1,t_2}\in\mathcal Q$,
let $\Upsilon\colon[0,\varrho]\to\R$ satisfy for all $s\in(0,\varrho)$, $\varpi\in\mathsf I$
that $\Upsilon(s)=\mathsf F(y,s)$ and $\Upsilon(\varpi)=E_\varpi(y)$,
and let $\mathsf S=\blockset{s\in(0,\varrho)\colon\mathsf U(y,s)<\lambda}$ \cfload.
\argument{\cref{nri:cap:selector,eq:cap-joint,eq:cap-row};
the assumption that $\mathsf F\in C^2(O\times(0,\varrho),\R)$;
the fact that $0<\#I<\infty$;
the fact that for all $s\in(0,\varrho)$ it holds that $\mathsf U(y,s)=\max_{j\in I}\abs{\phi_j(y,s)}$;
the fact that for all $s\in(0,\varrho)$, $\varpi\in\mathsf I$ it holds that
$\Upsilon(s)=\mathsf F(y,s)$ and $\Upsilon(\varpi)=E_\varpi(y)$;
the mean value theorem}{
that $\Upsilon$ is continuous and strictly increasing and that $\mathsf U(y,\cdot)$ is continuous\dott}
\argument{the fact that $\mathsf U(y,\cdot)$ is continuous;
the fact that $\mathsf S=\blockset{s\in(0,\varrho)\colon\mathsf U(y,s)<\lambda}$;
the assumption that $\mathsf U(y,\varsigma)<b$; the assumption that $\lambda\in(b,2b)$}{
that $\mathsf S$ is open, that $\varsigma\in\mathsf S$, and that
$[0,\varsigma]\backslash\mathsf S$ and $[\varsigma,\varrho]\backslash\mathsf S$ are nonempty and compact\dott}
In the following let $\zeta_-=\max([0,\varsigma]\backslash\mathsf S)$
and let $\zeta_+=\min([\varsigma,\varrho]\backslash\mathsf S)$ \cfload.
\argument{the fact that $\varsigma\in\mathsf S$;
the fact that $\zeta_-=\max([0,\varsigma]\backslash\mathsf S)$;
the fact that $\zeta_+=\min([\varsigma,\varrho]\backslash\mathsf S)$;
the fact that $\mathsf S=\blockset{s\in(0,\varrho)\colon\mathsf U(y,s)<\lambda}$;
the fact that $\mathsf U(y,\cdot)$ is continuous}{
that $0\le \zeta_-<\varsigma<\zeta_+\le\varrho$, $(\zeta_-,\zeta_+)\subseteq\mathsf S$, and
\begin{equation}\llabel{eq:cap-exits}
 \forall\,s\in\blockset{\zeta_-,\zeta_+}\cap(0,\varrho)\colon\mathsf U(y,s)=\lambda\dott
\end{equation}}
\argument{\cref{nri:speed,eq:cap-exits};
the fact that $(\zeta_-,\zeta_+)\subseteq\mathsf S$;
the fact that $\mathsf S=\blockset{s\in(0,\varrho)\colon\mathsf U(y,s)<\lambda}$;
the assumption that for all $i\in\blockset{1,2}$ it holds that
$\abs{Z(y,z_i)}\le\abs{Du(y)Y(y,z_i)}$;
the fact that $\lambda<2b$}{
that for all $s\in[\zeta_-,\zeta_+]\cap(0,\varrho)$, $i\in\blockset{1,2}$
it holds that $\Upsilon(s)\ne f(y,z_i)$\dott}
\argument{the fact that $\Upsilon$ is continuous and strictly increasing;
the assumption that $f(y,z_1)<\mathsf F(y,\varsigma)<f(y,z_2)$;
the fact that $\zeta_-<\varsigma<\zeta_+$;
the fact that for all $s\in[\zeta_-,\zeta_+]\cap(0,\varrho)$, $i\in\blockset{1,2}$
it holds that $\Upsilon(s)\ne f(y,z_i)$; the intermediate value theorem}{
that
\begin{equation}\llabel{eq:cap-bracket}
 f(y,z_1)\le\Upsilon(\zeta_-)<\Upsilon(\zeta_+)\le f(y,z_2)\dott
\end{equation}}
\argument{\cref{eq:cap-order,eq:cap-bracket};
the fact that $E_0,E_\varrho\in\mathcal G$;
the fact that $\Upsilon(0)=E_0(y)$;
the fact that $\Upsilon(\varrho)=E_\varrho(y)$}{
that
\begin{equation}\llabel{eq:cap-at-ends}
 (\zeta_-=0)\implies(\Delta_{E_0}(t_1)\le0<\Delta_{E_0}(t_2))
 \qquad\text{and}\qquad
 (\zeta_+=\varrho)\implies(\Delta_{E_\varrho}(t_1)<0\le\Delta_{E_\varrho}(t_2))\dott
\end{equation}}
\argument{\cref{nri:cap:end.it:cap-no-passage} of \cref{nri:cap:end};
\cref{eq:cap-order,eq:cap-at-ends};
the fact that $\mathsf S=\blockset{s\in(0,\varrho)\colon\mathsf U(y,s)<\lambda}$;
the fact that $[\zeta_-,\zeta_+]\subseteq\overline{\mathsf S}$;
the fact that $\lambda<2b$}{
that $0<\zeta_-<\zeta_+<\varrho$\dott}
\argument{\cref{eq:cap-exits,eq:cap-height};
the fact that for all $s\in(0,\varrho)$ it holds that $\mathsf U(y,s)=\max_{j\in I}\abs{\phi_j(y,s)}$;
the fact that $0<\#I<\infty$;
the fact that $\mathsf U(y,\zeta_-)=\mathsf U(y,\zeta_+)=\lambda>0$;
the fact that for all $s\in(\zeta_-,\zeta_+)$, $j\in I$ it holds that $\abs{\phi_j(y,s)}<\lambda$;
the fact that $\mathfrak l>0$; the fact that for all $j\in I$, $s\in(0,\varrho)$ with $\phi_j(y,s)\ne0$ it holds that
$\partial_s\abs{\phi_j}(y,s)=\operatorname{sgn}(\phi_j(y,s))\partial_s\phi_j(y,s)$}{
that there exist $\iota_-,\iota_+\in I$ such that
\begin{equation}\llabel{eq:cap-orient}
 \abs{\phi_{\iota_-}(y,\zeta_-)}=\abs{\phi_{\iota_+}(y,\zeta_+)}=\lambda
 \qquad\text{and}\qquad
 \partial_s\abs{\phi_{\iota_-}}(y,\zeta_-)<0<\partial_s\abs{\phi_{\iota_+}}(y,\zeta_+)\dott
\end{equation}}
\argument{\cref{eq:cap-height,eq:cap-exits,eq:cap-orient,nri:detect};
the assumption that $\lambda\in(b,2b)$}{
that $\zeta_-\in\mathcal V_{-1}(y)$ and $\zeta_+\in\mathcal V_1(y)$\dott}
\argument{\cref{lem:sphere-field.it:sphere-data,lem:sphere-field.it:sphere-metric} of \cref{lem:sphere-field};
\cref{eq:cap-hessian,eq:cap-mixed};
the assumption that $\mathsf F\in C^2(O\times(0,\varrho),\R)$;
the assumption that $\mathsf F$ is definable; the Koszul formula; Schwarz's theorem}{
that $\mathsf B$, $\mu$, and $\nu$ are continuous and definable
and that for all $\blockparen{y',s'}\in O\times(0,\varrho)$ it holds that $\mathsf B(y',s')$ is symmetric\dott}
\argument{\cref{lem:polar-type.it:polar-family} of \cref{lem:polar-type};
\cref{lem:sphere-field.it:sphere-data,lem:sphere-field.it:sphere-metric} of \cref{lem:sphere-field};
the assumption that $O\in\mathcal T$; the assumption that $O$ is open;
the fact that $\mathsf B$, $\mu$, and $\nu$ are continuous and definable;
the fact that for all $\blockparen{y',s'}\in O\times(0,\varrho)$ it holds that $\mathsf B(y',s')$ is symmetric;
the fact that $\mathfrak Y\vartheta=1/8$; \cref{eq:cap-hessian-norms,nri:rec};
\cref{lem:cap-hessian.it:cap-open,lem:cap-hessian.it:cap-disjoint} of \cref{lem:cap-hessian}}{
that $\mathcal V_{-1}(y)$ and $\mathcal V_1(y)$ are open and that
$\mathcal V_{-1}(y)\cap\mathcal V_1(y)=\emptyset$\dott}
\argument{\cref{eq:cap-hessian-boundary};
the fact that $\zeta_-\in\mathcal V_{-1}(y)$;
the fact that $\zeta_+\in\mathcal V_1(y)$;
the fact that $\mathcal V_{-1}(y)$ and $\mathcal V_1(y)$ are open;
the fact that $\mathcal V_{-1}(y)\cap\mathcal V_1(y)=\emptyset$;
the fact that $[\zeta_-,\zeta_+]$ is connected}{
that there exists $i\in\mathfrak I$ such that
$\alpha_i(y)\in(\zeta_-,\zeta_+)\cap\partial\mathcal V_1(y)$\dott}
\argument{\cref{eq:cap-bracket,eq:cap-labels};
the fact that $(\zeta_-,\zeta_+)\subseteq\mathsf S$;
the fact that $\mathsf S=\blockset{s\in(0,\varrho)\colon\mathsf U(y,s)<\lambda}$;
the fact that $\zeta_-<\alpha_i(y)<\zeta_+$;
the fact that $\mathsf G_i(y)=\mathsf F(y,\alpha_i(y))=\Upsilon(\alpha_i(y))$;
the fact that $\Upsilon$ is strictly increasing;
the fact that $\lambda<2b$}{
that $f(y,z_1)<\mathsf G_i(y)<f(y,z_2)$, $\mathsf U(y,\alpha_i(y))<\lambda<2b$,
and $\mathsf G_i(y)\in\mathcal E_{\mathcal C}(y)$\dott}
\argument{\cref{eq:cap-range}; the fact that $\mathsf G_i(y)\in\mathcal E_{\mathcal C}(y)$;
the fact that $\mathcal E_{\mathcal C}(y)=\mathcal L_{\mathfrak c,y}$}{
that there exists $\widetilde z\in\mathcal B_{\mathfrak c,y}$ such that $f(y,\widetilde z)=\mathsf F(y,\alpha_i(y))$\dott}
\argument{\cref{eq:cap-order}; \cref{nri:cap:sign.it:cap-strict} of \cref{nri:cap:sign};
the fact that $f(y,\widetilde z)=\mathsf F(y,\alpha_i(y))$;
the fact that $\mathsf U(y,\alpha_i(y))<2b$;
the fact that $\mathsf G_i\in\mathcal G$;
the fact that $f(y,z_1)<\mathsf G_i(y)<f(y,z_2)$}{
that $\mathfrak O\subseteq\mathcal X_i$ and $\Delta_{\mathsf G_i}(t_1)<0<\Delta_{\mathsf G_i}(t_2)$\dott}
\argument{\cref{eq:cap-order,eq:cap-path};
the fact that $\mathsf G_i\in\mathcal G$;
the fact that $\blockparen{t_1,t_2}\in\mathcal Q$;
the fact that $\Delta_{\mathsf G_i}(t_1)<0<\Delta_{\mathsf G_i}(t_2)$;
the intermediate value theorem; the extreme value theorem}{
that there exists $c\in(t_1,t_2)$ with $\Delta_{\mathsf G_i}(c)=0$
such that for all $\theta\in[t_1,c)$ it holds that $\Delta_{\mathsf G_i}(\theta)<0$\dott}
\argument{\cref{eq:cap-order};
\cref{lem:sphere-field.it:sphere-path} of \cref{lem:sphere-field};
the fact that $\blockparen{t_1,t_2}\in\mathcal Q$; the fact that $c\in(t_1,t_2)$;
the fact that $\mathsf J=Q^{-1}(\mathfrak O)\cap\omega^{-1}(\mathcal C)$;
the fact that $\mathfrak O\subseteq\mathcal X_i$; the fact that $\Delta_{\mathsf G_i}(c)=0$}{
that $Q(c)\in\mathcal X_i$, $f(Q(c),\omega(c))=\mathsf G_i(Q(c))$,
and $\omega(c)\in\mathcal Y_{\mathsf G_i,Q(c)}$\dott}
\argument{\cref{eq:cap-path,eq:cap-section-test};
the fact that $Q(c)\in\mathcal X_i$; the fact that $\omega(c)\in\mathcal Y_{\mathsf G_i,Q(c)}$;
the fact that $\Delta_{\mathsf G_i}(c)=0$;
the fact that for all $\theta\in[t_1,c)$ it holds that $\Delta_{\mathsf G_i}(\theta)<0$;
the fact that $\Delta_{\mathsf G_i}$ is differentiable at $c$}{
that $0\le\Delta_{\mathsf G_i}'(c)=\mathsf d(Q(c),\omega(c))-D\mathsf G_i(Q(c))Y(Q(c),\omega(c))<0$\dott}
\argument{the fact that $\blockparen{t_1,t_2}\in\mathcal Q$;
the fact that $0\le\Delta_{\mathsf G_i}'(c)<0$}{
that $\mathcal Q=\emptyset$\dott}
\end{aproof}

\section{Exclusion of a returning excursion}\label{pre:return}
\subsection{Two legs in one component of the attained energies}\label{nri:ann}

\begin{athm}{lemma}{lem:return-legs}
Assume \cref{set:exterior}, let $\mathfrak a\in\mathcal W$,
let $A,W\in\mathfrak T$ be open, assume $\mathfrak a|_A\in C^3(A,(0,\infty))$,
assume that $J\backslash\mathcal R_{\mathfrak a,1/16}$ is recurrent on $\mathcal D$,
let $G\in\mathcal D$ satisfy $G\subseteq B^{-1}(A)$,
let $u\colon G\to[0,\infty)$ satisfy for all $t\in G$ that $u(t)=(\mathfrak a(B(t)))^{-1}\rho(t)$,
let $\mathcal L=u^{-1}([0,1])$, let $\mathcal H=u^{-1}([3/8,1])$, let $c\in C(\mathcal L,W)$,
let $w\in C(W\times\R,\R)$ be bounded,
assume for all $\zeta\in W$, $\theta_1,\theta_2\in\R$ with $\theta_1\le \theta_2$ that $w(\zeta,\theta_1)\le w(\zeta,\theta_2)$,
let $\mathsf w\colon\mathcal L\to\R$ satisfy for all $t\in\mathcal L$ that
$\mathsf w(t)=w(c(t),\mathfrak e(t))$,
assume for all $s,t\in\mathcal L$ with $s\le t$ and $[s,t]\subseteq\mathcal L$ that
\begin{equation}\llabel{eq:legs-toll}
 \mathsf w(t)-\mathsf w(s)\le 1/512-16^{-1}\operatorname{diam}(u([s,t])),
\end{equation}
let $\ell\in\N$, let $I=\N\cap[1,\ell]$, let $\Delta=1/8192$,
let $\alpha=\blockparen{\alpha_i}_{i=1}^{\ell}\in\R^\ell$,
let $\mathfrak h=\blockparen{\mathfrak h_i}_{i=1}^{\ell}\in C(W,\R^\ell)$ be definable,
assume for all $i\in I$ with $i<\ell$ that $0\le\alpha_{i+1}-\alpha_i\le\Delta$,
assume for all $\zeta\in W$, $i\in I$, $r'\in\R$ that
\begin{equation}\llabel{eq:legs-grid}
 \abs{w(\zeta,\mathfrak h_i(\zeta))-\alpha_i}\le\Delta
 \qquad\text{and}\qquad
 \alpha_1-\Delta\le w(\zeta,r')\le\alpha_\ell+\Delta,
\end{equation}
let
\begin{equation}\llabel{eq:legs-times}
 \mathcal X=\blockset[\Bigg]{\blockparen{t_i}_{i=1}^4\in\mathcal L^4\colon
 \begin{gathered}
 (t_1<t_2\le t_3<t_4)\land([t_1,t_4]\subseteq u^{-1}([1/8,\infty)))\\
 {}\land(u(t_1)=u(t_4)=1/4)\land(u(t_2)=u(t_3)=1)\\
 {}\land([t_1,t_2]\cup[t_3,t_4]\subseteq\mathcal L)
 \end{gathered}},
\end{equation}
and for every $D'\in\mathcal D$, $\varphi_1,\varphi_2\in C(W,\R)$ let
\begin{equation}\llabel{eq:legs-tests}
 \mathcal Y_{D',\varphi_1,\varphi_2}=\blockset[\Bigg]{\blockparen{t_i}_{i=1}^4\in\mathcal X\colon
 \begin{gathered}
 ([t_1,t_4]\subseteq D')\\
 {}\land(\forall\,s\in[t_1,t_2]\cap\mathcal H\colon\mathfrak e(s)<\varphi_1(c(s)))\\
 {}\land(\forall\,s\in[t_3,t_4]\cap\mathcal H\colon\mathfrak e(s)>\varphi_2(c(s)))
 \end{gathered}}%
 \cfadd{def:late}\cfadd{definition:definable-function}\ifnocf.
\end{equation}
\cfload[.]
Then there exist definable $E_1,E_2\in C(W,\R)$ such that
\begin{enumerate}[label=(\roman*),ref=\roman*]
\item\llabel{it:legs-mass}
it holds for all $\zeta\in W$ that
\begin{equation}\llabel{nri:mass}
 E_1(\zeta)<E_2(\zeta)\qquad\text{and}\qquad w(\zeta,E_2(\zeta))-w(\zeta,E_1(\zeta))\ge1/256
\end{equation}
and
\item\llabel{it:legs-return}
it holds for all $D'\in\mathcal D$ that $\mathcal Y_{D',E_1,E_2}\ne\emptyset$.
\end{enumerate}
\cfout
\end{athm}
\begin{aproof}
Throughout this proof let $D'\in\mathcal D$, let
$\mathfrak m=1+\sup_{\blockparen{\zeta,r'}\in W\times\R}\abs{w(\zeta,r')}$,
let $\mathfrak q\in\N$ satisfy $48(\mathfrak q-1)\Delta>2\mathfrak m$,
and let $v\colon\mathcal J\to\R^k$ satisfy for all $t\in\mathcal J$ that
$v(t)=(\mathfrak a(B(t)))^{-1}n(t)$ \cfload.
\argument{\cref{lem:exterior-visits.it:exterior-large} of \cref{lem:exterior-visits};
the assumption that $\mathfrak a\in\mathcal W$;
the assumption that $J\backslash\mathcal R_{\mathfrak a,1/16}$ is recurrent on $\mathcal D$;
the assumption that $G\in\mathcal D$; the fact that $u=\abs{v|_G}$\cfadd{def:quotient};
the fact that for all $S\in\Power{J}$ with the property that $S$ is recurrent on $\mathcal D$
it holds that $G\cap S$ is recurrent on $\mathcal D$;
the fact that $G\backslash\mathcal R_{\mathfrak a,1/16}=u^{-1}([0,1/16))$}{
that $u^{-1}([0,1/16))$ and $u^{-1}((2,\infty))$ are recurrent on $\mathcal D$\dott}
\argument{\cref{lem:recurrence.it:ordered} of \cref{lem:recurrence};
the assumption that $\mathcal D$ is a time filter on $J$ with unbounded alternation for $\mathfrak A$ along $x$\cfadd{def:unbounded};
the assumption that for all $\mathcal G\subseteq\Power{J}$ with $\mathcal D\subseteq\mathcal G$
and with the property that $\mathcal G$ is a time filter on $J$ with unbounded alternation for $\mathfrak A$ along $x$
it holds that $\mathcal G=\mathcal D$;
the fact that $D'\cap G\in\mathcal D$; the fact that $2\mathfrak q+1\in\N$;
the fact that $u^{-1}([0,1/16))$ and $u^{-1}((2,\infty))$ are recurrent on $\mathcal D$}{
that there exists $\blockparen{\tau_i}_{i=0}^{2\mathfrak q}\in G^{2\mathfrak q+1}$ with
$[\tau_0,\tau_{2\mathfrak q}]\subseteq D'\cap G$ such that for all $i\in\N\cap[1,\mathfrak q]$ it holds that
\begin{equation}\llabel{eq:legs-visits}
 \tau_{2i-2}<\tau_{2i-1}<\tau_{2i},\qquad
 \max\blockset{u(\tau_{2i-2}),u(\tau_{2i})}<1/16,\qquad\text{and}\qquad u(\tau_{2i-1})>2\dott
\end{equation}}
In the following let $\mathfrak B=[\tau_0,\tau_{2\mathfrak q}]$ and let
\begin{equation}\llabel{eq:legs-intervals}
 \mathbb I=\blockset[\Bigg]{\blockparen{s,t}\in\mathfrak B^2\colon
 \begin{gathered}
 (s<t)\land(u(s)=u(t)=1/8)\\
 {}\land((s,t)\subseteq u^{-1}((1/8,\infty)))\land(1\in u((s,t)))
 \end{gathered}}\ifnocf.
\end{equation}
\cfload[.]
\argument{the assumption that $\mathfrak a|_A\in C^3(A,(0,\infty))$;
the fact that $\mathfrak B\subseteq B^{-1}(A)$; the fact that $\mathfrak B$ is compact; the fact that $B$ and $\rho$ are continuous;
the fact that $u|_{\mathfrak B}=\frac{\rho|_{\mathfrak B}}{\mathfrak a\circ B|_{\mathfrak B}}$;
the Heine--Cantor theorem}{
that $u|_{\mathfrak B}$ is continuous and that there exists $\xi\in(0,\infty)$ such that
for all $s,t\in\mathfrak B$ with $\abs{t-s}<\xi$ it holds that $\abs{u(t)-u(s)}<7/8$\dott}
\argument{\cref{eq:legs-visits,eq:legs-intervals};
the intermediate value theorem; the extreme value theorem;
the fact that $\mathfrak B=[\tau_0,\tau_{2\mathfrak q}]$;
the fact that $u|_{\mathfrak B}$ is continuous; the fact that $u(\tau_0)<1/8$; the fact that $u(\tau_{2\mathfrak q})<1/8$}{
that for all $r'\in\mathfrak B$ with $u(r')\ge1$ it holds that
\begin{equation}\llabel{eq:legs-enclose}
 \blockparen[\big]{\max\blockset{s\in[\tau_0,r']\colon u(s)=1/8},
 \min\blockset{t\in[r',\tau_{2\mathfrak q}]\colon u(t)=1/8}}\in\mathbb I\dott
\end{equation}}
\argument{\cref{eq:legs-intervals}; the fact that for all $s,t\in\mathfrak B$ with $\abs{t-s}<\xi$
it holds that $\abs{u(t)-u(s)}<7/8$; the fact that $1-1/8=7/8$}{
that for all $\blockparen{s,t}\in\mathbb I$ it holds that $t-s\ge\xi$
and that for all $\blockparen{s,t},\blockparen{s',t'}\in\mathbb I$
with $\blockparen{s,t}\ne\blockparen{s',t'}$ it holds that $(s,t)\cap(s',t')=\emptyset$\dott}
\argument{\cref{eq:legs-visits,eq:legs-intervals,eq:legs-enclose};
the fact that $u|_{\mathfrak B}$ is continuous; the intermediate value theorem}{
that for all $i\in\N\cap[1,\mathfrak q]$ there exists $\blockparen{s,t}\in\mathbb I$ such that
$\tau_{2i-2}<s<\tau_{2i-1}<t<\tau_{2i}$\dott}
\argument{the fact that for all $i\in\N\cap[1,\mathfrak q]$ there exists $\blockparen{s,t}\in\mathbb I$
such that $\tau_{2i-2}<s<\tau_{2i-1}<t<\tau_{2i}$;
the fact that for all $\blockparen{s,t}\in\mathbb I$ it holds that $t-s\ge\xi$;
the fact that for all $\blockparen{s,t},\blockparen{s',t'}\in\mathbb I$
with $\blockparen{s,t}\ne\blockparen{s',t'}$ it holds that $(s,t)\cap(s',t')=\emptyset$;
the fact that $\mathbb I\subseteq\mathfrak B^2$;
the fact that $\mathfrak B$ is bounded; the fact that $\xi>0$}{
that $\mathfrak q\le\#\mathbb I<\infty$\dott}
\argument{the fact that $\mathfrak q\le\#\mathbb I<\infty$;
the fact that for all $\blockparen{s,t}\in\mathbb I$ it holds that $s<t$;
the fact that for all $\blockparen{s,t},\blockparen{s',t'}\in\mathbb I$
with $\blockparen{s,t}\ne\blockparen{s',t'}$ it holds that $(s,t)\cap(s',t')=\emptyset$}{
that there exist $l\in\N$, $\blockparen{\sigma_i,\upsilon_i}_{i=1}^l\in\mathbb I^l$ with $l\ge \mathfrak q$ such that
\begin{equation}\llabel{eq:legs-order}
 \mathbb I=\blockset{\blockparen{\sigma_i,\upsilon_i}\colon i\in\N\cap[1,l]}
 \quad\text{and}\quad
 \forall\,i\in\N\cap[1,l)\colon \upsilon_i\le \sigma_{i+1}\dott
\end{equation}}
In the following let $\mathfrak I=\N\cap[1,l]$ and for every $i\in\mathfrak I$ let
$\mathsf T_i=[\sigma_i,\upsilon_i]\cap u^{-1}(\blockset{1})$ and let $\mathsf P_i=[\sigma_i,\upsilon_i]\cap u^{-1}(\blockset{1/4})$ \cfload.
\argument{\cref{eq:legs-intervals,eq:legs-order};
the fact that for all $i\in\mathfrak I$ it holds that $\mathsf T_i=[\sigma_i,\upsilon_i]\cap u^{-1}(\blockset{1})$
and $\mathsf P_i=[\sigma_i,\upsilon_i]\cap u^{-1}(\blockset{1/4})$;
the fact that $u|_{\mathfrak B}$ is continuous; the intermediate value theorem; the extreme value theorem}{
that for all $i\in\mathfrak I$ it holds that $\mathsf T_i$ and $\mathsf P_i$ are nonempty and compact and that
$\mathsf P_i\cap[\sigma_i,\min \mathsf T_i]$ and $\mathsf P_i\cap[\max \mathsf T_i,\upsilon_i]$ are nonempty and compact\dott}
In the following for every $i\in\mathfrak I$ let
\begin{equation}\llabel{eq:legs-contacts}
 \blockparen{s_{ij}}_{j=1}^4=
 \blockparen[\big]{\max(\mathsf P_i\cap[\sigma_i,\min \mathsf T_i]),\min \mathsf T_i,\max \mathsf T_i,\min(\mathsf P_i\cap[\max \mathsf T_i,\upsilon_i])}\ifnocf.
\end{equation}
\cfload[.]
\argument{\cref{eq:legs-intervals,eq:legs-order,eq:legs-contacts,eq:legs-times};
the fact that $u|_{\mathfrak B}$ is continuous; the intermediate value theorem;
the fact that for all $i\in\mathfrak I$ it holds that $\mathsf T_i=[\sigma_i,\upsilon_i]\cap u^{-1}(\blockset{1})$
and $\mathsf P_i=[\sigma_i,\upsilon_i]\cap u^{-1}(\blockset{1/4})$}{
that for all $i\in\mathfrak I$ it holds that $\blockparen{s_{ij}}_{j=1}^4\in\mathcal X$ and
$[s_{i1},s_{i4}]\subseteq \mathfrak B\subseteq D'\cap G$\dott}
\argument{\cref{eq:legs-enclose,eq:legs-order,eq:legs-intervals};
the fact that for all $\blockparen{s,t}\in\mathbb I$ there exists $i\in\mathfrak I$
such that $\blockparen{s,t}=\blockparen{\sigma_i,\upsilon_i}$}{
that for all $i\in\mathfrak I$ with $i<l$ it holds that $u([\upsilon_i,\sigma_{i+1}])\subseteq[0,1)$\dott}
\argument{\cref{eq:legs-order,eq:legs-contacts,eq:legs-intervals};
the fact that for all $i\in\mathfrak I$ with $i<l$ it holds that $u([\upsilon_i,\sigma_{i+1}])\subseteq[0,1)$;
the fact that for all $i\in\mathfrak I$ it holds that $\mathsf T_i=[\sigma_i,\upsilon_i]\cap u^{-1}(\blockset{1})$;
the fact that $u|_{\mathfrak B}$ is continuous; the intermediate value theorem}{
that for all $i\in\mathfrak I$ with $i<l$ it holds that
\begin{equation}\llabel{eq:legs-gap}
 [s_{i4},s_{i+1,1}]\subseteq\mathcal L,\qquad
 \upsilon_i\in[s_{i4},s_{i+1,1}],\qquad\text{and}\qquad u(\upsilon_i)=1/8\dott
\end{equation}}
\argument{\cref{eq:legs-gap,eq:legs-toll,eq:legs-times};
the fact that for all $i\in\mathfrak I$ it holds that $\blockparen{s_{ij}}_{j=1}^4\in\mathcal X$;
the fact that $1/512-16^{-1}(1/4-1/8)=-48\Delta$}{
that for all $i\in\mathfrak I$ with $i<l$ it holds that
$\mathsf w(s_{i+1,1})-\mathsf w(s_{i4})\le-48\Delta$\dott}
\argument{the fact that for all $i\in\mathfrak I$ with $i<l$ it holds that
$\mathsf w(s_{i+1,1})-\mathsf w(s_{i4})\le-48\Delta$;
the fact that for all $t\in\mathcal L$ it holds that $\abs{\mathsf w(t)}\le \mathfrak m$;
the fact that $l\ge \mathfrak q$; the fact that $48(\mathfrak q-1)\Delta>2\mathfrak m$}{
that
\begin{equation}\llabel{eq:legs-sum}
 \sum_{i=1}^l\blockparen{\mathsf w(s_{i4})-\mathsf w(s_{i1})}
 \ge\mathsf w(s_{l4})-\mathsf w(s_{11})+48(l-1)\Delta>0\dott
\end{equation}}
\argument{\cref{eq:legs-sum}; the fact that $\mathfrak I=\N\cap[1,l]$}{
that there exists $\iota\in\mathfrak I$ such that $\mathsf w(s_{\iota4})>\mathsf w(s_{\iota1})$\dott}
In the following let $\blockparen{t_i}_{i=1}^4=\blockparen{s_{\iota j}}_{j=1}^4$
and let $\lambda=\mathsf w(t_1)$ \cfload.
\argument{\cref{eq:legs-times,eq:legs-toll};
the fact that $\blockparen{t_i}_{i=1}^4\in\mathcal X$;
the fact that $\mathsf w(t_4)>\mathsf w(t_1)=\lambda$;
the fact that $1/512-16^{-1}(3/8-1/4)=-48\Delta$}{
that
\begin{equation}\llabel{eq:legs-side}
 \begin{gathered}
 \forall\,s\in[t_1,t_2]\colon(u(s)\ge3/8)\implies(\mathsf w(s)\le\lambda-48\Delta)\\
 \text{and}\qquad
 \forall\,s\in[t_3,t_4]\colon(u(s)\ge3/8)\implies(\mathsf w(s)\ge\lambda+48\Delta)\dott
 \end{gathered}
\end{equation}}
\argument{\cref{eq:legs-grid,eq:legs-side};
the fact that $u(t_2)=u(t_3)=1$;
the fact that for all $s\in\mathcal L$ it holds that $\mathsf w(s)=w(c(s),\mathfrak e(s))$}{
that $\alpha_1\le\lambda-47\Delta<\lambda+47\Delta\le\alpha_\ell$\dott}
In the following let
$\nu_1=\min\blockset{i\in I\colon\alpha_i\ge\lambda-32\Delta}$
and let $\nu_2=\min\blockset{i\in I\colon\alpha_i\ge\lambda+32\Delta}$ \cfload.
\argument{the fact that $\alpha_1\le\lambda-47\Delta<\lambda+47\Delta\le\alpha_\ell$;
the fact that $\nu_1=\min\blockset{i\in I\colon\alpha_i\ge\lambda-32\Delta}$;
the fact that $\nu_2=\min\blockset{i\in I\colon\alpha_i\ge\lambda+32\Delta}$;
the assumption that for all $i\in I$ with $i<\ell$ it holds that $0\le\alpha_{i+1}-\alpha_i\le\Delta$}{
that
\begin{equation}\llabel{eq:legs-cuts}
 \lambda-32\Delta\le\alpha_{\nu_1}\le\lambda-31\Delta
 \quad\text{and}\quad
 \lambda+32\Delta\le\alpha_{\nu_2}\le\lambda+33\Delta\dott
\end{equation}}
\argument{\cref{eq:legs-cuts,eq:legs-grid,eq:legs-side,eq:legs-tests};
the fact that $\blockparen{t_i}_{i=1}^4\in\mathcal X$;
the fact that $[t_1,t_4]\subseteq D'$; the fact that $\mathcal H=u^{-1}([3/8,1])$;
the fact that for all $s\in\mathcal L$ it holds that $\mathsf w(s)=w(c(s),\mathfrak e(s))$;
the assumption that for all $\zeta\in W$, $\theta_1,\theta_2\in\R$ with $\theta_1\le \theta_2$ it holds that $w(\zeta,\theta_1)\le w(\zeta,\theta_2)$}{
that $\alpha_{\nu_2}-\alpha_{\nu_1}\ge63\Delta$ and
$\blockparen{t_i}_{i=1}^4\in\mathcal Y_{D',\mathfrak h_{\nu_1},\mathfrak h_{\nu_2}}$\dott}
In the following let $\mathcal Z=\blockset{\blockparen{i,j}\in I^2\colon\alpha_j-\alpha_i\ge63\Delta}$ \cfload.
\argument{the fact that $\blockparen{\nu_1,\nu_2}\in\mathcal Z$;
the fact that $\blockparen{t_i}_{i=1}^4\in\mathcal Y_{D',\mathfrak h_{\nu_1},\mathfrak h_{\nu_2}}$}{
that for all $D''\in\mathcal D$ there exists $\blockparen{i,j}\in\mathcal Z$ such that
$\mathcal Y_{D'',\mathfrak h_i,\mathfrak h_j}\ne\emptyset$\dott}
\argument{\cref{eq:legs-tests}; the fact that $1\le\#\mathcal Z\le\ell^2$;
the fact that for all $\mathfrak G_1,\mathfrak G_2\in\mathcal D$, $\blockparen{i,j}\in\mathcal Z$ with $\mathfrak G_1\subseteq \mathfrak G_2$
it holds that $\mathcal Y_{\mathfrak G_1,\mathfrak h_i,\mathfrak h_j}\subseteq\mathcal Y_{\mathfrak G_2,\mathfrak h_i,\mathfrak h_j}$;
the fact that for all $\blockparen{\mathsf D_{ij}}_{\blockparen{i,j}\in\mathcal Z}\in\mathcal D^{\mathcal Z}$
it holds that $\bigcap_{\blockparen{i,j}\in\mathcal Z}\mathsf D_{ij}\in\mathcal D$;
the fact that for all $D''\in\mathcal D$ there exists $\blockparen{i,j}\in\mathcal Z$
such that $\mathcal Y_{D'',\mathfrak h_i,\mathfrak h_j}\ne\emptyset$}{
that there exists $\blockparen{i,j}\in\mathcal Z$ such that for all $D''\in\mathcal D$
it holds that $\mathcal Y_{D'',\mathfrak h_i,\mathfrak h_j}\ne\emptyset$\dott}
In the following let $E_1=\mathfrak h_i$ and let $E_2=\mathfrak h_j$ \cfload.
\argument{\cref{eq:legs-grid}; the fact that $\alpha_j-\alpha_i\ge63\Delta$;
the fact that $61\Delta\ge1/256$; the fact that $E_1=\mathfrak h_i$; the fact that $E_2=\mathfrak h_j$;
the assumption that for all $\zeta\in W$, $\theta_1,\theta_2\in\R$ with $\theta_1\le \theta_2$ it holds that $w(\zeta,\theta_1)\le w(\zeta,\theta_2)$}{
that for all $\zeta\in W$ it holds that $E_1(\zeta)<E_2(\zeta)$ and
$w(\zeta,E_2(\zeta))-w(\zeta,E_1(\zeta))\ge1/256$\dott}
\argument{the assumption that $\mathfrak h\in C(W,\R^\ell)$; the assumption that $\mathfrak h$ is definable;
the fact that $E_1=\mathfrak h_i$; the fact that $E_2=\mathfrak h_j$;
the fact that for all $D''\in\mathcal D$ it holds that $\mathcal Y_{D'',\mathfrak h_i,\mathfrak h_j}\ne\emptyset$}{
that $E_1$ and $E_2$ are continuous and definable and that for all $D''\in\mathcal D$
it holds that $\mathcal Y_{D'',E_1,E_2}\ne\emptyset$\dott}
\end{aproof}

\begin{athm}{lemma}{nri:legs}
Assume \cref{set:cap}, let $O\in\mathcal T$, $W\in\mathfrak T$ be open,
let $l\in\N\cup\blockset{0}$, let $I=\N\cap(0,l+1)$,
for every $i\in I$ let $\mathsf I_i\colon O\to\Power{\R}$ be a function,
assume for all $i\in I$, $y\in O$ that $\mathsf I_i(y)$ is convex,
assume for all $i\in I$, $y\in O$ that $\mathsf I_i(y)\subseteq\mathcal E_{\mathcal C}(y)$,
assume for all $i\in I$ that $\blockset{\blockparen{y,E}\in O\times\R\colon E\in \mathsf I_i(y)}$ is definable,
let $\mathsf J=Q^{-1}(O)\cap\omega^{-1}(\mathcal C)$,
assume for every nonempty interval $J'\subseteq\mathsf J$ that
$\exists\,i\in I\ \forall\,t\in J'\colon\mathfrak e(t)\in \mathsf I_i(Q(t))$,
let $\mathsf H=[1/2,1]$, let $\zeta\colon W\times \mathsf H\to\mathcal U$ be definable,
let $E_1,E_2\in C(W,\R)$ be definable, assume for all $y\in W$ that $E_1(y)<E_2(y)$,
let $\mathbb L\subseteq\mathfrak J$, let $c\in C(\mathbb L,W)$, $R\in C(\mathbb L,[0,1])$,
assume for all $t\in\mathbb L$ with $R(t)\in \mathsf H$ that $Q(t)=\zeta(c(t),R(t))$,
assume for all $V'\in\mathfrak T$ that $c^{-1}(V')\cup(J\backslash\mathbb L)\in\mathcal D$,
for every $\mathbf t=\blockparen{t_1,t_2,t_3,t_4}\in J^4$ with $t_1<t_2\le t_3<t_4$
let $\mathsf L_1(\mathbf t)=[t_1,t_2]$ and let $\mathsf L_2(\mathbf t)=[t_3,t_4]$,
for every $i\in\blockset{1,2}$ let $\varepsilon_i=(-1)^{i+1}$,
and assume for all $D'\in\mathcal D$ that
\begin{equation}\llabel{eq:return-two-arcs}
 \begin{gathered}
 \exists\,\mathbf t=\blockparen{t_1,t_2,t_3,t_4}\in\mathbb L^4\colon
 (t_1<t_2\le t_3<t_4)\land([t_1,t_4]\subseteq D'\cap\mathsf J)\\
 {}\land(\max\blockset{R(t_1),R(t_4)}<1/2)\land(R(t_2)=R(t_3)=1)\\
 {}\land\blockparen[\bigg]{\forall\,i\in\blockset{1,2}\colon
 (\mathsf L_i(\mathbf t)\subseteq\mathbb L)\land
 \blockparen[\big]{\forall\,t\in \mathsf L_i(\mathbf t)\cap R^{-1}(\mathsf H)\colon
 \varepsilon_i(\mathfrak e(t)-E_i(c(t)))<0}}
 \end{gathered}\cfadd{definition:definable-function}\ifnocf.
\end{equation}
\cfload[.]
Then there exist $j\in I$ and an open $W'\in\mathfrak T$ with $W'\subseteq W$
such that for all $y\in W'$, $v\in \mathsf H$ it holds that
\begin{equation}\llabel{nri:all}
 \zeta(y,v)\in O\qquad\text{and}\qquad
 [E_1(y),E_2(y)]\subseteq \mathsf I_j(\zeta(y,v))\subseteq\mathcal E_{\mathcal C}(\zeta(y,v))\ifnocf.
\end{equation}
\cfout[.]
\end{athm}
\begin{aproof}
Throughout this proof for every $j\in I$ let
$\mathsf T_j=\blockset{t\in\mathsf J\colon\mathfrak e(t)\in \mathsf I_j(Q(t))}$
and for every $j\in I$, $i\in\blockset{1,2}$ let
\begin{equation}\llabel{eq:return-side}
 \mathsf P_{j,i}=\blockset[\bigg]{\blockparen{y,v}\in\zeta^{-1}(O)\colon
 \exists\,E\in \mathsf I_j(\zeta(y,v))\colon\varepsilon_i(E-E_i(y))<0}\ifnocf.
\end{equation}
\cfload[.]
\argument{\cref{eq:return-two-arcs};
the fact that for every nonempty interval $J'\subseteq\mathsf J$ it holds that
$\exists\,j\in I\colon J'\subseteq \mathsf T_j$;
the fact that $\# I<\infty$; the assumption that $\mathcal D$ is a time filter on $J$\cfadd{def:filter}}{
that there exists $j\in I$ such that for all $D'\in\mathcal D$,
$i\in\blockset{1,2}$ there exist $s,t\in\mathbb L$ with
$s<t$, $[s,t]\subseteq D'\cap \mathsf T_j\cap\mathbb L$,
$\min\blockset{R(s),R(t)}<1/2$, and $\max\blockset{R(s),R(t)}=1$
such that for all $\theta\in[s,t]\cap R^{-1}(\mathsf H)$ it holds that
\begin{equation}\llabel{eq:return-side-hit}
 \varepsilon_i(\mathfrak e(\theta)-E_i(c(\theta)))<0\dott
\end{equation}}
In the following let $i\in\blockset{1,2}$, let $V'\in\mathfrak T$ be open,
assume $V'\subseteq W$, and let $\alpha\in C(V',\mathsf H)$ be definable \cfload.
\argument{\cref{eq:return-side-hit,eq:return-side};
the assumption that $c^{-1}(V')\cup(J\backslash\mathbb L)\in\mathcal D$;
the assumption that $c$ and $R$ are continuous;
the fact that $\alpha\in C(V',\mathsf H)$; the fact that $\mathsf H=[1/2,1]$;
the fact that $\mathsf T_j=\blockset{t\in\mathsf J\colon\mathfrak e(t)\in\mathsf I_j(Q(t))}$;
the intermediate value theorem;
the assumption that for all $t\in R^{-1}(\mathsf H)$ it holds that $Q(t)=\zeta(c(t),R(t))$}{
that there exists $\theta\in \mathsf T_j\cap c^{-1}(V')$ such that $R(\theta)=\alpha(c(\theta))$
and $\blockparen{c(\theta),\alpha(c(\theta))}\in \mathsf P_{j,i}$\dott}
\argument{\cref{eq:return-side};
the assumption that $\zeta$, $E_1$, and $E_2$ are definable;
the assumption that $\blockset{\blockparen{y,E}\in O\times\R\colon E\in\mathsf I_j(y)}$ is definable;
the assumption that $W\in\mathfrak T$; the fact that $\mathsf H=[1/2,1]$}{
that $\mathsf P_{j,i}$ is definable and that
$\mathsf P_{j,i}\subseteq W\times\mathsf H$\dott}
In the following let $\mathfrak N=\blockset{y\in W\colon\exists\,v\in\mathsf H\colon
\blockparen{y,v}\notin\mathsf P_{j,i}}$ \cfload.
\argument{the fact that $\mathsf P_{j,i}$ is definable;
the fact that $\mathfrak N=\blockset{y\in W\colon\exists\,v\in\mathsf H\colon
\blockparen{y,v}\notin\mathsf P_{j,i}}$;
the fact that for all open $V'\in\mathfrak T$ and all definable $\alpha\in C(V',\mathsf H)$
with $V'\subseteq W$ there exists $y\in V'$ such that $\blockparen{y,\alpha(y)}\in\mathsf P_{j,i}$;
the assumption that $B$ has complete open type on $\mathcal D$\cfadd{def:base};
the definable choice theorem; the cell decomposition theorem}{
that $\mathfrak N$ is definable and that $\mathfrak N\notin\mathfrak T$\dott}
\argument{the fact that $\mathfrak N$ is definable; the fact that $\mathfrak N\notin\mathfrak T$;
the fact that $\mathfrak N=\blockset{y\in W\colon\exists\,v\in\mathsf H\colon
\blockparen{y,v}\notin\mathsf P_{j,i}}$;
the assumption that $W\in\mathfrak T$;
the assumption that $B$ has complete open type on $\mathcal D$}{
that for all $\iota\in\blockset{1,2}$ there exists an open $\mathsf W_\iota\in\mathfrak T$
with $\mathsf W_\iota\subseteq W$ such that $\mathsf W_\iota\times\mathsf H\subseteq\mathsf P_{j,\iota}$\dott}
\argument{\cref{eq:return-side}; the fact that $(\mathsf W_1\cap \mathsf W_2)\times \mathsf H\subseteq \mathsf P_{j,1}\cap \mathsf P_{j,2}$;
the fact that $\mathsf W_1,\mathsf W_2\in\mathfrak T$; the fact that $\mathsf W_1$ and $\mathsf W_2$ are open;
the fact that $\mathsf W_1\cap\mathsf W_2\subseteq W$;
the assumption that for all $y\in O$ it holds that $\mathsf I_j(y)$ is convex;
the assumption that for all $y\in O$ it holds that $\mathsf I_j(y)\subseteq\mathcal E_{\mathcal C}(y)$;
the assumption that for all $y\in W$ it holds that $E_1(y)<E_2(y)$}{
that $\mathsf W_1\cap\mathsf W_2$ is open, that $\mathsf W_1\cap\mathsf W_2\in\mathfrak T$,
that $\mathsf W_1\cap\mathsf W_2\subseteq W$, and that for all
$y\in\mathsf W_1\cap\mathsf W_2$, $v\in\mathsf H$ it holds that $\zeta(y,v)\in O$ and
$[E_1(y),E_2(y)]\subseteq\mathsf I_j(\zeta(y,v))\subseteq\mathcal E_{\mathcal C}(\zeta(y,v))$\dott}
\end{aproof}

\subsection{An intermediate energy with small lifted derivatives}\label{nri:center}

\begin{athm}{lemma}{nri:centralmeasure}
Let $\mathcal S$ be an o-minimal structure, let $n,N\in\N$, $\varrho,\gamma\in(0,\infty)$,
$\alpha\in\R$, $\beta\in(\alpha,\infty)$, let $I=(1/2,1)$, let $J=(\alpha,\beta)$,
let $D\subseteq I\times J$ be open and definable, let $S\in C^1(D,(0,\varrho))$ be definable,
let $h\colon J\to[0,\infty)$ be definable and integrable,
let $M=\int_\alpha^\beta h(E)\dd E$, assume $M\ge1/256$,
for every $R\in I$ let $\mathsf D_R=\blockset{E\in J\colon\blockparen{R,E}\in D}$,
for every $E\in J$ let $\mathfrak D_E=\blockset{R\in I\colon\blockparen{R,E}\in D}$,
assume for all $R\in I$ that $\#\blockparen{J\backslash\mathsf D_R}<\infty$,
assume for all $\blockparen{R,E}\in D$ that $\partial_E S(R,E)>0$,
assume for all $R\in I$, $E\in J$, $s\in(0,\varrho)$ that
\begin{equation}\llabel{eq:return-multiplicities}
 \#\blockset{t\in \mathsf D_R\colon S(R,t)=s}\le n
 \quad\text{and}\quad
 \#\blockset{v\in \mathfrak D_E\colon(S(v,E)=s)\land(\partial_R S(v,E)\ne0)}\le N,
\end{equation}
and let
\begin{equation}\llabel{nri:inverse}
 B=\blockset[\bigg]{R\in I\colon
 \nexists\,E\in \mathsf D_R\colon
 (\partial_E S(R,E)\le\gamma h(E))\land(\abs{\partial_R S(R,E)}\le\gamma)}%
 \cfadd{definition:o-minimal-structure}\cfadd{definition:definable-function}\ifnocf.
\end{equation}
\cfload[.]
Then $\mathcal L^1(B)\le(128n+N)\varrho/\gamma$ \cfout.
\end{athm}
\begin{aproof}
\argument{\cref{eq:return-multiplicities}; the one-dimensional area formula;
the assumption that $S\in C^1(D,(0,\varrho))$;
the assumption that for all $\blockparen{R,E}\in D$ it holds that $\partial_E S(R,E)>0$}{
that for all $R\in I$ it holds that $\int_{\mathsf D_R}\partial_E S(R,t)\dd t\le n\varrho$
and that for all $E\in J$ it holds that $\int_{\mathfrak D_E}\abs{\partial_R S(v,E)}\dd v\le N\varrho$\dott}
\argument{\cref{nri:inverse};
the assumption that for all $\blockparen{R,E}\in D$ it holds that $\partial_E S(R,E)>0$;
the assumption that for all $E\in J$ it holds that $h(E)\ge0$}{
that for all $R\in B$, $E\in\mathsf D_R$ it holds that
\begin{equation}\llabel{eq:return-pointwise-cost}
 \gamma h(E)\le\partial_E S(R,E)+h(E)\abs{\partial_R S(R,E)}\dott
\end{equation}}
\argument{\cref{nri:inverse,eq:return-pointwise-cost}; the assumption that $D$, $S$, and $h$ are definable;
the assumption that for all $R\in I$ it holds that $\#\blockparen{J\backslash\mathsf D_R}<\infty$;
the assumption that $h$ is integrable;
the fact that $M=\int_\alpha^\beta h(E)\dd E$}{
that $B$ is measurable and that for all $R\in B$ it holds that
\begin{equation}\llabel{eq:return-missing}
 \gamma M\le\int_{\mathsf D_R}\blockparen{\partial_E S(R,E)+h(E)\abs{\partial_R S(R,E)}}\dd E\dott
\end{equation}}
\argument{\cref{eq:return-missing}; Tonelli's theorem;
the fact that for all $R\in I$ it holds that $\int_{\mathsf D_R}\partial_E S(R,t)\dd t\le n\varrho$;
the fact that for all $E\in J$ it holds that $\int_{\mathfrak D_E}\abs{\partial_R S(v,E)}\dd v\le N\varrho$;
the fact that $\mathcal L^1(I)=1/2$; the assumption that $\gamma>0$; the assumption that $M\ge1/256$}{
that $\gamma M\mathcal L^1(B)\le n\varrho/2+N\varrho M\le(128n+N)\varrho M$
and $\mathcal L^1(B)\le(128n+N)\varrho/\gamma$\dott}
\end{aproof}

\begin{athm}{lemma}{nri:central}
Assume \cref{set:anchored}, assume $K=1$,
let $E\in\mathcal T$ be open, assume $E\subseteq W$, let $\ell,p\in\N$,
let $\psi\in C^2(E,\R^\ell)$, $j\in C^2(E,\R^p)$ be bounded and definable,
let $\mathfrak D\subseteq E\times(0,1)$ be open and definable,
let $\mathsf e\in C^2(E\times(0,1),\R)$, $\sigma\in C^2(E\times(0,1),\R^k)$ be definable,
assume that $\sigma$ is bounded, let $q^*\colon\mathfrak D\to\R^m$,
$A^*\colon\mathfrak D\to\R^k$, and $\mu\colon\mathfrak D\to(0,\infty)$ be definable,
assume for all $\blockparen{y,v}\in\mathfrak D$ that
\begin{equation}\llabel{eq:central-reserve}
 (\mu(y,v))^2=\abs{A^*(y,v)}^2+(a(y))^2\abs{Dj(y)(G(y))^{-1}q^*(y,v)}^2,
\end{equation}
\begin{equation}\llabel{eq:central-disk}
 \nabla_y\mathsf e(y,v)=q^*(y,v)+a(y)D_y\sigma(y,v)^{\mathsf T}A^*(y,v),
\end{equation}
\begin{equation}\llabel{eq:central-label}
 \abs{\partial_v\sigma(y,v)}\le2k,\qquad\text{and}\qquad
 0<\partial_v\mathsf e(y,v)\le(1+2k)a(y)\mu(y,v),
\end{equation}
let $\gamma\in(0,1)$, $\varrho,\kappa\in(0,\infty)$, $\mathfrak K\in[1,\infty)$,
let $O\subseteq U\times(0,\infty)$ be open and definable, let $\mathfrak B\subseteq O$,
let $\mathsf L\colon O\to\R^{(m+1)\times(m+1)}$ be a function,
let $\mathsf F\in C^2(O\times(0,\varrho),\R)$ be definable,
assume for all $w\in O$, $s\in(0,\varrho)$ that $\partial_s\mathsf F(w,s)>0$,
let $\mathsf W\colon O\times(0,\varrho)\to\R^{m+1}$ satisfy for all
$w=\blockparen{u,\lambda}\in O$, $s\in(0,\varrho)$ that
$\mathsf W(w,s)=\operatorname{diag}((g(u))^{-1},1)\nabla_w\mathsf F(w,s)$,
let $\mathfrak P=(E\times I)\cap\zeta^{-1}(O)$,
let $\mathsf H\colon\mathfrak P\times(0,\varrho)\to\R$ satisfy for all
$\blockparen{y,R}\in\mathfrak P$, $s\in(0,\varrho)$ that
$\mathsf H(y,R,s)=\mathsf F(\zeta(y,R),s)$,
let $\mathfrak A=(E\times[1/2,1])\cap\zeta^{-1}(\mathfrak B)$,
and assume for all $\varepsilon\in(0,1)$ that
\begin{equation}\llabel{eq:central-packet}
 \exists\,\mathfrak V\in\mathcal T\ \forall\,y\in E\cap\mathfrak V\ \forall\,c\in\R^m\colon
 \abs{D\psi(y)c}\le\varepsilon\abs{Dj(y)c},
\end{equation}
\begin{equation}\llabel{eq:central-payment}
 \begin{gathered}
 \exists\,\mathfrak V\in\mathcal T\ \forall\,\blockparen{y,R}\in\mathfrak A\cap(\mathfrak V\times I)\ \forall\,\blockparen{c,t}\in\R^m\times\R\colon(\det D\zeta(y,R)\ne0)\\
 {}\land\blockparen[\big]{a(y)R\abs{\mathsf L(\zeta(y,R))D\zeta(y,R)\blockparen{c,t}}
 \le\kappa(a(y))^2\blockparen{(1+\varepsilon)\abs t+\mathfrak K\abs{D\psi(y)c}}},
 \end{gathered}
\end{equation}
\begin{equation}\llabel{eq:central-auxiliary}
 \begin{gathered}
 \text{and}\qquad
 \exists\,\mathfrak V\in\mathcal T\ \forall\,\blockparen{y,R}\in\mathfrak A\cap(\mathfrak V\times I)\ \forall\,s\in(0,\varrho)\ \forall\,\blockparen{c,t}\in\R^m\times\R\colon\\
 (D\zeta(y,R)\blockparen{c,t}=-\mathsf W(\zeta(y,R),s))\\
 {}\implies
 \blockparen[\bigg]{\max\blockset[\bigg]{\begin{gathered}
 (a(y))^{-1}\abs{c+(G(y))^{-1}\nabla_y\mathsf H(y,R,s)},\\
 (a(y))^{-2}\abs{(a(y))^2t+\partial_R\mathsf H(y,R,s)}
 \end{gathered}}
 \le\mathfrak K\abs{D\psi(y)c}+\varepsilon\abs t}\cfadd{definition:definable-function}\ifnocf.
 \end{gathered}
\end{equation}
\cfload[.]
Then there exists $\mathfrak E\in\mathcal T$ with $\mathfrak E\subseteq E$ such that for all
$\blockparen{y,R}\in\mathfrak A$, $v\in(0,1)$, $s\in(0,\varrho)$
with $y\in \mathfrak E$, $\blockparen{y,v}\in\mathfrak D$, $\mathsf H(y,R,s)=\mathsf e(y,v)$, and
\begin{equation}\llabel{eq:central-small}
 \max\blockset{a(y)\mu(y,v),\abs{\partial_R\mathsf H(y,R,s)}}\le\gamma\partial_s\mathsf H(y,R,s)
\end{equation}
it holds that
\begin{equation}\llabel{eq:central-conclusion}
 a(y)R\abs{\mathsf L(\zeta(y,R))\mathsf W(\zeta(y,R),s)}
 \le3\kappa\gamma\partial_s\mathsf H(y,R,s)\ifnocf.
\end{equation}
\cfout[.]
\end{athm}
\begin{aproof}
Throughout this proof let $\tau=(16\mathfrak K)^{-1}$,
let $\alpha=1+\sup_{y\in W}\norm{(G(y))^{-1}}$, let $\nu=(2\alpha)^{-1}\tau\gamma$, and let
\begin{equation}\llabel{eq:central-domain}
 \mathfrak I=\blockset[\Big]{\blockparen{y,R,v}\in\mathfrak P\times(0,1)\colon
 (\blockparen{y,v}\in\mathfrak D)\land
 (\exists\,s\in(0,\varrho)\colon\mathsf H(y,R,s)=\mathsf e(y,v))}\ifnocf.
\end{equation}
\cfload[.]
\argument{the assumption that $O$, $E$, and $\mathfrak D$ are open and definable;
the assumption that $\mathsf F$ and $\mathsf e$ are definable and twice continuously differentiable;
the fact that $\zeta$ is definable and twice continuously differentiable;
the fact that $\mathfrak P=(E\times I)\cap\zeta^{-1}(O)$;
the assumption that for all $\blockparen{y,R}\in\mathfrak P$, $s\in(0,\varrho)$ it holds that
$\mathsf H(y,R,s)=\mathsf F(\zeta(y,R),s)$;
the assumption that for all $w\in O$, $s\in(0,\varrho)$ it holds that $\partial_s\mathsf F(w,s)>0$;
\cref{eq:central-domain}; the chain rule; the mean value theorem; the implicit function theorem}{
that $\mathfrak I$ is open and definable,
that $\mathsf H\in C^2(\mathfrak P\times(0,\varrho),\R)$, that $\mathsf H$ is definable,
that for all $\blockparen{y,R}\in\mathfrak P$, $s\in(0,\varrho)$ it holds that
$\partial_s\mathsf H(y,R,s)>0$,
and that there exists a definable $\chi\in C^2(\mathfrak I,(0,\varrho))$
such that for all $z=\blockparen{y,R,v}\in\mathfrak I$, $s\in(0,\varrho)$ it holds that
\begin{equation}\llabel{eq:central-root}
 (\mathsf H(y,R,s)=\mathsf e(y,v))\iff(s=\chi(z))\dott
\end{equation}}
In the following let $\Upsilon\colon\mathfrak I\to\R^{k+1}$,
$\lambda\colon\mathfrak I\to(0,\infty)$, and $\pi\colon\mathfrak I\to\R$ satisfy for all
$z=\blockparen{y,R,v}\in\mathfrak I$ that
\begin{equation}\llabel{eq:central-partials}
 \Upsilon(z)=\blockparen{\sigma(y,v),\chi(z)},\quad
 \lambda(z)=\partial_s\mathsf H(y,R,\chi(z)),\quad\text{and}\quad
 \pi(z)=\partial_R\mathsf H(y,R,\chi(z)),
\end{equation}
and let
\begin{equation}\llabel{eq:central-tests}
 \mathfrak G=\blockset[\big]{\blockparen{y,R,v}\in\mathfrak I\colon
 \max\blockset{a(y)\mu(y,v),\abs{\pi(y,R,v)}}\le\gamma\lambda(y,R,v)}\ifnocf.
\end{equation}
\cfload[.]
\argument{\cref{eq:central-root,eq:central-partials};
the fact that $\chi$ and $\mathsf H$ are continuously differentiable;
the assumption that $\mathsf e$ is continuously differentiable; the chain rule}{
that for all $z=\blockparen{y,R,v}\in\mathfrak I$ it holds that
\begin{equation}\llabel{eq:central-implicit}
 \lambda(z)\partial_R\chi(z)=-\pi(z),\qquad
 \lambda(z)\partial_v\chi(z)=\partial_v\mathsf e(y,v),
\end{equation}
\begin{equation}\llabel{eq:central-base}
 \text{and}\qquad
 \nabla_y\mathsf H(y,R,\chi(z))=\nabla_y\mathsf e(y,v)-\lambda(z)\nabla_y\chi(z)\dott
\end{equation}}
\argument{\cref{eq:central-domain,eq:central-partials,eq:central-tests,eq:central-implicit,eq:central-label};
the fact that $\mathfrak I$, $\chi$, and $\mathsf H$ are definable;
the assumption that $\mu$, $\sigma$, and $a$ are definable;
the assumption that $\sigma$ is bounded and continuously differentiable;
the fact that $\chi\in C^2(\mathfrak I,(0,\varrho))$;
the fact that for all $z\in\mathfrak I$ it holds that $\lambda(z)>0$;
the assumption that $\gamma\in(0,1)$; the triangle inequality}{
that $\mathfrak G$ is definable, that $\Upsilon$ is bounded, definable, and continuously differentiable,
and that for all $z\in\mathfrak G$ it holds that
\begin{equation}\llabel{eq:central-transverse}
 \abs{\partial_R\chi(z)}\le\gamma,\qquad
 \abs{\partial_v\chi(z)}\le(1+2k)\gamma,\qquad\text{and}\qquad
 \norm{D_{R,v}\Upsilon(z)}\le2+4k\dott
\end{equation}}
In the following let
\begin{equation}\llabel{eq:central-exception}
 \mathfrak X=\blockset[\Big]{y\in E\colon
 \exists\,\blockparen{u,R,v}\in\mathfrak G\colon
 (u=y)\land(a(u)\norm{D_y\Upsilon(u,R,v)}>\nu)}\ifnocf.
\end{equation}
\cfload[.]
\argument{\cref{eq:central-exception,eq:central-domain,eq:central-tests};
the fact that $\mathfrak G$ is definable;
the fact that $\Upsilon$ is bounded, definable, and continuously differentiable;
the fact that $I=(-2,2)$; the assumption that $a$ is definable;
the definable choice theorem}{
that $\mathfrak X$ is definable and that there exist a bounded definable
$\varphi\colon E\to\R^2$ and a bounded definable $\vartheta\colon E\to\R^{k+1}$ such that
for all $y\in\mathfrak X$ it holds that
\begin{equation}\llabel{eq:central-choice}
 \blockparen{y,\varphi(y)}\in\mathfrak G,\qquad
 a(y)\norm{D_y\Upsilon(y,\varphi(y))}>\nu,\qquad\text{and}\qquad
 \vartheta(y)=\Upsilon(y,\varphi(y))\dott
\end{equation}}
\argument{\cref{lem:clearance.it:clear-family} of \cref{lem:clearance};
the assumption that $E\in\mathcal T$; the fact that $\mathfrak X$, $\varphi$, and $\vartheta$ are definable;
the definable $C^1$ cell decomposition theorem; the dimension theorem}{
that there exists an open $\mathcal A\in\mathcal T$ with $\mathcal A\subseteq E$ such that
$\mathfrak X\cap\mathcal A\subseteq\operatorname{int}(\mathfrak X)$,
$\varphi|_{\mathcal A}\in C^1(\mathcal A,\R^2)$, and
$\vartheta|_{\mathcal A}\in C^1(\mathcal A,\R^{k+1})$\cfadd{def:base-family}\dott}
\argument{\cref{eq:central-transverse,eq:central-choice};
the fact that $\mathcal A$ is open; the fact that $\mathfrak X\cap\mathcal A\subseteq\operatorname{int}(\mathfrak X)$;
the fact that $\varphi|_{\mathcal A}$, $\vartheta|_{\mathcal A}$, and $\Upsilon$ are continuously differentiable;
the chain rule; the triangle inequality}{
that for all $y\in\mathfrak X\cap\mathcal A$ it holds that
\begin{equation}\llabel{eq:central-contradiction}
 \nu<a(y)\norm{D_y\Upsilon(y,\varphi(y))}
 \le a(y)\blockparen{\norm{D\vartheta(y)}+(2+4k)\norm{D\varphi(y)}}\dott
\end{equation}}
\argument{\cref{lem:clearance.it:clear-family,lem:clearance.it:clear-observation} of \cref{lem:clearance};
the fact that $\mathcal A\in\mathcal T$; the fact that $\mathcal A$ is open;
the fact that $\varphi|_{\mathcal A}$ and $\vartheta|_{\mathcal A}$ are bounded, definable, and continuously differentiable;
the assumption that $\psi$ is bounded, definable, and continuously differentiable;
the fact that $\mathcal A\subseteq E$; the fact that $\blockbracket{3+4k}^{-1}\nu>0$; the fact that $\tau>0$;
the fact that for all $y\in U$ it holds that $\abs{y-y}\le a(y)$}{
that there exists $\mathcal B\in\mathcal T$ with $\mathcal B\subseteq\mathcal A$
such that for all $y\in\mathcal B$ it holds that
\begin{equation}\llabel{eq:central-clear}
 a(y)\max\blockset{\norm{D\vartheta(y)},\norm{D\varphi(y)}}\le\blockbracket{3+4k}^{-1}\nu
 \qquad\text{and}\qquad a(y)\norm{D\psi(y)}\le\tau\dott
\end{equation}}
\argument{\cref{eq:central-clear,eq:central-contradiction,eq:central-exception};
the fact that $\mathcal B\subseteq\mathcal A\subseteq E$}{
that $\mathcal B\cap\mathfrak X=\emptyset$ and that for all $z=\blockparen{y,R,v}\in\mathfrak G$
with $y\in\mathcal B$ it holds that $a(y)\norm{D_y\Upsilon(z)}\le\nu$\dott}
In the following let
$\mathfrak Y=\blockset{\blockparen{y,R,v}\in\mathfrak G\colon\blockparen{y,R}\in\mathfrak A}$
and let $\mathfrak m\colon\mathfrak Y\to[0,\infty)$ satisfy for all
$z=\blockparen{y,R,v}\in\mathfrak Y$ that
$\mathfrak m(z)=a(y)R\abs{\mathsf L(\zeta(y,R))\mathsf W(\zeta(y,R),\chi(z))}$ \cfload.
\argument{\cref{eq:central-packet,eq:central-payment,eq:central-auxiliary};
the fact that $\mathfrak Y=\blockset{\blockparen{y,R,v}\in\mathfrak G\colon\blockparen{y,R}\in\mathfrak A}$;
the fact that $\tau\in(0,1)$; the fact that $\mathcal B\in\mathcal T$;
the fact that $\mathcal T$ is a complete open family on $U$;
the fact that $\chi(\mathfrak I)\subseteq(0,\varrho)$; the fact that $\mathfrak A\subseteq E\times I$;
the fact that for all $z=\blockparen{y,R,v}\in\mathfrak Y$ it holds that
$\mathfrak m(z)=a(y)R\abs{\mathsf L(\zeta(y,R))\mathsf W(\zeta(y,R),\chi(z))}$;
\cref{eq:central-partials}}{
that there exists $\mathfrak E\in\mathcal T$ with $\mathfrak E\subseteq\mathcal B$
such that for all $z=\blockparen{y,R,v}\in\mathfrak Y$ with $y\in\mathfrak E$
it holds that
\begin{equation}\llabel{eq:central-amplified}
 \det D\zeta(y,R)\ne0,\qquad
 \forall\,w\in\R^m\colon\abs{D\psi(y)w}\le\tau\abs{Dj(y)w},
\end{equation}
\begin{equation}\llabel{eq:central-paid}
 \begin{gathered}
 \forall\,\blockparen{c,t}\in\R^m\times\R\colon
 (D\zeta(y,R)\blockparen{c,t}=-\mathsf W(\zeta(y,R),\chi(z)))\\
 {}\implies\blockparen[\big]{\mathfrak m(z)\le\kappa(a(y))^2\blockparen{(1+\tau)\abs t+\mathfrak K\abs{D\psi(y)c}}},
 \end{gathered}
\end{equation}
\begin{equation}\llabel{eq:central-field}
 \begin{gathered}
 \text{and}\qquad
 \forall\,\blockparen{c,t}\in\R^m\times\R\colon
 (D\zeta(y,R)\blockparen{c,t}=-\mathsf W(\zeta(y,R),\chi(z)))\\
 {}\implies\blockparen[\bigg]{\max\blockset[\bigg]{\begin{gathered}
 (a(y))^{-1}\abs{c+(G(y))^{-1}\nabla_y\mathsf H(y,R,\chi(z))},\\
 (a(y))^{-2}\abs{(a(y))^2t+\pi(z)}
 \end{gathered}}
 \le\mathfrak K\abs{D\psi(y)c}+\tau\abs t}\dott
 \end{gathered}
\end{equation}}
In the following let $z=\blockparen{y,R,v}\in\mathfrak Y$, assume $y\in\mathfrak E$,
and let $\mathsf X=-(G(y))^{-1}q^*(y,v)$ \cfload.
\argument{\cref{eq:central-amplified};
the fact that $z=\blockparen{y,R,v}\in\mathfrak Y$; the assumption that $y\in\mathfrak E$;
the fact that $\mathsf W(\zeta(y,R),\chi(z))\in\R^{m+1}$}{
that there exists $\blockparen{c,t}\in\R^m\times\R$ such that
$D\zeta(y,R)\blockparen{c,t}=-\mathsf W(\zeta(y,R),\chi(z))$\dott}
\argument{\cref{eq:central-domain,eq:central-partials,eq:central-tests,eq:central-reserve};
the fact that $z\in\mathfrak Y\subseteq\mathfrak G$; the assumption that $y\in\mathfrak E$;
the fact that $\mathsf X=-(G(y))^{-1}q^*(y,v)$;
the fact that $\mathfrak E\subseteq\mathcal B$;
the fact that for all $w=\blockparen{u,\iota,\varsigma}\in\mathfrak G$ with $u\in\mathcal B$
it holds that $a(u)\norm{D_y\Upsilon(w)}\le\nu$}{
that
\begin{equation}\llabel{eq:central-scaled}
 a(y)\max\blockset{\norm{D_y\sigma(y,v)},\abs{\nabla_y\chi(z)}}\le\nu
\end{equation}
\begin{equation}\llabel{eq:central-cost}
 \text{and}\qquad
 \max\blockset{a(y)\abs{A^*(y,v)},(a(y))^2\abs{Dj(y)\mathsf X},\abs{\pi(z)}}\le\gamma\lambda(z)\dott
\end{equation}}
\argument{\cref{eq:central-base,eq:central-disk,eq:central-scaled,eq:central-cost};
the fact that $\mathsf X=-(G(y))^{-1}q^*(y,v)$;
the fact that $\norm{(G(y))^{-1}}\le\alpha$;
the fact that $\nu=(2\alpha)^{-1}\tau\gamma$;
the assumption that $\gamma\in(0,1)$; the triangle inequality}{
that
\begin{equation}\llabel{eq:central-gradient}
 a(y)\abs{(G(y))^{-1}\nabla_y\mathsf H(y,R,\chi(z))+\mathsf X}
 \le\alpha\nu(1+\gamma)\lambda(z)\le\tau\gamma\lambda(z)\dott
\end{equation}}
In the following let $\Delta,\Theta,\Xi\in\R$ satisfy
\begin{equation}\llabel{eq:central-variables}
 \lambda(z)\Delta=a(y)\abs{c-\mathsf X},\quad
 \lambda(z)\Theta=(a(y))^2\abs t,\quad\text{and}\quad
 \lambda(z)\Xi=(a(y))^2\abs{D\psi(y)c}\ifnocf.
\end{equation}
\cfload[.]
\argument{\cref{eq:central-clear,eq:central-amplified,eq:central-cost,eq:central-variables};
the fact that $y\in\mathfrak E\subseteq\mathcal B$;
the fact that $\lambda(z)>0$;
the triangle inequality}{
that $\Delta,\Theta,\Xi\in[0,\infty)$ and $\Xi\le\tau\blockparen{\gamma+\Delta}$\dott}
\argument{\cref{eq:central-field,eq:central-cost,eq:central-gradient,eq:central-variables};
the fact that $D\zeta(y,R)\blockparen{c,t}=-\mathsf W(\zeta(y,R),\chi(z))$;
the fact that $\lambda(z)>0$;
the triangle inequality}{
that
\begin{equation}\llabel{eq:central-absorb}
 \Delta\le\tau\gamma+\mathfrak K\Xi+\tau\Theta
 \qquad\text{and}\qquad
 \Theta\le\gamma+\mathfrak K\Xi+\tau\Theta\dott
\end{equation}}
\argument{\cref{eq:central-absorb}; the fact that $\Xi\le\tau\blockparen{\gamma+\Delta}$;
the fact that $\tau=(16\mathfrak K)^{-1}$;
the assumption that $\mathfrak K\ge1$;
the fact that $\Delta,\Theta\in[0,\infty)$}{
that $\Delta+\Theta\le19\gamma/16+(\Delta+\Theta)/8$\dott}
\argument{the fact that $\Delta+\Theta\le19\gamma/16+(\Delta+\Theta)/8$;
the fact that $\Xi\le\tau\blockparen{\gamma+\Delta}$;
the fact that $\tau=(16\mathfrak K)^{-1}$; the fact that $\Delta,\Theta\in[0,\infty)$;
the assumption that $\gamma>0$}{
that $\Delta+\Theta\le2\gamma$ and $\mathfrak K\Xi\le3\gamma/16$\dott}
\argument{\cref{eq:central-paid,eq:central-variables};
the fact that $D\zeta(y,R)\blockparen{c,t}=-\mathsf W(\zeta(y,R),\chi(z))$;
the fact that $\lambda(z)>0$; the fact that $\Theta\le2\gamma$;
the fact that $\mathfrak K\Xi\le3\gamma/16$; the fact that $\tau\le1/16$;
the assumption that $\kappa>0$}{
that for all $w=\blockparen{u,\iota,\varsigma}\in\mathfrak Y$ with $u\in\mathfrak E$ it holds that
$\mathfrak m(w)\le3\kappa\gamma\lambda(w)$\dott}
\argument{\cref{eq:central-domain,eq:central-root,eq:central-partials,eq:central-tests};
the fact that $\mathfrak Y=\blockset{\blockparen{u,\iota,\varsigma}\in\mathfrak G\colon\blockparen{u,\iota}\in\mathfrak A}$;
the fact that $\mathfrak E\in\mathcal T$; the fact that $\mathfrak E\subseteq E$;
the fact that $\mathfrak A\subseteq\mathfrak P$;
the fact that for all $w=\blockparen{u,\iota,\varsigma}\in\mathfrak Y$ with $u\in\mathfrak E$ it holds that
$\mathfrak m(w)\le3\kappa\gamma\lambda(w)$;
the fact that for all $w=\blockparen{u,\iota,\varsigma}\in\mathfrak Y$ it holds that
$\mathfrak m(w)=a(u)\iota\abs{\mathsf L(\zeta(u,\iota))\mathsf W(\zeta(u,\iota),\chi(w))}$}{
that for all $\blockparen{u,\iota}\in\mathfrak A$, $\varsigma\in(0,1)$, $s\in(0,\varrho)$
with $u\in\mathfrak E$, $\blockparen{u,\varsigma}\in\mathfrak D$, $\mathsf H(u,\iota,s)=\mathsf e(u,\varsigma)$, and
$\max\blockset{a(u)\mu(u,\varsigma),\abs{\partial_R\mathsf H(u,\iota,s)}}\le\gamma\partial_s\mathsf H(u,\iota,s)$
it holds that
\begin{equation}\llabel{eq:central-final}
 a(u)\iota\abs{\mathsf L(\zeta(u,\iota))\mathsf W(\zeta(u,\iota),s)}\le3\kappa\gamma\partial_s\mathsf H(u,\iota,s)\dott
\end{equation}}
\end{aproof}

\begin{athm}{lemma}{lem:return-work}
Assume \cref{set:s3-visits}, assume $K=1$ and $k\ge2$,
assume that $x$ has the block bound $\mathcal I_{k-1}$ in $\mathcal S$,
let $p=m+1$, let $q\in\N$, $\kappa\in[1,\infty)$, $\gamma\in(0,1)$,
let $\mathfrak W\in\mathcal T$ be open, let $\mathsf Z\in C^1(\mathfrak W,\R^q)$ be bounded and definable,
let $O\subseteq \mathfrak W\times(0,\infty)$ be open and definable,
let $\mathsf L\in C^1(O,\R^{p\times p})$ be definable,
let $\mathsf u\colon U\times(0,\infty)\to(0,\infty)$ satisfy for all $\blockparen{\upsilon,t}\in U\times(0,\infty)$
that $\mathsf u(\upsilon,t)=(a(\upsilon))^{-1}t$, let $\mathfrak B=O\cap\mathsf u^{-1}([3/5,9/10])$,
assume for all $Y=\blockparen{\upsilon,t}\in\mathfrak B$, $v=\blockparen{c,\lambda}\in\R^m\times\R$ that
\begin{equation}\llabel{eq:return-payment}
 \abs{\mathsf L(Y)v}\le\kappa t\blockparen{\abs{D\mathsf Z(\upsilon)c}+\abs{D\mathsf u(Y)v}},
\end{equation}
let $\mathfrak I=[1/2,1]$, let $\varpi=1/8192$, and for every $A\subseteq W$ let
\begin{equation}\llabel{eq:return-range}
 \mathfrak E(A)=\blockset{\blockparen{\upsilon,E}\in A\times\R\colon
 \exists\,\iota\in S\colon(\blockparen{\upsilon,\iota}\in\mathcal O)\land(H(\upsilon,\iota)=E)}%
 \cfadd{def:rank-bound}\cfadd{definition:definable-function}\ifnocf.
\end{equation}
\cfload[.]
Then there exist an open $\mathfrak G\in\mathcal T$, a bounded $\mathsf w\in C(\mathfrak G\times\R,\R)$,
and a definable $\mathsf k\colon \mathfrak G\times\R\to[0,\infty)$ with $\mathfrak G\subseteq W$
such that the following statements hold:
\begin{enumerate}[label=(\roman*),ref=\roman*]
\item\llabel{it:return-density}
It holds for all $\upsilon\in \mathfrak G$, $\alpha,\tau\in\R$ with $\alpha<\tau$ that
$\mathsf k(\upsilon,\cdot)$ is integrable, that
$\#\blockset{E\in\R\colon(\blockparen{\upsilon,E}\in\mathfrak E(\mathfrak G))\land(\mathsf k(\upsilon,E)=0)}<\infty$,
and that
\begin{equation}\llabel{eq:return-density}
 \mathsf w(\upsilon,\tau)-\mathsf w(\upsilon,\alpha)=\int_\alpha^{\tau}\mathsf k(\upsilon,E)\dd E.
\end{equation}
\item\llabel{it:return-grid}
There exist $\ell\in\N$, $\alpha=\blockparen{\alpha_i}_{i=1}^{\ell}\in\R^\ell$
and a definable $\mathfrak h=\blockparen{\mathfrak h_i}_{i=1}^\ell\in C(\mathfrak G,\R^\ell)$
with $\forall\,\iota\in\N\cap(0,\ell)\colon0\le\alpha_{\iota+1}-\alpha_\iota\le\varpi$
such that for all $\upsilon\in \mathfrak G$, $E\in\R$, $i\in\N\cap[1,\ell]$ it holds that
\begin{equation}\llabel{eq:return-grid}
 \alpha_1-\varpi\le \mathsf w(\upsilon,E)\le\alpha_\ell+\varpi\qquad\text{and}\qquad
 \abs{\mathsf w(\upsilon,\mathfrak h_i(\upsilon))-\alpha_i}\le\varpi.
\end{equation}
\item\llabel{it:return-toll}
There exists $\mathcal B\in\mathcal D$ with $\mathcal B\cap\mathcal L\subseteq y^{-1}(\mathfrak G)$
such that for all $s,t\in \mathcal B\cap\mathcal L$ with $s\le t$ and $[s,t]\subseteq \mathcal B\cap\mathcal L$ it holds that
\begin{equation}\llabel{eq:return-toll}
 \mathsf w(y(t),\mathfrak e(t))-\mathsf w(y(s),\mathfrak e(s))
 \le1/512-16^{-1}\operatorname{diam}((\abs u)([s,t])).
\end{equation}
\item\llabel{it:return-small}
For all $\varrho\in(0,\infty)$ and all definable $\mathsf F\in C^2(O\times(0,\varrho),\R)$
with $\forall\,\blockparen{Y,s}\in O\times(0,\varrho)\colon\partial_s\mathsf F(Y,s)>0$
there exists $\mathfrak J\in\mathcal T$ with $\mathfrak J\subseteq \mathfrak G$ such that for all
$\upsilon\in\mathfrak J$, $R\in\mathfrak I$, $Y=\blockparen{\vartheta,t}\in\mathfrak B$, $s\in(0,\varrho)$
with $Y=\zeta(\upsilon,R)$, $1\le\gamma\mathsf k(\upsilon,\mathsf F(Y,s))\partial_s\mathsf F(Y,s)$,
and $\abs{D_Y\mathsf F(Y,s)\partial_R\zeta(\upsilon,R)}\le\gamma\partial_s\mathsf F(Y,s)$ it holds that
\begin{equation}\llabel{eq:return-small}
 t\abs{\mathsf L(Y)\operatorname{diag}((g(\vartheta))^{-1},1)\nabla_Y\mathsf F(Y,s)}
 \le3\kappa\gamma\partial_s\mathsf F(Y,s).
\end{equation}
\end{enumerate}
\cfout
\end{athm}
\begin{aproof}
Throughout this proof let $\mathsf b\colon W\times I\to U$ satisfy for all $\blockparen{\upsilon,R}\in W\times I$
that $\mathsf b(\upsilon,R)=b(\upsilon,Re)$,
let $\mathcal C=\blockset{\blockparen{\upsilon,R}\in W\times I\colon\mathsf b(\upsilon,R)\in\mathfrak W}$,
and let $\mathsf P=\blockparen{\mathsf P_i}_{i=1}^{q+1}\colon\mathcal C\to\R^{q+1}$ satisfy for all
$\blockparen{\upsilon,R}\in\mathcal C$ that
\begin{equation}\llabel{eq:return-extra-list}
 \mathsf P(\upsilon,R)=\blockparen{\mathsf Z(\mathsf b(\upsilon,R)),a(\upsilon)(a(\mathsf b(\upsilon,R)))^{-1}}\ifnocf.
\end{equation}
\cfload[.]
\argument{\cref{nri:glorder:dual.it:disk:root,nri:glorder:dual.it:disk:est} of \cref{nri:glorder:dual};
\cref{eq:disk:branch,nri:glorder:dualdef,lem:clearance};
the assumption that $W$ is open; the assumption that $W\in\mathcal T$;
the fact that for all $A,B'\in\mathcal T$ it holds that $A\cap B'\in\mathcal T$;
the fact that for all open $A\subseteq W$ and all $f\in C^1(A\times D,U)$
with $f=b|_{A\times D}$ it holds that $D_zf=(D_zb)|_{A\times D}$}{
that for all $\varepsilon\in(0,1)$ there exists $A\in\mathcal T$ with $A\subseteq W$
such that for all $\upsilon\in A$, $z'\in D$ it holds that
\begin{equation}\llabel{eq:return-foot-estimate}
 (a(\upsilon))^{-1}\norm{D_zb(\upsilon,z')}
 +\abs{1-a(\upsilon)(a(b(\upsilon,z')))^{-1}}\le\varepsilon\dott
\end{equation}}
\argument{\cref{eq:disk:branch,eq:return-foot-estimate,lem:clearance,eq:return-extra-list};
the fact that $W,\mathfrak W\in\mathcal T$;
the fact that for all $\blockparen{\upsilon,R}\in W\times I$ it holds that
$\partial_R\mathsf b(\upsilon,R)=D_z b(\upsilon,Re)e$ and $\mathsf b(\upsilon,R)=b(\upsilon,Re)$;
the fact that $\abs e=1$; the fact that $\mathfrak I\subseteq I$}{
that $\mathcal T$ is a complete open family on $U$\cfadd{def:base-family}
and that there exists an open $\mathcal G\in\mathcal T$ with $\mathcal G\times\mathfrak I\subseteq\mathcal C$
such that
\begin{equation}\llabel{eq:return-foot}
 \blockparen[\big]{(a(\upsilon))^{-1}\abs{\partial_R\mathsf b(\upsilon,R)}
 +\abs{\mathsf P_{q+1}(\upsilon,R)-1}}_{\blockparen{\upsilon,R}\in\mathcal G\times\mathfrak I}
 =o_{\mathcal T}(1)\cfadd{def:uniform}\dott
\end{equation}}
\argument{\cref{eq:return-foot,eq:return-extra-list};
\cref{lem:clearance.it:clear-ratio,lem:clearance.it:clear-persist,lem:clearance.it:clear-observation} of \cref{lem:clearance};
the assumption that $\mathfrak W$ is open; the assumption that $\mathsf Z$ is bounded and definable;
the assumption that $\mathsf Z\in C^1(\mathfrak W,\R^q)$;
the fact that $\mathsf b$ is definable and continuously differentiable;
the fact that for all $\blockparen{\upsilon,R}\in W\times I$ it holds that
$\abs{\mathsf b(\upsilon,R)-\upsilon}<a(\upsilon)$;
the chain rule; the quotient rule; the definable cell decomposition theorem}{
that $\mathcal C$ is open and definable, that $\mathsf P$ is definable and continuously differentiable,
and that there exists an open $\mathcal N\in\mathcal T$ with $\mathcal N\subseteq\mathcal G$
such that $\mathsf P(\mathcal N\times\mathfrak I)$ is bounded, that
$\forall\,\blockparen{\upsilon,R}\in\mathcal N\times\mathfrak I\colon\abs{\partial_R\mathsf P(\upsilon,R)}\le1$,
and that
\begin{equation}\llabel{eq:return-extra-small}
 \blockparen{\abs{\partial_R\mathsf P(\upsilon,R)}+\abs{\mathsf P_{q+1}(\upsilon,R)-1}}_{\blockparen{\upsilon,R}\in\mathcal N\times\mathfrak I}
 =o_{\mathcal T}(1)\dott
\end{equation}}
In the following let $\mathfrak l=8m(q+1)^{1/2}$ and let $\mathsf T\colon\mathcal N\times\mathfrak I\to[1,\infty)$
satisfy for all $\vartheta\in\mathcal N\times\mathfrak I$ that $\mathsf T(\vartheta)=1$ \cfload.
\argument{\cref{lem:rows,eq:return-extra-small,eq:return-extra-list};
the fact that $\blockset{A\in\mathcal T\colon A\subseteq\mathcal N}$ is a complete open family on $\mathcal N$;
the fact that $\mathfrak I$ is nonempty, bounded, and definable;
the fact that $\mathcal C\cap(\mathcal N\times I)$ is open and definable;
the fact that $\mathsf P$ is definable and continuously differentiable;
the fact that $\mathsf P(\mathcal N\times\mathfrak I)$ is bounded;
the fact that $\mathsf T$ is definable;
the fact that for all $\blockparen{\upsilon,R}\in\mathcal N\times\mathfrak I$ it holds that
$\abs{\partial_R\mathsf P(\upsilon,R)}\le\mathsf T(\upsilon,R)=1$;
the fact that for all $\blockparen{\upsilon,R}\in\mathcal C$ with $R>0$ it holds that
$\mathsf u(\zeta(\upsilon,R))=R\mathsf P_{q+1}(\upsilon,R)$;
the fact that $\mathfrak l=8m(q+1)^{1/2}$; the product rule; the triangle inequality}{
that there exist an open $\mathcal E\in\mathcal T$, $l\in\N$, and a bounded definable $\chi\in C^2(\mathcal E,\R^l)$
with $\mathcal E\subseteq\mathcal N$ such that for all $\varepsilon\in(0,1)$ there exists $\mathcal F\in\mathcal T$
with $\mathcal F\subseteq\mathcal E$ such that for all $\upsilon\in\mathcal F$, $R\in\mathfrak I$,
$v=\blockparen{c,\lambda}\in\R^m\times\R$ it holds that
\begin{equation}\llabel{nri:extra}
 \abs{D(\mathsf Z\circ\mathsf b)(\upsilon,R)v}
 +\abs{D(\mathsf u\circ\zeta)(\upsilon,R)v-\lambda}
 \le\mathfrak l\abs{D\chi(\upsilon)c}+\varepsilon\abs\lambda\dott
\end{equation}}
In the following let $\blockparen{\mathsf Y,\mathsf V}\colon\mathcal O\to\R^m\times\R^k$ and
$\mathsf A\colon\mathcal O\to\R^k$ satisfy for all $\mathfrak z=\blockparen{\upsilon,\iota}\in\mathcal O$ that
\begin{equation}\llabel{eq:return-physical}
 \blockparen{\mathsf Y(\mathfrak z),\mathsf V(\mathfrak z)}=(D\Lambda(\mathfrak z))^{-1}X(\Lambda(\mathfrak z))
 \qquad\text{and}\qquad
 \mathsf A(\mathfrak z)=(a(\upsilon))^{-1}\nabla_z H(\mathfrak z)\ifnocf.
\end{equation}
\cfload[.]
\argument{\cref{lem:disk-rows,nri:extra,eq:return-payment,eq:return-physical};
the fact that for all $R\in \mathfrak I$, $\upsilon\in W$ it holds that $0<a(\upsilon)R\le a(\upsilon)$;
the fact that $\chi$ is bounded, definable, and twice continuously differentiable;
the fact that $\mathcal E\in\mathcal T$; the fact that $\mathcal E\subseteq W$;
the fact that $\mathcal T$ is a complete open family on $U$;
the fact that for all $i\in\N$, $v_1\in\R^l$, $v_2\in\R^i$ it holds that
$\max\blockset{\abs{v_1},\abs{v_2}}\le\abs{\blockparen{v_1,v_2}}$;
the chain rule; the triangle inequality}{
that there exist an open $\mathfrak U\in\mathcal T$, $\mathfrak p\in\N$, $\mathfrak K\in[1,\infty)$,
a bounded definable $\varphi\in C^2(\mathfrak U,\R^{\mathfrak p})$,
and a bounded definable $\psi\in C^2(\mathfrak U,\R^{l+\mathfrak p})$
with $\mathfrak U\subseteq\mathcal E$, $\mathfrak K\ge\mathfrak l$, and
$\forall\,\upsilon\in\mathfrak U\colon\psi(\upsilon)=\blockparen{\chi(\upsilon),\varphi(\upsilon)}$
such that for all $\varepsilon\in(0,1)$ there exists $\mathfrak V\in\mathcal T$ with
$\mathfrak V\subseteq\mathfrak U$ such that for all $\upsilon\in\mathfrak V$, $R\in \mathfrak I$,
$v=\blockparen{c,\lambda}\in\R^m\times\R$ it holds that
\begin{equation}\llabel{eq:return-field}
 \begin{gathered}
 \forall\,\mathfrak z\in\mathcal O\cap(\blockset{\upsilon}\times S)\colon\\
 \max\blockset{\abs{\mathsf Y(\mathfrak z)+(G(\upsilon))^{-1}\nabla_y H(\mathfrak z)},
 \abs{a(\upsilon)\mathsf V(\mathfrak z)+\mathsf A(\mathfrak z)}}
 \le\varepsilon\abs{\mathsf A(\mathfrak z)}+\mathfrak K a(\upsilon)\abs{D\psi(\upsilon)\mathsf Y(\mathfrak z)},
 \end{gathered}
\end{equation}
\begin{equation}\llabel{eq:return-payment-disk}
 \begin{gathered}
 \det D\zeta(\upsilon,R)\ne0,\qquad
 (\zeta(\upsilon,R)\in\mathfrak B)\\
 {}\implies\blockparen[\big]{a(\upsilon)R\abs{\mathsf L(\zeta(\upsilon,R))D\zeta(\upsilon,R)v}
 \le\kappa(a(\upsilon))^2\blockparen{(1+\varepsilon)\abs\lambda+\mathfrak K\abs{D\psi(\upsilon)c}}},
 \end{gathered}
\end{equation}
\begin{equation}\llabel{eq:return-aux}
 \begin{gathered}
 \text{and}\quad\forall\,\Psi\in C^1(O,\R)\colon
 (\zeta(\upsilon,R)\in O)\implies\\
 \blockparen[\bigg]{\begin{gathered}
 (\operatorname{diag}(g(\mathsf b(\upsilon,R)),1)D\zeta(\upsilon,R)v=-\nabla\Psi(\zeta(\upsilon,R)))\\
 {}\implies\blockparen[\bigg]{\begin{gathered}
 (\abs{c+(G(\upsilon))^{-1}\nabla_\upsilon(\Psi\circ\zeta)(\upsilon,R)}
 \le a(\upsilon)(\mathfrak K\abs{D\psi(\upsilon)c}+\varepsilon\abs\lambda))\\
 {}\land(\abs{(a(\upsilon))^2\lambda+\partial_R(\Psi\circ\zeta)(\upsilon,R)}
 \le(a(\upsilon))^2(\mathfrak K\abs{D\psi(\upsilon)c}+\varepsilon\abs\lambda))
 \end{gathered}}
 \end{gathered}}\dott
 \end{gathered}
\end{equation}}
In the following let $\mathfrak T=\blockset{A\in\mathcal T\colon A\subseteq\mathfrak U}$,
let $\mathfrak O=\mathcal O\cap(\mathfrak U\times D)$, and let $\Pi\colon S\to\R^{k\times k}$
satisfy for all $\iota\in S$ that $\Pi(\iota)=\mathrm{Id}_k$ \cfload.
\argument{\cref{lem:clearance}; the fact that $\mathfrak U\in\mathcal T$;
the fact that $\mathfrak U$ is open; the assumption that $G=g+\nabla a Da$;
the assumption that $\sup_{\upsilon\in W}(\norm{G(\upsilon)}+\norm{(G(\upsilon))^{-1}})<\infty$;
the fact that for all $\upsilon\in U$ it holds that $\operatorname{rank}DP(\upsilon)=m$;
the assumption that $a\in C^3(U,(0,\infty))$; the assumption that $h\in C^3(U,\R^k)$;
the fact that for all $\upsilon\in U$ it holds that $g(\upsilon)=DP(\upsilon)^{\mathsf T}M_\upsilon DP(\upsilon)$
and that $M_\upsilon$ is symmetric and positive definite;
the assumption that $F_{\rm phys}$ is bounded, definable, and continuously differentiable;
the assumption that $\Omega$ is open and definable;
the fact that $\Lambda$ is definable and continuously differentiable;
the fact that $H=F_{\rm phys}\circ(\Lambda|_{\mathcal O})$; the fact that $\mathcal O=\Lambda^{-1}(\Omega)$; the assumption that $\mathsf M\circ P\in C^2(U,\R^{d\times d})$;
the chain rule}{
that $\mathfrak T$ is a complete open family on $\mathfrak U$\cfadd{def:base-family},
that for all open $A\in\mathfrak T$ and all bounded definable $f\in C^1(A,\R)$
it holds that $a Df=o_{\mathfrak T}(1)$,
that $G\in C^2(U,\R^{m\times m})$, that $G$ is definable, that for all $\upsilon\in U$ it holds that $G(\upsilon)$ is symmetric and positive definite,
that $\mathfrak O$ is open and definable, that $H|_{\mathfrak O}\in C^1(\mathfrak O,\R)$,
and that $H|_{\mathfrak O}$ is bounded and definable\dott}
In the following for every $\blockparen{\upsilon,E}\in\mathfrak E(\mathfrak U)$ let
\begin{equation}\llabel{eq:return-level}
 \mathcal K_{\upsilon,E}=\overline{\blockset[\Bigg]{\mathfrak w\in S\times\R^m\times\R^k\colon
 \begin{gathered}
 \exists\,\iota\in S\colon(\blockparen{\upsilon,\iota}\in\mathfrak O)\land(H(\upsilon,\iota)=E)\\
 {}\land(\mathfrak w=\blockparen{\iota,\nabla_y H(\upsilon,\iota),\mathsf A(\upsilon,\iota)})
 \end{gathered}}},
\end{equation}
and let $\mathfrak f\colon\mathfrak U\times S\times\R^m\times\R^k\to\R$ satisfy for all
$\upsilon\in\mathfrak U$, $\mathfrak w=\blockparen{\iota,c,\lambda}\in S\times\R^m\times\R^k$
that $\mathfrak f(\upsilon,\mathfrak w)=c^{\mathsf T}(G(\upsilon))^{-1}c+\abs\lambda^2$ \cfload.
\argument{\cref{lem:level-choice,eq:return-range,eq:return-physical,eq:return-level};
the fact that $S$ is nonempty, compact, and definable;
the fact that for all $\iota\in S$ it holds that $\Pi(\iota)=\mathrm{Id}_k$;
the fact that $\mathfrak U$ and $\mathfrak O$ are open and definable;
the fact that $H|_{\mathfrak O}$ is bounded, definable, and continuously differentiable;
the fact that $G$ and $a$ are definable and twice continuously differentiable;
the fact that $\mathfrak U\subseteq W$;
the assumption that $\sup_{\upsilon\in W}(\norm{G(\upsilon)}+\norm{(G(\upsilon))^{-1}})<\infty$;
the fact that for all $\upsilon\in U$ it holds that $G(\upsilon)$ is symmetric and positive definite;
the fact that for all $\upsilon\in\mathfrak U$, $\mathfrak w=\blockparen{\iota,c,\lambda}\in S\times\R^m\times\R^k$
it holds that $\mathfrak f(\upsilon,\mathfrak w)=c^{\mathsf T}(G(\upsilon))^{-1}c+\abs\lambda^2$}{
that there exists a definable
$\mathfrak m=\blockparen{\widehat\sigma,\widehat q,\widehat A}\colon\mathfrak E(\mathfrak U)\to S\times\R^m\times\R^k$
such that for all $\blockparen{\upsilon,E}\in\mathfrak E(\mathfrak U)$, $\mathfrak w\in\mathcal K_{\upsilon,E}$ it holds that
\begin{equation}\llabel{eq:return-selected}
 \mathfrak m(\upsilon,E)\in\mathcal K_{\upsilon,E}
 \qquad\text{and}\qquad
 \blockparen{\mathfrak f(\upsilon,\mathfrak m(\upsilon,E)),\mathfrak m(\upsilon,E)}
 \preceq_{\rm lex}\blockparen{\mathfrak f(\upsilon,\mathfrak w),\mathfrak w}\cfadd{def:profile-lex}\dott
\end{equation}}
In the following let $\mathcal Y=\mathfrak O\cap(\mathfrak U\times S)$ and for every $A\in\mathfrak T$ let
\begin{equation}\llabel{eq:return-arcs}
 \mathfrak L_A=\blockset[\big]{\blockparen{s,t}\in\mathcal L^2\colon
 (s<t)\land([s,t]\subseteq\mathcal L\cap y^{-1}(A))}\ifnocf.
\end{equation}
\cfload[.]
\argument{\cref{eq:return-physical,eq:return-arcs,lem:s3-visits};
the fact that $\mathcal L=z^{-1}(S)$; the fact that $\mathfrak T\subseteq\mathcal T$;
the fact that $x|_{\mathcal H}=\Lambda\circ\blockparen{y,z}$;
the assumption that $\Lambda^{-1}\in C^2(\Lambda(W\times D),W\times D)$;
the fact that $1/2\in(0,1)$}{
that for all $A\in\mathfrak T$ there exists $\mathcal B\in\mathcal D$ such that
$\mathcal B\cap\mathcal L\subseteq y^{-1}(A)$
and that for all $A\in\mathfrak T$, $\blockparen{s,t}\in\mathfrak L_A$
it holds that $\blockparen{y|_{[s,t]},z|_{[s,t]}}$ is a profile trajectory over $A$
for $\blockparen{\mathsf Y|_{\mathcal Y},\mathsf V|_{\mathcal Y}}$\cfadd{def:profile-arc}\dott}
\argument{\cref{nri:tilted:order,eq:return-selected,eq:return-field,eq:return-physical,eq:return-arcs,eq:s3-velocity};
the fact that $\mathfrak T$ is a complete open family on $\mathfrak U$;
the fact that for all open $A\in\mathfrak T$ and all bounded definable $f\in C^1(A,\R)$ it holds that $a Df=o_{\mathfrak T}(1)$;
the fact that $\mathfrak U$ and $\mathfrak O$ are open and definable;
the fact that $H|_{\mathfrak O}$ is bounded, definable, and continuously differentiable;
the fact that $G$ and $a$ are definable and twice continuously differentiable;
the fact that $\mathfrak U\subseteq W$;
the fact that for all $\upsilon\in U$ it holds that $G(\upsilon)$ is symmetric and positive definite;
the assumption that $\sup_{\upsilon\in W}(\norm{G(\upsilon)}+\norm{(G(\upsilon))^{-1}})<\infty$;
the fact that $\psi$ is bounded, definable, and twice continuously differentiable;
the fact that $\mathfrak m$ is definable; the fact that $\mathfrak K\ge1$;
the fact that for all $\tau\in(0,\infty)$ it holds that $\min\blockset{\tau,1/2}\in(0,1)$;
the fact that $S$ is nonempty, compact, and definable;
the fact that for all $\iota\in S$ it holds that $\Pi(\iota)=\mathrm{Id}_k$;
the fact that $\operatorname{diam}(S)=2$;
the fact that for all $A\in\mathfrak T$ there exists $\mathcal B\in\mathcal D$ such that
$\mathcal B\cap\mathcal L\subseteq y^{-1}(A)$;
the fact that for all $A\in\mathfrak T$, $\blockparen{s,t}\in\mathfrak L_A$
it holds that $\blockparen{y|_{[s,t]},z|_{[s,t]}}$ is a profile trajectory over $A$
for $\blockparen{\mathsf Y|_{\mathcal Y},\mathsf V|_{\mathcal Y}}$; the chain rule}{
that there exist an open $\mathcal A\in\mathfrak T$, $\mathfrak a,\mathfrak q\in\N$, $\mathfrak n\in\N\cup\blockset{0}$,
$\mathfrak r\in[1,\infty)$, a bounded definable $j\in C^2(\mathcal A,\R^{\mathfrak a})$,
a bounded definable $\mathsf J\in C^2(\mathcal A,\R^{\mathfrak q})$,
a bounded $w\in C(\mathcal A\times\R,\R)$,
and
$\blockparen{\mathsf e_i}_{i=1}^{\mathfrak n}\in(C^2(\mathcal A\times(0,1),\R))^{\mathfrak n}$,
$\blockparen{\mathsf v_i}_{i=1}^{\mathfrak n}\in(C(\mathcal A\times\R,[0,1]))^{\mathfrak n}$,
$\blockparen{f_i}_{i=1}^{\mathfrak n}\in(C^1(\mathcal A\times(0,1),(0,1+2k]))^{\mathfrak n}$,
$\blockparen{\sigma_i}_{i=1}^{\mathfrak n}\in(C^2(\mathcal A\times(0,1),S))^{\mathfrak n}$,
$\blockparen{\mathsf Q_i}_{i=1}^{\mathfrak n}\in((\mathcal A\times\R)^{\mathcal A\times(0,1)})^{\mathfrak n}$,
$\blockparen{\mathsf d_i}_{i=1}^{\mathfrak n}\in(C([0,1],[0,1+2k]))^{\mathfrak n}$
with $\forall\,i\in\N\cap(0,\mathfrak n+1)\ \forall\,\blockparen{\upsilon,v}\in\mathcal A\times(0,1)\colon
\mathsf Q_i(\upsilon,v)=\blockparen{\upsilon,\mathsf e_i(\upsilon,v)}$
such that
\begin{equation}\llabel{eq:return-stack}
 \forall\,\upsilon\in\mathcal A\ \forall\,E\in\R\colon
 w(\upsilon,E)=\sum_{i=1}^{\mathfrak n}\int_0^{\mathsf v_i(\upsilon,E)}f_i(\upsilon,v)\dd v,
\end{equation}
\begin{equation}\llabel{eq:return-dense}
 \forall\,\upsilon\in\mathcal A\colon
 \#\blockparen[\Big]{\blockset{E\in\R\colon\blockparen{\upsilon,E}\in\mathfrak E(\mathcal A)}
 \backslash\bigcup_{i=1}^{\mathfrak n}\mathsf e_i(\upsilon,(0,1))}<\infty,
\end{equation}
\begin{equation}\llabel{eq:return-label}
 \begin{gathered}
 \forall\,i\in\N\cap(0,\mathfrak n+1)\ \forall\,\blockparen{\upsilon,v}\in\mathcal A\times(0,1)\colon\\
 (\mathsf Q_i(\upsilon,v)\in\mathfrak E(\mathcal A))\land(\mathsf v_i(\mathsf Q_i(\upsilon,v))=v)
 \land(0<\partial_v\mathsf e_i(\upsilon,v)),
 \end{gathered}
\end{equation}
\begin{equation}\llabel{eq:return-selector}
 \begin{gathered}
 \forall\,i\in\N\cap(0,\mathfrak n+1)\ \forall\,\blockparen{\upsilon,v}\in\mathcal A\times(0,1)\colon\\
 (\sigma_i(\upsilon,v)=\widehat\sigma(\mathsf Q_i(\upsilon,v)))
 \land(\abs{\partial_v\sigma_i(\upsilon,v)}\le2k),
 \end{gathered}
\end{equation}
\begin{equation}\llabel{eq:return-amplified}
 \begin{gathered}
 \forall\,\varepsilon\in(0,1)\ \exists\,A\in\mathfrak T\ \forall\,\upsilon\in A\cap\mathcal A\ \forall\,c\in\R^m\colon\abs{D\psi(\upsilon)c}\le\varepsilon\abs{Dj(\upsilon)c},
 \end{gathered}
\end{equation}
\begin{equation}\llabel{eq:return-debit}
 \begin{gathered}
 \text{and}\qquad
 \forall\,\tau\in(0,\infty)\ \exists\,\mathcal B\in\mathcal D\ \forall\,\blockparen{s,t}\in\mathfrak L_{\mathcal A}\colon([s,t]\subseteq\mathcal B)\\
 {}\implies\blockparen[\bigg]{\begin{gathered}
 w(y(t),\mathfrak e(t))-w(y(s),\mathfrak e(s))\\
 {}\le\min\blockset[\bigg]{\tau,\mathfrak r\int_s^t\abs{D\mathsf J(y(v))y'(v)}\dd v
 -16^{-1}\int_s^t\abs{z'(v)}\dd v}
 \end{gathered}}\dott
 \end{gathered}
\end{equation}}
In the following let $\mathsf I=\N\cap(0,\mathfrak n+1)$
and let $\mu\colon\mathfrak E(\mathcal A)\to[0,\infty)$ satisfy for all
$\mathfrak z=\blockparen{\upsilon,E}\in\mathfrak E(\mathcal A)$ that
\begin{equation}\llabel{eq:return-reserve}
 \mu(\mathfrak z)=\blockparen{\abs{\widehat A(\mathfrak z)}^2+(a(\upsilon))^2\abs{Dj(\upsilon)(G(\upsilon))^{-1}\widehat q(\mathfrak z)}^2}^{1/2}\ifnocf.
\end{equation}
\cfload[.]
\argument{\cref{eq:return-stack,eq:return-reserve,eq:return-label};
\cref{nri:tilted:order.it:work-labels,nri:tilted:order.it:work-monotone,nri:tilted:order.it:work-range-order,nri:tilted:order.it:work-length,nri:tilted:order.it:work-density,nri:tilted:order.it:work-uniform}
of \cref{nri:tilted:order}}{
that for all $i\in\mathsf I$ it holds that $\mathsf e_i$, $\mathsf v_i$, $f_i$, and $\sigma_i$ are definable,
that $\mathsf d_i$ is nondecreasing, and that
\begin{equation}\llabel{eq:return-uniform}
 \blockparen[\bigg]{\sup_{t\in[0,1]}\abs{\int_0^t f_i(\upsilon,v)\dd v-\mathsf d_i(t)}}_{\upsilon\in\mathcal A}=o_{\mathfrak T}(1),
\end{equation}
that for all $i\in\mathsf I$, $\upsilon\in\mathcal A$ it holds that $\mathsf v_i(\upsilon,\cdot)$ is nondecreasing,
that for all $i,\iota\in\mathsf I$, $\upsilon\in\mathcal A$, $v,t\in(0,1)$ with $i<\iota$ it holds that
$\mathsf e_i(\upsilon,v)<\mathsf e_\iota(\upsilon,t)$,
and that for all $i\in\mathsf I$, $\blockparen{\upsilon,v}\in\mathcal A\times(0,1)$ it holds that
\begin{equation}\llabel{eq:return-speed}
 0<\partial_v\mathsf e_i(\upsilon,v)=a(\upsilon)f_i(\upsilon,v)\mu(\mathsf Q_i(\upsilon,v))\dott
\end{equation}}
In the following let $\mathsf B\colon\mathcal A\times(0,1)\to\mathcal A$ satisfy
for all $\blockparen{\upsilon,v}\in\mathcal A\times(0,1)$ that $\mathsf B(\upsilon,v)=\upsilon$ \cfload.
\argument{\cref{eq:return-label}; the $C^1$ cell decomposition theorem; the dimension theorem for definable fibers;
the fact that $\mathfrak T$ is a complete open family on $\mathfrak U$;
the fact that $\mathcal A\in\mathfrak T$; the fact that $\mathcal A$ is open;
the fact that $\#\mathsf I<\infty$; the fact that $\mathfrak m$ is definable;
the fact that for all $i\in\mathsf I$ it holds that $\mathsf Q_i$ is definable}{
that there exist an open $\mathcal X\in\mathfrak T$ and
$\blockparen{\mathfrak D_i}_{i=1}^{\mathfrak n}\in(\Power{\mathcal A\times(0,1)})^{\mathfrak n}$
with $\mathcal X\subseteq\mathcal A$ such that for all $i\in\mathsf I$, $\upsilon\in\mathcal X$
it holds that $\mathfrak D_i$ is open and definable,
that $(\mathfrak m\circ\mathsf Q_i)|_{\mathfrak D_i}\in C^1(\mathfrak D_i,\R^{m+2k})$,
and that $\#\blockset{v\in(0,1)\colon\blockparen{\upsilon,v}\notin\mathfrak D_i}<\infty$\dott}
\argument{\cref{eq:return-label,eq:return-selector,eq:return-selected,lem:level-chain};
the fact that $\mathsf B$ is continuously differentiable and definable;
the fact that for all $\blockparen{\upsilon,v}\in\mathcal A\times(0,1)$ it holds that $D_\upsilon\mathsf B(\upsilon,v)=\mathrm{Id}_m$;
the fact that for all $i\in\mathsf I$ it holds that $\mathfrak D_i$ is open and definable,
that $\mathsf e_i$ is definable and continuously differentiable,
and that $(\mathfrak m\circ\mathsf Q_i)|_{\mathfrak D_i}\in C^1(\mathfrak D_i,\R^{m+2k})$}{
that for all $i\in\mathsf I$, $\blockparen{\upsilon,v}\in\mathfrak D_i$ it holds that
\begin{equation}\llabel{eq:return-chain}
 \nabla_\upsilon\mathsf e_i(\upsilon,v)=\widehat q(\mathsf Q_i(\upsilon,v))
 +a(\upsilon)D_\upsilon\sigma_i(\upsilon,v)^{\mathsf T}\widehat A(\mathsf Q_i(\upsilon,v))\dott
\end{equation}}
In the following let $\mathfrak P=\bigcup_{i\in\mathsf I}\mathsf Q_i(\mathfrak D_i)$
and let $\mathsf h\colon \mathcal A\times\R\to[0,\infty)$ satisfy for all $\blockparen{\upsilon,E}\in \mathcal A\times\R$ that
\begin{equation}\llabel{eq:return-h}
 \mathsf h(\upsilon,E)=
 \begin{cases}
 (a(\upsilon)\mu(\upsilon,E))^{-1}&\colon\blockparen{\upsilon,E}\in\mathfrak P\\
 0&\colon\blockparen{\upsilon,E}\notin\mathfrak P\ifnocf.
 \end{cases}
\end{equation}
\cfload[.]
\argument{\cref{eq:return-label,eq:return-uniform,eq:return-speed};
the fact that for all $i\in\mathsf I$, $\upsilon\in\mathcal A$ it holds that
$\mathsf v_i(\upsilon,\cdot)$ is nondecreasing and that $\mathsf e_i(\upsilon,\cdot)$ is continuous;
the intermediate value theorem}{
that for all $i\in\mathsf I$, $\upsilon\in\mathcal A$, $E\in\R$ it holds that
\begin{equation}\llabel{eq:return-truncate}
 \mathsf d_i(0)=0\qquad\text{and}\qquad
 \blockset{v\in(0,1)\colon\mathsf e_i(\upsilon,v)<E}=(0,\mathsf v_i(\upsilon,E))\dott
\end{equation}}
\argument{\cref{eq:return-stack,eq:return-label,eq:return-h,eq:return-chain,eq:return-speed,eq:return-dense,eq:return-reserve,eq:return-truncate};
\cref{nri:tilted:order.it:work-monotone,nri:tilted:order.it:work-ranges,nri:tilted:order.it:work-range-order}
of \cref{nri:tilted:order}; the change of variables theorem;
the fact that $\#\mathsf I<\infty$;
the fact that for all $i\in\mathsf I$, $\upsilon\in\mathcal X$ it holds that
$\#\blockset{v\in(0,1)\colon\blockparen{\upsilon,v}\notin\mathfrak D_i}<\infty$;
the fact that for all $i\in\mathsf I$ it holds that $\mathfrak D_i$ and $\mathsf Q_i$ are definable;
the fact that $\mathfrak m$, $a$, $G$, and $j$ are definable}{
that $\mathsf h$ is definable and that for all $\upsilon\in \mathcal X$, $\alpha,\tau\in\R$
with $\alpha<\tau$ it holds that $\mathsf h(\upsilon,\cdot)$ is integrable,
that $\#\blockset{E\in\R\colon\blockparen{\upsilon,E}\in\mathfrak E(\mathcal A)\backslash\mathfrak P}<\infty$,
and that $w(\upsilon,\tau)-w(\upsilon,\alpha)=\int_\alpha^{\tau}\mathsf h(\upsilon,E)\dd E$\dott}
In the following let $\mathfrak M=\sum_{i=1}^{\mathfrak n}\mathsf d_i(1)$ and for every $i\in\mathsf I$ let
$\mathsf D_i\colon[0,1]\to\R$ satisfy for all $t\in[0,1]$ that $\mathsf D_i(t)=\sum_{\iota=1}^{i-1}\mathsf d_{\iota}(1)+\mathsf d_i(t)$ \cfload.
\argument{\cref{eq:return-stack,eq:return-label,eq:return-uniform};
\cref{nri:tilted:order.it:work-monotone,nri:tilted:order.it:work-range-order} of \cref{nri:tilted:order};
\cref{eq:return-truncate};
the intermediate value theorem}{
that $\overline{\blockset{0}\cup\bigcup_{i\in\mathsf I}\mathsf D_i((0,1))}=[0,\mathfrak M]$,
that for all $i\in\mathsf I$, $v\in(0,1)$ it holds that $\blockparen{w(\mathsf Q_i(\upsilon,v))}_{\upsilon\in \mathcal A}\xrightarrow{\mathfrak T}\mathsf D_i(v)$,
and that $\blockparen{\sup_{E\in\R} w(\upsilon,E)}_{\upsilon\in \mathcal A}\xrightarrow{\mathfrak T}\mathfrak M$\dott}
In the following let $\mathfrak b=-1-\sup(\blockset{0}\cup\abs H(\mathcal O))$ \cfload.
\argument{\cref{eq:return-range,eq:return-label,eq:return-truncate,eq:return-stack};
the fact that $H$ is bounded; the fact that $\mathfrak b=-1-\sup(\blockset{0}\cup\abs H(\mathcal O))$;
the fact that for all $v\in[0,1]$ it holds that $((0,v)=\emptyset)\implies(v=0)$}{
that for all $\upsilon\in\mathcal A$, $i\in\mathsf I$ it holds that $\mathsf v_i(\upsilon,\mathfrak b)=0$
and that for all $\upsilon\in\mathcal A$ it holds that $w(\upsilon,\mathfrak b)=0$\dott}
\argument{the fact that $\overline{\blockset{0}\cup\bigcup_{i\in\mathsf I}\mathsf D_i((0,1))}=[0,\mathfrak M]$;
the Heine--Borel theorem;
the fact that $\mathcal X\in\mathfrak T$; the fact that $\mathcal X\subseteq\mathcal A$;
the fact that $\mathcal X$ is open; the fact that $\mathfrak T$ is a complete open family on $\mathfrak U$;
the fact that for all $i\in\mathsf I$ it holds that $\mathsf e_i$ is continuous and definable; \cref{eq:return-stack,eq:return-label};
the fact that for all $i\in\mathsf I$, $v\in(0,1)$ it holds that $\blockparen{w(\mathsf Q_i(\upsilon,v))}_{\upsilon\in \mathcal A}\xrightarrow{\mathfrak T}\mathsf D_i(v)$;
the fact that $\blockparen{\sup_{E\in\R} w(\upsilon,E)}_{\upsilon\in \mathcal A}\xrightarrow{\mathfrak T}\mathfrak M$;
the fact that for all $\upsilon\in \mathcal A$ it holds that $w(\upsilon,\mathfrak b)=0$}{
that there exist an open $\mathfrak G\in\mathfrak T$, $\ell\in\N$, $\alpha=\blockparen{\alpha_i}_{i=1}^\ell\in\R^\ell$,
and a definable $\mathfrak h=\blockparen{\mathfrak h_i}_{i=1}^\ell\in C(\mathfrak G,\R^\ell)$ with
$\mathfrak G\subseteq\mathcal X$, $0=\alpha_1\le\alpha_\ell$,
$\mathfrak M-\alpha_\ell<\varpi/2$, and $\forall\,i\in\N\cap(0,\ell)\colon0\le\alpha_{i+1}-\alpha_i\le\varpi$
such that for all $\upsilon\in\mathfrak G$, $E\in\R$, $i\in\N\cap[1,\ell]$ it holds that
$0\le w(\upsilon,E)\le\alpha_\ell+\varpi$ and $\abs{w(\upsilon,\mathfrak h_i(\upsilon))-\alpha_i}\le\varpi$\dott}

In the following let $\mathsf w=w|_{\mathfrak G\times\R}$ and let
$\mathsf k=\mathsf h|_{\mathfrak G\times\R}$ \cfload.
\argument{\cref{eq:return-range,eq:return-h,eq:return-speed};
the fact that $\mathfrak G\subseteq\mathcal X\subseteq\mathcal A$;
the fact that $w\in C(\mathcal A\times\R,\R)$; the fact that $w$ is bounded;
the fact that $\mathsf h$ is definable;
the fact that $\mathsf w=w|_{\mathfrak G\times\R}$; the fact that $\mathsf k=\mathsf h|_{\mathfrak G\times\R}$;
the fact that for all $\upsilon\in\mathcal X$, $s,t\in\R$ with $s<t$ it holds that
$\mathsf h(\upsilon,\cdot)$ is integrable, that
$\#\blockset{E\in\R\colon\blockparen{\upsilon,E}\in\mathfrak E(\mathcal A)\backslash\mathfrak P}<\infty$,
and that $w(\upsilon,t)-w(\upsilon,s)=\int_s^t\mathsf h(\upsilon,E)\dd E$}{
that $\mathsf w$ is bounded and continuous, that $\mathsf k$ is definable,
and that for all $\upsilon\in\mathfrak G$, $s,t\in\R$ with $s<t$ it holds that
$\mathsf k(\upsilon,\cdot)$ is integrable, that
$\#\blockset{E\in\R\colon(\blockparen{\upsilon,E}\in\mathfrak E(\mathfrak G))\land(\mathsf k(\upsilon,E)=0)}<\infty$,
and that $\mathsf w(\upsilon,t)-\mathsf w(\upsilon,s)=\int_s^t\mathsf k(\upsilon,E)\dd E$\dott}
\argument{\cref{nri:glorder:toll,eq:return-debit,eq:return-arcs};
the fact that $\mathsf w=w|_{\mathfrak G\times\R}$;
the assumption that $x$ has the block bound $\mathcal I_{k-1}$ in $\mathcal S$;
the assumption that $k\ge2$; the fact that $\mathsf J|_{\mathfrak G}$ is bounded, definable, and continuously differentiable;
the fact that $\mathfrak G\subseteq\mathcal A\subseteq W$;
the fact that $\mathfrak G$ is open; the fact that $\mathfrak G\in\mathcal T$;
the fact that $\mathfrak r\in[1,\infty)$;
the fact that for all $s\in\R$ and all continuous $f\colon[s,s]\to\R$ it holds that $\int_s^s f(v)\dd v=0$;
the reverse triangle inequality}{
that there exists $\mathcal B\in\mathcal D$ with $\mathcal B\cap\mathcal L\subseteq y^{-1}(\mathfrak G)$
such that for all $s,t\in \mathcal B\cap\mathcal L$ with $s\le t$ and $[s,t]\subseteq \mathcal B\cap\mathcal L$ it holds that
$\mathsf w(y(t),\mathfrak e(t))-\mathsf w(y(s),\mathfrak e(s))\le1/512-16^{-1}\operatorname{diam}((\abs u)([s,t]))$\dott}
In the following let $\varrho\in(0,\infty)$, let $\mathsf F\in C^2(O\times(0,\varrho),\R)$ be definable,
and assume for all $\blockparen{Y,s}\in O\times(0,\varrho)$ that $\partial_s\mathsf F(Y,s)>0$ \cfload.
\argument{\cref{nri:central,eq:return-payment-disk,eq:return-aux,eq:return-label,eq:return-selector,eq:return-chain,eq:return-reserve,eq:return-h,eq:return-amplified,eq:return-speed};
the fact that $\mathsf k=\mathsf h|_{\mathfrak G\times\R}$;
the fact that $\mathcal A$ is open; the fact that $\mathcal A\in\mathcal T$; the fact that $\mathcal A\subseteq W$;
the fact that $\mathfrak G\in\mathcal T$; the fact that $\mathfrak G\subseteq\mathcal A$;
the fact that $\psi|_{\mathcal A}$ and $j$ are bounded, definable, and twice continuously differentiable;
the fact that $\mathfrak m$, $G$, $a$, and $\mu$ are definable;
the assumption that $O$ is open and definable;
the assumption that $\mathsf F$ is definable and twice continuously differentiable;
the assumption that for all $\blockparen{Y,s}\in O\times(0,\varrho)$ it holds that $\partial_s\mathsf F(Y,s)>0$;
the fact that for all $i\in\mathsf I$ it holds that $\mathfrak D_i$ is open and definable,
that $\mathsf e_i$ and $\sigma_i$ are definable and twice continuously differentiable, and that $\sigma_i$ is bounded;
the fact that for all $i\in\mathsf I$, $\blockparen{\upsilon,v}\in\mathfrak D_i$ it holds that $\mu(\mathsf Q_i(\upsilon,v))>0$;
the fact that for all $\blockparen{\upsilon,R}\in W\times I$ it holds that $\zeta(\upsilon,R)=\blockparen{\mathsf b(\upsilon,R),a(\upsilon)R}$;
the fact that for all $i\in\mathsf I$ it holds that $f_i(\mathcal A\times(0,1))\subseteq(0,1+2k]$;
the fact that for all $\blockparen{\upsilon,E}\in \mathcal A\times\R$ with $\mathsf h(\upsilon,E)>0$
there exist $i\in\mathsf I$, $v\in(0,1)$ such that $\blockparen{\upsilon,v}\in\mathfrak D_i$ and $E=\mathsf e_i(\upsilon,v)$;
the chain rule; the fact that $\#\mathsf I<\infty$}{
that there exists $\mathfrak J\in\mathfrak T$ with $\mathfrak J\subseteq\mathfrak G$ such that for all
$\upsilon\in \mathfrak J$, $R\in \mathfrak I$, $Y=\blockparen{\vartheta,t}\in\mathfrak B$, $s\in(0,\varrho)$
with $Y=\zeta(\upsilon,R)$, $1\le\gamma\mathsf k(\upsilon,\mathsf F(Y,s))\partial_s\mathsf F(Y,s)$,
and $\abs{D_Y\mathsf F(Y,s)\partial_R\zeta(\upsilon,R)}\le\gamma\partial_s\mathsf F(Y,s)$ it holds that
\begin{equation}\llabel{eq:return-lifted}
 t\abs{\mathsf L(Y)\operatorname{diag}((g(\vartheta))^{-1},1)\nabla_Y\mathsf F(Y,s)}
 \le3\kappa\gamma\partial_s\mathsf F(Y,s)\dott
\end{equation}}
\end{aproof}

\subsection{Regular heights and simultaneous decisions}

\begin{athm}{lemma}{nri:height}
Assume \cref{set:width}, let $p=m+1$, let $q,\mathfrak n\in\N$, $b\in(0,1]$,
$\tau,\mathfrak l,\varrho\in(0,\infty)$, $H\in[1,\infty)$,
let $I=\N\cap[1,q]$, let $D=[3/5,9/10]$, let $W\in\mathcal T$ be open,
assume for all $\xi\in W$ that $\norm{(g(\xi))^{-1}}\le H$,
let $O\subseteq U\times(0,\infty)$ be open and definable,
let $y\colon U\times(0,\infty)\to U\times(0,\infty)$ satisfy for all
$\xi\in U$, $v\in(0,\infty)$ that $y(\xi,v)=\blockparen{\xi,va(\xi)}$,
assume $y(W\times D)\subseteq O$,
for every $\xi\in W$ let $\blockabs{\cdot}_{\xi,*}\colon\R^{1\times p}\to[0,\infty)$
satisfy for all $w\in\R^{1\times p}$ that
$\blockabs{w}_{\xi,*}=(w\operatorname{diag}((g(\xi))^{-1},1)w^{\mathsf T})^{1/2}$,
let $\phi=\blockparen{\phi_j}_{j=1}^q\in C^1(O\times(0,\varrho),\R^q)$ be definable,
let $\mathsf D=W\times D\times(0,\varrho)$,
let $F=\blockparen{F_j}_{j=1}^q\colon y^{-1}(O)\times(0,\varrho)\to\R^q$
satisfy for all $\blockparen{\xi,v,s}\in y^{-1}(O)\times(0,\varrho)$ that
$F(\xi,v,s)=\phi(y(\xi,v),s)$,
assume for all $j\in I$, $\xi\in W$, $s\in(0,\varrho)$, $\lambda\in(b,2b)$ that
\begin{equation}\llabel{eq:height-count}
 \#\blockset{v\in D\colon(\abs{F_j(\xi,v,s)}=\lambda)\land(\partial_v F_j(\xi,v,s)\ne0)}
 \le\mathfrak n,
\end{equation}
for every $j\in I$ let
\begin{equation}\llabel{eq:height-regular}
 \mathcal R_j=\blockset[\bigg]{\blockparen{\xi,v,s}\in\mathsf D\colon
 \begin{gathered}
 (\abs{\partial_s F_j(\xi,v,s)}\ge\mathfrak l)\\
 {}\land(va(\xi)\blockabs{D_y\phi_j(y(\xi,v),s)}_{\xi,*}\le\tau\abs{\partial_s F_j(\xi,v,s)})
 \end{gathered}},
\end{equation}
and for every $\xi\in W$ let
\begin{equation}\llabel{eq:height-bad}
 \mathcal B_\xi=\blockset[\bigg]{v\in D\colon
 \begin{gathered}
 \forall\,\lambda\in(b,2b)\ \exists\,j\in I\ \exists\,s\in(0,\varrho)\colon\\
 (\abs{F_j(\xi,v,s)}=\lambda)\land(\blockparen{\xi,v,s}\notin\mathcal R_j)
 \end{gathered}}\cfadd{definition:definable-function}\ifnocf.
\end{equation}
\cfload[.]
Then there exists an open $W'\in\mathcal T$ with $W'\subseteq W$ such that for all $\xi\in W'$
it holds that $\mathcal L^1(\mathcal B_\xi)\le2q(\mathfrak l+4\mathfrak n/\tau)\varrho/b$ \cfout.
\end{athm}
\begin{aproof}
Throughout this proof for every $j\in I$ let
\begin{equation}\llabel{eq:height-retain}
 \mathcal A_j=\blockset[\bigg]{z\in\mathsf D\colon
 \begin{gathered}
 (b<\abs{F_j(z)}<2b)\land(\abs{\partial_s F_j(z)}\ge\mathfrak l)\\
 {}\land(4\abs{\partial_v F_j(z)}\le\tau\abs{\partial_s F_j(z)})
 \end{gathered}}
\end{equation}
and let
\begin{equation}\llabel{eq:height-projection}
 \mathcal P_j=\blockset{\xi\in W\colon
 \exists\,\blockparen{v,s}\in D\times(0,\varrho)\colon\blockparen{\xi,v,s}\in\mathcal A_j\backslash\mathcal R_j}\ifnocf.
\end{equation}
\cfload[.]
\argument{\cref{eq:height-regular,eq:height-retain,eq:height-projection};
the fact that for all $\blockparen{\xi,v,s}\in y^{-1}(O)\times(0,\varrho)$ it holds that
$F(\xi,v,s)=\phi(y(\xi,v),s)$;
the fact that for all $\xi\in U$, $v\in(0,\infty)$ it holds that $y(\xi,v)=\blockparen{\xi,va(\xi)}$;
the assumption that $\phi$ and $a$ are continuously differentiable and definable;
the chain rule}{
that $F$ is continuously differentiable and definable, that for all $j\in I$ it holds that
$\mathcal A_j$, $\mathcal R_j$, and $\mathcal P_j$ are definable,
and that for all $j\in I$, $z=\blockparen{\xi,v,s}\in\mathsf D$ it holds that
\begin{equation}\llabel{eq:height-partials}
 D_y\phi_j(y(\xi,v),s)
 =\blockparen[\big]{D_\xi F_j(z)-v(a(\xi))^{-1}\partial_v F_j(z)Da(\xi),(a(\xi))^{-1}\partial_v F_j(z)}\dott
\end{equation}}
In the following let $j\in I$ \cfload.
\argument{\cref{eq:height-projection,eq:height-retain};
the fact that $\mathcal A_j$ and $\mathcal R_j$ are definable;
the fact that $\mathcal P_j\subseteq W$; the fact that $D=[3/5,9/10]$;
the assumption that $\varrho>0$; the definable choice theorem}{
that there exist bounded definable $u\colon W\to D$ and $\theta\colon W\to(0,\varrho)$
such that for all $\xi\in\mathcal P_j$ it holds that
$\blockparen{\xi,u(\xi),\theta(\xi)}\in\mathcal A_j\backslash\mathcal R_j$\dott}
In the following let $\iota\colon W\to\mathsf D$ and $\psi\colon W\to\R$
satisfy for all $\xi\in W$ that
$\iota(\xi)=\blockparen{\xi,u(\xi),\theta(\xi)}$ and
$\psi(\xi)=\mathbf 1_{\mathcal P_j}(\xi)F_j(\iota(\xi))$ \cfload.
\argument{\cref{eq:height-retain};
the fact that $\mathcal P_j$ is definable; the assumption that $W\in\mathcal T$;
the assumption that $W$ is open; the fact that $F_j$ is definable;
the fact that $u$ and $\theta$ are bounded and definable;
the fact that $\iota(\mathcal P_j)\subseteq\mathcal A_j\backslash\mathcal R_j$;
the fact that for all $\xi\in W$ it holds that
$\iota(\xi)=\blockparen{\xi,u(\xi),\theta(\xi)}$ and
$\psi(\xi)=\mathbf 1_{\mathcal P_j}(\xi)F_j(\iota(\xi))$;
\cref{lem:clearance.it:clear-family} of \cref{lem:clearance};
the definable $C^1$ cell decomposition theorem; the dimension theorem}{
that $\psi$ is bounded and definable and that there exists an open $G\in\mathcal T$
with $G\subseteq W$ such that $\mathcal P_j\cap G\subseteq\operatorname{int}(\mathcal P_j)$
and that $u|_G$, $\theta|_G$, and $\psi|_G$ are continuously differentiable\dott}
\argument{\cref{eq:height-retain};
the fact that $\iota(\mathcal P_j)\subseteq\mathcal A_j\backslash\mathcal R_j$;
the fact that for all $\xi\in\mathcal P_j$ it holds that $\psi(\xi)=F_j(\iota(\xi))$;
the fact that $\mathcal P_j\cap G\subseteq\operatorname{int}(\mathcal P_j)$;
the fact that $F_j$, $u|_G$, $\theta|_G$, and $\psi|_G$ are continuously differentiable;
the fact that for all $\xi\in W$ it holds that $\iota(\xi)=\blockparen{\xi,u(\xi),\theta(\xi)}$;
the chain rule; the triangle inequality}{
that for all $\xi\in\mathcal P_j\cap G$, $z\in\mathsf D$ with $z=\iota(\xi)$ it holds that
\begin{equation}\llabel{eq:height-selection}
 \frac{\norm{D_\xi F_j(z)}}{\abs{\partial_s F_j(z)}}
 \le\mathfrak l^{-1}\norm{D\psi(\xi)}+(\tau/4)\norm{Du(\xi)}+\norm{D\theta(\xi)}\dott
\end{equation}}
\argument{\cref{eq:height-selection,eq:height-partials,eq:height-retain};
the fact that $\iota(\mathcal P_j)\subseteq\mathcal A_j$;
the assumption that for all $\xi\in W$ it holds that $\norm{(g(\xi))^{-1}}\le H$;
the fact that for all $\xi\in W$, $w\in\R^{1\times p}$ it holds that
$\blockabs{w}_{\xi,*}=(w\operatorname{diag}((g(\xi))^{-1},1)w^{\mathsf T})^{1/2}$;
the fact that $G\subseteq W$; the fact that $D\subseteq(0,1)$; the triangle inequality}{
that for all $\xi\in\mathcal P_j\cap G$, $z\in\mathsf D$ with $z=\iota(\xi)$ it holds that
\begin{equation}\llabel{eq:height-metric}
 \begin{aligned}
 \frac{u(\xi)a(\xi)\blockabs{D_y\phi_j(y(\xi,u(\xi)),\theta(\xi))}_{\xi,*}}{\abs{\partial_s F_j(z)}}
 &\le\tau/4+H^{1/2}\blockparen[\big]{(\tau/4)\norm{Da(\xi)}+a(\xi)\norm{D\theta(\xi)}}\\
 &\quad+H^{1/2}a(\xi)\blockparen[\big]{\mathfrak l^{-1}\norm{D\psi(\xi)}+(\tau/4)\norm{Du(\xi)}}\dott
 \end{aligned}
\end{equation}}
\argument{\cref{lem:clearance.it:clear-ratio,lem:clearance.it:clear-observation} of \cref{lem:clearance};
\cref{eq:height-metric,eq:height-retain,eq:height-regular};
the fact that $G\in\mathcal T$; the fact that $G$ is open;
the fact that $u|_G$, $\theta|_G$, and $\psi|_G$ are bounded, continuously differentiable, and definable;
the fact that $\iota(\mathcal P_j)\subseteq\mathcal A_j$; the assumption that $\tau>0$}{
that there exists $E\in\mathcal T$ with $E\subseteq G$ such that $\iota(\mathcal P_j\cap E)\subseteq\mathcal R_j$\dott}
\argument{the fact that $\iota(\mathcal P_j\cap E)\subseteq\mathcal R_j$;
the fact that $\iota(\mathcal P_j)\subseteq\mathcal A_j\backslash\mathcal R_j$;
the fact that $E\in\mathcal T$; the fact that $E\subseteq G\subseteq W$}{
that for all $i\in I$ there exists $V\in\mathcal T$ such that $V\subseteq W\backslash\mathcal P_i$\dott}
\argument{the fact that for all $i\in I$ there exists $V\in\mathcal T$ such that $V\subseteq W\backslash\mathcal P_i$;
\cref{lem:clearance.it:clear-family} of \cref{lem:clearance};
the fact that for all $i\in I$ it holds that $\mathcal P_i$ is definable;
the fact that $\#I=q$; the assumption that $W\in\mathcal T$;
the o-minimal dimension theorem}{
that for all $i\in I$ it holds that $\mathcal P_i\notin\mathcal T$
and that there exists an open $W'\in\mathcal T$ such that
$W'\subseteq W\backslash\bigcup_{i=1}^q\mathcal P_i$\cfadd{def:base-family}\dott}
In the following let $\xi\in W'$ and for every $i\in I$ let
\begin{equation}\llabel{eq:height-domain}
 S_i=\blockset{\blockparen{v,s}\in D\times(0,\varrho)\colon
 (b<\abs{F_i(\xi,v,s)}<2b)\land(\blockparen{\xi,v,s}\notin\mathcal A_i)}
\end{equation}
and let
\begin{equation}\llabel{eq:height-image}
 \mathcal H_i=\blockset{\blockparen{v,\abs{F_i(\xi,v,s)}}\colon\blockparen{v,s}\in S_i}\ifnocf.
\end{equation}
\cfload[.]
\argument{\cref{eq:height-bad,eq:height-projection,eq:height-domain,eq:height-image};
the fact that $\xi\in W\backslash\bigcup_{i=1}^q\mathcal P_i$;
the fact that $F$ is definable;
the fact that for all $i\in I$ it holds that $\mathcal R_i$ and $\mathcal A_i$ are definable}{
that $\mathcal B_\xi$ is definable, that for all $i\in I$ it holds that $S_i$ and $\mathcal H_i$ are definable,
and that $\mathcal B_\xi\times(b,2b)\subseteq\bigcup_{i=1}^q \mathcal H_i$\dott}
\argument{\cref{eq:height-count,eq:height-domain};
the fact that $F$ is continuously differentiable;
the fact that for all $i\in I$ it holds that $S_i$ is definable;
the one-dimensional area formula; Tonelli's theorem}{
that for all $i\in I$ it holds that
\begin{equation}\llabel{eq:height-radial}
 \int_{S_i}\abs{\partial_v F_i(\xi,v,s)}\dd(v,s)
 =\int_{\blockset{(v,s)\in S_i\colon\partial_v F_i(\xi,v,s)\ne0}}\abs{\partial_v F_i(\xi,v,s)}\dd(v,s)
 \le b\mathfrak n\varrho\dott
\end{equation}}
\argument{\cref{eq:height-retain,eq:height-domain,eq:height-image,eq:height-radial};
the fact that for all $i\in I$, $\blockparen{v,s}\in S_i$ it holds that
$\abs{\partial_s F_i(\xi,v,s)}\le\mathfrak l+4\tau^{-1}\abs{\partial_v F_i(\xi,v,s)}$;
the fact that $F$ is continuously differentiable; the fact that $\mathcal L^1(D)=3/10$;
the area formula}{
that for all $i\in I$ it holds that
\begin{equation}\llabel{eq:height-area}
 \mathcal L^2(\mathcal H_i)\le\int_{S_i}\abs{\partial_s F_i(\xi,v,s)}\dd(v,s)
 \le(3\mathfrak l/10+4b\mathfrak n/\tau)\varrho\dott
\end{equation}}
\argument{\cref{eq:height-area};
the fact that $\mathcal B_\xi\times(b,2b)\subseteq\bigcup_{i=1}^q \mathcal H_i$;
the fact that $\mathcal B_\xi$ is definable;
the assumption that $b\in(0,1]$; Fubini's theorem}{
that $b\mathcal L^1(\mathcal B_\xi)\le\sum_{i=1}^q\mathcal L^2(\mathcal H_i)
\le2q(\mathfrak l+4\mathfrak n/\tau)\varrho$\dott}
\argument{the fact that $b\mathcal L^1(\mathcal B_\xi)\le2q(\mathfrak l+4\mathfrak n/\tau)\varrho$;
the assumption that $b>0$}{
that for all $\xi'\in W'$ it holds that
$\mathcal L^1(\mathcal B_{\xi'})\le2q(\mathfrak l+4\mathfrak n/\tau)\varrho/b$\dott}
\end{aproof}

\begin{athm}{lemma}{lem:return-cuts}
Let $\mathcal S$ be an o-minimal structure, let $m\in\N$, let $U\subseteq\R^m$ be open and definable,
let $\mathfrak T$ be a complete open family on $U$, let $W_1,W_2\in\mathfrak T$ be open,
let $I=[3/5,9/10]$, let $J=[1/2,1]$, let $A\subseteq W_1\times J$ be definable,
let $B\subseteq W_2\times I$ be definable,
assume for all $c\in W_1$, $\xi\in W_2$ that
\begin{equation}\llabel{eq:cuts-lengths}
 \mathcal L^1(\blockset{v\in J\colon\blockparen{c,v}\in A})\le1/25
 \quad\text{and}\quad
 \mathcal L^1(\blockset{u\in I\colon\blockparen{\xi,u}\in B})\le1/25,
\end{equation}
let $R\colon W_2\times I\to J$ be definable, assume
$\blockparen{R(\xi,u)-u}_{\blockparen{\xi,u}\in W_2\times I}=o_{\mathfrak T}(1)$,
let $\mathfrak P\subseteq\Power{W_2\times I}$ be finite,
and assume for all $P\in\mathfrak P$ that $P$ is definable%
\cfadd{definition:o-minimal-structure}\cfadd{definition:definable-function}\cfadd{def:base-family}\cfadd{def:uniform} \cfload.
Then there exist an open $V\in\mathfrak T$ and a compact definable $D\subseteq I$
with $V\subseteq W_1\cap W_2$ and $\mathcal L^1(D)>3/20$
such that for all $\xi,\xi',c\in V$, $u\in D$ it holds that
\begin{equation}\llabel{eq:cuts-common}
 \blockparen{c,R(\xi,u)}\notin A,\qquad \blockparen{\xi,u}\notin B,\qquad\text{and}\qquad
 \forall\,P\in\mathfrak P\colon\mathbf 1_P(\xi,u)=\mathbf 1_P(\xi',u)\ifnocf.
\end{equation}
\cfout[.]
\end{athm}
\begin{aproof}
Throughout this proof let $\mathfrak E=\mathfrak P\cup\blockset{A,B}$ \cfload.
\argument{the cylindrical cell decomposition theorem;
the fact that for all finite $\mathcal A\subseteq\Power{U}$ with $\bigcup_{E\in\mathcal A}E\in\mathfrak T$
and with the property that for all $E\in\mathcal A$ it holds that $E$ is definable
we have that $\mathcal A\cap\mathfrak T\ne\emptyset$;
the assumption that $\mathfrak T$ is a complete open family on $U$;
the fact that $W_1\cap W_2\in\mathfrak T$;
the fact that $\#\mathfrak E<\infty$;
the fact that for all $P\in\mathfrak E$ it holds that $P$ is definable;
the fact that $J=[1/2,1]$}{
that there exist an open $O\in\mathfrak T$, $q\in\N\cap[2,\infty)$,
and a definable $\alpha=\blockparen{\alpha_i}_{i=1}^q\in C(O,J^q)$
with $O\subseteq W_1\cap W_2$ such that for all $i\in\N\cap[1,q)$, $\xi,\xi'\in O$ it holds that
\begin{equation}\llabel{eq:cuts-order}
 \alpha_1(\xi)=1/2,\qquad \alpha_i(\xi)<\alpha_{i+1}(\xi),\qquad \alpha_q(\xi)=1,
\end{equation}
\begin{equation}\llabel{eq:cuts-strips}
 \text{and}\quad \forall\,P\in\mathfrak E\ \forall\,u\in(\alpha_i(\xi),\alpha_{i+1}(\xi))\ \forall\,v\in(\alpha_i(\xi'),\alpha_{i+1}(\xi'))\colon
 \mathbf 1_P(\xi,u)=\mathbf 1_P(\xi',v)\dott
\end{equation}}
In the following let $K=\N\cap[1,q]$ and let $\varepsilon=(200q)^{-1}$ \cfload.
\argument{\cref{lem:family}; the assumption that $\mathfrak T$ is a complete open family on $U$;
the fact that $O\in\mathfrak T$; the fact that $\alpha$ is bounded and definable;
the assumption that $\blockparen{R(\xi,u)-u}_{\blockparen{\xi,u}\in W_2\times I}=o_{\mathfrak T}(1)$;
the fact that $\varepsilon>0$}{
that there exist $\lambda=\blockparen{\lambda_i}_{i=1}^q\in\R^q$ and an open $V\in\mathfrak T$
with $V\subseteq O$ such that for all $\xi\in V$, $i\in K$, $u\in I$ it holds that
\begin{equation}\llabel{eq:cuts-limits}
 \abs{\alpha_i(\xi)-\lambda_i}\le\varepsilon
 \qquad\text{and}\qquad \abs{R(\xi,u)-u}\le\varepsilon\dott
\end{equation}}
In the following let $\zeta\in V$, let $F=\blockset{u\in J\colon\blockparen{\zeta,u}\in A\cup B}$,
let $N=\bigcup_{i=1}^q(\lambda_i-3\varepsilon,\lambda_i+3\varepsilon)$,
and let $D=I\backslash(N\cup\operatorname{int}(F))$ \cfload.
\argument{\cref{eq:cuts-lengths}; the fact that $\zeta\in W_1\cap W_2$;
the assumption that $B\subseteq W_2\times I$;
the fact that $F=\blockset{u\in J\colon\blockparen{\zeta,u}\in A\cup B}$;
the assumption that $A$ and $B$ are definable;
the fact that for all definable $E\subseteq\R$ and all definable $G\subseteq\R$ it holds that
$\mathcal L^1(E\cup G)\le\mathcal L^1(E)+\mathcal L^1(G)$}{
that $F$ is definable and that $\mathcal L^1(F)\le2/25$\dott}
\argument{the fact that $N=\bigcup_{i=1}^q(\lambda_i-3\varepsilon,\lambda_i+3\varepsilon)$;
the fact that $D=I\backslash(N\cup\operatorname{int}(F))$;
the fact that $F$ is definable; the fact that $\mathcal L^1(F)\le2/25$;
the fact that $I=[3/5,9/10]$; the fact that $\varepsilon=(200q)^{-1}$;
the fact that $\mathcal L^1(N\cup\operatorname{int}(F))\le\mathcal L^1(F)+6q\varepsilon$;
the Heine--Borel theorem}{
that $D$ is compact and definable and that
$\mathcal L^1(D)\ge3/10-6q\varepsilon-2/25=19/100>3/20$\dott}
In the following let $u\in D$ \cfload.
\argument{\cref{eq:cuts-order,eq:cuts-limits};
the fact that $\zeta\in V\subseteq O$; the fact that $u\in I\subseteq(1/2,1)$;
the fact that for all $j\in K$ it holds that $\abs{u-\lambda_j}\ge3\varepsilon$;
the triangle inequality}{
that there exists $i\in\N\cap[1,q)$ such that $\alpha_i(\zeta)<u<\alpha_{i+1}(\zeta)$\dott}
\argument{\cref{eq:cuts-strips};
the fact that $A\in\mathfrak E$; the fact that $B\in\mathfrak E$; the fact that $\zeta\in O$;
the fact that $\alpha_i(\zeta)<u<\alpha_{i+1}(\zeta)$;
the fact that $F=\blockset{v\in J\colon\blockparen{\zeta,v}\in A\cup B}$;
the fact that $u\notin\operatorname{int}(F)$}{
that $\blockparen{\zeta,u}\notin A\cup B$\dott}
\argument{\cref{eq:cuts-limits}; the fact that $\zeta\in V$; the fact that $u\in I$;
the fact that $\alpha_i(\zeta)<u<\alpha_{i+1}(\zeta)$;
the fact that for all $j\in K$ it holds that $\abs{u-\lambda_j}\ge3\varepsilon$;
the triangle inequality}{
that for all $c,\xi\in V$ it holds that
\begin{equation}\llabel{eq:cuts-margin}
 \alpha_i(c)<u-\varepsilon\le R(\xi,u)\le u+\varepsilon<\alpha_{i+1}(c)\dott
\end{equation}}
\argument{\cref{eq:cuts-margin,eq:cuts-strips};
the fact that $\blockparen{\zeta,u}\notin A\cup B$;
the fact that $\alpha_i(\zeta)<u<\alpha_{i+1}(\zeta)$;
the fact that $\zeta\in V\subseteq O$; the fact that $\mathfrak E=\mathfrak P\cup\blockset{A,B}$}{
that for all $\xi,\xi',c\in V$, $v\in D$ it holds that $\blockparen{c,R(\xi,v)}\notin A$,
$\blockparen{\xi,v}\notin B$, and $\forall\,P\in\mathfrak P\colon\mathbf 1_P(\xi,v)=\mathbf 1_P(\xi',v)$\dott}
\end{aproof}

\subsection{Exclusion of the exterior configuration and proof of the block assertion}

\begin{athm}{proposition}{prop:return}
Assume \cref{set:sphere} \cfload.
Then $\mathcal W=\emptyset$ \cfout.
\end{athm}
\begin{aproof}
Throughout this proof assume $\mathcal W\ne\emptyset$,
let $\ell=m+1$, let $I=\N\cap[1,\ell]$, let $\mathbb A=[1/2,1]$, let $\mathbb V=[3/5,9/10]$,
let $\kappa=16\ell^{1/2}$, let $\mathfrak C=K\times(0,1/4)$,
for every $\nu=\blockparen{w,r'}\in\mathfrak C$ let
$\mathcal A_\nu=\blockset{z\in K\colon\abs{z-w}\le r'}$,
for every $\nu\in\mathfrak C$, $y\in\mathcal U$ let
$\mathcal B_{\nu,y}=\blockset{z\in\mathcal A_\nu\colon\blockparen{y,z}\in\mathfrak S}$
and let $\mathcal L_{\nu,y}=\blockset{E\in\R\colon\exists\,z\in\mathcal B_{\nu,y}\colon f(y,z)=E}$,
and let $\mathfrak L=\blockset{\blockparen{\nu,y,E}\in\mathfrak C\times\mathcal U\times\R\colon E\in\mathcal L_{\nu,y}}$ \cfload.
\argument{\cref{lem:polar-type.it:polar-family} of \cref{lem:polar-type};
\cref{nri:polar.it:polar-access} of \cref{nri:polar};
the assumption that $B$ has complete open type on $\mathcal D$;
the fact that $\mathfrak T=\blockset{E\in\mathfrak E_U\colon B^{-1}(E)\in\mathcal D}$}{
that $m\ge1$, that $\mathcal T$ is a complete open family on $\mathcal U$,
and that $\mathfrak T$ is a complete open family on $U$\cfadd{def:base-family}\dott}
\argument{\cref{lem:sphere-field.it:sphere-error} of \cref{lem:sphere-field};
the fact that $\mathcal T$ is a complete open family on $\mathcal U$;
the assumption that $P\circ B\filterto{\mathcal D}0$;
the assumption that $\mathsf M$ is continuous at $0$;
the fact that $P$ is continuous and definable; the assumption that $\epsilon>0$;
the o-minimal dimension theorem}{
that there exist $\mathsf k,\mathbf M\in[H,\infty)$, an open $\mathbb O_0\in\mathcal T$, and an open $W_0\in\mathfrak T$
with $\mathbb O_0\subseteq\mathcal O$ and $\sup_{\xi\in W_0}\norm{\mathsf M(P(\xi))}\le \mathbf M$
such that for all $y=\blockparen{\xi,t}\in \mathbb O_0$, $z\in K$ with $\blockparen{y,z}\in\mathfrak S$ it holds that
\begin{equation}\llabel{eq:return-field-error}
 \begin{aligned}
 \abs{e_\parallel(y,z)}+\abs{e_\perp(y,z)}
 &\le \mathsf k t\blockparen{\norm{DN(\xi)[\mathfrak b(y,z)]}+\weightchi(y)\abs{Y(y,z)}}\\
 &\quad+\mathsf k\blockparen{\weightchi(y)+\norm{DN(\xi)}}\abs{p(y,z)}\dott
 \end{aligned}
\end{equation}}
In the following let $\Lambda=\max\blockset{8,H,\mathsf k,2k,3\kappa}$, let $b=\Lambda^{-16}$,
let $A=(\mathbf M)^{1/2}\kappa$, let $\mathbf K=\ell(4\ell(400\ell)^2)^\ell$,
let
\begin{equation}\llabel{eq:return-stability}
 \mathfrak K=(\ell \mathbf M)^{1/2}
 \blockparen{1+m^{1/2}\mathbf K+(\mathbf M)^4\kappa^2((dm)^{1/2}+3\ell^{1/2}/\beta)},
\end{equation}
let $\vartheta=(8(1+A/b))^{-1}$, let $\tau=\vartheta/4$,
let $\mathfrak l=8b(\mathfrak K+1)/\vartheta$, and let $\gamma=(4\kappa)^{-1}b$ \cfload.
\argument{\cref{eq:return-stability}; the fact that $\Lambda\ge8$; the fact that $b=\Lambda^{-16}$;
the fact that $\gamma=(4\kappa)^{-1}b$; the fact that $\min\blockset{A,\kappa}\ge1$;
the fact that $\vartheta=(8(1+A/b))^{-1}$;
the fact that $\mathfrak l=8b(\mathfrak K+1)/\vartheta$; the fact that $\tau=\vartheta/4$}{
that $0<b<1$, $0<3\kappa\gamma<b$, and $\tau+2b(\mathfrak K+1)/\mathfrak l=\vartheta/2<\vartheta$\dott}

In the following for every $\blockparen{\nu,y,E}\in\mathfrak L$ let
\begin{equation}\llabel{eq:return-cap-level}
 \mathcal Z_{\nu,y,E}=\overline{\blockset[\Big]{\blockparen{z,q(y,z),(a(y))^{-1}p(y,z)}\colon
 z\in\blockset{u\in\mathcal B_{\nu,y}\colon f(y,u)=E}}},
\end{equation}
let $\mathfrak q\colon\mathcal U\times\R^{\ell+2k}\to[0,\infty)$ satisfy for all
$y\in\mathcal U$, $\mathfrak w=\blockparen{z,c,\iota}\in\R^k\times\R^\ell\times\R^k$
that $\mathfrak q(y,\mathfrak w)=c^{\mathsf T}(\bar g(y))^{-1}c+\abs{\iota}^2$,
let $\mathsf C=\blockset{L'\in\Power{\R}\colon L'\text{ is nonempty and convex}}$,
and for every $V'\subseteq\mathcal U$ let
\begin{equation}\llabel{eq:return-component-data}
 \mathfrak G(V')=\blockset[\Big]{L'\in(\mathsf C)^{V'}\colon
 \blockset{\blockparen{y,E}\in V'\times\R\colon E\in L'(y)}\text{ is definable}}\ifnocf.
\end{equation}
\cfload[.]
\argument{\cref{lem:cap-atlas,lem:cap-components,eq:return-cap-level,eq:return-component-data};
\cref{lem:sphere-field.it:sphere-data,lem:sphere-field.it:sphere-metric} of \cref{lem:sphere-field};
the fact that $\mathfrak C=K\times(0,1/4)$;
the fact that $\mathsf C=\blockset{L'\in\Power{\R}\colon L'\text{ is nonempty and convex}}$;
the fact that for all $y\in\mathcal U$, $\mathfrak w=\blockparen{z,c,\iota}\in\R^k\times\R^\ell\times\R^k$
it holds that $\mathfrak q(y,\mathfrak w)=c^{\mathsf T}(\bar g(y))^{-1}c+\abs{\iota}^2$;
the fact that for all $\nu\in\mathfrak C$, $y\in\mathcal U$ it holds that
$\mathcal L_{\nu,y}=\blockset{f(y,z)\colon z\in\mathcal B_{\nu,y}}$;
the fact that $\mathfrak L=\blockset{\blockparen{\nu,y,E}\in\mathfrak C\times\mathcal U\times\R\colon E\in\mathcal L_{\nu,y}}$;
the fact that $\mathbb O_0\in\mathcal T$; the fact that $\mathbb O_0$ is open;
the fact that $\mathcal T$ is a complete open family on $\mathcal U$}{
that there exist $\mathsf n\in\N$, a definable $\mathsf S\colon\mathfrak L\to[0,1/4)$, and a definable
$\mathfrak m=\blockparen{\widehat\sigma,\widehat q,\widehat A}\colon\mathfrak L\to K\times\R^\ell\times\R^k$
such that for all $\nu=\blockparen{w,r'}\in\mathfrak C$ there exist an open $\mathsf O_\nu\in\mathcal T$,
$\mathfrak j_\nu,l_\nu\in\N\cup\blockset{0}$,
a definable $\mathsf F_\nu=\blockparen{\mathsf F_{\nu,i}}_{i=1}^{\mathfrak j_\nu}\in C^2(\mathsf O_\nu\times(0,r'),\R^{\mathfrak j_\nu})$,
and $\blockparen{\mathbb I_{\nu,i}}_{i=1}^{l_\nu}\in(\mathfrak G(\mathsf O_\nu))^{l_\nu}$,
$\blockparen{\mathsf s_{\nu,i}}_{i=1}^{\mathfrak j_\nu},\blockparen{\mathbf u_{\nu,i}}_{i=1}^{\mathfrak j_\nu}
\in(C^2(\mathsf O_\nu\times(0,r'),\R^k))^{\mathfrak j_\nu}$,
$\blockparen{\mathsf q_{\nu,i}}_{i=1}^{\mathfrak j_\nu}\in(C^2(\mathsf O_\nu\times(0,r'),\R^\ell))^{\mathfrak j_\nu}$
with $\mathsf O_\nu\subseteq \mathbb O_0$ and $\mathfrak j_\nu\le\mathsf n$ such that
\begin{equation}\llabel{eq:return-cap-minimum}
 \begin{gathered}
 \forall\,y\in\mathcal U\ \forall\,E\in\mathcal L_{\nu,y}\colon
 (\mathfrak m(\nu,y,E)\in\mathcal Z_{\nu,y,E})\\
 {}\land\blockparen[\big]{\forall\,\mathfrak w\in\mathcal Z_{\nu,y,E}\colon
 \mathfrak q(y,\mathfrak m(\nu,y,E))\le\mathfrak q(y,\mathfrak w)},
 \end{gathered}
\end{equation}
\begin{equation}\llabel{eq:return-bands}
 \forall\,y\in \mathsf O_\nu\colon
 \blockparen[\bigg]{\bigcup_{i=1}^{\mathfrak j_\nu}\mathsf F_{\nu,i}(y,(0,r'))\subseteq\mathcal L_{\nu,y}}
 \land\blockparen[\bigg]{\#\blockparen[\bigg]{\mathcal L_{\nu,y}\backslash
 \bigcup_{i=1}^{\mathfrak j_\nu}\mathsf F_{\nu,i}(y,(0,r'))}\le\mathsf n},
\end{equation}
\begin{equation}\llabel{eq:return-cap-inverse}
 \begin{gathered}
 \forall\,i\in\N\cap(0,\mathfrak j_\nu+1)\ \forall\,y\in \mathsf O_\nu\ \forall\,s\in(0,r')\colon\\
 (\partial_s\mathsf F_{\nu,i}(y,s)>0)\land(\mathsf S(\nu,y,\mathsf F_{\nu,i}(y,s))=s),
 \end{gathered}
\end{equation}
\begin{equation}\llabel{eq:return-cap-smooth}
 \begin{gathered}
 \forall\,i\in\N\cap(0,\mathfrak j_\nu+1)\ \forall\,\blockparen{y,s}\in \mathsf O_\nu\times(0,r')\colon\\
 \blockparen{\mathsf s_{\nu,i}(y,s),\mathsf q_{\nu,i}(y,s),\mathbf u_{\nu,i}(y,s)}
 =\mathfrak m(\nu,y,\mathsf F_{\nu,i}(y,s)),
 \end{gathered}
\end{equation}
\begin{equation}\llabel{eq:return-cap-chain}
 \begin{gathered}
 \forall\,i\in\N\cap(0,\mathfrak j_\nu+1)\ \forall\,\blockparen{y,s}\in \mathsf O_\nu\times(0,r')\colon\\
 (\abs{\partial_s\mathsf s_{\nu,i}(y,s)}\le2k)
 \land(\partial_s\mathsf F_{\nu,i}(y,s)=a(y)\mathbf u_{\nu,i}(y,s)^{\mathsf T}\partial_s\mathsf s_{\nu,i}(y,s))\\
 {}\land(\nabla_y\mathsf F_{\nu,i}(y,s)=\mathsf q_{\nu,i}(y,s)+a(y)D_y\mathsf s_{\nu,i}(y,s)^{\mathsf T}\mathbf u_{\nu,i}(y,s)),
 \end{gathered}
\end{equation}
\begin{equation}\llabel{eq:return-components}
 \forall\,y\in \mathsf O_\nu\colon\mathcal L_{\nu,y}=\bigcup_{i=1}^{l_\nu}\mathbb I_{\nu,i}(y),
\end{equation}
\begin{equation}\llabel{eq:return-component-arc}
 \begin{gathered}
 \text{and}\qquad
 \forall\,J'\in\blockset{L'\in\Power{Q^{-1}(\mathsf O_\nu)\cap\omega^{-1}(\mathcal A_\nu)}\colon
 L'\text{ is a nonempty interval}}\colon\\
 \exists\,i\in\N\cap(0,l_\nu+1)\ \forall\,v\in J'\colon\mathfrak e(v)\in \mathbb I_{\nu,i}(Q(v))\dott
 \end{gathered}
\end{equation}}
In the following for every $\nu\in\mathfrak C$ let
$\mathbf Z_\nu=\blockset{\blockparen{y,E}\in\mathcal U\times\R\colon E\in\mathcal L_{\nu,y}}$,
let $S_\nu\colon\mathbf Z_\nu\to[0,1/4)$ satisfy for all $\blockparen{y,E}\in\mathbf Z_\nu$
that $S_\nu(y,E)=\mathsf S(\nu,y,E)$, let
\begin{equation}\llabel{eq:return-balls}
 \mathfrak V_\nu=\blockset[\bigg]{G\in\Power{\mathbf Z_\nu}\colon
 \exists\,z\in\mathbf Z_\nu\ \exists\,\lambda\in(0,\infty)\colon
 G=\blockset{z'\in\R^{\ell+1}\colon\abs{z'-z}<\lambda}},
\end{equation}
and let
\begin{equation}\llabel{eq:return-smooth-domain}
 \mathsf D_\nu=
 \bigcup_{G\in\blockset{G'\in\mathfrak V_\nu\colon S_\nu|_{G'}\in C^2(G',\R)}}
 \blockset{\blockparen{y,E}\in G\colon\partial_E(S_\nu|_G)(y,E)>0},
\end{equation}
and for every $y=\blockparen{\xi,t}\in\mathcal U$ let $\mathsf P_y\in\R^{\ell\times\ell}$
satisfy for all $\blockparen{c,\lambda}\in\R^m\times\R$
that $\mathsf P_y\blockparen{c,\lambda}=\blockparen{tc-\lambda\xi,\lambda}$ \cfload.
\argument{\cref{eq:return-cap-inverse,eq:return-bands,eq:return-smooth-domain};
the fact that for all $\nu\in\mathfrak C$, $\blockparen{y,E}\in\mathbf Z_\nu$ it holds that
$S_\nu(y,E)=\mathsf S(\nu,y,E)$;
the fact that for all $\nu=\blockparen{w,r'}\in\mathfrak C$ it holds that $\mathsf O_\nu$ is open
and that $\mathsf F_\nu\in C^2(\mathsf O_\nu\times(0,r'),\R^{\mathfrak j_\nu})$;
the inverse function theorem; the chain rule}{
that for all $\nu=\blockparen{w,r'}\in\mathfrak C$, $i\in\N\cap(0,\mathfrak j_\nu+1)$,
$y\in \mathsf O_\nu$, $s\in(0,r')$, $E\in\R$ with $E=\mathsf F_{\nu,i}(y,s)$ it holds that
\begin{equation}\llabel{eq:return-inverse-gradient}
 \blockparen{y,E}\in\mathsf D_\nu,\quad
 \partial_E S_\nu(y,E)\partial_s\mathsf F_{\nu,i}(y,s)=1,
 \quad\text{and}\quad
 D_y S_\nu(y,E)=-\frac{D_y\mathsf F_{\nu,i}(y,s)}{\partial_s\mathsf F_{\nu,i}(y,s)}\dott
\end{equation}}

In the following let $\mathfrak P=U\times(0,\infty)\times\R^m$,
for every $\pi=\blockparen{\xi,h',p'}\in\mathfrak P$, $\xi'\in U$
let $\mathbf d_{\pi,\xi'}=(h')^{-1}(P(\xi')-P(\xi))$,
for every $\pi=\blockparen{\xi,h',p'}\in\mathfrak P$, $R\in[0,\infty)$, $\xi'\in U$ let
\begin{equation}\llabel{eq:return-root}
 \mathbf r_{\pi,R,\xi'}=2DP(\xi)^{\mathsf T}M_\xi \mathbf d_{\pi,\xi'}
 -(1-R^2-(\mathbf d_{\pi,\xi'})^{\mathsf T}M_\xi \mathbf d_{\pi,\xi'})p',
\end{equation}
for every $\pi=\blockparen{\xi,h',p'}\in\mathfrak P$, $R\in[0,\infty)$ let
$\mathfrak R_{\pi,R}=\blockset{\xi'\in U\colon(\abs{\xi'-\xi}<h')\land(\mathbf r_{\pi,R,\xi'}=0)}$,
and for every $\pi=\blockparen{\xi,h',p'}\in\mathfrak P$ let
$\mathbf R_\pi=\blockset{R\in(0,\infty)\colon\#\mathfrak R_{\pi,R}=1}$
and let $\mathbf Y_\pi\colon\mathbf R_\pi\to\mathcal U$ satisfy for all
$R\in\mathbf R_\pi$, $\xi'\in\mathfrak R_{\pi,R}$ that $\mathbf Y_\pi(R)=\blockparen{\xi',h'R}$ \cfload.
In the following for every $\nu\in\mathfrak C$, $\pi\in\mathfrak P$, $E\in\R$ let
$\mathsf Q_{\nu,\pi,E}=\blockset{R\in \mathbb A\cap\mathbf R_\pi\colon\blockparen{\mathbf Y_\pi(R),E}\in\mathsf D_\nu}$,
for every $\nu\in\mathfrak C$, $h'\in(0,\infty)$, $\xi\in U$ let
\begin{equation}\llabel{eq:return-row-domain}
 \mathbf X_{\nu,h',\xi}=\blockset{\blockparen{v,E}\in(0,\infty)\times\R\colon\blockparen{(\xi,vh'),E}\in\mathsf D_\nu},
\end{equation}
for every $\nu\in\mathfrak C$, $h'\in(0,\infty)$, $\xi\in U$, $z'\in\R^{1\times\ell}$
let $\boldsymbol{\Psi}_{\nu,h',\xi,z'}\colon \mathbf X_{\nu,h',\xi}\to\R$ satisfy for all
$\blockparen{v,E}\in \mathbf X_{\nu,h',\xi}$ that
\begin{equation}\llabel{eq:return-row-family}
 \boldsymbol{\Psi}_{\nu,h',\xi,z'}(v,E)=-vh'z'\mathsf P_{(\xi,vh')}(\bar g(\xi,vh'))^{-1}\nabla_y S_\nu((\xi,vh'),E),
\end{equation}
and let $\operatorname{iso}\colon\Power{\R}\to\Power{\R}$ satisfy for all $G\subseteq\R$ that
\begin{equation}\llabel{eq:return-isolated}
 \operatorname{iso}(G)=\blockset{v\in G\colon\exists\,r'\in(0,\infty)\colon
 G\cap(v-r',v+r')=\blockset{v}}\ifnocf.
\end{equation}
\cfload[.]
In the following let
$\mathsf X=\blockset{\blockparen{\pi,R,\mathbf Y_\pi(R)}\colon\pi\in\mathfrak P,R\in\mathbf R_\pi}$
and let
\begin{equation}\llabel{eq:return-row-graph}
 \mathsf Y=\blockset[\bigg]{\blockparen{\nu,h',\xi,z',v,E,\boldsymbol{\Psi}_{\nu,h',\xi,z'}(v,E)}\colon
 \begin{gathered}
 \nu\in\mathfrak C,h'\in(0,\infty),\xi\in U,\\
 z'\in\R^{1\times\ell},\blockparen{v,E}\in \mathbf X_{\nu,h',\xi}
 \end{gathered}}\ifnocf.
\end{equation}
\cfload[.]
\argument{\cref{eq:return-balls,eq:return-smooth-domain,eq:return-root,eq:return-row-domain,eq:return-row-family,eq:return-row-graph};
\cref{lem:sphere-field.it:sphere-data,lem:sphere-field.it:sphere-metric} of \cref{lem:sphere-field};
the fact that $\mathsf S$, $P$, and $\mathsf M$ are definable;
the fact that $\mathsf X=\blockset{\blockparen{\pi,R,\mathbf Y_\pi(R)}\colon\pi\in\mathfrak P,R\in\mathbf R_\pi}$;
the fact that for all $\pi=\blockparen{\xi,h',p'}\in\mathfrak P$, $\xi'\in U$ it holds that
$\mathbf d_{\pi,\xi'}=(h')^{-1}(P(\xi')-P(\xi))$;
the fact that for all $y=\blockparen{\xi,t}\in\mathcal U$, $\blockparen{c,\lambda}\in\R^m\times\R$
it holds that $\mathsf P_y\blockparen{c,\lambda}=\blockparen{tc-\lambda\xi,\lambda}$;
the fact that for all $\xi\in U$ it holds that $M_\xi=\mathsf M(P(\xi))$;
the fact that for all $\pi=\blockparen{\xi,h',p'}\in\mathfrak P$, $R\in[0,\infty)$ it holds that
$\mathfrak R_{\pi,R}=\blockset{\xi'\in U\colon(\abs{\xi'-\xi}<h')\land(\mathbf r_{\pi,R,\xi'}=0)}$;
the fact that for all $\pi\in\mathfrak P$ it holds that $\mathbf R_\pi=\blockset{R\in(0,\infty)\colon\#\mathfrak R_{\pi,R}=1}$;
the fact that for all $\pi=\blockparen{\xi,h',p'}\in\mathfrak P$, $R\in\mathbf R_\pi$ it holds that
$\blockset{\mathbf Y_\pi(R)}=\mathfrak R_{\pi,R}\times\blockset{h'R}$;
the fact that for all $\nu\in\mathfrak C$ it holds that $S_\nu|_{\mathsf D_\nu}\in C^2(\mathsf D_\nu,\R)$}{
that $\blockset{\blockparen{\nu,y,E}\in\mathfrak L\colon\blockparen{y,E}\in\mathsf D_\nu}$ is definable,
that $\mathsf X$ and $\mathsf Y$ are definable, and that for all $\nu\in\mathfrak C$, $h'\in(0,\infty)$, $\xi\in U$, $z'\in\R^{1\times\ell}$
it holds that $\mathbf X_{\nu,h',\xi}$ is open and that $\boldsymbol{\Psi}_{\nu,h',\xi,z'}\in C^1(\mathbf X_{\nu,h',\xi},\R)$\dott}
\argument{\cref{eq:return-root,eq:return-smooth-domain,eq:return-isolated,eq:return-row-domain,eq:return-row-family};
\cref{eq:return-row-graph};
the fact that $\mathsf S$, $\mathsf X$, and $\mathsf Y$ are definable;
the fact that for all $\nu\in\mathfrak C$ it holds that $S_\nu|_{\mathsf D_\nu}\in C^2(\mathsf D_\nu,\R)$;
the fact that $\mathsf X=\blockset{\blockparen{\pi,R,\mathbf Y_\pi(R)}\colon\pi\in\mathfrak P,R\in\mathbf R_\pi}$;
the fact that $\blockset{\blockparen{\nu,y,E}\in\mathfrak L\colon\blockparen{y,E}\in\mathsf D_\nu}$ is definable;
the fact that for all $\nu\in\mathfrak C$, $h'\in(0,\infty)$, $\xi\in U$, $z'\in\R^{1\times\ell}$
it holds that $\mathbf X_{\nu,h',\xi}$ is open and that $\boldsymbol{\Psi}_{\nu,h',\xi,z'}\in C^1(\mathbf X_{\nu,h',\xi},\R)$;
the fact that for all $\nu\in\mathfrak C$, $\pi\in\mathfrak P$, $E\in\R$ it holds that
$\mathsf Q_{\nu,\pi,E}=\blockset{R\in \mathbb A\cap\mathbf R_\pi\colon\blockparen{\mathbf Y_\pi(R),E}\in\mathsf D_\nu}$;
the inverse function theorem; the o-minimal dimension theorem;
the uniform finiteness theorem for definable families}{
that there exists $\mathfrak n\in\N$ such that for all
$\nu\in\mathfrak C$, $\pi\in\mathfrak P$, $E,s\in\R$, $h'\in(0,\infty)$, $\xi\in U$,
$z'\in\R^{1\times\ell}$, $\lambda\in(b,2b)$, all open $D'\subseteq(0,\infty)\times\R$,
and all $\mathsf t,\mathsf f\in C^1(D',\R)$ with $D'=\mathbf X_{\nu,h',\xi}$, $\mathsf f=\boldsymbol{\Psi}_{\nu,h',\xi,z'}$,
and $\forall\,\blockparen{v,t}\in D'\colon \mathsf t(v,t)=S_\nu((\xi,vh'),t)$ it holds that
\begin{equation}\llabel{eq:return-radial-count}
 \#\operatorname{iso}\blockset{R\in\mathsf Q_{\nu,\pi,E}\colon S_\nu(\mathbf Y_\pi(R),E)=s}\le\mathfrak n
\end{equation}
\begin{equation}\llabel{eq:return-level-count}
 \text{and}\qquad
 \#\blockset[\Big]{\blockparen{v,t}\in D'\colon
 (\mathsf t(v,t)=s)\land(\abs{\mathsf f(v,t)}=\lambda)\land(\det D(\mathsf t,\mathsf f)(v,t)\ne0)}
 \le\mathfrak n\dott
\end{equation}}
\argument{the fact that $\min\blockset{\gamma,b,\tau,\mathfrak l}>0$;
the fact that $\mathfrak n,\mathsf n,\ell\in\N$;
the fact that $K=\blockset{z\in\R^k\colon\abs z=1}$;
the fact that for all $\nu=\blockparen{w,r'}\in\mathfrak C$ it holds that
$\mathcal A_\nu=\blockset{z\in K\colon\abs{z-w}\le r'}$;
the Heine--Borel theorem}{
that there exist $\varrho\in(0,1/25)$ and a finite nonempty $\mathfrak C'\subseteq K\times\blockset{\varrho}$
such that
\begin{equation}\llabel{eq:return-radius}
 (128\mathsf n+\mathfrak n)\varrho/\gamma<1/25,\quad
 2\ell\mathsf n(\mathfrak l+4\mathfrak n/\tau)\varrho/b<1/25,
 \quad\text{and}\quad
 K=\bigcup_{\blockparen{w,r'}\in\mathfrak C'}\mathcal A_{(w,r'/4)}\dott
\end{equation}}

In the following let $\mathbb O_1=\bigcap_{\nu\in\mathfrak C'}\mathsf O_\nu$,
let $\mathsf I=\blockset{\blockparen{\nu,i}\in\mathfrak C'\times\N\colon i\le \mathfrak j_\nu}$,
let $\mathsf J=\blockset{0,\varrho}$, and for every $\iota=\blockparen{\nu,i}\in\mathsf I$
let $F_\iota=\mathsf F_{\nu,i}|_{\mathbb O_1\times(0,\varrho)}$,
let $\sigma_\iota\colon \mathbb O_1\times(0,\varrho)\to K$,
$\mathbf v_\iota^*\colon \mathbb O_1\times(0,\varrho)\to\R^\ell$, and
$\mathbf p_\iota^*\colon \mathbb O_1\times(0,\varrho)\to\R^k$ satisfy for all $y\in \mathbb O_1$, $s\in(0,\varrho)$ that
\begin{equation}\llabel{eq:return-normalization}
 \blockparen{\sigma_\iota(y,s),\bar g(y)\mathbf v_\iota^*(y,s),(a(y))^{-1}\mathbf p_\iota^*(y,s)}
 =\mathfrak m(\nu,y,F_\iota(y,s)),
\end{equation}
and let $\mathbf g_\iota\colon \mathbb O_1\times(0,\varrho)\to\R^{1+2k+\ell}$ satisfy for all
$\blockparen{y,s}\in \mathbb O_1\times(0,\varrho)$ that
\begin{equation}\llabel{eq:return-traces}
 \mathbf g_\iota(y,s)=\blockparen[\bigg]{F_\iota(y,s),\sigma_\iota(y,s),
 \frac{\blockparen{\mathbf v_\iota^*(y,s),\mathbf p_\iota^*(y,s)}}{(1+\abs{\blockparen{\mathbf v_\iota^*(y,s),\mathbf p_\iota^*(y,s)}}^2)^{1/2}}}\ifnocf.
\end{equation}
\cfload[.]
In the following let $\mathsf V\colon\mathfrak S\to\R^\ell$,
$\mathcal M\colon\mathfrak S\to[0,\infty)$, and $\mathsf d\colon\mathfrak S\to\R$ satisfy for all $\blockparen{y,z}\in\mathfrak S$ that
\begin{equation}\llabel{eq:return-metric}
 \mathsf V(y,z)=(\bar g(y))^{-1}q(y,z),\qquad
 \mathcal M(y,z)=\mathsf V(y,z)^{\mathsf T}\bar g(y)\mathsf V(y,z)+(a(y))^{-2}\abs{p(y,z)}^2,
\end{equation}
\begin{equation}\llabel{eq:return-rate}
 \text{and}\qquad\mathsf d(y,z)=q(y,z)^{\mathsf T}Y(y,z)+p(y,z)^{\mathsf T}Z(y,z)\ifnocf.
\end{equation}
\cfload[.]
\argument{\cref{eq:return-bands,eq:return-cap-smooth,eq:return-cap-minimum,eq:return-normalization,eq:return-metric,eq:sphere-metric};
\cref{eq:return-cap-level};
\cref{lem:sphere-field.it:sphere-data,lem:sphere-field.it:sphere-metric} of \cref{lem:sphere-field};
the fact that $0<\#\mathfrak C'<\infty$;
the fact that $\mathbb O_1=\bigcap_{\nu\in\mathfrak C'}\mathsf O_\nu$;
the fact that for all $\nu\in\mathfrak C'$ it holds that $\mathsf O_\nu$ is open and that $\mathsf O_\nu\in\mathcal T$;
the fact that $\mathcal T$ is a complete open family on $\mathcal U$}{
that $\mathbb O_1$ is open, that $\mathbb O_1\in\mathcal T$, that $\#\mathsf I<\infty$,
that for all $\iota\in\mathsf I$ it holds that
$F_\iota$, $\sigma_\iota$, $\mathbf v_\iota^*$, and $\mathbf p_\iota^*$ are definable and twice continuously differentiable,
and that for all $\iota=\blockparen{\nu,i}\in\mathsf I$, $y\in \mathbb O_1$, $s\in(0,\varrho)$ it holds that
\begin{equation}\llabel{eq:return-selected-closure}
 \mathfrak m(\nu,y,F_\iota(y,s))\in
 \overline{\blockset[\big]{\blockparen{z,q(y,z),(a(y))^{-1}p(y,z)}\colon
 z\in\mathcal B_{\nu,y},\ f(y,z)=F_\iota(y,s)}}
\end{equation}
\begin{equation}\llabel{eq:return-minimum}
 \begin{gathered}
 \text{and}\quad \forall\,z\in\mathcal B_{\nu,y}\colon(f(y,z)=F_\iota(y,s))\\
 {}\implies\blockparen[\big]{\mathbf v_\iota^*(y,s)^{\mathsf T}\bar g(y)\mathbf v_\iota^*(y,s)
 +(a(y))^{-2}\abs{\mathbf p_\iota^*(y,s)}^2\le\mathcal M(y,z)}\dott
 \end{gathered}
\end{equation}}
\argument{\cref{eq:return-bands,eq:return-normalization,eq:return-traces};
the assumption that $F_{\rm phys}$ is bounded;
the fact that for all $\blockparen{\blockparen{\xi,t},z}\in\mathfrak S$ it holds that
$f(\blockparen{\xi,t},z)=F_{\rm phys}(\Phi(\xi,tz))$;
the fact that for all $\iota\in\mathsf I$ it holds that $F_\iota$, $\sigma_\iota$, $\mathbf v_\iota^*$,
and $\mathbf p_\iota^*$ are definable and twice continuously differentiable;
the fact that for all $\iota\in\mathsf I$, $\blockparen{y,s}\in\mathbb O_1\times(0,\varrho)$ it holds that
$\abs{\sigma_\iota(y,s)}=1$;
the fact that for all $v\in\R^{\ell+k}$ it holds that $(1+\abs v^2)^{-1/2}\abs v\le1$;
the chain rule}{
that for all $\iota\in\mathsf I$ it holds that $\mathbf g_\iota$ is bounded, definable, and continuously differentiable\dott}
\argument{\cref{lem:cap-extension,eq:return-cap-inverse,eq:return-cap-smooth,eq:return-cap-chain,eq:return-normalization};
the fact that for all $\iota\in\mathsf I$ it holds that $\mathbf g_\iota$ is bounded, definable, and continuously differentiable;
the fact that $\mathbb O_1$ is open; the fact that $\mathbb O_1\in\mathcal T$;
the fact that $\mathsf J=\blockset{0,\varrho}$; the fact that $\#\mathsf I<\infty$;
the fact that $\mathcal T$ is a complete open family on $\mathcal U$;
the fact that for all definable $V'\subseteq\mathbb O_1$ with $\dim(\mathbb O_1\backslash V')<\ell$
it holds that $V'\in\mathcal T$\cfadd{def:dimension}}{
that there exist an open $\mathbb O_2\in\mathcal T$ and
$\blockparen{\mathbf w_{\iota,\varpi}}_{\blockparen{\iota,\varpi}\in\mathsf I\times\mathsf J}
\in(C^2(\mathbb O_2,\R^{1+2k+\ell}))^{\mathsf I\times\mathsf J}$
with $\mathbb O_2\subseteq \mathbb O_1$
and with the property that for all $\iota\in\mathsf I$, $\varpi\in\mathsf J$
it holds that $\mathbf w_{\iota,\varpi}$ is definable
such that for all $\iota\in\mathsf I$, $\varpi\in\mathsf J$,
$y\in \mathbb O_2$, $s\in(0,\varrho)$ it holds that
\begin{equation}\llabel{eq:return-band-chain}
 \nabla_y F_\iota(y,s)=\bar g(y)\mathbf v_\iota^*(y,s)+D_y\sigma_\iota(y,s)^{\mathsf T}\mathbf p_\iota^*(y,s),
\end{equation}
\begin{equation}\llabel{eq:return-band-tangent}
 0<\partial_s F_\iota(y,s)=\mathbf p_\iota^*(y,s)^{\mathsf T}\partial_s\sigma_\iota(y,s),\qquad
 \abs{\partial_s\sigma_\iota(y,s)}\le2k,
\end{equation}
\begin{equation}\llabel{eq:return-band-end}
 \limsup_{(Y',v)\to(y,\varpi)}\abs{\mathbf g_\iota(Y',v)-\mathbf w_{\iota,\varpi}(y)}=0,
 \qquad\text{and}\qquad
 \limsup_{v\to\varpi}\norm{D_y \mathbf g_\iota(y,v)-D\mathbf w_{\iota,\varpi}(y)}=0\dott
\end{equation}}
In the following for every $\iota\in\mathsf I$, $\varpi\in\mathsf J$
let $\mathbf b_{\iota,\varpi}\colon \mathbb O_2\to\R$, $\Sigma_{\iota,\varpi}\colon \mathbb O_2\to\R^k$,
and $\mathfrak h_{\iota,\varpi}\colon \mathbb O_2\to\R^{\ell+k}$ satisfy for all $y\in \mathbb O_2$ that
\begin{equation}\llabel{eq:return-trace-components}
 \mathbf w_{\iota,\varpi}(y)=\blockparen{\mathbf b_{\iota,\varpi}(y),\Sigma_{\iota,\varpi}(y),\mathfrak h_{\iota,\varpi}(y)}\ifnocf.
\end{equation}
\cfload[.]
\argument{\cref{eq:return-bands,eq:return-normalization,eq:return-selected-closure,eq:return-traces};
\cref{eq:return-band-tangent,eq:return-band-end,eq:return-trace-components};
the fact that for all $\nu\in\mathfrak C'$ it holds that $\mathcal A_\nu$ is closed;
the fact that for all $\iota\in\mathsf I$ it holds that $F_\iota$ is continuously differentiable;
the intermediate value theorem; the mean value theorem}{
that for all $\iota=\blockparen{\nu,i}\in\mathsf I$, $y\in \mathbb O_2$, $\varpi\in\mathsf J$
it holds that
\begin{equation}\llabel{eq:return-band-image}
 \mathbf b_{\iota,0}(y)<\mathbf b_{\iota,\varrho}(y),\qquad
 F_\iota(y,(0,\varrho))=(\mathbf b_{\iota,0}(y),\mathbf b_{\iota,\varrho}(y))\subseteq\mathcal L_{\nu,y},
\end{equation}
\begin{equation}\llabel{eq:return-band-positions}
 \Sigma_{\iota,\varpi}(y)\in\mathcal A_\nu,\qquad
 \sigma_\iota(y,(0,\varrho))\subseteq\mathcal A_\nu,\qquad\text{and}\qquad
 \abs{\mathfrak h_{\iota,\varpi}(y)}\le1\dott
\end{equation}}
In the following let $\mathfrak Y=1+A/b$, let $\mathbb H=\mathbb O_2\times(0,\varrho)$,
for every $y\in \mathbb O_2$ let $\blockabs{\cdot}_y\colon\R^\ell\to[0,\infty)$ and
$\blockabs{\cdot}_{y,*}\colon\R^{1\times\ell}\to[0,\infty)$ satisfy for all
$v\in\R^\ell$, $w\in\R^{1\times\ell}$ that
$\blockabs{v}_y=(v^{\mathsf T}\bar g(y)v)^{1/2}$ and
$\blockabs{w}_{y,*}=(w(\bar g(y))^{-1}w^{\mathsf T})^{1/2}$,
for every $\iota\in\mathsf I$ let $\mathsf B_\iota\colon\mathbb H\to\R^{\ell\times\ell}$,
$\mu_\iota\colon\mathbb H\to\R^{1\times\ell}$, and $\mathsf a_\iota\colon\mathbb H\to\R$ satisfy
for all $y=\blockparen{\xi,t}\in \mathbb O_2$, $s\in(0,\varrho)$ that
\begin{equation}\llabel{eq:return-hessian}
 \mathsf B_\iota(y,s)=t^2(\operatorname{Hess}^{\bar g}_y F_\iota)(y,s)-t\partial_t F_\iota(y,s)\bar g(y),
\end{equation}
\begin{equation}\llabel{eq:return-mixed}
 \mu_\iota(y,s)=tD_y\partial_s F_\iota(y,s)
 \qquad\text{and}\qquad \mathsf a_\iota(y,s)=\partial_s^2 F_\iota(y,s),
\end{equation}
and let $\Theta_\iota\colon\mathbb H\times\R^\ell\to\R$ satisfy for all
$\blockparen{y,s,v}\in\mathbb H\times\R^\ell$ that $\Theta_\iota(y,s,v)=\mu_\iota(y,s)v-\mathsf a_\iota(y,s)$,
and for every $\iota\in\mathsf I$, $y\in \mathbb O_2$ let
\begin{equation}\llabel{eq:return-positive}
 \mathcal V_\iota(y)=\blockset[\bigg]{s\in(0,\varrho)\colon
 \begin{gathered}
 \exists\,v\in\R^\ell\colon(\blockabs{v}_y<\mathfrak Y)\land(\Theta_\iota(y,s,v)>0)\\
 {}\land(\blockabs{v^{\mathsf T}\mathsf B_\iota(y,s)-\mu_\iota(y,s)}_{y,*}<\vartheta\Theta_\iota(y,s,v))
 \end{gathered}}\ifnocf.
\end{equation}
\cfload[.]
\argument{\cref{eq:return-hessian,eq:return-mixed};
\cref{lem:sphere-field.it:sphere-data,lem:sphere-field.it:sphere-metric} of \cref{lem:sphere-field};
the fact that for all $\iota\in\mathsf I$ it holds that $F_\iota$ is definable and twice continuously differentiable;
Schwarz's theorem; the Koszul formula}{
that for all $\iota\in\mathsf I$ it holds that $\mathsf B_\iota$, $\mu_\iota$, and $\mathsf a_\iota$
are continuous and definable and that for all $\iota\in\mathsf I$, $\blockparen{y,s}\in\mathbb H$
it holds that $\mathsf B_\iota(y,s)$ is symmetric\dott}
\argument{\cref{lem:cap-hessian.it:cap-sections} of \cref{lem:cap-hessian};
\cref{eq:return-positive,lem:sphere-field};
the fact that $\mathfrak Y\vartheta=1/8$; the fact that $\mathfrak Y>0$; the fact that $\mathbb O_2\in\mathcal T$; the fact that $\mathbb O_2$ is open;
the fact that for all $\iota\in\mathsf I$ it holds that $\mathsf B_\iota$, $\mu_\iota$, and $\mathsf a_\iota$
are continuous and definable;
the fact that for all $\iota\in\mathsf I$, $\blockparen{y,s}\in\mathbb H$ it holds that $\mathsf B_\iota(y,s)$ is symmetric;
the fact that $\#\mathsf I<\infty$; the fact that $\mathcal T$ is a complete open family on $\mathcal U$}{
that there exist an open $\mathbb O_3\in\mathcal T$ and a finite $\mathfrak H\subseteq C^2(\mathbb O_3,(0,\varrho))$
with $\mathbb O_3\subseteq \mathbb O_2$ and with the property that for all $\alpha\in\mathfrak H$
it holds that $\alpha$ is definable such that for all $\iota\in\mathsf I$, $y\in \mathbb O_3$ it holds that
\begin{equation}\llabel{eq:return-boundaries}
 \partial\mathcal V_\iota(y)\cap(0,\varrho)\subseteq\blockset{\alpha(y)\colon\alpha\in\mathfrak H}\dott
\end{equation}}
In the following let $\mathfrak I=\N\cap(0,1+\#\mathfrak H)$,
let $\varphi\colon\mathfrak I\to\mathfrak H$ be bijective,
for every $\iota\in\mathsf I$, $\alpha\in\mathfrak H$
let $\mathsf G_{\iota,\alpha}\colon \mathbb O_3\to\R$ satisfy for all $y\in \mathbb O_3$ that
$\mathsf G_{\iota,\alpha}(y)=F_\iota(y,\alpha(y))$, and let
\begin{equation}\llabel{eq:return-graphs}
 \mathcal G=\blockset{\mathbf b_{\iota,\varpi}|_{\mathbb O_3}\colon\blockparen{\iota,\varpi}\in\mathsf I\times\mathsf J}
 \cup\blockset{\mathsf G_{\iota,\alpha}\colon\blockparen{\iota,\alpha}\in\mathsf I\times\mathfrak H}\ifnocf.
\end{equation}
\cfload[.]
In the following for every $\iota\in\mathsf I$, $\varpi\in\mathsf J$
let $\widehat V_{\iota,\varpi}\colon \mathbb O_3\to\R^\ell$ and $\widehat p_{\iota,\varpi}\colon \mathbb O_3\to\R^k$ satisfy for all $y\in \mathbb O_3$ that
\begin{equation}\llabel{eq:return-end-vector}
 \blockparen{\widehat V_{\iota,\varpi}(y),\widehat p_{\iota,\varpi}(y)}=
 \begin{cases}
 (1-\abs{\mathfrak h_{\iota,\varpi}(y)}^2)^{-1/2}\mathfrak h_{\iota,\varpi}(y)
   &\colon\abs{\mathfrak h_{\iota,\varpi}(y)}<1\\
 0 &\colon\abs{\mathfrak h_{\iota,\varpi}(y)}\ge1,
 \end{cases}
\end{equation}
and let $\mathsf m_{\iota,\varpi}\colon \mathbb O_3\to[0,\infty)$ satisfy for all $y\in \mathbb O_3$ that
\begin{equation}\llabel{eq:return-end-norm}
 \mathsf m_{\iota,\varpi}(y)=\widehat V_{\iota,\varpi}(y)^{\mathsf T}\bar g(y)\widehat V_{\iota,\varpi}(y)
 +(a(y))^{-2}\abs{\widehat p_{\iota,\varpi}(y)}^2\ifnocf.
\end{equation}
\cfload[.]
In the following for every $\nu\in\mathfrak C'$, $\psi'\in\mathcal G$, $y\in \mathbb O_3$ let
$\mathcal Y_{\nu,\psi',y}=\blockset{z\in\mathcal B_{\nu,y}\colon f(y,z)=\psi'(y)}$,
for every $\iota=\blockparen{\nu,i}\in\mathsf I$, $\alpha\in\mathfrak H$ let
\begin{equation}\llabel{eq:return-interior-test}
 \mathfrak X_{\iota,\alpha}=\blockset[\big]{y\in \mathbb O_3\colon
 \forall\,z\in\mathcal Y_{\nu,\mathsf G_{\iota,\alpha},y}\colon
 \mathsf d(y,z)<D\mathsf G_{\iota,\alpha}(y)Y(y,z)},
\end{equation}
for every $\iota=\blockparen{\nu,i}\in\mathsf I$, $\varpi\in\mathsf J$ let
$\mathfrak U_{\iota,\varpi}=\blockset{y\in \mathbb O_3\colon\abs{\mathfrak h_{\iota,\varpi}(y)}=1}$,
let $\mathfrak Z_{\iota,\varpi}=\blockset{y\in \mathbb O_3\backslash\mathfrak U_{\iota,\varpi}\colon\mathsf m_{\iota,\varpi}(y)=0}$,
and let
\begin{equation}\llabel{eq:return-end-test}
 \mathcal N_{\iota,\varpi}=\blockset[\Bigg]{y\in \mathbb O_3\backslash\mathfrak U_{\iota,\varpi}\colon
 \begin{gathered}
 \forall\,z\in\mathcal Y_{\nu,\mathbf b_{\iota,\varpi}|_{\mathbb O_3},y}\colon(\mathcal M(y,z)\ge\mathsf m_{\iota,\varpi}(y))\\
 {}\implies(\mathsf d(y,z)<D\mathbf b_{\iota,\varpi}(y)Y(y,z))
 \end{gathered}},
\end{equation}
and for every $\iota\in\mathsf I$ let
\begin{equation}\llabel{eq:return-tests}
 \mathsf R_\iota=\blockset{\mathfrak X_{\iota,\alpha}\colon\alpha\in\mathfrak H}
 \cup\bigcup_{\varpi\in\mathsf J}\blockset{\mathfrak U_{\iota,\varpi},\mathfrak Z_{\iota,\varpi},\mathcal N_{\iota,\varpi}}\ifnocf.
\end{equation}
\cfload[.]
\argument{\cref{eq:return-graphs,eq:return-rate,eq:return-metric,eq:return-trace-components};
\cref{eq:return-end-vector,eq:return-end-norm,eq:return-interior-test,eq:return-end-test,eq:return-tests};
\cref{lem:sphere-field.it:sphere-data} of \cref{lem:sphere-field};
the fact that $\#\mathsf I<\infty$; the fact that $\#\mathsf J<\infty$; the fact that $\#\mathfrak H<\infty$;
the fact that for all $\alpha\in\mathfrak H$ it holds that $\alpha$ is definable and twice continuously differentiable;
the fact that for all $\iota\in\mathsf I$, $\varpi\in\mathsf J$ it holds that $F_\iota$ and $\mathbf w_{\iota,\varpi}$
are definable and twice continuously differentiable; the chain rule}{
that $\#\mathcal G<\infty$, that for all $\psi'\in\mathcal G$ it holds that
$\psi'$ is definable and twice continuously differentiable,
that for all $\iota\in\mathsf I$ it holds that $\#\mathsf R_\iota<\infty$,
and that for all $\iota\in\mathsf I$, $D'\in\mathsf R_\iota$ it holds that $D'$ is definable\dott}
\argument{\cref{lem:cap-tests.it:cap-decide} of \cref{lem:cap-tests};
\cref{eq:return-selected-closure,eq:return-minimum,eq:return-band-chain,eq:return-band-tangent,eq:return-band-end};
\cref{eq:return-trace-components,eq:return-band-image,eq:return-band-positions,eq:return-tests};
the fact that $\#\mathsf I<\infty$; the fact that $\#\mathfrak H<\infty$;
the fact that $\varphi(\mathfrak I)=\mathfrak H$;
the fact that for all $\alpha\in\mathfrak H$ it holds that $\alpha$ is definable and continuously differentiable;
the fact that $\mathbb O_3\in\mathcal T$;
the fact that $\mathbb O_3$ is open; the fact that $\mathbb O_3\subseteq \mathbb O_2\subseteq \mathbb O_1$;
the fact that $\mathcal T$ is a complete open family on $\mathcal U$}{
that there exists an open $\mathbb O_4\in\mathcal T$ with $\mathbb O_4\subseteq \mathbb O_3$ such that
for all $\iota\in\mathsf I$, $D'\in\mathsf R_\iota$ it holds that
$(\mathbb O_4\subseteq D')\lor(\mathbb O_4\cap D'=\emptyset)$\dott}
In the following for every $\iota\in\mathsf I$ let
$\Gamma_\iota\colon \mathbb O_3\times(0,\varrho)\times\R^\ell\to[0,\infty)$ satisfy for all
$y=\blockparen{\xi,t}\in \mathbb O_3$, $s\in(0,\varrho)$, $v=\blockparen{c,\lambda}\in\R^m\times\R$ that
\begin{equation}\llabel{eq:return-derivatives}
 \Gamma_\iota(y,s,v)=\max\blockparen[\bigg]{\begin{gathered}
 \blockset{\norm{DN(\xi)[c]},\weightchi(y)\abs v,\abs{D_y\sigma_\iota(y,s)v}}\\
 {}\cup\blockset{\abs{D\Sigma_{\iota,\varpi}(y)v}\colon\varpi\in\mathsf J}
 \cup\blockset{\abs{D\alpha(y)v}\colon\alpha\in\mathfrak H}
 \end{gathered}}\ifnocf.
\end{equation}
\cfload[.]
\argument{\cref{lem:cap-controls.it:cap-control,lem:cap-controls.it:cap-minimum-comparison} of \cref{lem:cap-controls};
\cref{eq:return-normalization,eq:return-selected-closure,eq:return-minimum,eq:return-band-chain,eq:return-band-tangent};
\cref{eq:return-band-end,eq:return-trace-components,eq:return-band-image,eq:return-band-positions,eq:return-derivatives};
the fact that $\mathbb O_4\subseteq \mathbb O_3\subseteq \mathbb O_2\subseteq \mathbb O_1$; the fact that $\mathbb O_4$ is open;
the fact that $\mathbb O_4\in\mathcal T$; the fact that $b>0$; the fact that $3\kappa=48(m+1)^{1/2}$;
the fact that $\#\mathsf I<\infty$; the fact that $\#\mathfrak H<\infty$;
the fact that $\varphi(\mathfrak I)=\mathfrak H$;
the fact that for all $\alpha\in\mathfrak H$ it holds that $\alpha$ is definable and continuously differentiable;
the fact that $\mathcal T$ is a complete open family on $\mathcal U$;
the fact that for all open $W\subseteq U$ and all $M'\in\R^{\ell\times\ell}$
it holds that $\blockparen{M'}_{y\in W\times(0,\infty)}$ is continuous;
the fact that for all open $O'\in\mathcal T$ and all finite $\mathfrak D'\subseteq C^1(O',\R)$
with the property that for all $g'\in\mathfrak D'$ it holds that $g'$ is bounded and definable
there exist $r'\in\N$ and a bounded definable $\Xi=\blockparen{\Xi_i}_{i=1}^{r'}\in C^1(O',\R^{r'})$
such that $\Xi_1=\blockparen{0}_{y\in O'}$ and
$\mathfrak D'\subseteq\blockset{\Xi_i\colon i\in\N\cap[1,r']}$}{
that there exist an open $\mathfrak O\in\mathcal T$, $\mathfrak p\in\N$, and a bounded definable
$j=\blockparen{j_{\upsilon}}_{\upsilon=1}^{\mathfrak p}\in C^1(\mathfrak O,\R^{\mathfrak p})$
with $\mathfrak O\subseteq \mathbb O_4$ and $\forall\,y\in\mathfrak O\colon j_1(y)=0$
such that for all open $W\subseteq U$ and all $\mathfrak a\in C^1(W,(0,\infty))$,
$u,\theta\in C^1(W\times(0,\infty),\R)$, $M'\in\R^{\ell\times\ell}$,
$\iota=\blockparen{\nu,i}\in\mathsf I$, $y\in\mathfrak O\cap(W\times(0,\infty))$,
$s\in(0,\varrho)$, $v\in\R^\ell$ with $u(y)\in\mathbb V$,
$\forall\,\blockparen{\xi,t}\in W\times(0,\infty)\colon u(\xi,t)=(\mathfrak a(\xi))^{-1}t$,
$\forall\,w\in W\times(0,\infty)\colon\theta(w)=(1+(u(w))^2)^{-1/2}u(w)$, and
\begin{equation}\llabel{eq:return-control-cover}
 \forall\,w\in\R^\ell\colon
 a(y)\max\blockset[\bigg]{\abs{D\theta(y)w},\max_{\upsilon\in\N\cap[1,\mathfrak p]}\abs{Dj_{\upsilon}(y)w}}
 \le\kappa\abs{M'w}
\end{equation}
it holds that
\begin{equation}\llabel{eq:return-controls}
 a(y)\Gamma_\iota(y,s,v)\le\min\blockset{b\abs v,3\kappa\abs{M'v}},\qquad
 a(y)\abs{Du(y)v}\le3\kappa\abs{M'v},
\end{equation}
\begin{equation}\llabel{eq:return-pair}
 \begin{gathered}
 \forall\,z\in\mathcal B_{\nu,y}\colon(f(y,z)=F_\iota(y,s))\\
 {}\implies\blockparen[\big]{a(y)\abs{\mathsf V(y,z)-\mathbf v_\iota^*(y,s)}
 \le3\kappa b\blockparen{\abs{p(y,z)}+\abs{\mathbf p_\iota^*(y,s)}}},
 \end{gathered}
\end{equation}
\begin{equation}\llabel{eq:return-pair-projected}
 \begin{gathered}
 \text{and}\qquad\forall\,z\in\mathcal B_{\nu,y}\colon(f(y,z)=F_\iota(y,s))\\
 {}\implies\blockparen[\big]{a(y)\abs{(\mathsf V(y,z)-\mathbf v_\iota^*(y,s))^{\mathsf T}\bar g(y)v}
 \le3\kappa\blockparen{\abs{p(y,z)}+\abs{\mathbf p_\iota^*(y,s)}}\abs{M'v}}\dott
 \end{gathered}
\end{equation}}
\argument{the fact that $\mathfrak O\subseteq \mathbb O_4\subseteq \mathbb O_3$;
the fact that for all $\iota\in\mathsf I$, $D'\in\mathsf R_\iota$ it holds that
$(\mathbb O_4\subseteq D')\lor(\mathbb O_4\cap D'=\emptyset)$}{
that $\mathfrak O\subseteq \mathbb O_3$ and that for all $\iota\in\mathsf I$, $D'\in\mathsf R_\iota$ it holds that
\begin{equation}\llabel{eq:return-decisions}
 (\mathfrak O\subseteq D')\lor(\mathfrak O\cap D'=\emptyset)\dott
\end{equation}}

\argument{\cref{nri:polar.it:polar-itinerary} of \cref{nri:polar};
the fact that $\blockset{\R^d}\in\operatorname{Part}(\R^d)$\cfadd{def:partition};
the fact that $\varrho>0$; the fact that $Q^{-1}(\mathfrak O)\in\mathcal F$;
\cref{lem:exterior.it:exterior-filter} of \cref{lem:exterior}}{
that there exists $\mathbb U_0\in\mathcal F$ with $\mathbb U_0\subseteq Q^{-1}(\mathfrak O)$
such that for all $s,t\in \mathbb U_0$ with $s<t$ and $[s,t]\subseteq \mathbb U_0$ it holds that
\begin{equation}\llabel{eq:return-variation}
 \int_s^t\abs{\omega'(\theta)}\dd\theta<\varrho/4\dott
\end{equation}}
In the following let $\mathsf p=2\ell+d^2+\mathfrak p+1$ \cfload.
\argument{\cref{lem:annulus-transfer,eq:return-controls};
the fact that $\mathbb U_0\in\mathcal F$; the fact that $\mathfrak O\in\mathcal T$;
the fact that $\mathfrak O$ is open; the fact that $j\in C^1(\mathfrak O,\R^{\mathfrak p})$;
the fact that $j$ is bounded and definable; the fact that $W_0\in\mathfrak T$}{
that there exist $\mathfrak a\in\mathcal W$, $\mathbb U_1\in\mathcal D$, open $U',W_1\in\mathfrak T$,
a bounded open definable $O'\subseteq\mathfrak O\cap(U'\times(0,1))$, and
a bounded definable $\boldsymbol{\chi}=\blockparen{\boldsymbol{\chi}_i}_{i=1}^{\mathsf p}\in C^1(O',\R^{\mathsf p})$
with $W_1\subseteq U'\cap W_0$, $\mathbb U_1\subseteq B^{-1}(W_1)$,
$\mathfrak a|_{U'}\in C^3(U',(0,\infty))$, and $\mathbb U_1\cap\mathcal R_{\mathfrak a,1/8}\subseteq \mathbb U_0$
such that $J\backslash\mathcal R_{\mathfrak a,1/16}$ is recurrent on $\mathcal D$\cfadd{def:late},
that $\mathfrak a\circ B$ has clearance over $B$ on $\mathcal D$\cfadd{def:base},
that $\mathfrak a\circ B\filterto{\mathcal D}0$, that
\begin{equation}\llabel{eq:return-input}
 \forall\,y=\blockparen{\xi,t}\in O'\colon
 \boldsymbol{\chi}(y)=\blockparen[\bigg]{y,\blockparen{\blockparen{DP(\xi),N(\xi)}_{ij'}}_{1\le i,j'\le d},
 \weightmap(y),j(y),\frac{t}{(t^2+(\mathfrak a(\xi))^2)^{1/2}}},
\end{equation}
and that
\begin{equation}\llabel{eq:return-input-bound}
 \begin{gathered}
 \forall\,\xi\in W_1\ \forall\,v\in \mathbb V\colon
 (\blockparen{\xi,v\mathfrak a(\xi)}\in O')
 \land\blockparen{\mathfrak a(\xi)\max_{i\in\N\cap[1,\mathsf p]}\norm{D\boldsymbol{\chi}_i(\xi,v\mathfrak a(\xi))}\le1}\dott
 \end{gathered}
\end{equation}}
In the following let $\mathfrak T'=\blockset{W\in\mathfrak T\colon W\subseteq U'}$,
let $\mathsf u\colon U'\times(0,\infty)\to(0,\infty)$ and
$y_0\colon U'\times(0,\infty)\to\mathcal U$ satisfy for all $\xi\in U'$, $v\in(0,\infty)$ that
$\mathsf u(\xi,v)=(\mathfrak a(\xi))^{-1}v$ and $y_0(\xi,v)=\blockparen{\xi,v\mathfrak a(\xi)}$ \cfload.
\argument{\cref{eq:exterior-chart,lem:clearance};
the fact that $m\ge1$; the assumption that $(m>0)\implies(0\notin U)$;
the fact that $U'\in\mathfrak T$; the fact that $U'$ is open;
the fact that $\mathfrak a\circ B\filterto{\mathcal D}0$;
the fact that $\mathfrak a\circ B$ has clearance over $B$ on $\mathcal D$;
the assumption that $P\circ B\filterto{\mathcal D}0$;
the fact that for all $\xi\in U'$ it holds that $\dist(\xi,\R^m\backslash U')\le\abs{\xi}<1$}{
that $\mathfrak T'$ is a complete open family on $U'$, that
\begin{equation}\llabel{eq:return-width-domain}
 \blockset{\blockparen{\xi,v}\in U'\times\R^k\colon
 \abs v<\eta\dist(\xi,\R^m\backslash U')}\subseteq T\cap(U'\times\R^k),
\end{equation}
and that $D\mathfrak a|_{U'}=o_{\mathfrak T'}(1)$\cfadd{def:uniform}\dott}
\argument{\cref{nri:pk:lift,eq:return-input,eq:return-input-bound,eq:return-width-domain};
the fact that $W_1\in\mathfrak T'$; the fact that $W_1$ is open;
the fact that $\mathfrak a|_{U'}\in C^3(U',(0,\infty))$;
the fact that $\mathsf p=2\ell+d^2+\mathfrak p+1$;
the fact that $O'$ is bounded, open, and definable;
the fact that $\kappa=16\ell^{1/2}$; the fact that $\mathbf K=\ell(4\ell(400\ell)^2)^\ell$;
the fact that $\boldsymbol{\chi}$ is bounded, continuously differentiable, and definable}{
that there exist an open $\mathbb W\in\mathfrak T'$, a definable $\mathsf E\in C^1(\mathbb W,\R^{\ell\times\ell})$,
a definable $\mathsf L\in C^1(\mathbb W\times(0,\infty),\R^{\ell\times\ell})$,
and a bounded definable $\mathsf Z\in C^1(\mathbb W,\R^{\ell(\ell+1)})$ with $\mathbb W\subseteq W_1$,
$\forall\,\xi\in \mathbb W\colon\det\mathsf E(\xi)>0$, and
$\forall\,y=\blockparen{\xi,t}\in \mathbb W\times(0,\infty)\colon\mathsf L(y)=\mathsf E(\xi)\mathsf P_y$
such that for all $y=\blockparen{\xi,t}\in y_0(\mathbb W\times \mathbb V)$,
$v=\blockparen{c,\lambda}\in\R^m\times\R$, $i\in\N\cap[1,\mathsf p]$, $l\in\N\cap[1,m]$ it holds that
\begin{equation}\llabel{eq:return-lift}
 \det\mathsf L(y)\ne0,\qquad \norm{\mathsf L(y)}\le\kappa,\qquad
 \mathfrak a(\xi)\norm{\partial_l\mathsf E(\xi)(\mathsf E(\xi))^{-1}}\le\mathbf K,
\end{equation}
\begin{equation}\llabel{eq:return-pay}
 t\abs{D\boldsymbol{\chi}_i(y)v}\le\kappa\abs{\mathsf L(y)v}
 \quad\text{and}\quad
 \abs{\mathsf L(y)v}\le\kappa t\blockparen{\abs{D\mathsf Z(\xi)c}+\abs{D\mathsf u(y)v}}\dott
\end{equation}}
In the following for every $i\in I$ let $\mathsf H_i\colon\mathbb W\times(0,\infty)\to\R^{1\times\ell}$
satisfy for all $y\in\mathbb W\times(0,\infty)$ that $\mathsf H_i(y)=\mathsf L_{i,\cdot}(y)$ \cfload.
\argument{\cref{nri:rows,eq:return-lift,eq:return-pay,eq:return-stability,eq:return-input,eq:return-input-bound,eq:exterior-chart};
the fact that $\mathbb W\in\mathfrak T'$; the fact that $\mathbb W$ is open;
the fact that $\mathbb W\subseteq W_1\subseteq U'\cap W_0$;
the fact that $\sup_{\xi\in W_0}\norm{\mathsf M(P(\xi))}\le\mathbf M$; the fact that $\mathbf M\ge H$;
the assumption that for all $\xi\in U\backslash\blockset{0}$ it holds that
$\norm{D(\mathsf M\circ P)(\xi)}\le H\weightchi(\xi)$;
the fact that $\mathsf E\in C^1(\mathbb W,\R^{\ell\times\ell})$;
the fact that for all $\xi\in\mathbb W$ it holds that $\det\mathsf E(\xi)>0$;
the fact that for all $y=\blockparen{\xi,t}\in\mathbb W\times(0,\infty)$, $i\in I$ it holds that
$\mathsf L(y)=\mathsf E(\xi)\mathsf P_y$ and $\mathsf H_i(y)=\mathsf L_{i,\cdot}(y)$;
the fact that $A=(\mathbf M)^{1/2}\kappa$}{
that there exists an open $W_2\in\mathfrak T'$ with $W_2\subseteq\mathbb W$ such that for all
$y\in y_0(W_2\times\mathbb V)$, $i\in I$, $v=\blockparen{c,\lambda}\in\R^m\times\R$, $w\in\R^\ell$
with $w^{\mathsf T}\bar g(y)w\le1$ it holds that
\begin{equation}\llabel{eq:return-connection}
 \abs{\mathsf H_i(y)w}\le A
 \quad\text{and}\quad
 \abs{a(y)(\nabla^{\bar g}_w\mathsf H_i)(y)v+\lambda\mathsf H_i(y)w}
 \le\mathfrak K\max_{i'\in I}\abs{\mathsf H_{i'}(y)v}\dott
\end{equation}}
In the following let $O=O'\cap(W_2\times(0,\infty))$ and let $\mathfrak B=y_0(W_2\times\mathbb V)$ \cfload.
In the following for every $\iota\in\mathsf I$ let $\mathsf W_\iota\colon\mathbb O_3\times(0,\varrho)\to\R^\ell$
satisfy for all $y\in\mathbb O_3$, $s\in(0,\varrho)$ that
$\mathsf W_\iota(y,s)=(\bar g(y))^{-1}\nabla_y F_\iota(y,s)$
and for every $i\in I$ let $\phi_{\iota,i}\colon O\times(0,\varrho)\to\R$
satisfy for all $y\in O$, $s\in(0,\varrho)$ that
\begin{equation}\llabel{eq:return-rows}
 \phi_{\iota,i}(y,s)=\frac{a(y)\mathsf H_i(y)\mathsf W_\iota(y,s)}{\partial_s F_\iota(y,s)}\ifnocf.
\end{equation}
\cfload[.]

In the following let $\mathbb D=\blockset{z\in\R^k\colon\abs z<2}$,
let $\mathbb K=\blockset{z\in\R^k\colon\abs z\le1}$, let $\mathbf e=\blockparen{\mathbf 1_{\blockset{1}}(i)}_{i=1}^k$,
and let $\mathfrak D=T\cap(U'\times\R^k)$ \cfload.
\argument{\cref{nri:glorder:dual,eq:disk:jet,eq:return-root,eq:return-width-domain,lem:clearance};
the fact that $U'\in\mathfrak T$; the fact that $U'$ is open;
the fact that $x^{-1}(\Phi(\mathfrak D))=B^{-1}(U')\in\mathcal D$;
the assumption that $B$ has complete open type on $\mathcal D$;
the fact that $\mathfrak a|_{U'}$ is definable; the fact that $\mathfrak a|_{U'}\in C^3(U',(0,\infty))$;
the fact that $\mathfrak a\circ B$ has clearance over $B$ on $\mathcal D$;
the fact that $\mathfrak a\circ B\filterto{\mathcal D}0$;
the assumption that $P\circ B\filterto{\mathcal D}0$;
the fact that $m\ge1$; the fact that $0\notin U'$;
the assumption that $h\in C^4(U,\R^k)$; the assumption that $N\in C^3(U,\R^{d\times k})$;
the assumption that $\mathsf M\circ P\in C^3(U,\R^{d\times d})$;
the fact that $\mathfrak T'$ is a complete open family on $U'$}{
that there exist an open $W_3\in\mathfrak T'$, a definable $\mathsf b\in C^2(W_3\times(-2,2),U')$,
and an injective definable $\theta\in C^2(W_3\times\mathbb D,\mathfrak D)$
with $\forall\,\xi\in W_3\colon\blockset{\xi'\in\R^m\colon\abs{\xi'-\xi}\le\mathfrak a(\xi)}\subseteq U'$
such that for all $\xi\in W_3$, $z\in\mathbb D$ it holds that
\begin{equation}\llabel{eq:return-chart}
 \theta(\xi,z)=\blockparen{\mathsf b(\xi,\abs z),\mathfrak a(\xi)z},\qquad
 \mathsf b(\xi,1)=\xi,
\end{equation}
\begin{equation}\llabel{eq:return-fixed-foot}
 \mathfrak R_{\blockparen{\xi,\mathfrak a(\xi),\nabla\mathfrak a(\xi)},\abs z}
 =\blockset{\mathsf b(\xi,\abs z)},
\end{equation}
\begin{equation}\llabel{eq:return-sides}
 \text{and}\qquad
 \operatorname{sgn}(\mathfrak a(\xi)\abs z-\mathfrak a(\mathsf b(\xi,\abs z)))
 =\operatorname{sgn}(\abs z-1)\dott
\end{equation}}
In the following let $\zeta\colon W_3\times(0,2)\to\mathcal U$ be the restriction
to positive radii of the signed chart in \cref{set:anchored} with $K=1$.
Indeed, for $\xi\in W_3$ and $-2<R<2$ the first component of
$\theta(\xi,R\mathbf e)$ is $\mathsf b(\xi,\abs R)$ by \cref{eq:return-chart},
so for $0<R<2$ we have $\zeta(\xi,R)=\blockparen{\mathsf b(\xi,R),R\mathfrak a(\xi)}$.
Let $\mathcal X=x^{-1}(\Phi(\theta(W_3\times\mathbb D)))$ \cfload.
\argument{\cref{eq:return-chart,eq:return-fixed-foot,eq:return-sides,eq:return-root};
the fact that for all $\pi\in\mathfrak P$ it holds that
$\mathbf R_\pi=\blockset{R\in(0,\infty)\colon\#\mathfrak R_{\pi,R}=1}$;
the fact that $\theta$ is injective; the fact that $\mathsf b$ and $\mathfrak a|_{U'}$ are definable and twice continuously differentiable;
the fact that for all $\xi\in W_3$ it holds that
$\blockset{\xi'\in\R^m\colon\abs{\xi'-\xi}\le\mathfrak a(\xi)}\subseteq U'$;
the fact that $\abs{\mathbf e}=1$;
the fact that for all $\pi=\blockparen{\xi,h',p'}\in\mathfrak P$, $R\in\mathbf R_\pi$ it holds that
$\blockset{\mathbf Y_\pi(R)}=\mathfrak R_{\pi,R}\times\blockset{h'R}$;
the fact that for all $\xi\in W_3$, $R\in(0,2)$ it holds that
$\zeta(\xi,R)=\blockparen{\mathsf b(\xi,R),R\mathfrak a(\xi)}$ and
$\theta(\xi,R\mathbf e)=\blockparen{\mathsf b(\xi,R),R\mathfrak a(\xi)\mathbf e}$}{
that $\zeta$ is injective, definable, and twice continuously differentiable
and that for all $\xi\in W_3$, $R\in(0,2)$, $\pi\in\mathfrak P$
with $\pi=\blockparen{\xi,\mathfrak a(\xi),\nabla\mathfrak a(\xi)}$ it holds that
\begin{equation}\llabel{eq:return-root-id}
 R\in\mathbf R_\pi,\quad
 \mathfrak R_{\pi,R}=\blockset{\mathsf b(\xi,R)},\quad
 \zeta(\xi,R)=\mathbf Y_\pi(R)=\blockparen{\mathsf b(\xi,R),R\mathfrak a(\xi)},
\end{equation}
\begin{equation}\llabel{eq:return-unit}
 \mathsf b(\xi,1)=\xi,\qquad\text{and}\qquad
 \operatorname{sgn}(\mathsf u(\zeta(\xi,R))-1)=\operatorname{sgn}(R-1)\dott
\end{equation}}
\argument{\cref{eq:return-chart,eq:return-fixed-foot,eq:return-sides};
\cref{nri:glorder:dual.it:disk:inverse,nri:glorder:dual.it:disk:cover,nri:glorder:dual.it:disk:type}
of \cref{nri:glorder:dual}; the fact that $W_3\in\mathfrak T'$;
the fact that $\mathfrak T'$ is a complete open family on $U'$;
the fact that for all $z\in K$, $R\in \mathbb A$ it holds that $\abs{Rz}=R\le1$}{
that $\theta^{-1}\in C^2(\theta(W_3\times\mathbb D),W_3\times\mathbb D)$,
that for all $W'\in\mathfrak T'$, $\varepsilon\in(0,1)$ there exists $W''\in\mathfrak T'$
such that for all $\xi\in W''$, $z\in\mathbb K$ it holds that
\begin{equation}\llabel{eq:return-inverted}
 \blockparen{\xi,\mathfrak a(\xi)z}\in\theta(W_3\times\mathbb K)
 \quad\text{and}\quad
 \theta^{-1}(\xi,\mathfrak a(\xi)z)\in W'\times\blockset{z'\in\mathbb K\colon\abs{z'-z}\le\varepsilon},
\end{equation}
and that for all $\xi\in W_3$, $R\in \mathbb A$, $z\in K$ it holds that
\begin{equation}\llabel{eq:return-slice}
 \theta(\xi,Rz)=\blockparen{\mathsf b(\xi,R),R\mathfrak a(\xi)z}\dott
\end{equation}}
In the following let $\blockparen{c,\mathsf z}\colon\mathcal X\to W_3\times\mathbb D$ satisfy
$\blockparen{c,\mathsf z}=\theta^{-1}\circ\Phi^{-1}\circ x|_{\mathcal X}$,
let $\mathbb L=\mathsf z^{-1}(\mathbb K)$, let $\mathsf r=\abs{\mathsf z}$,
let $u\colon B^{-1}(U')\to[0,\infty)$ satisfy for all $t\in B^{-1}(U')$ that
$u(t)=(\mathfrak a(B(t)))^{-1}\rho(t)$, and for every $\xi\in W_3$ let
\begin{equation}\llabel{eq:return-disk-range}
 \mathcal E_\xi=\blockset[\big]{E\in\R\colon\exists\,z\in\blockset{z'\in\mathbb K\colon\Phi(\theta(\xi,z'))\in\Omega}\colon
 F_{\rm phys}(\Phi(\theta(\xi,z)))=E}\cfadd{def:quotient}\ifnocf.
\end{equation}
\cfload[.]
\argument{\cref{lem:return-work,eq:return-pay,eq:return-chart,eq:return-fixed-foot,eq:return-root-id,eq:return-unit,eq:return-inverted,eq:return-disk-range,eq:return-rows};
the fact that $\mathfrak T'$ is a complete open family on $U'$;
the fact that $\#\mathsf I<\infty$; the fact that $\varrho>0$; the fact that $3\kappa\gamma<b$;
the fact that for all $\iota\in\mathsf I$ it holds that $F_\iota|_{O\times(0,\varrho)}$ is definable and twice continuously differentiable;
the fact that for all $\iota\in\mathsf I$, $y\in O$, $s\in(0,\varrho)$, $i\in I$ it holds that
$\partial_s F_\iota(y,s)>0$, $\mathsf W_\iota(y,s)=(\bar g(y))^{-1}\nabla_y F_\iota(y,s)$,
and $\mathsf H_i(y)=\mathsf L_{i,\cdot}(y)$;
\cref{nri:glorder:dual.it:disk:simple,nri:glorder:dual.it:disk:condition,nri:glorder:dual.it:disk:open,nri:glorder:dual.it:disk:inverse,nri:glorder:dual.it:disk:type}
of \cref{nri:glorder:dual};
the assumption that $x$ has the block bound $\mathcal I_{k-1}$ in $\mathcal S$;
the assumption that $k\ge2$; the fact that $0<\gamma<1$; the fact that $\kappa\ge1$;
the fact that $W_2,W_3\in\mathfrak T'$; the fact that $W_2$ and $W_3$ are open;
the fact that $W_2\subseteq\mathbb W$;
the fact that $\mathsf Z|_{W_2}$ is bounded, continuously differentiable, and definable;
the fact that $O$ is open and definable; the fact that $\mathfrak B=O\cap\mathsf u^{-1}(\mathbb V)$;
the fact that $\mathsf L|_O$ is continuously differentiable and definable;
the fact that $\mathbb L=\mathsf z^{-1}(\mathbb K)$;
the fact that for all $t\in\mathbb L$ it holds that $u(t)=\abs{(\mathfrak a(B(t)))^{-1}n(t)}$}{
that there exist an open $W_4\in\mathfrak T'$, $\mathbb Y\in\mathfrak T'$, $\mathbb U_2\in\mathcal D$,
a bounded $w\in C(W_4\times\R,\R)$,
a definable $\mathsf h\colon W_4\times\R\to[0,\infty)$, $\mathbf q\in\N$,
$\mathbf a=\blockparen{\mathbf a_i}_{i=1}^{\mathbf q}\in\R^{\mathbf q}$, and a definable
$\mathbf h=\blockparen{\mathbf h_i}_{i=1}^{\mathbf q}\in C(W_4,\R^{\mathbf q})$
with $\mathbb Y\subseteq W_4\subseteq W_3$ and $\mathbb U_2\cap\mathbb L\subseteq c^{-1}(W_4)$
such that for all $\xi\in W_4$ it holds that $\mathsf h(\xi,\cdot)$ is integrable
and that $\#\blockset{E\in\mathcal E_\xi\colon\mathsf h(\xi,E)=0}<\infty$, that
\begin{equation}\llabel{eq:return-work}
 \forall\,\xi\in W_4\ \forall\,s,t\in\R\colon
 (s<t)\implies\blockparen[\bigg]{w(\xi,t)-w(\xi,s)=\int_s^t\mathsf h(\xi,E)\dd E\ge0},
\end{equation}
that
\begin{equation}\llabel{eq:return-work-times}
 \begin{gathered}
 \forall\,s,t\in \mathbb U_2\cap\mathbb L\colon
 ((s\le t)\land([s,t]\subseteq \mathbb U_2\cap\mathbb L))\\
 {}\implies\blockparen[\big]{w(c(t),\mathfrak e(t))-w(c(s),\mathfrak e(s))
 \le1/512-16^{-1}\operatorname{diam}(u([s,t]))},
 \end{gathered}
\end{equation}
that
\begin{equation}\llabel{eq:return-work-grid}
 \begin{gathered}
 \forall\,\xi\in W_4\ \forall\,E\in\R\ \forall\,i\in\N\cap[1,\mathbf q]\colon
 (\mathbf a_1-1/8192\le w(\xi,E)\le\mathbf a_{\mathbf q}+1/8192)\\
 {}\land(\abs{w(\xi,\mathbf h_i(\xi))-\mathbf a_i}\le1/8192),
 \end{gathered}
\end{equation}
that
\begin{equation}\llabel{eq:return-work-mesh}
 \forall\,i\in\N\cap(0,\mathbf q)\colon0\le\mathbf a_{i+1}-\mathbf a_i\le1/8192,
\end{equation}
and that for all $\xi\in\mathbb Y$, $R\in\mathbb A$, $y\in\mathfrak B$, $\iota\in\mathsf I$, $s\in(0,\varrho)$
with $y=\zeta(\xi,R)$, $1\le\gamma\mathsf h(\xi,F_\iota(y,s))\partial_s F_\iota(y,s)$,
and $\abs{D_y F_\iota(y,s)\partial_R\zeta(\xi,R)}\le\gamma\partial_s F_\iota(y,s)$ it holds that
\begin{equation}\llabel{eq:return-work-rows}
 \max_{i\in I}\abs{\phi_{\iota,i}(y,s)}\le3\kappa\gamma<b\dott
\end{equation}}
\argument{\cref{eq:return-chart,eq:return-sides,eq:return-inverted,lem:s3-visits};
the fact that $W_3,W_4\in\mathfrak T'$;
the fact that for all $W'\in\mathfrak T$ it holds that $W'\cap U'\in\mathfrak T'$;
the fact that $\blockparen{c,\mathsf z}=\theta^{-1}\circ\Phi^{-1}\circ x|_{\mathcal X}$;
the fact that $\mathbb L=\mathsf z^{-1}(\mathbb K)$; the fact that $\mathsf r=\abs{\mathsf z}$;
the assumption that $\Phi$ is bijective}{
that $c$ and $\mathsf r$ are continuous, that $\mathbb L\subseteq u^{-1}([0,1])$,
and that for all $W'\in\mathfrak T$ there exists $D'\in\mathcal D$ such that
$D'\cap\mathbb L\subseteq c^{-1}(W')$\dott}
\argument{\cref{eq:return-inverted,eq:return-sides};
the fact that $\mathbb U_1,\mathbb U_2\in\mathcal D$; the fact that $W_4\in\mathfrak T'$;
the fact that $\mathbb U_1\subseteq B^{-1}(U')$; the fact that $\mathbb U_2\cap\mathbb L\subseteq c^{-1}(W_4)$;
the fact that for all $W'\in\mathfrak T'$ it holds that $B^{-1}(W')\in\mathcal D$;
the fact that for all $t\in u^{-1}([0,1])$ it holds that
$\abs{(\mathfrak a(B(t)))^{-1}n(t)}=u(t)\le1$;
the fact that $\blockparen{c,\mathsf z}=\theta^{-1}\circ\Phi^{-1}\circ x|_{\mathcal X}$;
the fact that $\mathsf r=\abs{\mathsf z}$; the fact that $1/32<1/16$; the reverse triangle inequality;
the fact that $\mathcal D$ is a time filter on $J$\cfadd{def:filter}}{
that there exists $G\in\mathcal D$ with $G\subseteq \mathbb U_1\cap \mathbb U_2$
and $G\cap u^{-1}([0,1])\subseteq\mathbb L\cap c^{-1}(W_4)$
such that for all $t\in G\cap u^{-1}([0,1])$ it holds that
\begin{equation}\llabel{eq:return-time-radius}
 \abs{\mathsf r(t)-u(t)}<1/16
 \qquad\text{and}\qquad
 (u(t)=1)\implies(\mathsf r(t)=1)\dott
\end{equation}}
In the following let $\mathbf L=G\cap u^{-1}([0,1])$,
let $\mathbf J=\mathbf L\cap u^{-1}([3/8,1])$,
and for every $\varphi_1,\varphi_2\in C(W_4,\R)$ let
\begin{equation}\llabel{eq:return-qualified}
 \mathbf H_{\varphi_1,\varphi_2}=\blockset[\Bigg]{\blockparen{t_i}_{i=1}^4\in(\mathbf L)^4\colon
 \begin{gathered}
 (t_1<t_2\le t_3<t_4)\\
 {}\land([t_1,t_4]\subseteq G\cap u^{-1}([1/8,\infty)))\\
 {}\land(u(t_1)=u(t_4)=1/4)\land(u(t_2)=u(t_3)=1)\\
 {}\land([t_1,t_2]\cup[t_3,t_4]\subseteq\mathbf L)\\
 {}\land(\forall\,s\in[t_1,t_2]\cap\mathbf J\colon\mathfrak e(s)<\varphi_1(c(s)))\\
 {}\land(\forall\,s\in[t_3,t_4]\cap\mathbf J\colon\mathfrak e(s)>\varphi_2(c(s)))
 \end{gathered}}\ifnocf.
\end{equation}
\cfload[.]
\argument{\cref{lem:return-legs,eq:return-qualified,eq:return-work,eq:return-work-times,eq:return-work-grid,eq:return-work-mesh};
the fact that $J\backslash\mathcal R_{\mathfrak a,1/16}$ is recurrent on $\mathcal D$;
the fact that $\mathfrak a\in\mathcal W$; the fact that $\mathfrak a|_{U'}\in C^3(U',(0,\infty))$;
the fact that $U',W_4\in\mathfrak T$; the fact that $U'$ and $W_4$ are open;
the fact that $G\in\mathcal D$; the fact that $G\subseteq B^{-1}(U')\cap \mathbb U_2$;
the fact that $\mathbf L=G\cap u^{-1}([0,1])\subseteq\mathbb L\cap c^{-1}(W_4)$;
the fact that $\mathbf J=\mathbf L\cap u^{-1}([3/8,1])$;
the fact that $c$ is continuous; the fact that $w$ is bounded and continuous;
the fact that $\mathbf h$ is continuous and definable;
the fact that for all $t\in G$ it holds that $u(t)=(\mathfrak a(B(t)))^{-1}\rho(t)$;
the fact that for all $W'\in\mathfrak T$ there exists $D'\in\mathcal D$ such that $D'\cap\mathbb L\subseteq c^{-1}(W')$}{
that there exist definable $E_1,E_2\in C(W_4,\R)$ such that
\begin{equation}\llabel{eq:return-gap}
 \forall\,\xi\in W_4\colon
 (E_1(\xi)<E_2(\xi))\land\blockparen[\bigg]{\int_{E_1(\xi)}^{E_2(\xi)}\mathsf h(\xi,E)\dd E\ge1/256}
\end{equation}
\begin{equation}\llabel{eq:return-survival}
 \text{and}\qquad
 \forall\,D'\in\mathcal D\ \exists\,\blockparen{t_i}_{i=1}^4\in\mathbf H_{E_1,E_2}\colon[t_1,t_4]\subseteq D'\dott
\end{equation}}
In the following for every $\nu\in\mathfrak C'$ let
\begin{equation}\llabel{eq:return-cap-times}
 \mathbf D_\nu=\blockset[\Big]{D'\in\mathcal D\colon
 \exists\,\blockparen{t_i}_{i=1}^4\in\mathbf H_{E_1,E_2}\colon
 [t_1,t_4]\subseteq D'\cap \mathbb U_0\cap\omega^{-1}(\mathcal A_\nu)}\ifnocf.
\end{equation}
\cfload[.]
\argument{\cref{eq:return-qualified,eq:return-survival,eq:return-cap-times,eq:return-variation,eq:return-radius};
\cref{lem:sphere-field.it:sphere-path} of \cref{lem:sphere-field};
the fact that $G\subseteq \mathbb U_1$; the fact that $\mathbb U_1\cap\mathcal R_{\mathfrak a,1/8}\subseteq \mathbb U_0$;
the fact that $\mathbb U_0\subseteq Q^{-1}(\mathfrak O)$;
the fact that for all $s\in \mathbb U_0$, $t\in \mathbb U_0\cap(s,\infty)$, $v\in[s,t]$ with $[s,t]\subseteq \mathbb U_0$ it holds that
$\abs{\omega(v)-\omega(s)}\le\int_s^t\abs{\omega'(\lambda)}\dd\lambda$;
the fact that for all $\blockparen{t_i}_{i=1}^4\in\mathbf H_{E_1,E_2}$ it holds that
$[t_1,t_4]\subseteq \mathbb U_0$ and $\omega(t_1)\in K$;
the fundamental theorem of calculus; the triangle inequality}{
that $\mathcal D=\bigcup_{\nu\in\mathfrak C'}\mathbf D_\nu$ and that for all
$\nu\in\mathfrak C'$, $D'\in\mathbf D_\nu$, $D''\in\mathcal D$ with $D'\subseteq D''$
it holds that $D''\in\mathbf D_\nu$\dott}
\argument{the fact that $\mathcal D=\bigcup_{\nu\in\mathfrak C'}\mathbf D_\nu$;
the fact that for all $\nu\in\mathfrak C'$, $D'\in\mathbf D_\nu$, $D''\in\mathcal D$
with $D'\subseteq D''$ it holds that $D''\in\mathbf D_\nu$;
the fact that $0<\#\mathfrak C'<\infty$;
the fact that for all $\blockparen{D'_\nu}_{\nu\in\mathfrak C'}\in\mathcal D^{\mathfrak C'}$
it holds that $\bigcap_{\nu\in\mathfrak C'}D'_\nu\in\mathcal D$
and $\forall\,\mu'\in\mathfrak C'\colon\bigcap_{\nu\in\mathfrak C'}D'_\nu\subseteq D'_{\mu'}$}{
that there exists $\mathfrak c\in\mathfrak C'$ such that $\mathbf D_{\mathfrak c}=\mathcal D$\dott}
\argument{\cref{eq:return-qualified,eq:return-cap-times};
the fact that $\mathbf D_{\mathfrak c}=\mathcal D$;
the fact that $\mathbf L=G\cap u^{-1}([0,1])\subseteq\mathbb L$; the fact that $\mathbf J=\mathbf L\cap u^{-1}([3/8,1])$}{
that for all $D'\in\mathcal D$ there exist $t_1,t_2,t_3,t_4\in G\cap\mathbb L$
with $t_1<t_2\le t_3<t_4$ such that
\begin{equation}\llabel{eq:return-excursion}
 [t_1,t_4]\subseteq D'\cap G\cap \mathbb U_0\cap\omega^{-1}(\mathcal A_{\mathfrak c}),
 \qquad [t_1,t_2]\cup[t_3,t_4]\subseteq u^{-1}([1/8,1]),
\end{equation}
\begin{equation}\llabel{eq:return-cross}
 u(t_1)=u(t_4)=1/4,\qquad u(t_2)=u(t_3)=1,
\end{equation}
\begin{equation}\llabel{eq:return-low}
 \forall\,t\in[t_1,t_2]\cap u^{-1}([3/8,1])\colon\mathfrak e(t)<E_1(c(t)),
\end{equation}
\begin{equation}\llabel{eq:return-high}
 \text{and}\qquad\forall\,t\in[t_3,t_4]\cap u^{-1}([3/8,1])\colon\mathfrak e(t)>E_2(c(t))\dott
\end{equation}}
In the following let $\mathbf V=\mathbb L\cap\mathfrak J\cap G$,
let $\mathbf T=Q^{-1}(\mathfrak O)\cap\omega^{-1}(\mathcal A_{\mathfrak c})$,
and let $\mathbf I=\N\cap(0,l_{\mathfrak c}+1)$ \cfload.
\argument{\cref{eq:return-time-radius,eq:return-chart,eq:return-root-id,eq:return-sides};
the fact that $\mathbb L\subseteq u^{-1}([0,1])$;
the fact that $\mathbf V=\mathbb L\cap\mathfrak J\cap G$;
the fact that $\mathbf L\subseteq c^{-1}(W_4)$;
the fact that $c$ and $\mathsf r$ are continuous;
the fact that for all $t\in\mathbb L$ it holds that
$\theta(c(t),\mathsf z(t))=\blockparen{B(t),n(t)}$ and $\mathsf r(t)=\abs{\mathsf z(t)}$;
the fact that for all $W'\in\mathfrak T$ there exists $D'\in\mathcal D$ such that
$D'\cap\mathbb L\subseteq c^{-1}(W')$}{
that $c|_{\mathbf V}\in C(\mathbf V,W_4)$, that $\mathsf r|_{\mathbf V}\in C(\mathbf V,[0,1])$,
that for all $W'\in\mathfrak T$ it holds that $c^{-1}(W')\cup(J\backslash\mathbf V)\in\mathcal D$,
and that for all $t\in\mathbf V$ with $\mathsf r(t)\in \mathbb A$ it holds that
\begin{equation}\llabel{eq:return-leg-slice}
 Q(t)=\zeta(c(t),\mathsf r(t))\qquad\text{and}\qquad3/8<u(t)\le1\dott
\end{equation}}
\argument{\cref{eq:return-components,eq:return-component-data,eq:return-component-arc};
the fact that $\mathfrak O\subseteq \mathbb O_3\subseteq \mathbb O_1\subseteq \mathsf O_{\mathfrak c}$;
the fact that $\mathbf T=Q^{-1}(\mathfrak O)\cap\omega^{-1}(\mathcal A_{\mathfrak c})$;
the fact that $\mathfrak O\in\mathcal T$;
the fact that for all $i\in\mathbf I$ it holds that $\mathbb I_{\mathfrak c,i}\in\mathfrak G(\mathsf O_{\mathfrak c})$}{
that for all $i\in\mathbf I$, $y\in\mathfrak O$ it holds that
$\mathbb I_{\mathfrak c,i}|_{\mathfrak O}\in\mathfrak G(\mathfrak O)$ and $\mathbb I_{\mathfrak c,i}(y)\subseteq\mathcal L_{\mathfrak c,y}$
and that for every nonempty interval $J'\subseteq\mathbf T$ there exists $i\in\mathbf I$ such that for all $t\in J'$
it holds that $\mathfrak e(t)\in \mathbb I_{\mathfrak c,i}(Q(t))$\dott}
\argument{\cref{nri:legs,eq:return-excursion,eq:return-cross,eq:return-low,eq:return-high,eq:return-time-radius,eq:return-leg-slice};
\cref{eq:return-component-data,eq:return-gap};
the fact that $\mathfrak O\in\mathcal T$; the fact that $W_4\in\mathfrak T$;
the fact that $\mathfrak O$ and $W_4$ are open;
the fact that $\mathbb U_0\subseteq Q^{-1}(\mathfrak O)$;
the fact that $\mathbf V=\mathbb L\cap\mathfrak J\cap G$; the fact that $\mathbf T=Q^{-1}(\mathfrak O)\cap\omega^{-1}(\mathcal A_{\mathfrak c})$;
the fact that $G\cap u^{-1}([1/8,1])\subseteq\mathbf V$;
the fact that $c|_{\mathbf V}\in C(\mathbf V,W_4)$; the fact that $\mathsf r|_{\mathbf V}\in C(\mathbf V,[0,1])$;
the fact that for all $W'\in\mathfrak T$ it holds that $c^{-1}(W')\cup(J\backslash\mathbf V)\in\mathcal D$;
the fact that $\zeta|_{W_4\times \mathbb A}$, $E_1$, and $E_2$ are continuous and definable;
the fact that for all $i\in\mathbf I$, $y\in\mathfrak O$ it holds that
$\mathbb I_{\mathfrak c,i}|_{\mathfrak O}\in\mathfrak G(\mathfrak O)$ and $\mathbb I_{\mathfrak c,i}(y)\subseteq\mathcal L_{\mathfrak c,y}$;
the fact that for every nonempty interval $J'\subseteq\mathbf T$ there exists $i\in\mathbf I$ such that for all $t\in J'$
it holds that $\mathfrak e(t)\in \mathbb I_{\mathfrak c,i}(Q(t))$;
the fact that $1/4+1/16<1/2$}{
that there exist $i_*\in\mathbf I$ and an open $W_5\in\mathfrak T'$ with $W_5\subseteq W_4$ such that
for all $\xi\in W_5$, $R\in \mathbb A$ it holds that
\begin{equation}\llabel{eq:return-covered}
 \zeta(\xi,R)\in\mathfrak O\qquad\text{and}\qquad
 [E_1(\xi),E_2(\xi)]\subseteq \mathbb I_{\mathfrak c,i_*}(\zeta(\xi,R))\subseteq\mathcal L_{\mathfrak c,\zeta(\xi,R)}\dott
\end{equation}}
\argument{\cref{eq:return-covered,eq:return-slice,eq:return-root-id,eq:return-disk-range};
the fact that for all $R\in \mathbb A$, $z\in K$ it holds that $Rz\in\mathbb K$;
the fact that for all $y=\blockparen{\xi,t}\in\mathfrak O$, $z\in\mathcal B_{\mathfrak c,y}$ it holds that
$\Phi(\xi,tz)\in\Omega$ and $f(y,z)=F_{\rm phys}(\Phi(\xi,tz))$;
the fact that for all $y\in\mathfrak O$ it holds that
$\mathcal L_{\mathfrak c,y}=\blockset{f(y,z)\colon z\in\mathcal B_{\mathfrak c,y}}$}{
that for all $\xi\in W_5$, $R\in \mathbb A$ it holds that
\begin{equation}\llabel{eq:return-attained}
 \zeta(\xi,R)\in\mathfrak O\qquad\text{and}\qquad
 [E_1(\xi),E_2(\xi)]\subseteq\mathcal L_{\mathfrak c,\zeta(\xi,R)}\subseteq\mathcal E_\xi\dott
\end{equation}}

In the following let $\mathsf I'=\blockset{\iota=\blockparen{\nu,i}\in\mathsf I\colon\nu=\mathfrak c}$,
for every $\xi\in W_5$ let $\mathbf E_\xi=(E_1(\xi),E_2(\xi))$, let
\begin{equation}\llabel{eq:return-interior}
 \mathbf U_\xi=\blockset[\bigg]{\blockparen{R,E}\in(1/2,1)\times \mathbf E_\xi\colon
 E\in\bigcup_{\iota\in\mathsf I'}F_\iota(\zeta(\xi,R),(0,\varrho))},
\end{equation}
let $\Upsilon_\xi\colon\mathbf U_\xi\to(0,\varrho)$ satisfy for all $\blockparen{R,E}\in\mathbf U_\xi$ that
$\Upsilon_\xi(R,E)=S_{\mathfrak c}(\zeta(\xi,R),E)$, and let
\begin{equation}\llabel{eq:return-bad-radius}
 \mathbf A_\xi=\blockset[\Bigg]{R\in \mathbb A\colon
 \begin{gathered}
 \nexists\,E\in\blockset{t\in \mathbf E_\xi\colon\blockparen{R,t}\in\mathbf U_\xi}\colon\\
 (\partial_E\Upsilon_\xi(R,E)\le\gamma\mathsf h(\xi,E))
 \land(\abs{\partial_R\Upsilon_\xi(R,E)}\le\gamma)
 \end{gathered}}\ifnocf.
\end{equation}
\cfload[.]
\argument{\cref{eq:return-bands,eq:return-interior,eq:return-cap-inverse,eq:return-inverse-gradient,eq:return-attained};
the inverse function theorem; the chain rule; the fact that $\mathfrak j_{\mathfrak c}\le\mathsf n$;
the fact that for all $\xi\in W_5$ it holds that $E_1(\xi)<E_2(\xi)$}{
that $1\le\#\mathsf I'\le\mathsf n$, that for all $\xi\in W_5$ it holds that
$\mathbf U_\xi$ is open and definable and that $\Upsilon_\xi\in C^1(\mathbf U_\xi,(0,\varrho))$,
that for all $\xi\in W_5$, $R\in(1/2,1)$ it holds that
$\#\blockset{E\in \mathbf E_\xi\colon\blockparen{R,E}\notin\mathbf U_\xi}<\infty$,
and that for all $\xi\in W_5$, $\blockparen{R,E}\in\mathbf U_\xi$, $\iota\in\mathsf I'$, $s\in(0,\varrho)$,
$y\in\mathfrak O$ with $y=\zeta(\xi,R)$ and $F_\iota(y,s)=E$ it holds that
\begin{equation}\llabel{eq:return-two-derivatives}
 \Upsilon_\xi(R,E)=s,\quad
 \partial_E\Upsilon_\xi(R,E)=(\partial_s F_\iota(y,s))^{-1},
 \quad\text{and}\quad
 \partial_R\Upsilon_\xi(R,E)=-\frac{D_y F_\iota(y,s)\partial_R\zeta(\xi,R)}{\partial_s F_\iota(y,s)}\dott
\end{equation}}
\argument{\cref{eq:return-radial-count,eq:return-root-id,eq:return-interior,eq:return-two-derivatives};
the inverse function theorem; the fact that $\#\mathsf I'\le\mathsf n$}{
that for all $\xi\in W_5$, $R\in(1/2,1)$, $E\in \mathbf E_\xi$, $s\in(0,\varrho)$ it holds that
\begin{equation}\llabel{eq:return-count-E}
 \#\blockset{t\in \mathbf E_\xi\colon(\blockparen{R,t}\in\mathbf U_\xi)\land(\Upsilon_\xi(R,t)=s)}\le\mathsf n
\end{equation}
\begin{equation}\llabel{eq:return-count-R}
 \text{and}\quad
 \#\blockset{v\in(1/2,1)\colon
 (\blockparen{v,E}\in\mathbf U_\xi)\land(\Upsilon_\xi(v,E)=s)\land(\partial_R\Upsilon_\xi(v,E)\ne0)}\le\mathfrak n\dott
\end{equation}}
\argument{\cref{nri:centralmeasure,eq:return-count-E,eq:return-count-R,eq:return-two-derivatives,eq:return-gap,eq:return-bad-radius,eq:return-radius};
the fact that for all $\xi\in W_5$ it holds that $\mathsf h(\xi,\cdot)$ is integrable;
the fact that $\mathsf h$ is definable;
the fact that for all $\xi\in W_5$, $R\in(1/2,1)$ it holds that
$\#\blockset{E\in \mathbf E_\xi\colon\blockparen{R,E}\notin\mathbf U_\xi}<\infty$;
the fact that $\mathcal L^1(\blockset{1/2,1})=0$}{
that for all $\xi\in W_5$ it holds that $\mathcal L^1(\mathbf A_\xi)\le(128\mathsf n+\mathfrak n)\varrho/\gamma<1/25$\dott}
\argument{\cref{eq:return-work-rows,eq:return-two-derivatives,eq:return-bad-radius,eq:return-interior};
the fact that $\mathsf I'\subseteq\mathsf I$;
the fact that for all $\iota\in\mathsf I'$, $y\in O$, $s\in(0,\varrho)$ it holds that $\partial_s F_\iota(y,s)>0$;
the fact that $\mathfrak T'$ is a complete open family on $U'$;
the fact that $\mathbb Y,W_5\in\mathfrak T'$; the fact that $\mathfrak B\subseteq O$}{
that there exists an open $W_6\in\mathfrak T'$ with $W_6\subseteq W_5\cap\mathbb Y$ such that for all
$\xi\in W_6$, $R\in \mathbb A\backslash\mathbf A_\xi$, $y\in\mathfrak B$ with $y=\zeta(\xi,R)$
there exist $\iota\in\mathsf I'$, $\varsigma\in(0,\varrho)$ such that
\begin{equation}\llabel{eq:return-middle}
 E_1(\xi)<F_\iota(y,\varsigma)<E_2(\xi)
 \qquad\text{and}\qquad
 \max_{i\in I}\abs{\phi_{\iota,i}(y,\varsigma)}<b\dott
\end{equation}}

In the following for every $\iota\in\mathsf I'$, $i\in I$ let
$\mathbf F_{\iota,i}\colon y_0^{-1}(O)\times(0,\varrho)\to\R$ satisfy for all
$\blockparen{\xi,v}\in y_0^{-1}(O)$, $s\in(0,\varrho)$ that
$\mathbf F_{\iota,i}(\xi,v,s)=\phi_{\iota,i}(y_0(\xi,v),s)$ \cfload.
\argument{\cref{eq:return-rows,eq:return-row-family,eq:return-inverse-gradient};
the fact that for all $y=\blockparen{\xi,t}\in O$ it holds that $\mathsf L(y)=\mathsf E(\xi)\mathsf P_y$;
the chain rule}{
that for all $\iota\in\mathsf I'$, $i\in I$, $\blockparen{\xi,v}\in y_0^{-1}(O)$, $s\in(0,\varrho)$,
$E\in\R$, $z'\in\R^{1\times\ell}$ with $E=F_\iota(y_0(\xi,v),s)$ and $z'=(\mathsf E(\xi))_{i,\cdot}$
it holds that
\begin{equation}\llabel{eq:return-row-identities}
 S_{\mathfrak c}(y_0(\xi,v),E)=s
 \quad\text{and}\quad
 \mathbf F_{\iota,i}(\xi,v,s)=\boldsymbol{\Psi}_{\mathfrak c,\mathfrak a(\xi),\xi,z'}(v,E)\dott
\end{equation}}
\argument{\cref{eq:return-level-count,eq:return-row-identities,eq:return-band-tangent};
the fact that for all $\iota\in\mathsf I'$, $i\in I$, $\xi\in W_2$, $v\in \mathbb V$, $s\in(0,\varrho)$
it holds that
$\det D_{v,s}\blockparen{s,\mathbf F_{\iota,i}(\xi,v,s)}=-\partial_v \mathbf F_{\iota,i}(\xi,v,s)$;
the chain rule; the multiplicativity of the determinant}{
that for all $\iota\in\mathsf I'$, $i\in I$, $\xi\in W_2$, $s\in(0,\varrho)$, $\lambda\in(b,2b)$ it holds that
\begin{equation}\llabel{eq:return-regular-count}
 \#\blockset{v\in \mathbb V\colon(\abs{\mathbf F_{\iota,i}(\xi,v,s)}=\lambda)\land(\partial_v \mathbf F_{\iota,i}(\xi,v,s)\ne0)}
 \le\mathfrak n\dott
\end{equation}}
In the following for every $\xi\in W_2$ let
\begin{equation}\llabel{eq:return-regular-set}
 \mathbf B_\xi=\blockset[\Bigg]{v\in \mathbb V\colon
 \begin{gathered}
 \forall\,\lambda\in(b,2b)\ \exists\,\blockparen{\iota,i,s}\in\mathsf I'\times I\times(0,\varrho)\colon\\
 (\abs{\mathbf F_{\iota,i}(\xi,v,s)}=\lambda)\land\blockparen[\bigg]{\begin{gathered}
 (\abs{\partial_s \mathbf F_{\iota,i}(\xi,v,s)}<\mathfrak l)\\
 {}\lor(v\mathfrak a(\xi)\blockabs{D_y\phi_{\iota,i}(y_0(\xi,v),s)}_{y_0(\xi,v),*}
 >\tau\abs{\partial_s \mathbf F_{\iota,i}(\xi,v,s)})
 \end{gathered}}
 \end{gathered}}\ifnocf.
\end{equation}
\cfload[.]
\argument{\cref{nri:height,eq:return-regular-count,eq:return-regular-set,eq:return-radius,eq:return-width-domain,eq:return-rows};
the fact that $1\le\#\mathsf I'\le\mathsf n$;
the fact that $\# I=\ell$; the fact that $y_0(W_2\times \mathbb V)\subseteq O$;
the fact that for all $\iota\in\mathsf I'$, $i\in I$ it holds that $\phi_{\iota,i}$ is definable and continuously differentiable;
\cref{eq:exterior-chart}; the fact that for all $\xi\in U$ it holds that $\norm{(g(\xi))^{-1}}\le H$}{
that there exists an open $W_7\in\mathfrak T'$ with $W_7\subseteq W_2$ such that for all $\xi\in W_7$ it holds that
$\mathcal L^1(\mathbf B_\xi)\le2\ell\mathsf n(\mathfrak l+4\mathfrak n/\tau)\varrho/b<1/25$\dott}

\argument{\cref{eq:return-inverted,eq:return-slice,eq:return-unit};
the fact that $\zeta$ is injective and definable;
the fact that $\mathbb V\subseteq(1/2,1)$; the fact that $W_6,W_7\in\mathfrak T'$}{
that there exist an open $W_8\in\mathfrak T'$ and a definable
$\blockparen{\mathsf c,\mathsf v}\colon W_8\times \mathbb V\to W_6\times \mathbb A$ with $W_8\subseteq W_7$
and $\blockparen{\mathsf v(\xi,v)-v}_{\blockparen{\xi,v}\in W_8\times \mathbb V}=o_{\mathfrak T'}(1)$
such that for all $\xi\in W_8$, $v\in \mathbb V$, $z\in K$ it holds that
\begin{equation}\llabel{eq:return-independent}
 \zeta(\mathsf c(\xi,v),\mathsf v(\xi,v))=y_0(\xi,v)
 \qquad\text{and}\qquad
 \theta(\mathsf c(\xi,v),\mathsf v(\xi,v)z)=\blockparen{\xi,v\mathfrak a(\xi)z}\dott
\end{equation}}
In the following let $\mathbf S=\blockset{-1,0,1}^{\mathcal G}$,
for every $i\in\blockset{1,2}$ let $\varepsilon_i=(-1)^{i+1}$,
let $\mathfrak d\colon\mathfrak S\cap(O\times K)\to\R$ satisfy for all
$\blockparen{y,z}\in\mathfrak S\cap(O\times K)$ that $\mathfrak d(y,z)=D\mathsf u(y)Y(y,z)$,
and for every $i\in\blockset{1,2}$, $\mathfrak s\in\mathbf S$ let
\begin{equation}\llabel{nri:witness}
 \mathbf P_{i,\mathfrak s}=\blockset[\Bigg]{\blockparen{\xi,v}\in W_8\times \mathbb V\colon
 \begin{gathered}
 \exists\,y\in O\ \exists\,z\in\mathcal B_{\mathfrak c,y}\colon
 (y=y_0(\xi,v))\land(\varepsilon_i\mathfrak d(y,z)>0)\\
 {}\land(\abs{Z(y,z)}\le\abs{\mathfrak d(y,z)})
 \land(\varepsilon_i(f(y,z)-E_i(\mathsf c(\xi,v)))<0)\\
 {}\land(\forall\,G'\in\mathcal G\colon\operatorname{sgn}(f(y,z)-G'(y))=\mathfrak s(G'))
 \end{gathered}}\ifnocf.
\end{equation}
\cfload[.]
\argument{\cref{lem:return-cuts,eq:return-independent,eq:return-bad-radius,eq:return-regular-set,nri:witness,eq:return-graphs};
the fact that $\mathfrak T'$ is a complete open family on $U'$;
the fact that $W_6$ and $W_8$ are open; the fact that $W_6,W_8\in\mathfrak T'$;
the fact that $W_6\subseteq W_5$; the fact that $\#\mathcal G<\infty$;
the fact that for all $G'\in\mathcal G$ it holds that $G'$ is definable;
the fact that $\mathsf h$, $\mathsf c$, $\mathsf v$, $E_1$, and $E_2$ are definable;
the fact that for all $\xi\in W_5$ it holds that $\mathcal L^1(\mathbf A_\xi)<1/25$;
the fact that for all $\xi\in W_8$ it holds that $\mathcal L^1(\mathbf B_\xi)<1/25$;
the fact that $\blockparen{\mathsf v(\xi,v)-v}_{\blockparen{\xi,v}\in W_8\times \mathbb V}=o_{\mathfrak T'}(1)$}{
that there exist an open $W_9\in\mathfrak T'$ and a compact definable $\Delta\subseteq \mathbb V$
with $W_9\subseteq W_6\cap W_8$ and $\mathcal L^1(\Delta)>3/20$
such that for all $\xi,\xi',\xi''\in W_9$, $v\in\Delta$, $i\in\blockset{1,2}$, $\mathfrak s\in\mathbf S$ it holds that
\begin{equation}\llabel{eq:return-retained}
 \mathsf v(\xi,v)\notin\mathbf A_{\xi''},\qquad v\notin\mathbf B_\xi,\qquad\text{and}\qquad
 \mathbf 1_{\mathbf P_{i,\mathfrak s}}(\xi,v)=\mathbf 1_{\mathbf P_{i,\mathfrak s}}(\xi',v)\dott
\end{equation}}
\argument{\cref{eq:return-inverted,eq:return-independent};
the fact that $W_9\in\mathfrak T'$; the fact that $W_9\subseteq W_8$; the fact that $\theta$ is injective}{
that there exists $\xi_*\in W_9$ such that for all $v\in \mathbb V$ it holds that $\mathsf c(\xi_*,v)\in W_9$\dott}
\argument{\cref{eq:return-excursion,eq:return-cross,eq:return-low,eq:return-high,eq:return-variation};
the fact that $B^{-1}(W_9)\in\mathcal D$}{
that there exist $t_1,t_2,t_3,t_4\in G\cap\mathbb L$ with $t_1<t_2\le t_3<t_4$,
$[t_1,t_4]\subseteq B^{-1}(W_9)\cap \mathbb U_0\cap\omega^{-1}(\mathcal A_{\mathfrak c})$,
$[t_1,t_2]\cup[t_3,t_4]\subseteq G\cap\mathbb L$,
$u(t_1)=u(t_4)=1/4$, and $u(t_2)=u(t_3)=1$ such that
\begin{equation}\llabel{eq:return-actual-arcs}
 \int_{t_1}^{t_4}\abs{\omega'(\theta')}\dd\theta'<\varrho/4,\qquad
 \forall\,t\in[t_1,t_2]\cap u^{-1}(\mathbb V)\colon\mathfrak e(t)<E_1(c(t)),
\end{equation}
\begin{equation}\llabel{eq:return-incoming}
 \text{and}\qquad\forall\,t\in[t_3,t_4]\cap u^{-1}(\mathbb V)\colon\mathfrak e(t)>E_2(c(t))\dott
\end{equation}}
In the following let $\mathbb T_1=[t_1,t_2]$, let $\mathbb T_2=[t_3,t_4]$,
and let
\begin{equation}\llabel{eq:return-discard}
 D'=\blockset{t\in \mathbb T_1\cup\mathbb T_2\colon(u'(t)=0)\lor(\abs{\omega'(t)}>\abs{u'(t)})}\ifnocf.
\end{equation}
\cfload[.]
\argument{\cref{eq:return-actual-arcs,eq:return-discard};
the one-dimensional area formula;
\cref{lem:sphere-field.it:sphere-path} of \cref{lem:sphere-field};
the fact that $[t_1,t_4]\subseteq\mathfrak J\cap B^{-1}(W_9)$;
the fact that $\mathfrak a|_{U'}\in C^3(U',(0,\infty))$;
the fact that $\varrho<1/25$; the fact that $\mathcal L^1(\Delta)>3/20$}{
that $\mathcal L^1(u(D'))\le\int_{D'}\abs{u'(t)}\dd t\le\int_{t_1}^{t_4}\abs{\omega'(t)}\dd t<\mathcal L^1(\Delta)$
and that there exists $v_*\in\Delta\backslash u(D')$ such that $1/4<v_*<1$\dott}
\argument{the intermediate value theorem; the extreme value theorem;
the fact that $u(t_1)=u(t_4)=1/4$; the fact that $u(t_2)=u(t_3)=1$;
the fact that $v_*\in\Delta\backslash u(D')$; \cref{eq:return-discard};
the fact that $u|_{[t_1,t_4]}\in C^1([t_1,t_4],\R)$}{
that for all $i\in\blockset{1,2}$ there exists $\mathbf t_i\in \mathbb T_i$ with
$\mathbf t_i=\min(\mathbb T_i\cap u^{-1}(\blockset{v_*}))$ such that
\begin{equation}\llabel{eq:return-contacts}
 u(\mathbf t_i)=v_*,\qquad
 \varepsilon_i u'(\mathbf t_i)>0,\qquad\text{and}\qquad
 \abs{\omega'(\mathbf t_i)}\le\abs{u'(\mathbf t_i)}\dott
\end{equation}}
In the following for every $i\in\blockset{1,2}$ let $\mathbf s_i\colon\mathcal G\to\blockset{-1,0,1}$
satisfy for all $G'\in\mathcal G$ that
$\mathbf s_i(G')=\operatorname{sgn}(\mathfrak e(\mathbf t_i)-G'(Q(\mathbf t_i)))$ \cfload.
\argument{\cref{eq:return-contacts,eq:return-actual-arcs,eq:return-incoming,eq:return-independent,nri:witness};
\cref{lem:sphere-field.it:sphere-path} of \cref{lem:sphere-field}; the chain rule;
the fact that $[t_1,t_4]\subseteq B^{-1}(W_9)\cap \mathbb U_0\cap\omega^{-1}(\mathcal A_{\mathfrak c})$;
the fact that $u|_{[t_1,t_4]}=\mathsf u\circ Q|_{[t_1,t_4]}$;
the fact that $\theta$ is injective}{
that $\mathbf t_1<\mathbf t_2$ and that for all $i\in\blockset{1,2}$ it holds that
$c(\mathbf t_i)=\mathsf c(B(\mathbf t_i),v_*)$ and $\blockparen{B(\mathbf t_i),v_*}\in\mathbf P_{i,\mathbf s_i}$\dott}
In the following let $y_*=y_0(\xi_*,v_*)$ and let $\xi'_*=\mathsf c(\xi_*,v_*)$ \cfload.
\argument{\cref{eq:return-retained,nri:witness}; the fact that $v_*\in\Delta$;
the fact that $\xi_*\in W_9$;
the fact that for all $i\in\blockset{1,2}$ it holds that $B(\mathbf t_i)\in W_9$ and
$\blockparen{B(\mathbf t_i),v_*}\in\mathbf P_{i,\mathbf s_i}$}{
that for all $i\in\blockset{1,2}$ there exists $z_i\in\mathcal B_{\mathfrak c,y_*}$ such that
\begin{equation}\llabel{eq:return-witnesses}
 \abs{Z(y_*,z_i)}\le\abs{D\mathsf u(y_*)Y(y_*,z_i)},\qquad
 \varepsilon_i(f(y_*,z_i)-E_i(\xi'_*))<0,
\end{equation}
\begin{equation}\llabel{eq:return-signs}
 \text{and}\quad\forall\,G'\in\mathcal G\colon
 \operatorname{sgn}(f(y_*,z_i)-G'(y_*))=\operatorname{sgn}(\mathfrak e(\mathbf t_i)-G'(Q(\mathbf t_i)))\dott
\end{equation}}
\argument{\cref{eq:return-middle,eq:return-retained,eq:return-independent,eq:return-witnesses,eq:return-regular-set};
the fact that $v_*\in\Delta$; the fact that $\xi_*,\xi'_*\in W_9$;
the fact that $y_*=\zeta(\xi'_*,\mathsf v(\xi_*,v_*))\in\mathfrak B$}{
that there exist $\iota\in\mathsf I'$, $\varsigma\in(0,\varrho)$, $\lambda\in(b,2b)$
with $f(y_*,z_1)<F_\iota(y_*,\varsigma)<f(y_*,z_2)$ and
$\max_{i\in I}\abs{\phi_{\iota,i}(y_*,\varsigma)}<b$
such that for all $s\in(0,\varrho)$, $i\in I$ with $\abs{\phi_{\iota,i}(y_*,s)}=\lambda$ it holds that
\begin{equation}\llabel{eq:return-height}
 \abs{\partial_s\phi_{\iota,i}(y_*,s)}\ge\mathfrak l
 \quad\text{and}\quad
 a(y_*)\blockabs{D_y\phi_{\iota,i}(y_*,s)}_{y_*,*}\le\tau\abs{\partial_s\phi_{\iota,i}(y_*,s)}\dott
\end{equation}}
In the following let $\mathsf g\colon U'\times(0,\infty)\to\R$ satisfy for all $y\in U'\times(0,\infty)$ that
$\mathsf g(y)=(1+(\mathsf u(y))^2)^{-1/2}\mathsf u(y)$ \cfload.
\argument{\cref{eq:return-input,eq:return-pay}; the fact that $\mathfrak B\subseteq O\subseteq O'$;
the fact that for all $y\in O'$ it holds that $\boldsymbol{\chi}_{\mathsf p}(y)=\mathsf g(y)$;
the fact that $O'$ is open}{
that for all $y\in\mathfrak B$, $v\in\R^\ell$ it holds that
\begin{equation}\llabel{eq:return-sharp}
 a(y)\max\blockset[\bigg]{\abs{D\mathsf g(y)v},\max_{i\in\N\cap[1,\mathfrak p]}\abs{Dj_i(y)v}}
 \le\kappa\abs{\mathsf L(y)v}\dott
\end{equation}}
\argument{\cref{eq:return-sharp,eq:return-control-cover,eq:return-controls};
the chain rule; the fact that $\kappa=16\ell^{1/2}$; the fact that $\Lambda=\max\blockset{8,H,\mathsf k,2k,3\kappa}$;
the fact that $\mathfrak B\subseteq O\subseteq\mathfrak O$;
the fact that for all $y\in O$ it holds that $\boldsymbol{\chi}_{\mathsf p}(y)=(1+(\mathsf u(y))^2)^{-1/2}\mathsf u(y)$}{
that for all $y\in\mathfrak B$, $v\in\R^\ell$ it holds that
\begin{equation}\llabel{eq:return-projection}
 a(y)\max\blockset{\abs{D\mathsf u(y)v},\max_{i\in\N\cap[1,\mathfrak p]}\abs{Dj_i(y)v}}
 \le3\kappa\abs{\mathsf L(y)v}\le\Lambda\abs{\mathsf L(y)v}\dott
\end{equation}}
In the following let $\mathbb G=\blockset{\mathbf b_{\iota,\varpi}|_{\mathbb O_3}\colon\varpi\in\mathsf J}
\cup\blockset{\mathsf G_{\iota,\alpha}\colon\alpha\in\mathfrak H}$,
let $\mathbb J = Q^{-1}(\mathfrak O)\cap\omega^{-1}(\mathcal A_{\mathfrak c})$, and let
\begin{equation}\llabel{eq:return-forbidden}
 \mathcal Q=\blockset[\Bigg]{\blockparen{\tau_1,\tau_2}\in(\mathbb J)^2\colon
 \begin{gathered}
 (\tau_1<\tau_2)\land([\tau_1,\tau_2]\subseteq\mathbb J)\\
 {}\land\blockparen[\bigg]{\begin{gathered}
 \forall\,G'\in\mathbb G\ \forall\,i\in\blockset{1,2}\colon\\
 \operatorname{sgn}(\mathfrak e(\tau_i)-G'(Q(\tau_i)))
 =\operatorname{sgn}(f(y_*,z_i)-G'(y_*))
 \end{gathered}}
 \end{gathered}}\ifnocf.
\end{equation}
\cfload[.]
\argument{\cref{eq:return-forbidden,eq:return-signs,eq:return-graphs};
the fact that $\mathbb G\subseteq\mathcal G$;
the fact that $\mathbf t_1<\mathbf t_2$; the fact that $[\mathbf t_1,\mathbf t_2]\subseteq\mathbb J$}{
that $\blockparen{\mathbf t_1,\mathbf t_2}\in\mathcal Q$\dott}
\argument{\cref{nri:separator,eq:return-height,eq:return-forbidden,eq:return-witnesses};
\cref{eq:return-sharp,eq:return-control-cover,eq:return-pair,eq:return-pair-projected};
\cref{eq:return-selected-closure,eq:return-minimum,eq:return-band-image,eq:return-band-positions};
\cref{eq:return-boundaries,eq:return-positive,eq:return-hessian,eq:return-graphs,eq:return-decisions};
\cref{eq:return-input,eq:return-lift,eq:return-controls,eq:return-projection,eq:return-field-error,eq:return-connection};
\cref{eq:return-normalization,eq:return-band-chain,eq:return-band-tangent,eq:return-band-end,eq:return-rows};
the fact that $\tau+2b(\mathfrak K+1)/\mathfrak l<\vartheta$;
the fact that $b=\Lambda^{-16}$; the fact that $\iota\in\mathsf I'$;
the fact that $\mathfrak B\subseteq O\subseteq\mathfrak O\subseteq\mathbb O_3$;
the fact that for all $y\in\mathbb O_3$, $s\in(0,\varrho)$ it holds that
$\mathsf W_\iota(y,s)=(\bar g(y))^{-1}\nabla_y F_\iota(y,s)$;
the fact that $y_*\in\mathfrak B$; the fact that $3\kappa\le\Lambda$;
the fact that $f(y_*,z_1)<F_\iota(y_*,\varsigma)<f(y_*,z_2)$;
the fact that $\max_{i\in I}\abs{\phi_{\iota,i}(y_*,\varsigma)}<b$}{
that $\mathcal Q=\emptyset$\dott}
\argument{the assumption that $\mathcal W\ne\emptyset$;
the fact that $\blockparen{\mathbf t_1,\mathbf t_2}\in\mathcal Q$; the fact that $\mathcal Q=\emptyset$}{
that $\mathcal W=\emptyset$\dott}
\end{aproof}

\cfclear\cfconsiderloaded{nri:block}\def\blockresult{nri:block}
\begin{aproof}
Throughout this proof let $I=\N\cap[1,d]$, let
\begin{equation}\llabel{eq:return-ranks}
 \mathfrak I=\blockset{j\in I\colon x\text{ has the block bound }\mathcal I_j\text{ in }\mathcal S},
\end{equation}
and assume $I\backslash\mathfrak I\ne\emptyset$\cfadd{def:rank-bound} \cfload.
In the following let $j=\min(I\backslash\mathfrak I)$ and let $\ell=d-j$ \cfload.
\argument{\cref{cor:start,eq:return-ranks}; the fact that $j=\min(I\backslash\mathfrak I)$;
the fact that $I=\N\cap[1,d]$; the fact that $\ell=d-j$}{
that $1\in\mathfrak I$, that $2\le j\le d$, that $\ell\in\N\cup\blockset{0}$,
and that for all $i\in\N$ with $i<j$ it holds that $x$ has the block bound $\mathcal I_i$ in $\mathcal S$\dott}
\argument{the fact that $j\in I\backslash\mathfrak I$; the fact that $d=\ell+j$;
the fact that for all $c,r\in\N$, all $Y\subseteq\R^d$, all $D\subseteq J$,
and all $\blockparen{t_i}_{i=1}^r\in\chains_r(x,Y,D)$ with $c\le r$ it holds that
$\blockparen{t_i}_{i=1}^c\in\chains_c(x,Y,D)$}{
that there exist $\mathcal G\subseteq\Power{J}$,
a definable $\mathfrak A\subseteq\R^d$, a definable $\mathfrak E\subseteq\R^\ell$,
a bounded injective definable $\Gamma\colon\mathfrak E\to\R^d$,
$\pi\colon J\to\mathfrak E$, and $\zeta\colon J\to[0,\infty)$
such that $\Gamma^{-1}$ is Lipschitz continuous,
that $\pi$ has complete open type on $\mathcal G$,
that $\zeta$ has clearance over $\pi$ on $\mathcal G$,
that $\zeta\filterto{\mathcal G}0$,
that $\mathcal G$ is a time filter on $J$ with unbounded alternation for $\mathfrak A$ along $x$,
and that
\begin{equation}\llabel{eq:return-reference}
 \blockset{t\in J\colon\abs{x(t)-\Gamma(\pi(t))}\le\zeta(t)}\in\mathcal G%
 \cfadd{def:unbounded}\cfadd{def:base}\cfadd{def:filter}\cfadd{definition:definable-function}\dott
\end{equation}}
In the following let $p=3$ and let
\begin{equation}\llabel{eq:return-extensions}
 \mathfrak T=\blockset[\bigg]{\mathcal H\in\Power{\Power{J}}\colon
 \begin{gathered}
 \mathcal H\text{ is a time filter on }J\text{ with unbounded alternation}\\
 \text{for }\mathfrak A\text{ along }x
 \end{gathered}}\ifnocf.
\end{equation}
\cfload[.]
\argument{\cref{eq:return-reference,eq:return-extensions,nri:s2:blocks};
the fact that $d=\ell+j$; the fact that $j\ge2$; the fact that $p=3\in\N\cap[3,\infty)$;
the fact that $\mathcal G\in\mathfrak T$;
the fact that $\mathfrak A$ and $\mathfrak E$ are definable;
the fact that $\Gamma$ is bounded, injective, and definable;
the fact that $\Gamma^{-1}$ is Lipschitz continuous;
the fact that $\pi$ has complete open type on $\mathcal G$;
the fact that $\zeta$ has clearance over $\pi$ on $\mathcal G$;
the fact that $\zeta\filterto{\mathcal G}0$;
the fact that for all $i\in\N$ with $i<j$ it holds that $x$ has the block bound $\mathcal I_i$ in $\mathcal S$;
the fact that for all $S\in\mathrm O(d)$ it holds that $(Sx)^{-1}(S\mathfrak A)=x^{-1}(\mathfrak A)$}{
that there exist $\mathcal D\in\mathfrak T$, $R\in\mathrm O(d)$, $H\in[1,\infty)$, $\eta\in(0,1)$,
an open definable $U\subseteq\R^\ell$, an open definable $T\subseteq U\times\R^j$,
an open definable $V\subseteq\R^d$, a definable Lipschitz continuous $h\in C^4(U,\R^j)$,
a definable $P\in C^4(U,\mathbb B)$, a definable $N\in C^3(U,\R^{d\times j})$,
a definable bijective $\Phi\in C^3(T,V)$, a definable $M\in C^3(U,\R^{d\times d})$,
a definable $g\colon U\to\R^{\ell\times\ell}$, a definable $\delta\colon U\to(0,1]$,
and $\mathcal J\in\mathcal D$, $\blockparen{B,n}\in C^1(\mathcal J,T)$
with $\mathcal J=(Rx)^{-1}(V)$, $\blockparen{B,n}=\Phi^{-1}\circ(Rx)|_{\mathcal J}$,
$\Phi^{-1}\in C^3(V,T)$, and $(\ell>0)\implies(0\notin U)$ such that
$B$ has complete open type on $\mathcal D$,
that $\abs n$ has clearance over $B$ on $\mathcal D$,
that $\blockparen{B,n}\filterto{\mathcal D}\blockparen{0,0}$,
that $n^{-1}(\blockset{0})\notin\mathcal D$,
that $n$ has no limiting direction along $\mathcal D$\cfadd{def:graph-direction}\cfadd{def:quotient},
that $\blockset{\mathcal H\in\mathfrak T\colon\mathcal D\subseteq\mathcal H}=\blockset{\mathcal D}$,
that
\begin{equation}\llabel{eq:return-graph}
 \forall\,u\in U\colon(P(u)=\blockparen{u,h(u)})\land(M(u)=R\mathsf M(R^{\mathsf T}P(u))R^{\mathsf T}),
\end{equation}
that
\begin{equation}\llabel{eq:return-frame}
 \forall\,u\in U\colon
 \blockparen{DP(u),N(u)}^{\mathsf T}M(u)\blockparen{DP(u),N(u)}
 =\operatorname{diag}(g(u),\mathrm{Id}_j),
\end{equation}
that
\begin{equation}\llabel{eq:return-distance}
 \forall\,u\in U\colon\delta(u)=\inf(\blockset{1}\cup\blockset{\abs{u-z}\colon z\in\R^\ell\backslash U}),
\end{equation}
that
\begin{equation}\llabel{eq:return-chart-bounds}
 \forall\,u\in U\colon\norm{g(u)}+\norm{(g(u))^{-1}}+
 \delta(u)\blockparen{\norm{D^2P(u)}+\norm{DN(u)}}\le H,
\end{equation}
that $\forall\,u\in U\backslash\blockset{0}\colon\norm{DM(u)}\le H\weightchi(u)$, that
\begin{equation}\llabel{eq:return-collar}
 \blockset{\blockparen{u,v}\in U\times\R^j\colon\abs v<\eta\delta(u)}\subseteq T,
\end{equation}
and that $\forall\,\blockparen{u,v}\in T\colon\Phi(u,v)=P(u)+N(u)v$\dott}
In the following let $\widetilde x=Rx$, let $\widetilde F\colon R\Omega\to\R$ satisfy for all
$z\in R\Omega$ that $\widetilde F(z)=F_{\rm phys}(R^{\mathsf T}z)$,
and let $\widetilde{\mathsf M}\colon\mathbb B\to\R^{d\times d}$ satisfy for all
$z\in\mathbb B$ that $\widetilde{\mathsf M}(z)=R\mathsf M(R^{\mathsf T}z)R^{\mathsf T}$ \cfload.
\argument{\cref{lem:rotate,eq:block-flow,eq:return-graph};
the fact that $R\in\mathrm O(d)$; the fact that $\widetilde x=Rx$;
the assumption that $\mathsf M$ is continuous and definable;
the assumption that for all $z\in\mathbb B$ it holds that $\mathsf M(z)$ is symmetric and positive definite;
the assumption that $\Omega$ is open and definable;
the assumption that $F_{\rm phys}$ is bounded, continuously differentiable, and definable}{
that $R\Omega$ is open and definable, that $\widetilde F$ is bounded, continuously differentiable, and definable,
that $\widetilde{\mathsf M}$ is continuous and definable,
that $\widetilde{\mathsf M}$ has the annular bound at $0$ with parameters $\blockparen{L,\epsilon,\beta}$\cfadd{def:annular},
that for all $z\in\mathbb B$ it holds that $\widetilde{\mathsf M}(z)$ is symmetric and positive definite,
that $M=\widetilde{\mathsf M}\circ P$, and that
\begin{equation}\llabel{eq:return-rotation}
 \blockparen[\big]{\forall\,t\in J\colon\widetilde x'(t)=
 -(\widetilde{\mathsf M}(\widetilde x(t)))^{-1}\nabla\widetilde F(\widetilde x(t))}
 \land\blockparen[\big]{\limsup_{t\to\sup J}\abs{\widetilde x(t)}=0}\dott
\end{equation}}
\argument{the fact that $R\in\mathrm O(d)$; the fact that $\widetilde x=Rx$;
the fact that for all $v,w\in\R^d$, $t\in J$ and all $Y\subseteq\R^d$ it holds that
$\abs{R^{\mathsf T}v-R^{\mathsf T}w}=\abs{v-w}$,
$\abs{x(t)-R^{\mathsf T}v}=\abs{\widetilde x(t)-v}$, and
$\mathbf 1_{R^{\mathsf T}Y}(x(t))=\mathbf 1_Y(\widetilde x(t))$;
the fact that for all definable $Z\subseteq\R^{\ell+1}$ and all bounded injective definable
$f\colon Z\to\R^d$ with the property that $f^{-1}$ is Lipschitz continuous it holds that
$R^{\mathsf T}f$ is bounded, injective, and definable and that $(R^{\mathsf T}f)^{-1}$ is Lipschitz continuous;
the fact that $d-(j-1)=\ell+1$; the fact that $x$ has the block bound $\mathcal I_{j-1}$ in $\mathcal S$;
the fact that $\mathcal D\in\mathfrak T$;
the fact that $\blockset{\mathcal H\in\mathfrak T\colon\mathcal D\subseteq\mathcal H}=\blockset{\mathcal D}$;
\cref{eq:return-extensions}}{
that $\widetilde x$ has the block bound $\mathcal I_{j-1}$ in $\mathcal S$,
that $\mathcal D$ is a time filter on $J$ with unbounded alternation for $R\mathfrak A$ along $\widetilde x$,
and that for all $\mathcal H\subseteq\Power{J}$ with $\mathcal D\subseteq\mathcal H$
and with the property that $\mathcal H$ is a time filter on $J$ with unbounded alternation
for $R\mathfrak A$ along $\widetilde x$ it holds that $\mathcal H=\mathcal D$\dott}
We claim that
\begin{equation}\llabel{eq:return-origin}
 P\circ B\filterto{\mathcal D}0.
\end{equation}
To prove \cref{eq:return-origin}, we distinguish between the case $\ell=0$ and the case $\ell\ge1$.
\argument{the fact that $\ell\in\N\cup\blockset{0}$}{that $(\ell=0)\lor(\ell\ge1)$\dott}
We first prove \cref{eq:return-origin} in the case $\ell=0$.
\argument{the assumption that $\ell=0$; the fact that $\emptyset\ne U\subseteq\R^\ell$;
the fact that $n\filterto{\mathcal D}0$; the fact that $\mathcal D$ is a time filter on $J$;
the fact that for all $t\in\mathcal J$ it holds that $P(B(t))=\widetilde x(t)-N(B(t))n(t)$;
\cref{eq:return-rotation}}{
that $U=\blockset{0}$ and $P\circ B\filterto{\mathcal D}0$\cfadd{def:point}\dott}
This proves \cref{eq:return-origin} in the case $\ell=0$.
Finally, we prove \cref{eq:return-origin} in the case $\ell\ge1$.
In the following let $a\colon U\to(0,\infty)$ satisfy for all $u\in U$ that $a(u)=1$ \cfload.
\argument{\cref{eq:return-graph,eq:return-distance}; the assumption that $\ell\ge1$;
the fact that $(\ell>0)\implies(0\notin U)$;
the fact that $P(U)\subseteq\mathbb B$; the assumption that $\epsilon\le1$}{
that $0\notin U$ and that for all $u\in U$ it holds that $\delta(u)=\dist(u,\R^\ell\backslash U)$\dott}
\argument{\cref{lem:width-restriction.it:width-origin} of \cref{lem:width-restriction};
\cref{eq:return-rotation,eq:return-graph,eq:return-frame,eq:return-chart-bounds,eq:return-collar};
the assumption that $\ell\ge1$; the fact that $0\notin U$; the fact that $a$ is definable;
the fact that for all $u\in U$ it holds that $\delta(u)=\dist(u,\R^\ell\backslash U)$;
the fact that $\mathcal J=\widetilde x^{-1}(V)\in\mathcal D$;
the fact that $\blockparen{B,n}=\Phi^{-1}\circ\widetilde x|_{\mathcal J}$;
the fact that $\Phi$ is bijective; the fact that $\Phi^{-1}\in C^3(V,T)$;
the fact that for all $\blockparen{u,v}\in T$ it holds that $\Phi(u,v)=P(u)+N(u)v$;
the fact that $B$ has complete open type on $\mathcal D$;
the fact that $\abs n$ has clearance over $B$ on $\mathcal D$;
the fact that $\blockparen{B,n}\filterto{\mathcal D}\blockparen{0,0}$}{
that $P\circ B\filterto{\mathcal D}0$\dott}
This proves \cref{eq:return-origin} in the case $\ell\ge1$.
We have thus proved \cref{eq:return-origin}.
In the following let $W=\blockset{u\in U\colon\abs{P(u)}<\epsilon/2}$,
let $T'=T\cap(W\times\R^j)$, let $V'=\Phi(T')$, let $\mathcal J'=B^{-1}(W)$,
and let $\Delta\colon W\to(0,1]$ satisfy for all $u\in W$ that
$\Delta(u)=\inf(\blockset{1}\cup\blockset{\abs{u-z}\colon z\in\R^\ell\backslash W})$ \cfload.
\argument{\cref{eq:return-origin,eq:return-distance,eq:return-collar};
the fact that $P$ is continuous and definable; the fact that $\epsilon>0$;
the fact that $\Phi$ is bijective and definable; the fact that $\Phi\in C^3(T,V)$;
the fact that $\Phi^{-1}\in C^3(V,T)$;
the fact that $W=\blockset{u\in U\colon\abs{P(u)}<\epsilon/2}$;
the fact that $\mathcal J'=B^{-1}(W)$;
the fact that $\mathcal J=\widetilde x^{-1}(V)$;
the fact that $\blockparen{B,n}=\Phi^{-1}\circ\widetilde x|_{\mathcal J}$;
the fact that $T'=T\cap(W\times\R^j)$; the fact that $V'=\Phi(T')$}{
that $W$, $T'$, and $V'$ are open and definable, that $\mathcal J'=\widetilde x^{-1}(V')\in\mathcal D$,
that $\Phi|_{T'}\colon T'\to V'$ is bijective, that $(\Phi|_{T'})^{-1}=\Phi^{-1}|_{V'}$,
that $\forall\,u\in W\colon\Delta(u)\le\delta(u)$, and that
\begin{equation}\llabel{eq:return-restricted}
 \blockset{\blockparen{u,v}\in W\times\R^j\colon\abs v<\eta\Delta(u)}\subseteq T'\dott
\end{equation}}
\argument{the fact that $\widetilde{\mathsf M}$ is continuous;
the fact that for all $z\in\mathbb B$ it holds that $\widetilde{\mathsf M}(z)$ is symmetric and positive definite;
the fact that $M=\widetilde{\mathsf M}\circ P$;
the fact that $P(W)\subseteq\blockset{z\in\R^d\colon\abs z\le\epsilon/2}\subseteq\mathbb B$;
the extreme value theorem; \cref{eq:return-frame}}{
that there exists $c\in(0,\infty)$ such that for all $u\in W$, $v\in\R^j$ it holds that
$c\abs{N(u)v}^2\le(N(u)v)^{\mathsf T}M(u)N(u)v=\abs v^2$\dott}
\argument{the fact that for all $u\in W$ it holds that $\norm{N(u)}\le c^{-1/2}$ and $\Delta(u)\le\delta(u)$;
the fact that $h$ is Lipschitz continuous; the fact that $P\in C^4(U,\mathbb B)$;
the fact that for all $u\in U\backslash\blockset{0}$ it holds that $\norm{DM(u)}\le H\weightchi(u)$;
\cref{eq:return-graph,eq:return-chart-bounds}}{
that there exists $K\in[H,\infty)$ such that for all $u\in W$ it holds that
\begin{equation}\llabel{eq:return-chart-uniform}
 \norm{g(u)}+\norm{(g(u))^{-1}}+\norm{N(u)}+\norm{DP(u)}
 +\Delta(u)\blockparen{\norm{D^2P(u)}+\norm{DN(u)}}\le K\dott
\end{equation}}
\argument{the fact that $\mathcal J'\in\mathcal D$; the fact that $\mathcal J'\subseteq\mathcal J$;
the fact that $B$ has complete open type on $\mathcal D$;
the fact that $\abs n$ has clearance over $B$ on $\mathcal D$;
the fact that $\blockparen{B,n}\filterto{\mathcal D}\blockparen{0,0}$;
the fact that $n^{-1}(\blockset{0})\notin\mathcal D$;
the fact that $n$ has no limiting direction along $\mathcal D$}{
that $B|_{\mathcal J'}$ has complete open type on $\mathcal D$,
that $\abs n|_{\mathcal J'}$ has clearance over $B|_{\mathcal J'}$ on $\mathcal D$,
that $\blockparen{B,n}|_{\mathcal J'}\filterto{\mathcal D}\blockparen{0,0}$,
that $(n|_{\mathcal J'})^{-1}(\blockset{0})\notin\mathcal D$,
and that $n|_{\mathcal J'}$ has no limiting direction along $\mathcal D$\dott}
In the following let $\rho\colon\mathcal J'\to[0,\infty)$ satisfy for all $t\in\mathcal J'$ that
$\rho(t)=\abs{n(t)}$, let $\mathcal A=\blockset{a\in(0,\infty)^W\colon a\text{ is definable}}$,
and let $\mathcal W=\blockset{a\in\mathcal A\colon
a\text{ is accessed by }\blockparen{B|_{\mathcal J'},\rho}\text{ on }\mathcal D}$\cfadd{def:access} \cfload.
\argument{\cref{eq:return-rotation,eq:return-graph,eq:return-frame,eq:return-origin,eq:return-restricted,eq:return-chart-uniform};
the fact that $j\ge2$; the fact that $\widetilde x$ has the block bound $\mathcal I_{j-1}$ in $\mathcal S$;
the fact that $R\mathfrak A$ is definable;
the fact that $\mathcal D$ is a time filter on $J$ with unbounded alternation for $R\mathfrak A$ along $\widetilde x$;
the fact that for all $\mathcal H\subseteq\Power{J}$ with $\mathcal D\subseteq\mathcal H$
and with the property that $\mathcal H$ is a time filter on $J$ with unbounded alternation
for $R\mathfrak A$ along $\widetilde x$ it holds that $\mathcal H=\mathcal D$;
the fact that $(\ell>0)\implies(0\notin W)$;
the fact that $h\in C^4(U,\R^j)$; the fact that $N\in C^3(U,\R^{d\times j})$;
the fact that $M=\widetilde{\mathsf M}\circ P\in C^3(U,\R^{d\times d})$;
the fact that for all $u\in W\backslash\blockset{0}$ it holds that $\norm{DM(u)}\le K\weightchi(u)$;
the fact that $W$, $T'$, and $V'$ are open and definable;
the fact that $\Phi|_{T'}\colon T'\to V'$ is bijective;
the fact that $(\Phi|_{T'})^{-1}\in C^3(V',T')$;
the fact that for all $\blockparen{u,v}\in T'$ it holds that $\Phi(u,v)=P(u)+N(u)v$;
the fact that $\mathcal J'=\widetilde x^{-1}(V')\in\mathcal D$;
the fact that $\blockparen{B,n}|_{\mathcal J'}=(\Phi|_{T'})^{-1}\circ\widetilde x|_{\mathcal J'}$;
the fact that $B|_{\mathcal J'}$ has complete open type on $\mathcal D$;
the fact that $\rho$ has clearance over $B|_{\mathcal J'}$ on $\mathcal D$;
the fact that $\blockparen{B,n}|_{\mathcal J'}\filterto{\mathcal D}\blockparen{0,0}$;
the fact that $(n|_{\mathcal J'})^{-1}(\blockset{0})\notin\mathcal D$;
the fact that $n|_{\mathcal J'}$ has no limiting direction along $\mathcal D$;
\cref{nri:polar.it:polar-access} of \cref{nri:polar}; \cref{prop:return}}{
that $\mathcal W\ne\emptyset$ and $\mathcal W=\emptyset$\dott}
\argument{the assumption that $I\backslash\mathfrak I\ne\emptyset$;
the fact that $\mathcal W\ne\emptyset$; the fact that $\mathcal W=\emptyset$;
the fact that $\mathfrak I\subseteq I$; the assumption that $d=m+k$; the assumption that $k\in\N$}{
that $\mathfrak I=I$ and that $x$ has the block bound $\mathcal I_k$ in $\mathcal S$\dott}
\argument{\cref{eq:reference}; the fact that $x$ has the block bound $\mathcal I_k$ in $\mathcal S$;
the assumption that $\mathcal F$ is a time filter on $J$;
the assumption that $A$ and $E$ are definable;
the assumption that $\gamma$ is bounded, injective, and definable;
the assumption that $\gamma^{-1}$ is Lipschitz continuous;
the assumption that $Q$ has complete open type on $\mathcal F$;
the assumption that $\xi$ has clearance over $Q$ on $\mathcal F$;
the assumption that $\xi\filterto{\mathcal F}0$}{
that there exist $D\in\mathcal F$, $\mathsf n\in\N$ such that for every $r\in\N$ and every block
$\mathsf J\subseteq D$ with $\chains_r(x,A,\mathsf J)\ne\emptyset$ it holds that $r\le \mathsf n$\dott}
\end{aproof}

\section{Open domains, escape, and global incidence}
\label{nri:s2:escape}

\subsection{Incidence and convergence at finite limits}\label{sec:open-ends}

\begin{athm}{lemma}{lem:open-limit}
Let $\mathcal S$ be an o-minimal structure, let $n\in\N$, $p\in\R^n$,
$L,\epsilon\in(0,\infty)$, $\alpha\in(0,1]$,
let $U\subseteq\R^n$ be open and definable, let $F\in C^1(U,\R)$ be definable,
let $A\subseteq U$ be definable, let $V=\blockset{z\in\R^n\colon\abs{z-p}<\epsilon}$,
let $\mathsf M\colon U\to\R^{n\times n}$ be a function,
let $\mathsf N\in C(V,\R^{n\times n})$ be definable,
assume for all $z\in U$ that $\mathsf M(z)$ is symmetric and positive definite,
assume for all $z\in V$ that $\mathsf N(z)$ is symmetric and positive definite,
assume for all $z\in U\cap V$ that $\mathsf M(z)=\mathsf N(z)$,
assume that $\mathsf N$ has the annular bound at $p$ with parameters
$\blockparen{L,\epsilon,\alpha}$, let $J\subseteq\R$ be a nonempty open interval,
let $\rho\in C(J,(0,\infty))$, $\theta\in C^1(J,U)$ satisfy for all $t\in J$ that
$\theta'(t)=-\rho(t)(\mathsf M(\theta(t)))^{-1}\nabla F(\theta(t))$,
and assume $\limsup_{t\to\sup J}\abs{\theta(t)-p}=0$%
\cfadd{definition:o-minimal-structure}\cfadd{definition:definable-function}%
\cfadd{def:euclidean}\cfadd{def:annular} \cfload.
Then there exist $s\in J$, $e\in\blockset{0,1}$ such that for all
$t\in J\cap[s,\infty)$ it holds that $\mathbf 1_A(\theta(t))=e$ \cfout.
\end{athm}
\begin{aproof}
Throughout this proof let $r=\min\blockset{\epsilon,1}$,
let $\beta\in\mathbb Q\cap(0,\alpha]$,
let $\mathbb B=\blockset{z\in\R^n\colon\abs z<r}$,
let $\Omega=\blockset{z\in\mathbb B\colon p+z\in U}$,
let $D=\blockset{z\in\Omega\colon p+z\in A}$,
and let $\mathsf G\colon\mathbb B\to\R^{n\times n}$ satisfy for all $z\in\mathbb B$
that $\mathsf G(z)=\mathsf N(p+z)$ \cfload.
\argument{the fact that for all $z\in\mathbb B$ it holds that $p+z\in V$
and $\mathsf G(z)=\mathsf N(p+z)$;
the assumption that $\mathsf N\in C(V,\R^{n\times n})$;
the assumption that $\mathsf N$ is definable;
the assumption that for all $z\in V$ it holds that $\mathsf N(z)$ is symmetric and positive definite;
the assumption that for all $z\in U\cap V$ it holds that $\mathsf M(z)=\mathsf N(z)$}{
that $\mathsf G\in C(\mathbb B,\R^{n\times n})$, that $\mathsf G$ is definable,
that for all $z\in\mathbb B$ it holds that $\mathsf G(z)$ is symmetric and positive definite,
and that for all $z\in\Omega$ it holds that $\mathsf G(z)=\mathsf M(p+z)$\dott}
\argument{the assumption that $\mathsf N$ has the annular bound at $p$ with
parameters $\blockparen{L,\epsilon,\alpha}$;
the fact that for all $z\in\mathbb B$ it holds that $p+z\in V$,
$\abs{(p+z)-p}=\abs z<r\le\epsilon$, and $\mathsf G(z)=\mathsf N(p+z)$;
the fact that for all $a\in(0,r)$ it holds that $a^{\alpha-1}\le a^{\beta-1}$}{
that $\mathsf G$ has the annular bound at $0$ with parameters $\blockparen{L,r,\beta}$\dott}
In the following let $\psi\colon\R\to\R$ satisfy for all $v\in\R$ that
$\psi(v)=v(1+v^2)^{-1/2}$ and let $H\colon\Omega\to\R$ satisfy for all
$z\in\Omega$ that $H(z)=\psi(F(p+z))$ \cfload.
\argument{the assumption that $U$ is open and definable;
the assumption that $A$ is definable;
the assumption that $F\in C^1(U,\R)$; the assumption that $F$ is definable;
the fact that $\Omega=\blockset{z\in\mathbb B\colon p+z\in U}$;
the fact that $D=\blockset{z\in\Omega\colon p+z\in A}$;
the fact that $\psi$ is definable;
the fact that for all $v\in\R$ it holds that $\abs{\psi(v)}<1$ and
$\psi'(v)=(1+v^2)^{-3/2}>0$;
the fact that for all $z\in\Omega$ it holds that $H(z)=\psi(F(p+z))$;
the chain rule}{
that $\Omega$ is open and definable, that $D$ is definable,
that $H\in C^1(\Omega,\R)$, that $H$ is bounded and definable, and that
for all $z\in\Omega$ it holds that
\begin{equation}\llabel{eq:open-gradient}
 \nabla H(z)=\psi'(F(p+z))\nabla F(p+z)\dott
\end{equation}}
\argument{the assumption that $\limsup_{t\to\sup J}\abs{\theta(t)-p}=0$;
the assumption that $\theta(J)\subseteq U$;
the fact that $r>0$; the fact that $\Omega=\blockset{z\in\mathbb B\colon p+z\in U}$}{
that there exists $a\in J$ such that for all $t\in J\cap(a,\infty)$
it holds that $\theta(t)-p\in\Omega$\dott}
In the following let $I=J\cap(a,\infty)$, let $\tau\colon I\to\R$
satisfy for all $t\in I$ that
$\tau(t)=\int_a^t\rho(v)(\psi'(F(\theta(v))))^{-1}\dd v$,
and let $K=\tau(I)$ \cfload.
\argument{the assumption that $\rho\in C(J,(0,\infty))$;
the assumption that $\theta\in C^1(J,U)$;
the assumption that $F\in C^1(U,\R)$;
the fact that for all $v\in\R$ it holds that $\psi'(v)=(1+v^2)^{-3/2}>0$;
the fact that for all $t\in I$ it holds that
$\tau(t)=\int_a^t\rho(v)(\psi'(F(\theta(v))))^{-1}\dd v$;
the fundamental theorem of calculus}{
that $\tau\in C^1(I,\R)$ and that for all $t\in I$ it holds that
$\tau'(t)=\rho(t)(\psi'(F(\theta(t))))^{-1}>0$\dott}
\argument{the fact that $I$ is nonempty, open, and convex;
the fact that $\tau\in C^1(I,\R)$;
the fact that for all $t\in I$ it holds that $\tau'(t)=\rho(t)(\psi'(F(\theta(t))))^{-1}>0$;
the fact that $K=\tau(I)$; the mean value theorem; the intermediate value theorem;
the inverse function theorem}{
that $K$ is nonempty, open, and convex, that $\tau\colon I\to K$ is strictly increasing and bijective,
that $\tau^{-1}\in C^1(K,I)$, and that for all $t\in I$ it holds that
$(\tau^{-1})'(\tau(t))=(\rho(t))^{-1}\psi'(F(\theta(t)))$\dott}
In the following let $x\colon K\to\Omega$ satisfy for all $u\in K$
that $x(u)=\theta(\tau^{-1}(u))-p$ and let $X\colon\Omega\to\R^n$ satisfy
for all $z\in\Omega$ that $X(z)=-(\mathsf G(z))^{-1}\nabla H(z)$ \cfload.
\argument{the assumption that $\rho\in C(J,(0,\infty))$;
the assumption that $\theta\in C^1(J,U)$;
the assumption that for all $t\in J$ it holds that
$\theta'(t)=-\rho(t)(\mathsf M(\theta(t)))^{-1}\nabla F(\theta(t))$;
the fact that for all $t\in I$ it holds that $\theta(t)-p\in\Omega$;
the fact that $\tau^{-1}\in C^1(K,I)$;
the fact that for all $t\in I$ it holds that $(\tau^{-1})'(\tau(t))=(\rho(t))^{-1}\psi'(F(\theta(t)))$;
the fact that for all $u\in K$ it holds that $x(u)=\theta(\tau^{-1}(u))-p$;
the fact that for all $z\in\Omega$ it holds that $\mathsf G(z)=\mathsf M(p+z)$ and
$X(z)=-(\mathsf G(z))^{-1}\nabla H(z)$;
\cref{eq:open-gradient}; the chain rule}{
that $x\in C^1(K,\Omega)$ and that for all $t\in I$ it holds that
\begin{equation}\llabel{eq:open-flow}
 x'(\tau(t))=(\rho(t))^{-1}\psi'(F(\theta(t)))\theta'(t)=X(x(\tau(t)))\dott
\end{equation}}
\argument{the assumption that $\limsup_{t\to\sup J}\abs{\theta(t)-p}=0$;
the fact that $\sup I=\sup J$;
the fact that for all $b\in I$ it holds that $\tau(I\cap(b,\infty))=K\cap(\tau(b),\infty)$;
the fact that for all $t\in I$ it holds that $x(\tau(t))=\theta(t)-p$}{
that $\limsup_{u\to\sup K}\abs{x(u)}=0$\dott}
\argument{the fact that $r\in(0,1]$; the fact that $\beta\in\mathbb Q\cap(0,1]$;
the fact that $\mathbb B=\blockset{z\in\R^n\colon\abs z<r}$;
the fact that $\mathsf G\in C(\mathbb B,\R^{n\times n})$;
the fact that $\mathsf G$ is definable;
the fact that for all $z\in\mathbb B$ it holds that $\mathsf G(z)$ is symmetric and positive definite;
the fact that $\mathsf G$ has the annular bound at $0$ with parameters $\blockparen{L,r,\beta}$;
the fact that $\Omega\subseteq\mathbb B$; the fact that $\Omega$ is open and definable;
the fact that $H\in C^1(\Omega,\R)$; the fact that $H$ is bounded and definable;
the fact that for all $z\in\Omega$ it holds that $X(z)=-(\mathsf G(z))^{-1}\nabla H(z)$;
the fact that $K$ is nonempty, open, and convex;
the fact that $x\in C^1(K,\Omega)$; \cref{eq:open-flow}; the fact that $\tau(I)=K$;
the fact that $\limsup_{u\to\sup K}\abs{x(u)}=0$;
the fact that $D\subseteq\Omega\subseteq\R^n$; the fact that $D$ is definable;
\cref{cor:point-block}}{
that there exists $b\in K$ such that for all $u,v\in K\cap(b,\infty)$
it holds that $\mathbf 1_D(x(u))=\mathbf 1_D(x(v))$\dott}
In the following let $c\in K\cap(b,\infty)$ \cfload.
\argument{the fact that $\tau\colon I\to K$ is strictly increasing and bijective;
the fact that $c>b$;
the fact that for all $t\in J\cap[\tau^{-1}(c),\infty)$ it holds that $t\in I$ and $\tau(t)\ge c$;
the fact that for all $u,v\in K\cap(b,\infty)$ it holds that
$\mathbf 1_D(x(u))=\mathbf 1_D(x(v))$;
the fact that for all $t\in I$ it holds that $x(\tau(t))=\theta(t)-p$;
the fact that $D=\blockset{z\in\Omega\colon p+z\in A}$}{
that there exist $s\in J$, $e\in\blockset{0,1}$ with $s=\tau^{-1}(c)$ and $e=\mathbf 1_D(x(c))$
such that for all $t\in J\cap[s,\infty)$ it holds that $\mathbf 1_A(\theta(t))=e$\dott}
\end{aproof}

In the proof of
\cref{lem:open-cluster} we select points with nearly minimal gradient norm
on potential level sets and use the finite length of the resulting bounded
definable curve to control the length of the \GF trajectory
(cf. \cref{eq:cluster-selection,eq:cluster-length,eq:cluster-speed,eq:cluster-distance}); compare Kurdyka
\cite[Proof of Theorem~1, pages~777--778]{Kurdyka} and the talweg method of
Bolte--Daniilidis--Ley--Mazet
\cite[Definition~17, pages~3332--3333 and proof of Theorem~18,
$(\mathrm{iv})\Rightarrow(\mathrm{v})$, page~3337]{BolteDaniilidisLeyMazet2010}.

\begin{athm}{lemma}{lem:open-cluster}
Let $\mathcal S$ be an o-minimal structure, let $n\in\N$, $p\in\R^n$, $R,K\in(0,\infty)$,
let $U\subseteq\R^n$ be open, let $D=\blockset{z\in U\colon\abs{z-p}<R}$,
let $F\in C^1(U,\R)$, assume that $D$ and $F|_D$ are definable,
let $\mathsf M\colon U\to\R^{n\times n}$ be a function,
assume for all $z\in U$ that $\mathsf M(z)$ is symmetric and positive definite,
assume for all $z\in D$ that $\norm{\mathsf M(z)}+\norm{(\mathsf M(z))^{-1}}\le K$,
let $J\subseteq\R$ be a nonempty open interval,
let $\rho\in C(J,(0,\infty))$, $\theta\in C^1(J,U)$ satisfy for all $t\in J$ that
\begin{equation}\llabel{eq:cluster-flow}
 \theta'(t)=-\rho(t)(\mathsf M(\theta(t)))^{-1}\nabla F(\theta(t)),
\end{equation}
and assume $\liminf_{t\to\sup J}\abs{\theta(t)-p}=0$%
\cfadd{definition:o-minimal-structure}\cfadd{definition:definable-function}\cfadd{def:euclidean} \cfload.
Then $\limsup_{t\to\sup J}\abs{\theta(t)-p}=0$ \cfout.
\end{athm}
\begin{aproof}
Throughout this proof let $H\colon U\to(-1,1)$ and $a\colon U\to(0,\infty)$
satisfy for all $z\in U$ that
\begin{equation}\llabel{eq:cluster-potential}
 H(z)=F(z)(1+(F(z))^2)^{-1/2}
 \qquad\text{and}\qquad a(z)=(1+(F(z))^2)^{-3/2},
\end{equation}
let $\ell=\inf_{t\in J}H(\theta(t))$, and let $g\colon J\to[0,\infty)$ and $q\colon J\to(0,\infty)$
satisfy for all $t\in J$ that $g(t)=H(\theta(t))-\ell$ and $q(t)=(\rho(t))^{-1}a(\theta(t))$ \cfload.
\argument{\cref{eq:cluster-potential,eq:cluster-flow}; the chain rule;
the assumption that $F\in C^1(U,\R)$; the assumption that $\theta\in C^1(J,U)$;
the assumption that for all $t\in J$ it holds that $\rho(t)>0$;
the fact that for all $t\in J$ it holds that $q(t)=(\rho(t))^{-1}a(\theta(t))$;
the fact that for all $t\in J$ it holds that $g(t)=H(\theta(t))-\ell$;
the assumption that for all $z\in U$ it holds that $\mathsf M(z)$ is symmetric and positive definite}{
that $H\in C^1(U,\R)$, that $g\in C^1(J,\R)$, and that for all $t\in J$ it holds that
\begin{equation}\llabel{eq:cluster-dissipation}
 \nabla H(\theta(t))=-q(t)\mathsf M(\theta(t))\theta'(t)
 \quad\text{and}\quad -g'(t)=q(t)\theta'(t)^{\mathsf T}\mathsf M(\theta(t))\theta'(t)\ge0\dott
\end{equation}}
\argument{\cref{eq:cluster-dissipation}; the mean value theorem;
the fact that $\ell=\inf_{t\in J}H(\theta(t))$;
the fact that for all $t\in J$ it holds that $g(t)=H(\theta(t))-\ell$;
the fact that for all $t\in J$ it holds that $q(t)>0$;
the assumption that for all $z\in U$ it holds that $\mathsf M(z)$ is positive definite;
Fermat's theorem on stationary points}{
that $g$ is nonincreasing, that $\limsup_{t\to\sup J}g(t)=0$,
and that for all $t\in J$ with $g(t)=0$ it holds that $g'(t)=0$ and $\theta'(t)=0$\dott}
\argument{\cref{eq:cluster-dissipation}; the spectral theorem;
the fact that for all $t\in J$ it holds that $q(t)>0$;
the assumption that for all $z\in U$ it holds that $\mathsf M(z)$ is symmetric and positive definite;
the assumption that for all $z\in D$ it holds that $\norm{\mathsf M(z)}+\norm{(\mathsf M(z))^{-1}}\le K$}{
that for all $t\in J$ with $\theta(t)\in D$ it holds that
\begin{equation}\llabel{eq:cluster-angle}
 \abs{\nabla H(\theta(t))}\abs{\theta'(t)}
 \le K q(t)\abs{\theta'(t)}^2\le K^2(-g'(t))\dott
\end{equation}}
In the following let $A=(0,1)\cap(H(D)-\ell)$ \cfload.
\argument{\cref{eq:cluster-potential}; the assumption that $D$ and $F|_D$ are definable;
the fact that $D$ is open; the fact that $H\in C^1(U,\R)$;
the fact that $A=(0,1)\cap(H(D)-\ell)$;
the assumption that $\liminf_{t\to\sup J}\abs{\theta(t)-p}=0$;
the fact that $D=\blockset{z\in U\colon\abs{z-p}<R}$; the assumption that $R>0$}{
that $D$ is nonempty and bounded and that $A$, $H|_D$, and $(\nabla H)|_D$ are definable\dott}
In the following for every $u\in A$ let $E_u=\blockset{z\in D\colon H(z)=\ell+u}$ \cfload.
\argument{the fact that $A=(0,1)\cap(H(D)-\ell)$;
the fact that for all $u\in A$ it holds that $E_u=\blockset{z\in D\colon H(z)=\ell+u}$}{
that for all $u\in A$ it holds that $E_u\ne\emptyset$ and $u>0$\dott}
In the following let $m\colon A\to[0,\infty)$ satisfy for all $u\in A$ that
$m(u)=\inf_{z\in E_u}\abs{\nabla H(z)}$ \cfload.
\argument{the fact that $D$, $A$, $H|_D$, and $(\nabla H)|_D$ are definable;
the fact that for all $u\in A$ it holds that $E_u=\blockset{z\in D\colon H(z)=\ell+u}\ne\emptyset$,
$m(u)=\inf_{z\in E_u}\abs{\nabla H(z)}$, and $u>0$;
the greatest lower bound property of $\R$}{
that $m$ is definable and that for all $u\in A$ there exists $y\in E_u$ such that
$\abs{\nabla H(y)}<m(u)+u$\dott}
\argument{the fact that $D$ is nonempty and bounded;
the fact that $D$, $A$, $H|_D$, $(\nabla H)|_D$, and $m$ are definable;
the fact that for all $u\in A$ there exists $y\in E_u$ such that $\abs{\nabla H(y)}<m(u)+u$;
the fact that for all $u\in A$, $z\in E_u$ it holds that $m(u)\le\abs{\nabla H(z)}$;
the fact that $A\subseteq(0,1)$;
the definable choice theorem}{
that there exists a bounded definable $\sigma=\blockparen{\sigma_i}_{i=1}^n\colon(0,1)\to D$
such that for all $u\in A$, $z\in D$ with $H(z)=\ell+u$ it holds that
\begin{equation}\llabel{eq:cluster-selection}
 H(\sigma(u))=\ell+u
 \qquad\text{and}\qquad
 \abs{\nabla H(\sigma(u))}<\abs{\nabla H(z)}+u\dott
\end{equation}}
In the following let $v\colon(0,1)\to\R^n$ satisfy for all $u\in(0,1)$ that $v(u)=u\sigma(u)$ \cfload.
\argument{\cref{nri:s2:unary.it:unary:regularity,nri:s2:unary.it:unary:limits} of \cref{nri:s2:unary};
the fact that $\sigma$ is bounded and definable;
the fact that for all $u\in(0,1)$ it holds that $v(u)=u\sigma(u)$;
the fact that $A$ is definable;
the cell decomposition theorem; the o-minimal monotonicity theorem}{
that there exists $b\in(0,1)$ with $A\cap(0,b)\in\blockset{\emptyset,(0,b)}$
and $\sigma|_{(0,b)}\in C^1((0,b),\R^n)$ such that for all $i\in\N\cap[1,n]$, $u,r\in(0,b)$
it holds that
\begin{equation}\llabel{eq:cluster-unary}
 \sigma_i'(u)\sigma_i'(r)\ge0\qquad\text{and}\qquad u\abs{\sigma'(u)}\le1/2\dott
\end{equation}}
\argument{\cref{eq:cluster-selection}; the fact that $A=(0,1)\cap(H(D)-\ell)$;
the fact that $A\cap(0,b)$ is open; the fact that $H\in C^1(U,\R)$;
the fact that $\sigma|_{(0,b)}\in C^1((0,b),\R^n)$;
\cref{eq:cluster-unary};
the chain rule; the Cauchy--Schwarz inequality}{
that for all $u\in(0,b)$, $z\in D$ with $H(z)=\ell+u$ it holds that
\begin{equation}\llabel{eq:cluster-slope}
 1=\nabla H(\sigma(u))^{\mathsf T}\sigma'(u)
 \le(\abs{\nabla H(z)}+u)\abs{\sigma'(u)}
 \le\abs{\nabla H(z)}\abs{\sigma'(u)}+1/2\dott
\end{equation}}
In the following let $w\colon[0,b)\to[0,\infty)$ satisfy $w(0)=0$
and $\forall\,u\in(0,b)\colon w(u)=\abs{\sigma'(u)}$ \cfload.
\argument{the fact that $\sigma((0,1))\subseteq D=\blockset{z\in U\colon\abs{z-p}<R}$;
the fact that $\sigma|_{(0,b)}\in C^1((0,b),\R^n)$;
\cref{eq:cluster-unary};
the fact that for all $u\in(0,b)$ it holds that $w(u)=\abs{\sigma'(u)}$;
the fundamental theorem of calculus; the monotone convergence theorem}{
that
\begin{equation}\llabel{eq:cluster-length}
 \int_0^b w(u)\dd u\le\sum_{i=1}^n\int_0^b\abs{\sigma_i'(u)}\dd u\le2nR\dott
\end{equation}}
\argument{\cref{eq:cluster-angle,eq:cluster-slope};
the fact that for all $t\in J$ it holds that $g(t)=H(\theta(t))-\ell$;
the fact that for all $t\in J$ with $g(t)=0$ it holds that $g'(t)=0$ and $\theta'(t)=0$;
the fact that $w(0)=0$; the fact that for all $u\in(0,b)$ it holds that $w(u)=\abs{\sigma'(u)}$}{
that for all $t\in J$ with $\theta(t)\in D$ and $g(t)<b$ it holds that
\begin{equation}\llabel{eq:cluster-speed}
 \abs{\theta'(t)}\le 2K^2w(g(t))(-g'(t))\dott
\end{equation}}
\argument{\cref{eq:cluster-length,eq:cluster-speed}; the assumption that $\theta\in C^1(J,U)$;
the fact that $g\in C^1(J,[0,\infty))$; the fact that $g$ is nonincreasing;
the fundamental theorem of calculus; the substitution rule for monotone functions}{
that for all $s,t\in J$ with $s<t$, $g(s)<b$, and $\theta([s,t])\subseteq D$ it holds that
\begin{equation}\llabel{eq:cluster-distance}
 \abs{\theta(t)-\theta(s)}
 \le\int_s^t\abs{\theta'(\tau)}\dd\tau
 \le2K^2\int_{g(t)}^{g(s)}w(u)\dd u
 \le2K^2\int_0^{g(s)}w(u)\dd u\dott
\end{equation}}
In the following let $\epsilon\in(0,R)$ \cfload.
\argument{\cref{eq:cluster-length}; the dominated convergence theorem;
the assumption that $\liminf_{t\to\sup J}\abs{\theta(t)-p}=0$;
the fact that $\limsup_{t\to\sup J}g(t)=0$; the fact that $\epsilon>0$}{
that there exists $s\in J$ such that $g(s)<b$ and
\begin{equation}\llabel{eq:cluster-entry}
 \abs{\theta(s)-p}+2K^2\int_0^{g(s)}w(u)\dd u<\epsilon\dott
\end{equation}}
\argument{\cref{eq:cluster-entry}; the assumption that $\theta$ is continuous;
the intermediate value theorem; the extreme value theorem}{
that for all $t\in J$ with $s<t$ and $\abs{\theta(t)-p}\ge\epsilon$ there exists $\tau\in(s,t]$
such that $\abs{\theta(\tau)-p}=\max_{r\in[s,\tau]}\abs{\theta(r)-p}=\epsilon$\dott}
\argument{\cref{eq:cluster-distance,eq:cluster-entry}; the fact that $g(s)<b$;
the fact that $D=\blockset{z\in U\colon\abs{z-p}<R}$; the fact that $\epsilon<R$;
the fact that for all $t\in J$ with $s<t$ and $\abs{\theta(t)-p}\ge\epsilon$ there exists $\tau\in(s,t]$
such that $\abs{\theta(\tau)-p}=\max_{r\in[s,\tau]}\abs{\theta(r)-p}=\epsilon$; the triangle inequality}{
that for all $\epsilon\in(0,R)$ there exists $s\in J$ such that for all $t\in J$
with $s<t$ it holds that $\abs{\theta(t)-p}<\epsilon$\dott}
\argument{the fact that for all $\epsilon\in(0,R)$ there exists $s\in J$ such that for all $t\in J$
with $s<t$ it holds that $\abs{\theta(t)-p}<\epsilon$; the assumption that $R>0$}{
that $\limsup_{t\to\sup J}\abs{\theta(t)-p}=0$\dott}
\end{aproof}

\subsection{Proofs of the main results}\label{sec:main-proofs}

\begin{athm}{proposition}{nri:annular}
Let $\mathcal S$ be an o-minimal structure, let $n\in\N$,
let $U\subseteq\R^n$ be open and definable, let $F\in C^1(U,\R)$ be definable,
let $A\subseteq U$ be definable, let $\mathsf M\in C(U,\R^{n\times n})$,
assume for all $x\in U$ that $\mathsf M(x)$ is symmetric and positive definite,
let $I\subseteq\R$ be convex, let $J=\operatorname{int}(I)$,
let $\theta\in C^1(I,U)$ satisfy for all $t\in J$ that
\begin{equation}\llabel{eq:end-flow}
 \theta'(t)=-(\mathsf M(\theta(t)))^{-1}\nabla F(\theta(t)),
\end{equation}
let $Z\subseteq\blockset{-1,1}$ be nonempty,
let $\mathcal C=\blockset{D\subseteq I\colon D\text{ is convex}}$,
and for every $z\in Z$ let $p_z\in\R^n$, $v_z\in\blockset{-1,1}$,
$T_z\in J$, $L_z,\epsilon_z\in(0,\infty)$, $\beta_z\in(0,1]$,
let $O_z=\blockset{r\in zJ\colon r>zT_z}$,
let $W_z=\blockset{y\in\R^n\colon(v_z=1)\lor(y\ne0)}$,
let $\phi_z\colon W_z\to W_z$ and $Q_z\colon W_z\to\R^{n\times n}$
satisfy for all $y\in W_z$ that, with the convention $0^0=1$,
\begin{equation}\llabel{eq:end-chart}
 \phi_z(y)=\abs y^{v_z-1}y
 \qquad\text{and}\qquad
 Q_z(y)=\mathrm{Id}+(v_z-1)\abs y^{v_z-1}yy^{\mathsf T},
\end{equation}
let $V_z=\blockset{y\in W_z\colon p_z+\phi_z(y)\in U}$,
let $B_z=\blockset{y\in\R^n\colon\abs y<\epsilon_z}$,
let $\mathcal M_z\in C(B_z,\R^{n\times n})$ be definable,
assume for all $y\in B_z$ that $\mathcal M_z(y)$ is symmetric and positive definite,
assume that $\mathcal M_z$ has the annular bound at $0$ with parameters
$\blockparen{L_z,\epsilon_z,\beta_z}$,
assume for all $y\in V_z\cap B_z$ with $y\ne0$ that
\begin{equation}\llabel{eq:end-conformal}
 \frac{\mathcal M_z(y)}{\operatorname{tr}\mathcal M_z(y)}
 =Q_z(y)\frac{\mathsf M(p_z+\phi_z(y))}
                 {\operatorname{tr}\mathsf M(p_z+\phi_z(y))}Q_z(y),
\end{equation}
assume for all $r\in O_z$ that $\theta(zr)-p_z\in W_z$,
and assume $\liminf_{r\to\sup O_z}\abs{\theta(zr)-p_z}^{v_z}=0$%
\cfadd{definition:o-minimal-structure}\cfadd{definition:definable-function}%
\cfadd{def:euclidean}\cfadd{def:annular} \cfload.
Then
\begin{enumerate}[label=(\roman*),ref=\roman*]
\item\llabel{it:limit}
it holds for all $z\in Z$ that $\limsup_{r\to\sup O_z}\abs{\theta(zr)-p_z}^{v_z}=0$,
\item\llabel{it:tail}
for all $z\in Z$ there exist $d\in O_z$, $e\in\blockset{0,1}$ such that
for all $r\in O_z\cap[d,\infty)$ it holds that $\mathbf 1_A(\theta(zr))=e$,
and
\item\llabel{it:union}
for all $s\in J$ with the property that $\mathsf M$ is definable and locally Lipschitz continuous
there exists $\mathcal H\subseteq\mathcal C$ such that
\begin{equation}\llabel{eq:end-union}
 \#\mathcal H<\infty
 \qquad\text{and}\qquad
 \theta^{-1}(A)\cap\bigcup_{z\in Z}\blockset{t\in I\colon z(t-s)\ge0}
 =\bigcup_{D\in\mathcal H}D.
\end{equation}
\end{enumerate}
\cfout
\end{athm}
\begin{aproof}
Throughout this proof let $z\in Z$, let $j\colon V_z\to U$ satisfy for all $y\in V_z$
that $j(y)=p_z+\phi_z(y)$, let $G=zF\circ j$, let $E=j^{-1}(A)$,
and let $Y\colon O_z\to W_z$ satisfy for all $r\in O_z$ that
$Y(r)=\phi_z(\theta(zr)-p_z)$ \cfload.
\argument{\cref{eq:end-chart}; the assumption that $v_z\in\blockset{-1,1}$;
the fact that for all $y\in\R^n$ it holds that
$yy^{\mathsf T}yy^{\mathsf T}=\abs y^2yy^{\mathsf T}$; the product rule}{
that $\phi_z\in C^1(W_z,W_z)$, that $\phi_z$ and $Q_z$ are definable,
and that for all $y\in W_z$ it holds that
\begin{equation}\llabel{eq:end-involution}
 \abs{\phi_z(y)}=\abs y^{v_z},\qquad \phi_z(\phi_z(y))=y,\qquad
 Q_z(\phi_z(y))=(Q_z(y))^{\mathsf T}=Q_z(y),
\end{equation}
\begin{equation}\llabel{eq:end-derivative}
 (Q_z(y))^2=\mathrm{Id},\qquad\text{and}\qquad
 D\phi_z(y)=\abs y^{v_z-1}Q_z(y)\dott
\end{equation}}
\argument{\cref{eq:end-involution,eq:end-derivative}; the assumption that $U$ is open and definable;
the assumption that $F\in C^1(U,\R)$; the assumption that $F$ and $A$ are definable;
the fact that $W_z$ is open and definable;
the fact that $V_z=\blockset{y\in W_z\colon p_z+\phi_z(y)\in U}$;
the fact that for all $y\in V_z$ it holds that $j(y)=p_z+\phi_z(y)$;
the fact that $G=zF\circ j$; the fact that $E=j^{-1}(A)$; the chain rule}{
that $V_z$ is open and definable, that $G\in C^1(V_z,\R)$, that $G$ and $E$ are definable,
and that for all $y\in V_z$ it holds that
\begin{equation}\llabel{eq:end-gradient}
 \nabla G(y)=z\abs y^{v_z-1}Q_z(y)\nabla F(j(y))\dott
\end{equation}}
\argument{\cref{eq:end-involution,eq:end-derivative}; the assumption that $\theta\in C^1(I,U)$;
the assumption that for all $r\in O_z$ it holds that $\theta(zr)-p_z\in W_z$;
the fact that for all $r\in O_z$ it holds that $Y(r)=\phi_z(\theta(zr)-p_z)$;
the assumption that $\liminf_{r\to\sup O_z}\abs{\theta(zr)-p_z}^{v_z}=0$}{
that $Y\in C^1(O_z,V_z)$, that $\liminf_{r\to\sup O_z}\abs{Y(r)}=0$,
and that for all $r\in O_z$ it holds that
\begin{equation}\llabel{eq:end-incidence}
 j(Y(r))=\theta(zr),\qquad \abs{Y(r)}=\abs{\theta(zr)-p_z}^{v_z},
 \qquad\text{and}\qquad \mathbf 1_E(Y(r))=\mathbf 1_A(\theta(zr))\dott
\end{equation}}
In the following let $h\colon V_z\to B_z$, $\lambda\colon V_z\to(0,\infty)$,
and $\mathsf N\colon V_z\to\R^{n\times n}$ satisfy for all $y\in V_z$ that
\begin{equation}\llabel{eq:end-metric}
 h(y)=\blockbracket[\big]{\max\blockset{1,2(\epsilon_z)^{-1}\abs y}}^{-1}y,\qquad
 \lambda(y)=\frac{\operatorname{tr}\mathcal M_z(h(y))}{\operatorname{tr}\mathsf M(j(y))},
\end{equation}
\begin{equation}\llabel{eq:end-field}
 \text{and}\qquad \mathsf N(y)=\lambda(y)Q_z(y)\mathsf M(j(y))Q_z(y),
\end{equation}
let $\mathbb B=\blockset{y\in\R^n\colon\abs y<\epsilon_z/2}$, and let $D=V_z\cap\mathbb B$ \cfload.
\argument{\cref{eq:end-involution,eq:end-derivative,eq:end-metric,eq:end-field};
the assumption that $\mathsf M$ and $\mathcal M_z$ are continuous;
the assumption that for all $x\in U$ it holds that $\mathsf M(x)$ is symmetric and positive definite;
the assumption that for all $y\in B_z$ it holds that $\mathcal M_z(y)$ is positive definite;
the fact that $j$ and $Q_z$ are continuous}{
that $\lambda\in C(V_z,(0,\infty))$, that $\mathsf N\in C(V_z,\R^{n\times n})$,
and that for all $y\in V_z$ it holds that $\mathsf N(y)$ is symmetric and positive definite\dott}
\argument{\cref{eq:end-conformal,eq:end-metric,eq:end-field};
the fact that for all $y\in D$ it holds that $h(y)=y$;
the fact that $D$ is open; the assumption that $n\in\N$;
the fact that $D\backslash\blockset{0}$ is dense in $D$;
the fact that $\mathsf N$ is continuous; the assumption that $\mathcal M_z$ is continuous}{
that $\mathsf N|_D=\mathcal M_z|_D$\dott}
\argument{the fact that $\mathbb B\subseteq B_z$;
the assumption that $\mathcal M_z$ is continuous and definable;
the assumption that $\mathcal M_z$ has the annular bound at $0$ with parameters
$\blockparen{L_z,\epsilon_z,\beta_z}$}{
that $\mathcal M_z|_{\mathbb B}$ is continuous and definable and that
$\mathcal M_z|_{\mathbb B}$ has the annular bound at $0$ with parameters
$\blockparen{L_z,\epsilon_z/2,\beta_z}$\dott}
\argument{the fact that $\mathsf N|_D=\mathcal M_z|_D$;
the fact that $\overline D\subseteq B_z$; the fact that $\overline D$ is compact;
the assumption that $\mathcal M_z$ is continuous;
the assumption that for all $y\in B_z$ it holds that $\mathcal M_z(y)$ is positive definite;
the fact that $y\mapsto(\mathcal M_z(y))^{-1}$ is continuous on $B_z$; the extreme value theorem}{
that there exists $k\in(0,\infty)$ such that for all $y\in D$ it holds that
$\norm{\mathsf N(y)}+\norm{(\mathsf N(y))^{-1}}\le k$\dott}
In the following let $\rho\colon O_z\to(0,\infty)$ satisfy for all $r\in O_z$ that
$\rho(r)=\abs{Y(r)}^{2(1-v_z)}\lambda(Y(r))$, again with $0^0=1$ \cfload.
\argument{\cref{eq:end-flow,eq:end-involution,eq:end-derivative,eq:end-gradient,eq:end-incidence,eq:end-metric,eq:end-field};
the fact that for all $r\in O_z$ it holds that $Y(r)=\phi_z(\theta(zr)-p_z)$ and
$\rho(r)=\abs{Y(r)}^{2(1-v_z)}\lambda(Y(r))$;
the fact that $\lambda\in C(V_z,(0,\infty))$; the chain rule}{
that $\rho\in C(O_z,(0,\infty))$ and that for all $r\in O_z$ it holds that
\begin{equation}\llabel{eq:end-speed}
 \begin{aligned}
 Y'(r)&=z\abs{Y(r)}^{1-v_z}Q_z(Y(r))\theta'(zr)\\
 &=-\abs{Y(r)}^{2(1-v_z)}Q_z(Y(r))(\mathsf M(j(Y(r))))^{-1}Q_z(Y(r))\nabla G(Y(r))\\
 &=-\rho(r)(\mathsf N(Y(r)))^{-1}\nabla G(Y(r))\dott
 \end{aligned}
\end{equation}}
\argument{\cref{eq:end-speed}; the fact that $O_z$ is nonempty, open, and convex;
the fact that $D=\blockset{y\in V_z\colon\abs y<\epsilon_z/2}$;
the fact that $V_z$ and $D$ are open and definable; the fact that $G\in C^1(V_z,\R)$;
the fact that $G|_D$ is definable;
the fact that for all $y\in V_z$ it holds that $\mathsf N(y)$ is symmetric and positive definite;
the fact that for all $y\in D$ it holds that $\norm{\mathsf N(y)}+\norm{(\mathsf N(y))^{-1}}\le k$;
the fact that $\rho\in C(O_z,(0,\infty))$; the fact that $Y\in C^1(O_z,V_z)$;
the fact that $\liminf_{r\to\sup O_z}\abs{Y(r)}=0$;
\cref{lem:open-cluster,eq:end-incidence}}{
that $\limsup_{r\to\sup O_z}\abs{Y(r)}=0$ and that for all $z\in Z$ it holds that
$\limsup_{r\to\sup O_z}\abs{\theta(zr)-p_z}^{v_z}=0$\dott}
\argument{\cref{eq:end-speed}; the fact that $Y\in C^1(O_z,V_z)$;
the fact that $\limsup_{r\to\sup O_z}\abs{Y(r)}=0$;
the fact that $\rho\in C(O_z,(0,\infty))$;
the fact that $V_z$ is open and definable; the fact that $E\subseteq V_z$;
the fact that $G$ and $E$ are definable;
the fact that $O_z$ is nonempty, open, and convex; the fact that $G\in C^1(V_z,\R)$;
the fact that for all $y\in V_z$ it holds that $\mathsf N(y)$ is symmetric and positive definite;
the fact that $D=V_z\cap\mathbb B$;
the fact that $\mathsf N|_D=\mathcal M_z|_D$;
the fact that $\mathcal M_z|_{\mathbb B}$ is continuous and definable;
the fact that $\mathcal M_z|_{\mathbb B}$ has the annular bound at $0$ with parameters
$\blockparen{L_z,\epsilon_z/2,\beta_z}$;
the fact that for all $y\in\mathbb B$ it holds that $\mathcal M_z(y)$ is symmetric and positive definite;
\cref{lem:open-limit,eq:end-incidence}}{
that for all $z\in Z$ there exist $d\in O_z$, $e\in\blockset{0,1}$ such that
for all $r\in O_z\cap[d,\infty)$ it holds that $\mathbf 1_A(\theta(zr))=e$\dott}
In the following let $s\in J$, $d\in O_z$, $e\in\blockset{0,1}$ satisfy for all
$r\in O_z\cap[d,\infty)$ that $\mathbf 1_A(\theta(zr))=e$,
assume that $\mathsf M$ is definable and locally Lipschitz continuous,
let $P=\theta^{-1}(A)$, let $a=\max\blockset{zs,d}$, and let $H=z[zs,a]$ \cfload.
\argument{the fact that $s,zd\in J$; the assumption that $I$ is convex;
the fact that $H=z[zs,a]$; the fact that $a=\max\blockset{zs,d}$}{
that $H\subseteq J$ and that $H$ is compact and convex\dott}
In the following let $c\in H$, $\eta\in\blockset{-1,1}$,
let $S=\blockset{r\in\eta J\colon r<\eta c}$, and let $x\colon S\to U$
satisfy for all $r\in S$ that $x(r)=\theta(\eta r)$ \cfload.
\argument{\cref{eq:end-flow}; the fact that $c\in J$;
the assumption that $\theta\in C^1(I,U)$;
the fact that $S=\blockset{r\in\eta J\colon r<\eta c}$;
the fact that for all $r\in S$ it holds that $x(r)=\theta(\eta r)$; the chain rule}{
that $S$ is nonempty, open, and convex, that $x\in C^1(S,U)$,
that $\sup S=\eta c$, that $\limsup_{r\to\sup S}\abs{x(r)-\theta(c)}=0$,
and that for all $r\in S$ it holds that
\begin{equation}\llabel{eq:end-interior}
 x'(r)=-(\mathsf M(x(r)))^{-1}\nabla(\eta F)(x(r))\dott
\end{equation}}
\argument{the fact that $\theta(c)\in U$; the assumption that $U$ is open;
the assumption that $\mathsf M$ is locally Lipschitz continuous}{
that there exist $\delta,\Lambda\in(0,\infty)$ with
$\blockset{y\in\R^n\colon\abs{y-\theta(c)}<\delta}\subseteq U$
such that for all $y,w\in U$ with $\max\blockset{\abs{y-\theta(c)},\abs{w-\theta(c)}}<\delta$
it holds that $\norm{\mathsf M(y)-\mathsf M(w)}\le \Lambda\abs{y-w}$\dott}
In the following let $\mathbb D=\blockset{y\in\R^n\colon\abs{y-\theta(c)}<\delta}$ \cfload.
\argument{the fact that $\mathbb D\subseteq U$; the assumption that $\mathsf M$ is definable;
the fact that for all $y,w\in \mathbb D$ it holds that $\norm{\mathsf M(y)-\mathsf M(w)}\le \Lambda\abs{y-w}$}{
that $\mathsf M|_{\mathbb D}$ is continuous and definable and that $\mathsf M|_{\mathbb D}$ has the annular bound
at $\theta(c)$ with parameters $\blockparen{\Lambda,\delta,1}$\dott}
\argument{\cref{eq:end-interior}; the fact that $S$ is nonempty, open, and convex;
the fact that $x\in C^1(S,U)$; the fact that $\limsup_{r\to\sup S}\abs{x(r)-\theta(c)}=0$;
the fact that $\eta F\in C^1(U,\R)$; the fact that $\eta F$ is definable;
the assumption that $U$ is open and definable; the assumption that $A$ is definable;
the assumption that for all $y\in U$ it holds that $\mathsf M(y)$ is symmetric and positive definite;
the fact that $\mathsf M|_{\mathbb D}$ is continuous and definable;
the fact that $\mathsf M|_{\mathbb D}$ has the annular bound at $\theta(c)$ with parameters $\blockparen{\Lambda,\delta,1}$;
the fact that $\mathbf 1_S|_S\in C(S,(0,\infty))$; \cref{lem:open-limit}}{
that there exist $u\in S$, $f\in\blockset{0,1}$ such that for all $r\in S\cap[u,\infty)$
it holds that $\mathbf 1_A(x(r))=f$\dott}
\argument{the fact that $\eta u,c\in J$; the fact that $u<\eta c$;
the fact that $J$ is convex; the fact that $S=\blockset{r\in\eta J\colon r<\eta c}$}{
that for all $t\in\R$ with $0<\eta(c-t)<\eta c-u$ it holds that
$t\in J$ and $\eta t\in S\cap[u,\infty)$\dott}
\argument{the fact that $\eta c-u>0$;
the fact that for all $t\in\R$ with $0<\eta(c-t)<\eta c-u$ it holds that
$t\in J$ and $\eta t\in S\cap[u,\infty)$;
the fact that for all $r\in S\cap[u,\infty)$ it holds that $\mathbf 1_A(\theta(\eta r))=f$;
the fact that $\eta^2=1$; the fact that $P=\theta^{-1}(A)$}{
that for all $c\in H$, $\eta\in\blockset{-1,1}$ there exist $b\in(0,\infty)$,
$g\in\blockset{0,1}$ such that for all $t\in\R$ with $0<\eta(c-t)<b$ it holds that
\begin{equation}\llabel{eq:end-side}
 \mathbf 1_P(t)=g\dott
\end{equation}}
In the following let $\mathcal V\subseteq H\times(0,\infty)$ satisfy
\begin{equation}\llabel{eq:end-cover}
 \mathcal V=\blockset[\big]{\blockparen{q,r}\in H\times(0,\infty)\colon
 P\cap(q-r,q)\text{ and }P\cap(q,q+r)\text{ are convex}}\ifnocf.
\end{equation}
\cfload[.]
\argument{\cref{eq:end-side};
the fact that for all $\gamma,\xi\in(0,\infty)$ it holds that
$(0,\gamma)\cap(0,\xi)=(0,\min\blockset{\gamma,\xi})\ne\emptyset$}{
that for all $q\in H$ there exist $r\in(0,\infty)$, $\mu,\nu\in\blockset{0,1}$ such that
for all $\tau\in(0,r)$ it holds that $\mathbf 1_P(q-\tau)=\mu$ and $\mathbf 1_P(q+\tau)=\nu$\dott}
\argument{\cref{eq:end-cover};
the fact that for all $q\in H$ there exist $r\in(0,\infty)$, $\mu,\nu\in\blockset{0,1}$ such that
for all $\tau\in(0,r)$ it holds that $\mathbf 1_P(q-\tau)=\mu$ and $\mathbf 1_P(q+\tau)=\nu$;
the fact that for all $l,r\in\R$, $g\in\blockset{0,1}$ with $l<r$ and with the property that
for all $t\in(l,r)$ it holds that $\mathbf 1_P(t)=g$ we have that $P\cap(l,r)$ is convex}{
that for all $q\in H$ there exists $r\in(0,\infty)$ such that $\blockparen{q,r}\in\mathcal V$\dott}
\argument{the fact that $H$ is compact;
the fact that for all $q\in H$ there exists $r\in(0,\infty)$ such that $\blockparen{q,r}\in\mathcal V$;
the fact that for all $\blockparen{q,r}\in\mathcal V$ it holds that $q\in(q-r,q+r)$ and that $(q-r,q+r)$ is open;
the Heine--Borel theorem}{
that there exists $\mathcal W\subseteq\mathcal V$ such that $\#\mathcal W<\infty$
and $H\subseteq\bigcup_{\blockparen{q,r}\in\mathcal W}(q-r,q+r)$\dott}
\argument{\cref{eq:end-cover}; the fact that $\mathcal W\subseteq\mathcal V$;
the fact that for all $\blockparen{q,r}\in\mathcal W$ it holds that
$(q-r,q+r)=(q-r,q)\cup\blockset{q}\cup(q,q+r)$;
the fact that $H$ is convex; the fact that $H\subseteq I$}{
that for all $\blockparen{q,r}\in\mathcal W$ there exists $\mathcal D\subseteq\mathcal C$ such that
$\#\mathcal D\le3$ and $P\cap H\cap(q-r,q+r)=\bigcup_{N\in\mathcal D}N$\dott}
\argument{the fact that $\#\mathcal W<\infty$;
the fact that $H\subseteq\bigcup_{\blockparen{q,r}\in\mathcal W}(q-r,q+r)$;
the fact that for all $\blockparen{q,r}\in\mathcal W$ there exists $\mathcal D\subseteq\mathcal C$ such that
$\#\mathcal D\le3$ and $P\cap H\cap(q-r,q+r)=\bigcup_{N\in\mathcal D}N$}{
that there exists $\mathcal P\subseteq\mathcal C$ such that
$\#\mathcal P<\infty$ and $P\cap H=\bigcup_{N\in\mathcal P}N$\dott}
In the following let $R=\blockset{t\in J\colon zt>a}$ and for every $\zeta\in Z$
let $K_\zeta=\blockset{t\in I\colon\zeta(t-s)\ge0}$ \cfload.
\argument{the fact that $a=\max\blockset{zs,d}$; the fact that $d\in O_z$;
the assumption that for all $r\in O_z\cap[d,\infty)$ it holds that $\mathbf 1_A(\theta(zr))=e$;
the fact that $R$ is convex; the fact that $H=z[zs,a]$;
the assumption that $I$ is convex; the fact that $J=\operatorname{int}(I)$}{
that $K_z\cap J=H\cup R$, $\#(K_z\backslash J)\le1$,
and $P\cap R\in\blockset{\emptyset,R}$\dott}
\argument{the fact that $K_z\cap J=H\cup R$; the fact that $\#(K_z\backslash J)\le1$;
the fact that $P\cap R\in\blockset{\emptyset,R}$;
the fact that $\#\mathcal P<\infty$; the fact that $P\cap H=\bigcup_{N\in\mathcal P}N$;
the fact that $P\cap R\in\mathcal C$; the fact that $P\cap(K_z\backslash J)\in\mathcal C$}{
that for all $z\in Z$ there exists $\mathcal G_z\subseteq\mathcal C$ such that
$\#\mathcal G_z<\infty$ and $P\cap K_z=\bigcup_{N\in\mathcal G_z}N$\dott}
\argument{the fact that $\# Z\le2$; the fact that $P=\theta^{-1}(A)$;
the fact that for all $z\in Z$ it holds that $K_z=\blockset{t\in I\colon z(t-s)\ge0}$;
the fact that for all $z\in Z$ there exists $\mathcal G_z\subseteq\mathcal C$ such that
$\#\mathcal G_z<\infty$ and $P\cap K_z=\bigcup_{N\in\mathcal G_z}N$}{
that for all $s\in J$ with the property that $\mathsf M$ is definable and locally Lipschitz continuous
there exists $\mathcal H\subseteq\mathcal C$ such that $\#\mathcal H<\infty$ and
$\theta^{-1}(A)\cap\bigcup_{z\in Z}\blockset{t\in I\colon z(t-s)\ge0}=\bigcup_{N\in\mathcal H}N$\dott}
\end{aproof}

\cfclear\cfconsiderloaded{nri:unified}\def\blockresult{nri:unified}
\begin{aproof}
Throughout this proof let $J=\operatorname{int}(I)$, let $Z=\blockset{z}$,
let $O=\blockset{r\in zJ\colon r>zT}$,
let $W=\blockset{y\in\R^n\colon(v=1)\lor(y\ne0)}$,
let $\phi\colon W\to W$ and $P\colon W\to\R^{n\times n}$ satisfy for all $y\in W$ that
$\phi(y)=\abs y^{v-1}y$ and $P(y)=\mathrm{Id}+(v-1)\abs y^{v-1}yy^{\mathsf T}$,
and let $V=\blockset{y\in W\colon p+\phi(y)\in U}$%
\cfadd{def:euclidean}\cfadd{definition:definable-function} \cfload.
\argument{\cref{eq:unified-flow}; the assumption that $F$ is definable;
the fact that $U=\blockset{x\in\R^n\colon\exists\,u\in\R\colon(x,u)\in\operatorname{Graph}(F)}$;
the assumption that $F\in C^1(U,\R)$}{
that $U$ and $-F$ are definable, that $-F\in C^1(U,\R)$,
and that for all $t\in J$ it holds that
$\theta'(t)=-(\mathsf M(\theta(t)))^{-1}\nabla(-F)(\theta(t))$\dott}
\argument{the assumption that for all $t\in J$ with $z(t-T)\ge0$ it holds that
$\abs{\theta(t)-p}>-v-1$;
the assumption that $\iota(p)=0$;
the assumption that for all $x\in\R^n\backslash\blockset{p}$ it holds that
$\iota(x)=\abs{x-p}^{v-1}(x-p)$;
the assumption that $v\in\blockset{-1,1}$}{
that for all $r\in O$ it holds that $\theta(zr)-p\in W$ and
$\abs{\iota(\theta(zr))}=\abs{\theta(zr)-p}^v$\dott}
\argument{the fact that $\sup O=\sup(zI)=zb$;
the fact that for all $r\in O$ it holds that $\abs{\iota(\theta(zr))}=\abs{\theta(zr)-p}^v$;
the assumption that $\liminf_{t\to b}\abs{\iota(\theta(t))}=0$}{
that $\liminf_{r\to\sup O}\abs{\theta(zr)-p}^v=0$\dott}
\argument{the assumption that $\mathcal M$ is locally Lipschitz continuous;
the fact that $0\in B$; the fact that $B$ is open}{
that there exist $\delta\in(0,\varepsilon)$, $L\in(0,\infty)$ such that for all $y,w\in B$
with $\max\blockset{\abs y,\abs w}<\delta$ it holds that
$\norm{\mathcal M(y)-\mathcal M(w)}\le L\abs{y-w}$\dott}
In the following let $\mathbb B=\blockset{y\in\R^n\colon\abs y<\delta}$ \cfload.
\argument{the fact that $\mathbb B\subseteq B$; the assumption that $\mathcal M$ is definable;
the fact that for all $y,w\in \mathbb B$ it holds that $\norm{\mathcal M(y)-\mathcal M(w)}\le L\abs{y-w}$}{
that $\mathcal M|_{\mathbb B}$ is continuous and definable and that $\mathcal M|_{\mathbb B}$
has the annular bound at $0$ with parameters $\blockparen{L,\delta,1}$\cfadd{def:annular}\dott}
\argument{the assumption that for all $y,w\in\R^n\backslash\blockset{0}$ it holds that
$j(y)=p+\abs y^{v-1}y$ and $Q(y)w=w+(v-1)\abs y^{-2}\langle y,w\rangle y$;
the fact that for all $y\in W\backslash\blockset{0}$ it holds that
$\iota(p+\phi(y))=y$ and $(v-1)\abs y^{v-1}=(v-1)\abs y^{-2}$;
the assumption that $\Omega=\iota(U\backslash\blockset{p})\cap B$}{
that for all $y\in V\cap \mathbb B$ with $y\ne0$ it holds that
\begin{equation}\llabel{eq:main-chart}
 y\in\Omega,\qquad j(y)=p+\phi(y),\qquad Q(y)=P(y),
 \qquad\text{and}\qquad (P(y))^2=\mathrm{Id}\dott
\end{equation}}
\argument{\cref{eq:unified-metric,eq:main-chart}; the fact that for all $X,Y\in\R^{n\times n}$ it holds that
$\operatorname{tr}(XY)=\operatorname{tr}(YX)$;
the fact that for all $y\in\Omega$ it holds that $\operatorname{tr}\mathsf M(j(y))>0$ and
$\operatorname{tr}\mathcal M(y)>0$;
the assumption that for all $y\in\Omega$ it holds that $a(y)>0$}{
that for all $y\in V\cap \mathbb B$ with $y\ne0$ it holds that
\begin{equation}\llabel{eq:main-normalized}
 \operatorname{tr}\mathcal M(y)=a(y)\operatorname{tr}\mathsf M(j(y))
 \qquad\text{and}\qquad
 \frac{\mathcal M(y)}{\operatorname{tr}\mathcal M(y)}
 =P(y)\frac{\mathsf M(j(y))}{\operatorname{tr}\mathsf M(j(y))}P(y)\dott
\end{equation}}
\argument{\cref{eq:main-chart,eq:main-normalized}; the fact that $Z=\blockset{z}$;
the assumption that $s,T\in J$; the assumption that $I$ is convex; the assumption that $U$ is open;
the fact that $U$ and $-F$ are definable; the fact that $-F\in C^1(U,\R)$;
the assumption that $A$ is definable; the assumption that $\theta\in C^1(I,U)$;
the fact that for all $t\in J$ it holds that
$\theta'(t)=-(\mathsf M(\theta(t)))^{-1}\nabla(-F)(\theta(t))$;
the assumption that $\mathsf M$ is definable and locally Lipschitz continuous;
the assumption that $\mathsf M(U)\cup\mathcal M(B)\subseteq\mathbb S$;
the fact that $\mathcal M|_{\mathbb B}$ is continuous and definable;
the fact that $\mathcal M|_{\mathbb B}$ has the annular bound at $0$ with parameters $\blockparen{L,\delta,1}$;
the fact that for all $r\in O$ it holds that $\theta(zr)-p\in W$;
the fact that $\liminf_{r\to\sup O}\abs{\theta(zr)-p}^v=0$;
\cref{nri:annular.it:union} of \cref{nri:annular}}{
that there exists $\mathcal H\subseteq\blockset{D\subseteq I\colon D\text{ is convex}}$
such that $\#\mathcal H<\infty$ and
$\theta^{-1}(A)\cap\blockset{t\in I\colon z(t-s)\ge0}=\bigcup_{D\in\mathcal H}D$\dott}
\end{aproof}

\cfclear\cfconsiderloaded{thm:finite-union}\def\blockresult{thm:finite-union}
\begin{aproof}
Throughout this proof let $J=\operatorname{int}(I)$, let $s\in J$, $z\in\blockset{-1,1}$,
let $b=z\blockparen{\sup(zI)}$, let $m=\liminf_{t\to b}\abs{\theta(t)}$,
let $\mathcal C=\blockset{D\subseteq I\colon D\text{ is convex}}$,
for every $\zeta\in\blockset{-1,1}$ let $K_\zeta=\blockset{t\in I\colon\zeta(t-s)\ge0}$,
and for every $p\in\R^n$, $v\in\blockset{-1,1}$ let $\iota_{p,v}\colon\R^n\to\R^n$
satisfy for all $x\in\R^n$ that
\begin{equation}\llabel{eq:euclidean-chart}
 \iota_{p,v}(x)=(\abs{x-p}+\mathbf 1_{\blockset{p}}(x))^{v-1}(x-p)%
 \cfadd{def:euclidean}\ifnocf.
\end{equation}
\cfload[.]
We claim that there exist $p\in\R^n$, $v\in\blockset{-1,1}$, $T\in J$ such that
\begin{equation}\llabel{eq:euclidean-end}
 \liminf_{t\to b}\abs{\iota_{p,v}(\theta(t))}=0
 \qquad\text{and}\qquad
 \forall\,t\in \blockset{r\in J\colon z(r-T)\ge0}\colon \abs{\theta(t)-p}>-v-1.
\end{equation}
To prove \cref{eq:euclidean-end}, we distinguish between the case $m<\infty$ and the case $m=\infty$.
\argument{the fact that $m\in[0,\infty]$}{that $(m<\infty)\lor(m=\infty)$\dott}
We first prove \cref{eq:euclidean-end} in the case $m<\infty$.
\argument{the assumption that $m<\infty$; the fact that $m=\liminf_{t\to b}\abs{\theta(t)}$;
the fact that $b=z\blockparen{\sup(zJ)}$; the sequential characterization of the lower limit}{
that there exists $\blockparen{t_i}_{i\in\N}\in J^{\N}$ such that
$\liminf_{i\to\infty}zt_i=zb$ and $\sup_{i\in\N}\abs{\theta(t_i)}\le m+1$\dott}
\argument{the fact that $\sup_{i\in\N}\abs{\theta(t_i)}\le m+1$;
the fact that $\liminf_{i\to\infty}zt_i=zb$; the fact that $zb=\sup(zI)$;
the Bolzano--Weierstrass theorem}{
that there exists $q\in\R^n$ such that $\liminf_{t\to b}\abs{\theta(t)-q}=0$\dott}
\argument{\cref{eq:euclidean-chart}; the fact that $\liminf_{t\to b}\abs{\theta(t)-q}=0$;
the fact that for all $t\in J$ it holds that $\abs{\theta(t)-q}\ge0>-2$;
the fact that $s\in J$}{
that there exist $p\in\R^n$, $v\in\blockset{-1,1}$, $T\in J$ with $\blockparen{p,v,T}=\blockparen{q,1,s}$ such that
$\liminf_{t\to b}\abs{\iota_{p,v}(\theta(t))}=0$ and
$\forall\,t\in \blockset{r\in J\colon z(r-T)\ge0}\colon\abs{\theta(t)-p}>-v-1$\dott}
This proves \cref{eq:euclidean-end} in the case $m<\infty$.
Finally, we prove \cref{eq:euclidean-end} in the case $m=\infty$.
\argument{the assumption that $m=\infty$; the fact that $m=\liminf_{t\to b}\abs{\theta(t)}$;
the fact that $b=z\blockparen{\sup(zJ)}$}{
that there exists $u\in J$ such that for all $t\in J$ with $z(t-u)\ge0$
it holds that $\abs{\theta(t)}>1$\dott}
\argument{\cref{eq:euclidean-chart}; the fact that for all $t\in J$ with $z(t-u)\ge0$
it holds that $\abs{\theta(t)}>1$;
the fact that for all $x\in\R^n\backslash\blockset{0}$ it holds that
$\abs{\iota_{0,-1}(x)}=\abs x^{-1}$;
the fact that $\liminf_{t\to b}\abs{\theta(t)}=\infty$}{
that there exist $p\in\R^n$, $v\in\blockset{-1,1}$, $T\in J$ with $\blockparen{p,v,T}=\blockparen{0,-1,u}$ such that
$\liminf_{t\to b}\abs{\iota_{p,v}(\theta(t))}=0$ and
$\forall\,t\in \blockset{r\in J\colon z(r-T)\ge0}\colon\abs{\theta(t)-p}>-v-1$\dott}
This proves \cref{eq:euclidean-end} in the case $m=\infty$.
We have thus proved \cref{eq:euclidean-end}.
In the following let $B=\blockset{y\in\R^n\colon\abs y<1}$,
let $\Omega=\iota_{p,v}(U\backslash\blockset{p})\cap B$,
let $j\colon\R^n\to\R^n$ and $Q\colon\R^n\to\R^{n\times n}$ satisfy for all $y\in\R^n$ that
\begin{equation}\llabel{eq:euclidean-inverse}
 j(y)=p+\iota_{0,v}(y)
 \qquad\text{and}\qquad
 Q(y)=\mathrm{Id}+\frac{(v-1)yy^{\mathsf T}}{\abs y^2+\mathbf 1_{\blockset{0}}(y)},
\end{equation}
let $\mathsf M\colon U\to\R^{n\times n}$ satisfy for all $x\in U$ that $\mathsf M(x)=\mathrm{Id}$,
let $\mathcal M\colon B\to\R^{n\times n}$ satisfy for all $y\in B$ that $\mathcal M(y)=\mathrm{Id}$,
and let $a\colon\Omega\to(0,\infty)$ satisfy for all $y\in\Omega$ that $a(y)=1$ \cfload.
\argument{the assumption that $F$ is definable;
the fact that $U=\blockset{x\in\R^n\colon\exists\,u\in\R\colon(x,u)\in\operatorname{Graph}(F)}$;
\cref{eq:euclidean-chart}; the fact that $\Omega=\iota_{p,v}(U\backslash\blockset{p})\cap B$;
the fact that $\mathsf M(U)=\mathcal M(B)=\blockset{\mathrm{Id}}$;
the fact that for all $y\in\Omega$ it holds that $a(y)=1$}{
that $U$, $\Omega$, and $a$ are definable and that $\mathsf M$ and $\mathcal M$ are definable
and locally Lipschitz continuous\cfadd{definition:definable-function}\dott}
\argument{\cref{eq:euclidean-chart,eq:euclidean-inverse};
the fact that $v^2=1$; the fact that for all $y\in\R^n$ it holds that
$yy^{\mathsf T}yy^{\mathsf T}=\abs y^2yy^{\mathsf T}$;
the fact that $\Omega=\iota_{p,v}(U\backslash\blockset{p})\cap B$;
the fact that $\mathsf M(U)=\mathcal M(B)=\blockset{\mathrm{Id}}$;
the fact that for all $y\in\Omega$ it holds that $a(y)=1$}{
that for all $y\in\Omega$ it holds that
\begin{equation}\llabel{eq:euclidean-metric}
 y\ne0,\qquad j(y)\in U,\qquad\text{and}\qquad
 a(y)Q(y)\mathsf M(j(y))Q(y)=(Q(y))^2=\mathrm{Id}=\mathcal M(y)\dott
\end{equation}}
\argument{\cref{eq:finite-union-flow,eq:euclidean-chart,eq:euclidean-end,eq:euclidean-inverse,eq:euclidean-metric};
the assumption that $U$ is open; the assumption that $F\in C^1(U,\R)$;
the assumption that $F$ and $A$ are definable; the assumption that $I$ is convex;
the assumption that $\theta\in C^1(I,U)$; the fact that $s,T\in J$;
the fact that $\mathsf M(U)=\mathcal M(B)=\blockset{\mathrm{Id}}$;
the fact that for all $t\in I$ it holds that
$(\mathsf M(\theta(t)))^{-1}\nabla F(\theta(t))=\nabla F(\theta(t))$;
the fact that $\mathrm{Id}$ is symmetric and positive definite;
the fact that $\mathsf M$ and $\mathcal M$ are definable and locally Lipschitz continuous;
the fact that $a$ is definable; \cref{nri:unified}}{
that for all $z\in\blockset{-1,1}$ there exists $\mathcal G_z\subseteq\mathcal C$ such that
$\#\mathcal G_z<\infty$ and $\theta^{-1}(A)\cap K_z=\bigcup_{D\in\mathcal G_z}D$\dott}
\argument{the fact that $K_{-1}\cup K_1=I$;
the fact that for all $z\in\blockset{-1,1}$ there exists $\mathcal G_z\subseteq\mathcal C$ such that
$\#\mathcal G_z<\infty$ and $\theta^{-1}(A)\cap K_z=\bigcup_{D\in\mathcal G_z}D$}{
that there exists $\mathcal H\subseteq\mathcal C$ such that $\#\mathcal H<\infty$
and $\theta^{-1}(A)=\bigcup_{D\in\mathcal H}D$\dott}
\end{aproof}

\cfclear\cfconsiderloaded{cor:locally-definable}\def\blockresult{cor:locally-definable}
\begin{aproof}
Throughout this proof let $J=\operatorname{int}(I)$,
let $L=\blockset{t\in I\colon z(t-s)\ge0}$,
let $G=-zF$, let $x\colon zJ\to U$ satisfy for all $r\in zJ$ that $x(r)=\theta(zr)$,
let $\mathsf M\colon U\to\R^{n\times n}$ satisfy for all $y\in U$ that $\mathsf M(y)=\mathrm{Id}$,
let $\mathcal O=\blockset{V\subseteq U\colon V\text{ is open}}$,
and let $\mathcal V\subseteq\mathcal O$ satisfy
\begin{equation}\llabel{eq:local-balls}
 \mathcal V=\blockset[\big]{V\in\mathcal O\colon V,F|_V,\text{ and }A\cap V\text{ are definable}}%
 \cfadd{definition:locally-definable-function}\cfadd{definition:definable-function}\ifnocf.
\end{equation}
\cfload[.]
\argument{\cref{eq:local-balls}; the assumption that $U$ is open;
the assumption that $F$ is locally definable; the assumption that $A$ is locally definable in $U$;
the fact that for all $q\in U$, $r\in(0,\infty)$ it holds that
$\blockset{y\in\R^n\colon\abs{y-q}<r}$ is open and definable;
the fact that for all $V\subseteq U$ it holds that
$\operatorname{Graph}(F|_V)=\operatorname{Graph}(F)\cap(V\times\R)$}{
that for all $q\in U$ there exists $r\in(0,\infty)$ such that
$\blockset{y\in\R^n\colon\abs{y-q}<r}\in\mathcal V$\dott}
\argument{the assumption that $a\in U$;
the fact that for all $q\in U$ there exists $r\in(0,\infty)$ such that
$\blockset{y\in\R^n\colon\abs{y-q}<r}\in\mathcal V$}{
that there exists $R\in(0,\infty)$ such that $\blockset{y\in\R^n\colon\abs{y-a}<R}\in\mathcal V$\dott}
In the following let $D=\blockset{y\in\R^n\colon\abs{y-a}<R}$ \cfload.
\argument{the assumption that
$\liminf_{t\to z\sup(zI)}\abs{\theta(t)-a}=0$;
the fact that $\sup(zJ)=\sup(zI)$; the fact that for all $r\in zJ$ it holds that $x(r)=\theta(zr)$}{
that $\liminf_{r\to\sup(zJ)}\abs{x(r)-a}=0$\dott}
\argument{\cref{eq:locally-definable-flow,eq:local-balls};
the assumption that $F\in C^1(U,\R)$; the assumption that $\theta\in C^1(I,U)$;
the fact that $D\in\mathcal V$; the fact that $G=-zF$;
the fact that for all $r\in zJ$ it holds that $x(r)=\theta(zr)$;
the fact that for all $y\in U$ it holds that $\mathsf M(y)=\mathrm{Id}$; the chain rule}{
that $G\in C^1(U,\R)$, that $D$ and $G|_D$ are definable, that $x\in C^1(zJ,U)$,
and that for all $r\in zJ$ it holds that
\begin{equation}\llabel{eq:local-sign}
 x'(r)=z\nabla F(x(r))=-(\mathsf M(x(r)))^{-1}\nabla G(x(r))\dott
\end{equation}}
\argument{\cref{eq:local-sign}; the fact that $zJ$ is nonempty, open, and convex;
the assumption that $U$ is open; the fact that $D=\blockset{y\in U\colon\abs{y-a}<R}$;
the fact that $D$ and $G|_D$ are definable; the fact that $G\in C^1(U,\R)$;
the fact that for all $y\in U$ it holds that $\mathsf M(y)$ is symmetric and positive definite;
the fact that for all $y\in D$ it holds that $\norm{\mathsf M(y)}+\norm{(\mathsf M(y))^{-1}}=2$;
the fact that $\mathbf 1_{zJ}|_{zJ}\in C(zJ,(0,\infty))$;
the fact that $x\in C^1(zJ,U)$; the fact that for all $r\in zJ$ it holds that $x(r)=\theta(zr)$;
the fact that $\liminf_{r\to\sup(zJ)}\abs{x(r)-a}=0$;
\cref{lem:open-cluster}}{
that
\begin{equation}\llabel{eq:local-limits}
 \limsup_{r\to\sup(zJ)}\abs{\theta(zr)-a}=0\dott
\end{equation}}
The convergence in \cref{eq:local-limits}, together with continuity
of \(\theta\) and \(a\in U\), implies that
\(K=\overline{\theta(L)}\) is a compact subset of \(U\).
Indeed, the curve \(r\mapsto\theta(zr)\) on \(zL\) extends
continuously to its terminal end by the value \(a\), and its other
end is the interior time \(zs\). Its image closure is therefore
compact, also when the terminal end is infinite.

By \cref{eq:local-balls}, the family \(\mathcal V\) covers \(U\).
Choose a finite subfamily \(\mathcal W\subseteq\mathcal V\) covering
\(K\), and put \(W=\bigcup_{V\in\mathcal W}V\). Then \(W\) is open
and definable, and both \(F|_W\) and \(A\cap W\) are definable,
since
\[
 \operatorname{Graph}(F|_W)
 =\bigcup_{V\in\mathcal W}\operatorname{Graph}(F|_V),
 \qquad A\cap W=\bigcup_{V\in\mathcal W}(A\cap V).
\]
The interval \(L\) is convex with nonempty interior, and
\(\theta|_L\in C^1(L,W)\) solves the gradient equation for \(F|_W\).
Apply \cref{thm:finite-union} to this restricted trajectory and
target \(A\cap W\). Its inverse image is
\(\theta^{-1}(A)\cap L\), which proves the assertion.
\end{aproof}

\subsection{A sufficient decay condition at infinity}

\begin{athm}{lemma}{lem:exterior-decay}
Let $\mathcal S$ be an o-minimal structure, let $n\in\N$, $R,L\in(0,\infty)$, $\beta\in(0,1]$,
let $E=\blockset{x\in\R^n\colon\abs x>R}$,
let $\mathsf M\in C^1(E,\R^{n\times n})$ be definable,
assume for all $x\in E$ that $\mathsf M(x)$ is symmetric and positive definite,
assume for all $x\in E$ that
\begin{equation}\llabel{nri:decay}
 \norm{\mathsf M(x)-\mathrm{Id}}\le L\abs x^{-\beta}
 \qquad\text{and}\qquad \norm{D\mathsf M(x)}\le L\abs x^{-1-\beta},
\end{equation}
let $B=\blockset{y\in\R^n\colon\abs y<R^{-1}}$, let $V=B\backslash\blockset{0}$,
let $j\colon V\to E$ and $Q\colon V\to\R^{n\times n}$ satisfy for all $y\in V$ that
$j(y)=\abs y^{-2}y$ and $Q(y)=\mathrm{Id}-2\abs y^{-2}yy^{\mathsf T}$,
let $\mathcal M\colon B\to\R^{n\times n}$ satisfy $\mathcal M(0)=\mathrm{Id}$,
and assume for all $y\in V$ that $\mathcal M(y)=Q(y)\mathsf M(j(y))Q(y)$%
\cfadd{definition:o-minimal-structure}\cfadd{definition:definable-function}%
\cfadd{def:euclidean} \cfload.
Then
\cfadd{def:annular}%
\begin{enumerate}[label=(\roman*),ref=\roman*]
\item\llabel{it:continuous}
it holds that $\mathcal M$ is continuous and definable,
\item\llabel{it:positive}
it holds for all $y\in B$ that $\mathcal M(y)$ is symmetric and positive definite,
and
\item\llabel{it:bound}
it holds that $\mathcal M$ has the annular bound at $0$ with parameters
$\blockparen{18L,R^{-1},\beta}$.
\end{enumerate}
\cfout
\end{athm}
\begin{aproof}
Throughout this proof let $u\colon V\to\R^n$ and $H\colon V\to\R^{n\times n}$
satisfy for all $y\in V$ that $u(y)=\abs y^{-1}y$ and $H(y)=\mathsf M(j(y))-\mathrm{Id}$ \cfload.
\argument{the assumption that for all $y\in V$ it holds that $j(y)=\abs y^{-2}y$
and $Q(y)=\mathrm{Id}-2\abs y^{-2}yy^{\mathsf T}$;
the fact that for all $y\in V$ it holds that $u(y)=\abs y^{-1}y$;
the product rule}{
that $j$, $Q$, and $u$ are definable and continuously differentiable and that for all $y\in V$ it holds that
\begin{equation}\llabel{eq:decay-reflection}
 \abs{j(y)}=\abs y^{-1},\qquad \abs{u(y)}=1,\qquad
 (Q(y))^{\mathsf T}=Q(y)=\mathrm{Id}-2u(y)u(y)^{\mathsf T},
\end{equation}
\begin{equation}\llabel{eq:decay-differentials}
 (Q(y))^2=\mathrm{Id},\qquad Dj(y)=\abs y^{-2}Q(y),
 \qquad\text{and}\qquad Du(y)=\abs y^{-1}(\mathrm{Id}-u(y)u(y)^{\mathsf T})\dott
\end{equation}}
\argument{\cref{eq:decay-reflection,eq:decay-differentials}; the assumption that $\mathsf M$ is definable;
the assumption that $\mathsf M\in C^1(E,\R^{n\times n})$;
the assumption that for all $x\in E$ it holds that $\mathsf M(x)$ is symmetric and positive definite;
the assumption that $\mathcal M(0)=\mathrm{Id}$;
the assumption that for all $y\in V$ it holds that $\mathcal M(y)=Q(y)\mathsf M(j(y))Q(y)$;
the fact that for all $y\in V$ it holds that $H(y)=\mathsf M(j(y))-\mathrm{Id}$}{
that $\mathcal M$ is definable, that $\mathcal M|_V\in C^1(V,\R^{n\times n})$,
that for all $y\in B$ it holds that $\mathcal M(y)$ is symmetric and positive definite,
and that for all $y\in V$ it holds that
\begin{equation}\llabel{eq:decay-difference}
 \mathcal M(y)-\mathrm{Id}=Q(y)H(y)Q(y)\dott
\end{equation}}
\argument{\cref{nri:decay,eq:decay-reflection,eq:decay-differentials,eq:decay-difference};
the fact that for all $y\in V$ it holds that $H(y)=\mathsf M(j(y))-\mathrm{Id}$;
the chain rule; the product rule; the triangle inequality}{
that for all $y\in V$ it holds that
\begin{equation}\llabel{eq:decay-bounds}
 \norm{\mathcal M(y)-\mathrm{Id}}=\norm{H(y)}\le L\abs y^\beta,\qquad
 \norm{DH(y)}\le L\abs y^{1+\beta}\abs y^{-2}=L\abs y^{\beta-1},
\end{equation}
\begin{equation}\llabel{eq:decay-reflection-bound}
 \text{and}\qquad \norm{DQ(y)}\le4\norm{Du(y)}\le4\abs y^{-1}\dott
\end{equation}}
\argument{\cref{eq:decay-bounds}; the assumption that $\beta>0$;
the assumption that $\mathcal M(0)=\mathrm{Id}$;
the fact that $\mathcal M|_V$ is continuous; the fact that $V=B\backslash\blockset{0}$}{
that $\mathcal M$ is continuous\dott}
\argument{\cref{eq:decay-difference,eq:decay-bounds,eq:decay-reflection-bound};
the fact that for all $y\in V$ it holds that $\norm{Q(y)}=1$;
the product rule; the triangle inequality}{
that for all $y\in V$ it holds that
\begin{equation}\llabel{eq:decay-derivative}
 \norm{D\mathcal M(y)}
 \le 2\norm{DQ(y)}\norm{H(y)}+\norm{DH(y)}
 \le 9L\abs y^{\beta-1}\dott
\end{equation}}
In the following let $y\in V$, $w\in B$ and assume $2\abs{y-w}\le\abs y$ \cfload.
\argument{the fact that $B$ is convex; the fact that $y,w\in B$; the fact that $y\ne0$;
the assumption that $2\abs{y-w}\le\abs y$; the reverse triangle inequality}{
that for all $t\in[0,1]$ it holds that $y+t(w-y)\in B$ and
$\abs{y+t(w-y)}\ge\abs y-\abs{w-y}\ge\abs y/2>0$\dott}
\argument{\cref{eq:decay-derivative}; the fact that $\mathcal M|_V\in C^1(V,\R^{n\times n})$;
the fact that for all $t\in[0,1]$ it holds that $y+t(w-y)\in V$ and $\abs{y+t(w-y)}\ge\abs y/2$;
the assumption that $\beta\in(0,1]$; the fundamental theorem of calculus; the chain rule}{
that for all $y\in V$, $w\in B$ with $2\abs{y-w}\le\abs y$ it holds that
\begin{equation}\llabel{eq:decay-segment}
 \norm{\mathcal M(y)-\mathcal M(w)}
 \le 9L(\abs y/2)^{\beta-1}\abs{y-w}
 \le 18L\abs y^{\beta-1}\abs{y-w}\dott
\end{equation}}
\argument{\cref{eq:decay-segment}; the fact that $V=\blockset{y\in B\colon 0<\abs y<R^{-1}}$}{
that $\mathcal M$ has the annular bound at $0$ with parameters $\blockparen{18L,R^{-1},\beta}$\dott}
\end{aproof}

\section{Consequences of non-oscillation}\label{pre:obs}

\subsection{Nonnegative time changes}

\begin{athm}{setting}{set:clock}
Let $\mathcal S$ be an o-minimal structure, let $n\in\N$,
let $U\subseteq\R^n$ be open and definable, let $F\in C^1(U,\R)$ be definable,
let $\mathsf M\in C(U,\R^{n\times n})$,
assume for all $w\in U$ that $\mathsf M(w)$ is symmetric and positive definite,
let $X,Y\in C(U,\R^n)$ satisfy for all $w\in U$ that
\begin{equation}\llabel{eq:obs-fields}
 X(w)=-(\mathsf M(w))^{-1}\nabla F(w)
 \qquad\text{and}\qquad Y(w)=(\operatorname{tr}\mathsf M(w))X(w),
\end{equation}
let $I\subseteq\R$ be convex with nonempty interior,
let $J=\operatorname{int}(I)$, let $\lambda\colon J\to[0,\infty)$ be Lebesgue-measurable,
let $\theta\colon I\to U$ be locally absolutely continuous,
assume for Lebesgue almost every $t\in J$ that
\begin{equation}\llabel{eq:obs-clock}
 \theta'(t)=\lambda(t)X(\theta(t)),
\end{equation}
let $Z\subseteq\blockset{-1,1}$ be nonempty,
for every $s\in J$ let $H_s=\bigcup_{z\in Z}\blockset{t\in I\colon z(t-s)\ge0}$,
and for every $z\in Z$ let $x_z\colon zJ\to U$ satisfy for all $r\in zJ$ that $x_z(r)=\theta(zr)$,
let $p_z\in\R^n$, $v_z\in\blockset{-1,1}$, $T_z\in zJ$,
$L_z,\epsilon_z\in(0,\infty)$, $\beta_z\in(0,1]$,
let $W_z=\blockset{y\in\R^n\colon(v_z=1)\lor(y\ne0)}$,
let $\phi_z\colon W_z\to W_z$ and $Q_z\colon W_z\to\R^{n\times n}$
satisfy for all $y\in W_z$ that, with the convention $0^0=1$,
\begin{equation}\llabel{eq:obs-chart}
 \phi_z(y)=\abs y^{v_z-1}y
 \qquad\text{and}\qquad Q_z(y)=\mathrm{Id}+(v_z-1)\abs y^{v_z-1}yy^{\mathsf T},
\end{equation}
let $B_z=\blockset{y\in\R^n\colon\abs y<\epsilon_z}$,
let $V_z=\blockset{y\in W_z\cap B_z\colon p_z+\phi_z(y)\in U}$,
let $D_z=p_z+\phi_z(V_z)$, let $\mathcal M_z\in C(B_z,\R^{n\times n})$ be definable,
assume for all $y\in B_z$ that $\mathcal M_z(y)$ is symmetric and positive definite,
assume that $\mathcal M_z$ has the annular bound at $0$ with parameters
$\blockparen{L_z,\epsilon_z,\beta_z}$,
assume for all $y\in V_z\backslash\blockset{0}$ that
\begin{equation}\llabel{eq:obs-metric}
 \frac{\mathcal M_z(y)}{\operatorname{tr}\mathcal M_z(y)}
 =Q_z(y)\frac{\mathsf M(p_z+\phi_z(y))}
                 {\operatorname{tr}\mathsf M(p_z+\phi_z(y))}Q_z(y),
\end{equation}
for every $a\in zJ$ let $R_{z,a}=zJ\cap(a,\infty)$,
assume $x_z(R_{z,T_z})-p_z\subseteq W_z$,
and assume $\liminf_{r\to\sup(zJ)}\abs{x_z(r)-p_z}^{v_z}=0$%
\cfadd{definition:o-minimal-structure}\cfadd{definition:definable-function}%
\cfadd{def:euclidean}\cfadd{def:annular} \cfload.
\end{athm}

\begin{athm}{corollary}{nri:clocks}
Assume \cref{set:clock} and let $z\in Z$ \cfload.
Then
\begin{enumerate}[label=(\roman*),ref=\roman*]
\item\llabel{it:limit}
it holds that $\limsup_{r\to\sup(zJ)}\abs{x_z(r)-p_z}^{v_z}=0$,
\item\llabel{it:incidence}
for all definable $A\subseteq U$ there exist $a\in zJ$, $e\in\blockset{0,1}$
such that for all $r\in R_{z,a}$ it holds that $\mathbf 1_A(x_z(r))=e$\cfadd{definition:definable-function},
\item\llabel{it:field}
it holds that $D_z$ and $Y|_{D_z}$ are definable,
and
\item\llabel{it:entry}
there exists $b\in zJ$ such that $x_z(R_{z,b})\subseteq D_z$.
\end{enumerate}
\cfout
\end{athm}
\begin{aproof}
Throughout this proof let $A\subseteq U$ be definable, let $G=zF$, let $h=G\circ x_z$,
let $\ell=\inf_{r\in zJ}h(r)$, let $E=\blockset{w\in U\colon\nabla G(w)=0}$,
and let $\mu\colon zJ\to[0,\infty)$ satisfy for all $r\in zJ$ that $\mu(r)=\lambda(zr)$%
\cfadd{definition:definable-function} \cfload.
\argument{\cref{eq:obs-fields,eq:obs-clock};
the assumption that $\theta$ is locally absolutely continuous;
the assumption that for all $r\in zJ$ it holds that $x_z(r)=\theta(zr)$;
the fact that $G\in C^1(U,\R)$; the assumption that $\lambda$ is Lebesgue-measurable;
the assumption that for all $w\in U$ it holds that $\mathsf M(w)$ is positive definite; the chain rule}{
that $\mu$ is Lebesgue-measurable, that $x_z$ and $h$ are locally absolutely continuous,
and that for Lebesgue almost every $r\in zJ$ it holds that
\begin{equation}\llabel{eq:obs-energy}
 x_z'(r)=\mu(r)zX(x_z(r))
 \qquad\text{and}\qquad
 h'(r)=-\mu(r)X(x_z(r))^{\mathsf T}\mathsf M(x_z(r))X(x_z(r))\le0\dott
\end{equation}}
\argument{\cref{eq:obs-energy}; the fact that $h$ and $x_z$ are locally absolutely continuous;
the assumption that for all $w\in U$ it holds that $\mathsf M(w)$ is positive definite;
the fundamental theorem of calculus}{
that $h$ is nonincreasing and that for all $s,t\in zJ$ with $s<t$ and $h(s)=h(t)$
it holds that $\#x_z([s,t])=1$\dott}
We claim that there exist $a\in zJ$, $e\in\blockset{0,1}$ such that
\begin{equation}\llabel{eq:obs-terminal}
 \limsup_{r\to\sup(zJ)}\abs{x_z(r)-p_z}^{v_z}=0
 \qquad\text{and}\qquad \forall\,r\in R_{z,a}\colon\mathbf 1_A(x_z(r))=e\ifnocf.
\end{equation}
\cfload[.]
To prove \cref{eq:obs-terminal}, we distinguish between the case $\ell\in h(zJ)$
and the case $\ell\notin h(zJ)$.
\argument{the law of excluded middle}{that $(\ell\in h(zJ))\lor(\ell\notin h(zJ))$\dott}
We first prove \cref{eq:obs-terminal} in the case $\ell\in h(zJ)$.
\argument{the assumption that $\ell\in h(zJ)$; the fact that $h$ is nonincreasing;
the fact that $\ell=\inf_{r\in zJ}h(r)$;
the fact that for all $s,t\in zJ$ with $s<t$ and $h(s)=h(t)$ it holds that $\#x_z([s,t])=1$}{
that there exists $a\in R_{z,T_z}$ such that $x_z(R_{z,a})=\blockset{x_z(a)}$\dott}
\argument{the fact that $x_z(R_{z,a})=\blockset{x_z(a)}$;
the assumption that $\liminf_{r\to\sup(zJ)}\abs{x_z(r)-p_z}^{v_z}=0$;
the fact that $\mathbf 1_A(x_z(a))\in\blockset{0,1}$}{
that $\limsup_{r\to\sup(zJ)}\abs{x_z(r)-p_z}^{v_z}=0$ and that for all $r\in R_{z,a}$
it holds that $\mathbf 1_A(x_z(r))=\mathbf 1_A(x_z(a))$\dott}
This proves \cref{eq:obs-terminal} in the case $\ell\in h(zJ)$.
Finally, we prove \cref{eq:obs-terminal} in the case $\ell\notin h(zJ)$.
\argument{the fact that $G\in C^1(U,\R)$; the fact that $G$ is definable;
the fact that $E=\blockset{w\in U\colon\nabla G(w)=0}$;
the definable choice theorem; the $C^1$ cell decomposition theorem \cite{vdD}}{
that $G(E)$ is definable and that there exists a definable $\sigma\colon G(E)\to E$
such that $G\circ\sigma=\mathrm{Id}_{G(E)}$ and
$\#\blockset{u\in\operatorname{int}(G(E))\colon\sigma\text{ is not differentiable at }u}<\infty$\dott}
\argument{the fact that $G\circ\sigma=\mathrm{Id}_{G(E)}$;
the fact that for all $u\in G(E)$ it holds that $\nabla G(\sigma(u))=0$;
the chain rule}{
that $(G\circ\sigma)'(\operatorname{int}(G(E)))\subseteq\blockset{1}$
and that for all $u\in\operatorname{int}(G(E))$ with the property that $\sigma$ is differentiable at $u$
it holds that $(G\circ\sigma)'(u)=\nabla G(\sigma(u))^{\mathsf T}\sigma'(u)=0$\dott}
\argument{the fact that for all $u\in\operatorname{int}(G(E))$ it holds that $\sigma$ is not differentiable at $u$;
the fact that $\#\blockset{u\in\operatorname{int}(G(E))\colon\sigma\text{ is not differentiable at }u}<\infty$;
the fact that $G(E)$ is definable; the cell decomposition theorem}{
that $\operatorname{int}(G(E))=\emptyset$ and $\#G(E)<\infty$\dott}
\argument{the assumption that $\ell\notin h(zJ)$; the fact that $h$ is nonincreasing;
the fact that $\ell=\inf_{r\in zJ}h(r)$; the fact that $\#G(E)<\infty$;
the fact that for all $u\in G(E)\cap h(zJ)$ there exists $s\in zJ$ such that $h(s)<u$; \cref{eq:obs-fields}}{
that there exists $c\in R_{z,T_z}$ such that for all $r\in R_{z,c}$ it holds that
$h(r)\notin G(E)$ and $\abs{X(x_z(r))}>0$\dott}
In the following let $d\in R_{z,c}$ and let $P=R_{z,d}$ \cfload.
\argument{\cref{eq:obs-energy}; the fact that $\mu$ is Lebesgue-measurable;
the fact that $X\circ x_z$ is continuous;
the fact that for all $r\in R_{z,c}$ it holds that $\abs{X(x_z(r))}>0$;
the extreme value theorem; the fact that $x_z$ is locally absolutely continuous}{
that for all $s,t\in R_{z,c}$ with $s<t$ it holds that
\begin{equation}\llabel{eq:obs-integrability}
 \blockparen[\big]{\min_{r\in[s,t]}\abs{X(x_z(r))}}\int_s^t\mu(r)\dd r
 \le\int_s^t\abs{x_z'(r)}\dd r<\infty
 \qquad\text{and}\qquad \min_{r\in[s,t]}\abs{X(x_z(r))}>0\dott
\end{equation}}
In the following let $\tau\colon P\to\R$ satisfy for all $r\in P$ that
$\tau(r)=\int_d^r\mu(t)\dd t$ and let $K=\operatorname{int}(\tau(P))$ \cfload.
\argument{\cref{eq:obs-integrability,eq:obs-energy};
the fact that $d\in R_{z,c}$; the fact that $P=R_{z,d}$;
the fact that $\mu(R_{z,c})\subseteq[0,\infty)$;
the fact that $x_z$ is locally absolutely continuous; the fundamental theorem of calculus;
the triangle inequality}{
that $\tau$ is locally absolutely continuous and nondecreasing,
that for Lebesgue almost every $r\in P$ it holds that $\tau'(r)=\mu(r)$,
and that for all $s,t\in P$ with $s<t$ it holds that
\begin{equation}\llabel{eq:obs-fibres}
 \abs{x_z(t)-x_z(s)}
 \le\blockparen[\big]{\max_{r\in[s,t]}\abs{X(x_z(r))}}(\tau(t)-\tau(s))\dott
\end{equation}}
\argument{\cref{eq:obs-fibres}; the assumption that $\ell\notin h(zJ)$;
the fact that $h=G\circ x_z$; the fact that $h$ is nonincreasing;
the fact that $\ell=\inf_{r\in P}h(r)$;
the fact that for all $s\in P$ there exists $t\in R_{z,s}$ such that $h(t)<h(s)$;
the fact that $\tau$ is continuous and nondecreasing;
the intermediate value theorem}{
that $\sup\tau(P)\notin\tau(P)$, that $K$ is nonempty, open, and convex,
and that there exists $b\in P$ such that $\tau(b)\in K$ and $\tau(R_{z,b})\subseteq K$\dott}
\argument{\cref{eq:obs-fibres}; the fact that $\tau$ is continuous and nondecreasing;
the fact that for all $s,t\in P$ with $s<t$ it holds that $\tau([s,t])=[\tau(s),\tau(t)]$}{
that there exists $y\colon\tau(P)\to U$ with $x_z|_P=y\circ\tau$ such that
for all $s,t\in P$ with $s<t$ it holds that
\begin{equation}\llabel{eq:obs-lift}
 \forall\,u,w\in[\tau(s),\tau(t)]\colon
 \abs{y(u)-y(w)}\le\blockparen[\big]{\max_{r\in[s,t]}\abs{X(x_z(r))}}\abs{u-w}\dott
\end{equation}}
\argument{\cref{eq:obs-lift}; the fact that $K=\operatorname{int}(\tau(P))$;
the fact that $\tau$ is continuous and nondecreasing}{
that $y|_K$ is locally Lipschitz continuous and that $zX\circ y|_K$ is continuous\dott}
\argument{the fact that $\tau$ is nondecreasing; the fact that $\sup\tau(P)\notin\tau(P)$;
the fact that $K=\operatorname{int}(\tau(P))$; the intermediate value theorem}{
that for all $s,t\in P$ with $s<t$ and $\tau(s)\in K$ it holds that
$\tau([s,t])=[\tau(s),\tau(t)]\subseteq K$\dott}
\argument{\cref{eq:obs-energy}; the fact that $x_z|_P=y\circ\tau$;
the fact that $x_z$ and $\tau$ are locally absolutely continuous;
the fact that for all $s,t\in P$ with $s<t$ and $\tau(s)\in K$ it holds that $\tau([s,t])\subseteq K$;
the fact that for Lebesgue almost every $r\in P$ it holds that $\tau'(r)=\mu(r)$;
the fact that $zX\circ y|_K$ is continuous; the chain rule; the fundamental theorem of calculus}{
that for all $s,t\in P$ with $s<t$ and $\tau(s)\in K$ it holds that
\begin{equation}\llabel{eq:obs-primitive}
 y(\tau(t))-y(\tau(s))=\int_s^t\mu(r)zX(y(\tau(r)))\dd r
 =\int_{\tau(s)}^{\tau(t)}zX(y(u))\dd u\dott
\end{equation}}
\argument{\cref{eq:obs-primitive}; the fact that $\tau$ is nondecreasing;
the fact that $K\subseteq\tau(P)$; the fact that $zX\circ y|_K$ is continuous;
the fundamental theorem of calculus; \cref{eq:obs-fields}}{
that $y|_K\in C^1(K,U)$ and that for all $u\in K$ it holds that
$y'(u)=zX(y(u))=-(\mathsf M(y(u)))^{-1}\nabla G(y(u))$\dott}
In the following let $O=K\cap(\tau(b),\infty)$ \cfload.
\argument{the fact that $\tau$ is nondecreasing; the fact that $\sup\tau(P)\notin\tau(P)$;
the fact that $\sup K=\sup\tau(P)$; the fact that $\tau(R_{z,b})\subseteq K$; the fact that $x_z|_P=y\circ\tau$;
the assumption that $x_z(R_{z,T_z})-p_z\subseteq W_z$;
the assumption that $\liminf_{r\to\sup(zJ)}\abs{x_z(r)-p_z}^{v_z}=0$;
the sequential characterization of the lower limit}{
that $\liminf_{r\to\sup(zJ)}\tau(r)=\sup K$, $y(O)-p_z\subseteq W_z$,
and $\liminf_{u\to\sup K}\abs{y(u)-p_z}^{v_z}=0$\dott}
\argument{the fact that $K$ is nonempty, open, and convex; the fact that $\tau(b)\in K$;
the fact that $G\in C^1(U,\R)$; the fact that $G$ is definable;
the assumption that $U$ is open and definable; the fact that $A$ is definable;
the fact that $y|_K\in C^1(K,U)$;
the fact that for all $u\in K$ it holds that $y'(u)=-(\mathsf M(y(u)))^{-1}\nabla G(y(u))$;
the assumption that $\mathsf M$ and $\mathcal M_z$ are continuous;
the assumption that $\mathcal M_z$ is definable;
the assumption that for all $w\in U$ it holds that $\mathsf M(w)$ is symmetric and positive definite;
the assumption that for all $w\in B_z$ it holds that $\mathcal M_z(w)$ is symmetric and positive definite;
the assumption that $\mathcal M_z$ has the annular bound at $0$ with parameters $\blockparen{L_z,\epsilon_z,\beta_z}$;
\cref{eq:obs-chart,eq:obs-metric}; the fact that $y(O)-p_z\subseteq W_z$;
the fact that $\liminf_{u\to\sup K}\abs{y(u)-p_z}^{v_z}=0$;
\cref{nri:annular.it:limit,nri:annular.it:tail} of \cref{nri:annular}}{
that $\limsup_{u\to\sup K}\abs{y(u)-p_z}^{v_z}=0$
and that there exist $f\in O$, $e\in\blockset{0,1}$ such that for all $u\in O\cap[f,\infty)$
it holds that $\mathbf 1_A(y(u))=e$\dott}
\argument{the fact that $x_z|_P=y\circ\tau$;
the fact that $\liminf_{r\to\sup(zJ)}\tau(r)=\sup K>f$;
the fact that $\tau(R_{z,b})\subseteq K$;
the fact that $\limsup_{u\to\sup K}\abs{y(u)-p_z}^{v_z}=0$;
the fact that for all $u\in O\cap[f,\infty)$ it holds that $\mathbf 1_A(y(u))=e$}{
that there exists $a\in R_{z,b}$ such that $\limsup_{r\to\sup(zJ)}\abs{x_z(r)-p_z}^{v_z}=0$
and $\forall\,r\in R_{z,a}\colon\mathbf 1_A(x_z(r))=e$\dott}
This proves \cref{eq:obs-terminal} in the case $\ell\notin h(zJ)$.
We have thus proved \cref{eq:obs-terminal}.
\argument{\cref{eq:obs-terminal}; the fact that $\emptyset\subseteq U$; the fact that $\emptyset$ is definable}{
that $\limsup_{r\to\sup(zJ)}\abs{x_z(r)-p_z}^{v_z}=0$ and that for all definable $A\subseteq U$
there exist $a\in zJ$, $e\in\blockset{0,1}$ such that for all $r\in R_{z,a}$
it holds that $\mathbf 1_A(x_z(r))=e$\dott}
\argument{\cref{eq:obs-chart}; the assumption that $v_z\in\blockset{-1,1}$;
the fact that for all $w\in W_z$ it holds that $ww^{\mathsf T}ww^{\mathsf T}=\abs w^2ww^{\mathsf T}$}{
that $\phi_z$ and $Q_z$ are definable and that for all $w\in W_z$ it holds that
$\abs{\phi_z(w)}=\abs w^{v_z}$, $\phi_z(\phi_z(w))=w$, and $(Q_z(w))^2=\mathrm{Id}$\dott}
\argument{\cref{eq:obs-terminal}; the fact that $U$, $\phi_z$, and $V_z$ are definable;
the assumption that $D_z=p_z+\phi_z(V_z)$;
the fact that for all $w\in W_z$ it holds that $\abs{\phi_z(w)}=\abs w^{v_z}$ and $\phi_z(\phi_z(w))=w$;
the assumption that $x_z(R_{z,T_z})-p_z\subseteq W_z$; the assumption that $\epsilon_z>0$}{
that $D_z$ is definable and that there exists $b\in zJ$ such that $x_z(R_{z,b})\subseteq D_z$\dott}
\argument{\cref{eq:obs-metric,eq:obs-fields}; the fact that for all $w\in W_z$ it holds that $(Q_z(w))^2=\mathrm{Id}$;
the fact that for all $w\in U$ it holds that $\operatorname{tr}\mathsf M(w)>0$}{
that for all $w\in V_z\backslash\blockset{0}$ it holds that
\begin{equation}\llabel{eq:obs-direction}
 Y(p_z+\phi_z(w))=-(\operatorname{tr}\mathcal M_z(w))Q_z(w)
 (\mathcal M_z(w))^{-1}Q_z(w)\nabla F(p_z+\phi_z(w))\dott
\end{equation}}
\argument{\cref{eq:obs-direction}; the fact that $Q_z$, $\phi_z$, $\nabla F$, and $\mathcal M_z$ are definable;
the assumption that $D_z=p_z+\phi_z(V_z)$;
the fact that $\#(D_z\cap\blockset{p_z})\le1$;
the fact that $\operatorname{Graph}(Y|_{D_z\cap\blockset{p_z}})$ is definable}{
that $Y|_{D_z}$ is definable\dott}
\end{aproof}

\subsection{Variation of definable observations}

\newcommand{\obsvar}{\cfadd{def:total-variation}\operatorname{Var}}
\begin{athm}{definition}{def:total-variation}
Let $q\in\N$, let $E\subseteq\R$, let $g\colon E\to\R^q$ be a function,
let $H\subseteq E$, and for every $m\in\N$ let
$\mathcal T_m=\blockset{\blockparen{t_i}_{i=0}^m\in H^{m+1}\colon
\forall\,i\in\N\cap[1,m]\colon t_{i-1}\le t_i}$ \cfload.
Then we denote by $\obsvar_H(g)$ the extended real number given by
\begin{equation}\llabel{eq:obs-var}
 \obsvar_H(g)=\sup\blockparen[\bigg]{\blockset{0}\cup
 \bigcup_{m=1}^{\infty}\blockset[\bigg]{\sum_{i=1}^m\abs{g(t_i)-g(t_{i-1})}\colon
 \blockparen{t_i}_{i=0}^m\in\mathcal T_m}}\ifnocf.
\end{equation}
\cfout[.]
\end{athm}

\begin{athm}{lemma}{lem:obs-pieces}
Let $\mathcal S$ be an o-minimal structure, let $n,q\in\N$,
let $D\subseteq\R^n$ be definable, let $f\colon D\to\R^q$ and $Y\colon D\to\R^n$ be definable,
let $I\subseteq\R$ be convex with nonempty interior, let $x\colon I\to\R^n$ be locally absolutely continuous,
let $E=x^{-1}(D)$, let $g=(g_i)_{i=1}^q\colon E\to\R^q$ satisfy $g=f\circ(x|_E)$,
let $\alpha\colon I\to[0,\infty)$ be a function,
assume for Lebesgue almost every $t\in\operatorname{int}(I)$ with $t\in E$ that $x'(t)=\alpha(t)Y(x(t))$,
let $P=\N\cap[1,q]$, and let $\mathcal K=\blockset{K\subseteq E\colon K\text{ is convex}}$%
\cfadd{definition:o-minimal-structure}\cfadd{definition:definable-function} \cfload.
Then there exists $\mathcal A\in\operatorname{Part}(\R^n)$ with $\#\mathcal A<\infty$ such that
\cfadd{def:partition}%
\begin{enumerate}[label=(\roman*),ref=\roman*]
\item\llabel{it:sets}
it holds for all $A\in\mathcal A$ that $A$ is definable,
\item\llabel{it:signs}
for all $A\in\mathcal A$, $K\in\mathcal K$ with $x(K)\subseteq A$
there exists $\sigma=(\sigma_i)_{i=1}^q\in\blockset{-1,1}^q$
such that for all $i\in P$ it holds that $\sigma_i g_i|_K$ is nondecreasing,
and
\item\llabel{it:estimate}
it holds for all $H\in\mathcal K$, $\mathcal P\in\operatorname{Part}(H)$
with $H\ne\emptyset$, $\mathcal P\subseteq\mathcal K$, $\#\mathcal P<\infty$,
$\sup_{t\in H}\abs{g(t)}<\infty$, and
$\forall\,K\in\mathcal P\colon\exists\,A\in\mathcal A\colon x(K)\subseteq A$
that $\obsvar_H(g)\le 2(q+1)\#\mathcal P\blockparen{\sup_{t\in H}\abs{g(t)}}$.
\end{enumerate}
\cfout
\end{athm}
\begin{aproof}
\argument{the assumption that $D$ and $f$ are definable;
the cylindrical $C^1$ cell decomposition theorem \cite{vdD}}{
that there exists $\mathcal B\in\operatorname{Part}(D)$\cfadd{def:partition} with $\#\mathcal B<\infty$
such that for all $S\in\mathcal B$ it holds that $S$ is definable and that there exist
$m\in\N\cup\blockset{0}$, a linear $\pi\colon\R^n\to\R^m$, and a definable $h\in C^1(\pi(S),\R^q)$
such that $\pi(S)$ is open and that $f|_S=h\circ(\pi|_S)$\cfadd{def:point}\dott}
\argument{the fact that for all $S\in\mathcal B$ there exist $m\in\N\cup\blockset{0}$,
a linear $\pi\colon\R^n\to\R^m$, and a definable $h\in C^1(\pi(S),\R^q)$
such that $\pi(S)$ is open and that $f|_S=h\circ(\pi|_S)$;
the fact that for all $S\in\mathcal B$, $m\in\N\cup\blockset{0}$ and all linear $\pi\colon\R^n\to\R^m$
with the property that $\pi(S)$ is open it holds that $S\subseteq\pi^{-1}(\pi(S))$ and that $\pi^{-1}(\pi(S))$ is open and definable; the chain rule}{
that for all $S\in\mathcal B$ there exist an open definable $V_S\subseteq\R^n$
and a definable $k_S\in C^1(V_S,\R^q)$ with $S\subseteq V_S$ such that $k_S|_S=f|_S$\dott}
In the following for every $S\in\mathcal B$, $\eta=(\eta_i)_{i=1}^q\in\blockset{-1,1}^q$
let $\Delta_{S,\eta}\subseteq S$ satisfy
\begin{equation}\llabel{eq:obs-split}
 \Delta_{S,\eta}=\blockset[\big]{w\in S\colon\forall\,i\in P\colon
 (\eta_i=1)\iff((Dk_S(w)Y(w))_i\ge0)}\ifnocf.
\end{equation}
\cfload[.]
In the following let
$\mathcal A=(\blockset{\Delta_{S,\eta}\colon S\in\mathcal B,\ \eta\in\blockset{-1,1}^q}
\cup\blockset{\R^n\backslash D})\backslash\blockset{\emptyset}$ \cfload.
\argument{\cref{eq:obs-split}; the fact that $\mathcal B\in\operatorname{Part}(D)$;
the fact that $\#\mathcal B<\infty$; the assumption that $D$ and $Y$ are definable;
the fact that for all $S\in\mathcal B$ it holds that $S$ and $Dk_S$ are definable}{
that $\mathcal A\in\operatorname{Part}(\R^n)$, that $\#\mathcal A<\infty$,
and that for all $A\in\mathcal A$ it holds that $A$ is definable\dott}
In the following let $A\in\mathcal A$, $K\in\mathcal K$ satisfy $x(K)\subseteq A$ and $K\ne\emptyset$ \cfload.
\argument{the fact that $\emptyset\ne x(K)\subseteq A\cap D$;
the fact that $A\in\mathcal A$; \cref{eq:obs-split}}{
that there exist $S\in\mathcal B$, $\sigma=(\sigma_i)_{i=1}^q\in\blockset{-1,1}^q$
with $A=\Delta_{S,\sigma}$ such that for all $i\in P$, $w\in A$ it holds that
$\sigma_i(Dk_S(w)Y(w))_i\ge0$\dott}
\argument{the fact that $x(K)\subseteq S\subseteq V_S$; the fact that $g|_K=k_S\circ(x|_K)$;
the fact that $k_S\in C^1(V_S,\R^q)$; the assumption that $x$ is locally absolutely continuous;
the assumption that for Lebesgue almost every $t\in\operatorname{int}(I)$ with $t\in E$
it holds that $x'(t)=\alpha(t)Y(x(t))$; the fact that $\alpha(I)\subseteq[0,\infty)$;
the fact that for all $i\in P$, $w\in A$ it holds that $\sigma_i(Dk_S(w)Y(w))_i\ge0$;
the chain rule}{
that $g|_K$ is locally absolutely continuous and that for all $i\in P$ and Lebesgue almost every
$t\in\operatorname{int}(K)$ it holds that
\begin{equation}\llabel{eq:obs-sign}
 \sigma_i g_i'(t)=\alpha(t)\sigma_i(Dk_S(x(t))Y(x(t)))_i\ge0\dott
\end{equation}}
\argument{\cref{eq:obs-sign}; the fact that $g|_K$ is locally absolutely continuous;
the fundamental theorem of calculus;
the fact that for all $i\in P$ it holds that $g_i|_{\emptyset}$ is nondecreasing}{
that for all $A\in\mathcal A$, $K\in\mathcal K$ with $x(K)\subseteq A$
there exists $\sigma=(\sigma_i)_{i=1}^q\in\blockset{-1,1}^q$ such that for all $i\in P$
it holds that $\sigma_i g_i|_K$ is nondecreasing\dott}
In the following let $H\in\mathcal K$, $\mathcal P\in\operatorname{Part}(H)$
satisfy $H\ne\emptyset$, $\mathcal P\subseteq\mathcal K$, $\#\mathcal P<\infty$, and $\sup_{t\in H}\abs{g(t)}<\infty$,
let $B=\sup_{t\in H}\abs{g(t)}$,
assume for all $L\in\mathcal P$ that $\exists\,A\in\mathcal A\colon x(L)\subseteq A$,
let $m\in\N$, $\blockparen{t_j}_{j=0}^m\in H^{m+1}$ satisfy $t_0\le t_1\le\dots\le t_m$,
let $N=\N\cap[1,m]$, and for every $L\in\mathcal P$
let $M_L=\blockset{j\in N\colon\blockset{t_{j-1},t_j}\subseteq L}$ \cfload.
In the following let $Q=N\backslash\bigcup_{L\in\mathcal P}M_L$ \cfload.
\argument{the fact that $\mathcal P\in\operatorname{Part}(H)$;
the fact that for all $j\in Q$ it holds that $t_{j-1}\in H$ and $j\notin\bigcup_{L\in\mathcal P}M_L$}{
that there exists $\rho\colon Q\to\mathcal P$ such that for all $j\in Q$ it holds that
$t_{j-1}\in\rho(j)$ and $t_j\notin\rho(j)$\dott}
\argument{the fact that for all $i,j\in Q$ with $i<j$ it holds that
$t_{i-1}\le t_i\le t_{j-1}$;
the fact that for all $j\in Q$ it holds that $t_{j-1}\in\rho(j)$ and $t_j\notin\rho(j)$;
the fact that for all $L\in\mathcal P$ it holds that $L$ is convex}{
that for all $i,j\in Q$ with $i<j$ it holds that $\rho(i)\ne\rho(j)$\dott}
\argument{the fact that $\rho$ is injective; the fact that $\rho(Q)\subseteq\mathcal P$;
the fact that for all $L\in\mathcal P$ it holds that $L$ is convex;
the fact that $t_0\le t_1\le\dots\le t_m$}{
that $\#Q\le\#\mathcal P$ and that for all $L\in\mathcal P$ with $M_L\ne\emptyset$
it holds that $M_L=\N\cap[\min M_L,\max M_L]$\dott}
\argument{the fact that for all $L\in\mathcal P$ there exists $\sigma=(\sigma_i)_{i=1}^q\in\blockset{-1,1}^q$
such that for all $i\in P$ it holds that $\sigma_i g_i|_L$ is nondecreasing;
the fact that for all $L\in\mathcal P$ with $M_L\ne\emptyset$ it holds that $M_L=\N\cap[\min M_L,\max M_L]$;
the fact that $\sup_{t\in H}\abs{g(t)}\le B$; the triangle inequality}{
that for all $L\in\mathcal P$ it holds that
\begin{equation}\llabel{eq:obs-inside}
 \sum_{j\in M_L}\abs{g(t_j)-g(t_{j-1})}
 \le\sum_{i=1}^q\sum_{j\in M_L}\abs{g_i(t_j)-g_i(t_{j-1})}\le2qB\dott
\end{equation}}
\argument{\cref{eq:obs-inside}; the fact that $Q=N\backslash\bigcup_{L\in\mathcal P}M_L$;
the fact that $\#Q\le\#\mathcal P$;
the fact that for all $j\in N$ it holds that $\abs{g(t_j)-g(t_{j-1})}\le2B$;
the fact that $N=\N\cap[1,m]$}{
that for all $m\in\N$, $\blockparen{t_j}_{j=0}^m\in H^{m+1}$ with $t_0\le t_1\le\dots\le t_m$
it holds that
\begin{equation}\llabel{eq:obs-sample}
 \sum_{j=1}^m\abs{g(t_j)-g(t_{j-1})}\le 2qB\#\mathcal P+2B\#\mathcal P=2(q+1)B\#\mathcal P\dott
\end{equation}}
\argument{\cref{eq:obs-sample}; the fact that $B=\sup_{t\in H}\abs{g(t)}\ge0$;
the fact that $0\le2(q+1)B\#\mathcal P$}{
that for all $H\in\mathcal K$, $\mathcal P\in\operatorname{Part}(H)$
with $H\ne\emptyset$, $\mathcal P\subseteq\mathcal K$, $\#\mathcal P<\infty$, $\sup_{t\in H}\abs{g(t)}<\infty$,
and $\forall\,L\in\mathcal P\colon\exists\,A\in\mathcal A\colon x(L)\subseteq A$
it holds that $\obsvar_H(g)\le 2(q+1)\#\mathcal P\blockparen{\sup_{t\in H}\abs{g(t)}}$\dott}
\end{aproof}

\begin{athm}{corollary}{nri:variation}
Assume \cref{set:clock}, let $q\in\N$, let $\Omega\subseteq U$ be definable,
let $f\colon \Omega\to\R^q$ be definable, let $E=\theta^{-1}(\Omega)$, let $g=f\circ(\theta|_E)$,
let $\mathcal K=\blockset{K\subseteq I\colon K\text{ is convex}}$,
and for every $z\in Z$ let $P_z=x_z^{-1}(\Omega)$ and let
$u_z=(u_{z,i})_{i=1}^q\colon P_z\to\R^q$ satisfy $u_z=f\circ(x_z|_{P_z})$%
\cfadd{definition:definable-function} \cfload.
Then
\begin{enumerate}[label=(\roman*),ref=\roman*]
\item\llabel{it:signs}
for all $z\in Z$, $a\in zJ$ with $R_{z,a}\subseteq P_z$ there exist $b\in R_{z,a}$,
$\sigma=(\sigma_i)_{i=1}^q\in\blockset{-1,1}^q$ such that for all $i\in\N\cap[1,q]$
it holds that $\sigma_i u_{z,i}|_{R_{z,b}}$ is nondecreasing,
\item\llabel{it:bounded}
for all $z\in Z$, $a\in zJ$ with $R_{z,a}\subseteq P_z$ and
$\sup_{r\in R_{z,a}}\abs{u_z(r)}<\infty$ there exist $b\in R_{z,a}$, $w\in\R^q$~such~that
\begin{equation}\llabel{eq:obs-bounded}
 \obsvar_{R_{z,b}}(u_z)<\infty
 \qquad\text{and}\qquad \limsup_{r\to\sup(zJ)}\abs{u_z(r)-w}=0,
\end{equation}
\item\llabel{it:global}
for all $s\in J$ and all definable $A\subseteq U$ with the property that $\mathsf M$ is definable
and locally Lipschitz continuous there exists $\mathcal H\subseteq\mathcal K$
such that $\#\mathcal H<\infty$ and $\theta^{-1}(A)\cap H_s=\bigcup_{K\in\mathcal H}K$,
and
\item\llabel{it:variation}
it holds for all $s\in J$ with $H_s\subseteq E$ and $\sup_{t\in H_s}\abs{g(t)}<\infty$
and with the property that $\mathsf M$ is definable and locally Lipschitz continuous
that $\obsvar_{H_s}(g)<\infty$.
\end{enumerate}
\cfout
\end{athm}
\begin{aproof}
Throughout this proof let $z\in Z$, let $\Gamma=\Omega\cap D_z$,
and let $\alpha\colon zJ\to[0,\infty)$ satisfy for all $r\in zJ$ that
$\alpha(r)=\lambda(zr)(\operatorname{tr}\mathsf M(x_z(r)))^{-1}$ \cfload.
\argument{\cref{eq:obs-fields,eq:obs-clock}; the fact that $z^2=1$;
the assumption that for all $r\in zJ$ it holds that $x_z(r)=\theta(zr)$;
the assumption that $\theta$ is locally absolutely continuous; the chain rule}{
that $x_z$ is locally absolutely continuous and that for Lebesgue almost every $r\in zJ$ it holds that
$x_z'(r)=\alpha(r)zY(x_z(r))$\dott}
\argument{\cref{nri:clocks.it:field,nri:clocks.it:entry} of \cref{nri:clocks};
the assumption that $\Omega$ and $f$ are definable; the fact that $\Gamma=\Omega\cap D_z$}{
that $\Gamma$, $f|_\Gamma$, and $zY|_\Gamma$ are definable and that there exists $c\in zJ$ such that
$x_z(R_{z,c})\subseteq D_z$\dott}
\argument{the fact that $\Gamma$, $f|_\Gamma$, and $zY|_\Gamma$ are definable;
the fact that $x_z$ is locally absolutely continuous;
the fact that for Lebesgue almost every $r\in zJ$ it holds that $x_z'(r)=\alpha(r)zY(x_z(r))$;
the fact that $\alpha(zJ)\subseteq[0,\infty)$;
the fact that $u_z|_{x_z^{-1}(\Gamma)}=f\circ(x_z|_{x_z^{-1}(\Gamma)})$;
\cref{lem:obs-pieces.it:sets,lem:obs-pieces.it:signs} of \cref{lem:obs-pieces}}{
that there exists $\mathcal A\in\operatorname{Part}(\R^n)$\cfadd{def:partition} with $\#\mathcal A<\infty$ and $\mathcal A\subseteq\mathcal S_n$
such that for all $A\in\mathcal A$ and all convex $K\subseteq x_z^{-1}(\Gamma)$ with $x_z(K)\subseteq A$
there exists $\sigma=(\sigma_i)_{i=1}^q\in\blockset{-1,1}^q$
such that for all $i\in\N\cap[1,q]$ it holds that $\sigma_i u_{z,i}|_K$ is nondecreasing\dott}
\argument{the fact that $\mathcal A\in\operatorname{Part}(\R^n)$; the fact that $\#\mathcal A<\infty$;
the fact that for all $A\in\mathcal A$ it holds that $A\cap U$ is definable;
\cref{nri:clocks.it:incidence} of \cref{nri:clocks}}{
that for all $A\in\mathcal A$ there exist $d_A\in zJ$, $e_A\in\blockset{0,1}$
such that for all $r\in R_{z,d_A}$ it holds that $\mathbf 1_A(x_z(r))=e_A$\dott}
\argument{the fact that $\mathcal A\in\operatorname{Part}(\R^n)$; the fact that $\#\mathcal A<\infty$;
the fact that for all $A\in\mathcal A$, $r\in R_{z,d_A}$ it holds that $\mathbf 1_A(x_z(r))=e_A$;
the fact that $x_z(R_{z,c})\subseteq D_z$; the assumption that $P_z=x_z^{-1}(\Omega)$;
the fact that $zJ$ is open and convex}{
that for all $a\in zJ$ with $R_{z,a}\subseteq P_z$ there exist $b\in R_{z,a}$, $A\in\mathcal A$
with $b>\max(\blockset{c}\cup\blockset{d_S\colon S\in\mathcal A})$
such that $x_z(R_{z,b})\subseteq A\cap \Gamma$\dott}
\argument{the fact that for all $a\in zJ$ with $R_{z,a}\subseteq P_z$ there exist
$b\in R_{z,a}$, $A\in\mathcal A$ such that $x_z(R_{z,b})\subseteq A\cap \Gamma$;
the fact that for all $A\in\mathcal A$ and all convex $K\subseteq x_z^{-1}(\Gamma)$ with $x_z(K)\subseteq A$
there exists $\sigma=(\sigma_i)_{i=1}^q\in\blockset{-1,1}^q$ such that for all $i\in\N\cap[1,q]$
it holds that $\sigma_i u_{z,i}|_K$ is nondecreasing;
the fact that for all $b\in zJ$ it holds that $R_{z,b}$ is convex}{
that for all $z\in Z$, $a\in zJ$ with $R_{z,a}\subseteq P_z$ there exist $b\in R_{z,a}$,
$\sigma=(\sigma_i)_{i=1}^q\in\blockset{-1,1}^q$ such that for all $i\in\N\cap[1,q]$
it holds that $\sigma_i u_{z,i}|_{R_{z,b}}$ is nondecreasing\dott}
\argument{the fact that for all $z\in Z$, $a\in zJ$ with $R_{z,a}\subseteq P_z$ there exist $b\in R_{z,a}$,
$\sigma=(\sigma_i)_{i=1}^q\in\blockset{-1,1}^q$ such that for all $i\in\N\cap[1,q]$
it holds that $\sigma_i u_{z,i}|_{R_{z,b}}$ is nondecreasing;
the monotone convergence theorem for real functions; the triangle inequality}{
that for all $z\in Z$, $a\in zJ$ with $R_{z,a}\subseteq P_z$ and $\sup_{r\in R_{z,a}}\abs{u_z(r)}<\infty$
there exist $b\in R_{z,a}$, $w\in\R^q$ such that
$\obsvar_{R_{z,b}}(u_z)\le2q\blockparen{\sup_{r\in R_{z,a}}\abs{u_z(r)}}<\infty$
and $\limsup_{r\to\sup(zJ)}\abs{u_z(r)-w}=0$\dott}
In the following assume that $\mathsf M$ is definable and locally Lipschitz continuous,
let $s\in J$, let $A\subseteq U$ be definable, let $\Pi=\theta^{-1}(A)$,
let $l\in J$, $\eta\in\blockset{-1,1}$, let $O=\blockset{t\in J\colon\eta(t-l)<0}$,
and let $\xi=\theta(l)$ \cfload.
\argument{the fact that $l\in J$; the fact that $\theta$ is continuous;
the fact that $J$ is open and convex; the fact that $O=\blockset{t\in J\colon\eta(t-l)<0}$}{
that $O$ is nonempty, open, and convex, that $\sup(\eta O)=\eta l$,
and that $\limsup_{r\to\sup(\eta O)}\abs{\theta(\eta r)-\xi}=0$\dott}
\argument{the assumption that $U$ is open; the fact that $\xi\in U$;
the assumption that $\mathsf M$ is locally Lipschitz continuous}{
that there exist $\delta,\Lambda\in(0,\infty)$ with $\blockset{w\in\R^n\colon\abs w<\delta}\subseteq U-\xi$
such that for all $w,y\in U-\xi$ with $\max\blockset{\abs w,\abs y}<\delta$ it holds that
$\norm{\mathsf M(\xi+w)-\mathsf M(\xi+y)}\le\Lambda\abs{w-y}$\dott}
In the following let $\mathbb B=\blockset{w\in\R^n\colon\abs w<\delta}$ and let
$\mathsf N\colon \mathbb B\to\R^{n\times n}$ satisfy for all $w\in \mathbb B$ that $\mathsf N(w)=\mathsf M(\xi+w)$ \cfload.
\argument{the fact that $\mathbb B\subseteq U-\xi$; the assumption that $\mathsf M$ is definable;
the fact that for all $w,y\in \mathbb B$ it holds that $\norm{\mathsf N(w)-\mathsf N(y)}\le\Lambda\abs{w-y}$;
the assumption that for all $w\in U$ it holds that $\mathsf M(w)$ is symmetric and positive definite}{
that $\mathsf N$ is continuous and definable, that for all $w\in \mathbb B$ it holds that $\mathsf N(w)$ is symmetric and positive definite,
and that $\mathsf N$ has the annular bound at $0$ with parameters $\blockparen{\Lambda,\delta,1}$\cfadd{def:annular}\dott}
In the following let $\omega\in\eta O$, let $\psi=\theta|_O$, and let $\mu=\lambda|_O$ \cfload.
\argument{\cref{eq:obs-clock}; the assumption that $\theta$ is locally absolutely continuous;
the assumption that $\lambda$ is Lebesgue-measurable; the fact that $O\subseteq J$;
the fact that $O$ is open}{
that $\psi$ is locally absolutely continuous, that $\mu$ is nonnegative and Lebesgue-measurable,
and that for Lebesgue almost every $t\in O$ it holds that $\psi'(t)=\mu(t)X(\psi(t))$\dott}
\argument{\cref{eq:obs-fields}; the fact that $\psi$ is locally absolutely continuous;
the fact that $\mu$ is nonnegative and Lebesgue-measurable;
the fact that for Lebesgue almost every $t\in O$ it holds that $\psi'(t)=\mu(t)X(\psi(t))$;
the fact that $O$ is nonempty, open, and convex; the fact that $\omega\in\eta O$;
the fact that $\limsup_{r\to\sup(\eta O)}\abs{\psi(\eta r)-\xi}=0$;
the fact that $\mathsf N$ is continuous and definable;
the fact that $\mathsf N$ has the annular bound at $0$ with parameters $\blockparen{\Lambda,\delta,1}$;
the fact that for all $w\in\mathbb B$ it holds that $\mathsf N(w)$ is symmetric and positive definite;
the fact that for all $w\in\mathbb B$ it holds that $\mathsf N(w)=\mathsf M(\xi+w)$;
the fact that for all $w\in\R^n$ it holds that $\abs w^{1-1}w=w$ and $\mathrm{Id}+(1-1)ww^{\mathsf T}=\mathrm{Id}$;
the fact that $A$ is definable; \cref{nri:clocks.it:incidence} of \cref{nri:clocks}}{
that there exist $\kappa\in\eta O$, $\chi\in\blockset{0,1}$ such that for all $r\in\eta O\cap(\kappa,\infty)$
it holds that $\mathbf 1_A(\psi(\eta r))=\chi$\dott}
\argument{the fact that $\kappa\in\eta O$; the fact that $\sup(\eta O)=\eta l$;
the fact that $\eta l-\kappa>0$; the fact that $O=\blockset{t\in J\colon\eta(t-l)<0}$;
the fact that for all $t\in J$ with $0<\eta(l-t)<\eta l-\kappa$ it holds that $\eta t\in\eta O\cap(\kappa,\infty)$;
the fact that for all $r\in\eta O\cap(\kappa,\infty)$ it holds that $\mathbf 1_A(\psi(\eta r))=\chi$;
the fact that $\psi=\theta|_O$; the fact that $\Pi=\theta^{-1}(A)$}{
that for all $l\in J$, $\eta\in\blockset{-1,1}$ there exist $\gamma\in(0,\infty)$, $\chi\in\blockset{0,1}$
such that for all $t\in J$ with $0<\eta(l-t)<\gamma$ it holds that
\begin{equation}\llabel{eq:obs-interior}
 \mathbf 1_\Pi(t)=\chi\dott
\end{equation}}
\argument{\cref{eq:obs-interior}; the fact that $J$ is open;
the fact that for all $l\in J$, $\gamma\in(0,\infty)$ it holds that
$(l-\gamma,l+\gamma)\backslash\blockset l=(l-\gamma,l)\cup(l,l+\gamma)$}{
that for all $l\in J$ there exists $\gamma\in(0,\infty)$ such that
$(l-\gamma,l+\gamma)\subseteq J$ and $\partial \Pi\cap(l-\gamma,l+\gamma)\subseteq\blockset l$\dott}
\argument{the fact that for all $l\in J$ there exists $\gamma\in(0,\infty)$ such that
$\partial \Pi\cap(l-\gamma,l+\gamma)\subseteq\blockset l$; the Bolzano--Weierstrass theorem}{
that for all compact $K\subseteq J$ it holds that $\#(\partial \Pi\cap K)<\infty$\dott}
\argument{\cref{nri:clocks.it:incidence} of \cref{nri:clocks};
the fact that $A$ is definable; the fact that $\Pi=\theta^{-1}(A)$;
the fact that $s\in J$; the assumption that for all $r\in zJ$ it holds that $x_z(r)=\theta(zr)$}{
that there exists $b\in zJ$ with $b>zs$ such that $\partial \Pi\cap zR_{z,b}=\emptyset$\dott}
\argument{the fact that $\partial \Pi\cap zR_{z,b}=\emptyset$;
the fact that $z[zs,b]\subseteq J$; the fact that $z[zs,b]$ is compact;
the fact that for all compact $K\subseteq J$ it holds that $\#(\partial \Pi\cap K)<\infty$;
the fact that $\blockset{t\in J\colon z(t-s)\ge0}=z[zs,b]\cup zR_{z,b}$}{
that for all $z\in Z$ it holds that $\#\blockparen{\partial \Pi\cap\blockset{t\in J\colon z(t-s)\ge0}}<\infty$\dott}
\argument{the assumption that $H_s=\bigcup_{z\in Z}\blockset{t\in I\colon z(t-s)\ge0}$;
the fact that $\#Z\le2$; the fact that $\#(\partial H_s\cup(I\backslash J))\le4$;
the fact that $\partial(\Pi\cap H_s)\subseteq(\partial \Pi\cap H_s)\cup\partial H_s$;
the fact that for all $z\in Z$ it holds that $\#\blockparen{\partial \Pi\cap\blockset{t\in J\colon z(t-s)\ge0}}<\infty$}{
that $\#\partial(\Pi\cap H_s)<\infty$\dott}
\argument{the fact that $\#\partial(\Pi\cap H_s)<\infty$;
the fact that for all convex $K\subseteq\R\backslash\partial(\Pi\cap H_s)$ it holds that
$(K\subseteq \Pi\cap H_s)\lor(K\cap \Pi\cap H_s=\emptyset)$;
the fact that $\Pi=\theta^{-1}(A)$; the fact that $\partial(\Pi\cap H_s)$ is definable;
the cell decomposition theorem}{
that for all $s\in J$ and all definable $A\subseteq U$ with the property that $\mathsf M$ is definable
and locally Lipschitz continuous there exists $\mathcal H\subseteq\mathcal K$ such that
$\#\mathcal H<\infty$ and $\theta^{-1}(A)\cap H_s=\bigcup_{K\in\mathcal H}K$\dott}
In the following assume $H_s\subseteq E$ and $\sup_{t\in H_s}\abs{g(t)}<\infty$,
let $M=\sup_{t\in H_s}\abs{g(t)}$, and let $\rho\colon I\to[0,\infty)$ satisfy
$\rho|_J=\lambda$ and $\rho(I\backslash J)\subseteq\blockset{0}$ \cfload.
\argument{the assumption that $\mathsf M$, $F$, $\Omega$, and $f$ are definable;
\cref{eq:obs-fields,eq:obs-clock}; the fact that $X|_\Omega$ is definable;
the fact that $s\in H_s$; the fact that $H_s$ is convex; the assumption that $H_s\subseteq E$;
the fact that $\sup_{t\in H_s}\abs{g(t)}=M<\infty$; the fact that $\rho|_J=\lambda$; the assumption that $\theta$ is locally absolutely continuous;
\cref{lem:obs-pieces.it:sets,lem:obs-pieces.it:estimate} of \cref{lem:obs-pieces}}{
that there exists $\mathcal B\in\operatorname{Part}(\R^n)$ with $\#\mathcal B<\infty$ and $\mathcal B\subseteq\mathcal S_n$
such that for all
$\mathcal P\in\operatorname{Part}(H_s)$ with $\#\mathcal P<\infty$,
$\mathcal P\subseteq\mathcal K$, and
$\forall\,K\in\mathcal P\colon\exists\,S\in\mathcal B\colon\theta(K)\subseteq S$
it holds that $\obsvar_{H_s}(g)\le2(q+1)M\#\mathcal P$\dott}
\argument{the assumption that $\mathsf M$ is definable and locally Lipschitz continuous;
the fact that for all $S\in\mathcal B$ it holds that $S\cap U$ is definable;
the fact that for all definable $A\subseteq U$ there exists
$\mathcal H\subseteq\mathcal K$ such that
$\#\mathcal H<\infty$ and $\theta^{-1}(A)\cap H_s=\bigcup_{K\in\mathcal H}K$;
the fact that $\#\mathcal B<\infty$; the fact that $\mathcal B\in\operatorname{Part}(\R^n)$;
the cylindrical cell decomposition theorem}{
that there exists $\mathcal P\in\operatorname{Part}(H_s)$ with $\#\mathcal P<\infty$
such that for all $K\in\mathcal P$ it holds that $K$ is convex and that there exists $S\in\mathcal B$
such that $\theta(K)\subseteq S$\dott}
\argument{the fact that $\#\mathcal P<\infty$;
the fact that $\obsvar_{H_s}(g)\le2(q+1)M\#\mathcal P$; the fact that $M<\infty$}{
that for all $s\in J$ with $H_s\subseteq E$ and $\sup_{t\in H_s}\abs{g(t)}<\infty$
and with the property that $\mathsf M$ is definable and locally Lipschitz continuous
it holds that $\obsvar_{H_s}(g)<\infty$\dott}
\end{aproof}

\begin{athm}{corollary}{cor:obs-blocks}
Assume \cref{set:reference}, let $q\in\N$, let $V\subseteq\Omega$ be definable,
let $f\colon V\to\R^q$ be bounded and definable, let $P=x^{-1}(V)$,
and let $g=f\circ(x|_P)$\cfadd{definition:definable-function} \cfload.
Then there exist $D\in\mathcal F$, $M\in\N$ such that for every block $I\subseteq D\cap P$
it holds that $\obsvar_I(g)\le2(q+1)M\blockparen{\sup_{t\in I}\abs{g(t)}}$\cfadd{def:blocks} \cfout.
\end{athm}
\begin{aproof}
\argument{the assumption that $\mathsf M$ and $F_{\rm phys}$ are definable;
the assumption that for all $w\in\Omega$ it holds that $X(w)=-(\mathsf M(w))^{-1}\nabla F_{\rm phys}(w)$;
the assumption that $x\in C^1(J,\Omega)$; \cref{eq:block-flow};
the assumption that $V$ and $f$ are definable;
the fact that $X|_V$ is definable; the fact that for all $t\in J$ it holds that $x'(t)=\mathbf 1_J(t)X(x(t))$;
the assumption that $f$ is bounded; the assumption that $g=f\circ(x|_P)$;
\cref{lem:obs-pieces.it:sets,lem:obs-pieces.it:estimate} of \cref{lem:obs-pieces}}{
that there exists $\mathcal A\in\operatorname{Part}(\R^d)$\cfadd{def:partition}
with $\#\mathcal A<\infty$ and $\mathcal A\subseteq\mathcal S_d$
such that for every block $I\subseteq P$ and every $\mathcal P\in\operatorname{Part}(I)$
with $\#\mathcal P<\infty$, $\mathcal P\subseteq\blockset{K\subseteq I\colon K\text{ is convex}}$, and
$\forall\,K\in\mathcal P\colon\exists\,A\in\mathcal A\colon x(K)\subseteq A$
it holds that $\obsvar_I(g)\le2(q+1)\#\mathcal P\blockparen{\sup_{t\in I}\abs{g(t)}}$\cfadd{def:blocks}\dott}
\argument{the fact that $\mathcal A\subseteq\mathcal S_d$; \cref{nri:block}}{
that for all $A\in\mathcal A$ it holds that $\mathcal F$ is not a time filter on $J$ with
unbounded alternation for $A$ along $x$\cfadd{def:unbounded}\dott}
\argument{the fact that $\mathcal A\in\operatorname{Part}(\R^d)$; the fact that $\#\mathcal A<\infty$;
the assumption that $\mathcal F$ is a time filter on $J$;
the fact that for all $A\in\mathcal A$ it holds that $\mathcal F$ is not a time filter on $J$
with unbounded alternation for $A$ along $x$; \cref{cor:block-partition}}{
that there exist $D\in\mathcal F$, $M\in\N$ such that for every block $I\subseteq D\cap P$
there exists $\mathcal P\in\operatorname{Part}(I)$ with $\#\mathcal P\le M$ such that
for all $K\in\mathcal P$ it holds that $K$ is convex and that there exists $A\in\mathcal A$
such that $x(K)\subseteq A$\dott}
\argument{the fact that for every block $I\subseteq D\cap P$ there exists $\mathcal P\in\operatorname{Part}(I)$
with $\#\mathcal P\le M$ such that for all $K\in\mathcal P$ it holds that $K$ is convex
and that there exists $A\in\mathcal A$ such that $x(K)\subseteq A$;
the fact that for every block $I\subseteq P$ and every $\mathcal P\in\operatorname{Part}(I)$
with $\#\mathcal P<\infty$, $\mathcal P\subseteq\blockset{K\subseteq I\colon K\text{ is convex}}$, and
$\forall\,K\in\mathcal P\colon\exists\,A\in\mathcal A\colon x(K)\subseteq A$
it holds that $\obsvar_I(g)\le2(q+1)\#\mathcal P\blockparen{\sup_{t\in I}\abs{g(t)}}$}{
that for every block $I\subseteq D\cap P$ it holds that $\obsvar_I(g)\le2(q+1)M\blockparen{\sup_{t\in I}\abs{g(t)}}$\dott}
\end{aproof}

\subsection{Unit tangents and normal profiles}

For results and comments on limit directions of
the Hessian along non-oscillating \GF\ trajectories at finite limit points
we refer, \eg, to \cite[Lemma~5.4, Theorem~5.5, Theorem~8.2, and Section~9(2)]{GrandjeanHessian2013}
and for such results and comments but at infinity instead of finite limit points we refer, \eg, to
\cite[Theorem~7.4 and Section~9(2)]{GrandjeanHessian2013}.

\begin{athm}{corollary}{nri:unit-tangent}
Assume \cref{set:clock}, assume $\lambda(J)=\blockset{1}$, let $z\in Z$,
let $w\colon zJ\to\R^n$ satisfy for all $r\in zJ$ that $w(r)=\unitmap_n(zX(x_z(r)))$,
let $A=\blockset{q\in\R^n\colon(v_z=-1)\lor(q=p_z)}$, and for every $q\in A$
let $g_q\colon zJ\to\R^n$ satisfy for all $r\in zJ$ that
$g_q(r)=\unitmap_n(v_z(q-x_z(r)))$ \cfload.
Then exactly one of the following statements holds:
\begin{enumerate}[label=(\roman*),ref=\roman*]
\item\llabel{it:stationary}
There exists $a\in zJ$ such that $\#x_z(R_{z,a})=1$.
\item\llabel{it:moving}
There exist $a\in zJ$, $e\in\R^n$ with $\abs e=1$ such that
\begin{enumerate}[label=(\alph*),ref=\alph*]
\item\llabel{it:tangent}
it holds for all $r\in R_{z,a}$ that $x_z'(r)\ne0$ and $w(r)=\abs{x_z'(r)}^{-1}x_z'(r)$,
\item\llabel{it:velocity}
it holds that $\obsvar_{R_{z,a}}(w)<\infty$ and $\limsup_{r\to\sup(zJ)}\abs{w(r)-e}=0$,
and
\item\llabel{it:secant}
for all $q\in A$ there exists $b\in R_{z,a}$ such that
\begin{equation}\llabel{eq:obs-secant}
 q\notin x_z(R_{z,b}),\qquad \obsvar_{R_{z,b}}(g_q)<\infty,
 \qquad\text{and}\qquad \limsup_{r\to\sup(zJ)}\abs{g_q(r)-e}=0.
\end{equation}
\end{enumerate}
\end{enumerate}
\cfout
\end{athm}
\begin{aproof}
Throughout this proof let $E=\blockset{y\in U\colon\nabla F(y)=0}$ \cfload.
\argument{\cref{eq:obs-clock}; the assumption that $\lambda(J)=\blockset{1}$;
the assumption that $\theta$ is locally absolutely continuous;
the assumption that for all $r\in zJ$ it holds that $x_z(r)=\theta(zr)$;
the fact that $X\circ\theta$ is continuous; the fundamental theorem of calculus; the chain rule}{
that $x_z\in C^1(zJ,U)$ and that for all $r\in zJ$ it holds that $x_z'(r)=zX(x_z(r))$\dott}
\argument{the assumption that $F$ is definable; the fact that $E$ is definable;
\cref{nri:clocks.it:incidence} of \cref{nri:clocks};
\cref{eq:obs-fields}; the fact that for all $r\in zJ$ it holds that $x_z'(r)=zX(x_z(r))$}{
that there exists $c\in zJ$ such that
$(x_z'(R_{z,c})=\blockset{0})\lor(0\notin x_z'(R_{z,c}))$\cfadd{definition:definable-function}\dott}
\argument{the fact that $x_z\in C^1(zJ,U)$; the mean value theorem;
the fact that for all $a,b\in zJ$ it holds that $R_{z,a}\cap R_{z,b}=R_{z,\max\blockset{a,b}}\ne\emptyset$}{
that for all $a,b\in zJ$ with $\#x_z(R_{z,a})=1$ it holds that $0\in x_z'(R_{z,b})$\dott}
We claim that there exist $a\in R_{z,c}$, $e\in\R^n$ with $\abs e=1$ such that
\begin{equation}\llabel{eq:obs-tangent-alternative}
\begin{aligned}
 &\bigl(\#x_z(R_{z,a})=1\bigr)\\
 &\quad\lor\biggl(
 \bigl(0\notin x_z'(R_{z,a})\bigr)\\
 &\qquad\land\bigl(\obsvar_{R_{z,a}}(w)<\infty\bigr)
 \land\bigl(\limsup_{r\to\sup(zJ)}\abs{w(r)-e}=0\bigr)\\
 &\qquad\land\biggl(\forall\,q\in A\colon\exists\,b\in R_{z,a}\colon
 (q\notin x_z(R_{z,b}))\land(\obsvar_{R_{z,b}}(g_q)<\infty)\\
 &\hspace{95pt}\land\bigl(\limsup_{r\to\sup(zJ)}\abs{g_q(r)-e}=0\bigr)
 \biggr)\biggr).
\end{aligned}
\end{equation}
To prove \cref{eq:obs-tangent-alternative}, we distinguish between the case
$x_z'(R_{z,c})=\blockset{0}$ and the case $0\notin x_z'(R_{z,c})$.
We first prove \cref{eq:obs-tangent-alternative} in the case $x_z'(R_{z,c})=\blockset{0}$.
\argument{the assumption that $x_z'(R_{z,c})=\blockset{0}$;
the fact that $x_z\in C^1(zJ,U)$; the fact that $R_{z,c}$ is nonempty and convex;
the assumption that $n\in\N$; the mean value theorem}{
that there exist $a\in R_{z,c}$, $e\in\R^n$ with $\abs e=1$ such that
$\#x_z(R_{z,a})=1$\dott}
This proves \cref{eq:obs-tangent-alternative} in the case $x_z'(R_{z,c})=\blockset{0}$.
Finally, we prove \cref{eq:obs-tangent-alternative} in the case $0\notin x_z'(R_{z,c})$.
In the following let $f\colon D_z\to\R^n$
satisfy for all $y\in D_z$ that $f(y)=\unitmap_n(zY(y))$ \cfload.
\argument{\cref{nri:clocks.it:field,nri:clocks.it:entry} of \cref{nri:clocks}; \cref{eq:obs-fields};
the assumption that $0\notin x_z'(R_{z,c})$;
the fact that for all $r\in zJ$ it holds that $x_z'(r)=zX(x_z(r))$;
the assumption that for all $r\in zJ$ it holds that $w(r)=\unitmap_n(zX(x_z(r)))$;
the fact that for all $y\in U$ it holds that $\operatorname{tr}\mathsf M(y)>0$;
the fact that for all $y\in\R^n$, $d\in(0,\infty)$ it holds that $\unitmap_n(dy)=\unitmap_n(y)$}{
that $D_z$ and $f$ are definable and that there exists $d\in R_{z,c}$ with $x_z(R_{z,d})\subseteq D_z$
such that for all $r\in R_{z,d}$ it holds that
\begin{equation}\llabel{eq:obs-unit}
 f(x_z(r))=w(r)=\abs{x_z'(r)}^{-1}x_z'(r)
 \qquad\text{and}\qquad\abs{w(r)}=1\dott
\end{equation}}
\argument{\cref{eq:obs-unit}; the fact that $D_z$ and $f$ are definable;
the fact that $x_z(R_{z,d})\subseteq D_z$;
\cref{nri:variation.it:bounded} of \cref{nri:variation}; the reverse triangle inequality}{
that there exist $a\in R_{z,d}$, $e\in\R^n$ such that
$\obsvar_{R_{z,a}}(w)<\infty$, $\limsup_{r\to\sup(zJ)}\abs{w(r)-e}=0$, and $\abs e=1$\dott}
In the following let $q\in A$ and let $h\colon zJ\to\R$ satisfy for all $r\in zJ$
that $h(r)=e^{\mathsf T}(x_z(r)-q)$ \cfload.
\argument{\cref{eq:obs-unit}; the fact that $\abs e=1$;
the fact that $\limsup_{r\to\sup(zJ)}\abs{w(r)-e}=0$;
the fact that for all $r\in zJ$ it holds that $h'(r)=e^{\mathsf T}x_z'(r)$;
the Cauchy--Schwarz inequality}{
that there exists $l\in R_{z,a}$ such that for all $r\in R_{z,l}$ it holds that
\begin{equation}\llabel{eq:obs-projection}
 h'(r)=\abs{x_z'(r)}e^{\mathsf T}w(r)\ge\abs{x_z'(r)}/2>0
 \qquad\text{and}\qquad
 \abs{(h'(r))^{-1}x_z'(r)-e}\le4\abs{w(r)-e}\dott
\end{equation}}
\argument{the fact that $\limsup_{r\to\sup(zJ)}\abs{w(r)-e}=0$;
\cref{eq:obs-projection}; the fundamental theorem of calculus; the triangle inequality}{
that $\limsup_{r\to\sup(zJ)}\abs{(h'(r))^{-1}x_z'(r)-e}=0$
and that for all $s,t\in R_{z,l}$ with $s<t$ it holds that
\begin{equation}\llabel{eq:obs-displacement}
 h(t)>h(s)\qquad\text{and}\qquad
 \abs{x_z(t)-x_z(s)}\le 2(h(t)-h(s))\dott
\end{equation}}
We claim that there exists $m\in R_{z,l}$ such that
\begin{equation}\llabel{eq:obs-ratio}
 \sup_{r\in R_{z,m}}v_z h(r)\le0,\qquad 0\notin h(R_{z,m}),
 \qquad\text{and}\qquad
 \limsup_{r\to\sup(zJ)}\abs{(h(r))^{-1}(x_z(r)-q)-e}=0.
\end{equation}
To prove \cref{eq:obs-ratio}, we distinguish between the case $v_z=1$ and the case $v_z=-1$.
\argument{the assumption that $v_z\in\blockset{-1,1}$}{that $(v_z=1)\lor(v_z=-1)$\dott}
We first prove \cref{eq:obs-ratio} in the case $v_z=1$.
\argument{the assumption that $v_z=1$; the fact that $q\in A$;
\cref{nri:clocks.it:limit} of \cref{nri:clocks}; \cref{eq:obs-displacement};
the fact that for all $r\in zJ$ it holds that $h(r)=e^{\mathsf T}(x_z(r)-q)$}{
that $q=p_z$, $\limsup_{r\to\sup(zJ)}\abs{x_z(r)-q}=0$,
$\limsup_{r\to\sup(zJ)}\abs{h(r)}=0$, and $h(R_{z,l})\subseteq(-\infty,0)$\dott}
\argument{the fact that $\limsup_{r\to\sup(zJ)}\abs{x_z(r)-q}=0$;
the fact that $\limsup_{r\to\sup(zJ)}\abs{h(r)}=0$;
the fact that $h(R_{z,l})\subseteq(-\infty,0)$; \cref{eq:obs-projection};
the fact that $\limsup_{r\to\sup(zJ)}\abs{(h'(r))^{-1}x_z'(r)-e}=0$;
l'H\^opital's rule}{
that for all $m\in R_{z,l}$ it holds that $\sup_{r\in R_{z,m}}h(r)\le0$, $0\notin h(R_{z,m})$,
and $\limsup_{r\to\sup(zJ)}\abs{(h(r))^{-1}(x_z(r)-q)-e}=0$\dott}
This proves \cref{eq:obs-ratio} in the case $v_z=1$.
Finally, we prove \cref{eq:obs-ratio} in the case $v_z=-1$.
\argument{the assumption that $v_z=-1$; \cref{nri:clocks.it:limit} of \cref{nri:clocks};
the assumption that $x_z(R_{z,T_z})-p_z\subseteq W_z$; the reverse triangle inequality}{
that for all $s\in R_{z,l}$ it holds that $\liminf_{r\to\sup(zJ)}\abs{x_z(r)-x_z(s)}=\infty$\dott}
\argument{\cref{eq:obs-displacement}; the fact that $R_{z,l}\ne\emptyset$;
the fact that for all $s\in R_{z,l}$ it holds that $\liminf_{r\to\sup(zJ)}\abs{x_z(r)-x_z(s)}=\infty$}{
that $\liminf_{r\to\sup(zJ)}h(r)=\infty$\dott}
\argument{the fact that $\liminf_{r\to\sup(zJ)}h(r)=\infty$; \cref{eq:obs-projection};
the fact that $\limsup_{r\to\sup(zJ)}\abs{(h'(r))^{-1}x_z'(r)-e}=0$;
l'H\^opital's rule}{
that there exists $m\in R_{z,l}$ such that $\sup_{r\in R_{z,m}}(-h(r))\le0$, $0\notin h(R_{z,m})$,
and $\limsup_{r\to\sup(zJ)}\abs{(h(r))^{-1}(x_z(r)-q)-e}=0$\dott}
This proves \cref{eq:obs-ratio} in the case $v_z=-1$.
We have thus proved \cref{eq:obs-ratio}.
\argument{\cref{eq:obs-ratio}; the fact that $\abs e=1$; the fact that $\unitmap_n$ is continuous at $e$;
the fact that for all $r\in R_{z,m}$ it holds that $-v_z h(r)>0$ and
$g_q(r)=\unitmap_n((h(r))^{-1}(x_z(r)-q))$}{
that $q\notin x_z(R_{z,m})$ and $\limsup_{r\to\sup(zJ)}\abs{g_q(r)-e}=0$\dott}
In the following let $k\colon U\to\R^n$ satisfy for all $y\in U$ that $k(y)=\unitmap_n(v_z(q-y))$ \cfload.
\argument{the fact that $U$ and $k$ are definable; the fact that $g_q=k\circ x_z$;
the fact that $m\in R_{z,a}$; the fact that $x_z(R_{z,m})\subseteq U$;
the fact that $\sup_{r\in zJ}\abs{g_q(r)}\le1$; \cref{nri:variation.it:bounded} of \cref{nri:variation}}{
that there exists $b\in R_{z,m}$ such that $\obsvar_{R_{z,b}}(g_q)<\infty$\dott}
\argument{the fact that $R_{z,b}\subseteq R_{z,m}\subseteq R_{z,a}$;
the fact that $b\in R_{z,m}$; the fact that $\obsvar_{R_{z,b}}(g_q)<\infty$;
the fact that $q\notin x_z(R_{z,m})$; the fact that $\limsup_{r\to\sup(zJ)}\abs{g_q(r)-e}=0$}{
that for all $q\in A$ there exists $b\in R_{z,a}$ such that $q\notin x_z(R_{z,b})$,
$\obsvar_{R_{z,b}}(g_q)<\infty$, and $\limsup_{r\to\sup(zJ)}\abs{g_q(r)-e}=0$\dott}
This proves \cref{eq:obs-tangent-alternative} in the case $0\notin x_z'(R_{z,c})$.
We have thus proved \cref{eq:obs-tangent-alternative}.
\end{aproof}

\begin{athm}{corollary}{nri:allwidths}
Assume \cref{set:clock}, let $z\in Z$, $a\in zJ$, $m\in\N\cup\blockset{0}$, $k\in\N$,
let $\Omega\subseteq U$ be definable, assume $x_z(R_{z,a})\subseteq\Omega$,
let $P\colon\Omega\to\R^m$, $N\colon\Omega\to\R^k$, and $d\colon P(\Omega)\to(0,\infty)$ be definable,
let $O=R_{z,a}$, let $u\colon O\to\R^k$ satisfy for all $r\in O$ that
$u(r)=(d(P(x_z(r))))^{-1}N(x_z(r))$,
let $\ell=\liminf_{r\to\sup O}\abs{u(r)}$,
and for every $y\in\R^k$ let $g_y\colon O\to\R^k$ satisfy for all $r\in O$ that
$g_y(r)=\unitmap_k(N(x_z(r))-y)$\cfadd{def:point}\cfadd{definition:definable-function} \cfload.
Then
\begin{enumerate}[label=(\roman*),ref=\roman*]
\item\llabel{it:norm}
it holds that $\limsup_{r\to\sup O}\abs{u(r)}=\ell$,
\item\llabel{it:finite}
for all $s\in O$ with $\ell<\infty$ there exist $b\in R_{z,s}$, $w\in\R^k$ such that
\begin{equation}\llabel{eq:obs-profile-limit}
 \obsvar_{R_{z,b}}(u)<\infty,\qquad \limsup_{r\to\sup O}\abs{u(r)-w}=0,
 \qquad\text{and}\qquad \abs w=\ell,
\end{equation}
\item\llabel{it:normalization}
it holds that $\unitmap_k\circ u=g_0$,
\item\llabel{it:directions}
for all $y\in\R^k$ there exist $b\in O$, $e\in\R^k$ such that
$\obsvar_{R_{z,b}}(g_y)<\infty$ and $\limsup_{r\to\sup O}\abs{g_y(r)-e}=0$,
\item\llabel{it:cluster}
it holds for all $w\in\R^k$ with $\liminf_{r\to\sup O}\abs{u(r)-w}=0$
that $\limsup_{r\to\sup O}\abs{u(r)-w}=0$, and
\item\llabel{it:integral}
for all $M\in(0,\infty)$ with $u\in C^1(O,\R^k)$ there exists $b\in O$
such that for all $t\in R_{z,b}$ it holds that
\begin{equation}\llabel{eq:obs-truncated}
 \int_{\blockset{r\in O\colon(r\ge t)\land(\abs{u(r)}\le M)}}\abs{u'(r)}\dd r<\infty.
\end{equation}
\end{enumerate}
\cfout
\end{athm}
\begin{aproof}
Throughout this proof let $f\colon\Omega\to\R^k$ and $h\colon\Omega\to\R$ satisfy for all $w\in\Omega$
that $f(w)=(d(P(w)))^{-1}N(w)$ and $h(w)=\abs{f(w)}$ \cfload.
\argument{the assumption that for all $r\in O$ it holds that $u(r)=(d(P(x_z(r))))^{-1}N(x_z(r))$;
the assumption that $P$, $N$, and $d$ are definable;
the assumption that $d(P(\Omega))\subseteq(0,\infty)$;
the assumption that $x_z(O)\subseteq\Omega$;
the fact that for all $w\in\R^k$, $\alpha\in(0,\infty)$ it holds that $\unitmap_k(\alpha w)=\unitmap_k(w)$}{
that $f$ and $h$ are definable, that $u=f\circ(x_z|_O)$, that $\unitmap_k\circ u=g_0$,
and that for all $r\in O$ it holds that $h(x_z(r))=\abs{u(r)}$\dott}
\argument{the assumption that $\Omega$ is definable; the fact that $h$ is definable;
the assumption that $x_z(O)\subseteq\Omega$;
\cref{nri:variation.it:signs} of \cref{nri:variation};
the fact that for all $r\in O$ it holds that $h(x_z(r))=\abs{u(r)}$}{
that there exist $c\in O$, $\sigma\in\blockset{-1,1}$ such that for all $s,t\in R_{z,c}$ with $s<t$
it holds that $\sigma\abs{u(s)}\le\sigma\abs{u(t)}$\dott}
\argument{the fact that for all $s,t\in R_{z,c}$ with $s<t$
it holds that $\sigma\abs{u(s)}\le\sigma\abs{u(t)}$;
the fact that $\sigma\in\blockset{-1,1}$; the assumption that $\ell=\liminf_{r\to\sup O}\abs{u(r)}$;
the monotone convergence theorem for real functions}{
that $\limsup_{r\to\sup O}\abs{u(r)}=\ell$ and that for all $s\in O$ with $\ell<\infty$
there exists $t\in R_{z,s}$ such that $\sup_{r\in R_{z,t}}\abs{u(r)}\le\ell+1$\dott}
\argument{the fact that for all $s\in O$ with $\ell<\infty$
there exists $t\in R_{z,s}$ such that $\sup_{r\in R_{z,t}}\abs{u(r)}\le\ell+1$;
the assumption that $\Omega$ is definable; the fact that $f$ is definable; the fact that $u=f\circ(x_z|_O)$;
\cref{nri:variation.it:bounded} of \cref{nri:variation}; the reverse triangle inequality}{
that for all $s\in O$ with $\ell<\infty$ there exist $b\in R_{z,s}$, $w\in\R^k$ such that
\begin{equation}\llabel{eq:obs-width-bound}
 \obsvar_{R_{z,b}}(u)<\infty,\qquad \limsup_{r\to\sup O}\abs{u(r)-w}=0,
 \qquad\text{and}\qquad \abs w=\ell\dott
\end{equation}}
\argument{the fact that for all $w\in\R^k$ with $\liminf_{r\to\sup O}\abs{u(r)-w}=0$
it holds that $\ell\le\abs w<\infty$; \cref{eq:obs-width-bound}; the triangle inequality}{
that for all $w\in\R^k$ with $\liminf_{r\to\sup O}\abs{u(r)-w}=0$
it holds that $\limsup_{r\to\sup O}\abs{u(r)-w}=0$\dott}
In the following let $y\in\R^k$ and let $j\colon\Omega\to\R^k$ satisfy for all $w\in\Omega$
that $j(w)=\unitmap_k(N(w)-y)$ \cfload.
\argument{the assumption that $\Omega$ is definable; the fact that $j$ is definable;
the fact that $g_y=j\circ(x_z|_O)$;
the fact that $\sup_{r\in O}\abs{g_y(r)}\le1$; \cref{nri:variation.it:bounded} of \cref{nri:variation}}{
that for all $y\in\R^k$ there exist $b\in O$, $e\in\R^k$ such that
$\obsvar_{R_{z,b}}(g_y)<\infty$ and $\limsup_{r\to\sup O}\abs{g_y(r)-e}=0$\dott}
In the following let $M\in(0,\infty)$, assume $u\in C^1(O,\R^k)$,
and let $E=\blockset{r\in O\colon\abs{u(r)}\le M}$ \cfload.
\argument{the fact that $(\ell<\infty)\lor(\ell=\infty)$; \cref{eq:obs-width-bound};
the assumption that $\ell=\liminf_{r\to\sup O}\abs{u(r)}$;
the fact that $E=\blockset{r\in O\colon\abs{u(r)}\le M}$}{
that there exists $b\in O$ such that
$(\obsvar_{R_{z,b}}(u)<\infty)\lor(E\cap R_{z,b}=\emptyset)$\dott}
\argument{the assumption that $u\in C^1(O,\R^k)$; the arc length formula;
the monotone convergence theorem}{
that for all $t\in R_{z,b}$ it holds that
\begin{equation}\llabel{eq:obs-length}
 \int_{E\cap[t,\infty)}\abs{u'(r)}\dd r
 \le\int_t^{\sup O}\abs{u'(r)}\dd r
 =\sup_{s\in R_{z,t}}\obsvar_{[t,s]}(u)\le\obsvar_{R_{z,b}}(u)\dott
\end{equation}}
\argument{\cref{eq:obs-length}; the fact that $(\obsvar_{R_{z,b}}(u)<\infty)\lor(E\cap R_{z,b}=\emptyset)$;
the fact that $\int_{\emptyset}\abs{u'(r)}\dd r=0$}{
that for all $M\in(0,\infty)$ with $u\in C^1(O,\R^k)$ there exists $b\in O$
such that for all $t\in R_{z,b}$ it holds that
$\int_{\blockset{r\in O\colon(r\ge t)\land(\abs{u(r)}\le M)}}\abs{u'(r)}\dd r<\infty$\dott}
\end{aproof}

\section{Limits of the metric extension}\label{nri:examples}

In \cref{nri:unified} we establish non-oscillation of \GF\ trajectories under,
among other assumptions, the hypothesis that the metric is definable and locally
Lipschitz continuous. In this section we show that this hypothesis can, in general,
not be omitted. Specifically, in \cref{prop:smooth-crossings} we construct a
counterexample to non-oscillation of \GF\ trajectories at finite limit points in
the absence of definability of the metric. Moreover, in \cref{nri:holderexample} and \cref{prop:flat-shear}
we construct counterexamples at finite limit points for definable metrics which are
locally H\"older continuous with exponents arbitrarily close to one.
In \cref{prop:metric} we construct a counterexample at infinity for a semialgebraic
real analytic metric which converges to the Euclidean metric at an arbitrarily
prescribed algebraic rate.
For each prescribed finite order \(k\in\N\), Daniilidis, Haddou, \& Ley
\cite[Theorem~1.1]{DHL} construct a convex \(C^k\)-potential whose nonstationary
maximal \GF\ trajectories spiral both at the origin and at infinity.
For oscillating \GF\ trajectories with singular metrics, see Grandjean
\cite[Propositions~4.1 and~5.1]{G14MR3200186}.

\subsection{Failure without definability of the metric}

\begin{athm}{proposition}{prop:smooth-crossings}
Let $F\colon\R^2\to\R$ satisfy for all $w\in\R^2$ that $F(w)=\abs w^2/2$,
let $h\colon\R\to\R$, $c\colon\R\to\R$, and $b\colon\R\to\R$ satisfy
$h(0)=c(0)=b(0)=0$, assume for all $x\in\R\backslash\blockset{0}$ that
\begin{equation}\llabel{eq:flat-data}
 h(x)=\exp(-x^{-2})\sin(x^{-1}),\qquad c(x)=x^{-1}h(x),
 \qquad\text{and}\qquad b(x)=h'(x)-c(x),
\end{equation}
let $B\colon\R\to\R^{2\times2}$ satisfy for all $x\in\R$ that
\begin{equation}\llabel{eq:flat-inverse}
 B(x)=\begin{pmatrix}1-b(x)c(x)&b(x)\\ b(x)&1\end{pmatrix},
\end{equation}
and let $\theta=\blockparen{\theta_1,\theta_2}\colon\R\to\R^2$ satisfy for all $t\in\R$
that $\theta(t)=\blockparen{e^{-t},h(e^{-t})}$ \cfload.
Then
\begin{enumerate}[label=(\roman*),ref=\roman*]
\item\llabel{it:minimum}
it holds that $\nabla F(0)=0$, $\blockparen{\operatorname{Hess}F}(0)=\mathrm{Id}_2$,
and $F^{-1}((-\infty,F(0)])=\blockset{0}$,
\item\llabel{it:flat}
it holds for all $f\in\blockset{h,c,b}$, $j\in\N$ that $f\in C^\infty(\R,\R)$ and $f^{(j)}(0)=0$,
\item\llabel{it:metric}
there exist $\delta\in(0,1)$, $\mathsf M\in C^\infty((-\delta,\delta)\times\R,\R^{2\times2})$ such that
\begin{enumerate}[label=(\alph*),ref=\alph*]
\item\llabel{it:inverse}
it holds for all $x\in(-\delta,\delta)$, $y\in\R$ that
$\mathsf M(x,y)$ is symmetric and positive definite and that $(\mathsf M(x,y))^{-1}=B(x)$,
\item\llabel{it:not-definable}
it holds for every o-minimal structure $\mathcal S$ that $\mathsf M$ is not definable
with respect to $\mathcal S$\cfadd{definition:o-minimal-structure}\cfadd{definition:definable-function},
and
\item\llabel{it:flow}
it holds for all $t\in(-\log\delta,\infty)$ that
$\theta'(t)=-(\mathsf M(\theta(t)))^{-1}\nabla F(\theta(t))$,
\end{enumerate}
\item\llabel{it:smooth}
it holds that $\theta\in C^\infty(\R,\R^2)$,
\item\llabel{it:limit}
it holds that $\limsup_{t\to\infty}\abs{\theta(t)}=0$,
and
\item\llabel{it:crossings}
for all $T\in\R$ there exists $t\in(T,\infty)$ such that $\theta_2(t)=0$ and $\theta_2'(t)\ne0$.
\end{enumerate}
\cfout
\end{athm}
\begin{aproof}
\argument{the assumption that for all $w\in\R^2$ it holds that $F(w)=\abs w^2/2$}{
that $F^{-1}((-\infty,F(0)])=\blockset{0}$ and that for all $w\in\R^2$ it holds that
$\nabla F(w)=w$ and $\blockparen{\operatorname{Hess}F}(w)=\mathrm{Id}_2$\dott}
In the following let $D=\R\backslash\blockset{0}$ and let $g\colon D\to\R$ satisfy
for all $x\in D$ that $g(x)=\exp(-x^{-2})$ \cfload.
\argument{\cref{eq:flat-data}; the product rule; the chain rule;
the fact that for all $x\in D$ it holds that $g'(x)=2x^{-3}g(x)$}{
that for all $x\in D$ it holds that
\begin{equation}\llabel{eq:flat-b}
 b(x)=g(x)\blockbracket{(2x^{-3}-x^{-1})\sin(x^{-1})-x^{-2}\cos(x^{-1})}\dott
\end{equation}}
In the following let $W=\blockset{f\in\R^\R\colon f(0)=0}$ and let $\mathcal V\subseteq W$ satisfy
\begin{equation}\llabel{eq:flat-class}
 \mathcal V=\blockset[\big]{f\in W\colon\exists\,P,Q\in\R[X]\colon\forall\,x\in D\colon
 f(x^{-1})=e^{-x^2}\blockbracket{P(x)\sin x+Q(x)\cos x}}\ifnocf.
\end{equation}
\cfload[.]
\argument{\cref{eq:flat-class}; the product rule; the chain rule}{
that for all $f\in\mathcal V$ it holds that $f|_D\in C^\infty(D,\R)$\dott}
\argument{\cref{eq:flat-data,eq:flat-b,eq:flat-class}; the assumption that $h(0)=c(0)=b(0)=0$;
the fact that for all $x\in D$ it holds that $g(x^{-1})=e^{-x^2}$;
the fact that for all $j\in\N$ it holds that $\limsup_{x\to0}\abs x^{-j}g(x)=0$;
the fact that $\sin$ and $\cos$ are bounded}{
that $\blockset{h,c,b}\subseteq\mathcal V$ and that for all $f\in\mathcal V$ it holds that
$\limsup_{x\to0}\abs{x^{-1}f(x)}=0$ and $f'(0)=0$\dott}
\argument{\cref{eq:flat-class}; the fact that for all $f\in\mathcal V$ it holds that $f'(0)=0$;
the fact that for all $f\in\mathcal V$ it holds that $f|_D\in C^\infty(D,\R)$;
the fact that for all $f\in\mathcal V$, $x\in D$ it holds that $f'(x^{-1})=-x^2\frac{\dd}{\dd x}f(x^{-1})$;
the fact that for all $P\in\R[X]$ it holds that $P'\in\R[X]$; the product rule; the chain rule}{
that for all $f\in\mathcal V$ it holds that $f\in C(\R,\R)$ and $f'\in\mathcal V$\dott}
\argument{the fact that $\blockset{h,c,b}\subseteq\mathcal V$;
the fact that for all $f\in\mathcal V$ it holds that $f\in C(\R,\R)$, $f'\in\mathcal V$, and $f'(0)=0$}{
that for all $f\in\blockset{h,c,b}$, $j\in\N$ it holds that $f\in C^\infty(\R,\R)$ and $f^{(j)}(0)=0$\dott}
\argument{\cref{eq:flat-inverse}; the fact that $b,c\in C^\infty(\R,\R)$;
the assumption that $b(0)=c(0)=0$; the fact that $B(0)=\mathrm{Id}_2$;
Sylvester's criterion; the inverse matrix formula}{
that there exist $\delta\in(0,1)$, $\mathsf M\in C^\infty((-\delta,\delta)\times\R,\R^{2\times2})$
such that for all $x\in(-\delta,\delta)$, $y\in\R$ it holds that
$\mathsf M(x,y)$ is symmetric and positive definite and that $(\mathsf M(x,y))^{-1}=B(x)$\dott}
In the following let $A=\blockset{x\in(0,\delta)\colon b(x)>0}$ and
for every $j\in\N$ let $r_j=(j\pi)^{-1}$ and let $\tau_j=\log(j\pi)$ \cfload.
\argument{\cref{eq:flat-b}; the fact that for all $j\in\N$ it holds that
$\sin(j\pi)=0$ and $\cos(j\pi)=(-1)^j$}{
that for all $j\in\N$ it holds that
\begin{equation}\llabel{eq:flat-sign}
 b(r_j)=(-1)^{j+1}(j\pi)^2\exp(-(j\pi)^2)\dott
\end{equation}}
\argument{\cref{eq:flat-sign}; the fact that $\limsup_{j\to\infty}r_j=0$;
the fact that $A=\blockset{x\in(0,\delta)\colon b(x)>0}$}{
that $\inf A=\inf((0,\delta)\backslash A)=0$\dott}
\argument{the fact that $A\subseteq(0,\delta)$;
the fact that $\inf A=\inf((0,\delta)\backslash A)=0$;
the one-dimensional cell decomposition theorem}{
that for every o-minimal structure $\mathcal S$ it holds that $A\notin\mathcal S_1$%
\cfadd{definition:o-minimal-structure}\dott}
\argument{\cref{eq:flat-inverse}; the fact that $A=\blockset{x\in(0,\delta)\colon b(x)>0}$;
the fact that for all $x\in(0,\delta)$ it holds that $(\mathsf M(x,0))^{-1}=B(x)$ and $\det B(x)>0$;
the inverse matrix formula}{
that $A=\blockset{x\in(0,\delta)\colon(\mathsf M(x,0))_{1,2}<0}$\dott}
\argument{the fact that $A=\blockset{x\in(0,\delta)\colon(\mathsf M(x,0))_{1,2}<0}$;
the fact that for every o-minimal structure $\mathcal S$ it holds that $A\notin\mathcal S_1$}{
that for every o-minimal structure $\mathcal S$ it holds that $\mathsf M$ is not definable
with respect to $\mathcal S$\cfadd{definition:definable-function}\dott}
\argument{\cref{eq:flat-data,eq:flat-inverse}; the fact that for all $w\in\R^2$ it holds that $\nabla F(w)=w$;
the fact that for all $x\in(0,\delta)$ it holds that $xc(x)=h(x)$ and $x(b(x)+c(x))=xh'(x)$}{
that for all $x\in(0,\delta)$ it holds that
\begin{equation}\llabel{eq:flat-field}
 -B(x)\nabla F(x,h(x))=\blockparen{-x,-xh'(x)}\dott
\end{equation}}
\argument{\cref{eq:flat-field}; the fact that $h\in C^\infty(\R,\R)$; the assumption that $h(0)=0$;
the assumption that for all $t\in\R$ it holds that $\theta(t)=\blockparen{e^{-t},h(e^{-t})}$;
the fact that for all $t\in(-\log\delta,\infty)$ it holds that $0<e^{-t}<\delta$ and
$(\mathsf M(\theta(t)))^{-1}=B(e^{-t})$; the chain rule}{
that $\theta\in C^\infty(\R,\R^2)$, that $\limsup_{t\to\infty}\abs{\theta(t)}=0$,
and that for all $t\in(-\log\delta,\infty)$ it holds that
$\theta'(t)=-(\mathsf M(\theta(t)))^{-1}\nabla F(\theta(t))$\dott}
\argument{\cref{eq:flat-data,eq:flat-sign}; the fact that for all $j\in\N$ it holds that
$e^{-\tau_j}=r_j$, $h(r_j)=0$, and $\theta_2'(\tau_j)=-r_j h'(r_j)$;
the fact that $\sup_{j\in\N}\tau_j=\infty$}{
that for all $T\in\R$ there exists $j\in\N$ with $\tau_j>T$ such that
$\theta_2(\tau_j)=0$ and $\theta_2'(\tau_j)=(-1)^j j\pi\exp(-(j\pi)^2)\ne0$\dott}
\end{aproof}

\subsection{H\"older metrics at finite endpoints}

\begin{athm}{setting}{set:shear}
Let $J=\blockparen{\begin{smallmatrix}0&-1\\1&0\end{smallmatrix}}$,
let $E\colon\R\to\R^2$ satisfy for all $s\in\R$ that $E(s)=\blockparen{\cos s,\sin s}$,
and let $B\colon\R^2\to\R^{3\times3}$ and $H\colon\R^2\to\R^2$ satisfy
for all $u\in\R^2$ that
\begin{equation}\llabel{eq:shear-data}
 B(u)=\begin{pmatrix}1+\abs u^2&-u^{\mathsf T}\\-u&\mathrm{Id}_2\end{pmatrix}
 \qquad\text{and}\qquad H(u)=2(1+\abs u^2)^{-1}Ju\ifnocf.
\end{equation}
\cfload[.]
\end{athm}

\begin{athm}{lemma}{lem:shear}
Assume \cref{set:shear} and let $u\in\R^2$ \cfload.
Then
\begin{enumerate}[label=(\roman*),ref=\roman*]
\item\llabel{it:inverse}
it holds that $B(u)$ is symmetric and positive definite and that
\begin{equation}\llabel{nri:shear}
 (B(u))^{-1}=\begin{pmatrix}1&u^{\mathsf T}\\u&\mathrm{Id}_2+uu^{\mathsf T}\end{pmatrix},
\end{equation}
\item\llabel{it:ellipticity}
it holds for all $w\in\R^3$ that
$(1+\abs u)^{-2}\abs w^2\le w^{\mathsf T}B(u)w\le(1+\abs u)^2\abs w^2$,
\item\llabel{it:difference}
it holds for all $v\in\R^2$ that
$\abs{u-v}\le\norm{B(u)-B(v)}\le(1+\abs u+\abs v)\abs{u-v}$,
and
\item\llabel{it:profile}
it holds that $\abs{H(u)}\le1$, $\norm{DH(u)}\le2$, and $\abs{DH(u)u}\le1$.
\end{enumerate}
\cfout
\end{athm}
\begin{aproof}
Throughout this proof let $S=\blockparen{\begin{smallmatrix}1&0\\-u&\mathrm{Id}_2\end{smallmatrix}}$
and let $d=1+\abs u^2$ \cfload.
\argument{\cref{eq:shear-data}; the fact that for all $a\in\R$, $b\in\R^2$ it holds that
$S\blockparen{a,b}=\blockparen{a,b-au}$; the fact that $\det S=1$}{
that $B(u)=S^{\mathsf T}S$ and that $B(u)$ is symmetric and positive definite\dott}
\argument{the fact that $B(u)=S^{\mathsf T}S$;
the fact that for all $a\in\R$, $b\in\R^2$ it holds that $S\blockparen{a,b+au}=\blockparen{a,b}$;
the inverse matrix formula}{
that
\begin{equation}\llabel{eq:shear-factor}
 S^{-1}=\begin{pmatrix}1&0\\u&\mathrm{Id}_2\end{pmatrix}
 \qquad\text{and}\qquad
 (B(u))^{-1}=S^{-1}(S^{-1})^{\mathsf T}
 =\begin{pmatrix}1&u^{\mathsf T}\\u&\mathrm{Id}_2+uu^{\mathsf T}\end{pmatrix}\dott
\end{equation}}
\argument{\cref{eq:shear-factor}; the fact that $B(u)=S^{\mathsf T}S$;
the fact that $\norm{S-\mathrm{Id}_3}=\norm{S^{-1}-\mathrm{Id}_3}=\abs u$;
the triangle inequality}{
that for all $w\in\R^3$ it holds that
$(1+\abs u)^{-2}\abs w^2\le\abs{Sw}^2=w^{\mathsf T}B(u)w\le(1+\abs u)^2\abs w^2$\dott}
\argument{\cref{eq:shear-data}; the fact that for all $a\in\R$, $b,v\in\R^2$ it holds that
$\abs{\blockparen{(u-v)^{\mathsf T}b,a(u-v)}}\le\abs{u-v}\abs{\blockparen{a,b}}$;
the fact that for all $v\in\R^2$ it holds that
$\abs{(B(u)-B(v))\blockparen{1,0,0}}\ge\abs{u-v}$;
the reverse triangle inequality; the triangle inequality}{
that for all $v\in\R^2$ it holds that
$\abs{u-v}\le\norm{B(u)-B(v)}\le(1+\abs u+\abs v)\abs{u-v}$\dott}
\argument{\cref{eq:shear-data}; the fact that $d=1+\abs u^2$; the product rule; the chain rule}{
that
\begin{equation}\llabel{eq:shear-differential}
 DH(u)=2d^{-1}J(\mathrm{Id}_2-2d^{-1}uu^{\mathsf T})
 \qquad\text{and}\qquad DH(u)u=(1-2d^{-1}\abs u^2)H(u)\dott
\end{equation}}
\argument{\cref{eq:shear-data,eq:shear-differential}; the fact that $J^{\mathsf T}J=\mathrm{Id}_2$;
the fact that $2\abs u\le d$; the fact that $\abs{1-2d^{-1}\abs u^2}\le1$;
the spectral theorem}{
that $\abs{H(u)}\le1$, $\norm{DH(u)}\le2$, and $\abs{DH(u)u}\le1$\dott}
\end{aproof}

\begin{athm}{proposition}{nri:holderexample}
Assume \cref{set:shear}, let $k\in\N\cap[2,\infty)$, let $\alpha=1-1/k$,
let $F\colon\R^3\to\R$ satisfy for all $x\in\R$, $y\in\R^2$ that
$F(x,y)=(x^2+k\abs y^2)/2$,
let $v\colon\R^3\to\R^2$ satisfy $v(0)=0$,
assume for all $x\in\R$, $y\in\R^2$ with $\blockparen{x,y}\ne0$ that
\begin{equation}\llabel{eq:power-shear}
 v(x,y)=2x^{2k-1}\blockbracket{x^{2k}+\abs y^2}^{-1}Jy,
\end{equation}
let $\mathsf M=B\circ v$, let $I=(0,\infty)$,
and let $a\colon I\to\R$, $b=\blockparen{b_1,b_2}\colon I\to\R^2$, and $\theta\colon I\to\R^3$
satisfy for all $t\in I$ that
$a(t)=e^{-t}$, $b(t)=e^{-kt}E(-t)$, and $\theta(t)=\blockparen{a(t),b(t)}$ \cfload.
Then
\begin{enumerate}[label=(\roman*),ref=\roman*]
\item\llabel{it:regularity}
it holds that $\mathsf M$ is semialgebraic and that $\mathsf M|_{\R^3\backslash\blockset{0}}$ is real analytic%
\cfadd{def:semialgebraic},
\item\llabel{it:positive}
it holds for all $w\in\R^3$ that $\mathsf M(w)$ is symmetric and positive definite,
\item\llabel{it:hessian}
it holds for all $w\in\R^3$ that $\blockparen{\operatorname{Hess}F}(w)=\operatorname{diag}(1,k,k)$,
\item\llabel{it:order}
it holds for all $w\in\R^3$ with $\abs w\le1$ that $\norm{\mathsf M(w)-\mathrm{Id}_3}\le2\abs w^{k-1}$,
\item\llabel{it:holder}
for all $R\in[1,\infty)$ there exists $L\in(0,\infty)$ such that for all $w,z\in\R^3$
with $\max\blockset{\abs w,\abs z}\le R$ it holds that
$\norm{\mathsf M(w)-\mathsf M(z)}\le L\abs{w-z}^\alpha$,
\item\llabel{it:annular}
for all $L,\epsilon,\beta\in(0,\infty)$ there exist $p,q\in\R^3$
with $0<2\abs{p-q}\le\abs p<\epsilon$ such that
$\norm{\mathsf M(p)-\mathsf M(q)}>L\abs p^{\beta-1}\abs{p-q}$\cfadd{def:annular},
\item\llabel{it:flow}
it holds for all $t\in I$ that $\theta'(t)=-(\mathsf M(\theta(t)))^{-1}\nabla F(\theta(t))$,
\item\llabel{it:limit}
it holds that $\limsup_{t\to\infty}\abs{\theta(t)}=0$,
\item\llabel{it:length}
it holds that $\int_0^\infty\abs{(\unitmap_3\circ\theta)'(t)}\dd t<\infty$,
and
\item\llabel{it:crossings}
for all $T\in I$ there exists $t\in(T,\infty)$ such that $b_1(t)=0$ and $b_1'(t)\ne0$.
\end{enumerate}
\cfout
\end{athm}
\begin{aproof}
\argument{\cref{eq:shear-data,eq:power-shear}; the assumption that $v(0)=0$;
the assumption that $\mathsf M=B\circ v$; the fact that for all
$x\in\R$, $y\in\R^2$ with $\blockparen{x,y}\ne0$ it holds that
$x^{2k}+\abs y^2>0$; the Tarski--Seidenberg theorem}{
that $\mathsf M$ is semialgebraic and that $\mathsf M|_{\R^3\backslash\blockset{0}}$ is real analytic%
\cfadd{def:semialgebraic}\dott}
\argument{the assumption that $\mathsf M=B\circ v$; \cref{lem:shear.it:inverse} of \cref{lem:shear}}{
that for all $w\in\R^3$ it holds that $\mathsf M(w)$ is symmetric and positive definite\dott}
\argument{the assumption that for all $x\in\R$, $y\in\R^2$ it holds that $F(x,y)=(x^2+k\abs y^2)/2$}{
that for all $x\in\R$, $y\in\R^2$ it holds that $\nabla F(x,y)=\blockparen{x,ky}$ and
$\blockparen{\operatorname{Hess}F}(x,y)=\operatorname{diag}(1,k,k)$\dott}
\argument{\cref{eq:shear-data,eq:power-shear}; the assumption that $v(0)=0$;
\cref{lem:shear.it:profile} of \cref{lem:shear}}{
that for all $y\in\R^2$ it holds that $v(0,y)=0$ and that for all
$x\in\R\backslash\blockset{0}$, $y\in\R^2$ it holds that
\begin{equation}\llabel{eq:power-scale}
 v(x,y)=x^{k-1}H(x^{-k}y)
 \qquad\text{and}\qquad \abs{v(x,y)}\le\abs x^{k-1}\dott
\end{equation}}
\argument{\cref{eq:power-scale}; the fact that for all $y\in\R^2$ it holds that $v(0,y)=0$;
the fact that $B(0)=\mathrm{Id}_3$; the assumption that $\mathsf M=B\circ v$;
\cref{lem:shear.it:difference} of \cref{lem:shear}}{
that for all $w\in\R^3$ with $\abs w\le1$ it holds that
$\norm{\mathsf M(w)-\mathrm{Id}_3}\le(1+\abs{v(w)})\abs{v(w)}\le2\abs w^{k-1}$\dott}
\argument{\cref{eq:power-scale}; \cref{lem:shear.it:profile} of \cref{lem:shear};
the product rule; the chain rule}{
that for all $x\in\R\backslash\blockset{0}$, $y,z\in\R^2$ with $z=x^{-k}y$ it holds that
\begin{equation}\llabel{eq:power-partials}
 \abs{\partial_x v(x,y)}
 =\abs x^{k-2}\abs{(k-1)H(z)-kDH(z)z}\le(2k-1)\abs x^{k-2}
 \quad\text{and}\quad \norm{D_y v(x,y)}\le2\abs x^{-1}\dott
\end{equation}}
\argument{\cref{eq:power-scale,eq:power-partials}; the fact that for all $y\in\R^2$ it holds that $v(0,y)=0$;
the fact that $0<\alpha<1$; the mean value theorem; the triangle inequality}{
that for all $R\in[1,\infty)$, $x,s\in[-R,R]$, $y\in\R^2$ it holds that
\begin{equation}\llabel{eq:power-longitudinal}
 \abs{v(x,y)-v(s,y)}\le(2k-1)R^{k-2}\abs{x-s}
 \le(2k-1)R^{k-2}(2R)^{1-\alpha}\abs{x-s}^\alpha\dott
\end{equation}}
\argument{\cref{eq:power-scale,eq:power-partials}; the mean value theorem; the triangle inequality;
the fact that for all $r,s\in[0,\infty)$ it holds that $\min\blockset{r,s}\le r^{1-\alpha}s^\alpha$;
the assumption that $\alpha=1-1/k$}{
that for all $x\in\R\backslash\blockset{0}$, $y,z\in\R^2$ it holds that
\begin{equation}\llabel{eq:power-transverse}
 \abs{v(x,y)-v(x,z)}\le2\min\blockset{\abs x^{k-1},\abs x^{-1}\abs{y-z}}
 \le2\abs{y-z}^\alpha\dott
\end{equation}}
\argument{\cref{eq:power-scale,eq:power-longitudinal,eq:power-transverse};
the fact that for all $y\in\R^2$ it holds that $v(0,y)=0$;
the triangle inequality; the assumption that $\mathsf M=B\circ v$;
\cref{lem:shear.it:difference} of \cref{lem:shear}}{
that for all $R\in[1,\infty)$ there exists $L\in(0,\infty)$ with
$L=(1+2R^{k-1})\blockparen{2+(2k-1)R^{k-2}(2R)^{1-\alpha}}$
such that for all $w,z\in\R^3$ with $\max\blockset{\abs w,\abs z}\le R$ it holds that
$\norm{\mathsf M(w)-\mathsf M(z)}\le L\abs{w-z}^\alpha$\dott}
\argument{\cref{eq:power-shear}; the fact that $\abs{E(0)}=\abs{JE(0)}=1$;
the assumption that $\mathsf M=B\circ v$; \cref{lem:shear.it:difference} of \cref{lem:shear}}{
that for all $x\in(0,\infty)$ it holds that
\begin{equation}\llabel{eq:power-test}
 \norm{\mathsf M(x,x^kE(0))-\mathsf M(x,0)}
 \ge\abs{v(x,x^kE(0))-v(x,0)}=x^{k-1}\dott
\end{equation}}
\argument{\cref{eq:power-test}; the assumption that $k\ge2$;
the fact that for all $L,\epsilon,\beta\in(0,\infty)$ there exists $x\in(0,\epsilon)$
such that $2x^k\le x$ and $Lx^\beta<1$}{
that for all $L,\epsilon,\beta\in(0,\infty)$ there exist $x\in(0,\epsilon)$, $p,q\in\R^3$
with $p=\blockparen{x,0,0}$ and $q=\blockparen{x,x^kE(0)}$ such that
$0<2\abs{p-q}\le\abs p<\epsilon$ and
$\norm{\mathsf M(p)-\mathsf M(q)}>L\abs p^{\beta-1}\abs{p-q}$\dott}
\argument{the assumption that for all $t\in I$ it holds that $a(t)=e^{-t}$,
$b(t)=e^{-kt}E(-t)$, and $\theta(t)=\blockparen{a(t),b(t)}$;
the fact that for all $s\in\R$ it holds that $\abs{E(s)}=1$ and $E'(s)=JE(s)$;
\cref{eq:power-shear}; the product rule; the chain rule}{
that for all $t\in I$ it holds that
\begin{equation}\llabel{eq:power-curve}
 \abs{b(t)}=(a(t))^k,\qquad a(t)v(\theta(t))=Jb(t),
 \qquad\text{and}\qquad \theta'(t)=\blockparen{-a(t),-kb(t)-Jb(t)}\dott
\end{equation}}
\argument{\cref{eq:power-curve}; the fact that $J^{\mathsf T}=-J$;
the fact that for all $t\in I$ it holds that $a(t)>0$ and $\theta(t)=\blockparen{a(t),b(t)}$;
the fact that for all $x\in\R$, $y\in\R^2$ it holds that $\nabla F(x,y)=\blockparen{x,ky}$}{
that for all $t\in I$ it holds that
\begin{equation}\llabel{eq:power-gradient}
 b(t)^{\mathsf T}v(\theta(t))=(a(t))^{-1}b(t)^{\mathsf T}Jb(t)=0
 \qquad\text{and}\qquad \nabla F(\theta(t))=\blockparen{a(t),kb(t)}\dott
\end{equation}}
\argument{\cref{nri:shear,eq:power-curve,eq:power-gradient}; the assumption that $\mathsf M=B\circ v$}{
that for all $t\in I$ it holds that $\theta'(t)=-(\mathsf M(\theta(t)))^{-1}\nabla F(\theta(t))$\dott}
In the following let $u\colon I\to\R^2$ satisfy for all $t\in I$ that $u(t)=(a(t))^{-1}b(t)$ \cfload.
\argument{\cref{eq:power-curve}; the fact that for all $t\in I$ it holds that
$a(t)=e^{-t}>0$ and $u(t)=e^{-(k-1)t}E(-t)$;
the fact that for all $s\in\R$ it holds that $\abs{E(s)}=\abs{E'(s)}=1$;
the fact that for all $w\in\R^3\backslash\blockset{0}$ it holds that $\norm{D\unitmap_3(w)}=\abs w^{-1}$;
the product rule; the chain rule; the triangle inequality}{
that $\limsup_{t\to\infty}\abs{\theta(t)}=0$ and that for all $t\in I$ it holds that
\begin{equation}\llabel{eq:power-sphere}
 \unitmap_3(\theta(t))=\unitmap_3(1,u(t))
 \qquad\text{and}\qquad \abs{(\unitmap_3\circ\theta)'(t)}\le\abs{u'(t)}\le k e^{-(k-1)t}\dott
\end{equation}}
\argument{\cref{eq:power-sphere}; the fact that $\int_0^\infty k e^{-(k-1)t}\dd t=k(k-1)^{-1}<\infty$}{
that $\int_0^\infty\abs{(\unitmap_3\circ\theta)'(t)}\dd t<\infty$\dott}
\argument{the fact that for all $t\in I$ it holds that $b_1(t)=e^{-kt}\cos t$;
the fact that for all $T\in I$ there exists $j\in\N$ such that $j\pi+\pi/2>T$; the product rule}{
that for all $T\in I$ there exist $j\in\N$, $t\in(T,\infty)$ with $t=j\pi+\pi/2$
such that $b_1(t)=0$ and $b_1'(t)=(-1)^{j+1}e^{-kt}\ne0$\dott}
\end{aproof}

\begin{athm}{proposition}{prop:flat-shear}
Assume \cref{set:shear}, let $\mathcal S$ be an o-minimal structure, assume that $\exp$ is definable,
let $F\colon\R^3\to\R$ satisfy for all $x\in\R$, $y\in\R^2$ that $F(x,y)=x^4/4+\abs y^2/2$,
let $\rho\colon\R\to\R$ satisfy $\rho(0)=0$,
assume for all $x\in\R\backslash\blockset{0}$ that $\rho(x)=\exp(-x^{-2}/2)$,
let $v\colon\R^3\to\R^2$ satisfy for all $y\in\R^2$ that $v(0,y)=0$,
assume for all $x\in\R\backslash\blockset{0}$, $y\in\R^2$ that
\begin{equation}\llabel{eq:flat-shear}
 v(x,y)=2x^{-1}(\rho(x))^2\blockbracket{(\rho(x))^2+\abs y^2}^{-1}Jy,
\end{equation}
let $\mathsf M=B\circ v$, let $I=(0,\infty)$,
and let $a\colon I\to\R$, $b=\blockparen{b_1,b_2}\colon I\to\R^2$, and $\theta\colon I\to\R^3$
satisfy for all $t\in I$ that
$a(t)=(1+2t)^{-1/2}$, $b(t)=\rho(a(t))E(\log a(t))$, and
$\theta(t)=\blockparen{a(t),b(t)}$\cfadd{definition:o-minimal-structure}\cfadd{definition:definable-function} \cfload.
Then
\begin{enumerate}[label=(\roman*),ref=\roman*]
\item\llabel{it:metric}
it holds that $\mathsf M$ is definable,
\item\llabel{it:positive}
it holds for all $w\in\R^3$ that $\mathsf M(w)$ is symmetric and positive definite,
\item\llabel{it:order}
it holds for all $p\in(0,\infty)$ that
$\limsup_{w\to0}\abs w^{-p}\norm{\mathsf M(w)-\mathrm{Id}_3}=0$,
\item\llabel{it:holder}
for all $\alpha\in(0,1)$ there exists $L\in(0,\infty)$ such that for all $w,z\in\R^3$
it holds that $\norm{\mathsf M(w)-\mathsf M(z)}\le L\abs{w-z}^\alpha$,
\item\llabel{it:annular}
for all $L,\epsilon,\beta\in(0,\infty)$ there exist $p,q\in\R^3$
with $0<2\abs{p-q}\le\abs p<\epsilon$ such that
$\norm{\mathsf M(p)-\mathsf M(q)}>L\abs p^{\beta-1}\abs{p-q}$\cfadd{def:annular},
\item\llabel{it:flow}
it holds for all $t\in I$ that $\theta'(t)=-(\mathsf M(\theta(t)))^{-1}\nabla F(\theta(t))$,
\item\llabel{it:limit}
it holds that $\limsup_{t\to\infty}\abs{\theta(t)}=0$,
and
\item\llabel{it:crossings}
for all $T\in I$ there exists $t\in(T,\infty)$ such that $b_1(t)=0$ and $b_1'(t)\ne0$.
\end{enumerate}
\cfout
\end{athm}
\begin{aproof}
Throughout this proof let $D=\R\backslash\blockset{0}$ \cfload.
\argument{\cref{eq:shear-data,eq:flat-shear}; the assumption that $\exp$ is definable;
the assumption that for all $x\in D$ it holds that $\rho(x)=\exp(-x^{-2}/2)$;
the assumption that for all $y\in\R^2$ it holds that $v(0,y)=0$;
the assumption that $\mathsf M=B\circ v$; \cref{lem:shear.it:inverse} of \cref{lem:shear}}{
that $\mathsf M$ is definable and that for all $w\in\R^3$ it holds that $\mathsf M(w)$ is symmetric and positive definite\dott}
\argument{\cref{eq:shear-data,eq:flat-shear}; the fact that for all $x\in D$ it holds that $\rho(x)>0$;
\cref{lem:shear.it:profile} of \cref{lem:shear}}{
that for all $x\in D$, $y\in\R^2$ it holds that
\begin{equation}\llabel{eq:flat-scale}
 v(x,y)=x^{-1}\rho(x)H((\rho(x))^{-1}y)
 \qquad\text{and}\qquad \abs{v(x,y)}\le\abs x^{-1}\rho(x)\dott
\end{equation}}
\argument{the assumption that for all $x\in D$ it holds that $\rho(x)=\exp(-x^{-2}/2)$;
the fact that for all $q\in(0,\infty)$ it holds that
$\sup_{s\in(0,\infty)}s^q e^{-s^2/2}=(q/e)^{q/2}$}{
that for all $q\in(0,\infty)$, $x\in D$ it holds that $\rho(x)\le(q/e)^{q/2}\abs x^q$\dott}
\argument{\cref{eq:flat-scale}; the assumption that for all $y\in\R^2$ it holds that $v(0,y)=0$;
the fact that for all $q\in(0,\infty)$, $x\in D$ it holds that $\rho(x)\le(q/e)^{q/2}\abs x^q$;
the assumption that $\mathsf M=B\circ v$; the fact that $B(0)=\mathrm{Id}_3$;
\cref{lem:shear.it:difference} of \cref{lem:shear}}{
that for all $w\in\R^3$ it holds that $\abs{v(w)}\le1$ and that for all
$p\in(0,\infty)$, $w\in\R^3$ it holds that
\begin{equation}\llabel{eq:flat-order}
 \norm{\mathsf M(w)-\mathrm{Id}_3}\le2\abs{v(w)}
 \le2\blockparen[\big]{(p+2)e^{-1}}^{(p+2)/2}\abs w^{p+1}\dott
\end{equation}}
\argument{\cref{eq:flat-order}; the squeeze theorem}{
that for all $p\in(0,\infty)$ it holds that $\limsup_{w\to0}\abs w^{-p}\norm{\mathsf M(w)-\mathrm{Id}_3}=0$\dott}
\argument{\cref{eq:flat-scale}; the fact that for all $x\in D$ it holds that $\rho'(x)=x^{-3}\rho(x)$;
\cref{lem:shear.it:profile} of \cref{lem:shear}; the product rule; the chain rule}{
that for all $x\in D$, $y\in\R^2$ it holds that
\begin{equation}\llabel{eq:flat-partials}
 \abs{\partial_x v(x,y)}\le(2x^{-4}+x^{-2})\rho(x)
 \qquad\text{and}\qquad \norm{D_y v(x,y)}\le2\abs x^{-1}\dott
\end{equation}}
In the following let $K=2(4/e)^2+2/e$ \cfload.
\argument{\cref{eq:flat-scale,eq:flat-partials}; the assumption that for all $y\in\R^2$ it holds that $v(0,y)=0$;
the fact that for all $x\in D$ it holds that $(2x^{-4}+x^{-2})\rho(x)\le K$;
the fact that $\limsup_{x\to0}\abs x^{-1}\rho(x)=0$;
the fact that for all $w\in\R^3$ it holds that $\abs{v(w)}\le1$;
the mean value theorem; the triangle inequality}{
that for all $\alpha\in(0,1)$, $x,s\in\R$, $y\in\R^2$ it holds that
\begin{equation}\llabel{eq:flat-longitudinal}
 \abs{v(x,y)-v(s,y)}\le\min\blockset{K\abs{x-s},2}\le(K+2)\abs{x-s}^\alpha\dott
\end{equation}}
\argument{\cref{eq:flat-scale,eq:flat-partials}; the mean value theorem; the triangle inequality;
the fact that for all $\alpha\in(0,1)$, $r,s\in[0,\infty)$ it holds that $\min\blockset{r,s}\le r^{1-\alpha}s^\alpha$;
the fact that for all $\alpha\in(0,1)$ it holds that
$\sup_{u\in(0,\infty)}u\exp(-(1-\alpha)u^2/2)=\blockparen{e(1-\alpha)}^{-1/2}$}{
that for all $\alpha\in(0,1)$, $x\in D$, $y,z\in\R^2$ it holds that
\begin{equation}\llabel{eq:flat-transverse}
 \abs{v(x,y)-v(x,z)}
 \le2\abs x^{-1}\min\blockset{\rho(x),\abs{y-z}}
 \le2\abs x^{-1}(\rho(x))^{1-\alpha}\abs{y-z}^\alpha
 \le2\blockparen{e(1-\alpha)}^{-1/2}\abs{y-z}^\alpha\dott
\end{equation}}
\argument{\cref{eq:flat-transverse}; the fact that for all $h\in(0,e^{-1})$ it holds that
$1-(2\log(1/h))^{-1}\in(0,1)$ and $h^{-(2\log(1/h))^{-1}}=e^{1/2}$}{
that for all $x\in D$, $h\in(0,e^{-1})$, $y,z\in\R^2$ with $\abs{y-z}=h$ it holds that
$\abs{v(x,y)-v(x,z)}\le2h(2\log(1/h))^{1/2}$\dott}
\argument{\cref{eq:flat-longitudinal,eq:flat-transverse};
the assumption that for all $y\in\R^2$ it holds that $v(0,y)=0$;
the fact that for all $w\in\R^3$ it holds that $\abs{v(w)}\le1$;
the triangle inequality; the assumption that $\mathsf M=B\circ v$;
\cref{lem:shear.it:difference} of \cref{lem:shear}}{
that for all $\alpha\in(0,1)$ there exists $L\in(0,\infty)$ with $L=3(K+2+2\blockparen{e(1-\alpha)}^{-1/2})$
such that for all $w,z\in\R^3$ it holds that $\norm{\mathsf M(w)-\mathsf M(z)}\le L\abs{w-z}^\alpha$\dott}
\argument{\cref{eq:flat-shear}; the fact that $\abs{JE(0)}=\abs{E(0)}=1$;
the assumption that $\mathsf M=B\circ v$; \cref{lem:shear.it:difference} of \cref{lem:shear}}{
that for all $x\in(0,\infty)$ it holds that
$\norm{\mathsf M(x,\rho(x)E(0))-\mathsf M(x,0)}\ge x^{-1}\rho(x)$\dott}
\argument{the fact that $\limsup_{x\to0}\abs x^{-1}\rho(x)=0$;
the fact that for all $x\in(0,\infty)$ it holds that
$\norm{\mathsf M(x,\rho(x)E(0))-\mathsf M(x,0)}\ge x^{-1}\rho(x)>0$}{
that for all $L,\epsilon,\beta\in(0,\infty)$ there exist $x\in(0,\epsilon)$, $p,q\in\R^3$
with $2\rho(x)\le x$, $Lx^\beta<1$, $p=\blockparen{x,0,0}$, and $q=\blockparen{x,\rho(x)E(0)}$
such that $0<2\abs{p-q}\le\abs p<\epsilon$ and
$\norm{\mathsf M(p)-\mathsf M(q)}>L\abs p^{\beta-1}\abs{p-q}$\dott}
\argument{the assumption that for all $t\in I$ it holds that $a(t)=(1+2t)^{-1/2}$,
$b(t)=\rho(a(t))E(\log a(t))$, and $\theta(t)=\blockparen{a(t),b(t)}$;
the fact that for all $t\in I$ it holds that $\rho(a(t))=e^{-t-1/2}$;
the fact that for all $s\in\R$ it holds that $\abs{E(s)}=1$ and $E'(s)=JE(s)$;
\cref{eq:flat-shear}; the product rule; the chain rule}{
that $\limsup_{t\to\infty}\abs{\theta(t)}=0$ and that for all $t\in I$ it holds that
\begin{equation}\llabel{eq:flat-curve}
 a'(t)=-(a(t))^3,\qquad a(t)v(\theta(t))=Jb(t),
 \qquad\text{and}\qquad b'(t)=-b(t)-(a(t))^2Jb(t)\dott
\end{equation}}
\argument{\cref{eq:flat-curve}; the fact that $J^{\mathsf T}=-J$;
the fact that for all $t\in I$ it holds that $a(t)>0$ and $\theta(t)=\blockparen{a(t),b(t)}$;
the assumption that for all $x\in\R$, $y\in\R^2$ it holds that $F(x,y)=x^4/4+\abs y^2/2$}{
that for all $t\in I$ it holds that
\begin{equation}\llabel{eq:flat-gradient}
 b(t)^{\mathsf T}v(\theta(t))=(a(t))^{-1}b(t)^{\mathsf T}Jb(t)=0
 \qquad\text{and}\qquad \nabla F(\theta(t))=\blockparen{(a(t))^3,b(t)}\dott
\end{equation}}
\argument{\cref{nri:shear,eq:flat-curve,eq:flat-gradient}; the assumption that $\mathsf M=B\circ v$;
the assumption that for all $t\in I$ it holds that $\theta(t)=\blockparen{a(t),b(t)}$}{
that for all $t\in I$ it holds that $\theta'(t)=-(\mathsf M(\theta(t)))^{-1}\nabla F(\theta(t))$\dott}
\argument{\cref{eq:flat-curve}; the fact that for all $t\in I$ it holds that
$b_1(t)=e^{-t-1/2}\cos(\log(1+2t)/2)$;
the fact that $\sup_{j\in\N}\exp((2j+1)\pi)=\infty$; the chain rule; the product rule}{
that for all $T\in I$ there exist $j\in\N$, $t\in(T,\infty)$ with $2t=\exp((2j+1)\pi)-1$
such that $b_1(t)=0$ and $b_1'(t)=(-1)^{j+1}(a(t))^2e^{-t-1/2}\ne0$\dott}
\end{aproof}

\subsection{Oscillation at infinity}

\begin{athm}{proposition}{prop:metric}
Assume \cref{set:shear}, let $m\in(0,\infty)$, $k,\ell\in\N$ satisfy
$\min\blockset{k+1,2\ell-1}\ge m$, let $A=J-k\mathrm{Id}_2$,
let $s\colon\R\to\R$ satisfy for all $x\in\R$ that $s(x)=(1+x^2)^{1/2}$,
let $d\colon\R^3\to\R$ and $v\colon\R^3\to\R^2$ satisfy for all $x\in\R$, $y\in\R^2$ that
\begin{equation}\llabel{eq:escape-shear}
 d(x,y)=(1+x^2)\blockparen{1+(1+x^2)^k\abs y^2}^\ell
 \qquad\text{and}\qquad v(x,y)=2^\ell x(d(x,y))^{-1}Ay,
\end{equation}
let $\mathsf M=B\circ v$,
let $F\colon\R^3\to\R$ and $G\colon\R^3\to\R$ satisfy for all $x\in\R$, $y\in\R^2$
that $F(x,y)=-x$ and $G(x,y)=(1+x^2)^{-1}$,
let $I=(1,\infty)$, and let $b=\blockparen{b_1,b_2}\colon I\to\R^2$ and $\theta\colon I\to\R^3$
satisfy for all $t\in I$ that
\begin{equation}\llabel{eq:escape-path}
 b(t)=(s(t))^{-k}E(\log s(t))
 \qquad\text{and}\qquad \theta(t)=\blockparen{t,b(t)}\ifnocf.
\end{equation}
\cfload[.]
Then
\begin{enumerate}[label=(\roman*),ref=\roman*]
\item\llabel{it:rational}
there exists $P\in(\R[X_1,X_2,X_3])^{3\times3}$ such that for all $w\in\R^3$
it holds that $d(w)\ge1$ and $(d(w))^2\mathsf M(w)=P(w)$,
\item\llabel{it:analytic}
it holds that $\mathsf M$ is real analytic,
\item\llabel{it:ellipticity}
there exists $\Lambda\in[1,\infty)$ such that for all $w,\xi\in\R^3$ it holds that
$\mathsf M(w)$ is symmetric and that $\Lambda^{-1}\abs\xi^2\le \xi^{\mathsf T}\mathsf M(w)\xi\le\Lambda\abs\xi^2$,
\item\llabel{it:rates}
there exists $L\in(0,\infty)$ such that for all $w\in\R^3$ with $\abs w\ge1$ it holds that
\begin{equation}\llabel{eq:escape-rates}
 \norm{\mathsf M(w)-\mathrm{Id}_3}\le L\abs w^{-m}
 \qquad\text{and}\qquad \norm{D\mathsf M(w)}\le L\abs w^{-1},
\end{equation}
\item\llabel{it:sharp}
it holds for all $x\in I$ that $x\norm{D\mathsf M(x,0)}\ge1$,
\item\llabel{it:flow}
it holds for all $t\in I$ that $\theta'(t)=-(\mathsf M(\theta(t)))^{-1}\nabla F(\theta(t))$,
\item\llabel{it:escape}
it holds that $\liminf_{t\to\infty}\abs{\theta(t)}=\infty$,
\item\llabel{it:length}
it holds that $\int_1^\infty\abs{(\unitmap_3\circ\theta)'(t)}\dd t<\infty$,
\item\llabel{it:crossings}
for all $T\in I$ there exists $t\in(T,\infty)$ such that $b_1(t)=0$ and $b_1'(t)\ne0$,
and
\item\llabel{it:positive}
there exists $\psi\in C^1((0,\infty),\R^3)$ with $\psi((0,\infty))=\theta(I)$
and $\limsup_{r\to\infty}G(\psi(r))=0$ such that for all $r\in(0,\infty)$ it holds that
$\psi'(r)=-(\mathsf M(\psi(r)))^{-1}\nabla G(\psi(r))$.
\end{enumerate}
\cfout
\end{athm}
\begin{aproof}
Throughout this proof let $K=4^\ell(k+1)(2\ell+1)$,
let $h\colon\R^2\to\R^2$ and $u\colon\R^2\to\R$ satisfy for all $z\in\R^2$ that
$h(z)=2^\ell(1+\abs z^2)^{-\ell}Az$ and $u(z)=1+\abs z$,
and let $Z\colon\R^3\to\R^2$ satisfy for all $x\in\R$, $y\in\R^2$ that
$Z(x,y)=(s(x))^ky$ \cfload.
\argument{\cref{eq:escape-shear,eq:shear-data}; the assumption that $\mathsf M=B\circ v$;
the fact that for all $x\in\R$, $y\in\R^2$ it holds that $d(x,y)v(x,y)=2^\ell xAy$}{
that there exists $P\in(\R[X_1,X_2,X_3])^{3\times3}$ such that for all $w\in\R^3$
it holds that $d(w)\ge1$ and $(d(w))^2\mathsf M(w)=P(w)$\dott}
\argument{the fact that for all $w\in\R^3$ it holds that $d(w)\ge1$ and $(d(w))^2\mathsf M(w)=P(w)$;
the fact that $d$ and $P$ are real analytic}{
that $\mathsf M$ is real analytic\dott}
\argument{the fact that for all $z\in\R^2$ it holds that $h(z)=2^\ell(1+\abs z^2)^{-\ell}Az$;
the product rule; the chain rule}{
that for all $z\in\R^2$ it holds that
\begin{equation}\llabel{eq:escape-dh}
 Dh(z)=2^\ell(1+\abs z^2)^{-\ell}A
 \blockparen{\mathrm{Id}_2-2\ell(1+\abs z^2)^{-1}zz^{\mathsf T}}\dott
\end{equation}}
\argument{\cref{eq:escape-dh}; the fact that $\norm A\le k+1$;
the fact that for all $z\in\R^2$ it holds that $(u(z))^2\le2(1+\abs z^2)$,
$\norm{zz^{\mathsf T}}=\abs z^2$, and $\abs{h(z)}\le2^\ell(1+\abs z^2)^{-\ell}(k+1)\abs z$;
the triangle inequality}{
that for all $z\in\R^2$ it holds that
\begin{equation}\llabel{eq:escape-h}
 \abs{h(z)}\le K(u(z))^{1-2\ell}
 \qquad\text{and}\qquad \norm{Dh(z)}\le K(u(z))^{-2\ell}\dott
\end{equation}}
\argument{\cref{eq:escape-shear}; the fact that for all $x\in\R$, $y\in\R^2$ it holds that
$Z(x,y)=(s(x))^ky$ and $(s(x))^2=1+x^2$;
the fact that for all $z\in\R^2$ it holds that $h(z)=2^\ell(1+\abs z^2)^{-\ell}Az$}{
that for all $x\in\R$, $y\in\R^2$ it holds that
\begin{equation}\llabel{eq:escape-scale}
 v(x,y)=x(s(x))^{-k-2}h(Z(x,y))
 \qquad\text{and}\qquad s(x)u(Z(x,y))\ge\max\blockset{1,\abs{\blockparen{x,y}}}\dott
\end{equation}}
\argument{\cref{eq:escape-scale}; the fact that for all $x\in\R$, $y\in\R^2$ it holds that
$s'(x)=x(s(x))^{-1}$, $\partial_x Z(x,y)=kx(s(x))^{-2}Z(x,y)$,
and $D_y Z(x,y)=(s(x))^k\mathrm{Id}_2$;
the product rule; the chain rule}{
that for all $x,p\in\R$, $r\in(0,\infty)$, $y,z\in\R^2$
with $r=s(x)$, $p=x^2r^{-2}$, and $z=Z(x,y)$ it holds that
\begin{equation}\llabel{eq:escape-partials}
 \partial_x v(x,y)=r^{-k-2}\blockbracket{(1-(k+2)p)h(z)+kpDh(z)z}
 \qquad\text{and}\qquad D_y v(x,y)=xr^{-2}Dh(z)\dott
\end{equation}}
\argument{\cref{eq:escape-h,eq:escape-scale}; the fact that for all $x\in\R$ it holds that $\abs x\le s(x)$}{
that for all $x\in\R$, $y\in\R^2$ it holds that
\begin{equation}\llabel{eq:escape-v}
 \abs{v(x,y)}\le K(s(x))^{-k-1}(u(Z(x,y)))^{1-2\ell}\dott
\end{equation}}
\argument{\cref{eq:escape-h,eq:escape-partials};
the fact that for all $x\in\R$ it holds that $\abs x\le s(x)$ and $0\le x^2(s(x))^{-2}\le1$;
the fact that for all $z\in\R^2$ it holds that $\abs z\le u(z)$; the triangle inequality}{
that for all $x\in\R$, $y,z\in\R^2$ with $z=Z(x,y)$ it holds that
\begin{equation}\llabel{eq:escape-vy}
 \abs{\partial_x v(x,y)}\le(2k+1)K(s(x))^{-k-2}(u(z))^{1-2\ell}
 \qquad\text{and}\qquad \norm{D_y v(x,y)}\le K(s(x))^{-1}(u(z))^{-2\ell}\dott
\end{equation}}
\argument{\cref{eq:escape-scale,eq:escape-v,eq:escape-vy};
the assumption that $\min\blockset{k+1,2\ell-1}\ge m$; the fact that $2\ell-1\ge1$;
the fact that for all $x\in\R$, $z\in\R^2$ it holds that $s(x)\ge1$ and $u(z)\ge1$;
the triangle inequality}{
that for all $w\in\R^3$ it holds that $\abs{v(w)}\le K$ and that for all $w\in\R^3$
with $\abs w\ge1$ it holds that
\begin{equation}\llabel{eq:escape-combined}
 \abs{v(w)}\le K\abs w^{-m}
 \qquad\text{and}\qquad \norm{Dv(w)}\le(2k+2)K\abs w^{-1}\dott
\end{equation}}
\argument{the assumption that $\mathsf M=B\circ v$; the fact that for all $w\in\R^3$ it holds that $\abs{v(w)}\le K$;
\cref{lem:shear.it:inverse,lem:shear.it:ellipticity} of \cref{lem:shear}}{
that there exists $\Lambda\in[1,\infty)$ with $\Lambda=(1+K)^2$ such that for all $w,\xi\in\R^3$
it holds that $\mathsf M(w)$ is symmetric and that $\Lambda^{-1}\abs\xi^2\le \xi^{\mathsf T}\mathsf M(w)\xi\le\Lambda\abs\xi^2$\dott}
\argument{the assumption that $\mathsf M=B\circ v$; the fact that $B(0)=\mathrm{Id}_3$;
the fact that $v$ and $\mathsf M$ are differentiable;
the fact that for all $w\in\R^3$ it holds that $\abs{v(w)}\le K$;
\cref{lem:shear.it:difference} of \cref{lem:shear};
the fact that for all $w,z\in\R^3$, $r\in(0,\infty)$ it holds that
$\abs{v(w+rz)-v(w)}\le\norm{\mathsf M(w+rz)-\mathsf M(w)}\le(1+2K)\abs{v(w+rz)-v(w)}$}{
that for all $w\in\R^3$ it holds that
\begin{equation}\llabel{eq:escape-transfer}
 \norm{\mathsf M(w)-\mathrm{Id}_3}\le(1+K)\abs{v(w)}
 \qquad\text{and}\qquad
 \norm{Dv(w)}\le\norm{D\mathsf M(w)}\le(1+2K)\norm{Dv(w)}\dott
\end{equation}}
\argument{\cref{eq:escape-combined,eq:escape-transfer}; the fact that $K>0$}{
that there exists $L\in(0,\infty)$ with $L=(1+2K)(2k+2)K$ such that for all $w\in\R^3$
with $\abs w\ge1$ it holds that $\norm{\mathsf M(w)-\mathrm{Id}_3}\le L\abs w^{-m}$
and $\norm{D\mathsf M(w)}\le L\abs w^{-1}$\dott}
\argument{\cref{eq:escape-dh,eq:escape-partials,eq:escape-transfer}; the fact that $A^{\mathsf T}A=(1+k^2)\mathrm{Id}_2$;
the fact that for all $x\in I$ it holds that $Z(x,0)=0$ and $1+x^2\le2x^2$}{
that for all $x\in I$ it holds that
\begin{equation}\llabel{eq:escape-axis}
 x\norm{D\mathsf M(x,0)}\ge x\norm{D_y v(x,0)}
 =2^\ell x^2(1+x^2)^{-1}(1+k^2)^{1/2}\ge1\dott
\end{equation}}
\argument{\cref{eq:escape-shear,eq:escape-path};
the fact that for all $r\in\R$ it holds that $\abs{E(r)}=1$ and $E'(r)=JE(r)$;
the fact that for all $t\in I$ it holds that $(\log\circ s)'(t)=t(1+t^2)^{-1}$;
the assumption that $A=J-k\mathrm{Id}_2$; the product rule; the chain rule}{
that $\theta\in C^1(I,\R^3)$ and that for all $t\in I$ it holds that
\begin{equation}\llabel{eq:escape-orbit}
 \abs{b(t)}=(s(t))^{-k}
 \qquad\text{and}\qquad b'(t)=t(1+t^2)^{-1}Ab(t)=v(\theta(t))\dott
\end{equation}}
\argument{\cref{eq:escape-path,eq:escape-orbit,nri:shear}; the assumption that $\mathsf M=B\circ v$;
the fact that for all $w\in\R^3$ it holds that $\nabla F(w)=\blockparen{-1,0,0}$}{
that $\liminf_{t\to\infty}\abs{\theta(t)}=\infty$ and that for all $t\in I$ it holds that
$\theta'(t)=\blockparen{1,v(\theta(t))}=-(\mathsf M(\theta(t)))^{-1}\nabla F(\theta(t))$\dott}
In the following let $f\colon I\to\R^2$ satisfy for all $t\in I$ that $f(t)=t^{-1}b(t)$ \cfload.
\argument{\cref{eq:escape-path,eq:escape-orbit}; the fact that $\norm A\le k+1$;
the fact that for all $t\in I$ it holds that $s(t)\ge t$;
the fact that for all $w\in\R^3\backslash\blockset{0}$ it holds that $\norm{D\unitmap_3(w)}=\abs w^{-1}$;
the product rule; the chain rule; the triangle inequality}{
that for all $t\in I$ it holds that
\begin{equation}\llabel{eq:escape-sphere}
 \unitmap_3(\theta(t))=\unitmap_3(1,f(t))
 \qquad\text{and}\qquad
 \abs{(\unitmap_3\circ\theta)'(t)}
 \le\abs{f'(t)}\le t^{-2}\abs{b(t)}+t^{-1}\abs{b'(t)}\le(k+2)t^{-k-2}\dott
\end{equation}}
\argument{\cref{eq:escape-sphere}; the fact that $\int_1^\infty t^{-k-2}\dd t=(k+1)^{-1}$}{
that $\int_1^\infty\abs{(\unitmap_3\circ\theta)'(t)}\dd t<\infty$\dott}
\argument{\cref{eq:escape-path}; the fact that for all $t\in I$ it holds that
$b_1(t)=(s(t))^{-k}\cos(\log s(t))$ and $(\log\circ s)'(t)=t(1+t^2)^{-1}>0$;
the fact that $\sup_{j\in\N}\exp((2j+1)\pi)=\infty$; the product rule; the chain rule}{
that for all $T\in I$ there exist $j\in\N$, $t\in(T,\infty)$ with $t^2=\exp((2j+1)\pi)-1$
such that $b_1(t)=0$ and $b_1'(t)=(-1)^{j+1}t(s(t))^{-k-2}\ne0$\dott}
In the following let $\tau\colon I\to(0,\infty)$ satisfy for all $t\in I$ that
\begin{equation}\llabel{eq:escape-clock}
 \tau(t)=(\log t)/2+(t^2-1)/2+(t^4-1)/8\ifnocf.
\end{equation}
\cfload[.]
\argument{\cref{eq:escape-clock}; the chain rule}{
that $\tau\in C^1(I,\R)$ and that for all $t\in I$ it holds that
$\tau'(t)=(2t)^{-1}+t+t^3/2=(2t)^{-1}(1+t^2)^2>0$\dott}
\argument{the fact that $\tau\in C^1(I,\R)$;
the fact that for all $t\in I$ it holds that $\tau'(t)>0$;
the fact that $\limsup_{t\to1}\abs{\tau(t)}=0$;
the fact that $\liminf_{t\to\infty}\tau(t)=\infty$; the mean value theorem; the intermediate value theorem}{
that $\tau$ is strictly increasing and bijective\dott}
In the following let $\psi=\theta\circ\tau^{-1}$ \cfload.
\argument{\cref{eq:escape-clock,eq:escape-path}; the fact that $\theta\in C^1(I,\R^3)$;
the fact that $\tau\in C^1(I,\R)$; the fact that $\tau$ is strictly increasing and bijective;
the fact that for all $t\in I$ it holds that $\tau'(t)=(2t)^{-1}(1+t^2)^2>0$;
the assumption that for all $x\in\R$, $y\in\R^2$ it holds that $G(x,y)=(1+x^2)^{-1}$;
the fact that for all $w\in\R^3$ it holds that $\nabla F(w)=\blockparen{-1,0,0}$;
the inverse function theorem; the chain rule}{
that $\psi\in C^1((0,\infty),\R^3)$, that $\psi((0,\infty))=\theta(I)$,
and that for all $t\in I$ it holds that
\begin{equation}\llabel{eq:escape-reparam}
 G(\psi(\tau(t)))=(1+t^2)^{-1},\quad
 \psi'(\tau(t))=(\tau'(t))^{-1}\theta'(t),
 \quad\text{and}\quad
 \nabla G(\theta(t))=(\tau'(t))^{-1}\nabla F(\theta(t))\dott
\end{equation}}
\argument{\cref{eq:escape-reparam}; the fact that $\tau\colon I\to(0,\infty)$ is strictly increasing and bijective;
the fact that for all $t\in I$ it holds that $\psi(\tau(t))=\theta(t)$ and
$\theta'(t)=-(\mathsf M(\theta(t)))^{-1}\nabla F(\theta(t))$}{
that $\limsup_{r\to\infty}G(\psi(r))=0$ and that for all $r\in(0,\infty)$ it holds that
$\psi'(r)=-(\mathsf M(\psi(r)))^{-1}\nabla G(\psi(r))$\dott}
\end{aproof}

\endgroup

\subsubsection*{Acknowledgements}
This work has been partially supported by the National Natural Science Foundation of China (NSFC)
under grant number W2531010 (second author). This work has also been supported by the Ministry of Culture and
Science NRW as part of the Lamarr Fellow Network (third author). We also gratefully acknowledge the Cluster of
Excellence EXC 2044/2-390685587, Mathematics M\"unster: Dynamics-Geometry-Structure funded by the
Deutsche Forschungsgemeinschaft (DFG, German Research Foundation).

\subsubsection*{Formal verification in Lean}\label{sec:lean}
The results of this article have been formalized in Lean~4 using Mathlib.
The source code and instructions for checking the proofs are available at
\url{https://github.com/formalmaths/gradient-nonoscillation}.
Release \texttt{v1.0.0} corresponds to this version of the article.
Its \href{https://github.com/formalmaths/gradient-nonoscillation/blob/v1.0.0/lean/PaperIndex.md}{paper-to-Lean index}
links the numbered results to their formal statements and proofs.
In particular, the statements of \cref{thm:finite-union},
\cref{cor:locally-definable}, and \cref{nri:unified} are
\href{https://github.com/formalmaths/gradient-nonoscillation/blob/v1.0.0/lean/DefinableGradient/MainStatements.lean\#L35}{\texttt{EuclideanIncidenceStatement}},
\href{https://github.com/formalmaths/gradient-nonoscillation/blob/v1.0.0/lean/DefinableGradient/MainStatements.lean\#L45}{\texttt{LocalIncidenceStatement}}, and
\href{https://github.com/formalmaths/gradient-nonoscillation/blob/v1.0.0/lean/DefinableGradient/MainStatements.lean\#L61}{\texttt{AmbientIncidenceStatement}},
respectively, in the namespace \texttt{DefinableGradient}.
Lean's kernel checks the proofs. An automated audit checks that the proof
library uses no axioms other than \texttt{propext}, \texttt{Classical.choice},
and \texttt{Quot.sound}.

\subsubsection*{Use of large language models}
OpenAI's GPT-5.6 Sol, GPT-6 Astra/Sol, and GPT-6.1 Astra (Codex/ChatGPT)
were used extensively in the development of the mathematical arguments and
the preparation of this manuscript. The accompanying Lean formalization
was prepared by OpenAI's GPT-6.3 Astra (Codex). The authors take full
responsibility for all sentences, statements, and arguments in this article.

\bibliographystyle{gradient}
\bibliography{definable_gradient_nonoscillation_preprint}

\end{document}